\documentclass{article}
\usepackage{CJKutf8}
\usepackage[letterpaper,top=2cm,bottom=2cm,left=3cm,right=3cm,marginparwidth=1.75cm]{geometry}
\usepackage[utf8]{inputenc}
\usepackage{amsmath, amsfonts, amssymb} 

\usepackage{amsthm}

\usepackage{subcaption}
\usepackage{mathrsfs}
\usepackage{lipsum}
\usepackage{graphicx}   
\usepackage{url}        
\usepackage{bm}         
\usepackage{fancyhdr} 
\usepackage{mathtools}
\usepackage{booktabs}
\usepackage{algorithm}
\usepackage{algorithmic}
\usepackage{setspace}
\usepackage{multicol}
\usepackage{graphicx}
\usepackage[colorlinks=true, allcolors=blue]{hyperref}

\newtheorem{thm}{Theorem}[section]
\newtheorem{prop}{Proposition}[section]
\newtheorem{lem}{Lemma}[section]
\newtheorem{rem}{Remark}[section]

\usepackage[english]{babel}
\allowdisplaybreaks[4]
\usepackage{subcaption}
\usepackage{lipsum}
\usepackage{graphicx}   
\usepackage{bm}         
\usepackage{mathtools}
\usepackage{booktabs}
\usepackage{algorithm}
\usepackage{algorithmic}
\usepackage{setspace}
\usepackage{multicol}
\usepackage{graphicx}
\usepackage[colorlinks=true, allcolors=blue]{hyperref}

\title{Stationary axisymmetric exterior flows around a rotating cylinder with free boundary and contact line}

\author{Chun Liu\footnote{Department of Mathematics, City University of Hong Kong, Kowloon, Hong Kong E-mail: E-mail: \bf{Chun.Liu@cityu.edu.hk}}
 \qquad Yasunori Maekawa\footnote{Department of Mathematics, Graduate School of Science, Kyoto University, Kyoto 606-8502, Japan. E-mail: \bf{maekawa.yasunori.3n@kyoto-u.ac.jp}}
\qquad  Zhirun Zhan\footnote{Department of Mathematics, Graduate School of Science, Kyoto University, Kyoto 606-8502, Japan. E-mail: \bf{zhan.zhirun.82z@st.kyoto-u.ac.jp}}
}
 
\date{}
\begin{document}
\maketitle

\begin{abstract}
This paper studies the stationary axisymmetric Navier-Stokes equations around a rotating infinite cylinder with free boundary and contact line. We consider the general contact angle between $0$ and $\pi$, and the Navier-slip boundary condition is imposed on the rotating cylinder. The fluid domain is unbounded also in the horizontal direction, and we show the existence of steady state when the rotation speed of the cylinder is small enough. It is revealed that the rotation of infinite cylinder creates the two dimensional rotating flow decaying in the scale critical order. This anisotropic decay structure makes the analysis complicate in nonflat unbounded fluid domains. To overcome difficulty we develop a new iteration scheme in the analysis of the linearized problem, which enables us to obtain detailed decay estimates both for the fluid flow and for the free interface in a natural algebraic order. 
\end{abstract}

\section{Introduction}\label{sec.intro}

The free boundary problem for viscous incompressible flows in the presence of moving obstacle and of the contact line and is a fundamental topic in fluid mechanics, while rigorous mathematical analysis is still challenging and there are many open problems. As a typical setting of the problem, let us consider the three-dimensional viscous incompressible flows below the free surface with infinte depth and around a rotating infinite cylinder, standing along the perpendicular direction $z$, whose cross section is a unit disk. When the fluid domain is in a steady state, the fluid domain $\Omega$ is described as 
\begin{align*}
\Omega_{\zeta} = \{(x,y,z)\in \mathbb{R}^3 ~|~x^2+y^2> 1,~ z<\zeta (x,y)\},
\end{align*}
where $\zeta (x,y)$ represents the free boundary. We note that, due to the symmetry of the cross section of the cylinder, the tangential variables $(x,y)$ lies in the exterior to the unit disk, despite the rotation of the cylinder. The fluid motion in $\Omega_{\zeta}$ is described by the stationary Navier-Stokes equations
\begin{align*}
-\nabla \cdot S(u,p) +u\cdot\nabla u=0,\quad \nabla \cdot u =0, 
\end{align*}
where $u=u(x,y,z)=(u_1(x,y,z),u_2(x,y,z),u_3(x,y,z))^\top$ and $p=p(x,y,z)$ are respectively the velocity field and the pressure field of the fluid, and $S(u,p) = \nabla u + (\nabla u)^\top - p I= (\partial_j u_i + \partial_i u_j  - p \delta_{ij})_{1\leq i,j,\leq 3}$ is the stress tensor, and $\nabla \cdot S = (\partial_x s_{i1}+\partial_y s_{i2}+\partial_z s_{i3})_{i=1,2,3}^\top$. The viscosity coefficient is assumed to be $1$ for simplicity. We use the standard notations of the differential operators; $\nabla=(\partial_x, \partial_y,\partial_z)^\top$, $\Delta=\partial_x^2 +\partial_y^2+\partial_z^2$, $u\cdot \nabla = u_1\partial_x+u_2\partial_y+u_3\partial_z$, $\nabla \cdot u=\partial_xu_1+\partial_yu_2+\partial_zu_3$.
Because of the divergence free condition, we have $\nabla \cdot S(u,p) = \Delta u - \nabla p$.
On the free boundary, defined as $\Sigma_{\zeta} = \{(x,y,z)\in \mathbb{R}^3~|~x^2+y^2> 1,\, z=\zeta (x,y)\}$, the stress tensor $S(u,p)$ satisfies the force balance 
\begin{align*}
S(u,p) \nu = \sigma H \nu - g \zeta \nu,
\end{align*}
while $\zeta$ obeys the kinematic boundary condition:
\begin{align*}
 u_3 - u_1\partial_x \zeta - u_2\partial_y \zeta =\partial_t\zeta =0.
\end{align*}
Here $\displaystyle \nu=(-\frac{\nabla' \zeta}{\sqrt{1+|\nabla'\zeta|^2}}, \frac{1}{\sqrt{1+|\nabla' \zeta|^2}})^\top$ with $\nabla'=(\partial_x,\partial_y)^\top$ is the outward unit normal vector on $\Sigma_{\zeta}$, $\sigma>0$ is the surface tension constant, $g>0$ is the gravity constant, and $H$ is the mean curvature of the free boundary:
\begin{align*}
H =H[\zeta] = \nabla'\cdot \frac{\nabla'\zeta}{\sqrt{1+|\nabla' \zeta|^2}}.
\end{align*}
On the solid boundary of the cylinder, defined as $\Sigma_{s,\zeta}=\{(x,y,z)\in \mathbb{R}^3~|~x^2+y^2=1,\, z<\zeta(x,y)\}$, we impose the Navier-slip boundary condition
\begin{align*}
u_r =0,\quad -{\bf e}_\theta \cdot S(u,p) {\bf e}_r  + \beta_1 (u_\theta -a) =0,\quad -{\bf e}_z\cdot S (u,p) {\bf e}_r +\beta_2 u_z=0.
\end{align*}
Here $(u_r,u_\theta,u_z)^\top$ is the representation of $u$ in the cylindrical coordinates, i.e.,
\begin{align*}
u  =u_r{\bf e}_r+u_\theta{\bf e}_\theta + u_z{\bf e}_z,
\end{align*}
and
\begin{align*}
{\bf e}_r = (\frac{x}{\sqrt{x^2+y^2}},\frac{y}{\sqrt{x^2+y^2}},0)^\top, \quad {\bf e}_\theta =   (-\frac{y}{\sqrt{x^2+y^2}},\frac{x}{\sqrt{x^2+y^2}},0)^\top, \quad {\bf e}_z=(0,0,1)^\top. 
\end{align*}
The positive constants $\beta_1, \beta_2$ represent the friction between the liquid molecules and the solid surface, and while the positive constant $a$ is the rotation speed of the cylinder. On the contact line $\{(x,y,z)\in \mathbb{R}^3~|~x^2+y^2=1,~z=\zeta(x,y,z)\}$  the following contact line responce equation is assumed:
\begin{align*}
\gamma+ \sigma \frac{(\nabla'\zeta,-1)^\top}{\sqrt{1+|\nabla'\zeta|^2}} \cdot {\bf e}_r = \mathcal{W}(\partial_t\zeta) = 0.
\end{align*}
Here $\mathcal{W}:\mathbb{R}\rightarrow \mathbb{R}$ is a given smooth increasing function with $\mathcal{W}(0)=0$ (see, e.g., Y. Guo and I. Tice \cite{guo2023stability}), and the constant $\gamma$ is related with the free-energy per unit area associated to the solid-vapor and solid-fluid interaction, and the Young relation
\begin{align}\label{young}
|\gamma|<\sigma
\end{align}
is imposed.

The aim of this paper is to show the existence of the stationary axisymmetric solution $(u,p,\zeta)$ to the problem formulated as above, when the rotation speed $a$ is small enough. That is, we look for the velocity $u=(u_r (r,z),u_\theta(r,z),u_z(r,z))^\top$ in the cylindrical coordinates, the pressure $p=p(r,z)$, and the interface function $\zeta=\zeta(r)$, which satisfy the following stationary system:
\begin{equation}\label{steady}
\begin{cases}
& -\nabla \cdot S(u,p) +u\cdot \nabla u  =0,\quad \nabla \cdot u=0 \qquad \textrm{in}\quad \Omega_\zeta,\\
& S(u,p)\nu =\sigma H\nu-g\zeta \nu,\quad u\cdot \nu =0 \qquad \textrm{on} \quad \Sigma_\zeta,\\
& u_r=0,\quad  \partial_ru_\theta=\widetilde \beta_1(u_\theta- \widetilde a), \quad \partial_ru_z=\beta_2 u_z \qquad \textrm{on} \quad \Sigma_{s,\zeta},\\
& \displaystyle \gamma+\sigma \frac{\zeta'}{\sqrt{1+|\zeta'|^2}} =0 \qquad \textrm{on}\quad r=1,~z=\zeta (1).
    \end{cases}
\end{equation}
Here 
\begin{align}
\widetilde \beta_1=1+\beta_1>1,\qquad \widetilde a = \frac{\beta_1 a}{1+\beta_1},
\end{align}
and
\begin{align}
\begin{split}
& \Omega_\zeta =\{(r,z)~|~r>1,~z<\zeta (r)\}, \\
& \Sigma_\zeta =\{(r,z)~|~r>1,~z=\zeta(r)\},\qquad \Sigma_{s,\zeta} = \{(r,z)~|~r=1,~z<\zeta(1)\},\\
& \nu = (-\zeta'\cos\theta,-\zeta'\sin\theta,1)^\top=-\zeta'{\bf e}_r+{\bf e}_z.
\end{split}
\end{align}
We note that $\zeta'(1)$ is uniquely determined by the value $\frac{\gamma}{\sigma}$ under the condition \eqref{young} and that the system \eqref{steady} is now understood in the cylindrical coordinates. For example, the first equation of \eqref{steady} is written as, in $\Omega_\zeta$,
\begin{align}\label{eq.u_ru_z}
\begin{split}
\partial_r^2u_r+\partial_z^2u_r+\frac1r\partial_ru_r-\frac{u_r}{r^2}-\partial_r p 
& =u_r\partial_ru_r+u_z\partial_zu_r-\frac{u_{\theta}^2}{r},\\
\partial_r^2u_z+\partial_z^2u_z+\frac1r\partial_r u_z-\partial_z p
& =u_r\partial_ru_z+u_z\partial_zu_z,\\
\partial_ru_r+\frac1ru_r+\partial_zu_z & =0,
\end{split}
\end{align}
\begin{align}\label{eq.u_theta}
\partial_r^2u_\theta+\partial_z^2u_\theta+\frac1r\partial_ru_{\theta} -\frac{u_{\theta}}{r^2} =u_r\partial_ru_\theta+u_z\partial_zu_\theta+\frac{u_ru_{\theta}}{r}.
\end{align}
Next we observe that the second equation of \eqref{steady} leads to the identity $\nu \cdot S(u,p)\nu = \sigma H -g\zeta$. Then, since the mean curvature $H=H[\zeta]$ is written as 
\begin{align}\label{mc}
H[\zeta] = \frac1r  \Big ( \frac{r\zeta'}{\sqrt{1+|\zeta'|^2}} \Big )',
\end{align} 
we have, also from the fourth equation of \eqref{steady}, the Neumann problem of the second-order ODE for $\zeta$ as follows:
\begin{equation}\label{eq.zeta}
  \left\{ 
  \begin{aligned}  
\displaystyle ~\frac{\sigma}{r} \Big ( \frac{r \zeta'}{\sqrt{1+|\zeta'|^2}} \Big )' - g \zeta  & = \tilde \nu\cdot D (u_r,u_z)\tilde \nu  - p,\qquad r>1 ,\\
\displaystyle \gamma+\sigma \frac{\zeta'}{\sqrt{1+|\zeta'|^2}} & =0,\qquad r=1.
  \end{aligned} 
  \right.
\end{equation}
Here 
\begin{equation}\label{def.D.tildenu}
    D(u_r,u_z)=\begin{pmatrix}
    2\partial_ru_r& \partial_zu_r+\partial_ru_z\\
    \partial_zu_r+\partial_ru_z&2\partial_zu_z
\end{pmatrix},\quad \tilde \nu = (\frac{-\zeta'}{\sqrt{1+|\zeta'|^2}}, \frac{1}{\sqrt{1+|\zeta'|^2}})^\top. 
\end{equation}
We note that $D(u_r,u_z)$ is the symmetric deformation tensor of $(u_r,u_z)$ and $\tilde\nu$ is the outward unit normal vector on $\Sigma$. On the other hand, since the second equation of \eqref{steady} gives $\tau \cdot S(u,p)\nu =0$ for any tangential vector $\tau$, we have 
\begin{align}\label{fbc}
\partial_z u_\theta - \zeta' (\partial_r u_\theta -\frac1r u_\theta) =0,\quad \tilde \nu^\bot \cdot D(u_r,u_z)\tilde \nu =0,\quad u_z-\zeta' u_r=0,\qquad \textrm{on}\quad \Sigma.
\end{align}
Here $\tilde \nu^\bot = (\frac{1}{\sqrt{1+|\zeta'|^2}}, \frac{\zeta'}{\sqrt{1+|\zeta'|^2}})^\top$.
In particular, in the linear level, the components $(u_r,u_z,p)$ and $u_\theta$ are decoupled up to the boundary condition.

When the cylinder is rest (i.e., $a=0$) we have a trivial solution $(u,p,\zeta)=(0,0,\zeta_0)$ as follows.
\begin{prop}\label{prop.trivial} Assume that $a=0$ and \eqref{young} holds. Then, for any given constants $(g,\tilde \beta_1,\beta_2)$ with $g>0$, $\tilde \beta_1>1$, and $\beta_2>0$, there exists a trivial solution $(u,p,\zeta) = (0,0,\zeta_0)$, where $\zeta_0$ is the smooth solution to the Neumann problem  
\begin{equation}\label{eq.zeta_0}
  \left\{ 
  \begin{aligned}  
  \displaystyle ~\frac{\sigma}{r} \Big ( \frac{r \zeta_0^{'}}{\sqrt{1+|\zeta_0^{'}|^2}} \Big )' - g \zeta_0  &= 0,\qquad r>1 ,\\
\displaystyle \gamma+\sigma \frac{\zeta_0^{'}}{\sqrt{1+|\zeta_0^{'}|^2}} &=0,\qquad r=1,
  \end{aligned} 
  \right.
\end{equation}
and satisfies 
\begin{align}\label{bound.zeta_0}
\| r^3 \zeta_0\|_{W^{3,\infty}(\mathbb{R}_1)}\leq M_0<\infty, \quad \mathbb{R}_1=(1,\infty).
\end{align}
Here $M_0$ depends only on $g$, $\tilde \beta_1>1$, $\beta_2>0$, and $\frac{|\gamma|}{\sigma}<1$.
\end{prop}

The proof of Proposition \ref{prop.trivial} is more or less standard and given in Section \ref{sec.interface} for reader's convenience.
When the rotation speed $a$ is not zero, it is natural to introduce the two-dimensional circular flow 
\begin{align}\label{def.U_a}
U_a =\frac{\bar{a}}{r} {\bf e}_\theta, \quad P_a = -\frac{\bar{a}^2}{2r^2},\quad \bar{a} = \frac{\tilde a\tilde \beta_1}{1+\tilde \beta_1}= \frac{\beta_1 a}{2+\beta_1},
\end{align}
as a part of the fluid velocity, for $(U_a,P_a)$ satisfies the first and the third equations of \eqref{steady}. However, $U_a$ does not satisfy the free boundary condition \eqref{fbc}, and therefore, the interaction between the fluid motion and the free boundary occurs when the cylinder rotates, resulting in the nontrivial three dimensional flow for the case $a\ne 0$. Our goal is to construct the stationary solution around the two-dimensional rotating flow $(U_a,P_a)$. For this purpose we set 
\begin{align}
w=u_\theta - \frac{\bar{a}}{r},\qquad q= p - P_a,
\end{align}
and study the coupled system \eqref{eq.zeta}-\eqref{eq.u_ru_zw}-\eqref{eq.w}, where
\begin{equation}\label{eq.u_ru_zw}
  \left\{ 
  \begin{aligned}  
& ~  L_{r,z} \begin{pmatrix} u_r\\u_z\\ q\end{pmatrix}  = N_{r,z} [u_r,u_z,w]  + \begin{pmatrix} - \frac{2\bar{a} w}{r^2}\\ 0\end{pmatrix}, \quad  \partial_ru_r+\frac1ru_r+\partial_zu_z  =0 \qquad \textrm{in} \quad \Omega_\zeta\\
& ~ \tilde \nu^\bot \cdot D(u_r,u_z) \tilde \nu  =0,\quad u_z-\zeta' u_r=0 \qquad \textrm{on}\quad \Sigma_\zeta,\\
& ~ u_r=0,\quad \partial_r u_z=\beta_2u_z\qquad \textrm{on}\quad \Sigma_{s,\zeta},
   \end{aligned} 
  \right.
\end{equation}
\begin{equation}\label{eq.w}
 \left\{ 
  \begin{aligned}  
& ~L_\theta w  = N_{\theta} [u_r,u_z,w]  + \frac{\bar{a}u_r}{r^2} \qquad \textrm{in} \quad \Omega_\zeta\\
& ~ \partial_z w - \zeta' (\partial_r w-\frac1r w)  = -\frac{2\bar{a} \zeta'}{r^2}  \qquad \textrm{on}\quad \Sigma_\zeta,\\
& ~ \partial_r w=\tilde \beta_1 w\qquad \textrm{on}\quad \Sigma_{s,\zeta}.
   \end{aligned} 
  \right.
\end{equation}
Here the linear operators $L_{r,z}$ and $L_\theta$ are defined as 
\begin{align}\label{def.L_{r,z,theta}}
\displaystyle L_{r,z} = \begin{pmatrix} \displaystyle \partial_r^2+\partial_z^2+\frac1r\partial_r-\frac{1}{r^2} & 0 & ~ -\partial_r \\ 0 &  \displaystyle \partial_r^2+\partial_z^2+\frac1r\partial_r &~ -\partial_z\end{pmatrix},\qquad L_\theta =  \partial_r^2+\partial_z^2+\frac1r\partial_r-\frac{1}{r^2},
\end{align}
and the nonlinear terms $N_{r,z}[u_r,u_z,w]$ and $N_\theta[u_r,u_z,w]$ are defined as
\begin{align}
N_{r,z}[u_r,u_z,w] = \begin{pmatrix} \displaystyle u_r\partial_ru_r+u_z\partial_zu_r-\frac{w^2}{r}\\ u_r\partial_r u_z + u_z\partial_z u_z \end{pmatrix},\qquad N_\theta [u_r,u_z,w] = u_r\partial_rw+u_z\partial_zw-\frac{u_r w}{r}.
\end{align}

The interface function $\zeta_0$ in Proposition \ref{prop.trivial} is smooth and decays exponentially as $r\rightarrow \infty$. The interface $\zeta$ for the case $0<|\bar{a}|\ll 1$ is seeked around $\zeta_0$. To state the result we introduce the class of interface functions as folllows: Let $1<p<\infty$, $0<\delta<1$, $0<\epsilon<\frac14$. Fix a smooth cut-off function  $\tau_0$ such that 
\begin{align}\label{def.tau_0}
\tau_0 (r) = 1~\textrm{on}~r\geq \frac74,\quad \tau_0 (r)=0~\textrm{on}~r\leq \frac32,\quad \|\tau_0^{(j)}\|_{L^\infty(\mathbb{R})} \leq C,\quad j=0,1,2.
\end{align}
Then we set 
\begin{align}\label{def.Z_delta^p}
\begin{split}
& \mathcal{Z}_{\delta}^p (\epsilon)  \\
& = \Big \{\zeta\in W^{1,\infty}(\mathbb{R}_1) \cap W^{3-1/p,p}_{loc}(\mathbb{R}_1)~|~(r-1)^\delta \zeta''\in W^{1-1/p,p} ((1,2)),~\tau_0 r^2\zeta''\in W^{1-1/p,p}_{uloc} (\mathbb{R}_1),~\zeta'(1) =\zeta_0'(1),\\
& \quad \| \zeta -\zeta_0\|_{\mathcal{Z}_{\delta}^p}  := \| r^2(\zeta-\zeta_0) \|_{W^{1,\infty}(\mathbb{R}_1)} + \| (r-1)^\delta (\zeta''-\zeta_0'')\|_{W^{1-1/p,p}((1,2))} + \|\tau_0 r^2 (\zeta''-\zeta_0'')\|_{W_{uloc}^{1-\frac1p,p}(\mathbb{R}_1)}\leq \epsilon \Big \}. 
\end{split}
\end{align}
Here we set 
\begin{align*}
\|\zeta\|_{W^{1-1/p,p}(I)} &= \inf \{ \| g\|_{W^{1-1/p,p}(\mathbb{R})}~|~\zeta = g~a.e.~I\}\quad \textrm{for an interval}~I\subset \mathbb{R},\\
\|\zeta\|_{W^{1-1/p,p}_{uloc} (\mathbb{R}_1)} &= \sup_{j=1,2,\cdots,} \| \zeta\|_{W^{1-1/p,p}((j,j+1))}.
\end{align*}   
Note that $\|(r-1)^\delta (\zeta''-\zeta_0'')\|_{L^\infty ((1,2))} \leq C \| (r-1)^\delta (\zeta''-\zeta_0'')\|_{W^{1-1/p,p}((1,2))}$ for $p>2$. Next we introduce the weighted $L^2$ spaces as follows. Let $\zeta\in W^{1,\infty}(\mathbb{R}_1)$ and $t\in \mathbb{R}$. Then
\begin{align}
    L^2_{t}(\Omega_\zeta)=\overline{C_c^{\infty}(\overline{\Omega_\zeta})}^{\|\cdot\|_{L^2_{t}(\Omega_\zeta)}},\qquad 
    \dot{H}^1_{t}(\Omega_\zeta)=\overline{C_c^{\infty}(\overline{\Omega_\zeta})}^{\|\cdot\|_{\dot{H}^1_{t}(\Omega_\zeta)}},\qquad
    H^1_{t}(\Omega_\zeta)=\overline{C_c^{\infty}(\overline{\Omega_\zeta})}^{\|\cdot\|_{H^1_{t}(\Omega_\zeta)}},
\end{align}
where
\begin{align*}
    \|w\|_{L^2_{t}(\Omega_\zeta)} & =\Big(\int_{\Omega_\zeta}|w|^2r^{2t}drdz\Big)^{\frac{1}{2}},\\
    \|w\|_{\dot{H}^1_{t}(\Omega_\zeta)} & =\sum_{|\alpha|=1}\Big(\int_{\Omega_\zeta}|D^{\alpha}w|^2r^{2t}drdz\Big)^{\frac{1}{2}},\\
    \|w\|_{H^1_{t}(\Omega_\zeta)} & =\sum_{|\alpha|\leq 1}\|D^\alpha w\|_{L^2_{t-1+|\alpha|}(\Omega_\zeta)}.
\end{align*}
Here $D^{\alpha}u=\partial_r^{\alpha_1}\partial_z^{\alpha_2}$ for $\alpha=(\alpha_1,\alpha_2)$.
Let us also introduce the Hilber space $Y_\zeta$ as follows.
\begin{align}\label{def.Y}
\begin{split}
Y_\zeta & =\{\widetilde \varphi =(\varphi_r,\varphi_z) \in \dot{H}^1_{1/2}(\Omega_\zeta)^2~|~\varphi_r\in L^2_{-1/2}(\Omega_\zeta),~\varphi_z|_{r=1}\in L^2(\Sigma_{s,\zeta}), ~\widetilde \nabla \cdot (r\widetilde \varphi)=0~{\rm in}~\Omega_\zeta,~ \widetilde \varphi \cdot \widetilde n=0~{\rm on}~\partial\Omega_\zeta\},\\
& \| \widetilde \varphi \|_{Y_\zeta} = \Big ( \| \widetilde \nabla \widetilde \varphi \|_{L^2_{1/2}(\Omega_\zeta)}^2 + \| \varphi_r\|_{L^2_{-1/2}(\Omega_\zeta)}^2 + \beta_2\| \varphi_z|_{r=1}\|_{L^2(\Sigma_{s,\zeta})}^2\Big )^\frac12,
\end{split}
\end{align}
Here $\widetilde \nabla = (\partial_r, \partial_z)^\top$ and $\widetilde n$ is the unit outward normal vector to $\partial\Omega_\zeta$. The main result of this paper is stated as follows.
\begin{thm}\label{mainthm1.1} For given constants $(\gamma,\sigma,g,\tilde \beta_1,\beta_2)$ satisfying \eqref{young}, $g>0$, $\tilde \beta_1>1$, and $\beta_2>0$, there exist $\delta_0\in (0,1)$, $p_0>2$, $\epsilon_0>0$, $C_0>0$, $R_0\geq 2$, and $C>0$ such that the following statements hold for $0<|\bar{a}|\leq \epsilon_0$. There exists a solution $(w,\widetilde u,q,\zeta)\in H^1_{1/2}(\Omega_\zeta) \times Y_\zeta\times  L^2_{loc}(\overline{\Omega_\zeta}) \times \mathcal{Z}^{p_0}_{\delta_0} (C_0|\bar{a}|^2)$ to the system \eqref{eq.zeta}-\eqref{eq.u_ru_zw}-\eqref{eq.w} such that, for $r\geq R_0$ and $z\in (-\infty, \zeta(r))$,
\begin{align}
\begin{split}
& r |\widetilde u(r,z)| + r^2 \big (|\widetilde \nabla \widetilde u (r,z)| + |q(r,z)| + |\zeta (r)-\zeta_0(r)| \big ) \leq  C|\bar{a}|^2, \qquad r|w(r,z)| + r^2 |\widetilde \nabla w(r,z)| \leq C|\bar{a}|.
\end{split}
\end{align}
\end{thm}

\begin{rem}\label{rem.for main thm} {\rm (1) The solution constructed in Theorem \ref{mainthm1.1} is strong in the sense that the velocity $(w,\widetilde u)$ has local $W^{2,p_0}$ regularity and the pressure $q$ has local $W^{1,p_0}$ regularity, away from the contact line. 

\noindent (2) Our result holds for any cylinder radius $r_0>0$; in this general case we have
    \[
\beta_1>0,\quad\widetilde{\beta}_1=r_0^{-1}+\beta_1>r_0^{-1},\quad\bar a=\frac{a\beta_1 r_0^2}{2+r_0\beta_1}.
\]
In particular, the smallness condition $\epsilon_0$ for the rotation speed $a$ also depends on $r_0$.}
\end{rem}

Theorem \ref{mainthm1.1} reveals the mathematical mechanism how the rotation of the infinite cylinder immersed in a fluid with infinite depth produces the nontrivial equibrium state of the fluid flow and the interface, together with their quantitative estimates. That is, the rotation of the infinite cylinder creates the two-dimensional rotating flow decaying in the scale critical order $O(|a| |(x,y)|^{-1})$ and the interface decays like $O(|a|^2 |(x,y)|^{-2})$ as $|(x,y)|\rightarrow \infty$. There are a few literature related to our result especially on the stationary axisymmetric Navier-Stokes equations with contact line. D. H. Sattinger \cite{Sattinger1976} discussed a rod inserted into a Newtonian fluid in a bounded vessel and determined the stationary Navier-Stokes flow and free surface induced by the rod's rotation. In \cite{Sattinger1976} gravity and surface tension are taken into account, and no-slip boundary conditions are imposed on the rod and the vessel walls, while the contact angle is impoed as $\pi/2$. We also refer to the work by B. J. Jin \cite{jin2005}, which also proved the existence of solutions to the three dimensional stationary Navier-Stokes equations with $\pi/2$ contact angle. I. Sh. Mogilevskiy \cite{Mogilevskiy1994} extended the result of \cite{Sattinger1976} to the case of general contact angle between $0$ and $\pi$, and the stationary problem for the contact agnle $\pi$ was treated by V. A. Solonnikov \cite{solonnikov1995}. On the other hand, V. A. Solonnikov \cite{Solonnikov1998} studied the case when a rod partially immersed in an unbounded body of liquid is rotated at a small angular velocity. In \cite{Solonnikov1998} the general contact angle is handled and no-slip boundary condition is imposed on the rod. The work of \cite{Solonnikov1998} is related to ours since the fluid domain is unbounded, while the key difference is that the rod in a fluid has finite length in \cite{Solonnikov1998} but our cylinder is infinte. This leads to a significant difference both in the structures of the flow and the interface. Indeed,  the velocity decays like $O(|(x,y,z)|^{-2})$ and the interface decays like $O(|(x,y)|^{-3})$ in the setting of \cite{Solonnikov1998} due to the finiteness of the cylinder, while in our case the two-dimensional scale critical flow $\frac{\bar{a}}{r}{\bf e}_\theta$ naturally arises due to the rotation of the cylinder with infinite length, resulting in the decay of the interface of the order $O(|(x,y)|^{-2})$ as stated in Theorem \ref{mainthm1.1}. As far as the authors know, our result is the first one which handles the scale critical stationary flow for the free boundary problem with contact line and reveals the decay property of the flow and the interface. 
As another related work to ours, J. Yang \cite{yang2022} proved the solvability of the stationary problem to determine the upper free surface of a Newtonian fluid between two coaxial infinite cylinders rotating at different constant angular velocities, which verifies the convergence of the formal perturbation series derived by D. D. Joseph and R. L. Fosdick \cite{joseph1973}. The diffeerence from our problem is that the fluid domain in the horizontal direction is $0<c_1\leq r\leq c_2<\infty$ in \cite{yang2022} and hence finite in $r$.

The stability of the stationary solution constructed in Theorem \ref{mainthm1.1} is still open and a challenging problem. Related to the time-dependent problem in the presence of contact point or line, in the case of bounded vessel, the stability of the equilibrium state for the Navier-Stokes equations in two dimensions with contact point was established by B. Schweizer \cite{schweizer2001} when the contact angle is $\pi/2$, and similar result for $3$D channels with contact angle $\pi/2$ was obtained by S. Bodea \cite{bodea2006}. For the local in time well-posedness results in the case of contact angle $\pi/2$, the reader is also referred to M. Wilke \cite{wilke2020} and K. Watanable \cite{watanabe2022}. As another related work, M. Bravin, M. V. Gnann, H. Kn{\"u}pfer, N. Masmoudi, F. B. Roodenburg, and J. Sauer \cite{bravin2026'} recently proved the well-posedness of the two-dimensional Stokes problem in a wedget-type domain with a moving contact point and fixed contact angle. If the contact angle is assumed to be dynamical, the problem becomes significantly complicate. In the case of bounded vessel, the stability of the equilibrium state in the case of  dynamical contact angle was achieved for the Stokes flow by Y. Guo and I. Tice \cite{guotice2018}. See also Y. Zheng and I. Tice \cite{zheng2017} for local well-posedness result and I. Tice and L. Wu \cite{tice2021} for the droplet case related to the problem. The breakthrough for the case of the Navier-Stokes flow with dynamical contact angle was established by Y. Guo and I. Tice \cite{guo2023stability} and Y. Guo, I. Tice, L. Wu, X. Yang, and Y. Zheng \cite{guoetal2026}.

The proof of Theorem \ref{mainthm1.1} is rather complicated due to the presence of the contact line, free boundary, and anisotropic (i.e., two-dimensional type) scale critical decay of the flow. The key step is the analysis of the linearized problem in the cylindrical coordinate. The unique existence of weak solutions in the natural energy space for the linearized problem follows from the standard Lax-Milgram theorem, while the detailed regularity and decay estimates for the weak solutions, which are needed to close the nonlinear iteration, require hard analysis with long computations. Our approach to handle the estimates near the contact line is based on the local regularity theory by V. A. Kozlov, V. G. Maz'ya, and J. Rossmann \cite{kozlov1997elliptic} and V. G. Maz'ya and J. Rossmann \cite{maz_i_a2010elliptic}. In particular, the weighted $W^{2,p}$ type estimates are obtained by this theory; see Proposition \ref{nearcontactangle}. We also refer to the recent work by M. Bravin, M. V. Gnann, H. Kn{\"u}pfer, N. Masmoudi, F. B. Roodenburg, and J. Sauer \cite{bravin2026}, which studies the stationary Stokes equations on an infinite two-dimensional wedge with the Navier-slip boundary conditions. 
The decay estimates of the weak solutions, in a far fluid region away from the contact line, are even highly nontrivial to obtain, due to the unbounded boundaries both in the horizontal direction by the interface $z=\zeta(r)$ and the vertical direction by the solid cylinder $r=1$. To overcome this difficulty we introduce a new iteration scheme to establish the decay estimate for the linearized problem, called the right half - lower half iteration; see Subsubsection \ref{subsubsec.right-lower}. The idea is to handle the two unbounded boundaries in a separate manner. First we neglect the boundary condition at $z=\zeta(r)$ and consider the problem suitably formulated in the right half-space $\mathbb{R}^2_1 =\{(r,z)~|~r>1,~z\in \mathbb{R}\}$. The solution to this right half-space problem satisfies the boundary condition on $r=1$, while it does not satisfy the boundary condition on the interface $z=\zeta(r)$.
To recover the boundary condition on $z=\zeta(r)$ we then consider the lower half-space problem formulated in $\{(r,z)~|~r\in \mathbb{R},~z<\zeta(r)\}$, where $\zeta$ is extended to $\mathbb{R}$. 
This process is possible for the analysis in a far region away from the boundary, for the interface $\zeta$ may be regarded as $0$ around $r=1$ when one focues on the analysis in the fluid domain of $r\gg 1$. The solution of the lower half-space problem creates the new error on the boundary condition on $r=1$, which is then corrected by solving the problem in the right-half space $\mathbb{R}^2_1$ as the second iteration. Then we have a new error on the boundary $z=\eta(r)$ and we correct it by solving the problem in the lower half-space. Repeating this process, we obtain the series of the form 
\begin{align*}
(\bar{w},\bar{u},\bar{q}) = \sum_{j=1}^\infty (\bar{w}^{(j)}_+, \bar{u}_+^{(j)}, \bar{q}^{(j)}_+) + \sum_{j=1}^\infty (\bar{w}_-^{(j)}, \bar{u}^{(j)}_-, \bar{q}^{(j)}_-),
\end{align*} 
where $(\bar{w}^{(j)}_+, \bar{u}_+^{(j)}, \bar{q}^{(j)}_+)$ and $(\bar{w}_-^{(j)}, \bar{u}^{(j)}_-, \bar{q}^{(j)}_-)$ are the $j$th step corrections by solving the right half-space problem and the lower half-space problem, respectively. The series is shown to converge in a suitable topology at least when the interface $\zeta$ decays like $O(r^{-2})$ including its derivatives. This right half - lower half iteration enables us to obtain the detailed decay estimates of the original weak solutions, for one can use the Fourier analysis and the approximate solution formula in each problem; for the right half-space problem we can use the partial Fourier transform for the vetivcal variable $z$, while for the lower half-space problem the partial Fourier transform in the horizontal variables plays a central role. Since we need to analyze in a scale critical framework with anisotropic decay structure, to derive the decay estimates in details for the linearized problem is crucial in closing the nonlinear iteration. In fact, the above decomposition of the solution to the linearized problem in a far field is essential even in the nonlinear iteration, for this decomposition itself is used in proving the convergence for the nonlinear iteration. The argument of this whole process is the core novelty of this paper.

\

This paper is organized as follows. In Section \ref{sec.given_zeta} we start from some basic inequalities and the show the unique existence of the weak solutions to the linearized problem in the natural energy space when the interface $\zeta$ is given. The detailed estimates of the weak solutions are studied in the preceeding subections. In Subsection \ref{subsec.linear.contact} we state the regularity estimates near the contact line in the weighted $W^{2,p}$ space, whose detailed proof is postpone to the appendix. In Subsection \ref{subsec.linear.far} we establish the decay estimates of the weak soluitons, which is the hardest part of our proof. In particular, Subsubsection \ref{subsubsec.right-lower} is devited to the analysis of the right half - lower half iteration, which is the highlight of this paper. 
Section \ref{sec.interface} is devoted to the construction of the interfact function for given force. Then the nonlinear iteration is proved in Section \ref{sec.diff}, which completes the proof of Theorem \ref{mainthm1.1}. Some lemmas requires long computations and we collect them in the appendix.

\section{Linear analysis of weak solutions for given $\zeta$}\label{sec.given_zeta}

In this section we study the linearized problem for \eqref{eq.u_ru_zw} and \eqref{eq.w} when the interface $\zeta$ is given. To this end let us introduce the following weighted spaces. 
For any domain $\mathcal{D}\subset \{(r,z)~|~r>1,~z\in\mathbb{R}\}$, we set
\begin{align}
    L^2_{\delta}(\mathcal{D})=\overline{C_c^{\infty}(\overline{\mathcal{D}})}^{\|\cdot\|_{L^2_{\delta}(\mathcal{D})}},\qquad 
    \dot{H}^1_{\delta}(\mathcal{D})=\overline{C_c^{\infty}(\overline{\mathcal{D}})}^{\|\cdot\|_{\dot{H}^1_{\delta}(\mathcal{D})}},\qquad
    H^s_{\delta}(\mathcal{D})=\overline{C_c^{\infty}(\overline{\mathcal{D}})}^{\|\cdot\|_{H^s_{\delta}(\mathcal{D})}}. 
\end{align}
Here $\|w\|_{L^2_{\delta}(\mathcal{D})}$, $\|w\|_{\dot{H}^1_{\delta}(\mathcal{D})}$, and $\|w\|_{H^s_{\delta}(\mathcal{D})}$ denote their norms, that is,
\begin{align*}
    \|w\|_{L^2_{\delta}(\mathcal{D})} & =\Big(\int_{\mathcal{D}}|w|^2r^{2\delta}drdz\Big)^{\frac{1}{2}},\\
    \|w\|_{\dot{H}^1_{\delta}(\mathcal{D})} & =\sum_{|\alpha|=1}\Big(\int_{\mathcal{D}}|D^{\alpha}w|^2r^{2\delta}drdz\Big)^{\frac{1}{2}},\quad\alpha\in\mathbb{N}^2,\\
    \|w\|_{H^s_{\delta}(\mathcal{D})} & =\sum_{|\alpha|\leq s}\|D^\alpha w\|_{L^2_{\delta-s+|\alpha|}(\mathcal{D})},\quad\alpha\in\mathbb{N}^2.
\end{align*}
Here $D^{\alpha}u=\partial_r^{\alpha_1}\partial_z^{\alpha_2}$ for $\alpha=(\alpha_1,\alpha_2)$.
The following embedding property will be frequently used. For a constant $c>0$ set 
\[
\mathbb{R}_c=\{r\in \mathbb{R}~|~r>c\}.
\]
\begin{lem}\label{lem.embedding} {\rm (1)} Let $\delta> \frac12$, $\zeta'\in W^{1,\infty} (\mathbb{R}_1)$, and $\Omega=\Omega_\zeta$. If $\varphi\in \dot{H}^1_{\delta} (\Omega)$, then $\varphi \in L^2_{\delta-1}(\Omega)$, $\varphi|_{r=1}\in L^2(-\infty,\zeta (1))$, and $r^{\delta-\frac12} \varphi (r,\zeta(r))\in L^2(\mathbb{R}_1)$, and the embedding inequality 
\begin{align}\label{est.lem.embedding}
\| \varphi \|_{L^2_{\delta-1} (\Omega)} + \|\varphi|_{r=1}\|_{L^2(-\infty, \zeta (1))} + \| r^{\delta-\frac12} \varphi (r,\zeta(r))\|_{L^2(\mathbb{R}_1)} \leq C (1+\|\zeta'\|_{L^\infty (\mathbb{R}_1)} ) \| \varphi \|_{\dot{H}^1_\delta (\Omega)}
\end{align} 
holds. Here $C>0$ is independent of $\zeta$. In particular, $\dot{H}^1_{\delta} (\Omega) = H^1_{\delta} (\Omega)$ with equivalent norms.

\noindent {\rm (2)} Let $\delta\in \mathbb{R}$, $\zeta\in W^{1,\infty} (\mathbb{R}_1)$, and $\Omega=\Omega_\zeta$. Any $\varphi\in H^1_{\delta} (\Omega)$ satisfies $\varphi|_{r=1}\in L^2(-\infty,\zeta (1))$ and $r^{\delta-\frac12} \varphi (r,\zeta(r))\in L^2(\mathbb{R}_1)$, and the trace inequality 
\begin{align}\label{est.lem.trace}
\|\varphi|_{r=1}\|_{L^2(-\infty,\zeta(1))} + \| r^{\delta-\frac12} \varphi (r,\zeta(r))\|_{L^2(\mathbb{R}_1)} \leq C (1+\|\zeta'\|_{L^\infty (\mathbb{R}_1)}) \| \varphi \|_{H^1_\delta (\Omega)}
\end{align} 
holds. Here $C>0$ is independent of $\zeta$.
\end{lem}
The proof of Lemma \ref{lem.embedding} is based on the density argument and the integration by parts, and it will be postponed to the appendix.
The first step to solve the linearized problem is based on the standard Lax-Milgram theorem in the energy space, which provides the basic global bound for the $\dot{H}^1$ norm. 

Let us start from the linearized problem for \eqref{eq.w}, i.e., we consider the equation
\begin{equation}\label{eq.w.linear}
  \left\{ 
  \begin{aligned}  
    L_\theta w & =f_\theta \quad\textrm{in} \quad \Omega,\\
    \partial_zw - \zeta'(\partial_rw-\frac{w}{r}) & = -\frac{2\bar{a}\zeta'}{r^2} \quad \textrm{on} \quad \Sigma,\\
        \partial_rw & =\tilde \beta_1w\quad \textrm{on} \quad \Sigma_s.
  \end{aligned} 
  \right.
\end{equation}
Here we have written $\Omega$ for $\Omega_\zeta$ to simplify the notation. 
We recall that $L_\theta = \partial_r^2+\partial_z^2+\frac1r\partial_r - \frac{1}{r^2}$ and let us write 
\begin{align*}
\widetilde{\Delta} =\partial_r^2 +\partial_z^2 ,\qquad \widetilde{\nabla}=(\partial_r,\partial_z)^\top.
\end{align*}
For given $f\in L^2_{3/2} (\Omega)$ we call $w\in H^1_{1/2}(\Omega)$ a weak solution of \eqref{eq.w.linear} if the identity 
\begin{align}
B_\theta [w,\varphi] = -\int_{\Sigma}\frac{2\bar{a}\zeta'}{r\sqrt{1+|\zeta'|^2}}\varphi \, dS-\int_{\Omega}f_\theta \varphi\, rdrdz
\end{align}
holds for any $\varphi\in H^1_{1/2}(\Omega)$, where 
\begin{align}
B_\theta[w,\varphi] =\int_{\Omega}\widetilde{\nabla} w\cdot\widetilde{\nabla}\varphi \, rdrdz +\int_{\Omega} \frac{w\varphi}{r^2} \, r drdz+\int_{\Sigma}w\varphi \frac{\zeta'}{\sqrt{1+|\zeta'|^2}} \, dS +  \widetilde \beta_1 \int_{\Sigma_s} w\varphi \, dz.
\end{align}

\begin{prop}\label{prop.w.linear} Let $\widetilde \beta_1>1$, $f_\theta \in L^2_{3/2}(\Omega)$, and $\zeta\in W^{1,\infty}(\mathbb{R}_1)$. Then there exists a unique weak solution $w\in H^1_{1/2}(\Omega)$ of \eqref{eq.w.linear}. Moreover, we have
\begin{equation}
    \|w\|_{H^1_{1/2}(\Omega)} \leq C (1+\|\zeta'\|_{L^{\infty}(\mathbb{R}_1)})^2(\|f_\theta \|_{L^2_{3/2}(\Omega)}+|\bar{a}| \|\zeta'\|_{L^{\infty}(\mathbb{R}_1)}).\label{wH11/2}
\end{equation}
Here $C>0$ is independent of $\zeta$. 
\end{prop}

\begin{proof} We first consider the equation for $h=r^{-1}w$, rather than $w$ itself, which should obey the following equations:
    \begin{equation}\label{eq.h}
 \left\{ 
  \begin{aligned}  
    &  ~ \displaystyle  \widetilde{\Delta}h+\frac{3}{r}\partial_rh=\frac{f_\theta}{r}\quad \textrm{in} \quad \Omega,\\
     & ~  \displaystyle \partial_z h - \zeta'\partial_rh =-\frac{2\bar{a}}{r^3}\zeta',\quad \textrm{on} \quad \Sigma\\
     & ~ \displaystyle  \partial_r h=(\widetilde\beta_1-1)h\quad \textrm{on} \quad \Sigma_s.
    \end{aligned} 
  \right.
\end{equation}
For any $\phi\in H_{3/2}^{1}(\Omega)$, formally we derive, by recalling $\widetilde{\nu}=\frac{(-\zeta',1)^\top}{\sqrt{1+|\zeta'|^2}}$, that 
\begin{align*}
   \int_{\Omega}r^3\phi \widetilde{\Delta} h\, drdz+\int_{\Omega}3r^2\phi\partial_rh \, drdz&=\int_{\Sigma_s} \phi \partial_r h\, dz+\int_{\Sigma}r^3\phi\partial_{\widetilde{\nu}}h\, dS -\int_{\Omega} r^3\widetilde{\nabla} \phi\cdot\widetilde{\nabla} h \, drdz\\
    &=-(\widetilde \beta_1-1) \int_{\Sigma_s} \phi h\, dz-\int_{\Sigma}\frac{2\bar{a}\zeta'\phi}{\sqrt{1+|\zeta'|^2}} \, dS-\int_{\Omega}r^3\widetilde{\nabla} \phi\cdot\widetilde{\nabla} h \, drdz.
\end{align*}
Hence, let us introduce the bilinear form $\widetilde B_\theta$ defined as
\begin{align}\label{proof.prop.w.linear.1} 
\widetilde B_{\theta}[h,\phi]=(\widetilde \beta_1-1)\int_{\Sigma_s} h \phi \, dz+\int_{\Omega}\widetilde{\nabla} h \cdot \widetilde{\nabla} \phi \, r^3 drdz.
\end{align}
Then Lemma \ref{lem.embedding} implies the coercive bound 
\begin{align*}
\widetilde B_\theta [h,h]\geq (\widetilde \beta_1-1) \| h\|_{L^2(-\infty,\zeta (1))}^2 + \frac{1}{C(1+\|\zeta'\|_{L^\infty (\mathbb{R}_1)})^2}\| h\|_{H^1_{3/2}(\Omega)}^2.
\end{align*}
We also observe from Lemma \ref{lem.embedding} that
\begin{align*}
\Big | \int_{\Omega}f_\theta \phi \, r^2 drdz \Big |&\leq \|f_\theta\|_{L^2_{3/2}(\Omega)}\|\phi\|_{L^2_{1/2}(\Omega)} \leq (1+\|\zeta'\|_{L^{\infty}(\mathbb{R}_1)})\|f_\theta\|_{L^2_{3/2}(\Omega)}\|\phi\|_{\dot{H}^2_{3/2}(\Omega)},
\end{align*}
and 
\begin{align*}
\Big | \int_{\Sigma}\frac{2\bar{a}\zeta'\phi}{\sqrt{1+|\zeta'|^2}} \, dS \Big | & \leq 2|\bar{a}| \|\frac{\zeta'}{r}\|_{L^2(\mathbb{R}_1)}\|r\phi (r,\zeta(r))\|_{L^2(\mathbb{R}_1)}^2 \\
& \lesssim (1+\|\zeta'\|_{L^\infty (\mathbb{R}_1)}) |\bar{a}| \|\zeta'\|_{L^\infty(\mathbb{R}_1)} \|\phi\|_{\dot{H}^2_{3/2}(\Omega)}.
\end{align*}
Hence, according to the Lax-Milgram theorem in the Hilbert space $H^1_{3/2}(\Omega)$, there exists a unique $h\in H_{3/2}^{1}(\Omega)$ such that
\begin{equation}\label{proof.prop.w.linear.2} 
    \widetilde B_\theta [h,\phi]=-\int_{\Omega}f_\theta\phi \, r^2 drdz-\int_{\Sigma}\frac{2\bar{a}\zeta'\phi}{\sqrt{1+|\zeta'|^2}} \, dS
\end{equation}
holds for any $\phi\in H_{3/2}^{1}(\Omega)$.
Then $w=rh$ satisfies $w\in H_{1/2}^{1}(\Omega)$ and 
\begin{equation}\label{proof.prop.w.linear.3} 
    \|w\|_{H_{1/2}^1(\Omega)}\lesssim \|h\|_{H_{3/2}^1(\Omega)}\lesssim(1+\|\zeta'\|_{L^{\infty}(\mathbb{R}_1)})^2 ( \|f_\theta \|_{L^2_{3/2}(\Omega)} + |\bar{a}|\|\zeta'\|_{L^{\infty}(\mathbb{R}_1)}).
\end{equation}
It is straightforward to check that $w$ is a unique weak solution of \eqref{eq.w.linear}, for $h=\frac{w}{r}\in H^1_{3/2}(\Omega)$ is a weak solution of \eqref{eq.h} and the condition $\varphi\in H^1_{1/2}(\Omega)$ is equivalent with $\frac{\varphi}{r}\in H^1_{3/2}(\Omega)$.
The proof is complete.
\end{proof}

Next we construct the weak solution of the linearized porblem for the vector part $(u_r,u_z,q)$, whose equations are rephrased as follows:
\begin{equation}\label{eq.linear.u_ru_z}
  \left\{ 
  \begin{aligned}  
& ~  L_{r,z} \begin{pmatrix} u_r\\u_z\\ q\end{pmatrix}  = \begin{pmatrix} f_r\\f_z\end{pmatrix}, \quad  \partial_ru_r+\frac1ru_r+\partial_zu_z  =0 \qquad \textrm{in} \quad \Omega\\
& ~ \tilde \nu^\bot \cdot D(u_r,u_z) \tilde \nu  =0,\quad u_z-\zeta' u_r=0 \qquad \textrm{on}\quad \Sigma,\\
& ~ u_r=0,\quad \partial_r u_z=\beta_2u_z\qquad \textrm{on}\quad \Sigma_s,
   \end{aligned} 
  \right.
\end{equation}
Here $L_{r,z}$ is defined as \eqref{def.L_{r,z,theta}}, $\widetilde{\nu}=\frac{(-\zeta',1)^\top}{\sqrt{1+|\zeta'|^2}}$, and $\beta_2$ is a positive constant. Analogously to the approach in Proposition \ref{prop.w.linear}, we can prove the unique existence of the weak solution of \eqref{eq.linear.u_ru_z} by the Lax-Milgram theorem. Let us write 
\begin{align*}
\widetilde u = (u_r,u_z)^\top, \quad  \widetilde \Delta = \partial_r^2 +\partial_z^2,\quad \widetilde \nabla = (\partial_r,\partial_z)^\top.
\end{align*}
Then we observe that 
\begin{align*}
L_{r,z} \begin{pmatrix} u_r\\ u_z\\ q\end{pmatrix} = \widetilde \Delta \widetilde u + \frac1r \partial_r \widetilde u - \begin{pmatrix} \displaystyle \frac{u_r}{r^2}\\ \displaystyle 0\end{pmatrix} - \widetilde \nabla q =\widetilde \nabla \cdot D(\widetilde u)  - \widetilde \nabla \widetilde \nabla \cdot \widetilde u   + \frac1r \partial_r \widetilde u - \begin{pmatrix} \displaystyle \frac{u_r}{r^2}\\ \displaystyle 0\end{pmatrix} - \widetilde \nabla q.
\end{align*}
Hence we formally obtain 
\begin{align*}
\int_\Omega (L_{r,z}  \begin{pmatrix} u_r\\ u_z\\ q\end{pmatrix})  \cdot \widetilde \varphi \, rdrdz & = \int_{\partial\Omega} \widetilde \varphi \cdot D(\widetilde u) \widetilde n\, r dS  - \frac12 \int_\Omega D(\widetilde u): D (r \widetilde \varphi) \,  dr dz  \\
& \quad +\int_\Omega (\frac1r \partial_r \widetilde u \cdot \widetilde \varphi   - \frac{u_r\varphi_r}{r^2} ) \, rdrdz \\
& \quad - \int_{\partial\Omega}  (\widetilde \nabla \cdot \widetilde u + q) \widetilde n \cdot \widetilde \varphi \, r dS + \int_\Omega (\widetilde \nabla \cdot \widetilde u + q) \widetilde \nabla \cdot (r \widetilde \varphi) \,  dr dz\\
& = \int_{\partial\Omega} \widetilde \varphi \cdot D(\widetilde u) \widetilde n \, r dS  - \frac12 \int_\Omega D(\widetilde u): D ( \widetilde \varphi) \,  r dr dz  - \int_\Omega \widetilde \nabla u_r \cdot \widetilde \varphi \, dr  dz\\
& \quad - \int_\Omega \frac{u_r\varphi_r}{r^2} \, rdrdz  - \int_{\partial\Omega}  (\widetilde \nabla \cdot \widetilde u + q) \widetilde n \cdot \widetilde \varphi \, r dS + \int_\Omega (\widetilde \nabla \cdot \widetilde u + q) \widetilde \nabla \cdot (r \widetilde \varphi) \,  dr dz
\end{align*}
for any $\widetilde \varphi =(\varphi_r,\varphi_z)^\top \in C_c^\infty (\overline{\Omega})^2$, where $\widetilde n$ is the outward unit normal vector on $\partial\Omega$. If $\widetilde \varphi \cdot \widetilde n=0$ on $\partial\Omega$ and $\widetilde \nabla \cdot (r\widetilde \varphi)=0$ in addition, then we have from $\widetilde \varphi \cdot D (\widetilde u)\widetilde n = (\widetilde \varphi \cdot \widetilde \nu^\bot )\widetilde \nu^\bot \cdot D(\widetilde u) \widetilde \nu=0$ on $\Sigma$ by the boundary condition,
\begin{align*}
\int_\Omega (L_{r,z}  \begin{pmatrix} u_r\\ u_z\\ q\end{pmatrix})  \cdot \widetilde \varphi \, rdrdz & =- \int_{\Sigma_s} \varphi_z (\partial_r u_z+\partial_z u_r)  dz -\frac12 \int_\Omega D(\widetilde u) : D(\widetilde \varphi) \, rdrdz- 2\int_\Omega \frac{u_r\varphi_r}{r^2}\, rdrdz\\
& = -\beta_2 \int_{\Sigma_s} \varphi_z u_z  \, dz -\frac12 \int_\Omega D(\widetilde u) : D(\widetilde \varphi) \, rdrdz- 2\int_\Omega \frac{u_r\varphi_r}{r^2}\, rdrdz.
\end{align*}
Here we have used $u_r=0$ and $\partial_r u_z=\beta_2 u_z$ on $\Sigma_s$. 
Hence, we introduce the bilinear form on the Hilber space $Y=Y_\zeta$
\begin{align}\label{def.B_rz}
B_{r,z}[\widetilde u,\widetilde \varphi] = \frac12 \int_\Omega D(\widetilde u): D(\widetilde \varphi) \, r drdz + 2\int_\Omega \frac{u_r\varphi_r}{r^2}\, rdrdz + \beta_2 \int_{\Sigma_s} u_z \varphi_z \, dz
\end{align}
for $\widetilde u,\widetilde \varphi\in Y$. For given $\widetilde f=(f_r,f_z)^\top \in Y'$ we call $\widetilde u\in Y$ a weak solution of  \eqref{eq.linear.u_ru_z} if the identity 
\begin{align}\label{def.weak.B_rz}
B_{r,z}[\widetilde u,\widetilde \varphi] = - \langle \widetilde f,\widetilde \varphi\rangle_{Y',Y}
\end{align}
holds for any $\widetilde \varphi \in Y$. Set  
\[
B_R=\{(r,z)\in \mathbb{R}^2~|~\sqrt{(r-1)^2+(z-\zeta(1))^2}<R\}.
\]
We also recall that $\mathbb{R}_c=\{r\in \mathbb{R}~|~r>c\}$ for $c>0$.
\begin{prop}\label{prop.u_ru_z.linear}  Let $\beta_2>0$, $\zeta\in W^{1,\infty}(\mathbb{R}_1)$, $(r-1)^\delta \zeta''\in L^\infty ((1,2))$ with some $\delta\in (0,1)$, and $r\zeta''\in L^2 (\mathbb{R}_2)$. Then, for any $\widetilde f = (f_r,f_z)^\top \in Y'$, there exists a unique weak solution $\widetilde u\in Y$ of \eqref{eq.linear.u_ru_z}, and it follows that
\begin{equation}\label{est.prop.u_ru_z.linear.1}
\| \widetilde u\|_Y \leq C(\delta,\zeta)   \| \widetilde f\|_{Y'}.
\end{equation}
Here $C(\delta,\zeta)$ depends only on  $\delta\in (0,1)$, $\|\zeta'\|_{L^\infty (\mathbb{R}_1)}$, $\|(r-1)^\delta \zeta''\|_{L^\infty ((1,2))}$, and $\|r\zeta''\|_{L^2(\mathbb{R}_2)}$. Moreover, if $\widetilde f\in L^s (\overline{\Omega})^2$ for some $s\in (1,2]$ and $\displaystyle \langle \widetilde f,\widetilde \varphi \rangle_{Y',Y} = \int_\Omega \widetilde f\cdot \widetilde \varphi \, r dr dz$ for any $\widetilde \varphi\in C_{c}^\infty (\Omega)^2$ with $\widetilde \nabla \cdot (r\widetilde \varphi)=0$ in addition, then there exists a unique (up to constant) $q\in L^2_{loc} (\overline{\Omega})$ such that 
\begin{align}\label{est.prop.u_ru_z.linear.2}
B_{r,z}[\widetilde u,\widetilde \varphi] + \int_\Omega \widetilde f \cdot \widetilde \varphi \, r dr dz - \int_{\Omega} q \widetilde \nabla \cdot (r \widetilde \varphi ) \, dr dz =0
\end{align}
holds for any $\widetilde \varphi\in C_c^\infty (\Omega)^2$, and for each $M>0$ and $R\geq 10(M+1)$, there exists $C_{M,R,s}>0$ depending only on $M$, $R$, and $s$, such that 
\begin{align}\label{est.prop.u_ru_z.linear.3}
\| q\|_{L^2(\Omega\cap B_R)} \leq C_{M,R,s} (\|\widetilde u\|_Y + \|\widetilde f\|_{L^s (\Omega)})
\end{align}
holds whenever $\|r\zeta\|_{W^{1,\infty}(\mathbb{R}_1)}+\|(r-1)^\delta \zeta''\|_{L^\infty((1,2))} + \| r\zeta''\|_{L^2(\mathbb{R}_2)}\leq M$.
\end{prop}

\begin{proof} It is clear that $|B_{r,z}[\widetilde u,\widetilde \varphi]|\leq \|\widetilde u\|_Y \|\widetilde \varphi\|_Y$ holds. Moreover, Korn's inequality, stated in Theorem \ref{thm.Korn}, implies the coercive bound 
\begin{align*}
\| \widetilde u\|_Y^2 \leq C (\delta,\zeta) B[\widetilde u,\widetilde u].
\end{align*}
Here $C(\delta,\zeta)>0$ depends only on $\delta\in (0,1)$, $\|\zeta'\|_{L^\infty (\mathbb{R}_1)}$, $\|(r-1)^\delta \zeta''\|_{L^\infty ((1,2))}$, and $\|r\zeta''\|_{L^2(\mathbb{R}_2)}$. Thus, the first statement of Proposition \ref{prop.u_ru_z.linear} follows from the Lax-Milgram theorem. As for the unique existence of the pressure field $q$, let us introduce the functional $Q_{r,z}$ as 
\begin{align}\label{proof.prop.u_ru_z.linear.1}
Q_{r,z}[\widetilde \phi] = B_{r,z}[\widetilde u, \frac{\widetilde \phi}{r}] + \int_{\Omega} \widetilde f \cdot \widetilde \phi\, dr dz, \qquad \widetilde \phi\in C_c^\infty (\Omega)^2.
\end{align}
We note here that the right-hand side of \eqref{def.B_rz} is well-defined whenever $\widetilde u,\widetilde \varphi \in \dot{H}^1_{1/2}(\Omega)^2$ such that $u_r,\varphi_r\in L^2_{-1/2}(\Omega)$ and $u_z|_{r=1},\varphi_z|_{r=1}\in L^2((-\infty,\zeta(1)))$, and therefore, $Q_{r,z}[\widetilde\phi]$ is well-defined.
Moreover, since $\widetilde f\in L^s (\overline{\Omega})$ for some $s\in (1,2]$, we have for all $R\geq 1$ and $\widetilde \phi\in H_0^1(\Omega)$ with ${\rm supp}\, \widetilde \phi \subset B_R=\{(r,z)~|~\sqrt{(r-1)^2+(z-\zeta(1))^2}<R\}$,
\begin{align*}
|Q_{r,z}[\widetilde \phi]|\leq C (\| \widetilde u\|_Y +  \| \widetilde f   \|_{L^s(\Omega \cap B_R)})  \| \widetilde \phi \|_{H_0^1(\Omega\cap B_R)}.
\end{align*} 
Here $C>0$ depends only on $s$. Hence, $Q_{r,z}\in H^{-1}(\Omega\cap B_R) := (H^1_0 (\Omega\cap B_R))'$. Moreover, if $\widetilde \phi\in C_{c,\sigma}^\infty (\Omega\cap B_R) := \{\widetilde \phi \in C_c^\infty (\Omega\cap B_R)^2~|~\widetilde \nabla \cdot \widetilde \phi=0\}$, then by setting $\widetilde \varphi = \frac{\widetilde \phi}{r}$, we have 
\begin{align*}
Q_{r,z}[\widetilde \phi] = B_{r,z}[\widetilde u, \widetilde \varphi] + \int_{\Omega} \widetilde f \cdot \widetilde \varphi \, rdr dz = 0,
\end{align*}
since $\widetilde \varphi \in Y$ holds in this case. Therefore, when $\Omega \cap B_R$ is a bounded Lipschitz domain, which is valid for $R\geq 10(M+1)$, there exist a unique (up to constant) $q_R\in L^2(\Omega\cap B_R)$ satisfying $Q_{r,z}[\widetilde \phi] = \int_{\Omega\cap B_R} q_R \cdot \widetilde \nabla \phi \, dr dz$ for any $\widetilde \phi \in C_c^\infty (\Omega\cap B_R)^2$ and $\| q_R\|_{L^2(\Omega\cap B_R)} \leq C_{\zeta,R} \|Q_{r,z}\|_{H^{-1}(\Omega\cap B_R)}$, where $C_{\zeta,R}$ depends only on $\|r\zeta\|_{W^{1,\infty} (\mathbb{R}_1)} + \| r\zeta''\|_{L^2(\mathbb{R}_1)}$, $R$, and the constact angle $\frac{|\gamma|}{\sigma}$. We note that, for each $M>0$ and $R\geq 10 (M+1)$, the constant $C_{\zeta,R}$ is taken uniformly for $\zeta\in \{ \zeta\in W^{1,\infty}(\mathbb{R}_1)~|~r\zeta''\in L^2(\mathbb{R}_1),~\|r\zeta\|_{W^{1,\infty} (\mathbb{R}_1)} + \| r\zeta''\|_{L^2(\mathbb{R}_1)}\leq M\}$. In virtue of the uniqueness, we can define $q\in L^2_{loc}(\overline{\Omega})$ as $q=q_R$ on $\Omega\cap B_R$ for each $R\geq 10 (M+1)$. 
The proof is complete.
\end{proof}

Propositions \ref{prop.w.linear} and \ref{prop.u_ru_z.linear} are the fundamental step for the unique existence of weak solutions to the linzerized problem. Although these solutions possess the global energy bound, detailed information on the higher regularity and the decay property at infinity, which is crucial in the nonlinear iteration, is lacking. They will be studied in the following subsections. For later use, let us observe the weak formulation which the cut-offed field $(\widetilde u \chi_O, q\chi_O)$ satisfies, where $\chi_O=\chi_O(r,z)\in C^\infty (\mathbb{R}^2)$ is a smooth cut-off function for a ball $O\subset \mathbb{R}^2$ such that $\chi_O=1$ on $O$ and $\chi_O (r,z)=0$ for $(r,z)\in \{(r,z)~|~{\rm dist}\, ((r,z), \overline{O})\geq \delta\}$ for some $\delta>0$. We assume that $0\leq \chi_O\leq 1$, $\|\widetilde \nabla^{(k)} \chi_O\|_{L^\infty(\mathbb{R}^2)}\leq C_\delta$ for $k=1,2,3$, and that ${\rm supp}\, \widetilde \nabla \chi_O$ is annulus, $\Omega\cap O\ne \emptyset$, and $\Omega_O:=({\rm supp}\, \widetilde \nabla \chi_O)^i \cap \Omega$ is a bounded Lipschitz domain. We denote by $\mathbb{B}_O$, more precisely $\mathbb{B}_{\Omega_O}$, the Bogovskii operator in $\Omega_O$, i.e., for any $1<p<\infty$, $\mathbb{B}_O: L^p_0(\Omega_O)\rightarrow W^{1,p}_0 (\Omega_O)^2$ is a bounded linear operator such that $\mathbb{B}_O[g]$ is a solution to the divergence equations $\widetilde \nabla \cdot \mathbb{B}_O[g] =g$ in $\Omega_O$, $\mathbb{B}_O[g]=0$ on $\partial\Omega_O$, for $g\in L^p_0 (\Omega_O):=\{g\in L^p(\Omega_O)~|~\int_{\Omega_O} g \, drdz =0\}$. By the zero extension $\mathbb{B}_O[g]$ is regarded as a function in $W^{1,p}_0(\Omega)^2$ with compact support.

\begin{prop}\label{prop.local.linear} Let $\chi_O$ be the cut-off defined as above. Under the assumption of Proposition \ref{prop.u_ru_z.linear}, including $\widetilde f\in L^s_{loc} (\overline\Omega)^2$ for some $s\in (1,2]$, we have for any $\lambda\geq 0$ and $\widetilde \phi=(\phi_r,\phi_z)^\top$ such that $r^{-1}\widetilde \phi \in Y$,
\begin{align}\label{est.prop.local.linear}
\lambda \int_\Omega \widetilde u \chi_O \cdot\widetilde \phi \, drdz + \frac12 \int_\Omega D(\widetilde u\chi_O): D(\widetilde \phi)\, dr dz + \beta_2\int_{\Sigma_s} u_z \chi_O  \phi_z \, dz = \widetilde{\mathcal{R}}_{f,\widetilde u,q,\lambda}[\widetilde \phi],
\end{align}
where
\begin{align*}
\begin{split}
\widetilde{\mathcal{R}}_{f,\widetilde u,q,\lambda }[\widetilde \phi] & = \int_\Omega (-\widetilde f \chi_O + q\widetilde \nabla \chi_O) \cdot  \widetilde \phi\, dr dz  + \lambda \int_\Omega \widetilde u \chi_O \cdot\widetilde \phi \, drdz \\
& \quad + \frac12 \int_\Omega \begin{pmatrix} 2u_r\partial_r \chi_O & u_r \partial_z \chi_O + u_z \partial_r \chi_O\\  u_r \partial_z \chi_O + u_z \partial_r \chi_O & 2u_z \partial_z \chi_O \end{pmatrix} : D(r^{-1}\widetilde \phi)\, r dr dz \\
& \quad -\frac12 \int_\Omega D(\widetilde u): \begin{pmatrix} 2\phi_r\partial_r \chi_O & \phi_r \partial_z \chi_O + \varphi_z \partial_r \chi_O\\  \phi_r \partial_z \chi_O + \varphi_z \partial_r \chi_O & 2\phi_z \partial_z \chi_O\end{pmatrix} \, dr dz\\
& \quad - \frac12 \int_\Omega D(\widetilde u \chi_O): \begin{pmatrix} -2r^{-1} \phi_r & -r^{-1} \phi_z\\ - r^{-1} \phi_z & 0\end{pmatrix} \, dr dz  -2\int_\Omega \frac{u_r\phi_r}{r^2} \chi_O\, dr dz.
\end{split}
\end{align*}
\end{prop}

\begin{proof} We first show that for any $\widetilde \varphi \in Y$,
\begin{align}\label{proof.prop.local.linear}
B_{r,z}\big [\widetilde u \chi_O, \widetilde \varphi\big ]  = \mathcal{R}_{f,\widetilde u,q}[\widetilde \varphi],
\end{align}
where
\begin{align*}
\begin{split}
\mathcal{R}_{f,\widetilde u,q}[\widetilde \varphi] & = \int_\Omega (-\widetilde f \chi_O + q\widetilde \nabla \chi_O) \cdot  \widetilde \varphi\, rdr dz \\
& \quad + \frac12 \int_\Omega \begin{pmatrix} 2u_r\partial_r \chi_O & u_r \partial_z \chi_O + u_z \partial_r \chi_O\\  u_r \partial_z \chi_O + u_z \partial_r \chi_O & 2u_z \partial_z \chi_O \end{pmatrix} : D(\widetilde \varphi)\, r dr dz \\
& \quad -\frac12 \int_\Omega D(\widetilde u): \begin{pmatrix} 2\varphi_r\partial_r \chi_O & \varphi_r \partial_z \chi_O + \varphi_z \partial_r \chi_O\\  \varphi_r \partial_z \chi_O + \varphi_z \partial_r \chi_O & 2\varphi_z \partial_z \chi_O\end{pmatrix} \, r dr dz. 
\end{split}
\end{align*}
Indeed, we have 
\begin{align*}
B_{r,z}[\widetilde u\chi_O, \widetilde \varphi]  & = B_{r,z}\big [\widetilde u, \frac1r \big ( r\widetilde \varphi \chi_O- \mathbb{B}_O[r \widetilde \varphi\cdot \widetilde \nabla \chi_O] \big ) \big ] \\
& \quad + \frac12 \int_\Omega \begin{pmatrix} 2u_r\partial_r \chi_O & u_r \partial_z \chi_O + u_z \partial_r \chi_O\\  u_r \partial_z \chi_O + u_z \partial_r \chi_O & 2u_z \partial_z \chi_O \end{pmatrix} : D(\widetilde \varphi)\, r dr dz \\
& \quad -\frac12 \int_\Omega D(\widetilde u): \begin{pmatrix} 2\varphi_r\partial_r \chi_O & \varphi_r \partial_z \chi_O + \varphi_z \partial_r \chi_O\\  \varphi_r \partial_z \chi_O + \varphi_z \partial_r \chi_O & 2\varphi_z \partial_z \chi_O\end{pmatrix} \, r dr dz  \\
& \quad + B_{r,z}\big [\widetilde u, (\frac1r \mathbb{B}_O[r\widetilde \varphi \cdot \widetilde \nabla \chi_O])\big ].
\end{align*}
We note that $\mathbb{B}_O[r\widetilde \varphi\cdot \widetilde \nabla \chi_O]=0$ on $\Sigma\cap \Sigma_s$. Since $ \frac1r \big ( r\widetilde \varphi \chi_O- \mathbb{B}_O[r \widetilde \varphi\cdot \widetilde \nabla \chi_O] \big ) \in Y$, we have 
\begin{align*}
B_{r,z}\big [\widetilde u, \frac1r \big ( r\widetilde \varphi \chi_O- \mathbb{B}_O[r \widetilde \varphi\cdot \widetilde \nabla \chi_O] \big ) \big ] = -\int_\Omega \widetilde f\cdot  \frac1r \big ( r\widetilde \varphi \chi_O- \mathbb{B}_O[r \widetilde \varphi\cdot \widetilde \nabla \chi_O] \big ) \, r dr dz.
\end{align*}
On the other hand, since \eqref{est.prop.u_ru_z.linear.2} is extended to any test function in $W^{1,2}_0 (\Omega \cap B_R)^2$ for any $R\geq 1$ by the density argument, by regarding as $\mathbb{B}_O[r \widetilde \varphi\cdot \widetilde \nabla \chi_O] \in W^{1,2}_0 (\Omega \cap B_R)^2$ for lareg enough $R\geq 1$, we have 
\begin{align*}
B_{r,z}\big [\widetilde u, \frac1r \mathbb{B}_O[r\widetilde \varphi \cdot \widetilde \nabla \chi_O]\big ]  & = -\int_\Omega \widetilde f\cdot  \frac1r \mathbb{B}_O[r\widetilde \varphi \cdot \widetilde \nabla \chi_O] \, rdr dz+ \int_\Omega q \widetilde \nabla \cdot  \mathbb{B}_O[r\widetilde \varphi \cdot \widetilde \nabla \chi_O]\, dr dz\\
& = -\int_\Omega \widetilde f\cdot  \frac1r \mathbb{B}_O[r\widetilde \varphi \cdot \widetilde \nabla \chi_O] \, rdr dz+ \int_\Omega q \widetilde \varphi \cdot \widetilde \nabla \chi_O\, rdr dz.
\end{align*}
Collecting these, we obtain
\begin{align*}
B_{r,z}[\widetilde u \chi_O, \widetilde \varphi]  & = \int_\Omega (-\widetilde f \chi_O + q\widetilde \nabla \chi_O) \cdot  \widetilde \varphi\, rdr dz \\
& \quad + \frac12 \int_\Omega \begin{pmatrix} 2u_r\partial_r \chi_O & u_r \partial_z \chi_O + u_z \partial_r \chi_O\\  u_r \partial_z \chi_O + u_z \partial_r \chi_O & 2u_z \partial_z \chi_O \end{pmatrix} : D(\widetilde \varphi)\, r dr dz \\
& \quad -\frac12 \int_\Omega D(\widetilde u): \begin{pmatrix} 2\varphi_r\partial_r \chi_O & \varphi_r \partial_z \chi_O + \varphi_z \partial_r \chi_O\\  \varphi_r \partial_z \chi_O + \varphi_z \partial_r \chi_O & 2\varphi_z \partial_z \chi_O\end{pmatrix} \, r dr dz. 
\end{align*}
Hence, \eqref{proof.prop.local.linear} follows. 
Next we take any $\widetilde \phi \in \widetilde Y$, which satisfies $r^{-1}\widetilde \phi\in Y$.
Then we have $B_{r,z}\big [\widetilde u \chi_O, r^{-1}\widetilde \phi\big ]  = \mathcal{R}_{f,\widetilde u,q}[r^{-1}\widetilde \phi]$, and we observe that 
\begin{align*}
B_{r,z}\big [\widetilde u \chi_O, r^{-1}\widetilde \phi\big ]  & = \frac12 \int_\Omega D(\widetilde u\chi_O): D(\widetilde \phi)\, dr dz + \beta_2\int_{\Sigma_s} u_z\chi_O \phi_z \, dz \\
& \quad + \frac12 \int_\Omega D(\widetilde u \chi_O): \begin{pmatrix} -2r^{-1} \phi_r & -r^{-1} \phi_z\\ - r^{-1} \phi_z & 0\end{pmatrix} \, dr dz  +2\int_\Omega \frac{u_r\phi_r}{r^2} \chi_O \, dr dz.
\end{align*}
Hence \eqref{est.prop.local.linear} holds. The proof is compelte.
\end{proof}

To study the regularity and decay property of weak solutions constructed in Propositions \ref{prop.w.linear} and \ref{prop.u_ru_z.linear} we decompose the domain $\Omega$ into three parts $\Omega_1$, $\Omega_2$ and $\Omega_3$ as shown in the figure below.
\begin{figure}[H]
    \centering
    \begin{minipage}{0.32\textwidth}
        \centering
        \includegraphics[width=\textwidth, trim=100 250 0 0, clip]{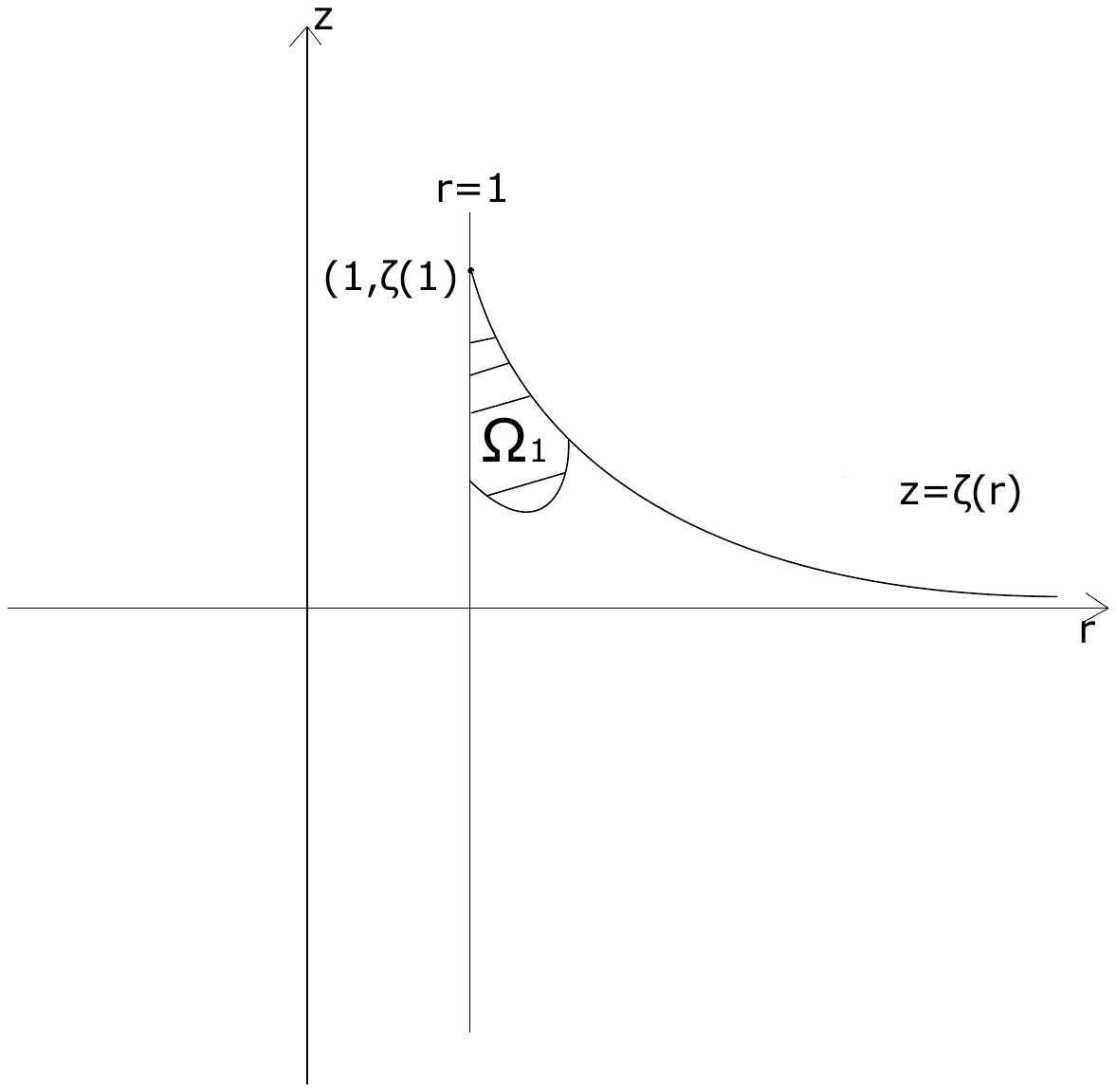}
        \caption*{$\Omega_1$}
    \end{minipage}
    \begin{minipage}{0.32\textwidth}
        \centering
        \includegraphics[width=\textwidth, trim=100 250 0 0, clip]{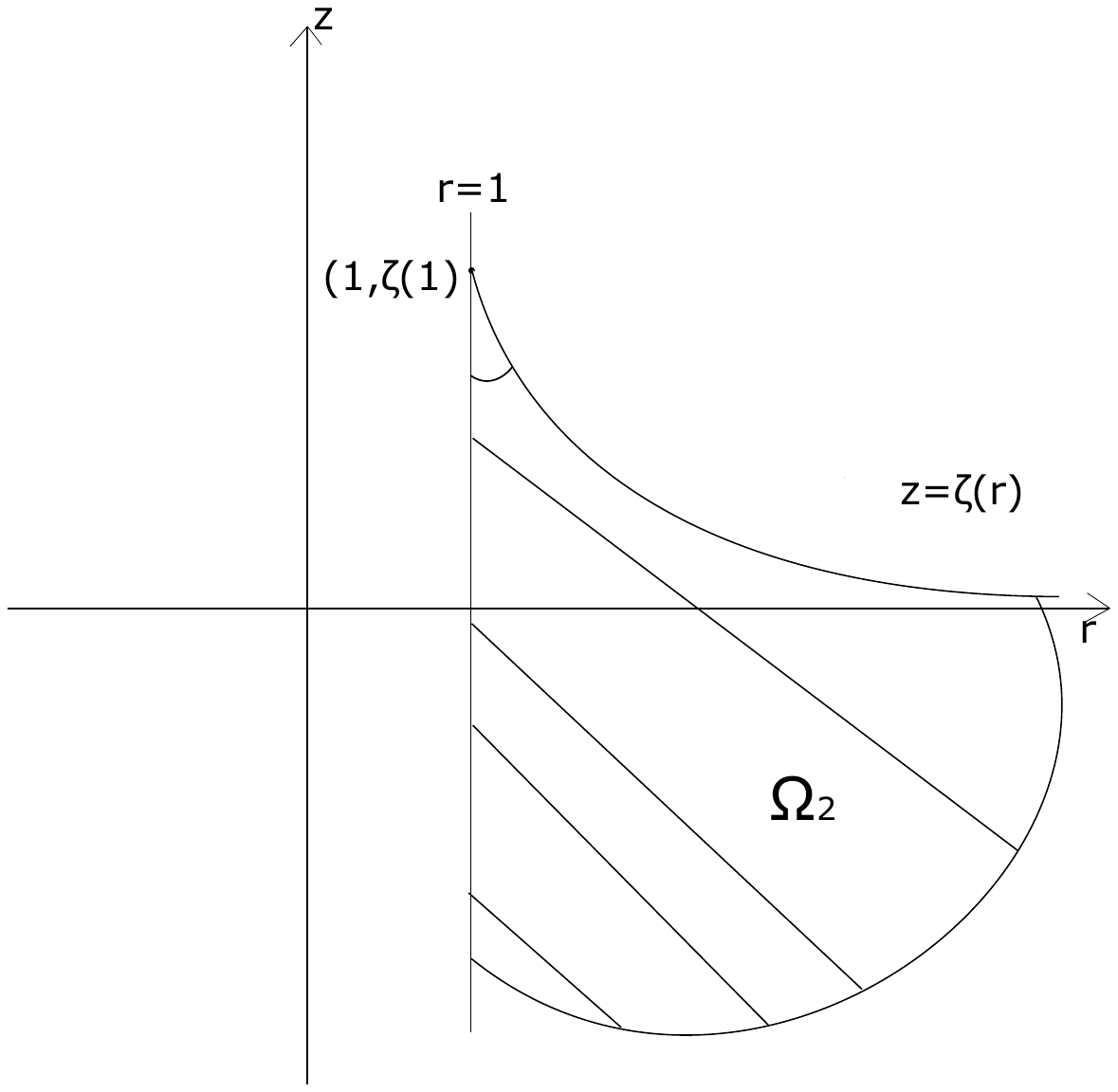}
        \caption*{$\Omega_2$}
    \end{minipage}
    \begin{minipage}{0.32\textwidth}
        \centering
        \includegraphics[width=\textwidth, trim=100 250 0 0, clip]{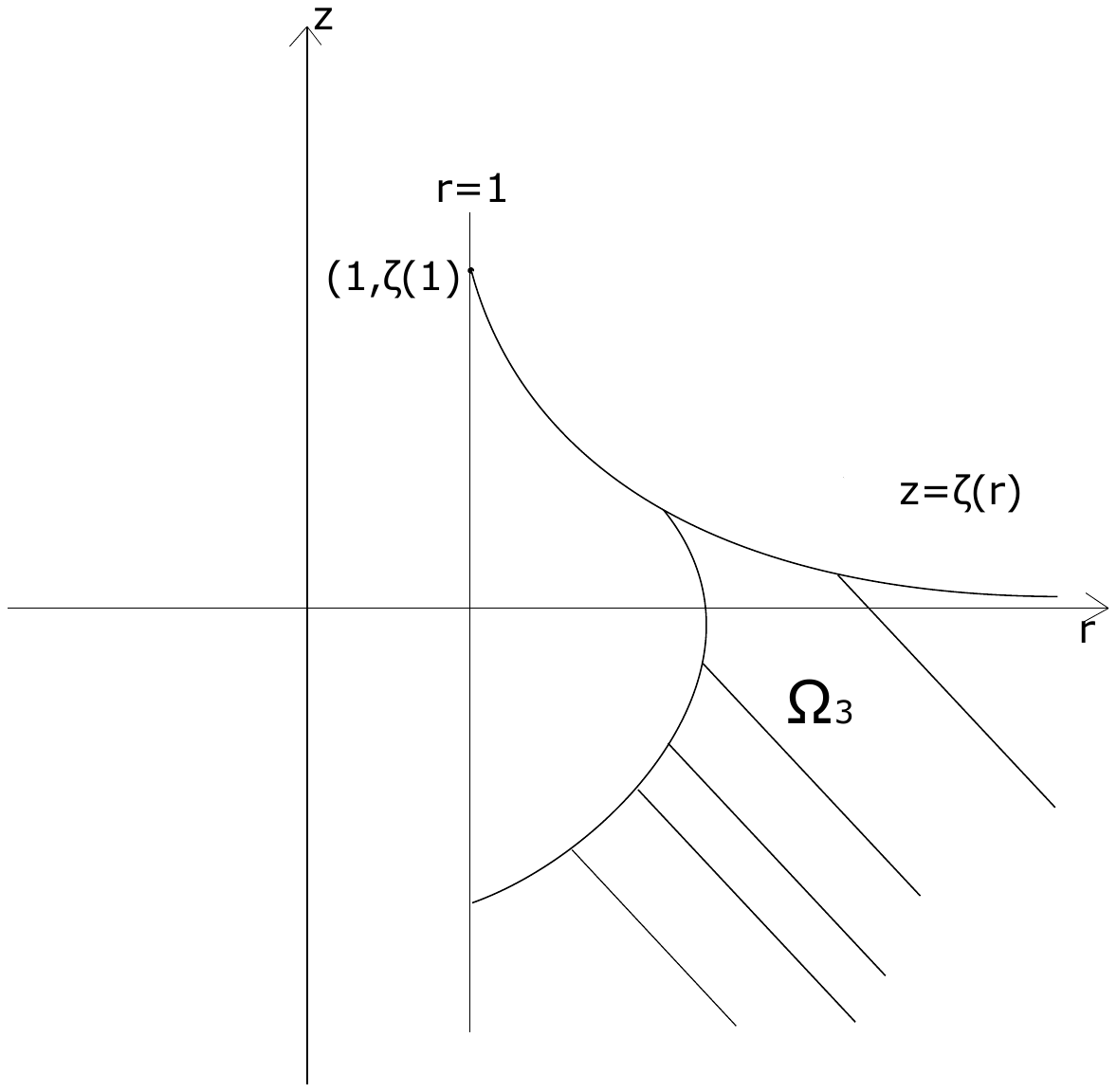}
        \caption*{$\Omega_3$}
    \end{minipage}
\end{figure}
Here $\bigcup_{i=1}^{3}\Omega_{i}=\Omega$. The bounded domain $\Omega_1$ focuses on the regularity of weak solutions near the contact point $(1,\zeta(1))$, while the unbounded domain $\Omega_3$ is for investigating the decay estimates of weak solutions in particular for $r\rightarrow \infty$, where the key point is that the interface is almost flat for $\Omega_3$.

We first state the regularity estimate in a bounded domain $\Omega_2$ away from the contact point, where the regularity estimates follow from the standard elliptic regularity for the Stokes system.  Let $d_2\in (0,1]$ and $R_2\geq 2$, and set 
\begin{align*}
\Omega_2=\Omega_{d_2,R_2} = \{(r,z)\in \Omega~|~d_2<\sqrt{(r-1)^2+(z-\zeta(1))^2}<R_2\}.
\end{align*}
The local regularity result in $\Omega_2$ is stated as follows.

\begin{prop}\label{prop.Omega_2} Let $2\leq p<\infty$. Assume that $\zeta\in W^{1,\infty}(\mathbb{R}_1)$, $(r-1)^\delta\zeta''\in L^\infty ((1,2))\cap W^{1-1/p,p} ((1,2))$ with some $\delta\in (0,1)$, and $\tau_0 r^2 \zeta'' \in W_{uloc}^{1-1/p,p}(\mathbb{R}_1)$, where $\tau_0$ is the cut-off function defined by \eqref{def.tau_0}.

\noindent {\rm (1)}  Let $f_\theta \in L^2_{3/2} (\Omega)\cap L^p (\Omega)$ and let $w\in H^1_{1/2}(\Omega)$ be the weak solutions of \eqref{eq.w.linear}. Then $w \in W^{2,p}(\Omega_2)$ and there exists $C_{\zeta,d_2,R_2,p}>0$ depending only on $\zeta$, $d_2$, $R_2$, and $p$, such that  
\begin{align}\label{est.prop.Omega_2.1}
\| w\|_{W^{2,p} (\Omega_{d_2,R_2})} & \leq C_{\zeta,d_2,R_2,p} \big ( \| f_\theta\|_{L^p(\Omega)} + |\bar{a}| \| \zeta'\|_{W^{1-1/p,p} (\mathbb{R}_1)}  + \| w\|_{H^1_{1/2} (\Omega)}\big ).
\end{align}

\noindent {\rm (2)} Let $\widetilde f \in Y' \cap L^p (\Omega)^2$ and let  $(\widetilde u,q)\in Y\times L^2_{loc}(\overline{\Omega})$ be the weak solutions of \eqref{eq.linear.u_ru_z}. Then $(\widetilde u, q)\in W^{2,p}(\Omega_{d_2,R_2})^2\times W^{1,p}(\Omega_{d_2,R_2})$,  and there exists $C_{\zeta,d_2,R_2,p}>0$ depending only on $\zeta$, $d_2$, $R_2$, and $p$, such that  
\begin{align}
\| \widetilde u\|_{W^{2,p} (\Omega_{d_2,R_2})} + \| q\|_{W^{1,p}(\Omega_{d_2,R_2})} & \leq C_{\zeta,d_2,R_2,p} \big ( \| \widetilde f\|_{L^p(\Omega)} + \| \widetilde f\|_{L^2(\Omega)} + \| \widetilde u\|_{Y}\big ). \label{est.prop.Omega_2.2}
\end{align}
Moreover, for each $M>0$, the constant $C_{\zeta,d_2,R_2,p}$ in \eqref{est.prop.Omega_2.1} and \eqref{est.prop.Omega_2.2} is taken uniformly in $\zeta$ such that $\|\zeta\|_{W^{1,\infty}(\mathbb{R}_1)} + \|(r-1)^\delta \zeta''\|_{L^\infty ((1,2))\cap W^{1-1/p,p}((1,2))} + \| \tau_0 r^2\zeta''\|_{W_{uloc}^{1-1/p,p}(\mathbb{R}_1)} \leq M$. 

\end{prop}

The proof of Proposition \ref{prop.Omega_2} is postponed to the appendix.

\subsection{Analysis in $\Omega_1$: regularity estimates near the contact point}\label{subsec.linear.contact}

In this subsection we study the regularity of the weak solution near the contact point.
Let $d_1 \in (0,1)$ and let $\chi_{d_1}$ be a smooth cut-off function such that $\chi_{d_1} =1$ on the ball with radius $d_1$ centered at $(1,\zeta(1))^\top$. We can take $\chi_{d_1}$ so that $\chi_{d_1}=0$ for $\sqrt{(r-1)^2+(z-\zeta(1))^2}\geq 2d_1$ and $\|\widetilde \nabla^{(k)} \chi_{d_1}\|_{L^\infty}\leq Cd_1^{-k}$ for $k=0,1,2,3$. Let $v=u_r{\bf e}_r+w{\bf e}_\theta+u_z{\bf e}_z $ with $w=u_\theta-\bar{a} r^{-1}$. Considering $\chi_{d_1}v$, we get following linearized equations:
\begin{equation}\label{eq.w2.linear}
  \left\{ 
  \begin{aligned}  
    L_\theta (w\chi_{d_1}) & =f_\theta\chi_{d_1} + F_2 \quad\textrm{in} \quad \Omega,\\
    \partial_z(w\chi_{d_1}) - \zeta'(\partial_r (w\chi_{d_1})-\frac{w\chi_{d_1}}{r}) & = -\frac{2\bar{a}\zeta'}{r^2} \chi_{d_1} + F_4\quad \textrm{on} \quad \Sigma,\\
        \partial_r (w\chi_{d_1}) & =\tilde \beta_1w \chi_{d_1} + w \partial_r \chi_{d_1}\quad \textrm{on} \quad \Sigma_s,
  \end{aligned} 
  \right.
\end{equation}
and 
\begin{equation}\label{eq.linear.u_ru_z2}
  \left\{ 
  \begin{aligned}  
& ~  L_{r,z} \begin{pmatrix} u_r\chi_{d_1}\\u_z\chi_{d_1}\\ q\chi_{d_1} \end{pmatrix}  = \begin{pmatrix} f_r\chi_{d_1} + F_1 \\f_z\chi_{d_1} +F_3\end{pmatrix}\qquad \textrm{in} \quad \Omega\\  
& \partial_r(u_r\chi_{d_1})+\frac1ru_r\chi_{d_1} +\partial_z(u_z\chi_{d_1})  =\widetilde u \cdot \widetilde \nabla \chi_{d_1} \qquad \textrm{in} \quad \Omega\\
& ~ \tilde \nu^\bot \cdot D(u_r\chi_{d_1},u_z\chi_{d_1}) \tilde \nu  =F_5,\quad u_z\chi_{d_1}-\zeta' u_r\chi_{d_1}=0 \qquad \textrm{on}\quad \Sigma,\\
& ~ u_r\chi_{d_1}=0,\quad \partial_r (u_z\chi_{d_1})=\beta_2u_z\chi_{d_1} + u_z\partial_r \chi_{d_1} \qquad \textrm{on}\quad \Sigma_s,
   \end{aligned} 
  \right.
\end{equation}
Here $\widetilde{\nu}$ is the unit outward normal vector, and $\widetilde{\nu}^{\perp}$ is the unit tangent vector oriented counterclockwise. $F_1$ is a linear polynomial in the components of $\widetilde{\nabla}\chi_{d_1}\cdot\widetilde{\nabla} u_r$, $u_r\widetilde{\Delta}\chi_{d_1}$, $r^{-1}u_r\partial_r\chi_{d_1}$ and $q\partial_r\chi_{d_1}$. $F_2$ is a linear polynomial in the components of $\widetilde{\nabla}\chi_{d_1}\cdot\widetilde{\nabla} w$, $w\widetilde{\Delta}\chi_{d_1}$ and $r^{-1}w\partial_r\chi_{d_1}$. $F_3$ is a linear polynomial in the components of $\widetilde{\nabla}\chi_{d_1}\cdot\widetilde{\nabla} u_z$, $u_z\widetilde{\Delta}\chi_{d_1}$, $r^{-1}u_z\partial_r\chi_{d_1}$ and $q\partial_z\chi_{d_1}$. $F_4$ is a linear polynomial in the components of $\zeta'w\partial_r\chi_{d_1}$ and $w\partial_z\chi_{d_1}$. $F_5$ is a linear polynomial in the components of $\widetilde{\nabla}\chi_{d_1}:\widetilde{u}$. 

Let us introduce the line function $\eta(r)$ as
\begin{align}\label{def.eta}
 \eta(r)=\zeta'(1)(r-1)+\zeta(1),
 \end{align}
passing through $(1,\zeta(1))$. We note that $\zeta'(1)=\zeta_0'(1)=\eta'$ for the class of $\zeta$ defined in \eqref{def.Z_delta^p}.

\begin{prop}\label{nearcontactangle}
 Let $\varphi_0=\arctan(\zeta'(1))\in(-\pi/2,\pi/2)$. Let $p_0$ and $\delta_0$ be positive numbers satisfying $2<p_0<\infty$, $1-\frac{2}{p_0}<\delta_0<1$, and
 \[0<1-\delta_0<2-\frac{2}{p_0}-\delta_0<\min\{1, -1+\frac{\pi}{\varphi_0+\pi/2}\}.\]
 Assume that $(r-1)^{\delta_0}\zeta''\in L^{\infty}((1,2))$, $(r-1)^{\delta_0}(\zeta'-\eta')\in W^{2-1/p_0,p_0}((1,2))$, $\zeta'(1)=\zeta_0'(1)$, and $\zeta$ satisfies the assumptions in Proposition \ref{prop.u_ru_z.linear}. Then there exists $\bar{d}_1\in (0,\frac12)$, depending only on $\varphi_0$, $p_0$, $\delta_0$, and $\|(r-1)^{\delta_0}(\eta'-\zeta')\|_{W^{2-1/p_0,p_0}((1,2))} + \|(r-1)^{\delta_0}\zeta''\|_{L^{\infty}((1,2))}$, such that the following statement holds for any $0<d_1\leq \bar{d}_1$.   Let $f_{\theta}\in L_{3/2}^2(\Omega)\cap V_{\delta_0}^{0,p_0}(\Omega\cap {\rm{supp}}\chi_{d_1})$, $\widetilde{f}=(f_r,f_z)^\top\in Y'\cap V_{\delta_0}^{0,p_0}(\Omega\cap{\rm{supp}}\chi_{d_1})$, $w$ be the weak solution in Proposition \ref{prop.w.linear}, and $(\widetilde{u},q)$ be the weak solution in Proposition \ref{prop.u_ru_z.linear}. Then $(\widetilde u\chi_{d_1},w \chi_{d_1}, q\chi_{d_1})$ satisfies \eqref{eq.w2.linear}-\eqref{eq.linear.u_ru_z2}, and
\begin{align}
\begin{split}
  \|w\chi_{d_1} -c\|_{V_{\delta_0}^{2,p_0}(\Omega)} 
 &\lesssim C_{\varphi_0,\zeta,d_1,p_0,\delta_0} \Big(\| f_\theta  \|_{V_{\delta_0}^{0,p_0}(\Omega\cap {\rm{supp}}\chi_{d_1})}+\|w\|_{H^1_{1/2}(\Omega)}  \\
& \quad + |\bar{a}| \big (\|(r-1)^{\delta_0}\zeta''\|_{L^{\infty}((1,1+2d_1))}+\|(r-1)^{\delta_0}(\zeta'-\eta')\|_{W^{2-1/p_0,p_0}((1,1+2d_1))}+|\zeta_0'(1)| \big) \Big ),\label{est.nearcantactpoint.Prop.1}
\end{split}
\end{align}
\begin{align}
\begin{split}
\|\widetilde{u}\chi_{d_1} \|_{V_{\delta_0}^{2,p_0}(\Omega)} + \|q\chi_{d_1} \|_{V_{\delta_0}^{1,p_0}(\Omega)}    &\lesssim C_{\varphi_0,\zeta,d_1,p_0,\delta_0} \big (\|(f_r,f_z)^\top \|_{V_{\delta_0}^{0,p_0}(\Omega\cap {\rm{supp}}\chi_{d_1})} + \| \widetilde u\|_Y \big) .\label{est.nearcantactpoint.Prop.2}
\end{split}
\end{align}
Here, $c=w(1,\zeta(1))$, which satisfies
\begin{align}\label{est.nearcantactpoint.Prop'}
\begin{split}
|c| &\lesssim C_{\varphi_0,\zeta,d_1,p_0,\delta_0} \Big(\| f_\theta \|_{V_{\delta_0}^{0,p_0}(\Omega\cap {\rm{supp}}\chi_{d_1})}+  \|w\|_{H^1_{1/2}(\Omega)} \\
& \quad + |\bar{a}|\big(\|(r-1)^{\delta_0}\zeta''\|_{L^{\infty}((1,1+2d_1))}+\|(r-1)^{\delta_0}(\zeta'-\eta')\|_{W^{2-1/p_0,p_0}((1,1+2d_1))}+|\zeta_0'(1)| \big)\Big ).
\end{split}
\end{align}
Moreover, when $\varphi_0$, $p_0$,  $\delta_0$, and $M>0$ are fixed, the numbers $\bar{d}_1$ and $C_{\varphi_0,\zeta,\bar{d}_1,p_0,\delta_0}$ are taken uniformly in $\zeta$ such that \[\|(r-1)^{\delta_0}(\eta'-\zeta')\|_{W^{2-1/p_0,p_0}((1,1+2d_1))} + \|(r-1)^{\delta_0}\zeta''\|_{L^{\infty}((1,1+2d_1))}\leq M.\] 
\end{prop}

\

The proof of Proposition \ref{nearcontactangle} essentially relies on \cite{maz_i_a2010elliptic}, and is postponed to Appendix \ref{AppendixE}.

\subsection{Analysis in $\Omega_3$: regularity and decay estimates in a far field region}\label{subsec.linear.far}

In this subsection we study the regularity and decay estimates of the weak solution $(w,\widetilde u,q)$ constructed in Propositions \ref{prop.w.linear} and \ref{prop.u_ru_z.linear} in a far field $\Omega_3$ (see the figure above).  Note that we already have the local $W^{2,p}$ regularity for the velocity $(w,\widetilde u)$ and the local $W^{1,p}$ regularity for the pressure $q$. Let $\phi_3$ be a smooth cut-off function sucu that 
\[
\phi_3=0\qquad \textrm{on}\quad \{(r,z)~|~\sqrt{r^2+z^2}\leq R_0+\|\zeta_0\|_{L^{\infty} (\mathbb{R}_1)} + 1\}
\]
for some large $R_0\geq 2$, and $\phi_3=1$ outside the ball  $\{(r,z)~|~\sqrt{r^2+z^2}\leq R_0+\|\zeta_0\|_{L^\infty(\mathbb{R}_1)} + 2\}$. The radius $R_0$ is taken large enough but uniformly in $\zeta$ near $\zeta_0$ in the class \eqref{def.Z_delta^p}, which will be detailed later. In particular, we always assume that the interface $\zeta$ satisfies $\|r^2(\zeta-\zeta_0)\|_{W^{1,\infty}(\mathbb{R}_{R_0})}\leq 1/2$ and we fix $\phi_3$ independently of $\zeta$.  Our aim in this subsection is to establish the estimate of $(\phi_3 w, \phi_3 \widetilde u, \phi_3 q)$. Since this cut-offed field vanishes on $\{(r,z)~|~\sqrt{r^2+(z-\zeta(1))^2}\leq R_0\}\cap \Omega$, as long as the system for $(\phi_3 w, \phi_3 \widetilde u, \phi_3 q)$ is concerned, we may assume that 
\begin{align}\label{zero.zeta}
\zeta (r)=0,\qquad 1\leq r\leq R_0
\end{align}
as well, and $\zeta$ is also nearly flat on $\mathbb{R}_1$. For the weak solution $\widetilde{u}$ in $\Omega$, we have from $r\partial_ru_r+r\partial_zu_z+u_r=0$, 
\[
r\partial_r(\phi_3u_r)+r\partial_z(\phi_3u_z)+\phi_3u_r=r\widetilde{u}\cdot\widetilde{\nabla}\phi_3.
\]
To recover the divergence free condition, we introduce $W$ as the solution to the Poisson equations
\begin{equation}
    \begin{cases}
        \widetilde \Delta W= r\widetilde{u}\cdot\widetilde{\nabla}\phi_3\quad\textrm{in}\quad \Omega,\\
        \partial_rW=0 \quad\textrm{on}\quad \Sigma_s,
    \end{cases}\label{nonzero divergence term}
\end{equation}
and set 
\begin{equation}\label{def.U_rU_z}
\bar U_r=r^{-1}\partial_rW,\qquad \bar U_z=r^{-1}\partial_zW.
\end{equation}
Then we have 
\[ 
\partial_r\bar U_r+r^{-1}\bar U_r+\partial_z\bar U_z=\widetilde{u}\cdot\widetilde{\nabla}\phi_3,
\] 
and thus, $\phi_3 \widetilde u- (\bar{U}_r,\bar{U}_z)^\top$ satisfies the divergence free condition.
We first give the estimate of $W$, which is stated in the following lemma.

\begin{lem}\label{lemma.nonzero divergence}
Let $2<p<\infty$. There exists a solution $W$ of \eqref{nonzero divergence term} such that 
 \begin{align}
     &\|(r+|z|)\widetilde{\nabla}W(r,z)\|_{L^{\infty}(\Omega)}+\|(r+|z|)^2\widetilde{\nabla}^2W(r,z)\|_{L^{\infty}(\Omega)}
     +\sup_{r\in\mathbb{R}}\|(1+s^2)I_{\frac{r}{2}<s<2r}\widetilde{\nabla}^3W(s,z)\|_{L_s^pL_z^p(\Omega)}\notag\\
     &+\sup_{z\in\mathbb{R}}\|(1+t^2) I_{\frac{|z|}{2}<t<2|z|}\widetilde{\nabla}^3W(r,t)\|_{L_r^pL_t^p(\Omega)}\leq C_{p,\zeta,R_0} \|r\widetilde{u}\cdot\widetilde{\nabla}\phi_3\|_{W^{1,p}(\Omega)},\label{est.nonzerodivergence.W}
 \end{align}
 with \[
I_{a<x<b}
=
\begin{cases}
1, & \displaystyle a<x<b,\\
0, & \displaystyle x<a
\text{ or } x>b.
\end{cases}
\]
 Moreover, when $p$ is fixed, the constant $C_{p,\zeta,R_0}$ only depends on the quantity $\|r^2\zeta\|_{C^2(\mathbb{R}_2)}$.
\end{lem}

The proof of Lemma \ref{lemma.nonzero divergence} is postponed to the appendix.
It should be emphasized here that the velocity $(\bar{U}_r,\bar{U}_z)$ defined by \eqref{def.U_rU_z} decays faster than the scale critical order, and hence, in view of the decay property, the influence of $(\bar{U}_r,\bar{U}_z)$ is quantitatively handled as small perturbation. 
Set 
\begin{align}\label{def.bar}
\bar{w} = w\phi_3,\quad \bar{u}_r=u_r\phi_3 - \bar{U}_r, \quad \bar{u}_z= u_z \phi_3 - \bar{U}_z,\quad \bar{q} = q\phi_3.
\end{align} 
Then we obtain the following equations:
\begin{equation}\label{eq.barw.linear}
  \left\{ 
  \begin{aligned}  
     L_{\theta} \bar{w} & = f_{\theta}\phi_3 + \mathcal{R}_2 \quad\textrm{in} \quad \Omega,\\
    \partial_z \bar{w} - \zeta'(\partial_r\bar{w}-\frac{\bar{w}}{r}) & =  -\frac{2\bar{a}\zeta'\phi_3}{r^2} +\mathcal{R}_4 \quad \textrm{on} \quad \Sigma,\\
        \partial_r\bar{w} -\widetilde \beta_1 \bar{w} & = w\partial_r\phi_3  \quad \textrm{on} \quad \Sigma_{s},
  \end{aligned} 
  \right.
\end{equation}
and
\begin{equation}\label{eq.linear.baru_ru_z}
  \left\{ 
  \begin{aligned}  
& L_{r,z} \begin{pmatrix} \bar{u}_{r}\\ \bar{u}_{z}\\ \bar{q}\end{pmatrix}  = \begin{pmatrix} f_{r}\phi_3 + \mathcal{R}_1 \\ f_{z}\phi_3 + \mathcal{R}_3 \end{pmatrix}\qquad  \textrm{in} \quad \Omega\\
&   \partial_r \bar{u}_{r} + r^{-1} \bar{u}_{r}+\partial_z\bar{u}_{z}  =0 \qquad \textrm{in} \quad \Omega\\
& ~ \widetilde \nu^\bot \cdot D(\bar{u}_r,\bar{u}_z) \widetilde \nu = \mathcal{R}_5 \quad \textrm{on}\quad \Sigma,\\
& \bar{u}_z-\zeta' \bar{u}_{r}=\zeta' \bar{U}_r \qquad \textrm{on}\quad \Sigma,\\
& ~ \bar{u}_{r}=0,\quad \partial_r \bar{u}_{z} - \beta_2\bar{u}_{z} = u_z \partial_r\phi_3 +\beta_2 \bar{U}_z -\partial_r \bar{U}_z \qquad \textrm{on}\quad \Sigma_{s}.
   \end{aligned} 
  \right.
\end{equation}
Here $\mathcal{R}_1$ is a linear polynomial in the components of $u_r\widetilde{\nabla}^2\phi_3$, $u_r\widetilde{\nabla}\phi_3$, $\widetilde{\nabla}u_r\widetilde{\nabla}\phi_3$, $q\widetilde{\nabla}\phi_3$, and
\[(\widetilde{\Delta}+r^{-1}\partial_r-r^{-2})\frac{\partial_rW}{r}=r^{-1}\partial_r(r\widetilde{u}\cdot\widetilde{\nabla}\phi_3)-r^{-2}\partial_r^2W.\]
Similarly, $\mathcal{R}_2$ is a linear polynomial in the components of $w\widetilde{\nabla}^2\phi_3$, $w\widetilde{\nabla}\phi_3$ and $\widetilde{\nabla}w\widetilde{\nabla}\phi_3$. $\mathcal{R}_3$ is a linear polynomial in the components of $u_z\widetilde{\nabla}^2\phi_3$, $u_z\widetilde{\nabla}\phi_3$, $\widetilde{\nabla}u_z\widetilde{\nabla}\phi_3$, $q\widetilde{\nabla}\phi_3$, and 
\[(\widetilde{\Delta}+r^{-1}\partial_r)\frac{\partial_zW}{r}=\partial_z(\widetilde{u}\cdot\widetilde{\nabla}\phi_3)+r^{-2}\bar{U}_z-r^{-1}\partial_z\bar{U}_r.\]
$\mathcal{R}_4$ is a linear polynomial in the components of $w\widetilde{\nabla}\phi_3$. $\mathcal{R}_5$ is a linear polynomial in the components of $u_r\widetilde{\nabla}\phi_3$, $u_z\widetilde{\nabla}\phi_3$ and $\widetilde{\nabla}\bar{U}$. 

For $\mathcal{D}\subset\mathbb{R}_1^2$ and $I\subset \mathbb{R}_1$ we set
 \[
 \mathcal{D}_s:=\{(r,z)\in\mathcal{D}\mid s<r<s+1\},
 \]
and 
 \begin{align*}
     \|v\|_{X(\mathcal{D})} & =\|r^{\frac{1}{2}} v\|_{L_r^{\infty}L_z^2(\mathcal{D})}+\|r v\|_{L^{\infty}(\mathcal{D})}+\|r^{\frac{3}{2}}\widetilde{\nabla} v\|_{L_r^{\infty}L_z^2(\mathcal{D})}+\|r^2\widetilde{\nabla} v\|_{L^{\infty}(\mathcal{D})},\\
     \|v\|_{\mathcal{X}_1(\mathcal{D})}&=\|r^{\frac{1}{2}} v\|_{L_r^{\infty}L_z^2(\mathcal{D})}+\|r v\|_{L^{\infty}(\mathcal{D})}+\|r^{\frac{3}{2}}\widetilde{\nabla} v\|_{L_r^{\infty}L_z^2(\mathcal{D})}+\|r^2\widetilde{\nabla} v\|_{L^{\infty}(\mathcal{D})}+\|r\widetilde{\nabla}^2 v\|_{L^2(\mathcal{D})}\notag\\
     & \quad +\sup_{s>1}s^{\frac{5}{2}}\|\widetilde{\Delta}v\|_{L^2(\mathcal{D}_s)},\notag\\
     \|q\|_{\mathcal{X}_2(\mathcal{D})} & =\|r^{\frac{3}{2}}q\|_{L_r^{\infty}L_z^2(\mathcal{D})}+\|r^2q\|_{L_r^{\infty}L_z^{\infty}(\mathcal{D})}+\|r^{\frac{5}{2}}\widetilde{\nabla}q\|_{L_r^{\infty}L_z^2(\mathcal{D})}
 \end{align*}
 Then we define
 \begin{align}\label{def.calX}
     \|(v,q)\|_{\mathcal{X}(\mathcal{D})}=\|v\|_{\mathcal{X}_1(\mathcal{D})}+ \|q\|_{\mathcal{X}_2(\mathcal{D})},
 \end{align}
    and
   \begin{align}\label{def.M^p}
    \|\zeta\|_{\mathcal{M}^p(I)}=\|r^2\zeta\|_{L^{\infty}(I)}+\|r^2\zeta'\|_{L^{\infty}(I)}+\|r^2\zeta''\|_{L^{\infty}(I)}+\sup_{s>1}s^2\|\zeta''\|_{W^{1-1/p,p}(I\cap (s,s+1))}.
    \end{align}

Taking the application to the nonlinear problem into account, we assume in this subsection that the external force $(f_\theta,f_r,f_z)^\top$ is of the form
\begin{align}\label{def.force_0}
\begin{split}
f_r & =u_{r,0}\partial_ru_{r,0}+u_{z,0}\partial_zu_{r,0}-r^{-1}w_0^2-2\bar{a} r^{-2}w_0, \\
f_{\theta} & =u_{r,0}\partial_r w_0+u_{z,0}\partial_z w_0+r^{-1}u_{r,0}w_0,\\
f_z & =u_{r,0}\partial_ru_{z,0}+u_{z,0}\partial_zu_{z,0},
\end{split}
\end{align}
where $v_0 = u_{r,0}{\bf e}_r + w_0{\bf e}_\theta+u_{z,0}{\bf e}_z$ is given vector field satisfying 
\begin{align}\label{condition.v_0}
\| v_0\|_{\mathcal{X}_1(\Omega\cap {\rm supp}\, \phi_3)}<\infty, \qquad \partial_ru_{r,0}+r^{-1}u_{r,0}+\partial_zu_{z,0}=0\quad \textrm{in} ~ \Omega\cap\textrm{supp}\,\phi_3.
\end{align}

The main result of this subsection is stated as follows. Recall that $\mathbb{R}_2=\{r>2\}$. 
\begin{prop}\label{prop.decay.linear}
Let $2<p<\infty$ and assume that $\zeta$ satisfies \eqref{zero.zeta} and $\|\zeta\|_{\mathcal{M}^p(\mathbb{R}_2)}\leq M<\infty$. Let $(\bar{v},\bar{q})$ with $\bar{v}=(\bar{w},\bar{u}_r,\bar{u}_z)$ be defined as \eqref{def.bar}, which satisfies \eqref{eq.barw.linear}-\eqref{eq.linear.baru_ru_z} for \eqref{def.force_0}. Then there exists $R^*\geq 2$ such that we have for $R_0\geq R^*$, 
\begin{align}\label{est.prop.decay.linear}
\begin{split}
   &\|(\bar{v},\bar{q})\|_{\mathcal{X}(\Omega)}+\sup_{s>2}s^2\|\bar{q}(r,\zeta(r))\|_{W^{1-1/p,p}((s,s+1))}+\sup_{s>2}s^2\|\widetilde{\nabla}\bar{v}(r,\zeta(r))\|_{W^{1-1/p,p}((s,s+1))} \\
   &\leq C_{p,M,R_0,3} \Big (\|v_0\|_{X(\Omega\cap \rm{supp}\phi_3)}\|v_0\|_{\mathcal{X}_1(\Omega\cap \rm{supp}\phi_3)}+|\bar{a}|\|\zeta\|_{\mathcal{M}^p(\mathbb{R}_2)}+|\bar{a}| \|r^{\frac{1}{2}}w_0\|_{L_r^{\infty}L_z^2(\Omega\cap \rm{supp}\phi_3)} \\
   & \quad + |\bar{a}| \|r^{\frac{3}{2}}\widetilde{\nabla}w_0\|_{L_r^{\infty}L_z^2(\Omega\cap \rm{supp}\phi_3)}+\|v\|_{W^{2,2}(\Omega\cap \rm{supp}\widetilde{\nabla}\phi_3)} + \|q\|_{W^{1,2}(\Omega\cap \rm{supp}\widetilde{\nabla}\phi_3)} \Big).
   \end{split}
\end{align}
Here  $C_{p,M,R_0,3}$ depends only on $p$, $M$, and $R_0$, and for given $M>0$ the number $R^*$ is taken uniformly in $\zeta$ satisfying $\|\zeta\|_{\mathcal{M}^p}\leq M$.
\end{prop}

The key step of the proof of Proposition \ref{prop.decay.linear} is to construct the solution $(\bar{v},\bar{q})$ to \eqref{eq.barw.linear}-\eqref{eq.linear.baru_ru_z} satisfying \eqref{est.prop.decay.linear}.
Once this construction is achieved, we can conlude without difficulty that the original vector fields defined by \eqref{def.bar} satisfies \eqref{est.prop.decay.linear} as well, by the uniqueness of solutions to \eqref{eq.barw.linear}-\eqref{eq.linear.baru_ru_z} in the energy class, as already discussed in Propositions \ref{prop.w.linear}, \ref{prop.u_ru_z.linear}. Hence, we focus on the construction of the solution satisfying \eqref{est.prop.decay.linear}. The proof of the construction requires long computations, but the most essential part is the right half - lower half iteration, which is the highlight of this paper, established in the next subsubsection.

\subsubsection{Right half - lower half iteration}\label{subsubsec.right-lower}
  
Let us recall the condition \eqref{zero.zeta} for $\zeta$ in this subsection. By introducing the coordinate transformation 
\[
\Phi: \mathbb{R}^2_{1,-}\ni (\bar{r},\bar{z})\mapsto (\bar{r}, \bar{z}+\zeta(\bar{r}))\in \Omega,
\]
the equations \eqref{eq.barw.linear}-\eqref{eq.linear.baru_ru_z} become the following equations \eqref{transformed'}-\eqref{transformed} in $\mathbb{R}_{1,-}^2=\{(\bar{r},\bar{z})|\bar{r}>1,\bar{z}<0\}$. Here $\bar{r}=r$, $\bar{z}=z-\zeta(r)$. To simplify the notation, we denote the variables $\bar{r}$, $\bar{z}$ by $r$ and $z$, respectively, and also we use the same notations for the variables $(\bar{w}, \bar{u}_r,\bar{u}_z,\bar{q})$ and $\bar{U}$ instead of $(\bar{w}\circ \Phi, \bar{u}_r\circ \Phi,\bar{u}_z\circ \Phi,\bar{q}\circ\Phi)$  and $\bar{U}\circ \Phi$ even after the transformation,  in what follows.
\begin{equation}
  \left\{ 
  \begin{aligned}  
&   (\widetilde{\Delta}+r^{-1}\partial_r-r^{-2})\bar{w}+((\zeta')^2\partial_z^2-2\zeta'\partial_r\partial_z-\zeta''\partial_z-r^{-1}\zeta'\partial_z)\bar{w}=
     \phi_3f_{\theta}+\mathcal{R}_2\quad \textrm{in} \quad\mathbb{R}_{1,-}^2,\\
 &      \zeta'(\partial_r\bar{w}-\zeta'\partial_z\bar{w}-r^{-1}\bar{w})-\partial_z\bar{w}=2\bar{a} r^{-2}\zeta'\phi_3+\mathcal{R}_4\quad\textrm{for}\quad r>1,\,z=0,\\
 &   \partial_r\bar{w}=\widetilde{\beta}_1\bar{w}+w\partial_r\phi_3\quad\textrm{for}\quad  r=1,\,z<0,\\
  \end{aligned} \label{transformed'}
  \right.
\end{equation}
\begin{equation}
  \left\{ 
  \begin{aligned}  
&  (\widetilde{\Delta}+r^{-1}\partial_r-r^{-2})\bar{u}_r+((\zeta')^2\partial_z^2-2\zeta'\partial_r\partial_z-\zeta''\partial_z-r^{-1}\zeta'\partial_z)\bar{u}_r-\partial_r\bar{q}+\zeta'\partial_z\bar{q}=\phi_3f_r+\mathcal{R}_1\quad \textrm{in} \quad\mathbb{R}_{1,-}^2  ,\\
 & (\widetilde{\Delta}+r^{-1}\partial_r)\bar{u}_z+((\zeta')^2\partial_z^2-2\zeta'\partial_r\partial_z-\zeta''\partial_z-r^{-1}\zeta'\partial_z)\bar{u}_z-\partial_z\bar{q}=\phi_3f_z+\mathcal{R}_3
      \quad \textrm{in} \quad\mathbb{R}_{1,-}^2,\\
&   \partial_r\bar{u}_r-\zeta'\partial_z\bar{u}_r+r^{-1}\bar{u}_r+\partial_z\bar{u}_z=0\quad \textrm{in}\quad\mathbb{R}_{1,-}^2,\\
 & \partial_r\bar{u}_z+\partial_z\bar{u}_r=\mathcal{R}_5+\mathcal{R}_6\quad\textrm{for} \quad r>1,\,z=0,\\
 &  -\zeta'\bar{u}_r+\bar{u}_z=\zeta'\bar{U}_r\quad\textrm{for}\quad  r>1,\,z=0,\\
  &  \bar{u}_r=0\quad\textrm{for}\quad  r=1,\,z<0,\\
&     \partial_r\bar{u}_z=\beta_2\bar{u}_z+\beta_2\bar{U}_z +u_z\partial_r\phi_3-\partial_r\bar{U}_z  \quad \textrm{for}\quad  r=1,\,z<0.\label{transformed}
  \end{aligned} 
  \right.
\end{equation}
Here $\mathcal{R}_6$ is a linear polynomial in the components of $\zeta'\widetilde{\nabla}\bar{u}_r$ and $\zeta'\widetilde{\nabla}\bar{u}_z$. It should be emphasized that $\bar{v}= \bar{u}_re_r+\bar{w}e_{\theta}+\bar{u}_ze_z$ is the unknown term and $v=u_re_r+we_{\theta}+u_ze_z$ is the weak solution derived from Propositions \ref{prop.w.linear} and \ref{prop.u_ru_z.linear} with given forces $f_r$, $f_{\theta}$, $f_z$.

With fixed $f_r$, $f_{\theta}$ and $f_z$, we use the following iteration to construct the solution to \eqref{transformed'}-\eqref{transformed}. We first construct the solution in the right half-space by neglecting the boundary condition on $z=0$. Since this solution may not satisfy the boundary conditions at $z=0$, we then solve a correction problem in the lower half-space to enforce the boundary conditions at $z=0$; however this solution may not satisfy the boundary conditions at $r=1$ in this case. Returning to the right half-space, we construct a new correction solution to recover the boundary condition on $r=1$, while the condition on $z=0$ is again neglected. We repeat this procedure and show the convergence of this iteration scheme. The key mechanism to ensure the convergence of this iteration is the condition \eqref{zero.zeta} and the fact that $\zeta$ is nearly flat. This iteration process, though complicated in actual computations, is useful to achieve the detailed decay estimate of the solution, and this is one of the key novelty of this paper.

\

Let us start from the right half-space problem. In this process we neglect the boundary condition on $z=0$ from \eqref{transformed'}-\eqref{transformed}, that is, we consider the system:
\begin{equation}
  \left\{ 
  \begin{aligned}  
&   (\widetilde{\Delta}+r^{-1}\partial_r-r^{-2})\bar{w}_1+((\zeta')^2\partial_z^2-2\zeta'\partial_r\partial_z-\zeta''\partial_z-r^{-1}\zeta'\partial_z)\bar{w}_1=
     \phi_3f_{\theta}+\mathcal{R}_2\quad \textrm{in} \quad\mathbb{R}_{1,-}^2,\\
 &   \partial_r\bar{w}_1=\widetilde{\beta}_1\bar{w}_1 -\partial_r \varepsilon_w +\widetilde \beta_1 \varepsilon_w +w\partial_r\phi_3\quad\textrm{for}\quad  r=1,\,z<0,\\
  \end{aligned} \label{r=1correctangle'}
  \right.
\end{equation}
\begin{equation}
  \left\{ 
  \begin{aligned}  
&  (\widetilde{\Delta}+r^{-1}\partial_r-r^{-2})\bar{u}_{r,1}+((\zeta')^2\partial_z^2-2\zeta'\partial_r\partial_z-\zeta''\partial_z-r^{-1}\zeta'\partial_z)\bar{u}_{r,1}-\partial_r\bar{q}_1+\zeta'\partial_z\bar{q}_1=\phi_3f_r+\mathcal{R}_1\quad \textrm{in} \quad\mathbb{R}_{1,-}^2  ,\\
 & (\widetilde{\Delta}+r^{-1}\partial_r)\bar{u}_{z,1}+((\zeta')^2\partial_z^2-2\zeta'\partial_r\partial_z-\zeta''\partial_z-r^{-1}\zeta'\partial_z)\bar{u}_{z,1}-\partial_z\bar{q}_1=\phi_3f_z+\mathcal{R}_3
      \quad \textrm{in} \quad\mathbb{R}_{1,-}^2,\\
&   \partial_r\bar{u}_{r,1}-\zeta'\partial_z\bar{u}_{r,1}+r^{-1}\bar{u}_r+\partial_z\bar{u}_{z,1}=0\quad \textrm{in}\quad\mathbb{R}_{1,-}^2,\\
  &  \bar{u}_{r,1}=-\varepsilon_r \quad\textrm{for}\quad  r=1,\,z<0,\\
&     \partial_r\bar{u}_{z,1}=\beta_2\bar{u}_{z,1} -\partial_r\varepsilon_z+\beta_2\varepsilon_z +\beta_2\bar{U}_z +u_z\partial_r\phi_3-\partial_r\bar{U}_z  \quad \textrm{for}\quad  r=1,\,z<0.
\end{aligned} \label{r=1correctangle}
  \right.
\end{equation}
The functions $\varepsilon_r$, $\varepsilon_w$ and $\varepsilon_z$ are given for the moment, which are introduced to perform the right half - lower half iteration explained above and  represent the error terms originated from the lower half space solutions derived later. We call the system \eqref{r=1correctangle'}-\eqref{r=1correctangle} the right half-space problem, for it does not take into account the boundary condition on $z=0$, and indeed it will be solved as a problem suitably formulated in the right half-space $\mathbb{R}^2_1=\{(r,z)~|~r>1,~z\in \mathbb{R}\}$ in the proof of Lemma \ref{right} below.

Let us introduce the odd and even extension as follows:
 \begin{align}
     f^o(r,z)&=\begin{cases}
         -f(r,-z),\quad z>0,\\
         f(r,z),\quad z\leq0,
     \end{cases}\notag\\
     f^e(r,z)&=\begin{cases}
          f(r,-z),\quad z>0,\\
         f(r,z),\quad z\leq0,
     \end{cases}\notag
 \end{align}
 for any $f\in H_{loc}^1(\overline{\mathbb{R}_{1,-}^2})$. In the sense of distributions, one can verify that
 \begin{equation*}
     (\partial_zf)^o=\partial_z(f^e),\quad
      (\partial_zf)^e=\partial_z(f^o)+2f(0^-)\delta_{z=0},
 \end{equation*}
 where $\delta_{z=0}$ is the Dirac delta measure at $z=0$.
We assume that given functions $(\varepsilon_w,\varepsilon_r,\varepsilon_z)$ for the boundary data belong to the class such that $\partial_z \varepsilon_w(1,0)=\partial_z \varepsilon_r (1,0) =\varepsilon_z (1,0)=0$ and 
     \begin{align}\label{def.classZ}
     \begin{split}
     \|(\varepsilon_w^e,\varepsilon_r^e,\varepsilon_z^o)\|_{Z}&=\|(1-\log|\xi|)^{-1}\widehat{\varepsilon_r^e}(1,\xi)\|_{L_{\xi}^{\infty}((-1,1))}+\|\xi^2\widehat{\varepsilon_r^e}(1,\xi)\|_{L_{\xi}^2(\mathbb{R})} \\
     &+\|(1-\log|\xi|)^{-1}\widehat{\varepsilon_w^e}(1,\xi)\|_{L_{\xi}^{\infty}((-1,1))}+\|\xi\widehat{\varepsilon_w^e}(1,\xi)\|_{ L_{\xi}^2(\mathbb{R})}\\
     &+\|(1-\log|\xi|)^{-1}\partial_r\widehat{\varepsilon_w^e}(1,\xi)\|_{L_{\xi}^{\infty}((-1,1))}+\|\xi\partial_r\widehat{\varepsilon_w^e}(1,\xi)\|_{L_{\xi}^2(\mathbb{R})} \\
     &+\|(1-\log|\xi|)^{-1}\widehat{\varepsilon_z^o}(1,\xi)\|_{L_{\xi}^{\infty}((-1,1))}+\|\xi\widehat{\varepsilon_z^o}(1,\xi)\|_{L_{\xi}^2(\mathbb{R})} \\
     &+\|(1-\log|\xi|)^{-1}\partial_r\widehat{\varepsilon_z^o}(1,\xi)\|_{L_{\xi}^{\infty}((-1,1))}+\|\xi\partial_r\widehat{\varepsilon_z^o}(1,\xi)\|_{L_{\xi}^2(\mathbb{R})}
     \end{split}
    \end{align}
is finite. Here $\widehat{\varepsilon}(1,\xi)$ is the Fourier transform of $\varepsilon (1,z)$ with respect to $z$. Let us recall that the external force in $\Omega$ is assumed to have the form \eqref{def.force_0} satisfying \eqref{condition.v_0}, which is equivalent with, after the coordinate transformation $\Omega\rightarrow \mathbb{R}^2_{1,-}$,
 \begin{align}\label{def.force_0'}
 \begin{split}
     f_r&= (u_{r,0}\partial_r+u_{z,0}\partial_z-\zeta'u_{r,0}\partial_z)u_{r,0}-r^{-1}w_0^2-2\bar{a} r^{-2}w_0,\\
     f_\theta&=(u_{r,0}\partial_r+u_{z,0}\partial_z-\zeta'u_{r,0}\partial_z)w_0+r^{-1}u_{r,0}w_0,\\
      f_z&=(u_{r,0}\partial_r+u_{z,0}\partial_z-\zeta'u_{r,0}\partial_z)u_{z,0},
      \end{split}
 \end{align} 
where $v_0=u_{r,0}{\bf e}_r + w_0{\bf e}_\theta + u_{z,0}{\bf e}_z$ in $\mathbb{R}^2_{1,-}$ satisfies 
\begin{align}\label{condition.v_0'}
\| v_0\|_{\mathcal{X}_1 (\mathbb{R}^2_{1,-} \cap {\rm supp}\phi_3)} <\infty,\qquad \partial_ru_{r,0}-\zeta'\partial_zu_{r,0}+r^{-1}u_{r,0}+\partial_zu_{z,0}=0\quad  \textrm{in}~ \mathbb{R}_{1,-}^2.
\end{align}
Note that we have used the same notations before and after the coordinate transformations such as $f$, $v_0$, and $\phi_3$. Then the following lemma holds.

\begin{lem}\label{right} Let $2<p<\infty$ and assume that $\zeta$ satisfies \eqref{zero.zeta} and $\|\zeta\|_{\mathcal{M}^p(\mathbb{R}_2)}\leq M<\infty$. Under the setting of $(\varepsilon_w,\varepsilon_r,\varepsilon_z)$ and $(f_\theta, f_r,f_z)$ stated as above, there exists $R^*_{right}\geq 2$ such that there exists a solution $(\bar{v}_1,\bar{q}_1)=(\bar{w}_1,\bar{u}_r,\bar{u}_z,\bar{q})$ of \eqref{r=1correctangle'}-\eqref{r=1correctangle} satisfying
\begin{align}
 &\|(\bar{v}_1,\bar{q}_1)\|_{\mathcal{X}(\mathbb{R}_{1,-}^2)}+\sup_{s>2}s^2\|\bar{q}_1(r,\zeta(r))\|_{W^{1-1/p,p}((s,s+1))}+\sup_{s>2}s^2\|\widetilde{\nabla}\bar{v}_1(r,\zeta(r))\|_{W^{1-1/p,p}((s,s+1))}
\notag\\
    &\leq C_{p,M,R_0,2} \Big(\|v_0\|_{X(\mathbb{R}_{1,-}^2\cap \rm{supp}\phi_3)}\|v_0\|_{\mathcal{X}_1(\mathbb{R}_{1,-}^2\cap \rm{supp}\phi_3)}+|\bar{a}| \|r^{\frac{1}{2}}w_0\|_{L_r^{\infty}L_z^2(\mathbb{R}_{1,-}^2\cap \rm{supp}\phi_3)} \notag\\
    &\quad + |\bar{a}| \|r^{\frac{3}{2}}\widetilde{\nabla}w_0\|_{L_r^{\infty}L_z^2(\mathbb{R}_{1,-}^2\cap \rm{supp}\phi_3)}+\|(\varepsilon_w^e,\varepsilon_r^e,\varepsilon_z^o)\|_{Z}+\|v\|_{W^{2,2}(\mathbb{R}_{1,-}^2\cap \rm{supp}\widetilde{\nabla}\phi_3)}\Big).\label{XX2}
\end{align} 
Here the constant $C_{p,M,R_0,2}$ depends only on $p$, $M$, and $R_0$, and for given $M>0$ the number $R^*_{right}$ is taken uniformly in $\zeta$ satisfying $\|\zeta\|_{\mathcal{M}^p}\leq M$.
\end{lem}

\begin{proof}
For the analysis of \eqref{r=1correctangle} the following vorticity-streamfunction formulation is useful:
\begin{equation}
  \left\{ 
  \begin{aligned}  
&       (\widetilde{\Delta}+r^{-1}\partial_r-r^{-2})\bar{\omega}_1+((\zeta')^2\partial_z^2-2\zeta'\partial_r\partial_z-\zeta''\partial_z-r^{-1}\zeta'\partial_z)\bar{\omega}_1\\
& \qquad =\partial_z(\phi_3f_r+\mathcal{R}_1)-\partial_r(\phi_3f_z+\mathcal{R}_3)+\zeta'\partial_z(\phi_3f_z+\mathcal{R}_3)\quad \textrm{in} \quad\mathbb{R}_{1,-}^2,\\
 & (\widetilde{\Delta}+r^{-1}\partial_r-r^{-2})\bar{\psi}_1+((\zeta')^2\partial_z^2-2\zeta'\partial_r\partial_z-\zeta''\partial_z-r^{-1}\zeta'\partial_z)\bar{\psi}_1=\bar{\omega}_1\quad \textrm{in} \quad\mathbb{R}_{1,-}^2,\\
& \bar{u}_{r,1}=\partial_z\bar{\psi}_1,\quad \bar{u}_{z,1}=-r^{-1}(\partial_r(r\bar{\psi}_1))+\zeta'\partial_z\bar{\psi}_1  \quad \textrm{in} \quad\mathbb{R}_{1,-}^2,\\
  &   \partial_z\bar{\psi}_1=-\varepsilon_r\quad\textrm{for}\quad  r=1,\,z<0,\\
   &  \bar{\omega}_1=\beta_2(r^{-1}\bar{\psi}_1+\partial_r\bar{\psi}_1) -\partial_z\varepsilon_r+\partial_r\varepsilon_z-\beta_2\varepsilon_z-\beta_2\bar{U}_z+\partial_r\bar{U}_z-u_z\partial_r\phi_3
      \quad\textrm{for}\quad  r=1,\,z<0.\label{transformedomegapsi2}
      \end{aligned} 
  \right.
\end{equation}
The equations \eqref{transformedomegapsi2} in $\mathbb{R}^2_{1,-}$ is derived by taking curl of \eqref{eq.linear.baru_ru_z} first and then taking the coordinate transformation $\Phi$. The system \eqref{transformedomegapsi2} is equivalent with \eqref{r=1correctangle}. Indeed, after a straightforward computation, but using the same notation before and after the coordinate transformation, we have 
\begin{equation}
    \begin{cases}
      (\widetilde{\Delta}+r^{-1}\partial_r-r^{-2})\bar{u}_{r,1}=\partial_z\bar{\omega}_1\rm\quad in \quad\Omega,\\
    (\widetilde{\Delta}+r^{-1}\partial_r)\bar{u}_{z,1}=-\partial_r\bar{\omega}_1-r^{-1}\bar{\omega}_1 \rm\quad in \quad\Omega,\\
     \partial_r\bar{u}_{r,1}+r^{-1}\bar{u}_{r,1}+\partial_z\bar{u}_{z,1}=0 \quad\textrm{in} \quad\Omega,\\
          \bar{u}_{r,1}=-\varepsilon_r  \quad \textrm{on} \quad \Sigma_s,\\
          \partial_r\bar{u}_{z,1}=\beta_2\bar{u}_{z,1} -\partial_r\varepsilon_z+\beta_2\varepsilon_z +u_z\partial_r\phi_3+\beta_2\bar{U}_z-\partial_r\bar{U}_z \quad \textrm{on} \quad \Sigma_s, \label{uuomega}
    \end{cases}
\end{equation}
Therefore, we have
\begin{align*}
\begin{pmatrix}
    \partial_z\\
    -\partial_r
    \end{pmatrix} \cdot 
    \begin{pmatrix} 
    (\widetilde{\Delta} +r^{-1}\partial_r-r^{-2})\bar{u}_{r,1} - (\phi_3f_r+\mathcal{R}_1)\\
     (\widetilde{\Delta} +r^{-1}\partial_r)\bar{u}_{z,1} - (\phi_3f_z+\mathcal{R}_3)
     \end{pmatrix}
     & = (\widetilde{\Delta} +r^{-1}\partial_r-r^{-2})\bar{\omega}_1 - \partial_z (\phi_3f_r+\mathcal{R}_1) + \partial_r (\phi_3f_z+\mathcal{R}_3) \\
     & =0.
\end{align*}
Since $\Omega$ is simply connected, this implies that, once \eqref{transformed'} without the boundary condition on $z=0$ and \eqref{transformedomegapsi2} is solved in a suitable functional setting, there exists a pressure field $\bar{q}_1$ such that
\begin{equation}
    \begin{cases}
        (\widetilde{\Delta}+r^{-1}\partial_r-r^{-2})\bar{u}_{r,1}-\partial_r\bar{q}_1=\phi_3f_r+\mathcal{R}_1 \quad \textrm{in} \quad \Omega,\\
         (\widetilde{\Delta}+r^{-1}\partial_r-r^{-2})\bar{w}_1=\phi_3f_{\theta}+\mathcal{R}_2 \quad \textrm{in} \quad \Omega,\\
          (\widetilde{\Delta}+r^{-1}\partial_r)\bar{u}_{z,1}-\partial_z\bar{q}_1=\phi_3f_z+\mathcal{R}_3 \quad \textrm{in} \quad \Omega,\\
          \partial_r\bar{u}_{r,1}+r^{-1}\bar{u}_{r,1}+\partial_z\bar{u}_{z,1}=0  \quad\textrm{in} \quad \Omega,\\
         \partial_r\bar{w}_1=\widetilde{\beta}_1\bar{w}_1-\partial_r\varepsilon_w+\widetilde{\beta}_1\varepsilon_w+w\partial_r\phi_3  \quad \textrm{on} \quad \Sigma_s,\\
          \bar{u}_{r,1}=-\varepsilon_r  \quad \textrm{on} \quad \Sigma_s,\\
          \partial_r\bar{u}_{z,1}=\beta_2\bar{u}_{z,1} -\partial_r\varepsilon_z+\beta_2\varepsilon_z+u_z\partial_r\phi_3+\beta_2\bar{U}_z-\partial_r\bar{U}_z \quad \textrm{on} \quad \Sigma_s, \label{r=1uwq}
    \end{cases}
\end{equation}
and then, taking the coordinate transformation $\Phi$ (but using the same notations for the variables), we recover \eqref{r=1correctangle}.

Now let us focus on the study of the vorticity-streamfunction equations \eqref{transformedomegapsi2}.
We first extend \eqref{transformedomegapsi2} to the right half-space by extending the external forces suitably, which results as follows:
\begin{equation}
     \left\{ 
  \begin{aligned}  
  &     (\widetilde{\Delta}+r^{-1}\partial_r-r^{-2})\bar{\omega}_1=\big((-(\zeta')^2\partial_z^2+2\zeta'\partial_r\partial_z+\zeta''\partial_z+r^{-1}\zeta'\partial_z)\bar{\omega}_1\big)^o\\
   &   \qquad \qquad  +\big(\partial_z(\phi_3f_r+\mathcal{R}_1)-\partial_r(\phi_3f_z+\mathcal{R}_3)+\zeta'\partial_z(\phi_3f_z+\mathcal{R}_3)\big)^o\quad \textrm{in} \quad\mathbb{R}_1^2,\\
 & (\widetilde{\Delta}+r^{-1}\partial_r-r^{-2})\bar{\psi}_1=\big((-(\zeta')^2\partial_z^2+2\zeta'\partial_r\partial_z+\zeta''\partial_z+r^{-1}\zeta'\partial_z)\bar{\psi}_1+\bar{\omega}_1\big)^o\quad \textrm{in} \quad\mathbb{R}_1^2,\\
& \bar{u}_{r,1}=\partial_z\bar{\psi}_1,\quad \bar{u}_{z,1}=-r^{-1}(\partial_r(r\bar{\psi}_1))+\zeta'\partial_z\bar{\psi}_1  \quad \textrm{in} \quad\mathbb{R}_1^2,\\
   &  \partial_z\bar{\psi}_1=-\varepsilon_r^e\quad\textrm{on}\quad  r=1,\\
    & \bar{\omega}_1=\big(-\partial_z\varepsilon_r+\partial_r\varepsilon_z-\beta_2\varepsilon_z-\beta_2\bar{U}_z+\partial_r\bar{U}_z-u_z\partial_r\phi_3+\beta_2(r^{-1}\bar{\psi}_1+\partial_r\bar{\psi}_1)\big)^o \quad\textrm{on}\quad  r=1.\label{transformedomegapsi3}
     \end{aligned}
  \right.
\end{equation}
Similarly, we consider the equations for $\bar{w}_1$ as follows:
\begin{equation}\label{transformedomegapsi3'}
    \begin{cases}
        (\widetilde{\Delta}+r^{-1}\partial_r-r^{-2})\bar{w}_1=\big((-(\zeta')^2\partial_z^2+2\zeta'\partial_r\partial_z+\zeta''\partial_z+r^{-1}\zeta'\partial_z)\bar{w}_1+
     \phi_3f_{\theta}+\mathcal{R}_2\big)^e\quad \textrm{in} \quad\mathbb{R}_1^2,\\
     \partial_r\bar{w}_1=(-\partial_r\varepsilon_w+\widetilde{\beta}_1\varepsilon_w+\widetilde{\beta}_1\bar{w}_1+w\partial_r\phi_3)^e \quad\textrm{on}\quad  r=1,\\
    \end{cases}
\end{equation}

Our strategy to prove Lemma \ref{right} is then to use Lemma \ref{simple} proved in the appendix and to apply the iteration argument. We focus on the analysis of \eqref{transformedomegapsi3}, for \eqref{transformedomegapsi3'} is handled in the same manner and in fact simpler. To simplify the notation we will write $R$ for $R_0$ below.
We begin with the boundary conditions. By taking a cut-off function $\chi_L$ satisfying $L=|\xi|^{-1}$,
\[\chi_L(z)=1 \quad\textrm{on}\quad |z|<L,\quad\textrm{and}\quad \chi_L(z)=0 \quad\textrm{on}\quad |z|>2L,\]
we obtain
\begin{align}
    |\widehat{\bar{U}}(1,\xi)|
    &=\Big|\int_{\mathbb{R}}\bar{U}(1,z)e^{-iz\xi}dz\Big|\notag\\
    &=\Big|\int_{\mathbb{R}}\chi_{L}\bar{U}(1,z)e^{-iz\xi}dz+\int_{\mathbb{R}}(1-\chi_{L})\bar{U}(1,z)e^{-iz\xi}dz\Big|\notag\\
    &\lesssim \log(1+L)\|(1+|z|)\bar{U}(1,z)\|_{L^{\infty}(\mathbb{R}_{-})}+\Big|\int_{\mathbb{R}}\partial_z\big((1-\chi_{L})\bar{U}(1,z)\big)\xi^{-1}e^{-iz\xi}dz\Big|\notag\\
      &\lesssim \log(1+L)\|(1+|z|)\bar{U}(1,z)\|_{L^{\infty}(\mathbb{R}_{-})}\notag\\
      &+|L\xi|^{-1}\big(\|(1+|z|)\bar{U}(1,z)\|_{L^{\infty}(\mathbb{R}_{-})}+\|(1+|z|)^2\partial_z\bar{U}(1,z)\|_{L^{\infty}(\mathbb{R}_{-})}\big)\notag\\
       &\lesssim \max\{1-\log|\xi|,1\}\big(\|(1+|z|)\bar{U}(1,z)\|_{L^{\infty}(\mathbb{R}_{-})}+\|(1+|z|)^2\partial_z\bar{U}(1,z)\|_{L^{\infty}(\mathbb{R}_{-})}\big).\notag
\end{align}
   Therefore, for boundary conditions on $r=1$, combining the above estimate with Lemma \ref{lemma.nonzero divergence}, we can verify that 
 \begin{equation}
     \|(0,w\partial_r\phi_3,u_z\partial_r\phi_3)\|_{Z}+\|(0,0,\bar{U}_z)\|_{Z}\lesssim_{\zeta,R} \|v\|_{W^{2,2}(\mathbb{R}_{1,-}^2\cap\textrm{supp}\widetilde{\nabla}\phi_3)}.
 \end{equation}
For the terms on the right-hand side of \eqref{transformedomegapsi3}, noticing that $\bar{\omega}_1$ and $\bar{\psi}_1$ are odd in $z$, we have
\begin{align}
&\big((-(\zeta')^2\partial_z^2+2\zeta'\partial_r\partial_z+\zeta''\partial_z+r^{-1}\zeta'\partial_z)\bar{\omega}_1\big)^o\notag\\
&=-(\zeta')^2\partial_z^2(\bar{\omega}_1^o)-2(\zeta')^2\partial_z(\bar{w}_1(r,0^-)\delta_{z=0})+(2\zeta'\partial_r\partial_z+\zeta''\partial_z+r^{-1}\zeta'\partial_z)(\bar{\omega}_1^e)\notag\\
&=-(\zeta')^2\partial_z^2(\bar{\omega}_1^o)+(2\zeta'\partial_r\partial_z+\zeta''\partial_z+r^{-1}\zeta'\partial_z)(\bar{\omega}_1^e),\notag
\end{align}
and
\begin{align}
&\big((-(\zeta')^2\partial_z^2+2\zeta'\partial_r\partial_z+\zeta''\partial_z+r^{-1}\zeta'\partial_z)\bar{\psi}_1\big)^o\notag\\
&=-(\zeta')^2\partial_z^2(\bar{\psi}_1^o)-2(\zeta')^2\partial_z(\bar{\psi}_1(r,0^-)\delta_{z=0})+(2\zeta'\partial_r\partial_z+\zeta''\partial_z+r^{-1}\zeta'\partial_z)(\bar{\psi}_1^e)\notag\\
&=-(\zeta')^2\partial_z^2(\bar{\psi}_1^o)+(2\zeta'\partial_r\partial_z+\zeta''\partial_z+r^{-1}\zeta'\partial_z)(\bar{\psi}_1^e).\notag
   \end{align}  
Moreover,
\begin{align}
     \phi_3f_r&=(\phi_3u_{r,0}\partial_r+\phi_3u_{z,0}\partial_z-\zeta'\phi_3u_{r,0}\partial_z)(\phi_3u_{r,0})\notag\\
     &+\big(\phi_3u_{r,0}\partial_r+\phi_3u_{z,0}\partial_z-\zeta'\phi_3u_{r,0}\partial_z\big)\big((1-\phi_3)u_{r,0}\big)\notag\\
     &-r^{-1}\phi_3^2w_0^2-r^{-1}\phi_3(1-\phi_3)w_0^2-2\bar{a} r^{-2}\phi_3w_0,\notag
     \end{align}
       \begin{align}
      \phi_3f_{\theta}&=(\phi_3u_{r,0}\partial_r+\phi_3u_{z,0}\partial_z-\zeta'\phi_3u_{r,0}\partial_z+r^{-1}\phi_3u_{r,0})(\phi_3w_0)\notag\\
      &+\big(\phi_3u_{r,0}\partial_r+\phi_3u_{z,0}\partial_z-\zeta'\phi_3u_{r,0}\partial_z+r^{-1}\phi_3u_{r,0}\big)\big((1-\phi_3)w_0\big),\notag
 \end{align}
     \begin{align}
      \phi_3f_z&=(\phi_3u_{r,0}\partial_r+\phi_3u_{z,0}\partial_z-\zeta'\phi_3u_{r,0}\partial_z)(\phi_3u_{z,0})\notag\\
      &+\big(\phi_3u_{r,0}\partial_r+\phi_3u_{z,0}\partial_z-\zeta'\phi_3u_{r,0}\partial_z\big)\big((1-\phi_3)u_{z,0}\big),\notag
 \end{align}
and
    \begin{equation}
     (\partial_z\mathcal{R}_1-\partial_r\mathcal{R}_3+\zeta'\partial_z\mathcal{R}_3)^o= \partial_z(\mathcal{R}_1^e)-\partial_r\mathcal{R}_3^o+\zeta'\partial_z(\mathcal{R}_3^e).\notag
 \end{equation}
 Thus, we take \[\widetilde f_r=\big((\phi_3u_{r,0}\partial_r+\phi_3u_{z,0}\partial_z)(\phi_3u_{r,0})-r^{-1}\phi_3^2w_0^2-2\bar{a}r^{-2}\phi_3w_0\big)^e,\] 
 \[\widetilde f_{\theta}=\big((\phi_3u_{r,0}\partial_r+\phi_3u_{z,0}\partial_z+r^{-1}\phi_3u_{r,0})(\phi_3w_0)\big)^e,\]
 \[\widetilde f_z=\big((\phi_3u_{r,0}\partial_r+\phi_3u_{z,0}\partial_z)(\phi_3u_{z,0})\big)^o,\]
 as the $f_r$, $f_{\theta}$ and $f_z$ in Lemma \ref{simple}. For $S_i$ in Lemma \ref{simple}, we take
 \begin{align}
     S_1&=\Big(-\zeta'\phi_3u_{r,0}\partial_z(\phi_3u_{r,0})+\big(\phi_3u_{r,0}\partial_r+\phi_3u_{z,0}\partial_z-\zeta'\phi_3u_{r,0}\partial_z\big)\big((1-\phi_3)u_{r,0}\big)\Big)^e\notag\\
     &-r^{-1}\phi_3^e(1-\phi_3^e)(w_0^e)^2-(\zeta')^2\partial_z\bar{\omega}_1+(2\zeta'\partial_r+\zeta''+r^{-1}\zeta')(\bar{\omega}_1^e)+\mathcal{R}_1^e+\zeta'\mathcal{R}_3^e,\notag
 \end{align}
 \begin{align}
 S_2=-\Big(-\zeta'\phi_3u_{r,0}\partial_z(\phi_3u_{z,0})+\big(\phi_3u_{r,0}\partial_r+\phi_3u_{z,0}\partial_z-\zeta'\phi_3u_{r,0}\partial_z\big)\big((1-\phi_3)u_{z,0}\big)\Big)^o-\mathcal{R}_3^o, \notag   
 \end{align}
 \begin{align}
S_3&=\Big(-\zeta'\phi_3u_{r,0}\partial_z(\phi_3w_0)+\big(\phi_3u_{r,0}\partial_r+\phi_3u_{z,0}\partial_z-\zeta'\phi_3u_{r,0}\partial_z+r^{-1}\phi_3u_{r,0}\big)\big((1-\phi_3)w_0\big)\Big)^e\notag\\
&+\big((-(\zeta')^2\partial_z^2+2\zeta'\partial_r\partial_z+\zeta''\partial_z+r^{-1}\zeta'\partial_z)\bar{w}_1+\mathcal{R}_2\big)^e,\notag\end{align}
\begin{align}
S_4=-(\zeta')^2\partial_z\bar{\psi}_1+(2\zeta'\partial_r+\zeta''+r^{-1}\zeta')(\bar{\psi}_1^e),\notag  
\end{align}
and
 \[
 S_{4,2}(r)=-|\zeta'(r)|^2h(r)-4\zeta'(r)\partial_r\partial_z\bar{\psi}_1(r,0^-)-2\zeta''(r)\partial_z\bar{\psi}_1(r,0^-)-2r^{-1}\zeta'(r)\partial_z\bar{\psi}_1(r,0^-).    
\]
  Here $h(r)\delta_{z=0}$ is contributed by $\partial_z^3\bar{\psi}_1$. The iteration argument for $\widetilde{\nabla}^2\partial_z\bar{\psi}_1$ is based on \eqref{est.nabla3psi}. At the end of the iteration, we can obtain
  \begin{equation}
 h(r)=-\big(1+|\zeta'(r)|^2\big)^{-1}\big(4\zeta'(r)\partial_r\partial_z\bar{\psi}_1(r,0^-)+2\zeta''(r)\partial_z\bar{\psi}_1(r,0^-)+2r^{-1}\zeta'(r)\partial_z\bar{\psi}_1(r,0^-)\big).\label{partialz3psi}
 \end{equation}
 It is easy to check that $S_i$ satisfy the assumptions in Lemma \ref{right}, except \[\|r^{\frac{5}{2}}\widehat{\mathcal{R}_3^o}\|_{L_r^{\infty}L_{\xi}^{\infty}(\mathbb{R}_1^2)}.\] 
 To see this, we recall that the components of $\bar{U}$ in $\mathcal{R}_3^o$ is 
 \[r^{-2}\bar{U}_z-r^{-1}\partial_z\bar{U}_r.\]
 Since $\bar{U}_z$ is odd in $z$ (see Remark \ref{rem.W.even}), by taking $L=|\xi|^{-1}$, we have \begin{align}
    |\widehat{\bar{U}_z}(r,\xi)|
    &=\Big|\int_{\mathbb{R}}\bar{U}_z(r,z)e^{-iz\xi}dz\Big|\notag\\
    &=2\Big|\int_0^{\infty}\chi_{L}\bar{U}(r,z)\sin(z\xi)dz+\int_0^{\infty}(1-\chi_{L})\bar{U}_z(r,z)\sin(z\xi)dz\Big|\notag\\
    &\lesssim \int_0^L\frac{|z\xi|}{1+|z|}dz\|(1+|z|)\bar{U}_z(r,z)\|_{L_z^{\infty}(\mathbb{R})}+\Big|\int_{\mathbb{R}}\partial_z\big((1-\chi_{L})\bar{U}_z(r,z)\big)\xi^{-1}e^{-iz\xi}dz\Big|\notag\\
      &\lesssim L|\xi|\|(1+|z|)\bar{U}_z(r,z)\|_{L_z^{\infty}(\mathbb{R})}\notag\\
      &+|L\xi|^{-1}\big(\|(1+|z|)\bar{U}_z(r,z)\|_{L_z^{\infty}(\mathbb{R})}+\|(1+|z|)^2\partial_z\bar{U}_z(r,z)\|_{L_z^{\infty}(\mathbb{R})}\big)\notag\\
       &\lesssim \|(1+|z|)\bar{U}_z(r,z)\|_{L_z^{\infty}(\mathbb{R})}+\|(1+|z|)^2\partial_z\bar{U}_z(r,z)\|_{L_z^{\infty}(\mathbb{R})}.\notag
\end{align}
Thus, \[\|r^{3-\varepsilon}\widehat{\mathcal{R}_3^o}(r,\xi)\|_{L_r^{\infty}L_{\xi}^{\infty}(\mathbb{R}_1^2)}<\infty,\quad \textrm{for any}\quad \varepsilon>0.\]
Let $J_p (S_1,S_2,S_3,S_4)$ be the quantity defined in Lemma \ref{simple}. 
We can verify that $J_p(S_1,S_2,S_3,S_4)\lesssim R^{-\frac{1}{4}}$, which indicates that $J_p(S_1,S_2,S_3,S_4)$ is sufficiently small with $R$ sufficiently large.
  For $g$ in Lemma \ref{simple}, since
  \[\partial_ru_{r,0}-\zeta'\partial_zu_{r,0}+r^{-1}u_{r,0}+\partial_zu_{z,0}=0\quad \textrm{in}\quad \mathbb{R}_{1,-}^2,\]
  we obtain
  \begin{align}
g&=\partial_r(\phi_3u_{r,0})+r^{-1}\phi_3u_{r,0}+\partial_z(\phi_3u_{z,0})\notag\\
&=u_{r,0}\partial_r\phi_3+u_{z,0}\partial_z\phi_3+\zeta'\phi_3\partial_zu_{r,0}\quad  \textrm{in}\quad \mathbb{R}_{1,-}^2.\notag
  \end{align}
Although now we only have $g$ and $v_0$ in $\mathbb{R}_{1,-}^2$, we can still apply Lemma \ref{simple}. Indeed, we only need to use the divergence condition in \eqref{M1-int} and \eqref{FP1}. Since
\begin{align}
\partial_r\widetilde{f}_z&=\partial_r\big(\partial_r(\phi_3u_{r,0}\phi_3u_{z,0})+r^{-1}\phi_3u_{r,0}\phi_3u_{z,0}+2\phi_3u_{z,0}\partial_z(\phi_3u_{z,0})-g\phi_3u_{z,0}\big)^o\notag\\
&=\partial_r\big(\partial_r(\phi_3u_{r,0}\phi_3u_{z,0})+r^{-1}\phi_3u_{r,0}\phi_3u_{z,0}-g\phi_3u_{z,0}\big)^o+\partial_r\partial_z\big((\phi_3^2u_{z,0}^2)^e\big),\notag
\end{align}
and
\begin{align}
&\partial_r\widetilde{f}_z-\partial_z\widetilde f_r\notag\\
&=\big(-\phi_3u_{r,0}\widetilde{\Delta}(\phi_3u_{z,0})+\phi_3u_{z,0}\widetilde{\Delta}(\phi_3u_{r,0})\big)^o\notag\\
&+\Big(P_1\big(\widetilde{\nabla}(\phi_3v_0)\otimes\widetilde{\nabla}(\phi_3v_0),r^{-1}(\phi_3v_0)\otimes \widetilde{\nabla}(\phi_3v_0),r^{-2}(\phi_3v_0)\otimes(\phi_3v_0),\bar{a}r^{-2}\partial_z(\phi_3w_0)\big)\Big)^o\notag\\
&+\Big(P_2\big(\widetilde{\nabla}g\otimes(\phi_3v_0)\big)\Big)^o,\notag
\end{align}
the same arguments still apply. Thus, we obtain 
  \begin{align}
       \|\bar{v}_1\|_{X(\mathbb{R}_1^2)}
        &\lesssim \|v_0\|_{X(\mathbb{R}_{1,-}^2\cap \textrm{supp}\phi_3)}\|v_0\|_{\mathcal{X}_1(\mathbb{R}_{1,-}^2\cap \textrm{supp}\phi_3)}+|\bar{a}| \|r^{\frac{1}{2}}w_0\|_{L_r^{\infty}L_z^2(\mathbb{R}_{1,-}^2\cap \textrm{supp}\phi_3)}\notag\\
    &+ |\bar{a}| \|r^{\frac{3}{2}}\widetilde{\nabla}w_0\|_{L_r^{\infty}L_z^2(\mathbb{R}_{1,-}^2\cap \textrm{supp}\phi_3)}+\|(\varepsilon_r^e,\varepsilon_w^e,\varepsilon_z^o)\|_{Z}+\|v\|_{W^{2,2}(\mathbb{R}_{1,-}^2\cap \textrm{supp}\widetilde{\nabla}\phi_3)}.\notag
  \end{align}

For the rest estimates, we first define the smooth cut-off function $\chi_2$ such that
\[\chi_2(r)=0 \quad \textrm{on}\quad (1,3/2),\quad\textrm{and}\quad \chi_2(r)=1 \quad \textrm{on}\quad (2,\infty).\]
By \eqref{uuomega} and \eqref{est.nablaomega.LinftyLp}, we obtain 
   \begin{align}
       &\|r^{\frac{5}{2}}\widetilde{\Delta}\bar{u}_1\|_{L_r^{\infty}L_z^2(\Omega)}+\|r^{3-\frac{1}{p}}\chi_2\widetilde{\Delta}\bar{u}_1\|_{L_r^{\infty}L_z^p(\Omega)}\notag\\
   &\lesssim_{p,\zeta,R} \|v_0\|_{X(\mathbb{R}_{1,-}^2\cap \textrm{supp}\phi_3)}\|v_0\|_{\mathcal{X}_1(\mathbb{R}_{1,-}^2\cap \textrm{supp}\phi_3)}+|\bar{a}| \|r^{\frac{1}{2}}w_0\|_{L_r^{\infty}L_z^2(\mathbb{R}_{1,-}^2\cap \textrm{supp}\phi_3)}\notag\\
    &+ |\bar{a}| \|r^{\frac{3}{2}}\widetilde{\nabla}w_0\|_{L_r^{\infty}L_z^2(\mathbb{R}_{1,-}^2\cap \textrm{supp}\phi_3)}+\|(\varepsilon_r^e,\varepsilon_w^e,\varepsilon_z^o)\|_{Z}+\|v\|_{W^{2,2}(\mathbb{R}_{1,-}^2\cap \textrm{supp}\widetilde{\nabla}\phi_3)}.\label{Deltau}
   \end{align}
Combining \eqref{Deltau} with \eqref{r=1uwq}, we obtain
  \begin{align}
       &\|r^{\frac{5}{2}}\widetilde{\nabla}\bar{q}_1\|_{L_r^{\infty}L_z^2(\Omega)}+\|r^{3-\frac{1}{p}}\chi_2\widetilde{\nabla}\bar{q}_1\|_{L_r^{\infty}L_z^p(\Omega)}\notag\\
     &\lesssim_{p,\zeta,R} \|v_0\|_{X(\mathbb{R}_{1,-}^2\cap \textrm{supp}\phi_3)}\|v_0\|_{\mathcal{X}_1(\mathbb{R}_{1,-}^2\cap \textrm{supp}\phi_3)}+|\bar{a}| \|r^{\frac{1}{2}}w_0\|_{L_r^{\infty}L_z^2(\mathbb{R}_{1,-}^2\cap \textrm{supp}\phi_3)}\notag\\
    &+ |\bar{a}| \|r^{\frac{3}{2}}\widetilde{\nabla}w_0\|_{L_r^{\infty}L_z^2(\mathbb{R}_{1,-}^2\cap \textrm{supp}\phi_3)}+\|(\varepsilon_r^e,\varepsilon_w^e,\varepsilon_z^o)\|_{Z}+\|v\|_{W^{2,2}(\mathbb{R}_{1,-}^2\cap \textrm{supp}\widetilde{\nabla}\phi_3)}.\notag
  \end{align}
For $(\bar{r},\bar{z})\in \mathbb{R}_{1,-}^2$ and $(r,z)\in\Omega$, we have $\partial_{\bar{z}}\bar{q}_1=\partial_z\bar{q}_1$ and $\partial_{\bar{r}}\bar{q}_1=\partial_r\bar{q}_1+\zeta'\partial_z\bar{q}_1$. Therefore,   
\[\|r^{\frac{5}{2}}\partial_{\bar{r}}\bar{q}_1\|_{L_r^{\infty}L_z^2(\mathbb{R}_{1,-}^2)}+\|r^{\frac{5}{2}}\partial_{\bar{z}}\bar{q}_1\|_{L_r^{\infty}L_z^2(\mathbb{R}_{1,-}^2)}\lesssim_{\zeta} \|r^{\frac{5}{2}}\partial_r\bar{q}_1\|_{L_r^{\infty}L_z^2(\Omega)}+\|r^{\frac{5}{2}}\partial_z\bar{q}_1\|_{L_r^{\infty}L_z^2(\Omega)}.
 \]
It should be emphasized that the derivatives are taken with respect to the variables determined by the associated domain. For example, when we write $\|r^{\frac{5}{2}}\widetilde{\nabla}\bar{q}_1\|_{L_r^{\infty}L_z^2(\mathbb{R}_{1,-}^2)}$, it is always understood that the derivatives are with respect to $(\bar{r},\bar{z})\in\mathbb{R}_{1,-}^2$. Thus,
\[
\|r^{\frac{3}{2}}\bar{q}_1\|_{L_r^{\infty}L_z^2(\mathbb{R}_{1,-}^2)}\lesssim \Big\|r^{\frac{3}{2}}\int_r^{\infty}\|\partial_s\bar{q}_1(s,z)\|_{L_z^2(\mathbb{R}_-)}ds\Big\|_{L_r^{\infty}(1,\infty)}
       \lesssim \|r^{\frac{5}{2}}\partial_r \bar{q}_1\|_{L_r^{\infty}L_z^2(\mathbb{R}_{1,-}^2)},\notag
 \]
  \[
\bar{q}_1^2(r,z)\leq 2\int_{-\infty}^z \bar{q}_1(r,t)\partial_t\bar{q}_1(r,t)dt \lesssim  r^{-4}\|r^{\frac{3}{2}}\bar{q}_1\|_{L_r^{\infty}L_z^2(\mathbb{R}_{1,-}^2)}\|r^{\frac{5}{2}}\widetilde{\nabla}\bar{q}_1\|_{L_r^{\infty}L_z^2(\mathbb{R}_{1,-}^2)},
        \notag
 \]
 and
\[\sup_{s>2}s^2\|\widetilde{\nabla}\bar{q}_1\|_{L^p((s,s+1)\times\mathbb{R}_{-})}\lesssim_{p,\zeta,R} \|r^{3-\frac{1}{p}}\chi_2\widetilde{\nabla}\bar{q}_1\|_{L_r^{\infty}L_z^p(\Omega)}.\]
Moreover, by using \[\partial_{\bar{r}}^2+\partial_{\bar{z}}^2+(\zeta')^2\partial_{\bar{z}}^2-2\zeta'\partial_{\bar{r}}\partial_{\bar{z}}-\zeta''\partial_{\bar{z}}=\partial_r^2+\partial_z^2,\]
we obtain
  \begin{align}
      \sup_{s>1}s^{\frac{5}{2}}\|\widetilde{\Delta}\bar{u}_1\|_{L^2((s,s+1)\times\mathbb{R}_{-})}&\lesssim_{p,\zeta,R} \sup_{s>1}s^{\frac{5}{2}}\|(\widetilde{\Delta}+(\zeta')^2\partial_z^2-2\zeta'\partial_r\partial_z-\zeta''\partial_z)\bar{u}_1\|_{L^2((s,s+1)\times\mathbb{R}_{-})}\notag\\
       &+\sup_{s>1}s^{\frac{5}{2}}\|(-(\zeta')^2\partial_z^2+2\zeta'\partial_r\partial_z+\zeta''\partial_z)\bar{u}_1\|_{L^2((s,s+1)\times\mathbb{R}_{-})}\notag\\
       &\lesssim_{p,\zeta,R}\|r^{\frac{5}{2}}\widetilde{\Delta}\bar{u}_1\|_{L_r^{\infty}L_z^2(\Omega)}+\|\bar{v}_1\|_{X(\mathbb{R}_{1,-}^2)}+\|r\widetilde{\nabla}^2\bar{u}_1\|_{L^2(\mathbb{R}_{1,-}^2)}.\label{s5/2Deltau}
       \end{align}
Now we need to estimate $\widetilde{\nabla}^2\bar{u}_1$. Let $\bar{\psi}_1=\psi_{reg}+\psi_{\delta}$, where $\partial_z\psi_{\delta}=m$ in \eqref{est.nabla3psi}. Since
\[\widetilde{\Delta}(r^{\alpha}\partial_z\psi_{reg})=r^{\alpha}\widetilde{\Delta}(\partial_z\psi_{reg})+\textrm{lower-order terms},\]
by using \eqref{est.r5/2nablaomega}, \eqref{est.nablaomega.LinftyLp} and the classical regularity theory, we obtain
\begin{align}
&\|r\widetilde{\nabla}^2\partial_z\psi_{reg}\|_{L^2(\mathbb{R}_{1,-}^2)}+\|r^2\chi_2\widetilde{\nabla}^2\partial_z\psi_{reg}\|_{L^p(\mathbb{R}_{1,-}^2)}\notag\\
 &\lesssim_{p,\zeta,R} \|v_0\|_{X(\mathbb{R}_{1,-}^2\cap \textrm{supp}\phi_3)}\|v_0\|_{\mathcal{X}_1(\mathbb{R}_{1,-}^2\cap \textrm{supp}\phi_3)}+|\bar{a}| \|r^{\frac{1}{2}}w_0\|_{L_r^{\infty}L_z^2(\mathbb{R}_{1,-}^2\cap \textrm{supp}\phi_3)}\notag\\
    &+ |\bar{a}| \|r^{\frac{3}{2}}\widetilde{\nabla}w_0\|_{L_r^{\infty}L_z^2(\mathbb{R}_{1,-}^2\cap \textrm{supp}\phi_3)}+\|(\varepsilon_r^e,\varepsilon_w^e,\varepsilon_z^o)\|_{Z}+\|v\|_{W^{2,2}(\mathbb{R}_{1,-}^2\cap \textrm{supp}\widetilde{\nabla}\phi_3)}.\notag
\end{align}
Combining this and \eqref{est.nabla3psi}, we obtain
\begin{align}
&\|r\widetilde{\nabla}^2\partial_z\bar{\psi}_1\|_{L^2(\mathbb{R}_{1,-}^2)}+\|r^2\chi_2\widetilde{\nabla}^2\partial_z\bar{\psi}_1\|_{L^p(\mathbb{R}_{1,-}^2)}\notag\\
     &\lesssim_{p,\zeta,R} \|v_0\|_{X(\mathbb{R}_{1,-}^2\cap \textrm{supp}\phi_3)}\|v_0\|_{\mathcal{X}_1(\mathbb{R}_{1,-}^2\cap \textrm{supp}\phi_3)}+|\bar{a}| \|r^{\frac{1}{2}}w_0\|_{L_r^{\infty}L_z^2(\mathbb{R}_{1,-}^2\cap \textrm{supp}\phi_3)}\notag\\
    &+ |\bar{a}| \|r^{\frac{3}{2}}\widetilde{\nabla}w_0\|_{L_r^{\infty}L_z^2(\mathbb{R}_{1,-}^2\cap \textrm{supp}\phi_3)}+\|(\varepsilon_r^e,\varepsilon_w^e,\varepsilon_z^o)\|_{Z}+\|v\|_{W^{2,2}(\mathbb{R}_{1,-}^2\cap \textrm{supp}\widetilde{\nabla}\phi_3)}.\label{est.nabla2partialzpsi.L2L8}
\end{align}
Thus, we obtain the estimates for $\widetilde{\nabla}^2\bar{u}_{r,1}$ and $\widetilde{\nabla}\partial_z\bar{u}_{z,1}$. For $\partial_r^2\bar{u}_{z,1}$, we have 
\begin{align}
&\|r\partial_r^2\bar{u}_{z,1}\|_{L^2(\mathbb{R}_{1,-}^2)}+\|r^2\chi_2\partial_r^2\bar{u}_{z,1}\|_{L^p(\mathbb{R}_{1,-}^2)}\notag\\
&\lesssim_{p,\zeta,R}\|r\widetilde{\Delta}\bar{u}_{z,1}\|_{L^2(\mathbb{R}_{1,-}^2)}+\|r\widetilde{\nabla}\partial_z\bar{u}_{z,1}\|_{L^2(\mathbb{R}_{1,-}^2)}+\|r^2\chi_2\widetilde{\Delta}\bar{u}_{z,1}\|_{L^p(\mathbb{R}_{1,-}^2)}+\|r^2\chi_2\widetilde{\nabla}\partial_z\bar{u}_{z,1}\|_{ L^p(\mathbb{R}_{1,-}^2)}\notag\\
&\lesssim_{p,\zeta,R} \|r(\widetilde{\Delta}+(\zeta')^2\partial_z^2-2\zeta'\partial_r\partial_z-\zeta''\partial_z)\bar{u}_{z,1}\|_{L^2(\mathbb{R}_{1,-}^2)}+\|r(-(\zeta')^2\partial_z^2+2\zeta'\partial_r\partial_z+\zeta''\partial_z)\bar{u}_{z,1}\|_{L^2(\mathbb{R}_{1,-}^2)}\notag\\
&+\|r^2\chi_2(\widetilde{\Delta}+(\zeta')^2\partial_z^2-2\zeta'\partial_r\partial_z-\zeta''\partial_z)\bar{u}_{z,1}\|_{L^p(\mathbb{R}_{1,-}^2)}+\|r^2\chi_2(-(\zeta')^2\partial_z^2+2\zeta'\partial_r\partial_z+\zeta''\partial_z)\bar{u}_{z,1}\|_{L^p(\mathbb{R}_{1,-}^2)}\notag\\
&+\|r\widetilde{\nabla}\partial_z\bar{u}_{z,1}\|_{L^2(\mathbb{R}_{1,-}^2)}+\|r^2\chi_2\widetilde{\nabla}\partial_z\bar{u}_{z,1}\|_{L^p(\mathbb{R}_{1,-}^2)}\notag\\
&\lesssim_{p,\zeta,R}\|r\widetilde{\Delta}\bar{u}_{z,1}\|_{L^2(\Omega)}+\|r^2\chi_2\widetilde{\Delta}\bar{u}_{z,1}\|_{L^p(\Omega)}+\|r\widetilde{\nabla}\partial_z\bar{u}_{z,1}\|_{L^2(\mathbb{R}_{1,-}^2)}+\|r^2\chi_2\widetilde{\nabla}\partial_z\bar{u}_{z,1}\|_{L^p(\mathbb{R}_{1,-}^2)}\notag\\
&+\|\bar{v}_1\|_{X(\mathbb{R}_{1,-}^2)}.\label{est.partialr2uz}
\end{align}
Here, we used \[\partial_{\bar{r}}^2+\partial_{\bar{z}}^2+(\zeta')^2\partial_{\bar{z}}^2-2\zeta'\partial_{\bar{r}}\partial_{\bar{z}}-\zeta''\partial_{\bar{z}}=\partial_r^2+\partial_z^2.\]
Combining \eqref{Deltau} - \eqref{est.partialr2uz}, we obtain the desired second-order estimates for $\bar{u}_1$. The second-order estimates for $\bar{w}_1$ can be obtained by analogous arguments, and are therefore omitted here. Finally, since \[\sup_{s>2}s^2\|\widetilde{\nabla}\bar{v}_1(r,\zeta(r))\|_{W^{1-1/p,p}((s,s+1))}\lesssim_p \|r^2\chi_2\widetilde{\nabla}^2\bar{v}_1\|_{L^p(\mathbb{R}_{1,-}^2)}+\|r^2\widetilde{\nabla}\bar{v}_1\|_{L^{\infty}(\mathbb{R}_{1,-}^2)},\]
and 
\[\sup_{s>2}s^2\|\bar{q}_1(r,\zeta(r))\|_{W^{1-1/p,p}((s,s+1))}\lesssim_p \|r^2\chi_2\widetilde{\nabla}\bar{q}_1\|_{L^p(\mathbb{R}_{1,-}^2)}+\|r^2\bar{q}_1\|_{L^{\infty}(\mathbb{R}_{1,-}^2)},\]
the proof is complete.
\end{proof}
\begin{rem}
 The  term  $v$ on the right-hand side of \eqref{XX2} arises from $\mathcal{R}_i$ and from the boundary conditions.
\end{rem}

We notice that the solution in Lemma \ref{right} may not satisfy the boundary conditions at $z=0$ in \eqref{transformed}, therefore we study the following correction equations \eqref{correct} in the lower half-space $\mathbb{R}_{-}^3=\{(x',z) ~|~x'=(x_1,x_2)\in\mathbb{R}^2,z<0\}$. We will write $R$ for $R_0$ again to simplify the notation. Considering 
 \begin{equation}
   \mathcal{B}=\begin{pmatrix}
    1&0&-\partial_{x_1}\zeta\\
    0&1&-\partial_{x_2}\zeta\\
    0&0&1
\end{pmatrix},
\end{equation}
for $\bar{v}_2=\bar{v}_{x_1,2}e_{x_1}+\bar{v}_{x_2,2}e_{x_2}+\bar{v}_{z,2}e_z=\bar{u}_{r,2}e_r+\bar{w}_2 e_{\theta}+\bar{u}_{z,2} e_z$, we have
\begin{equation}
    \begin{cases}
        (\Delta+(\zeta')^2\partial_z^2-2\nabla'\zeta\cdot\nabla'\partial_{z}-\Delta'\zeta\partial_z)\bar{v}_2-\nabla\bar{q}_2+\partial_z\bar{q}_2\nabla\zeta=0 \quad \textrm{in}\quad\mathbb{R}_{-}^3,\\
        (\mathcal{B}\nabla)\cdot \bar{v}_2=0 \quad \textrm{in}\quad\mathbb{R}_{-}^3,\\
        -\zeta'\bar{u}_{r,2}+\bar{u}_{z,2}=\zeta'\bar{U}_r+\zeta'\bar{u}_{r,1}-\bar{u}_{z,1} \quad \textrm{on}\quad\partial\mathbb{R}_{-}^3,\\
    \partial_z\bar{u}_{x_1,2}+\partial_{x_1}\bar{u}_{z,2}=\mathcal{R}_{x_1}\quad \textrm{on}\quad\partial\mathbb{R}_{-}^3.\\
\partial_z\bar{u}_{x_2,2}+\partial_{x_2}\bar{u}_{z,2}=\mathcal{R}_{x_2}  \quad \textrm{on}\quad\partial\mathbb{R}_{-}^3.\label{correct}
    \end{cases}
\end{equation}
Here $\nabla'=\partial_{x_1}e_{x_1}+\partial_{x_2}e_{x_2}$, $\Delta'=\partial_{x_1}^2+\partial_{x_2}^2$, and $\bar{v}_1=\bar{u}_{r,1}e_r+\bar{w}_1e_{\theta}+\bar{u}_{z,1}e_z$ is the solution in \eqref{transformedomegapsi3}. Moreover, $\mathcal{R}=\mathcal{R}_{x_1}e_{x_1}+\mathcal{R}_{x_2}e_{x_2}$ is a linear polynomial in the components of $\partial_z\bar{u}_{x_1,1}$, $\partial_z\bar{u}_{x_2,1}$, $\nabla'\bar{u}_{z,1}$, $\bar{a} r^{-2}\zeta'\phi_3$, $v\nabla\phi_3$, $\zeta'\nabla\bar{v}_1$, $\zeta'\nabla \bar{v}_2$ and $\zeta'\nabla\bar{U}$. It should be emphasized that the term $\bar{a} r^{-2}\zeta'\phi_3$ in $\mathcal{R}$ arises from $\bar{a} r^{-1}=u_\theta-w$, and the given boundary data such as $\bar{a} r^{-2}\zeta'\phi_3$, $v\nabla\phi_3$, and $\zeta'\nabla\bar{U}$ appear only for the first round of the iteration of $(\bar{v}_2,\bar{q}_2)$, and they do not appear in the latter round of the iteration. As we argued earlier, $\zeta(r)$ can be naturally extended by setting $\zeta=0$ on $0\leq |r|\leq R$, for some sufficiently large $R$. As we argued in Lemma  \ref{right}, since $\bar{w}_1$ is even in $z$ and $\bar{w}_1\in W^{2,2}_{loc}(\mathbb{R}_1^2)$, we have \[\partial_z\bar{w}_1(x',0)=0 \quad \textrm{for} \quad  x'\in\mathbb{R}^2.\] Since $\bar{\psi}_1$ is odd in $z$ and $\bar{u}_{z,1}=-\partial_r\bar{\psi}_1-r^{-1}\bar{\psi}_1+\zeta'\partial_z\bar{\psi}_1$, we have
\[\nabla'\bar{u}_{z,1}(x',0)=0 \quad \textrm{for} \quad  |x'|\leq R.\] 
Also, as argued in Lemma  \ref{right} and in \eqref{partialz3psi}, we have $\partial_z\bar{u}_{r,1}=\partial_z^2\bar{\psi}_1$ and
\[
2\partial_z^2\bar{\psi}_1(r,0^-)=\big(1+\zeta'(r)^2\big)^{-1}\big(4\zeta'(r)\partial_r\partial_z\bar{\psi}_1(r,0^-)+2\zeta''(r)\partial_z\bar{\psi}_1(r,0^-)+2r^{-1}\zeta'(r)\partial_z\bar{\psi}_1(r,0^-)\big),
 \]
 which indicates that 
 \[\partial_z\bar{u}_{r,1}(x',0^-)=0 \quad \textrm{for} \quad |x'|\leq R.\]
 Therefore, 
 \[\mathcal{R}(x')=0\quad \textrm{for} \quad |x'|\leq R.\]
Once again, we solve the following equations below instead of \eqref{correct}.
\begin{equation}
    \begin{cases}
        \Delta \bar{v}_2-\nabla \bar{q}_2=0  \quad \textrm{in}\quad\mathbb{R}_{-}^3,\\
        \nabla\cdot \bar{v}_2=0 \quad \textrm{in}\quad\mathbb{R}_{-}^3, \\
        -\zeta'\bar{u}_{r,2}+\bar{u}_{z,2}=\zeta'\bar{U}_r+\zeta'\bar{u}_{r,1}-\bar{u}_{z,1}\quad \textrm{on}\quad\partial\mathbb{R}_{-}^3,\\
  \partial_z\bar{v}_{x_1,2}+\partial_{x_1}\bar{v}_{z,2}=\mathcal{R}_{x_1}\quad \textrm{on}\quad\partial\mathbb{R}_{-}^3.\\
\partial_z\bar{v}_{x_2,2}+\partial_{x_2}\bar{v}_{z,2}=\mathcal{R}_{x_2}  \quad \textrm{on}\quad\partial\mathbb{R}_{-}^3.
       \label{correctlower}
    \end{cases}
\end{equation}
Since $\nabla\cdot \bar{v}_2=0$ in $\mathbb{R}_{-}^3$, we have $\Delta \bar{q}_2=0$ in $\mathbb{R}_{-}^3$, which implies that 
\begin{equation}
    \Delta(\Delta \bar{v}_2)=0\quad \textrm{in} \quad \mathbb{R}_{-}^3.\label{deltadelta}
\end{equation}
Differentiating the fourth line of \eqref{correctlower} with respect to $x_1$ and the fifth line with respect to $x_2$, we derive 
\begin{equation}
    (\Delta'-\partial_z^2)\bar{v}_{z,2}=\nabla'\cdot \mathcal{R} \quad \textrm{on} \quad \partial\mathbb{R}_{-}^3.\label{delta'-partialz2}
\end{equation}
Combining \eqref{deltadelta} and \eqref{delta'-partialz2}, after taking the Fourier transform, we derive 
\begin{equation}
    \begin{cases}
        (|\xi'|^2-\partial_z^2)^2\widehat{\bar{v}_{z,2}}(\xi',z)=0,\quad (\xi',z)\in\mathbb{R}^2\times\mathbb{R}_{-},\\
         (|\xi'|^2+\partial_z^2)\widehat{\bar{v}_{z,2}}(\xi',0)=-i\xi'\cdot \widehat{\mathcal{R}}, \quad \xi'\in\mathbb{R}^2. \label{fourierlowerspace}
    \end{cases}
\end{equation}
Here $\xi'=(\xi_1,\xi_2)$, $\widehat{f}(\xi')=\mathcal{F}(f)(\xi')=\int_{\mathbb{R}^2}f(x')e^{-ix'\cdot\xi'}dx'$. One can derive that
\begin{equation}
    \widehat{\bar{v}_{z,2}}(\xi',z)=e^{z|\xi'|}\widehat{G}-z|\xi'|e^{z|\xi'|}\widehat{G}-\frac{iz\xi'}{2|\xi'|}\cdot \widehat{\mathcal{R}} e^{z|\xi'|},\label{lowerspacevz}
\end{equation}
where $G(x')=\zeta'(r)\bar{U}_r(r,0)+\zeta'(r)\bar{u}_{r,2}(r,0)+\zeta'(r)\bar{u}_{r,1}(r,0)-\bar{u}_{z,1}(r,0)$ for $r=|x'|$. Since $\bar{\psi}_1$ is odd in $z$, and \[\bar{u}_{z,1}=-r^{-1}\partial_r(r\bar{\psi}_1)+\zeta'\partial_z\bar{\psi}_1=-r^{-1}\partial_r(r\bar{\psi}_1)+\zeta'\bar{u}_{r,1},\] 
we obtain $G(x')=\zeta'(r)\bar{U}_r(r,0)+\zeta'(r)\bar{u}_{r,2}(r,0)$ for $r=|x'|$. Therefore, 
\[G(x')=0\quad \textrm{for} \quad |x'|\leq R.\] Let $\delta>0$ be a small constant. Using the Poisson Kernel \begin{equation}
    \mathcal{F}^{-1}(e^{z|\xi'|})(x',z)=c\frac{z}{(z^2+|x'|^2)^{\frac{3}{2}}},\label{poisson}
\end{equation} where $c>0$ is a constant, we obtain the following estimates of $\bar{v}_{z,2}$.
\begin{align}
   |\mathcal{F}^{-1} (e^{z|\xi'|}\widehat{G})(x',z)|&\lesssim \int_{\mathbb{R}^2}\frac{z}{(z^2+|x'-y'|^2)^{\frac{3}{2}}}|G(y')| dy'\notag\\
   &\lesssim\int_{|y'|>2|x'|}\frac{z}{(z^2+|x'-y'|^2)^{\frac{3}{2}}}(1+|y'|)^{-2-\delta}(1+|y'|)^{2+\delta}|G(y')| dy'\notag\\
   &+\int_{|y'|<\frac{|x'|}{2}}\frac{z}{(z^2+|x'-y'|^2)^{\frac{3}{2}}}(1+|y'|)^{-2-\delta}(1+|y'|)^{2+\delta}|G(y')| dy'\notag\\
   &+\int_{\frac{|x'|}{2}<|y'|<2|x'|}\frac{z}{(z^2+|x'-y'|^2)^{\frac{3}{2}}}(1+|y'|)^{-2-\delta}(1+|y'|)^{2+\delta}|G(y')| dy'\notag\\
   &\lesssim_{\delta} (1+|x'|)^{-2}\sup_{y'\in\mathbb{R}^2}|(1+|y'|)^{2+\delta}G(y')|\notag\\
  & +(1+|x'|)^{-2-\delta} \int_{|y'|<3|x'|}\frac{z}{(z^2+|y'|^2)^{\frac{3}{2}}}dy'\sup_{y'\in\mathbb{R}^2}(1+|y'|)^{2+\delta}|G(y')|\notag\\
   &\lesssim_{\delta} (1+|x'|)^{-2}\sup_{y'\in\mathbb{R}^2}|(1+|y'|)^{2+\delta}G(y')|\notag\\
  & +(1+|x'|)^{-2-\delta} \int_{|y'|<3|x'|}\frac{z|y'|}{(z^2+|y'|^2)^{\frac{3}{2}}}d|y'|\sup_{y'\in\mathbb{R}^2}(1+|y'|)^{2+\delta}|G(y')|\notag\\
  &\lesssim_{\delta} (1+|x'|)^{-2}\sup_{y'\in\mathbb{R}^2}|(1+|y'|)^{2+\delta}G(y')|\label{Linftyuz1},
\end{align}
and
\begin{align}
  \|\mathcal{F}^{-1} (e^{z|\xi'|}\widehat{G})(x',z)\|_{L_z^2(\mathbb{R}_{-})}&\lesssim \int_{\mathbb{R}^2}|x'-y'|^{-\frac{3}{2}}|G(y')| dy'\notag\\
   &\lesssim\int_{|y'|>2|x'|}|x'-y'|^{-\frac{3}{2}}(1+|y'|)^{-2-\delta}(1+|y'|)^{2+\delta}|G(y')| dy'\notag\\
   &+\int_{|y'|<\frac{|x'|}{2}}|x'-y'|^{-\frac{3}{2}}(1+|y'|)^{-2-\delta}(1+|y'|)^{2+\delta}|G(y')| dy'\notag\\
   &+\int_{\frac{|x'|}{2}<|y'|<2|x'|}|x'-y'|^{-\frac{3}{2}}(1+|y'|)^{-2-\delta}(1+|y'|)^{2+\delta}|G(y')| dy'\notag\\
   &\lesssim_{\delta} (1+|x'|)^{-\frac{3}{2}}\sup_{y'\in\mathbb{R}^2}|(1+|y'|)^{2+\delta}G(y')|.\label{L2uz}
 \end{align}
 Moreover, 
 \begin{align}
   |\mathcal{F}^{-1} (e^{z|\xi'|}\widehat{G})(x',z)|&\lesssim \int_{|y'|>2}\frac{z}{(z^2+|x'-y'|^2)^{\frac{3}{2}}}|G(y')| dy'\notag\\
   &\lesssim \int_{|y'|>2}|z|^{-2}(1+|y'|)^{-2-\delta}(1+|y'|)^{2+\delta}|G(y')| dy'\notag\\
  &\lesssim_{\delta} |z|^{-2}\sup_{y'\in\mathbb{R}^2}|(1+|y'|)^{2+\delta}G(y')|\label{Linftyuz2}.
\end{align}
 Since
 \begin{equation}
     \mathcal{F}^{-1}(z|\xi'|e^{z|\xi'|})=-cz\partial_z\frac{z}{(z^2+|x'|^2)^{\frac{3}{2}}}=c\frac{-z|x'|^2+2z^3}{(z^2+|x'|^2)^{\frac{5}{2}}},\label{poisson2}
 \end{equation}
 the computation for $\widehat{G}z|\xi'|e^{z|\xi'|}$ can be carried out in the same way as \eqref{Linftyuz1}, \eqref{L2uz} and \eqref{Linftyuz2}.
 As for $\frac{iz\xi'}{2|\xi'|}\cdot \widehat{\mathcal{R}} e^{z|\xi'|}$, since
  \begin{equation}
     \mathcal{F}^{-1}(|\xi'|^{-1}e^{z|\xi'|})=c\int_z^{\infty}\frac{t}{(t^2+|x'|^2)^{\frac{3}{2}}}dt=c(z^2+|x'|^2)^{-\frac{1}{2}},\label{poisson3}
 \end{equation}
 we have 
\begin{align}
|\mathcal{F}^{-1}(\frac{iz\xi'}{2|\xi'|}\cdot \widehat{\mathcal{R}} e^{z|\xi'|})(x',z)|&\lesssim \int_{\mathbb{R}^2} \Big|\frac{z(x'-y')}{(z^2+|x'-y'|^2)^{\frac{3}{2}}} \cdot \mathcal{R}(y')\Big|dy'\notag\\
&\lesssim \int_{|y'|>2|x'|} \Big|\frac{z(x'-y')}{(z^2+|x'-y'|^2)^{\frac{3}{2}}} \cdot \mathcal{R}(y')\Big|dy'\notag\\
&+\int_{\frac{1}{2}|x'|<|y'|<2|x'|} \Big|\frac{z(x'-y') }{(z^2+|x'-y'|^2)^{\frac{3}{2}}}\cdot \mathcal{R}(y')\Big|dy'\notag\\
&+\int_{|y'|<\frac{1}{2}|x'|} \Big|\frac{z(x'-y')}{(z^2+|x'-y'|^2)^{\frac{3}{2}}}\cdot \mathcal{R}(y') \Big|dy'\notag\\
&\lesssim_{\delta} (1+|x'|)^{-1}\sup_{y'\in\mathbb{R}^2}|(1+|y'|)^{2+\delta}\mathcal{R}(y')|,
\end{align}
and
\begin{align}
\|\mathcal{F}^{-1}(\frac{iz\xi'}{2|\xi'|}\cdot \widehat{\mathcal{R}} e^{z|\xi'|})(x',z)\|_{L_z^2(\mathbb{R}_{-})}&\lesssim \int_{\mathbb{R}^2}|x'-y'|^{-\frac{1}{2}}|\mathcal{R}(y')|dy'\notag\\
&\lesssim \int_{|y'|>2|x'|} |x'-y'|^{-\frac{1}{2}}|\mathcal{R}(y')|dy'\notag\\
&+\int_{\frac{1}{2}|x'|<|y'|<2|x'|} |x'-y'|^{-\frac{1}{2}}|\mathcal{R}(y')|dy'\notag\\
&+\int_{|y'|<\frac{1}{2}|x'|} |x'-y'|^{-\frac{1}{2}}|\mathcal{R}(y')|dy'\notag\\
&\lesssim_{\delta} (1+|x'|)^{-\frac{1}{2}}\sup_{y'\in\mathbb{R}^2}|(1+|y'|)^{2+\delta}\mathcal{R}(y')|.
\end{align}
Moreover, 
\begin{align}
|\mathcal{F}^{-1}(\frac{iz\xi'}{2|\xi'|}\cdot \widehat{\mathcal{R}} e^{z|\xi'|})(x',z)|
&\lesssim \int_{|y'|>2} \Big|\frac{z(x'-y')}{(z^2+|x'-y'|^2)^{\frac{3}{2}}} \cdot \mathcal{R}(y')\Big|dy'\notag\\
&\lesssim_{\delta} |z|^{-1}\sup_{y'\in\mathbb{R}^2}|(1+|y'|)^{2+\delta}\mathcal{R}(y')|.
\end{align}
Therefore, \begin{align}
    &\|(1+|x'|)\bar{v}_{z,2}\|_{L^{\infty}(\mathbb{R}_{-}^3)}+\|(1+|x'|^{\frac{1}{2}})\bar{v}_{z,2}\|_{L_{x'}^{\infty}L_z^2(\mathbb{R}_{-}^3)}+\|(1+|z|)\bar{v}_{z,2}\|_{L^{\infty}(\mathbb{R}_{-}^3)}\notag\\
    &\lesssim_{\delta} \|(1+|x'|)^{2+\delta}G\|_{L^{\infty}(\mathbb{R}^2)}+\|(1+|x'|)^{2+\delta}\mathcal{R}\|_{L^{\infty}(\mathbb{R}^2)}.\label{vzlowerestimate}
\end{align}
For $\partial_z\bar{v}_{z,2}$, we have 
\begin{equation}
      \partial_z\widehat{\bar{v}_{z,2}}(\xi',z)=-z|\xi'|^2e^{z|\xi'|}\widehat{G}-\frac{i\xi'}{2|\xi'|}\cdot \widehat{\mathcal{R}} e^{z|\xi'|}-\frac{iz\xi'}{2}\cdot \widehat{\mathcal{R}} e^{z|\xi'|}.\label{lowerspacepartialzvz}
\end{equation}
Arguing as above, we obtain
  \begin{align}
     | \mathcal{F}^{-1}(z|\xi'|^2e^{z|\xi'|}\widehat{G})(x',z)|&\lesssim \Big|\int_{\mathbb{R}^2}\frac{z^2}{(z^2+|x'-y'|^2)^{\frac{3}{2}}}\Delta'G(y') dy'\Big|\notag\\
     &\lesssim \Big|\int_{\mathbb{R}^2}\frac{z^2(x'-y')}{(z^2+|x'-y'|^2)^{\frac{5}{2}}}\cdot\nabla'G(y') dy'\Big|\notag\\
     &\lesssim \Big|\int_{|y'|>2|x'|}\frac{z^2(x'-y')}{(z^2+|x'-y'|^2)^{\frac{5}{2}}}\cdot\nabla'G(y') dy'\Big|\notag\\
     &+ \Big|\int_{|y'|<\frac{|x'|}{2}}\frac{z^2(x'-y')}{(z^2+|x'-y'|^2)^{\frac{5}{2}}}\cdot\nabla'G(y') dy'\Big|\notag\\
     &+ \Big|\int_{\frac{|x'|}{2}<|y'|<2|x'|}\frac{z^2(x'-y')}{(z^2+|x'-y'|^2)^{\frac{5}{2}}}\cdot\nabla'G(y') dy'\Big|\notag\\
  &\lesssim_{\delta} (1+|x'|)^{-2}\sup_{y'\in\mathbb{R}^2}|(1+|y'|)^{2+\delta}\nabla'G(y')|\notag\\
  &+ \int_{\frac{|x'|}{2}<|y'|<2|x'|}\frac{z^2|x'-y'|}{(z^2+|x'-y'|^2)^{\frac{5}{2}}}|\nabla'G(y')| dy'.\label{....}
  \end{align}
  Here,
  \begin{align}
 &\int_{\frac{|x'|}{2}<|y'|<2|x'|}\frac{z^2|x'-y'|}{(z^2+|x'-y'|^2)^{\frac{5}{2}}}|\nabla'G(y')| dy'\notag\\
  &\lesssim_{\delta} (1+|x'|)^{-2-\delta}\int_{|y'|<3|x'|}\frac{z^2|y'|}{(z^2+|y'|^2)^{\frac{5}{2}}}dy'\sup_{y'\in\mathbb{R}^2}|(1+|y'|)^{2+\delta}\nabla'G(y')| \notag\\
  &\lesssim_{\delta}  (1+|x'|)^{-2-\delta}\int_{|y'|<3|x'|}\frac{z^2|y'|^2}{(z^2+|y'|^2)^{\frac{5}{2}}}d|y'|\sup_{y'\in\mathbb{R}^2}|(1+|y'|)^{2+\delta}\nabla'G(y')|\notag\\
  &\lesssim_{\delta}  (1+|x'|)^{-2-\delta}\Big(\frac{z^2|y'|}{(z^2+|y'|^2)^{\frac{3}{2}}}\Bigg|_{0}^{3|x'|}+\int_{|y'|<3|x'|}\frac{z^2}{(z^2+|y'|^2)^{\frac{3}{2}}}d|y'| \Big)  \sup_{y'\in\mathbb{R}^2}|(1+|y'|)^{2+\delta}\nabla'G(y')| \notag\\
  &\lesssim_{\delta}  (1+|x'|)^{-2-\delta}\Big(1+\int_{z^{-1}|y'|<3z^{-1}|x'|}(1+z^{-2}|y'|^2)^{-\frac{3}{2}}d(z^{-1}|y'|) \Big)  \sup_{y'\in\mathbb{R}^2}|(1+|y'|)^{2+\delta}\nabla'G(y')| \notag\\
   &\lesssim_{\delta}  (1+|x'|)^{-2-\delta}\sup_{y'\in\mathbb{R}^2}|(1+|y'|)^{2+\delta}\nabla'G(y')| . \label{.....}
 \end{align}
Relating \eqref{.....} to \eqref{....}, we obtain
\begin{equation}
    | \mathcal{F}^{-1}(z|\xi'|^2e^{z|\xi'|}\widehat{G})(x',z)|\lesssim_{\delta}(1+|x'|)^{-2}\sup_{y'\in\mathbb{R}^2}|(1+|y'|)^{2+\delta}\nabla'G(y')|.
\end{equation}
Also, 
\begin{align}
     \| \mathcal{F}^{-1}(z|\xi'|^2e^{z|\xi'|}\widehat{G})(x',z)\|_{L_z^2(\mathbb{R}_{-})}&\lesssim \|\int_{\mathbb{R}^2}\frac{z^2}{(z^2+|x'-y'|^2)^{\frac{3}{2}}}\Delta'G(y') dy'\|_{L_{z}^2(\mathbb{R}_{-})}\notag\\
     &\lesssim \|\int_{\mathbb{R}^2}\frac{z^2(x'-y')}{(z^2+|x'-y'|^2)^{\frac{5}{2}}}\cdot\nabla'G(y') dy'\|_{L_{z}^2(\mathbb{R}_{-})}\notag\\
   &\lesssim \int_{\mathbb{R}^2}|x'-y'|^{-\frac{3}{2}}|\nabla'G(y')|dy'\notag\\
      &\lesssim_{\delta} (1+|x'|)^{-\frac{3}{2}}\sup_{y'\in\mathbb{R}^2}|(1+|y'|)^{2+\delta}\nabla'G(y')|.
  \end{align}
Moreover, 
 \begin{align}
     | \mathcal{F}^{-1}(z|\xi'|^2e^{z|\xi'|}\widehat{G})(x',z)|&\lesssim \Big|\int_{|y'|>2}\frac{z^2}{(z^2+|x'-y'|^2)^{\frac{3}{2}}}\Delta'G(y') dy'\Big|\notag\\
     &\lesssim \Big|\int_{|y'|>2}\frac{z^2(x'-y')}{(z^2+|x'-y'|^2)^{\frac{5}{2}}}\cdot\nabla'G(y') dy'\Big|\notag\\
  &\lesssim_{\delta} |z|^{-2}\sup_{y'\in\mathbb{R}^2}|(1+|y'|)^{2+\delta}\nabla'G(y')|,
  \end{align}
The argument is exactly the same for $\frac{iz\xi'}{2}\cdot \widehat{\mathcal{R}} e^{z|\xi'|}$. As for $\frac{i\xi'}{2|\xi'|}\cdot \widehat{\mathcal{R}} e^{z|\xi'|}$, the difference only arises when $|y'|$ near $|x'|$.
\begin{align}
 &\Big|\int_{\frac{|x'|}{2}<|y'|<2|x'|}\frac{x'-y'}{(z^2+|x'-y'|^2)^{\frac{3}{2}}}\cdot \mathcal{R}(y') dy'\Big|\notag\\
  &=\Big|\int_{\frac{|x'|}{2}<|y'|<2|x'|}\frac{x'-y'}{(z^2+|x'-y'|^2)^{\frac{3}{2}}}\cdot (\mathcal{R}(y')-\mathcal{R}(x')) dy'\Big|\notag\\
  &=\int_{\frac{|x'|}{2}<|y'|<2|x'|}\frac{|x'-y'|^{1+ \delta}}{(z^2+|x'-y'|^2)^{\frac{3}{2}}}\frac{| \mathcal{R}(x')-\mathcal{R}(y')|}{|x'-y'|^{ \delta}} dy'\notag\\
   &\lesssim_{\delta} \int_{\frac{|x'|}{2}<|y'|<2|x'|}\frac{|x'-y'|^{1+ \delta}}{(z^2+|x'-y'|^2)^{\frac{3}{2}}} \frac{| \mathcal{R}(x')-\mathcal{R}(y')|}{|x'-y'|^{ \delta}} dy'\notag\\
      &\lesssim_{\delta} \int_{\frac{|x'|}{2}<|y'|<2|x'|}|x'-y'|^{-2+ \delta}dy'\sup_{ \frac{|x'|}{2}<|y'|<2|x'|}\frac{| \mathcal{R}(x')-\mathcal{R}(y')|}{|x'-y'|^{ \delta}} \notag\\
        &\lesssim_{\delta} (1+|x'|)^{-2}\sup_{\frac{|x'|}{2}<|y'|<2|x'|}|x'|^{2+ \delta}\frac{| \mathcal{R}(x')-\mathcal{R}(y')|}{|x'-y'|^{ \delta}}.\label{difference}
 \end{align}
According to the classical embedding theory, for $1-\frac{2}{p}= \delta>0$, we have
\begin{align}
    W^{1,p}(\mathbb{R}_{1,-}^2)\subsetneq C^{0,1-\frac{2}{p}}(\overline{\mathbb{R}_{1,-}^2})=C^{0, \delta}(\overline{\mathbb{R}_{1,-}^2}).\label{embed}
\end{align}
Thus, recalling $\mathcal{R}$ is a linear polynomial in the components of $\bar{a} r^{-2}\zeta'\phi_3$, $v\nabla\phi_3$, $\zeta'\nabla\bar{v}_1$, $\zeta'\nabla\bar{v}_2$ and $\zeta'\nabla\bar{U}$, we have
\begin{align}
    &\sup_{\substack{y',x'\in\mathbb{R}^2\\ \frac{|x'|}{2}<|y'|<2|x'|}}|x'|^{2+ \delta}\frac{| \mathcal{R}(x')-\mathcal{R}(y')|}{|x'-y'|^{ \delta}}
    \notag\\
     &\lesssim_{\delta} \bar{a} \|r\zeta''\|_{L^{\infty}(\mathbb{R}_1)}+\bar{a} \|r^{\delta}\zeta'\|_{L^{\infty}(\mathbb{R}_1)}+\| v\|_{W^{1,p}(\mathbb{R}_{-}^3\cap \textrm{supp}{\nabla\phi_3})}\notag\\
    &+\sup_{\substack{y',x'\in\mathbb{R}^2\\ \frac{|x'|}{2}<|y'|<2|x'|}}|x'|^{2+ \delta}(|\nabla\bar{v}_1(x',0)|+|\nabla\bar{v}_2(x',0)|)\frac{| \zeta'(|x'|)-\zeta'(|y'|)|}{|x'-y'|^{ \delta}}\notag\\
     &+\sup_{\substack{y',x'\in\mathbb{R}^2\\ \frac{|x'|}{2}<|y'|<2|x'|}}|x'|^{2+ \delta}|\zeta'(|x'|)|\frac{|\nabla \bar{v}_1(x',0)-\nabla \bar{v}_1(y',0)|}{|x'-y'|^{ \delta}}\notag\\
    &+\sup_{\substack{y',x'\in\mathbb{R}^2\\ \frac{|x'|}{2}<|y'|<2|x'|}}|x'|^{2+ \delta}|\zeta'(|x'|)|\frac{| \nabla\bar{v}_2(x',0)-\nabla\bar{v}_2(y',0)|}{|x'-y'|^{ \delta}}\notag\\
    &\lesssim_{\delta} \bar{a} \|r\zeta''\|_{L^{\infty}(\mathbb{R}_1)}+\bar{a} \|r^{\delta}\zeta'\|_{L^{\infty}(\mathbb{R}_1)}+\| v\|_{W^{1,p}(\mathbb{R}_{-}^3\cap \textrm{supp}{\nabla\phi_3})}\notag\\
    &+(\||x'|^2\nabla \bar{v}_1(x',0)\|_{L^{\infty}(\mathbb{R}^2)}+\||x'|^2\nabla\bar{v}_2(x',0)\|_{L^{\infty}(\mathbb{R}^2)})\|r\zeta''\|_{L^{\infty}(\mathbb{R}_1)}
    \notag\\
     &+\|r^{1+\delta}\zeta'\|_{L^{\infty}(\mathbb{R}_1)}(\|r\widetilde{\nabla}\bar{v}_1\|_{W^{1,p}(\mathbb{R}_1^2)}+\|r\widetilde{\nabla}\bar{v}_2\|_{W^{1,p}(\mathbb{R}_{1,-}^2)}).\label{difference.}
\end{align}
Combining \eqref{lowerspacepartialzvz} - \eqref{difference.}, we derive
\begin{align}
    &\|(1+|x'|^{\frac{3}{2}})\partial_z\bar{v}_{z,2}\|_{L_{x'}^{\infty}L_z^2(\mathbb{R}_{-}^3)}+\|(1+|x'|^2)\partial_z\bar{v}_{z,2}\|_{L^{\infty}(\mathbb{R}_{-}^3)}+\|(1+z^2)\partial_z\bar{v}_{z,2}\|_{L^{\infty}(\mathbb{R}_{-}^3)}\notag\\
     &\lesssim_{\delta} (\|r^2\widetilde{\nabla}\bar{v}_1(r,0)\|_{L^{\infty}(\mathbb{R}_1)}+\|r^2\widetilde{\nabla}\bar{v}_2(r,0)\|_{L^{\infty}(\mathbb{R}_1)})(\|r^{\delta}\zeta'\|_{L^{\infty}(\mathbb{R}_1)}+\|r\zeta''\|_{L^{\infty}(\mathbb{R}_1)})\notag\\
   &+ \bar{a} \|r\zeta''\|_{L^{\infty}(\mathbb{R}_1)}+\bar{a} \|r^{\delta}\zeta'\|_{L^{\infty}(\mathbb{R}_1)}+\| v\|_{W^{1,p}(\mathbb{R}_{-}^3\cap \textrm{supp}{\nabla\phi_3})}\notag\\
     &+\|r^{1+\delta}\zeta'\|_{L^{\infty}(\mathbb{R}_1)}(\|r\widetilde{\nabla}\bar{v}_1\|_{W^{1,p}(\mathbb{R}_1^2)}+\|r\widetilde{\nabla}\bar{v}_2\|_{W^{1,p}(\mathbb{R}_{1,-}^2)}).\label{partialzvzlowerestimate}
\end{align}
The computations for $\nabla'\bar{v}_{z,2}$ are the same as above and are therefore omitted. To compute the second-order derivatives of $\bar{v}_{z,2}$, we take $\psi(y')\in C_c^{\infty}(\mathbb{R}^2)$, $\psi(y')=1$ on $|y'|<1/2$, and $\psi(y')=0$ on $|y'|>1$. Let $\psi_{x'}(y')=\psi(y'-x')$. We have
\begin{align}
    \widehat{\bar{v}_{z,2}}(\xi',z)&=e^{z|\xi'|}\mathcal{F}((1-\psi_{x'})G)-z|\xi'|e^{z|\xi'|}\mathcal{F}((1-\psi_{x'})G)-\frac{iz\xi'}{2|\xi'|}\cdot \mathcal{F}((1-\psi_{x'})\mathcal{R}) e^{z|\xi'|}\notag\\
&+e^{z|\xi'|}\mathcal{F}(\psi_{x'}G)-z|\xi'|e^{z|\xi'|}\mathcal{F}(\psi_{x'}G)-\frac{iz\xi'}{2|\xi'|}\cdot \mathcal{F}(\psi_{x'}\mathcal{R}) e^{z|\xi'|}.\label{decompostionbarvz2}
\end{align}
By taking the second derivative of \eqref{decompostionbarvz2}, one can verify that
\begin{align}
    &\sup_{s\in\mathbb{R}}s^{3-\frac{1}{p}}\|\widetilde{\nabla}^2 \bar{v}_{z,2}(r,z)\|_{L_r^p(s,s+1;L_z^q(\mathbb{R}_{-}))}\notag\\
    &\lesssim_p \sup_{s\in\mathbb{R}}s^{3-\frac{1}{p}}\|G(r)\|_{W^{2-1/p,p}(s,s+1)}+\sup_{s\in\mathbb{R}}s^{3-\frac{1}{p}}\|\mathcal{R}(r)\|_{W^{1-1/p,p}((s,s+1))}\notag\\
    & +\sup_{s\in\mathbb{R}}\,(1+|s|)^{3-\frac{1}{p}}(|G(s)|+|G'(s)|+|\mathcal{R}(s)|+|\mathcal{R}'(s)|),\label{nabla2barvz2}
\end{align}
for any $2\leq p\leq q<\infty$. By \eqref{nabla2barvz2}, we obtain 
\begin{align}
   &\sup_{s\in\mathbb{R}}s^{3-\frac{1}{p}}\|\widetilde{\nabla}^2 \bar{v}_{z,2}(r,z)\|_{L_r^p(s,s+1;L_z^q(\mathbb{R}_{-}))}\notag\\
   &\lesssim_{p,q}  R^{-\frac{1}{p}}(\|\bar{v}_1\|_{\mathcal{X}_1(\mathbb{R}_1^2)}+\sup_{s\in\mathbb{R}}s^2\|\widetilde{\nabla}^2 \bar{v}_1(r,z)\|_{W^{1-1/p,p}((s,s+1))})\|\zeta\|_{\mathcal{M}^p(\mathbb{R}_1)}\notag\\
   &+R^{-\frac{1}{p}}(\|r\bar{v}_2\|_{L^{\infty}(\mathbb{R}_{1,-}^2)}+\|r^2\widetilde{\nabla}\bar{v}_2\|_{L^{\infty}(\mathbb{R}_{1,-}^2)}+\sup_{s\in\mathbb{R}}s^{3-\frac{1}{p}}\|\widetilde{\nabla}^2 \bar{v}_2(r,z)\|_{L_r^p(s,s+1;L_z^q(\mathbb{R}_{-}))})\|\zeta\|_{\mathcal{M}^p(\mathbb{R}_1)}\notag\\
    &+ |\bar{a}| R^{-1} \|\zeta\|_{\mathcal{M}^p(\mathbb{R}_1)}+\| v\|_{W^{1,p}(\mathbb{R}_{1,-}^2\cap \textrm{supp}\widetilde{\nabla}\phi_3)},\label{nabla2vzlowerestimate2}
\end{align}
with $2\leq p\leq q<\infty$. Moreover, we have
\begin{align}
    |\nabla^2\bar{v}_{z,2}(x',z)|&\lesssim \int_{\mathbb{R}^2}\frac{|G(y')|}{|z|^4+|x'-y'|^4}+\frac{|\mathcal{R}(y')|}{|z|^3+|x'-y'|^3}dy'\notag\\
    &\lesssim_{\delta} |z|^{-3} \big(\sup_{y'\in\mathbb{R}^2}|(1+|y'|)^{2+\delta}G(y')|+\sup_{y'\in\mathbb{R}^2}|(1+|y'|)^{2+\delta}\mathcal{R}(y')|\big).
\end{align}

We have obtained the estimates of $\bar{v}_{z,2}$ in \eqref{correctlower}. For the pressure term $\bar{q}_2$ in \eqref{correctlower}, we have 
\begin{equation}
     \partial_z\widehat{\bar{q}_2}(\xi',z)=(\partial_z^2-|\xi'|^2)\widehat{\bar{v}_{z,2}}(\xi',z)=-2|\xi'|^2\widehat{G}e^{z|\xi'|}-i\xi'\cdot\widehat{\mathcal{R}} e^{z|\xi'|},
\end{equation}
   and 
   \begin{equation}
        \widehat{\bar{q}_2}(\xi',z)=-2|\xi'|\widehat{G}e^{z|\xi'|}-i\frac{\xi'}{|\xi'|}\cdot\widehat{\mathcal{R}} e^{z|\xi'|}.
   \end{equation}
Therefore, the estimates for $\bar{q}_2$ are the same as those for $\nabla \bar{v}_{z,2}$, and the estimates for $\nabla \bar{q}_2$ are the same as those for $\nabla^2 \bar{v}_{z,2}$. The estimates for $\bar{v}_{x_1,2}$ and $\bar{v}_{x_2,2}$ follow from the Neumann boundary conditions and the terms involving $\nabla \bar{q}_2$. In summary, we have the following inequality for \eqref{correctlower}:
\begin{align}
&\|(1+|x'|)^{\frac{1}{2}}\bar{v}_2\|_{L_{x'}^{\infty}L_z^2(\mathbb{R}_{-}^3)}+\|(1+|x'|)\bar{v}_2\|_{L^{\infty}(\mathbb{R}_{-}^3)}+\|(1+|z|)\bar{v}_2\|_{L^{\infty}(\mathbb{R}_{-}^3)}\notag\\
&+\|(1+|x'|)^{\frac{3}{2}}\nabla \bar{v}_2\|_{L_{x'}^{\infty}L_z^2(\mathbb{R}_{-}^3)}+\|(1+|x'|)^2\nabla\bar{v}_2\|_{L^{\infty}(\mathbb{R}_{-}^3)}+\|(1+|z|)^2\nabla\bar{v}_2\|_{L^{\infty}(\mathbb{R}_{-}^3)}\notag\\
&+\sup_{s\in\mathbb{R}}s^{3-\frac{1}{p}}\|\widetilde{\nabla}^2 \bar{v}_2(r,z)\|_{L_r^p(s,s+1;L_z^q(\mathbb{R}_{-}))}+\||z|^3\nabla^2\bar{v}_2\|_{L^{\infty}(\mathbb{R}_{-}^3)}\notag\\
&+\|(1+|x'|)^{\frac{3}{2}}\bar{q}_2\|_{L_{x'}^{\infty}L_z^2(\mathbb{R}_{-}^3)}+\|(1+|x'|)^2 \bar{q}_2 \|_{L^{\infty}(\mathbb{R}_{-}^3)}+\|(1+|z|)^2 \bar{q}_2 \|_{L^{\infty}(\mathbb{R}_{-}^3)}\notag\\
&+\sup_{s\in\mathbb{R}}s^{3-\frac{1}{p}}\|\widetilde{\nabla} \bar{q}_2(r,z)\|_{L_r^p(s,s+1;L_z^q(\mathbb{R}_{-}))}+\||z|^3\nabla\bar{q}_2\|_{L^{\infty}(\mathbb{R}_{-}^3)}\notag\\
   &\lesssim_{p,q}  R^{-\frac{1}{p}}(\|v_0\|_{X(\mathbb{R}_{1,-}^2\cap \textrm{supp}\phi_3)}\|v_0\|_{\mathcal{X}_1(\mathbb{R}_{1,-}^2\cap \textrm{supp}\phi_3)}+|\bar{a}| \|r^{\frac{1}{2}}w_0\|_{L_r^{\infty}L_z^2(\mathbb{R}_{1,-}^2\cap \textrm{supp}\phi_3)})\|\zeta\|_{\mathcal{M}^p(\mathbb{R}_1)}\notag\\
   &+ R^{-\frac{1}{p}}(|\bar{a}| \|r^{\frac{3}{2}}\widetilde{\nabla} w_0\|_{L_r^{\infty}L_z^2(\mathbb{R}_{1,-}^2\cap \textrm{supp}\phi_3)}+\|v\|_{W^{2,2}(\mathbb{R}_{1,-}^2\cap \textrm{supp}\widetilde{\nabla}\phi_3)})\|\zeta\|_{\mathcal{M}^p(\mathbb{R}_1)}\notag\\
   &+|\bar{a}| R^{-1}\|\zeta\|_{\mathcal{M}^p(\mathbb{R}_1)}+\|v\|_{W^{1,p}(\mathbb{R}_{1,-}^2\cap \textrm{supp}\widetilde{\nabla}\phi_3)},\label{vlowerspace}
\end{align}
with $2\leq p\leq q<\infty$. To get the estimates for \eqref{correct}, it remains to consider the following forced equations in $\mathbb{R}^3$:
\begin{equation}
    \begin{cases}
        \Delta\bar{v}_3-\nabla\bar{q}_3=\big((-(\zeta')^2\partial_z^2+2\nabla'\zeta\cdot\nabla'\partial_{z}+\Delta'\zeta\partial_z)(\bar{v}_2+\bar{v}_3)-\partial_z(\bar{q}_2+\bar{q}_3)\nabla\zeta\big)^{e,e,o}=F\quad \textrm{in}\quad\mathbb{R}^3,\\
        \nabla\cdot \bar{v}_3=\big(\partial_{x_1}\zeta\partial_z(\bar{v}_{x_1,2}+\bar{v}_{x_1,3})+\partial_{x_2}\zeta\partial_z(\bar{v}_{x_2,2}+\bar{v}_{x_2,3})\big)^e=g \quad \textrm{in}\quad\mathbb{R}^3.\label{correctR3}
    \end{cases}
\end{equation}
Here \[f^{e,e,o}=(f_{x_1}^e,f_{x_2}^e,f_z^o)^\top.\]
Let \[ F=\partial_zF_1+\partial_zF_2+F_3\delta_{z=0},\] with
\[
   F_1(x',z)=
        \big((-|\zeta'|^2\partial_z+2\nabla'\zeta\cdot\nabla')(\bar{v}_2+\bar{v}_3)-(\bar{q}_2+\bar{q}_3)\nabla\zeta\big)^{o,o,e},
\]
\[
   F_2(x',z)=
        \big(\Delta'\zeta(\bar{v}_2+\bar{v}_3)\big)^{o,o,e},
\]
and
\begin{equation}
   F_3(x')= \begin{pmatrix}
        2\big((-|\zeta'|^2\partial_z+2\nabla'\zeta\cdot\nabla'+\Delta'\zeta)(\bar{v}_{x_1,2}+\bar{v}_{x_1,3})-(\bar{q}_2+\bar{q}_3)\partial_{x_1}\zeta\big)\big|_{z=0^-}\\
        2\big((-|\zeta'|^2\partial_z+2\nabla'\zeta\cdot\nabla'+\Delta'\zeta)(\bar{v}_{x_2,2}+\bar{v}_{x_2,3})-(\bar{q}_2+\bar{q}_3)\partial_{x_2}\zeta\big)\big|_{z=0^-}\\
        0
    \end{pmatrix}.\notag
\end{equation}
Therefore, to solve \eqref{correctR3}, it suffices to estimate the solution to
\begin{equation}
    \begin{cases}
        \Delta \bar{v}_3=\mathbb{P}F+\nabla g\quad \textrm{in}\quad \mathbb{R}^3,\\
        -\Delta q_3=\nabla\cdot F-\Delta g \quad \textrm{in}\quad \mathbb{R}^3,\label{correctR3.2}
    \end{cases}
\end{equation}
where $\mathbb{P}=I-\nabla\Delta^{-1}\nabla\cdot$ is the Leray Projection in $\mathbb{R}^3$. We have \[
\Delta^{-1}\mathbb{P}f= K_{ij}\ast f\] 
with \[K_{ij}(x)
=
-\frac1{8\pi}
\left(
\frac{\delta_{ij}}{|x|}
+
\frac{x_i x_j}{|x|^3}
\right).
\] 
Since $F_i=g=0$ for $|x'|<R$, we have 
\begin{align}
    &|\bar{v}_3(x',z)|\notag\\
    &\lesssim \int_{\mathbb{R}^3} \frac{|(F_1+F_2)(y',t)|+|g(y',t)|}{|x'-y'|^2+|z-t|^2}dy'dt+\int_{\mathbb{R}^2} \frac{|F_3(y')|}{|x'-y'|+|z|}dy'\notag\\
    &\lesssim (1+|x'|)^{-1}\big(\|(1+|x'|)^{\frac{5}{2}}(F_1+F_2)\|_{L^{\infty}(\mathbb{R}^3)}+\|(1+|x'|)^{\frac{5}{2}}g\|_{L^{\infty}(\mathbb{R}^3)}+\|(1+|x'|)^{\frac{5}{2}}F_3\|_{L^{\infty}(\mathbb{R}^2)}\big).\label{v3decayinr}
\end{align}
To establish the decay in $z$, it suffices to consider the case $|z|>1$, since $|v|$ is already bounded for small $|z|$. We then have
\begin{align}
    &|\bar{v}_3(x',z)|\notag\\
    &\lesssim \int_{\mathbb{R}^2}\int_{|t|<\frac{|z|}{2}} \frac{|(F_1+F_2)(y',t)|+| g(y',t)|}{|x'-y'|^2+|z-t|^2}dtdy'\notag\\
    &+\int_{\mathbb{R}^2}\int_{|t|>\frac{|z|}{2}} \frac{|(F_1+F_2)(y',t)|+|g(y',t)|}{|x'-y'|^2+|z-t|^2}dtdy'\notag\\
    &+\int_{\mathbb{R}^2} \frac{|F_3(y')|}{|x'-y'|+|z|}dy'\notag\\
     &\lesssim |z|^{-\frac{4}{3}}\int_{|t|<\frac{|z|}{2}}\|(F_1+F_2)(y',t)\|_{L_{y'}^{3/2}(\mathbb{R}^2)}+\|g(y',t)\|_{L_{y'}^{3/2}(\mathbb{R}^2)}dt\notag\\
    &+\int_{\mathbb{R}^2}\int_{|t|>\frac{|z|}{2}} \frac{|(F_1+F_2)(y',t)|+|g(y',t)|}{(1+|x'-y'|^{-2}|z-t|^2)|x'-y'|}d\frac{t}{|x'-y'|} dy'\notag\\
    &+|z|^{-1}\|(1+|x'|)^{\frac{5}{2}}F_3\|_{L_{x'}^{\infty}(\mathbb{R}^2)}\notag\\
    &\lesssim |z|^{-\frac{4}{3}}\log(1+|z|)\big(\|(1+|z|)(F_1+F_2)\|_{L_z^{\infty}L_{x'}^{3/2}(\mathbb{R}^3)}+\|(1+|z|)g\|_{L_z^{\infty}L_{x'}^{3/2}(\mathbb{R}^3)}\big)\notag\\
    &+|z|^{-1}\big(\|(1+|z|)(1+|x'|)^{\frac{3}{2}}(F_1+F_2)\|_{L^{\infty}(\mathbb{R}^3)}+\|(1+|z|)(1+|x'|)^{\frac{3}{2}}g\|_{L^{\infty}(\mathbb{R}^3)}\big)\notag\\
    &+|z|^{-1}\|(1+|x'|)^{\frac{5}{2}}F_3\|_{L^{\infty}(\mathbb{R}^2)}.\label{v3decayinz}
\end{align} 
For $\nabla\bar{v}_3$, we have
\begin{align}
    &|\nabla\bar{v}_3(x',z)|\notag\\
    &\lesssim \int_{\mathbb{R}}\int_{\frac{|x'|}{2}<|y'|<2|x'|} \frac{|F(y',t)|+|\nabla g(y',t)|}{|x'-y'|^2+|z-t|^2}dy'dt+\int_{\mathbb{R}}\int_{\substack{|y'|>2|x'|\\|y'|<\frac{|x'|}{2}}} \frac{|(F_1+F_2)(y',t)|+|g(y',t)|}{|x'-y'|^3+|z-t|^3}dy'dt\notag\\
    &+\int_{\mathbb{R}^2} \frac{|F_3(y')|}{|x'-y'|^2+|z|^2}dy'\notag.
\end{align}
The terms on the right-hand side can be estimated as above, except for the first term. For the first term, we have
\begin{align}
  &\int_{\mathbb{R}}\int_{\frac{|x'|}{2}<|y'|<2|x'|} \frac{|F(y',t)|+|\nabla g(y',t)|}{|x'-y'|^2+|z-t|^2}dy'dt\notag\\
 &\lesssim_q \int_{\frac{|x'|}{2}<|y'|<2|x'|} \frac{\|F(y',z)\|_{L_z^q(\mathbb{R})}+\|\nabla g(y',z)\|_{L_z^q(\mathbb{R})}}{|x'-y'|^{2-\frac{1}{q'}}}dy'\notag\\
   &\lesssim_q (1+|x'|)^{-\alpha}\int_{\frac{|x'|}{2}<|y'|<2|x'|} \frac{\|(1+|y'|)^\alpha F(y',z)\|_{L_z^q(\mathbb{R})}+\|(1+|y'|)^\alpha \nabla g(y',z)\|_{L_z^q(\mathbb{R})}}{|x'-y'|^{2-\frac{1}{q'}}}dy'\notag\\
    &\lesssim_{p,q} (1+|x'|)^{-\alpha+\frac{1}{q'}+\frac{2}{p'}-2}\|(1+|y'|)^\alpha I_{\frac{|x'|}{2}<|y'|<2|x'|}F\|_{L_{y'}^pL_z^q(\mathbb{R}^3)}\notag\\
    &+(1+|x'|)^{-\alpha+\frac{1}{q'}+\frac{2}{p'}-2}\|(1+|y'|)^\alpha I_{\frac{|x'|}{2}<|y'|<2|x'|} \nabla g\|_{L_{y'}^pL_z^q(\mathbb{R}^3)}\notag,
\end{align}
where \[
I_{\frac{|x'|}{2}<|y'|<2|x'|}
=
\begin{cases}
1, & \displaystyle \frac{|x'|}{2}<|y'|<2|x'|,\\
0, & \displaystyle |y'|<\frac{|x'|}{2}
\text{ or } |y'|>2|x'|.
\end{cases}
\]
By taking $p$ slightly larger than 2 and $q$ sufficiently large, we have
\[(1+|x'|)^{-\alpha+\frac{1}{q'}+\frac{2}{p'}-2} \lesssim (1+|x'|)^{-2},\]
with 
\[2<\alpha=\frac{1}{q'}+\frac{2}{p'}=3-\frac{1}{q}-\frac{2}{p}<3. \]
Therefore, we obtain 
\begin{align}
    &|\nabla\bar{v}_3(x',z)|\notag\\
    &\lesssim_{p,q} (1+|x|)^{-2}\sup_{x'\in\mathbb{R}^2}\|(1+|y'|)^\alpha I_{\frac{|x'|}{2}<|y'|<2|x'|}F\|_{L_{y'}^pL_z^q(\mathbb{R}^3)}\notag\\
    &+(1+|x|)^{-2}\sup_{x'\in\mathbb{R}^2}\|(1+|y'|)^\alpha I_{\frac{|x'|}{2}<|y'|<2|x'|}\nabla g\|_{L_{y'}^pL_z^q(\mathbb{R}^3)}\notag\\
    &+(1+|x|)^{-2}\big(\|(1+|x'|)^{\frac{5}{2}}(F_1+F_2)\|_{L^{\infty}(\mathbb{R}^3)}+\|(1+|x'|)^{\frac{5}{2}}g\|_{L^{\infty}(\mathbb{R}^3)}+\|(1+|x'|)^{\frac{5}{2}}F_3\|_{L_{x'}^{\infty}(\mathbb{R}^2)}\big).\label{nablav3decayinr}
\end{align}
For the decay in $z$ with $|z|>1$, we have
\begin{align}
    &|\nabla\bar{v}_3(x',z)|\notag\\
    &\lesssim \int_{\mathbb{R}}\int_{\frac{|z|}{2}<|t|<2|z|} \frac{|F(y',t)|+|\nabla g(y',t)|}{|x'-y'|^2+|z-t|^2}dtdy'+\int_{\mathbb{R}}\int_{\substack{|t|>2|z|\\|t|<\frac{|z|}{2}}} \frac{|(F_1+F_2)(y',t)|+|g(y',t)|}{|z-t|^3}dtdy'\notag\\
    &+\int_{\mathbb{R}^2} \frac{|(F_1+F_2)(y',z)|}{|x'-y'|^2+|z|^2}dy'+\int_{\mathbb{R}^2} \frac{|F_3(y')|}{|x'-y'|^2+|z|^2}dy'\notag\\
      &\lesssim \int_{\mathbb{R}}\int_{\frac{|z|}{2}<|t|<2|z|} \frac{|F(y',t)|+|\nabla g(y',t)|}{|x'-y'|^2+|z-t|^2}dtdy'\notag\\
    &+|z|^{-2}\big(\|(1+|x'|)^{\frac{5}{2}}(F_1+F_2)\|_{L^{\infty}(\mathbb{R}^3)}+\|(1+|x'|)^{\frac{5}{2}}g\|_{L^{\infty}(\mathbb{R}^3)}+\|(1+|x'|)^{\frac{5}{2}}F_3\|_{L^{\infty}(\mathbb{R}^2)}\big)\notag.
\end{align}
For the first term on the right-hand side, we have
\begin{align}
    &\int_{\mathbb{R}}\int_{\frac{|z|}{2}<|t|<2|z|} \frac{|F(y',t)|+|\nabla g(y',t)|}{|x'-y'|^2+|z-t|^2}dtdy'\notag\\
     &\lesssim\int_{\mathbb{R}}\int_{\frac{|z|}{2}<|t|<2|z|} \frac{|F_4(y',t)|+|F_5(y',t)|+|g_1(y',t)|+|g_2(y',t)|}{|x'-y'|^2+|z-t|^2}dtdy'\notag\\
     &\lesssim_q \int_{\mathbb{R}}\frac{\|F_4(y',t)I_{\frac{|z|}{2}<t<2|z|}\|_{L_t^q(\mathbb{R})}+\|g_1(y',t)I_{\frac{|z|}{2}<t<2|z|}\|_{L_t^q(\mathbb{R})}}{|x'-y'|^{2-\frac{1}{q'}}}dy'\notag\\
     &+\int_{\mathbb{R}}\int_{\frac{|z|}{2}<|t|<2|z|} \frac{|F_5(y',t)|+|g_2(y',t)|}{(1+|x'-y'|^{-2}|z-t|^2)|x'-y'|}d\frac{t}{|x'-y'|}dy'\notag\\
    &\lesssim_{p,q} |z|^{-2}\big(\||z|^2(1+|x'|)^{\beta} I_{\frac{|z|}{2}<t<2|z|}F_4\|_{L_{x'}^pL_t^q(\mathbb{R}^3)}+\||z|^2(1+|x'|)^{\beta}I_{\frac{|z|}{2}<t<2|z|} g_1\|_{L_{x'}^pL_t^q(\mathbb{R}^3)}\big)\notag\\
    &+|z|^{-2}\|(1+|x'|)^{\frac{3}{2}}(1+|z|)^2F_5\|_{L^{\infty}(\mathbb{R}^3)}+|z|^{-2}\|(1+|x'|)^{\frac{3}{2}}(1+|z|)^2g_2\|_{L^{\infty}(\mathbb{R}^3)},\notag
\end{align}
where 
\[F_4=\big((-(\zeta')^2\partial_z^2+2\nabla'\zeta\cdot\nabla'\partial_{z})(\bar{v}_2+\bar{v}_3)-\partial_z(\bar{q}_2+\bar{q}_3)\nabla\zeta\big)^{e,e,o},\]
\[F_5=\big(\Delta'\zeta\partial_z(\bar{v}_2+\bar{v}_3)\big)^{e,e,o},\]
\[g_1=\big(\partial_{x_1}\zeta\nabla\partial_z(\bar{v}_{x_1,2}+\bar{v}_{x_1,3})+\partial_{x_2}\zeta\nabla\partial_z(\bar{v}_{x_2,2}+\bar{v}_{x_2,3})\big)^{e,e,o},\]
\[g_2=\nabla g-g_1,\]
and
\[1>\beta>\frac{1}{q'}+\frac{2}{p'}-2=1-\frac{1}{q}-\frac{2}{p}.\]
Therefore, we have
\begin{align}
    &|\nabla\bar{v}_3(x',z)|\notag\\
    &\lesssim_{p,q} |z|^{-2}\big(\|(1+|x'|)^{\frac{5}{2}}(F_1+F_2)\|_{L^{\infty}(\mathbb{R}^3)}+\|(1+|x'|)^{\frac{5}{2}}g\|_{L^{\infty}(\mathbb{R}^3)}+\|(1+|x'|)^{\frac{5}{2}}F_3\|_{L^{\infty}(\mathbb{R}^2)}\big)\notag\\
    &+|z|^{-2}\sup_{z\in\mathbb{R}}\big(\||z|^2(1+|x'|)^{\beta} I_{\frac{|z|}{2}<t<2|z|}F_4\|_{L_{x'}^pL_t^q(\mathbb{R}^3)}+\||z|^2(1+|x'|)^{\beta}I_{\frac{|z|}{2}<t<2|z|} g_1\|_{L_{x'}^pL_t^q(\mathbb{R}^3)}\big)\notag\\
    &+|z|^{-2}\|(1+|x'|)^{\frac{3}{2}}(1+|z|)^2F_5\|_{L^{\infty}(\mathbb{R}^3)}+|z|^{-2}\|(1+|x'|)^{\frac{3}{2}}(1+|z|)^2g_2\|_{L^{\infty}(\mathbb{R}^3)}.
\end{align}
We omit the computations for $\bar{v}_3$ and $\nabla\bar{v}_3$ in $L_z^2$, since they are similar to those given above.

For $\nabla^2\bar{v}_3$, we take the cut-off functions $\chi_{\frac{|x'|}{2}<|y'|<2|x'|}$ and $\chi_{\frac{|z|}{2}<|t|<2|z|}$ satisfying
\[\chi_{\frac{|x'|}{2}<|y'|<2|x'|}=1\textrm{ for }\frac{|x'|}{2}<|y'|<2|x'|,\quad\textrm{and}\quad \chi_{\frac{|x'|}{2}<|y'|<2|x'|}=0\textrm{ for } |y'|>3|x'|\textrm{ or }|y'|<\frac{|x'|}{3},\]
and
\[\chi_{\frac{|z|}{2}<|t|<2|z|}=1\textrm{ for }\frac{|z|}{2}<|t|<2|z|,\quad\textrm{and}\quad \chi_{\frac{|z|}{2}<|t|<2|z|}=0\textrm{ for } |t|>3|z|\textrm{ or }|t|<\frac{|z|}{3}.\]
Then by applying the local $W^{2,p}$ estimate to the regions where $t$ is close to $z$ or $y'$ is close to $x'$, and the pointwise decay estimates elsewhere, we obtain
\begin{align}
&\sup_{x'\in\mathbb{R}^2}\|(1+|y'|)^2 I_{\frac{|x'|}{2}<|y'|<2|x'|}\nabla^2\bar{v}_3\|_{L_{y'}^pL_z^q(\mathbb{R}^3)}\notag\\
  &\lesssim_{p,q} \|(1+|x'|)^{\frac{5}{2}}(F_1+F_2)\|_{L^{\infty}(\mathbb{R}^3)}+\|(1+|x'|)^{\frac{5}{2}}g\|_{L^{\infty}(\mathbb{R}^3)}+\|(1+|x'|)^{\frac{5}{2}}F_3\|_{L^{\infty}(\mathbb{R}^2)}\notag\\
    &+ \sup_{x'\in\mathbb{R}^2}\|(1+|y'|)^2 I_{\frac{|x'|}{2}<|y'|<2|x'|}F\|_{L_{y'}^pL_z^q(\mathbb{R}^3)}+\sup_{x'\in\mathbb{R}^2}\|(1+|y'|)^2 I_{\frac{|x'|}{2}<|y'|<2|x'|} \nabla g\|_{L_{y'}^pL_z^q(\mathbb{R}^3)}.\label{est.nabla2v3inr}
\end{align}
For the decay in $z$, we note that $F_5$ does not decay sufficiently fast, so we need to write
\[F_6=\sum_{i=1}^2\partial_{x_i}\zeta\partial_{x_i}\partial_z(\bar{v}_3+\bar{v}_2)=\sum_{i=1}^2\partial_{x_i}(\partial_{x_i}\zeta\partial_z(\bar{v}_3+\bar{v}_2))-F_5=F_7-F_5,\]
and
\[F_8=\sum_{i=1}^2\partial_{x_i}\zeta\partial_z^2(\bar{v}_3+\bar{v}_2).\]
After interchanging the $\partial_z$-derivative in $\partial_z\nabla\bar{v}_3$ with the $\partial_{x_i}$-derivative in $F_7$, and with the $\nabla$-derivative in $\nabla g$, by integration by parts, the forcing terms decay sufficiently fast now, and we obtain
\begin{align}
&\sup_{z\in\mathbb{R}}\|t^2 I_{\frac{|z|}{2}<|t|<2|z|}\nabla\partial_z\bar{v}_3\|_{L_{x'}^pL_t^q(\mathbb{R}^3)}\notag\\
  &\lesssim_{p,q} \|(1+|x'|)^{\frac{5}{2}}(F_1+F_2)\|_{L^{\infty}(\mathbb{R}^3)}+\|(1+|x'|)^{\frac{5}{2}}g\|_{L^{\infty}(\mathbb{R}^3)}+\|(1+|x'|)^{\frac{5}{2}}F_3\|_{L^{\infty}(\mathbb{R}^2)}\notag\\
    &+\sup_{z\in\mathbb{R}}\big(\|t^2 I_{\frac{|z|}{2}<t<2|z|}F_4\|_{L_{x'}^pL_t^q(\mathbb{R}^3)}+\|t^2 I_{\frac{|z|}{2}<t<2|z|}F_6\|_{L_{x'}^pL_t^q(\mathbb{R}^3)}+\|t^2 I_{\frac{|z|}{2}<t<2|z|}F_8\|_{L_{x'}^pL_t^q(\mathbb{R}^3)}\big)\notag\\
    &+\sup_{z\in\mathbb{R}}\|t^2 I_{\frac{|z|}{2}<t<2|z|} \partial_z g\|_{L_{x'}^pL_t^q(\mathbb{R}^3)}.\label{est.nablapartialzv3inz}
\end{align}
Here, although we only get the estimates for $\nabla\partial_z\bar{v}_3$ in \eqref{est.nablapartialzv3inz}, it is sufficient to close the iteration for \eqref{correctR3}. The computations for $\bar{q}_3$ and $\nabla\bar{q}_3$ are omitted, since they are similar to those for $\nabla\bar{v}_3$ and $\nabla^2\bar{v}_3$. By using the smallness of the prefactor constant due to the decay of $\zeta$ and applying an iteration scheme to \eqref{correctR3}, we observe that there exists $R^{*}_{lower,1}\geq 2$ such that if $R\geq R^{*}_{lower,1}$ then we can obtain a solution $(\bar{v}_3,\bar{q}_3)$, which satisfies 
\begin{align}
&\|(1+|x'|)^{\frac{1}{2}}\bar{v}_3\|_{L_{x'}^{\infty}L_z^2(\mathbb{R}^3)}+\|(1+|x'|)\bar{v}_3\|_{L^{\infty}(\mathbb{R}^3)}+\|(1+|z|)\bar{v}_3\|_{L^{\infty}(\mathbb{R}^3)}\notag\\
&+\|(1+|x'|)^{\frac{3}{2}}\nabla \bar{v}_3\|_{L_{x'}^{\infty}L_z^2(\mathbb{R}^3)}+\|(1+|x'|)^2\nabla\bar{v}_3\|_{L^{\infty}(\mathbb{R}^3)}+\|(1+|z|)^2\nabla\bar{v}_3\|_{L^{\infty}(\mathbb{R}^3)}\notag\\
&+\sup_{z\in\mathbb{R}}\|(1+t^2) I_{\frac{|z|}{2}<|t|<2|z|}\nabla\partial_z\bar{v}_3\|_{L_{x'}^pL_t^q(\mathbb{R}^3)}+\sup_{x'\in\mathbb{R}^2}\|(1+|y'|)^2 I_{\frac{|x'|}{2}<|y'|<2|x'|}\nabla^2\bar{v}_3\|_{L_{y'}^pL_z^q(\mathbb{R}^3)}\notag\\
&+\|(1+|x'|)^{\frac{3}{2}}\bar{q}_3\|_{L_{x'}^{\infty}L_z^2(\mathbb{R}^3)}+\|(1+|x'|)^2 \bar{q}_3 \|_{L^{\infty}(\mathbb{R}^3)}+\|(1+|z|)^2 \bar{q}_3 \|_{L^{\infty}(\mathbb{R}^3)}\notag\\
&+\sup_{z\in\mathbb{R}}\|(1+t^2) I_{\frac{|z|}{2}<|t|<2|z|}\partial_z\bar{q}_3\|_{L_{x'}^pL_t^q(\mathbb{R}^3)}+\sup_{x'\in\mathbb{R}^2}\|(1+|y'|)^2 I_{\frac{|x'|}{2}<|y'|<2|x'|}\nabla\bar{q}_3\|_{L_{y'}^pL_z^q(\mathbb{R}^3)}\notag\\
&\lesssim_{p,q} b(R) \big(\|(1+|x'|)^{\frac{1}{2}}\bar{v}_2\|_{L_{x'}^{\infty}L_z^2(\mathbb{R}_{-}^3)}+\|(1+|x'|)\bar{v}_2\|_{L^{\infty}(\mathbb{R}_{-}^3)}+\|(1+|z|)\bar{v}_2\|_{L^{\infty}(\mathbb{R}_{-}^3)}\big)\notag\\
&+b(R) \big(\|(1+|x'|)^{\frac{3}{2}}\nabla \bar{v}_2\|_{L_{x'}^{\infty}L_z^2(\mathbb{R}_{-}^3)}+\|(1+|x'|)^2\nabla\bar{v}_2\|_{L^{\infty}(\mathbb{R}_{-}^3)}+\|(1+|z|)^2\nabla\bar{v}_2\|_{L^{\infty}(\mathbb{R}_{-}^3)}\big)\notag\\
&+b(R) \big(\sup_{s\in\mathbb{R}}s^{3-\frac{1}{p}}\|\widetilde{\nabla}^2 \bar{v}_2\|_{L_r^p(s,s+1;L_z^q(\mathbb{R}_{-}))}+\||z|^3\nabla^2\bar{v}_2\|_{L^{\infty}(\mathbb{R}_{-}^3)}\big)\notag\\
&+b(R) \big(\|(1+|x'|)^{\frac{3}{2}}\bar{q}_2\|_{L_{x'}^{\infty}L_z^2(\mathbb{R}_{-}^3)}+\|(1+|x'|)^2 \bar{q}_2 \|_{L^{\infty}(\mathbb{R}_{-}^3)}+\|(1+|z|)^2 \bar{q}_2 \|_{L^{\infty}(\mathbb{R}_{-}^3)}\big)\notag\\
&+b(R) \big(\sup_{s\in\mathbb{R}}s^{3-\frac{1}{p}}\|\widetilde{\nabla} \bar{q}_2\|_{L_r^p(s,s+1;L_z^q(\mathbb{R}_{-}))}+\||z|^3\nabla\bar{q}_2\|_{L^{\infty}(\mathbb{R}_{-}^3)}\big),\label{wholespaceforce}
\end{align}
where $2\leq p\leq q <\infty$, and $b(R)$ a sufficiently small coefficient depending on $R$.
We note that, for a fixed $p$, the number $R^{*}_{lower,1}$ is taken uniformly in $\zeta$ satisfying $\|\zeta\|_{\mathcal{M}^p}\leq M$. Then, taking $\bar{v}_3$ as the new boundary data for \eqref{correctlower} and iterating between \eqref{correctlower} and \eqref{correctR3}, we find that there exists $R^{*}_{lower}\geq R^{*}_{lower,1}$ such that if $R\geq R^{*}_{lower}$ then we obtain a solution $(\bar{v}_2,\bar{q}_2)$ for \eqref{correct} satisfying
\begin{align}
&\|(\bar{v}_2,\bar{q}_2)\|_{\mathcal{X}(\mathbb{R}_{1,-}^2)}+\sup_{s>2}s^2\|\bar{q}_2\|_{W^{1-1/p,p}((s,s+1))}+\sup_{s>2}s^2\|\widetilde{\nabla}\bar{v}_2\|_{W^{1-1/p,p}((s,s+1))}\notag\\
&+\|(1+|z|)\bar{v}_2\|_{L^{\infty}(\mathbb{R}_{1,-}^2)}+\|(1+|z|)^2\widetilde{\nabla}\bar{v}_2\|_{L^{\infty}(\mathbb{R}_{1,-}^2)}+\|\bar{v}_2(1,z)\|_{W_z^{2,2}(\mathbb{R}_{-})}\notag\\
   &\lesssim_p  R^{-\frac{1}{p}}(\|v_0\|_{X(\mathbb{R}_{1,-}^2\cap \textrm{supp}\phi_3)}\|v_0\|_{\mathcal{X}_1(\mathbb{R}_{1,-}^2\cap \textrm{supp}\phi_3)}+|\bar{a}| \|r^{\frac{1}{2}}w_0\|_{L_r^{\infty}L_z^2(\mathbb{R}_{1,-}^2\cap \textrm{supp}\phi_3)})\|\zeta\|_{\mathcal{M}^p(\mathbb{R}_1)}\notag\\
   &+ R^{-\frac{1}{p}}(|\bar{a}| \|r^{\frac{3}{2}}\widetilde{\nabla} w_0\|_{L_r^{\infty}L_z^2(\mathbb{R}_{1,-}^2\cap \textrm{supp}\phi_3)}+\|v\|_{W^{2,2}(\mathbb{R}_{1,-}^2\cap \textrm{supp}\widetilde{\nabla}\phi_3)})\|\zeta\|_{\mathcal{M}^p(\mathbb{R}_1)}\notag\\
   &+|\bar{a}| R^{-1}\|\zeta\|_{\mathcal{M}^p(\mathbb{R}_1)}+\|v\|_{W^{1,p}(\mathbb{R}_{1,-}^2\cap \textrm{supp}\widetilde{\nabla}\phi_3)},\label{vlowerspacewithforce}
\end{align}
with $2<p<\infty$. For a fixd $p$, the number $R^{*}_{lower}$ is again taken uniformly in $\zeta$ satisfying $\|\zeta\|_{\mathcal{M}^p}\leq M$. We note that the right-hand side of \eqref{vlowerspacewithforce} is for the first round of the iteration taking into account the estimate of the first round of the iteration of $(\bar{v}_1,\bar{q}_1)$ as in \eqref{XX2}. 

To close the iteration between the lower half-space and the right half-space, we consider the right half-space problem again and construct a correction solution with homogeneous forcing and non-homogeneous boundary conditions generated by $\bar{v}_2$. The terms $\varepsilon_{r}^e$, $\varepsilon_{w}^e$ and $\varepsilon_z^o$ at the next iteration step in \eqref{transformedomegapsi3} are given by $\bar{v}_2(x',z)$ at $|x'|=1$. Since $\partial_z\bar{v}_{x_1,2}=\partial_z\bar{v}_{x_2,2}=\bar{v}_{z,2}=0$ at $(|x'|,0)$ with $|x'|=1$ in \eqref{correct}, we have $\partial_z\varepsilon_r(1,0)=\partial_z\varepsilon_w(1,0)=\varepsilon_z(1,0)=0$. Therefore, for $\varepsilon_z^o$, considering the Fourier transform with respect to $z$, we obtain
\begin{align}
   &\|\widehat{\varepsilon_z^o}(1,\xi)\|_{L_{\xi}^2(\mathbb{R})}+\|\xi\widehat{\varepsilon_z^o}(1,\xi)\|_{L_{\xi}^2(\mathbb{R})}+\|\xi\partial_r\widehat{\varepsilon_z^o}(1,\xi)\|_{L_{\xi}^2(\mathbb{R})}
\notag\\
   &\lesssim \|\varepsilon_z^o(1,z)\|_{L_z^2(\mathbb{R})}+\|\partial_z(\varepsilon_z^o)(1,z)\|_{L_z^2(\mathbb{R})}+\|\partial_z\partial_r(\varepsilon_z^o)(1,z)\|_{L_z^2(\mathbb{R})}\notag\\
    &\lesssim \|\varepsilon_z(1,z)\|_{L_z^2(\mathbb{R_{-}})}+\|\partial_z\varepsilon_z(1,z)\|_{L_z^2(\mathbb{R_{-}})}+\|\partial_r\partial_z\varepsilon_z(1,z)\|_{L_z^2(\mathbb{R}_{-})}\notag\\
    &\lesssim \|\bar{v}_2(1,z)\|_{W_z^{2,2}(\mathbb{R}_{-})}.\notag
\end{align}
Here, we used $\varepsilon_z(1,0)=0$ to show $\partial_z(\varepsilon_z^o)(1,z)=(\partial_z\varepsilon_z)^e(1,z)$.
Moreover, by taking a cut-off function $\chi_L$ satisfying $L=|\xi|^{-1}$,
\[\chi_L(z)=1 \quad\textrm{on}\quad |z|<L,\quad\textrm{and}\quad \chi_L(z)=0 \quad\textrm{on}\quad |z|>2L,\]
we obtain
\begin{align}
    |\widehat{\varepsilon_z^o}(1,\xi)|
    &=\Big|\int_{\mathbb{R}}\varepsilon_z^o(1,z)e^{-iz\xi}dz\Big|\notag\\
    &=\Big|\int_{\mathbb{R}}\chi_{L}\varepsilon_z^o(1,z)e^{-iz\xi}dz+\int_{\mathbb{R}}(1-\chi_{L})\varepsilon_z^o(1,z)e^{-iz\xi}dz\Big|\notag\\
    &\lesssim \log(1+L)\|(1+|z|)\varepsilon_z(1,z)\|_{L^{\infty}(\mathbb{R}_{-})}+\Big|\int_{\mathbb{R}}\partial_z\big((1-\chi_{L})\varepsilon_z^o(1,z)\big)\xi^{-1}e^{-iz\xi}dz\Big|\notag\\
      &\lesssim \log(1+L)\|(1+|z|)\varepsilon_z(1,z)\|_{L^{\infty}(\mathbb{R}_{-})}\notag\\
      &+|L\xi|^{-1}\big(\|(1+|z|)\varepsilon_z(1,z)\|_{L^{\infty}(\mathbb{R}_{-})}+\|(1+|z|)^2\partial_z\varepsilon_z(1,z)\|_{L^{\infty}(\mathbb{R}_{-})}\big)\notag\\
       &\lesssim \max\{1-\log|\xi|,1\}\big(\|(1+|z|)\varepsilon_z(1,z)\|_{L^{\infty}(\mathbb{R}_{-})}+\|(1+|z|)^2\partial_z\varepsilon_z(1,z)\|_{L^{\infty}(\mathbb{R}_{-})}\big).\notag
\end{align}
We then note that $\|(1+|z|)\varepsilon_z(1,z)\|_{L^{\infty}(\mathbb{R}_{-})}+\|(1+|z|)^2\partial_z\varepsilon_z(1,z)\|_{L^{\infty}(\mathbb{R}_{-})}$ is bounded from above by the right-hand side of \eqref{vlowerspacewithforce}. The argument for $\varepsilon_{w}^e$ and $\varepsilon_r^e$ is the same, which implies that $\| (\varepsilon_{r}^e,\varepsilon_{w}^e,\varepsilon_z^o)\|_Z<\infty$. 
This right half - lower half iteration provides the series 
\begin{align}\label{right-lower.iteration.series}
(\bar{v}, \bar{q}) = \sum_{j=1}^\infty (\bar{v}^{(j)}_+, \bar{q}^{(j)}_+) + \sum_{j=1}^\infty (\bar{v}^{(j)}_-,\bar{q}^{(j)}_-),
\end{align}
where  $(\bar{v}^{(j)}_+, \bar{q}^{(j)}_+)$ is the $j$th step of the correction by the right half-space problem \eqref{r=1correctangle'}-\eqref{r=1correctangle}, while $(\bar{v}^{(j)}_-, \bar{q}^{(j)}_-)$ is the $j$th step of the correction by the lower half-space problem \eqref{correct}. 
For $j\geq 2$ the right-hand side of \eqref{XX2} is only the term $\|(\varepsilon_w^e,\varepsilon_r^e,\varepsilon_z^o)\|_Z$, which is estimated from above by $C(\| (1+|z|)\bar{v}^{(j-1)}_-\|_{L^\infty(\mathbb{R}^2_{1,-})} + \| (1+|z|)^2 \widetilde\nabla \bar{v}^{(j-1)}_-\|_{L^\infty (\mathbb{R}^2_{1,-})} + \|\bar{v}_-^{(j-1)} (1,z)\|_{W^{2,2}_z(\mathbb{R}_-)})$. On the other hand, for $j\geq 2$ the right-hand side of \eqref{vlowerspacewithforce} is replaced by $CR^{-\frac1p}$ multiples of the left-hand side of \eqref{XX2} for $(\bar{v}_+^{(j-1)},\bar{q}_+^{(j-1)})$. Here $C$ is independent of $R$. Therefore, by taking $R\geq \max \{R^{*}_{right},R^{*}_{lower}\}$ sufficiently large, we observe that the series \eqref{right-lower.iteration.series} converges whenever $\|\zeta\|_{\mathcal{M}^p}\leq M$; in particular, $\sum_{j=1}^\infty (\bar{v}^{(j)}_-,\bar{q}^{(j)}_-)$ converges in the norm used in the left-hand side of \eqref{vlowerspacewithforce}, while $\sum_{j=1}^\infty (\bar{v}^{(j)}_+, \bar{q}^{(j)}_+)$ converges in the norm used in the left-hand side of \eqref{XX2}.
Summing up these, we obtain Proposition \ref{prop.decay.linear}. The proof is complete.

\section{Construction of the interface function $\zeta$}\label{sec.interface}

In this section, we construct the interface function $\zeta$. Recalling the boundary conditions in \eqref{eq.zeta}, we consider the following equations.
\begin{equation}
    \begin{cases}
        \sigma H(\zeta_n)-g\zeta_n= \widetilde \nu_{n-1}^\bot \cdot D(u_{n-1,r},u_{n-1,z}) \widetilde \nu_{n-1}-q_{n-1}-\frac{1}{2}\bar{a}^2r^{-2},\quad r>1,\,z=\zeta_{n-1}(r),\\
        \gamma+\frac{\sigma\zeta_n'}{\sqrt{1+|\zeta_n'|^2}}(1)=0,\label{ODE}
    \end{cases}
\end{equation}
with constants $|\gamma|<\sigma$ and $g>0$. To solve \eqref{ODE}, we begin by considering $\zeta_0$ that satisfies the following ODE.
\begin{equation} 
    \begin{cases}
        \sigma H(\zeta_0)-g\zeta_0=0,\quad 1<r<\infty,\\
        \gamma+\frac{\sigma\zeta_0'}{\sqrt{1+|\zeta_0'|^2}}(1)=0.\label{ODE0}
    \end{cases}
\end{equation}
We state the following theorem for the equation \eqref{ODE0}.
\begin{thm}\label{ODE.zeta0} Assume that $g>0$, $\sigma>0$, and $|\gamma|<\sigma$. Then there exists a smooth solution $\zeta_0$ on $[1,\infty)$ to the equation \eqref{ODE0}. Moreover, there exists a constant $\lambda>0$, such that 
\begin{equation}
   |\frac{d^k\zeta_0(r)}{dr^k}|\lesssim_{k} e^{-\lambda(r-1)}, \label{decayzeta}
\end{equation}
for any $k\in\mathbb{N}$.     
\end{thm}
\begin{proof} To construct the solution to \eqref{ODE0}, we fix $l>2$ and consider the following ODE for $\zeta_l$.
\begin{equation} 
    \begin{cases}
        \sigma H(\zeta_l)-g\zeta_l=0,\quad 1<r<l,\\
        \gamma+\frac{\sigma\zeta_l'}{\sqrt{1+|\zeta_l'|^2}}(1)=0,\\
        \zeta_l'(l)=0.\label{0lODE}
    \end{cases}
\end{equation}
To solve \eqref{0lODE}, we return to the two-dimensional surface and consider
\begin{equation} 
    \begin{cases}
        \sigma H(\Xi_l)-g\Xi_l=0\quad \textrm{in}\quad B_{1,l},\\
        \gamma+\frac{\sigma\nabla'\Xi_l}{\sqrt{1+|\nabla'\Xi_l|^2}}\cdot  x'=0\quad\textrm{on}\quad |x'|=1,\\
        \nabla'\Xi_l\cdot x'=0 \quad\textrm{on}\quad |x'|=l.\label{2D0lODE}
    \end{cases}
\end{equation}
Here $B_{1,l}=\{x'=(x_1,x_2)\mid 1<|x'|<l\}$.
The variational problem associated with \eqref{2D0lODE} is to find the minimizer $\Xi_l$ of the energy function $\mathcal{G}(\Xi)$, which is given by
\begin{equation}
   \mathcal{G}(\Xi)=\int_{1<|x'|<l} \frac{1}{2}g\Xi^2+\sigma \sqrt{1+|\nabla'\Xi|^2}dx'- \int_{|x'|=1}\gamma\Xi ds. \label{variation}
\end{equation}
By \cite[Definition 7.1, Theorem 7.4 and 7.5]{finn2012equilibrium}, there exists a $\Xi_l\in C(\overline{B_{1,l}})\cap C^{\infty}(B_{1,l})$ which satisfies the first equation in \eqref{2D0lODE} and for any $\Psi\in W^{1,1}(B_{1,l})$,
\begin{equation}
  \int_{1<|x'|<l} g\Xi_l\Psi+\sigma \frac{\nabla'\Xi_l\cdot\nabla'\Psi}{\sqrt{1+|\nabla'\Xi_l|^2}}dx'- \int_{|x'|=1}\gamma\Psi ds=0. \label{variation2}
\end{equation}
By \cite[Definition 7.1]{finn2012equilibrium}, such $\Xi_l$ is called the variation solution to \eqref{variation}. Moreover, by \cite[Theorem 7.6]{finn2012equilibrium}, $\Xi_l$ is the unique variation solution to \eqref{variation}. Since the equations \eqref{2D0lODE} remain invariant under a rotation around the origin, by the uniqueness, we obtain that $\Xi_l$ is radial symmetric. Therefore, $\zeta_l(r)=\Xi_l(x')$ is continuous on $[1,l]$ and smooth in $(1,l)$, with $r=|x'|$. Since 
\[
    \sigma\Big(\frac{r\zeta_l'}{\sqrt{1+|\zeta_l'|^2}}\Big)'=gr\zeta_l\in C[1,l],
\]
we have \[
    Z(r):=\frac{\zeta_l'(r)}{\sqrt{1+|\zeta_l'(r)|^2}}\in C^1[1,l].
   \]
It's easy to verify that $|Z(r)|<1$ for $1<r<l$. Moreover, since $Z(r)$ is continuous on the boundary $r=1$ and $r=l$, we obtain from \eqref{variation2} that 
 \begin{equation}
     |Z(1)|=|\gamma\sigma^{-1}|<1,\quad \textrm{and}\quad Z(l)=0. \label{zeta'boudanrybounded}
 \end{equation}
\eqref{zeta'boudanrybounded} indicates that $|Z(r)|<1$ on $[1,l]$. Therefore, 
\[    (\zeta_l')^2=\frac{Z^2}{1-Z^2}\in C^1[1,l],\]
which indicates that \[ \zeta_l'=Z\sqrt{1+|\zeta'|^2}\in C^1[1,l].\]
By iterating this procedure, we conclude that $\zeta_l\in C^{\infty}[1,l]$ is a strict solution to \eqref{0lODE}.

We now construct the solution to \eqref{ODE0} by demonstrating the uniformly boundedness of $\zeta_l$ with respect to $l$. Differentiating the equation $\sigma H(\zeta)-g\zeta=0$, we obtain that
\begin{align}
    \frac{\sigma\zeta'''}{(1+|\zeta'|^2)^{\frac{3}{2}}}+\frac{\sigma\zeta''}{r(1+|\zeta'|^2)^{\frac{3}{2}}}-\frac{3\sigma|\zeta''|^2\zeta'}{(1+|\zeta'|^2)^{\frac{5}{2}}}-\frac{\sigma\zeta'}{r^2(1+|\zeta'|^2)^{\frac{1}{2}}}-g\zeta'=0 \quad \textrm{in} \quad 1<r<l.\label{zeta'ODE}
\end{align}
When $\gamma>0$, by the boundary conditions in \eqref{0lODE}, we have $\zeta_l'(1)<0$ and $\zeta_l'(l)=0$. Applying the maximum principle for elliptic equations to $\zeta'$ in \eqref{zeta'ODE}, we obtain that $\zeta_l'<0$ on $[1,l)$. If $\zeta_l(l)<0$, then since $\zeta_l'(l)=0$, the equation $\sigma H(\zeta_l)-g\zeta_l=0$ gives $\zeta_l''<0$ on $[l-\delta,l]$ for some small $\delta>0$. This and $\zeta'(l)=0$ imply that $\zeta_l'>0$ on $[l-\delta,l)$, which contradicts $\zeta_l'<0$. Therefore, $\zeta_l(l)\geq0$ when $\gamma>0$. This gives $\zeta_l>0$ on $[1,l)$ since $\zeta_l'<0$ on $[1,l)$. Again, the equation $\sigma H(\zeta_l)-g\zeta_l=0$ gives $\zeta_l''>0$ on $[1,l)$. Conversely, when $\gamma<0$, we obtain that $\zeta_l<0$, $\zeta_l'>0$ and $\zeta_l''<0$ on $[1,l)$. As for $\gamma=0$, obviously $\zeta_{l}\equiv0$ is the solution. The above discussion shows that $|\zeta_l'|$ and $|\zeta_l|$ are monotonically decreasing on $[1,l]$. 

We now aim to show that $\sup_{l>2}|\zeta_l(1)|<\infty$. When $\gamma>0$, since $\zeta_l'<0$ on $[1,l)$, we get $\zeta_l(2)>\zeta_l(1)-\zeta_l'(1)$. If $\zeta_l(1)$ is large enough, we have $\zeta_l(r)>\zeta_l(1)/2$ for any $1<r<2$, which implies that
\begin{align}
    \zeta_l''(r)\geq g\sigma^{-1}(1+|\zeta_l'(r)|^2)^{\frac{3}{2}}\zeta_l(r)-(1+|\zeta_l'(r)|^2)\zeta_l'(r)\gtrsim_{g,\sigma} \zeta_l(r)\gtrsim_{g,\sigma} \frac{1}{2}\zeta_l(1).\label{zeta''>>}
\end{align}
If $\zeta_l(1)$ is large enough, \eqref{zeta''>>} implies that $\zeta_l'(2)>0=\zeta_l'(l)$, which contradicts the maximal principle. Therefore, for $\gamma>0$, we have $\sup_{l>2}|\zeta_l(1)|<\infty$. The same argument applies when $\gamma<0$. 

Then, for any $L>2$, by noticing that 
\begin{align}
    \sigma|\zeta_l''(r)|&\leq \sigma(1+|\zeta_l'(r)|^2)|\zeta_l'(r)|+g(1+|\zeta_l'(r)|^2)^{\frac{3}{2}}|\zeta_l(r)|\notag\\&
    \leq \sigma(1+|\zeta_l'(1)|^2)|\zeta_l'(1)|+g(1+|\zeta_l'(1)|^2)^{\frac{3}{2}}|\zeta_l(1)|,
\end{align}
we obtain that 
\begin{equation}
    \sup_{l>L}\|\zeta_l\|_{C^2[1,L]}\lesssim_{\sigma,\gamma,g,L} 1+\sup_{l>2}|\zeta_l(1)|<\infty.
\end{equation}
By the convergence argument, we obtain a subsequence $\zeta_{l_j}$ such that $\lim_{l_j\to\infty}\zeta_{l_j}=\zeta_0$ in $C^2[1,L]$ for any $L>2$. We can check that $\zeta_0$ is actually the smooth solution on $[1,\infty )$ to \eqref{ODE0}. Recalling that $|\zeta_l|$ and $|\zeta_l'|$ are monotonically decreasing, we obtain that $|\zeta_0|$ and $|\zeta_0'|$ are also monotonically decreasing. Thus, $\zeta_0$ and $\zeta_0'$ converge as $r$ goes to infinity. Recalling the sign of $\zeta_0$ and $\zeta_0'$, by the identity $\sigma H(\zeta_0)-g\zeta_0=0$, it can be easily verified that the limit must be 0. Precisely, we have
\begin{equation}
\lim_{r\to\infty}\zeta_0(r)=\lim_{r\to\infty}\zeta_0'(r)=\lim_{r\to\infty}\zeta_0''(r)=0.
\end{equation}
To derive the precise decay rates of $\zeta_0$, we take $\lambda>0$ sufficiently small. Then, for any $1<r<\infty$,
\begin{equation}
    \frac{(\zeta_0-|\zeta_0(1)|e^{-\lambda(r-1)})''}{(1+|\zeta_0'|^2)^{\frac{3}{2}}}+\frac{(\zeta_0-|\zeta_0(1)|e^{-\lambda(r-1)})'}{r\sqrt{1+|\zeta_0'|^2}}-g(\zeta_0-|\zeta_0(1)|e^{-\lambda(r-1)})>0.
\end{equation}
The maximal principle for elliptic equations indicates that $\zeta_0(r)\leq |\zeta_0(1)|e^{-\lambda(r-1)}$. Then by classical regularity theory for elliptic equations, we conclude that all derivatives of $\zeta_0$ decay exponentially. This completes the proof.     
\end{proof}

It remains to consider the forced equations in order to solve equation \eqref{ODE}. 
we consider the following ODE for $\zeta_f$.
    \begin{equation}
    \begin{cases}
        \sigma H(\zeta_f+\zeta_0)-g(\zeta_f+\zeta_0)=f,\quad 1<r<\infty,\\
       \zeta_f'(1)=0,
       \label{ODEerror1}
    \end{cases}
\end{equation}
By Taylor expansion with respect to $x$, we have 
\begin{equation}
    \frac{y+x}{\sqrt{1+|y+x|^2}}= \frac{y}{\sqrt{1+y^2}}+ \frac{x}{(1+y^2)^{\frac{3}{2}}}+3\int_0^x\frac{(s-x)(s+y)}{(1+|s+y|^2)^{\frac{5}{2}}}ds.\label{taylor}
\end{equation}
Since 
\begin{equation}
    rH(\zeta)=\Big(\frac{r\zeta'}{\sqrt{1+|\zeta'|^2}}\Big)',
\end{equation}
by taking $y=\zeta_0'$ and $x=\zeta_f'$ in \eqref{taylor}, we obtain that 
\begin{align}
    rf&=\sigma\Big(\frac{r(\zeta_0'+\zeta_f')}{\sqrt{1+|\zeta_0'+\zeta_f'|^2}}\Big)'-rg(\zeta_0+\zeta_f)\notag\\
    &=\sigma \Big(\frac{r\zeta_0'}{\sqrt{1+|\zeta_0'|^2}}+\frac{r\zeta_f'}{(1+|\zeta_0'|^2)^{\frac{3}{2}}}+3r\int_{0}^{\zeta_f'}\frac{(s-\zeta_f')(s+\zeta_0')}{(1+|s+\zeta_0'|^2)^{\frac{5}{2}}}ds\Big)'-rg(\zeta_0+\zeta_f)\notag\\
    &=\sigma \Big(\frac{r\zeta_f'}{(1+|\zeta_0'|^2)^{\frac{3}{2}}}+3r\int_{0}^{\zeta_f'}\frac{(s-\zeta_f')(s+\zeta_0')}{(1+|s+\zeta_0'|^2)^{\frac{5}{2}}}ds\Big)'-rg\zeta_f.
\end{align}
Let \[M(s,\zeta_0)=\frac{(s+\zeta_0')}{(1+|s+\zeta_0'|^2)^{\frac{5}{2}}},\]
we have \begin{align}
    f
    &=\sigma r^{-1}\Big(\frac{r\zeta_f'}{(1+|\zeta_0'|^2)^{\frac{3}{2}}}\Big)'+\sigma r^{-1}\Big(3r\int_{0}^{\zeta_f'}(s-\zeta_f')M(s,\zeta_0)ds\Big)'-g\zeta_f\notag\\
    &=\sigma r^{-1}\Big(\frac{r\zeta_f'}{(1+|\zeta_0'|^2)^{\frac{3}{2}}}\Big)'-g\zeta_f+3\sigma r^{-1}\int_{0}^{\zeta_f'}(s-\zeta_f')M(s,\zeta_0)ds+3\sigma \int_{0}^{\zeta_f'}(s-\zeta_f')\frac{d}{dr}M(s,\zeta_0)ds\notag\\
    &-3\sigma \int_{0}^{\zeta_f'}\zeta_f''M(s,\zeta_0)ds-3\sigma \zeta_f''\zeta_f'M(0,\zeta_0).\label{f=sigma}
\end{align}
The third to sixth terms on the right-hand side of \eqref{f=sigma} are regarded as perturbation terms. By applying the classical elliptic theory (see, e.g., \cite[Chapter 11, Section 6, Theorem 2]{krylov2024lectures}) and iteration method to \eqref{f=sigma}, for $1<p<\infty$, we can obtain $\zeta_f\in W^{2,p}(\mathbb{R}_1)$ if $\|f\|_{L^p(\mathbb{R}_1)}$ is small enough. Therefore, for the equations
\begin{equation}
    \begin{cases}
        \sigma H(\zeta)-g\zeta=f,\quad 1<r<\infty,\\
       \gamma+\frac{\sigma\zeta'}{\sqrt{1+|\zeta'|^2}}(1)=0,
       \label{ODEf}
    \end{cases}
\end{equation}
we have the following theorem. Let us recall that the norm $\| \zeta - \zeta_0\|_{\mathcal{Z}_\delta^p}$ is defined by \eqref{def.Z_delta^p}.

\begin{thm}\label{est.ODE.zetaf}
Let $1<p_1, p_2 <\infty$ and $0<\delta<1$. Assume that $f\in L^{p_1}(\mathbb{R}_1)$ with $\|f\|_{L^{p_1}(\mathbb{R}_1)}$ sufficiently small. Then there exists a solution $\zeta\in W^{2,p_1}(\mathbb{R}_1)$ to \eqref{ODEf} satisfying the following statements. 

\noindent {\rm (i)} Let $\zeta_0$ be the solution in Theorem \ref{ODE.zeta0}, and set $\zeta_f=\zeta-\zeta_0$. Then we have
\begin{equation}
      \|\zeta_f\|_{W^{2,p_1}(\mathbb{R}_1)}\lesssim_{p_1,g,\gamma,\sigma} \|f\|_{L^{p_1}(\mathbb{R}_1)}.
\end{equation}
If in addition $f$ satisfies 
\begin{align}\label{ode.condition.1}
\| (r-1)^\delta f\|_{L^\infty ((1,3))} + \| (r-1)^\delta f\|_{W^{1-1/p_2,p_2}((1,3))} + \| r^2 f\|_{L^\infty (\mathbb{R}_2)} + \sup_{s>2} s^2 \| f\|_{W^{1-1/p_2,p_2}((s,s+1))}<\infty,
\end{align}
then 
\begin{align}
\begin{split}
      \| \zeta_f \|_{\mathcal{Z}_\delta^{p_2}} & \lesssim_{p_2,g,\gamma,\sigma} \| (r-1)^\delta f\|_{L^\infty ((1,3))} + \| (r-1)^\delta f\|_{W^{1-1/p_2,p_2}((1,3))} +   \| r^2 f\|_{L^\infty (\mathbb{R}_2)} \\
      & \quad + \sup_{s>2} s^2 \| f\|_{W^{1-1/p_2,p_2}((s,s+1))}.
      \label{decayzetafzeta'fzeta''f}
      \end{split}
\end{align}

\noindent {\rm (ii)} If $\|f_1\|_{L^{p_1}(\mathbb{R}_1)}$ and $\|f_2\|_{L^{p_1}(\mathbb{R}_1)}$ are sufficiently small, then
\begin{equation}
      \|\zeta_{f_1}-\zeta_{f_2}\|_{W^{2,p_1}(\mathbb{R}_1)}\lesssim_{p_1,g,\gamma,\sigma} \|f_1-f_2\|_{L^{p_1}(\mathbb{R}_1)}. \label{f1-f2Lp}
\end{equation}
If in addition $f_1$ and $f_2$ satisfy \eqref{ode.condition.1}, then
\begin{align}
\begin{split}
\| \zeta_{f_1} -\zeta_{f_2} \|_{\mathcal{Z}_\delta^{p_2}} & \lesssim_{p_2,\delta,g,\gamma,\sigma} \| (r-1)^\delta (f_1-f_2) \|_{L^\infty ((1,3))} + \| (r-1)^\delta (f_1-f_2) \|_{W^{1-1/p_2,p_2}((1,3))} \\
& \qquad + \| r^2 (f_1-f_2) \|_{L^\infty (\mathbb{R}_2)}  + \sup_{s>2} s^2 \| f_1-f_2 \|_{W^{1-1/p_2,p_2}((s,s+1))}. \label{f1-f2Linfty}
\end{split}
\end{align}  

\end{thm} 

\begin{proof} We have already proved the first assertion of (i). For the latter assertion of (i), we first recall \eqref{f=sigma} and obtain that
\begin{align}
    f
    &=r^{-1}\sigma\Big(\frac{r\zeta_f'}{(1+|\zeta_0'|^2)^{\frac{3}{2}}}\Big)'-g\zeta_f+3\sigma r^{-1}\int_{0}^{\zeta_f'}(s-\zeta_f')M(s,\zeta_0)ds+3\sigma \int_{0}^{\zeta_f'}(s-\zeta_f')\frac{d}{dr}M(s,\zeta_0)ds\notag\\
    &-3\sigma \int_{0}^{\zeta_f'}\zeta_f''M(s,\zeta_0)ds-3\sigma \zeta_f''\zeta_f'M(0,\zeta_0)\notag\\
    &= \frac{\sigma\zeta_f''}{(1+|\zeta_0'|^2)^{\frac{3}{2}}}+\frac{\sigma\zeta_f'}{r(1+|\zeta
    _0'|^2)^{\frac{3}{2}}}-\frac{3\sigma\zeta_0'\zeta_0''\zeta_f'}{(1+|\zeta_0'|^2)^{\frac{5}{2}}}-g\zeta_f+3\sigma r^{-1}\int_{0}^{\zeta_f'}(s-\zeta_f')M(s,\zeta_0)ds\notag\\
    &+3\sigma \int_{0}^{\zeta_f'}(s-\zeta_f')\frac{d}{dr}M(s,\zeta_0)ds-3\sigma \int_{0}^{\zeta_f'}\zeta_f''M(s,\zeta_0)ds-3\sigma \zeta_f''\zeta_f'M(0,\zeta_0).\label{fsigma2}
\end{align}
Let 
\begin{align}
\begin{split}
     F_1&=(1+|\zeta_0'|^2)^\frac32 f+\frac{3\sigma\zeta_0'\zeta_0''\zeta_f'}{1+|\zeta_0'|^2} + g \zeta_f \big ( (1 + |\zeta_0'|^2)^\frac32 -1 \big )   \\
     & \quad  + (1+|\zeta_0'|^2)^\frac32 \Big (-3\sigma r^{-1}\int_{0}^{\zeta_f'}(s-\zeta_f')M(s,\zeta_0)ds-3\sigma \int_{0}^{\zeta_f'}(s-\zeta_f')\frac{d}{dr}M(s,\zeta_0)ds \\
     & \qquad +3\sigma \int_{0}^{\zeta_f'}\zeta_f''M(s,\zeta_0)ds \Big ).\label{F1fsigma}
\end{split}
\end{align} 
Combining \eqref{fsigma2} and \eqref{F1fsigma}, we obtain that
\begin{equation*}
    \sigma \Big (1- 3(1+  |\zeta_0'|^2)^\frac32 \zeta_f' M(0,\zeta_0)\Big )\zeta_f''+\sigma r^{-1}\zeta_f'-g\zeta_f=F_1,
\end{equation*}
that is, 
\begin{align}\label{eq.widetildeF_1}
 \sigma \zeta_f''+\sigma r^{-1}\zeta_f'-g\zeta_f=\widetilde F_1,
 \end{align}
 where 
 \begin{align*}
 \widetilde F_1 = \Big (1- 3(1+  |\zeta_0'|^2)^\frac32 \zeta_f' M(0,\zeta_0)\Big )^{-1} F_1 +  \Big \{ 1- \Big (1- 3(1+  |\zeta_0'|^2)^\frac32 \zeta_f' M(0,\zeta_0)\Big )^{-1} \Big \} \big ( \sigma r^{-1} \zeta_f' - g\zeta_f\big ).
 \end{align*}
Without loss of generality, we assume $\sigma=g=1$. 
We note that $\widetilde F_1$ contains only lower order terms about $\zeta_f$, and $(1+|\zeta_0'|^2)^{\frac{3}{2}}-1$ appearing in the definition of $F_1$ decays exponentially, and $\| \zeta_f\|_{C^1(\mathbb{R}_1)}\leq C \| \zeta_f\|_{W^{2,p_1}(\mathbb{R}_1)} \leq C \| f\|_{L^{p_1}(\mathbb{R}_1)}\ll 1$. By using the Bessel functions, we have the formula
\begin{align}
    \zeta_f(r)&=-K_0(r)\int_1^r sI_0(s) \widetilde F_1(s)ds+\frac{K_0(r)}{K_0'(1)}\int_1^{\infty}sI_0'(1)K_0(s) \widetilde F_1(s)ds
\notag\\
    &-I_0(r)\int_r^{\infty}sK_0(s) \widetilde F_1(s)ds.\label{Besselzeta1}
\end{align}
Then \eqref{decayzetafzeta'fzeta''f} follows from \eqref{eq.widetildeF_1} and \eqref{Besselzeta1}. 
The proof for (ii) is similar. This completes the proof.     
\end{proof}

As a corollary of Theorem \ref{est.ODE.zetaf}, we have the following theorem.
\begin{thm}\label{est.ODE.zeta} Let $p=p_0>0$ and $\delta=\delta_0\in (0,1)$ be the numbers in Proposition \ref{nearcontactangle}. Let $\zeta_{n-1}$ be the function
$\zeta$ appearing in Proposition \ref{nearcontactangle}, and let
$\chi_{2}$ be a smooth cut-off function satisfying $\chi_{2}=1$ on the ball of radius $\|\zeta_0\|_{L^\infty(\mathbb{R})} + 2$ centered at $(1,\zeta_0 (1))$, and $\chi_2=0$ outside the ball of radius $\|\zeta_0\|_{L^\infty (\mathbb{R}_1)} +3$ centered at $(1,\zeta_0 (1))$. 
There exists $\kappa_0>0$ such that the following statement holds. 
Set
\[
\Omega_{n-1}
=\{(r,z)\in\mathbb{R}^2\mid r>1,\ z<\zeta_{n-1}(r)\}.
\]
If 
\begin{align}\label{est.ODE.zeta.1}
\begin{split}
& \|\widetilde{u}_{n-1}\chi_2\|_{V_{\delta}^{2,p}(\Omega_{n-1})}+\|q_{n-1}\chi_2\|_{V_{\delta}^{1,p}(\Omega_{n-1})}+\| r^2\widetilde{\nabla}\widetilde{u}_{n-1}|_{z=\zeta_{n-1}(r)}\|_{L^{\infty}(\mathbb{R}_2)} + \| r^2q_{n-1}|_{z=\zeta_{n-1}(r)}\|_{L^{\infty}(\mathbb{R}_2)}\\
 & +\sup_{s>2}s^2\|\widetilde{\nabla}\widetilde{u}_{n-1}|_{z=\zeta_{n-1}(r)}\|_{W^{1-1/p,p}((s,s+1))} + \sup_{s>2}s^2\|q_{n-1}|_{z=\zeta_{n-1}(r)}\|_{W^{1-1/p,p}((s,s+1))}+ |\bar{a}|^2 + \|\zeta_{n-1}-\zeta_0\|_{\mathcal{Z}_\delta^p} \\
 & \leq \kappa_0,
\end{split}
\end{align}
then there exists a solution $\zeta_n$ to \eqref{ODE}, such that 
\begin{align}\label{est.ODE.zeta.2}
\begin{split}
     & \|\zeta_n-\zeta_0 \|_{\mathcal{Z}_\delta^p}\\
     &\lesssim C_{p,\delta,g,\gamma,\sigma,\zeta_{n-1}} \Big(\|\widetilde{u}_{n-1}\chi_2\|_{V_{\delta}^{2,p}(\Omega_{n-1})}+\|q_{n-1}\chi_2\|_{V_{\delta}^{1,p}(\Omega_{n-1})}+\| r^2\widetilde{\nabla}\widetilde{u}_{n-1}|_{z=\zeta_{n-1}(r)}\|_{L^{\infty}(\mathbb{R}_2)} \\
     & \quad + \| r^2q_{n-1}|_{z=\zeta_{n-1}(r)}\|_{L^{\infty}(\mathbb{R}_2)} + \sup_{s>2}s^2\|\widetilde{\nabla}\widetilde{u}_{n-1}|_{z=\zeta_{n-1}(r)}\|_{W^{1-1/p,p}((s,s+1))} \\
     & \qquad + \sup_{s>2}s^2\|q_{n-1}|_{z=\zeta_{n-1}(r)}\|_{W^{1-1/p,p}((s,s+1))}+ |\bar{a}|^2\Big).
     \end{split}
\end{align}
Here, when $p$, $\delta$, $g$, $\gamma$, and $\sigma$ are fixed, the constant $C_{p,\delta,g,\gamma,\sigma,\zeta_{n-1}}$ is taken uniformly in $\zeta_{n-1}$ satisfying \eqref{est.ODE.zeta.1}.

\end{thm} 

\begin{proof}
It is easy to verify that
\begin{align}
    &\int_1^2\rho^{p\delta-p+1} |\widetilde{\nabla}v|^p(r,\zeta_{n-1}(r))dr+\int_1^2\rho^{p\delta-p+1} |q|^p(r,\zeta_{n-1}(r))dr\notag\\
    &\lesssim\int_1^2\int_{-\infty}^{\zeta_{n-1}(r)}\rho^{p\delta-p} \chi_2|\widetilde{\nabla}v|^p(r,z)dzdr+\int_1^2\int_{-\infty}^{\zeta_{n-1}(r)}\rho^{p\delta-p+1}|\partial_z\chi_2||\widetilde{\nabla}v|^p(r,z)dzdr\notag\\
    &+\int_1^2\int_{-\infty}^{\zeta_{n-1}(r)}\rho^{p\delta-p+1} \chi_2|\widetilde{\nabla}v|^{p-1}|\widetilde{\nabla}^2v|(r,z)dzdr+\int_1^2\int_{-\infty}^{\zeta_{n-1}(r)}\rho^{p\delta-p} \chi_2|q|^p(r,z)dzdr\notag\\
    &+\int_1^2\int_{-\infty}^{\zeta_{n-1}(r)}\rho^{p\delta-p+1}|\partial_z\chi_2||q|^p(r,z)dzdr+\int_1^2\int_{-\infty}^{\zeta_{n-1}(r)}\rho^{p\delta-p+1} \chi_2|q|^{p-1}|\widetilde{\nabla}q|(r,z)dzdr\notag\\
     &\lesssim_{p,\delta} \|v\chi_2\|_{V_{\delta}^{2,p}(\Omega_{n-1})}^p+\|q\chi_2\|_{V_{\delta}^{1,p}(\Omega_{n-1})}^p.\notag
\end{align}
Moreover, by Proposition \ref{embedding.prop}, we have
\begin{align}
    \|\rho^{\delta-1+\frac{2}{p}}\widetilde{\nabla}v\chi_2\|_{L^{\infty}(\Omega_{n-1})}+\|\rho^{\delta-1+\frac{2}{p}}q\chi_2\|_{L^{\infty}(\Omega_{n-1})}
     \lesssim_{p,\delta,\zeta_{n-1}} \|v\chi_2\|_{V_{\delta}^{2,p}(\Omega_{n-1})}+\|q\chi_2\|_{V_{\delta}^{1,p}(\Omega_{n-1})}.\notag
\end{align}
Hence, by using the H\"{o}lder inequality, we have
 \begin{align}
  &\|\widetilde{\nabla}\widetilde{u}_{n-1}|_{z=\zeta_{n-1}(r)}\|_{L^{1+\varepsilon}(\mathbb{R}_1)}+\| q_{n-1}|_{z=\zeta_{n-1}(r)}\|_{L^{1+\varepsilon}(\mathbb{R}_1)}\notag\\
    &\lesssim_{p,\delta,\varepsilon} \|(r-1)^{\delta-1+\frac{1}{p}}\widetilde{\nabla}\widetilde{u}_{n-1}|_{z=\zeta_{n-1}(r)}\|_{L^p((1,2))}+\|(r-1)^{\delta-1+\frac{1}{p}}q_{n-1}|_{z=\zeta_{n-1}(r)}\|_{L^p((1,2))}\notag\\
     &+\|r^2\widetilde{\nabla}\widetilde{u}_{n-1}|_{z=\zeta_{n-1}(r)}\|_{L^{\infty}(\mathbb{R}_2)}+\| r^2q_{n-1}|_{z=\zeta_{n-1}(r)}\|_{L^{\infty}(\mathbb{R}_2)} \\
     & \lesssim_{p,\delta,\varepsilon} \kappa_0,\notag 
     \end{align}
 with some small $\varepsilon>0$. Then by Theorem \ref{ODE.zeta0} and \ref{est.ODE.zetaf}, there exists a solution to \eqref{ODE} such that $\zeta_n\in W^{2,1+\varepsilon}(\mathbb{R}_1)\hookrightarrow C^1(\mathbb{R}_1)$. As for \eqref{est.ODE.zeta.2}, it suffices to observe that, for $f=\widetilde \nu_{n-1}^\bot \cdot D(u_{n-1,r},u_{n-1,z}) \widetilde \nu_{n-1}-q_{n-1}-\frac{1}{2}\bar{a}^2r^{-2}$,
 \begin{align}\label{est.ODE.zeta.3}
 \begin{split}
& \| (r-1)^\delta f\|_{L^\infty ((1,3))} + \| (r-1)^\delta f\|_{W^{1-1/p,p}((1,3))} + \| r^2 f\|_{L^\infty (\mathbb{R}_2)} + \sup_{s>2} s^2 \| f\|_{W^{1-1/p,p}((s,s+1))}\\
 & \leq C_{p,\delta,g,\gamma,\sigma,\zeta_{n-1}} \Big(\|\widetilde{u}_{n-1}\chi_2\|_{V_{\delta}^{2,p}(\Omega_{n-1})}+\|q_{n-1}\chi_2\|_{V_{\delta}^{1,p}(\Omega_{n-1})}+\| r^2\widetilde{\nabla}\widetilde{u}_{n-1}|_{z=\zeta_{n-1}(r)}\|_{L^{\infty}(\mathbb{R}_2)} \\
     & \quad + \| r^2q_{n-1}|_{z=\zeta_{n-1}(r)}\|_{L^{\infty}(\mathbb{R}_2)} + \sup_{s>2}s^2\|\widetilde{\nabla}\widetilde{u}_{n-1}|_{z=\zeta_{n-1}(r)}\|_{W^{1-1/p,p}((s,s+1))} \\
     & \qquad + \sup_{s>2}s^2\|q_{n-1}|_{z=\zeta_{n-1}(r)}\|_{W^{1-1/p,p}((s,s+1))}+ |\bar{a}|^2\Big).
 \end{split}
 \end{align}
The inequality \eqref{est.ODE.zeta.3} is standard, and the details are omitted. The proof is complete. 
 \end{proof}

\section{Estimates for difference and nonlinear iteration}\label{sec.diff}

In this section we construct the sequence $\{(w_n, \widetilde u_n, q_n, \zeta_n)\}_{n=1}^\infty$ by iteration and show its convergence, which will prove Theorem \ref{mainthm1.1}.
Let $\zeta_0$ be the solution to \eqref{eq.zeta_0}, and let $w_0$ be the solution of the linearized problem \eqref{eq.w.linear} with $\zeta=\zeta_0$ and $f_\theta=0$, and let $(\widetilde u_0, q_0)$ be the solution of the linearized problem \eqref{eq.linear.u_ru_z} with $\zeta=\zeta_0$ and $\displaystyle \widetilde f = N_{r,z}[0,0,w_0] + \begin{pmatrix} \displaystyle -\frac{2\bar{a}w_0}{r^2}\\0\end{pmatrix}$.  Then, $(\widetilde u_n,w_n,q_n,\zeta_n)$ is inductively defined as follows: The interface function $\zeta_n$, $n\geq 1$, is defined as the solution of \eqref{ODE}, $w_n$ is defined as the solution of \eqref{eq.w.linear} with $\zeta=\zeta_n$ and $f_\theta=f_{\theta,n} =N_\theta[u_{r,n-1},u_{z,n-1},w_{n-1}]$, and $(\widetilde u_n,q_n)$ is defined as the solution of \eqref{eq.linear.u_ru_z} with $\zeta=\zeta_n$ and $\widetilde f = \widetilde f_n = N_{r,z}[u_{r,n-1},u_{z,n-1}, w_{n-1}] +  \begin{pmatrix} \displaystyle -\frac{2\bar{a}w_{n-1}}{r^2}\\0\end{pmatrix}$. To show the convergence we need to establish the estimates for the difference $\zeta_{n+1}-\zeta_n$, $w_{n+1}-w_n$, $(\widetilde u_{n+1}-\widetilde u_n, q_{n+1}-q_n)$. By its construction, the difference $\zeta_{n+1}-\zeta_n$ is estimated in terms of $(\widetilde u_n-\widetilde u_{n-1}, q_n-q_{n-1})$, while the differences $w_{n+1}-w_n$ and $(\widetilde u_{n+1}-\widetilde u_n, q_{n+1}-q_n)$ are estimated in terms of $\zeta_{n+1}-\zeta_n$, $w_{n}-w_{n-1}$, and $(\widetilde u_n-\widetilde u_{n-1}, q_n-q_{n-1})$.

\subsection{Global energy bound for the difference $w_{n+1}-w_n$ and $\widetilde u_{n+1}-\widetilde u_{n}$}\label{subsec.global.energy.diff}

We set $\Omega_n =\{(r,z)~|~r>1,~z<\zeta_n\}$. Let $\Phi_n: \mathbb{R}^2_{1,-}=\{(r,z)~|~r>1, z<0\}\rightarrow \Omega_n$ be
 the diffeomorphism defined as $\Phi_n: \mathbb{R}^2_{1,-} \ni (r,z)\mapsto (r, z+\zeta_n(r))\in \Omega_n$. In this subsection we give the global energy estimate for the difference of the pullbacks, i.e., $w_{n+1}\circ\Phi_{n+1}-w_{n}\circ \Phi_n$ and $\widetilde u_{n+1}\circ \Phi_{n+1}-\widetilde u_n\circ\Phi_n$ in $\mathbb{R}^2_{1,-}$. Let us start from the estimate of $w_{n+1}\circ\Phi_{n+1}-w_{n}\circ \Phi_n$.
 
\begin{prop}\label{prop.w.diff} There exists $C>0$ such that 
\begin{align}
\begin{split}
& \| w_{n+1}\circ\Phi_{n+1}-w_{n}\circ \Phi_n\|_{H^1_{1/2} (\mathbb{R}^2_{1,-})} \\
& \leq C( 1+ \| \zeta_n'\|_{L^\infty(\mathbb{R}_1)} + \| \zeta_{n+1}'\|_{L^\infty (\mathbb{R}_1)})^2 \Big ( \| f_{\theta,n+1}\circ \Phi_{n+1}-f_{\theta,n}\circ\Phi_n\|_{L^2_{3/2}(\mathbb{R}^2_{1,-})} \\
& \qquad + \big (|\bar{a}| + \| w_n\circ\Phi_n \|_{H^1_{1/2}(\mathbb{R}^2_{1,-})} \big ) \| \zeta_{n+1}'-\zeta_n'\|_{L^\infty (\mathbb{R}_1)} \Big ).
\end{split}
\end{align}
Here $C$ is independent of $n$.
\end{prop}

\begin{proof} Set $h_n\circ \Phi_n$, where $h_n=\frac{w_n}{r}$. Then $g_n=h_n\circ \Phi_n$ satisfies the identity 
\begin{align}\label{proof.prop.w.diff.1}
(\widetilde B_{\theta,n} \circ \Phi_n) [g_n, \phi]= - \int_{\mathbb{R}^2_{1,-}} f_{\theta,n}\circ\Phi_n \, \phi \, r^2 dr dz - \int_1^\infty 2\bar{a} \zeta'_n \phi |_{z=0}\ dr,
\end{align}  
where the bilinear form $\widetilde B_{\theta,n}\circ\Phi_n$ on $H^1_{3/2} (\mathbb{R}^2_{1,-})\times H^1_{3/2} (\mathbb{R}^2_{1,-})$ is defined as 
\begin{align}\label{proof.prop.w.diff.2}
(\widetilde B_{\theta,n} \circ \Phi_n) [g,\phi] = (\widetilde \beta_1-1) \int_{-\infty}^0 g|_{r=1} \phi|_{r=1} \, dz + \int_{\mathbb{R}^2_{1,-}} \widetilde \nabla_n g \cdot \widetilde \nabla_n \phi \, r^3 dr dz
\end{align}
for $g,\phi\in H^1_{3/2} (\mathbb{R}^2_{1,-})$. Here $\widetilde \nabla_n = (\partial_r-\zeta_n'\partial_z, \partial_z)^\top$ and we note that the bilinear form $\widetilde B_{\theta,n} \circ \Phi_n$ is related with the blinear form $\widetilde B_{\theta,n}=\widetilde B_{\theta}$ with $\zeta=\zeta_n$ in \eqref{proof.prop.w.linear.1} by the identity
\begin{align}\label{proof.prop.w.diff.3}
(\widetilde B_{\theta,n} \circ \Phi_n) [g,\phi]  = \widetilde B_{\theta,n}  [g\circ\Phi_n^{-1},\phi\circ \Phi_n^{-1}].
\end{align} 
Then we have 
\begin{align*}
& (\widetilde B_{\theta,n} \circ \Phi_n) [g_n, g_{n+1}-g_n] \\
& =  - \int_{\mathbb{R}^2_{1,-}} f_{\theta,n}\circ\Phi_n \, (g_{n+1}-g_n) \, r^2 dr dz - \int_1^\infty 2\bar{a} \zeta'_n (g_{n+1}-g_n) |_{z=0}\ dr\\
& =  - \int_{\mathbb{R}^2_{1,-}} (f_{\theta,n}\circ\Phi_n- f_{\theta,n+1}\circ\Phi_{n+1}) (g_{n+1}-g_n) \, r^2 dr dz- \int_1^\infty 2\bar{a} (\zeta'_n-\zeta_{n+1}') (g_{n+1}-g_n) |_{z=0}\ dr \\
&  \quad - \int_{\mathbb{R}^2_{1,-}} f_{\theta,n+1}\circ\Phi_{n+1} (g_{n+1}-g_n) \, r^2 dr dz - \int_1^\infty 2\bar{a} \zeta_{n+1}' (g_{n+1}-g_n) |_{z=0}\ dr\\
& =  - \int_{\mathbb{R}^2_{1,-}} (f_{\theta,n}\circ\Phi_n- f_{\theta,n+1}\circ\Phi_{n+1}) (g_{n+1}-g_n) \, r^2 dr dz- \int_1^\infty 2\bar{a} (\zeta'_n-\zeta_{n+1}') (g_{n+1}-g_n) |_{z=0}\ dr \\
& \quad +  (\widetilde B_{\theta,n+1}\circ \Phi_{n+1}) [g_{n+1}, g_{n+1}-g_n] \\
& =  - \int_{\mathbb{R}^2_{1,-}} (f_{\theta,n}\circ\Phi_n- f_{\theta,n+1}\circ\Phi_{n+1}) (g_{n+1}-g_n) \, r^2 dr dz- \int_1^\infty 2\bar{a} (\zeta'_n-\zeta_{n+1}') (g_{n+1}-g_n) |_{z=0}\ dr \\
& \quad + (\widetilde B_{\theta,n+1}\circ \Phi_{n+1}) [g_{n+1} -g_n , g_{n+1}-g_n]  +  (\widetilde B_{\theta,n+1}\circ \Phi_{n+1}) [g_{n}, g_{n+1}-g_n].
\end{align*}
Hence, we have 
\begin{align}\label{proof.prop.w.diff.4}
\begin{split}
& (\widetilde B_{\theta,n+1}\circ \Phi_{n+1}) [g_{n+1} -g_n , g_{n+1}-g_n]   \\
& =  \int_{\mathbb{R}^2_{1,-}} (f_{\theta,n}\circ\Phi_n- f_{\theta,n+1}\circ\Phi_{n+1}) (g_{n+1}-g_n) \, r^2 dr dz- \int_1^\infty 2\bar{a} (\zeta'_n-\zeta_{n+1}') (g_{n+1}-g_n) |_{z=0}\ dr \\
& \quad + (\widetilde B_{\theta,n}\circ \Phi_{n} -\widetilde B_{\theta,n+1}\circ \Phi_{n+1}) [g_{n}, g_{n+1}-g_n].
\end{split}
\end{align}
We observe that 
\begin{align*}
 (\widetilde B_{\theta,n}\circ \Phi_{n} -\widetilde B_{\theta,n+1}\circ \Phi_{n+1}) [g, \phi] & = \int_{\mathbb{R}^2_{1,-}} \big ( \widetilde \nabla_n g\cdot (\widetilde \nabla_n-\widetilde \nabla_{n+1})\phi + (\widetilde \nabla_n-\widetilde \nabla_{n+1}) g \cdot \widetilde \nabla_{n+1}\phi \big )\, r^3 dr dz,
\end{align*}
which implies 
\begin{align*}
& |(\widetilde B_{\theta,n}\circ \Phi_{n} -\widetilde B_{\theta,n+1}\circ \Phi_{n+1}) [g, \phi] | \\
& \leq (\|\widetilde \nabla_n g\|_{L^2_{3/2}(\mathbb{R}^2_{1,-})} \|\partial_z \phi\|_{L^2_{3/2}(\mathbb{R}^2_{1,-})}+ \| \partial_z g \|_{L^2_{3/2}(\mathbb{R}^2_{1,-})} \| \widetilde \nabla_{n+1} \phi \|_{L^2_{3/2}(\mathbb{R}^2_{1,-})} ) \| \zeta_n'-\zeta_{n+1}'\|_{L^\infty(\mathbb{R}_1)}\\
& \leq 2\| \widetilde \nabla_n g \|_{L^2_{3/2}(\mathbb{R}^2_{1,-})} \| \widetilde \nabla_{n+1} \phi \|_{L^2_{3/2}(\mathbb{R}^2_{1,-})}  \| \zeta_n'-\zeta_{n+1}'\|_{L^\infty(\mathbb{R}_1)}.
\end{align*}
Then \eqref{proof.prop.w.diff.4} yields
\begin{align*}
& \| \widetilde \nabla_{n+1} (g_{n+1}-g_n)\|_{L^2_{3/2}(\mathbb{R}^2_{1,-})}^2 \\
& \leq \| f_{\theta,n}\circ\Phi_n- f_{\theta,n+1}\circ\Phi_{n+1} \|_{L^2_{3/2}(\mathbb{R}^2_{1,-})} \| g_{n+1}-g_n\|_{L^2_{1/2}(\mathbb{R}^2_{1,-})} \\
& \quad +2|\bar{a}| \| \frac{\zeta_n'-\zeta_{n+1}'}{r}\|_{L^2(\mathbb{R}_1)} \| r(g_{n+1}-g_n)|_{z=0}\|_{L^2(\mathbb{R}_1)}\\
& \quad + 2 \|\widetilde \nabla_n g_n\|_{L^2_{3/2}(\mathbb{R}^2_{1,-})} \|\widetilde \nabla_n (g_{n+1}-g_n)\|_{L^2_{3/2}(\mathbb{R}^2_{1,-})} \| \zeta_n'-\zeta_{n+1}'\|_{L^\infty(\mathbb{R}_1)}\\
& \leq C(\| f_{\theta,n}\circ\Phi_n- f_{\theta,n+1}\circ\Phi_{n+1} \|_{L^2_{3/2}(\mathbb{R}^2_{1,-})} + |\bar{a}| \| \zeta_{n+1}'-\zeta_n'\|_{L^\infty(\mathbb{R}_1)}) \| g_{n+1}-g_n\|_{H^1_{3/2}(\mathbb{R}^2_{1,-})} \\
& \quad + 2 \|\widetilde \nabla_n g_n\|_{L^2_{3/2}(\mathbb{R}^2_{1,-})} \|\widetilde \nabla_{n+1} (g_{n+1}-g_n)\|_{L^2_{3/2}(\mathbb{R}^2_{1,-})} \| \zeta_n'-\zeta_{n+1}'\|_{L^\infty(\mathbb{R}_1)},
\end{align*}
which gives 
\begin{align*}
& \| \widetilde \nabla_{n+1} (g_{n+1}-g_n)\|_{L^2_{3/2}(\mathbb{R}^2_{1,-})}^2\\
& \leq C(\| f_{\theta,n}\circ\Phi_n- f_{\theta,n+1}\circ\Phi_{n+1} \|_{L^2_{3/2}(\mathbb{R}^2_{1,-})} + |\bar{a}| \| \zeta_{n+1}'-\zeta_n'\|_{L^\infty(\mathbb{R}_1)}) \| g_{n+1}-g_n\|_{H^1_{3/2}(\mathbb{R}^2_{1,-})} \\
& \quad + C\|\widetilde \nabla_n g_n\|_{L^2_{3/2}(\mathbb{R}^2_{1,-})}^2 \| \zeta_n'-\zeta_{n+1}'\|_{L^\infty(\mathbb{R}_1)}^2.
\end{align*}
Since $|\widetilde \nabla_{n+1} g|^2\geq 2^{-1} (1+|\zeta_{n+1}'|^2)^{-1} |\nabla g|^2$ holds and $H^1_{3/2}(\mathbb{R}^2_{1,-})=\dot{H}^1_{3/2}(\mathbb{R}^2_{1,-})$ by Lemma \ref{lem.embedding} (1), we have from \eqref{proof.prop.w.diff.4} and the argument for the equation \eqref{proof.prop.w.linear.2} in the proof of Proposition \ref{prop.w.linear},
\begin{align*}
\begin{split}
& \| w_{n+1}\circ\Phi_{n+1} - w_n\circ \Phi_n \|_{H^1_{1/2}(\mathbb{R}^2_{1,-})}\\
& \leq C \| h_{n+1}\circ \Phi_{n+1}-h_n\circ \Phi_n\|_{H^1_{3/2}(\mathbb{R}^2_{1,-})} \\
& \leq C ( 1+ \| \zeta_n'\|_{L^\infty(\mathbb{R}_1)} + \| \zeta_{n+1}'\|_{L^\infty (\mathbb{R}_1)})^2 \Big ( \| f_{\theta,n+1}\circ \Phi_{n+1}-f_{\theta,n}\circ\Phi_n\|_{L^2_{3/2}(\mathbb{R}^2_{1,-})} \\
& \qquad + \big (|\bar{a}| + \| w_n\circ\Phi_n \|_{H^1_{1/2}(\mathbb{R}^2_{1,-})} \big ) \| \zeta_{n+1}'-\zeta_n'\|_{L^\infty (\mathbb{R}_1)} \Big ).
\end{split} 
\end{align*}   
The proof is complete.
\end{proof}

Next we consider the estimate of $\widetilde u_{n+1}\circ \Phi_{n+1} - \widetilde u_n \circ \Phi_n$. 
The argument is similar with those of the proof of Proposition \ref{prop.w.diff}, which is based on the pull-back of the bilinear form. We denote by $Y_{flat}$ the Hilbert space $Y$ defined as \eqref{def.Y} with $\zeta=0$, i.e., 
\begin{align}\label{proof.prop.u_ru_z.diff.1}
\begin{split}
Y_{flat} =\{ \widetilde \varphi =(\varphi_r,\varphi_z) \in \dot{H}^1_{1/2} (\mathbb{R}^2_{1,-})~ & |~\varphi_r|_{r=1}=0,~\varphi_z|_{z=0}=0,~\varphi_r\in L^2_{-1/2} (\mathbb{R}^2_{1,-}),\\
& \quad \varphi_z|_{r=1}\in L^2(-\infty,0),~\widetilde \nabla \cdot (r\widetilde \varphi) =0~{\rm in}~\mathbb{R}^2_{1,-}\},
\end{split}
\end{align}
and
\begin{align*}
\| \widetilde \varphi \|_{Y_{flat}} = \Big ( \| \widetilde \nabla \widetilde \varphi \|_{L^2_{1/2}(\mathbb{R}^2_{1,-})}^2 + \| \varphi_r\|_{L^2_{-1/2}(\mathbb{R}^2_{1,-})}^2 + \beta_2\| \varphi_z|_{r=1}\|_{L^2(-\infty,0)}^2\Big )^\frac12.
\end{align*}
Let $Y_n$ be the Hilber space $Y$ defined as \eqref{def.Y} with $\zeta=\zeta_n$.
Taking into account the requirement to estimate for the divergence-free vector fields, let us introduce the map $\Psi_n$ on vector fields in $\Omega_n$ to vector fields on $\mathbb{R}^2_{1,-}$ as 
\begin{align}\label{proof.prop.u_ru_z.diff.2}
\Psi_n [\widetilde u] = (u_r\circ \Phi_n, ~u_z \circ \Phi_n + \zeta_n' u_r \circ \Phi_n)^\top.
\end{align}
We note that 
\begin{align*}
\Psi_n^{-1}[\widetilde v] = (v_r\circ \Phi_n^{-1},~v_z\circ \Phi_n^{-1} - \zeta_n' v_r\circ \Phi_n^{-1})^\top
\end{align*}
is the formal inverse of $\Psi_n$, and when $\zeta_n\in W^{1,\infty}(\mathbb{R}_1)$ with $r\zeta_n''\in L^2(\mathbb{R}_1)$, $\Psi_n$ defines a bounded linear isomorphism from $Y_n$ to $Y_{flat}$, since 
\begin{align}\label{proof.prop.u_ru_z.diff.3}
& \|\zeta_n''u_r\circ \Phi_n \|_{L^2_{1/2}(\mathbb{R}^2_{1,-})} \nonumber \\
&\leq C (\|(r-1)^\delta \zeta_n''\|_{L^\infty((1,2))} \| (r-1)^{-\delta} u_r\circ \Phi_n \|_{L^2((1,2))} + \| r\zeta_n''\|_{L^2(\mathbb{R}_2)} \| r^{-\frac12} u_r\circ \Phi_n\|_{L^\infty_r L^2_z (\mathbb{R}^2_{1,-})} ) \nonumber \\
& \leq C \big (\|(r-1)^\delta \zeta_n''\|_{L^\infty((1,2))} + \| r\zeta_n''\|_{L^2(\mathbb{R}_2)} \big ) \big ( \| \widetilde \nabla (u_r\circ \Phi_n) \|_{L^2_{1/2}(\mathbb{R}^2_{1,-})} +\| r^{-1} u_r\circ \Phi_n \|_{L^2_{1/2}(\mathbb{R}^2_{1,-})} \big )\nonumber \\
\begin{split}
& \leq  C \big (\|(r-1)^\delta \zeta_n''\|_{L^\infty((1,2))} + \| r\zeta_n''\|_{L^2(\mathbb{R}_2)} \big )  \big ( 1+\|\zeta_n'\|_{L^\infty(\mathbb{R}_1)}\big )  \\
& \quad \times\big ( \| \widetilde \nabla u_r \|_{L^2_{1/2}(\Omega_n)} +\| r^{-1} u_r \|_{L^2_{1/2}(\Omega_n)} \big )
\end{split}
\end{align}
holds for $\widetilde u\in Y_n$ as in the derivation of \eqref{proof.Korn.3}. 

\begin{prop}\label{prop.u_ru_z.diff} For each $M>0$ there exists $C_M>0$ such that, if 
\begin{align*}
\zeta_n,\zeta_{n+1}\in \{\zeta\in W^{1,\infty}(\mathbb{R}_1)~|~\| \zeta' \|_{L^\infty (\mathbb{R}_1)}+\| (r-1)^{\delta} \zeta''\|_{L^{\infty}((1,2))} + \| r\zeta''\|_{L^2(\mathbb{R}_2)}\leq M\},
\end{align*}
then
\begin{align}\label{est.prop.u_ru_z.diff.1}
\begin{split}
& \| \Psi_{n+1}[\widetilde u_{n+1}]-\Psi_n[\widetilde u_n]\|_{Y_{flat}}\\
& \leq C_M \Big (\| \Psi_{n+1}[\widetilde f_{n+1}]-\Psi_n[\widetilde f_n]\|_{Y_{flat}'} \\
& \quad +\| \Psi_n[\widetilde u_n]\|_{Y_{flat}}\big (\| \zeta_{n+1}'-\zeta_n'\|_{L^\infty(\mathbb{R}_1)} + \| r (\zeta_{n+1}'' -\zeta_n'')\|_{L^2(\mathbb{R}_2)} + \| (r-1)^{\delta} (\zeta_{n+1}'' -\zeta_n'')\|_{L^{\infty}((1,2))} \big )\Big ).
\end{split}
\end{align}
As a corollary, we have 
\begin{align}\label{est.prop.u_ru_z.diff.2}
\begin{split}
& \| \widetilde \nabla (\widetilde u_{n+1} \circ \Phi_{n+1}-\widetilde u_n\circ\Phi_n)\|_{L^2_{1/2}(\mathbb{R}^2_{1,-})} + \| u_{r, n+1} \circ \Phi_{n+1}- u_{r,n} \circ\Phi_n\|_{L^2_{-1/2}(\mathbb{R}^2_{1,-})} \\
& \quad + \beta_2 \| (u_{z, n+1} \circ \Phi_{n+1}- u_{z,n} \circ\Phi_n)|_{z=1} \|_{L^2(-\infty,0)}\\
&\leq C_M \Big (\| \widetilde f_{n+1} \circ \Phi_{n+1}-\widetilde f_n\circ \Phi_n \|_{L^2_{3/2}(\mathbb{R}^2_{1,-})} \\
& \quad +\big (\| \widetilde \nabla (\widetilde u_n\circ\Phi_n)\|_{L^2_{1/2}(\mathbb{R}^2_{1,-})} + \| u_{r,n} \circ\Phi_n\|_{L^2_{-1/2}(\mathbb{R}^2_{1,-})}  + \beta_2 \|  u_{z,n} \circ\Phi_n)|_{z=1} \|_{L^2(-\infty,0)} \big )\\
&\qquad \times  \big (\| \zeta_{n+1}'-\zeta_n'\|_{L^\infty(\mathbb{R}_1)} + \| r (\zeta_{n+1}'' -\zeta_n'')\|_{L^2(\mathbb{R}_2)}+ \| (r-1)^{\delta} (\zeta_{n+1}'' -\zeta_n'')\|_{L^{\infty}((1,2))}\big ) \Big ).
\end{split}
\end{align}
\end{prop}

\begin{proof} We define the bilinear form $B_{r,z,n}\circ \Phi_n$ on $Y_{flat}\times Y_{flat}$ as 
\begin{align}\label{proof.prop.u_ru_z.diff.4}
(B_{r,z,n}\circ \Phi_n)[\widetilde v,\widetilde \varphi] = B_{r,z,n} \big [\Psi_n^{-1}[\widetilde v], \Psi_n^{-1}[\widetilde \varphi]\big ],\qquad (\widetilde v,\widetilde \varphi)\in Y_{flat}\times Y_{flat}.
\end{align}
Here $B_{r,z,n}$ is the bilinear form $B_{r,z}$ in \eqref{def.B_rz} with $\zeta=\zeta_n$, and therefore, 
\begin{align}\label{proof.prop.u_ru_z.diff.5}
(B_{r,z,n}\circ \Phi_n)[\widetilde v,\widetilde \varphi] = \frac12 \int_{\mathbb{R}^2_{1,-}} D_n(\widetilde v): D_n (\widetilde \varphi)\, rd r dz +\int_{\mathbb{R}^2_{1,-}} \frac{v_r\varphi_r}{r^2}\, rdrdz +\beta_2 \int_{-\infty}^0 v_z|_{r=1} \varphi_z|_{r=1}\, dz,
\end{align}
where 
\begin{align*}
\begin{split}
& D_n(\widetilde \varphi) \\
& =\begin{pmatrix} 2(\partial_r \varphi_r -\zeta_n'\partial_z \varphi_r) & \partial_r \varphi_z -\zeta_n'\partial_z \varphi_z -\zeta_n''  \varphi_r -\zeta_n'\partial_r \varphi_r  + (|\zeta_n'|^2 +1) \partial_z \varphi_r  \\ \partial_r \varphi_z -\zeta_n'\partial_z \varphi_z -\zeta_n''  \varphi_r -\zeta_n'\partial_r \varphi_r  + (|\zeta_n'|^2 +1) \partial_z \varphi_r & 2(\partial_z \varphi_z-\zeta_n'\partial_z \varphi_r)
\end{pmatrix}.
\end{split}
\end{align*}
We observe from \eqref{proof.prop.u_ru_z.diff.2} and \eqref{eq.linear.u_ru_z} that $\widetilde u_n$ satisfies 
\begin{align}\label{proof.prop.u_ru_z.diff.6}
(B_{r,z,n}\circ \Phi_n ) \big [\Psi_n[\widetilde u_n],  \widetilde \varphi\big ] = \int_{\mathbb{R}^2_{1,-}} \Psi_n [\widetilde f_n]  \cdot \widetilde \varphi  \, r dr dz
\end{align}
for any $\widetilde \varphi\in Y_{flat}$. Then, we can derive the counterpart of \eqref{proof.prop.w.diff.4} as 
\begin{align}\label{proof.prop.u_ru_z.diff.7}
\begin{split}
& (B_{r,z,n+1}\circ \Phi_{n+1}) \big [ \Psi_{n+1}[\widetilde u_{n+1}] -\Psi_n [\widetilde u_n], \Psi_{n+1}[\widetilde u_{n+1}] - \Psi_n[\widetilde u_n]\big ]   \\
& =  \int_{\mathbb{R}^2_{1,-}} (\Psi_{n}[\widetilde f_{n}]-\Psi_{n+1}[\widetilde f_{n+1}]) (\Psi_{n+1}[\widetilde u_{n+1}]-\Psi_n[\widetilde u_n]) \, r dr dz \\
& \quad  + (B_{r,z,n}\circ \Phi_{n} - B_{r,z,n+1}\circ \Phi_{n+1}) \big [\Psi_n[\widetilde u_{n}], \Psi_{n+1}[\widetilde u_{n+1}]-\Psi_n[\widetilde u_n]\big ].
\end{split}
\end{align}
Thus we have 
\begin{align*}
 \| \Psi_{n+1}[\widetilde u_{n+1}]-\Psi_n[\widetilde u_n]\|_{Y_{flat}}
& \leq C_{\zeta_n,\zeta_{n+1}} (\| \Psi_{n+1}[\widetilde f_{n+1}]-\Psi_n[\widetilde f_n]\|_{Y_{flat}'})\\
&+C_{\zeta_n,\zeta_{n+1}}\| \Psi_n[\widetilde u_n]\|_{Y_{flat}}\| \zeta_{n+1}'-\zeta_n'\|_{L^\infty(\mathbb{R}_1)}\\
 &+C_{\zeta_n,\zeta_{n+1}}\| \Psi_n[\widetilde u_n]\|_{Y_{flat}}\| (r-1)^{\delta} (\zeta_{n+1}'' -\zeta_n'')\|_{L^{\infty}((1,2))}\\
&+C_{\zeta_n,\zeta_{n+1}}\| \Psi_n[\widetilde u_n]\|_{Y_{flat}}\| r (\zeta_{n+1}'' -\zeta_n'')\|_{L^2(\mathbb{R}_2)},
\end{align*}
where $C_{\zeta_n,\zeta_{n+1}}>0$ is a constant such that for  each $M>0$ it is uniformly bounded for $\zeta_n,\zeta_{n+1}\in \{\zeta\in W^{1,\infty}(\mathbb{R}_1)~|~\| \zeta' \|_{L^\infty (\mathbb{R}_1)}+\| (r-1)^{\delta} \zeta''\|_{L^{\infty}((1,2))} + \| r\zeta''\|_{L^2(\mathbb{R}_2)}\leq M\}$.
The proof is complete.
\end{proof}

As for the local estimate of the difference of the pressure, we have the following result.
\begin{prop}\label{prop.pressure.diff} For each $M>0$ and $R\geq 1$, there exists $C_{M,R}>0$ such that, if  
\begin{align*}
\zeta_n,\zeta_{n+1}\in \{\zeta\in W^{1,\infty}(\mathbb{R}_1)~|~\| \zeta' \|_{L^\infty (\mathbb{R}_1)}+\| (r-1)^{\delta}\zeta'' \|_{L^\infty ((1,2))}  + \| r\zeta''\|_{L^2(\mathbb{R}_2)}\leq M\},
\end{align*}
then
\begin{align}\label{est.prop.pressure.diff}
\begin{split}
& \| q_{n+1}\circ \Phi_{n+1}-q_n\circ \Phi_n\|_{L^2(\mathbb{R}^2_{1,-}\cap B_R)} \\
& \leq C_{M,R} \Big (  \| \widetilde f_{n+1} \circ \Phi_{n+1} -\widetilde f_n\circ \Phi_n \|_{L^2_{3/2} (\mathbb{R}^2_{1,-})}  \\
& \quad + \big (\| \widetilde \nabla (\widetilde u_n\circ\Phi_n)\|_{L^2_{1/2}(\mathbb{R}^2_{1,-})} + \| u_{r,n} \circ\Phi_n\|_{L^2_{-1/2}(\mathbb{R}^2_{1,-})}  + \beta_2 \|  u_{z,n} \circ\Phi_n)|_{z=1} \|_{L^2(-\infty,0)} \big )\\
&\qquad \times  \big (\| \zeta_{n+1}'-\zeta_{n}'\|_{L^\infty(\mathbb{R}_1)} + \| r(\zeta_{n+1}''-\zeta_n'')\|_{L^2(\mathbb{R}_2)} + \|(r-1)^{\delta}(\zeta_{n+1}''-\zeta_{n}'')\|_{L^\infty((1,2))} \Big ).
\end{split}
\end{align}
Here $B_R = \{ (r,z)~|~\sqrt{(r-1)^2+z^2} <R\}$, and $C_{M,R}$ depends only on $M$ and $R$. 

\end{prop}

\begin{proof} Set the functional $Q_{r,z,n}$ as 
\begin{align}
Q_{r,z,n} [\widetilde \phi] = (B_{r,z,n} \circ \Phi_n) \big [\Psi_n[\widetilde u_n], \frac{\widetilde \phi}{r} \big ]  - \int_{\mathbb{R}^2_{1,-}} \Psi_n[\widetilde f_n] \cdot \frac{\widetilde \phi}{r}\, r dr dz,\quad \phi\in C_c^\infty (\mathbb{R}^2_{1,-})^2.
\end{align}
Then Proposition \ref{prop.u_ru_z.linear} implies that there exists a unique (up to constant) $q_n\in L^2_{loc} (\overline{\Omega_n})$ such that 
\begin{align}
Q_{r,z,n} [\widetilde \phi] = \int_{\mathbb{R}^2_{1,-}} q_n \circ \Phi_n \widetilde \nabla \cdot \widetilde \phi\, r dr dz.
\end{align}
Then we consider the difference $Q_{r,z,n+1} - Q_{r,z,n}$, which is written as 
\begin{align}
\begin{split}
& Q_{r,z,n+1}[\widetilde \phi] - Q_{r,z,n}[\widetilde \phi] \\
& = \frac12 \int_{\mathbb{R}^2_{1,-}} \big ( D_{n+1} (\Psi_{n+1}[\widetilde u_{n+1}]): D_{n+1}(\widetilde \phi) - D_{n} (\Psi_{n}[\widetilde u_{n}]): D_{n}(\frac{\widetilde \phi}{r})\, rdrdz \\
& \quad + \int_{\mathbb{R}^2_{1,-}} \frac{(u_{r,n+1}\circ \Phi_{n+1} - u_{r,n}\circ \Phi_n) \phi_r}{r^2}\, r drdz   - \int_{\mathbb{R}^2_{1,-}} (\Psi_{n+1}[\widetilde f_{n+1}]-\Psi_n[\widetilde f_n]) \cdot \frac{\widetilde \phi}{r}\, rdrdz.
\end{split}
\end{align}
Thus we have for $\widetilde \phi\in C_c^\infty (\mathbb{R}^2_{1,-})^2$ with ${\rm supp}\, \widetilde \phi \subset B_R=\{(r,z)~|~\sqrt{(r-1)^2 + z^2}<R\}$, 
\begin{align}
\begin{split}
& |Q_{r,z,n+1}[\widetilde \phi] - Q_{r,z,n}[\widetilde \phi]| \\
& \leq C_{M,R,s} \Big ( \| \Psi_{n+1}[\widetilde u_{n+1}]-\Psi_n[\widetilde u_n]\|_{Y_{flat}} + \| \Psi_n [\widetilde u_n]\|_{Y_{flat}} (\| \zeta_n'-\zeta_{n+1}'\|_{L^\infty(\mathbb{R}_1)} + \| r(\zeta_{n+1}''-\zeta_n'')\|_{L^2(\mathbb{R}_2)}) \\
&+\| \Psi_n [\widetilde u_n]\|_{Y_{flat}}\|(r-1)^{\delta}(\zeta_n''-\zeta_{n+1}'')\|_{L^\infty((1,2))} +\| \Psi_{n+1}[\widetilde f_{n+1}]-\Psi_n[\widetilde f_n]\|_{L^2 (\mathbb{R}^2_{1,-}\cap B_R)} \Big ) \| \widetilde \phi \|_{H^1_0(\mathbb{R}^2_{1,-}\cap B_R)}.
\end{split}
\end{align}
Here $C_{M,R}$ depends only on $M$ and $R$.
Note that $(Q_{r,z,n+1}-Q_{r,z,n})[\widetilde \phi] =0$ holds for $\widetilde \phi\in C_{c,\sigma}^\infty (\mathbb{R}^2_{1,-})$. Hence, $q_{n+1}\circ\Phi_{n+1}-q_n\circ\Phi_n$ satisfies \eqref{est.prop.pressure.diff} by applying \eqref{est.prop.u_ru_z.diff.2}. The proof is complete.
\end{proof}

\subsection{Regularity estimates for the difference in a bounded region}\label{subsec.reg.diff}
Let us write
\[
\Omega_0=\{(r,z)\mid r>1,z<\zeta_0(r)\}, \quad \Sigma_0=\{(r,z)\mid r>1,z=\zeta_0(r)\}, \quad  \Sigma_{0,s}=\{(r,z)\mid r=1,z<\zeta_0(1)\},
\]
and
\[
\Omega_n=\{(r,z)\mid r>1,z<\zeta_n(r)\}, \quad \Sigma_n=\{(r,z)\mid r>1,z=\zeta_n(r)\}, \quad \Sigma_{n,s}=\{(r,z)\mid r=1,z<\zeta_n(1)\},
\]
for any $n\in \mathbb{N}$. As in the previous subsection, let $(w_n,\widetilde u_n,q_n)$ be the solution as stated above, with $\Omega=\Omega_n$, $\Sigma=\Sigma_{n}$, $\Sigma_s=\Sigma_{n,s}$, and 
\begin{align}
 f_\theta&= f_{n,\theta} = (u_{n-1,r}\partial_r+u_{n-1,z}\partial_z-\zeta'u_{n-1,r}\partial_z)w_{n-1}+r^{-1}u_{n-1,r}w_{n-1},\notag\\
     f_r&=f_{n,r} =(u_{n-1,r}\partial_r+u_{n-1,z}\partial_z-\zeta'u_{n-1,r}\partial_z)u_{n-1,r}-r^{-1}w_{n-1}^2-2\bar{a} r^{-2}w_{n-1},\notag\\
      f_z&=f_{n,z}=(u_{n-1,r}\partial_r+u_{n-1,z}\partial_z-\zeta'u_{n-1,r}\partial_z)u_{n-1,z}.
 \end{align}
 To discuss the nonlinear iteration, let us consider the equations for $(w_n,\widetilde u_n,q_n)$ in the reference domain $\Omega_0$, which is a small perturbation of $\Omega_n$ up to the contact point. For this purpose we introduce the map 
 \begin{align*}
 \widetilde\Phi_n : \Omega_0 \ni (r,z) \mapsto (r, z+\zeta_n (r)-\zeta_0 (r))\in \Omega_n,
 \end{align*}
and set 
\begin{align*}
\widetilde w_n = w_n \circ \widetilde \Phi_n,\quad \widetilde{\widetilde u_n} = \widetilde u_n \circ \widetilde \Phi_n ,\quad \widetilde q_n = q_n \circ \widetilde \Phi_n.
\end{align*}
Then we see
\begin{equation}\label{eq.tildew_n.linear}
  \left\{ 
  \begin{aligned}  
    \widetilde L_{n,\theta} \widetilde w_n & = \widetilde f_{n,\theta} \quad\textrm{in} \quad \Omega_0,\\
    \partial_z \widetilde w_n - \zeta_n'(\partial_r\widetilde w_n-\frac{\widetilde w_n}{r}) & = -\zeta_n'(\zeta_n'-\zeta_0') \partial_z \widetilde w_n -\frac{2\bar{a}\zeta_n'}{r^2} \quad \textrm{on} \quad \Sigma_0,\\
        \partial_r\widetilde w_n -\widetilde \beta_1 \widetilde w_n & =(\zeta_n'-\zeta_0') \partial_z \widetilde w_n  \quad \textrm{on} \quad \Sigma_{0,s},
  \end{aligned} 
  \right.
\end{equation}
and
\begin{equation}\label{eq.linear.tildeu_ru_z_n}
  \left\{ 
  \begin{aligned}  
& \widetilde L_{n,r,z} \begin{pmatrix} \widetilde u_{n,r}\\\widetilde u_{n,z}\\ \widetilde q_n\end{pmatrix}  = \begin{pmatrix} \widetilde f_{n,r}\\ \widetilde f_{n,z}\end{pmatrix}\qquad  \textrm{in} \quad \Omega_0\\
&   \partial_r \widetilde u_{n,r}- (\zeta_n'-\zeta_0')\partial_z \widetilde u_{n,r} + r^{-1}\widetilde u_{n,r}+\partial_z\widetilde u_{n,z}  =0 \qquad \textrm{in} \quad \Omega_0\\
& ~ 2\zeta_n'(\partial_z\widetilde u_{n,z}-\partial_r\widetilde u_{n,r})+(1-(\zeta_n')^2)(\partial_ru_{n,z} + \partial_zu_{n,r}) =(\zeta_n'-\zeta_0')\big ( -2\zeta_n'\partial_z\widetilde u_{n,r} + (1-(\zeta_n')^2)\partial_z\widetilde u_{n,z}\big ) \quad \textrm{on}\quad \Sigma_0,\\
& \widetilde u_z-\zeta_n' \widetilde u_{n,r}=0 \qquad \textrm{on}\quad \Sigma_0,\\
& ~ \widetilde u_{n,r}=0,\quad \partial_r \widetilde u_{n,z} - \beta_2\widetilde u_{n,z} = (\zeta_n'-\zeta_0')\partial_z \widetilde u_{n,z}\qquad \textrm{on}\quad \Sigma_{0,s}.
   \end{aligned} 
  \right.
\end{equation}
Here 
\begin{align*}
\widetilde L_{n,\theta} & = L_\theta + (\zeta_n'-\zeta_0')^2\partial_z^2-2(\zeta_n'-\zeta_0')\partial_r\partial_z-(\zeta_n''-\zeta_0'')\partial_z-r^{-1}\zeta_n'\partial_z,\\
\widetilde f_n & = \widetilde u_{n-1,r}\partial_r\widetilde w_{n-1} + \widetilde u_{n-1,z}\partial_z\widetilde w_{n-1} - (\zeta_{n-1}'-\zeta_0') \widetilde u_{n-1,r}\partial_z  \widetilde w_{n-1}+r^{-1}\widetilde u_{n-1,r} \widetilde w_{n-1},
\end{align*}
while 
 \begin{align*}
&  \widetilde L_{n,r,z} \begin{pmatrix} \widetilde u_{n,r} \\ \widetilde u_{n,z}\\ \widetilde q_n\end{pmatrix} =  L_{r,z} \begin{pmatrix} \widetilde u_{n,r}\\\widetilde u_{n,z}\\ \widetilde q_n\end{pmatrix} \\
 & \qquad + \begin{pmatrix} 
 (\zeta_n'-\zeta_0')^2\partial_z^2  \widetilde u_{n,r} -2(\zeta_n'-\zeta_0')\partial_r\partial_z \widetilde u_{n,r} -(\zeta_n''-\zeta_0'')\partial_z \widetilde u_{n,r} -r^{-1}(\zeta_n'-\zeta_0')\partial_z  \widetilde u_{n,r} + (\zeta_n'-\zeta_0')\partial_z\widetilde q_n\\
 \mbox{}\\
 (\zeta_n'-\zeta_0')^2\partial_z^2\widetilde u_{n,z} - 2(\zeta_n'-\zeta_0')\partial_r\partial_z\widetilde u_{n,z} - (\zeta_n''-\zeta_0'')\partial_z-r^{-1}(\zeta_n'-\zeta_0')\partial_z\widetilde u_{n,z}
 \end{pmatrix},
 \end{align*}
 and
\begin{align*}
\widetilde f_{n,r} & = \widetilde u_{n-1,r}\partial_r \widetilde u_{n-1,r} + \widetilde u_{n-1,z}\partial_z\widetilde u_{n-1,r}-(\zeta_{n-1}'-\zeta_0') \widetilde u_{n-1,r}\partial_z \widetilde u_{n-1,r}-r^{-1}\widetilde w_{n-1}^2 -2\bar{a} r^{-2} \widetilde w_{n-1},\\
\widetilde f_{n,z} & = \widetilde u_{n-1,r}\partial_r\widetilde u_{n-1,z} + \widetilde u_{n-1,z}\partial_z\widetilde  u_{n-1,z}-(\zeta_{n-1}'-\zeta_0') \widetilde u_{n-1,r}\partial_z \widetilde u_{n-1,z}.
\end{align*}
Taking into account two kinds of the isomorphisms $\Phi_n: \mathbb{R}^2_{1,-}\rightarrow \Omega_n$ and $\widetilde \Phi_n: \Omega_0\rightarrow \Omega_n$ introduced as above, we define the norm
\begin{align}\label{def.X.n}
\begin{split}
& \| (w_n, \widetilde u_n, q_n, \zeta_n-\zeta_0) \|_{\widetilde{X}}\\
 & =  \| w_n\circ \Phi_n \|_{H^1_{1/2}(\mathbb{R}^2_{1,-})} + \| w_n \circ \widetilde \Phi_n -  w_n (1,\zeta_n (1))  \|_{V_{\delta_0}^{2,p_0}(\Omega_0\cap B_{R_0'})} + |w_n (1,\zeta_n (1))| \\
& \quad + \| \widetilde \nabla (\widetilde u_n \circ \Phi_n) \|_{L^2_{1/2}(\mathbb{R}^2_{1,-})} +  \| \widetilde u_{n,r} \circ \Phi_n \|_{L^2_{-1/2}(\mathbb{R}^2_{1,-})}  + \beta_2  \| \widetilde u_{n,z}|_{r=1}  \|_{L^2((-\infty,0))}  \\
& \quad  + \| \widetilde u_n \circ \widetilde \Phi_n \|_{V_{\delta_0}^{2,p_0} (\Omega_0 \cap B_{R_0'})} +  \| q_n\circ \widetilde \Phi_n  \|_{V_{\delta_0}^{1,p_0}(\Omega_0 \cap B_{R_0'})} \\
& \quad +   \| \big ((\phi_3 w_n)\circ\Phi_n, (\phi_3 \widetilde u_n) \circ \Phi_n, (\phi_3 q_n )\circ\Phi_n \big )\|_{\mathcal{X} (\mathbb{R}^2_{1,-})} \\
& \quad +  \sup_{s>2}s^2\| (\widetilde{\nabla}\widetilde u_n )(r,\zeta_n(r))\|_{W^{1-1/p_0,p_0}((s,s+1))}  + \sup_{s>2}s^2\| q_n(r,\zeta_n(r))\|_{W^{1-1/p_0,p_0}((s,s+1))}\\
& \quad +  \| \zeta_n -\zeta_0\|_{\mathcal{Z}_{\delta_0}^{p_0}}.
\end{split}
\end{align}
Here $R_0'=R_0 + \|\zeta_0\|_{W^{1,\infty}(\mathbb{R}_1)} + 3$,  $R_0$ is the radius for the cut-off $\phi_3$ explained in Subsection \ref{subsec.global.energy.diff}, $B_{R_0'} = \{(r,z)~|~\sqrt{(r-1)^2 + (z-\zeta_0(1))^2}<R_0'\}$, and $\delta_0\in (0,1)$ and $2<p_0<\infty$ are taken as in Proposition \ref{nearcontactangle}. We also recall that the norm $\|\cdot\|_{\mathcal{X}(\mathbb{R}^2_{1,-})}$ is defined as \eqref{def.calX}.
Similarly, the norm for the difference is defined as 
\begin{align}\label{def.X.n.diff}
\begin{split}
& \| (w_{n+1}-w_n, \widetilde u_{n+1}-\widetilde u_n, q_{n+1}-q_n, \zeta_{n+1}-\zeta_n) \|_{\widetilde{X}}\\
 & =  \| w_{n+1}\circ \Phi_{n+1} -w_n\circ \Phi_n \|_{H^1_{1/2}(\mathbb{R}^2_{1,-})} \\
 & \quad + \| w_{n+1} \circ \widetilde \Phi_{n+1} -w_n\circ\Phi_n-  (w_{n+1} (1,\zeta_{n+1} (1)) -w_n (1,\zeta_n (1)))  \|_{V_{\delta_0}^{2,p_0}(\Omega_0\cap B_{R_0'})} \\
 & \quad + |w_{n+1} (1,\zeta_{n+1} (1)) -w_n (1,\zeta_n (1))| \\
& \quad + \| \widetilde \nabla (\widetilde u_{n+1} \circ \Phi_{n+1} -\widetilde u_n \circ \Phi_n ) \|_{L^2_{1/2}(\mathbb{R}^2_{1,-})} +  \| \widetilde u_{n+1,r} \circ \Phi_{n+1}-\widetilde u_{n,r}\circ \Phi_n \|_{L^2_{-1/2}(\mathbb{R}^2_{1,-})} \\
& \quad  + \beta_2  \| \widetilde u_{n+1,z}|_{r=1} -\widetilde u_{n,z}|_{r=1}  \|_{L^2((-\infty,0))}  + \| \widetilde u_{n+1} \circ \widetilde \Phi_{n+1}-\widetilde u_n \circ \Phi_n \|_{V_{\delta_0}^{2,p_0} (\Omega_0 \cap B_{R_0'})} \\
& \quad + \| q_{n+1}\circ \widetilde \Phi_{n+1} - q_n \circ \widetilde \Phi_n  \|_{V_{\delta_0}^{1,p_0}(\Omega_0 \cap B_{R_0'})} \\
&\quad +   \| \big ( (\phi_3 w_{n+1}) \circ \Phi_{n+1} -(\phi_3 w_n) \circ \Phi_n, (\phi_3 \widetilde u_{n+1}) \circ \Phi_{n+1} - (\phi_3 \widetilde  u_n)\circ \Phi_n, (\phi_3 q_{n+1}) \circ \Phi_{n+1} -(\phi_3 q_n)\circ \Phi_n\big ) \|_{\mathcal{X}(\mathbb{R}^2_{1,-})} \\
& \quad +  \sup_{s>2}s^2\| (\widetilde{\nabla}\widetilde u_{n+1} )(r,\zeta_{n+1} (r)) - (\widetilde{\nabla}\widetilde u_n )(r,\zeta_n(r))\|_{W^{1-1/p_0,p_0}((s,s+1))}  \\
& \quad + \sup_{s>2}s^2\| q_{n+1}(r,\zeta_{n+1} (r)) -  q_n(r,\zeta_n(r))\|_{W^{1-1/p_0,p_0}((s,s+1))}\\
& \quad + \| \zeta_{n+1} -\zeta_n\|_{\mathcal{Z}_{\delta_0}^{p_0}}.
\end{split}
\end{align}

\begin{prop}\label{prop.Omega_2.diff} Let $\delta_0\in (0,1)$ and $2<p_0<\infty$ be taken as in Proposition \ref{nearcontactangle}. Then there exists $\epsilon_1>0$ such that the following statement holds for any $\epsilon \in (0,\epsilon_1]$, $R\geq 2$, and $n$.  If $\zeta_{n+1},\zeta_{n}\in \mathcal{Z}_{\delta_0}^{p_0} (\epsilon)$, then there exists $C_{R}>0$ such that 
\begin{align}\label{est.prop.Omega_2.diff.1}
\begin{split}
& \| \widetilde w_{n+1} - \widetilde w_{n} - (\widetilde c_{n+1} - \widetilde c_{n})\|_{V_{\delta_0}^{2,p_0} (\Omega_0 \cap B_R))} + |\widetilde c_{n+1} - \widetilde c_{n}| \\
& \leq C_{R} \Big ( \| \widetilde f_{n+1,\theta} - \widetilde f_{n,\theta} \|_{V^{0,p_0}_{\delta_0} (\Omega_0\cap B_{R+1})} \\
& \quad + \big (|\bar{a}| + \| (w_{n+1}, \widetilde u_{n+1}, q_{n+1},\zeta_{n+1}-\zeta_0)\|_{\widetilde{X}} + \| (w_{n}, \widetilde u_{n},  q_{n},\zeta_{n}-\zeta_0)\|_{\widetilde{X}}\big ) \| \zeta_{n+1} -\zeta_{n}\|_{\mathcal{Z}_{\delta_0}^{p_0}}\Big ),
\end{split}
\end{align}
and
\begin{align}
\begin{split}
& \| \widetilde{\widetilde u_{n+1}} -\widetilde{\widetilde u_{n}}\|_{V^{2,p_0}_{\delta_0} (\Omega_{0} \cap B_R)} + \| \widetilde q_{n+1}- \widetilde q_{n} \|_{V_{\delta_0}^{1,p_0}(\Omega_{0,R})} \\
& \leq  C_{R} \Big ( \| \widetilde f_{n+1,r} - \widetilde f_{n,r} \|_{V^{0,p_0}_{\delta_0} (\Omega_0\cap B_{R+1})} + \| \widetilde f_{n+1,z} - \widetilde f_{n,z} \|_{V^{0,p_0}_{\delta_0} (\Omega_0\cap B_{R+1})}  \\
& \quad + \big ( \| (w_{n+1}, \widetilde u_{n+1}, q_{n+1},\zeta_{n+1}-\zeta_0)\|_{\widetilde{X}} + \| (w_{n}, \widetilde u_{n},  q_{n},\zeta_{n}-\zeta_0)\|_{\widetilde{X}} \big ) \| \zeta_{n+1} -\zeta_{n}\|_{\mathcal{Z}_{\delta_0}^{p_0}}  \Big ).\label{est.prop.Omega_2.diff.2}
\end{split}
\end{align}
Here $\widetilde c_{n+1} = \widetilde w_{n+1} (1,\zeta_0(1))$ and $\widetilde c_n = \widetilde w_n (1,\zeta_0(1))$, and $B_R = \{(r,z)~|~\sqrt{(r-1)^2 + (z-\zeta_0(1))^2}<R\}$. 
\end{prop}

\begin{proof} We observe that the difference $W_n=\widetilde w_{n+1}- \widetilde w_n$ satisfies 
\begin{equation}\label{eq.tildew_n.linear.diff}
  \left\{ 
  \begin{aligned}  
    \widetilde L_{n+1,\theta} W_n & = - (\widetilde L_{n+1,\theta} -\widetilde L_{n,\theta}) \widetilde w_n + \widetilde f_{n+1,\theta} -\widetilde f_{n,\theta} \quad\textrm{in} \quad \Omega_0,\\
    \partial_z W_n - \zeta_{n+1}'(W_n-\frac{W_n}{r}) & = -\zeta_{n+1}'(\zeta_{n+1}'-\zeta_0') \partial_z W_n + G_{1,n} -\frac{2\bar{a}(\zeta_{n+1}'-\zeta_n')}{r^2} \quad \textrm{on} \quad \Sigma_0,\\
        \partial_r W_n -\widetilde \beta_1 W_n & =(\zeta_{n+1}'-\zeta_0') \partial_z W_n  +G_{2,n} \quad \textrm{on} \quad \Sigma_{0,s},
  \end{aligned} 
  \right.
\end{equation}
where 
\begin{align*}
G_{1,n} & = (\zeta_{n+1}'-\zeta_n')\widetilde w_n - \big ( \zeta_{n+1}' (\zeta_{n+1}'-\zeta_0') -\zeta_n'(\zeta_n' -\zeta_0')\big ) \partial_z \widetilde w_n ,\\
G_{2,n} & = (\zeta_{n+1}'-\zeta_n') \partial_z \widetilde w_n.
\end{align*}
The estimate in $\Omega_0\cap B_R$ is obtained by decomposing the domain into the one close to the contact point and the other which is away from the contact point but bounded. For the formar part  we can apply the similar argument as in the proof of Proposition \ref{nearcontactangle}, while the latter part is a local regularity result and is obtained as in the proof of Proposition \ref{prop.Omega_2}. In particular, we have 
\begin{align}\label{proof.prop.Omega_2.diff.1}
\begin{split}
& \| \widetilde w_{n+1} - \widetilde w_{n} - (\widetilde c_{n+1} - \widetilde c_{n})\|_{V_{\delta_0}^{2,p_0} (\Omega_0 \cap B_R))} + |\widetilde c_{n+1} - \widetilde c_{n}| \\
& \leq C_{R} \Big ( \| \widetilde f_{n+1,\theta} - \widetilde f_{n,\theta} \|_{V^{0,p}_{\delta_0} (\Omega_0\cap B_{R+1})} \\
& \quad + \big (|\bar{a}| + \| (w_{n+1}, \widetilde u_{n+1}, q_{n+1},\zeta_{n+1}-\zeta_0)\|_X + \| (w_{n}, \widetilde u_{n},  q_{n},\zeta_{n}-\zeta_0)\|_{\widetilde{X}}  \big ) \| \zeta_{n+1} -\zeta_{n}\|_{\mathcal{Z}_{\delta_0}^{p_0}}  \\
& \quad + \| w_{n+1} \circ \Phi_{n+1} -w_{n}\circ \Phi_n  \|_{H^1_{1/2} (\mathbb{R}^2_{1,-})}\Big ).
\end{split}
\end{align}
The details are omitted here. We note that the left-hand side of \eqref{est.prop.Omega_2.diff.1} is known to be finite in advance in virtue of Propositions  \ref{prop.Omega_2} and \ref{nearcontactangle}, and also by the definition of the nonlinear iteration. Hence, we do not need the uniqueness argument for the proof of \eqref{proof.prop.Omega_2.diff.1} (thus, it suffices to show the a priori estimate, and therefore, the proof is in fact simpler than the ones for Propositions \ref{prop.Omega_2}, \ref{nearcontactangle}). Then \eqref{est.prop.Omega_2.diff.1} folows from \eqref{proof.prop.Omega_2.diff.1} and Proposition \ref{prop.w.diff}. Est. \eqref{est.prop.Omega_2.diff.2} is also proved by the same line, and instead of \eqref{proof.prop.Omega_2.diff.1}, one can show 
\begin{align}
\begin{split}
& \| \widetilde{\widetilde u_{n+1}} -\widetilde{\widetilde u_{n}}\|_{V^{2,p_0}_{\delta_0} (\Omega_{0} \cap B_R)} + \| \widetilde q_{n+1}- \widetilde q_{n} \|_{V_{\delta_0}^{1,p_0}(\Omega_{0,R})} \\
& \leq  C_{R} \Big ( \| \widetilde f_{n+1,r} - \widetilde f_{n,r} \|_{V^{0,p}_{\delta_0} (\Omega_0\cap B_{R+1})} + \| \widetilde f_{n+1,z} - \widetilde f_{n,z} \|_{V^{0,p}_{\delta_0} (\Omega_0\cap B_{R+1})}  \\
& \quad + \big (  \| (w_{n+1}, \widetilde u_{n+1}, q_{n+1},\zeta_{n+1}-\zeta_0)\|_{\widetilde{X}} + \| (w_{n}, \widetilde u_{n},  q_{n},\zeta_{n}-\zeta_0)\|_{\widetilde{X}}  \big )  \| \zeta_{n+1} -\zeta_{n}\|_{\mathcal{Z}_{\delta_0}^{p_0}}  \\
& \quad + \| \widetilde \nabla (\widetilde u_{n+1} \circ \Phi_{n+1} -\widetilde u_{n}\circ \Phi_n ) \|_{L^2_{1/2} (\mathbb{R}^2_{1,-})} + \| u_{n+1,r} \circ \Phi_{n+1} - u_{n,r}\circ \Phi_n\|_{L^2_{-1/2}(\mathbb{R}^2_{1,-})} \\
& \quad + \beta_2 \| u_{n+1,z} \circ \Phi_{n+1}|_{r=1} - u_{n,z}\circ \Phi_n |_{z=1}\|_{L^2((-\infty,0))} \Big ).\label{proof.prop.Omega_2.diff.2}
\end{split}
\end{align}
The details are omitted here. Thus \eqref{proof.prop.Omega_2.diff.1} follows from \eqref{proof.prop.Omega_2.diff.2} and Propositions \ref{prop.u_ru_z.diff} and \ref{prop.pressure.diff}. The proof is complete.
\end{proof}

\subsection{Decay estimates for the difference in a far field region}\label{subsec.decay.diff}

In this subsection we establish the estimate of the difference $(w_{n+1}-w_n,\widetilde u_{n+1}-\widetilde u_n,q_{n+1}-q_n)$ in  the far field region $\Omega_3$; see Subsection \ref{subsec.linear.far}. 
To this end we recall that 
\begin{align*}
\bar{w}_n = \phi_3 w_n,\quad \bar{u}_n = \phi_3 \widetilde u_n - \bar{U}_n,\quad \bar{q}_n = \phi_3 q_n.
\end{align*}
Here $\bar{U}_n$ is defined by \eqref{def.U_rU_z}, and the estimate of the form 
\begin{align}\label{est.U_n.diff}
\begin{split}
&\| \bar{U}_{n+1}\circ\Phi_{n+1}-\bar{U}_n\circ\Phi_n\|_{\mathcal{X}_1(\mathbb{R}^2_{1,-})}\\
& \quad +  \sup_{s>2}s^2\| (\widetilde{\nabla}\bar{U}_{n+1} )(r,\zeta_{n+1} (r)) - (\widetilde{\nabla}\bar{U}_n )(r,\zeta_n(r))\|_{W^{1-1/p_0,p_0}((s,s+1))} \\
& \leq \Big ( C_{R_0} \sum_{i=-1}^0 \| (w_{n+i}, \widetilde u_{n+i}, q_{n+i}, \zeta_{n+i}-\zeta_0) \|_{\widetilde X} +  C_{R_0} |\bar{a}|  + C \epsilon (R_0)\Big ) \\
& \quad \times \| (w_n-w_{n-1},\widetilde u_n-\widetilde u_{n-1}, q_n-q_{n-1}, \zeta_n-\zeta_{n-1})\|_{\widetilde{X}}.
\end{split}
\end{align}
directly follows from \eqref{est.diff.W_n.3}. 
Here the constant $C_{R_0}$ depends on $R_0$, while the constant $C$ is independent of $R_0$, and the number $\epsilon (R_0)$ becomes small enough when $R_0$ is large enough.
To obtain the estimate for $(\bar{v}_{n+1}-\bar{v}_{n}, \, \bar{q}_{n+1}-\bar{q}_n) := (\bar{w}_{n+1}-\bar{w}_n,\bar{u}_{n+1}-\bar{u}_n,\bar{q}_{n+1}-\bar{q}_n)$, we need to apply the iteration argument used in the proof of Proposition \ref{prop.decay.linear}, i.e.,  we have  
\begin{align*}
& (\bar{v}_{n+1}\circ\Phi_{v+1}-\bar{v}_{n}\circ\Phi_{n}, \, \bar{q}_{n+1}\circ\Phi_{n+1}-\bar{q}_n\circ\Phi_n)\\
&=\sum_{j\geq1} (\bar{v}_{n+1,+}^{(j)}-\bar{v}_{n,+}^{(j)}, \, \bar{q}_{n+1,+}^{(j)}-\bar{q}_{n,+}^{(j)}) +\sum_{j\geq1} (\bar{v}_{n+1,-}^{(j)}-\bar{v}_{n,-}^{(j)}, \, \bar{q}_{n+1,-}^{(j)}-\bar{q}_{n,-}^{(j)}),\quad \textrm{in}\quad\mathbb{R}_{1,-}^2,   
\end{align*}
where $(\bar{v}_{n,+}^{(j)}, \, \bar{q}_{n,+}^{(j)})$ denotes the solution of the right half-space problem \eqref{r=1correctangle'}-\eqref{r=1correctangle} at the $j$-th iteration step, and $(\bar{v}_{n,-}^{(j)}, \, \bar{q}_{n,-}^{(j)})$ denotes the solution of the lower half-space problem \eqref{correct} obtained at the $j$-th iteration step.
For $\bar{u}_{n,+}^{(j)}$, we have
\begin{equation*}
\bar{u}_{n,r,+}^{(j)}=\partial_z\bar{\psi}_n^{(j)}\quad \textrm{in}\quad \mathbb{R}_{1,-}^2,
\end{equation*}
and
\begin{equation*}
\bar{u}_{n,z,+}^{(j)}=-r^{-1}\partial_r(r\bar{\psi}_n^{(j)})+\zeta_n'\partial_z\bar{\psi}_n^{(j)}\quad \textrm{in}\quad \mathbb{R}_{1,-}^2.
\end{equation*}
Thus, 
\begin{equation*}
\bar{u}_{n+1,r,+}^{(j)}-\bar{u}_{n,r,+}^{(j)}=\partial_z(\bar{\psi}_{n+1}^{(j)}-\bar{\psi}_{n}^{(j)})\quad \textrm{in}\quad \mathbb{R}_{1,-}^2,
\end{equation*}
and
\begin{align*}
&\bar{u}_{n+1,z,+}^{(j)}-\bar{u}_{n,z,+}^{(j)}=-r^{-1}\partial_r(r\bar{\psi}_{n+1}^{(j)}-r\bar{\psi}_{n}^{(j)})\notag\\
&+\zeta_{n+1}'\partial_z(\bar{\psi}_{n+1}^{(j)}-\bar{\psi}_{n}^{(j)})+(\zeta_{n+1}'-\zeta_{n}')\partial_z\bar{\psi}_{n}^{(j)}\quad \textrm{in}\quad \mathbb{R}_{1,-}^2.
\end{align*}
    Therefore, the estimates for $\bar{u}_{n+1,r,+}^{(j)}-\bar{u}_{n,r,+}^{(j)}$ and $\bar{u}_{n+1,z,+}^{(j)}-\bar{u}_{n,z,+}^{(j)}$ follow the estimates for $\bar{\psi}_n^{(j)}-\bar{\psi}_{n-1}^{(j)}$. The estimates for $\bar{\psi}_{n+1}^{(j)}-\bar{\psi}_{n}^{(j)}$, $\bar{w}_{n+1,+}^{(j)}-\bar{w}_{n,+}^{(j)}$ and $\bar{v}_{n+1,-}^{(j)}-\bar{v}_{n,-}^{(j)}$ follow from the similar arguments as in the proof of Lemma \ref{right}. Precisely, for the equations to $\bar{\omega}_{n+1}^{(j)}-\bar{\omega}_n^{(j)}$, $\bar{\psi}_{n+1}^{(j)}-\bar{\psi}_n^{(j)}$, and $\bar{w}_{n+1,+}^{(j)}-\bar{w}_{n,+}^{(j)}$, we take
\begin{align}f_r^{(j)}&=\delta_{1j}\big([\phi_3\widetilde{u}_n]\circ\Phi_n\cdot\widetilde{\nabla}([\phi_3u_{n,r}]\circ\Phi_n-[\phi_3u_{n-1,r}]\circ\Phi_{n-1}) \big)^e\notag\\
&+\delta_{1j}\big(([\phi_3\widetilde{u}_n]\circ\Phi_n-[\phi_3\widetilde{u}_{n-1}]\circ\Phi_{n-1})\cdot\widetilde{\nabla}([\phi_3u_{n-1,r}]\circ\Phi_{n-1})\big)^e\notag\\
&-\delta_{1j}r^{-1}([\phi_3w_n]\circ\Phi_n-[\phi_3w_{n-1}]\circ\Phi_{n-1})^e([\phi_3w_n]\circ\Phi_n+[\phi_3w_{n-1}]\circ\Phi_{n-1})^e\notag\\
&-2\delta_{1j}\bar{a}r^{-2}([\phi_3w_n]\circ\Phi_n-[\phi_3w_{n-1}]\circ\Phi_{n-1})^e,
\end{align}
\begin{align}f_{\theta}^{(j)}&=\delta_{1j}\big([\phi_3\widetilde{u}_n]\circ\Phi_n\cdot\widetilde{\nabla}+r^{-1}[\phi_3u_{n,r}]\circ\Phi_n)([\phi_3w_n]\circ\Phi_n-[\phi_3w_{n-1}]\circ\Phi_{n-1}) \big)^e\notag\\
&+\delta_{1j}\big(([\phi_3\widetilde{u}_n]\circ\Phi_n-[\phi_3\widetilde{u}_{n-1}]\circ\Phi_{n-1})\cdot\widetilde{\nabla}([\phi_3w_{n-1}]\circ\Phi_{n-1})\big)^e\notag\\
&+\delta_{1j}r^{-1}\big(([\phi_3u_{n,r}]\circ\Phi_n-[\phi_3u_{n-1,r}]\circ\Phi_{n-1})[\phi_3w_{n-1}]\circ\Phi_{n-1} \big)^e,
\end{align}
and
\begin{align}f_z^{(j)}&=\delta_{1j}\big([\phi_3\widetilde{u}_n]\circ\Phi_n\cdot\widetilde{\nabla}([\phi_3u_{n,z}]\circ\Phi_n-[\phi_3u_{n-1,z}]\circ\Phi_{n-1}) \big)^o\notag\\
&+\delta_{1j}\big(([\phi_3\widetilde{u}_n]\circ\Phi_n-[\phi_3\widetilde{u}_{n-1}]\circ\Phi_{n-1})\cdot\widetilde{\nabla}([\phi_3u_{n-1,z}]\circ\Phi_{n-1})\big)^o,
\end{align}
as the $f_r$ and $f_z$ in Lemma \ref{simple}, where $\delta_{1j}$ is the Kronecker symbol; hence, they vanish for $j\geq 2$. For $S_i$ in Lemma \ref{simple}, we take
 \begin{align}
     S_1^{(j)}
     &=\delta_{1j}\big(-\zeta_{n+1}'[\phi_3u_{n,r}]\circ\Phi_n\partial_z([\phi_3u_{n,r}]\circ\Phi_n-[\phi_3u_{n-1,r}]\circ\Phi_{n-1})\big)^e\notag\\
     &+\delta_{1j}\big((\zeta_n'[\phi_3u_{n-1,r}]\circ\Phi_{n-1}\partial_z-\zeta_{n+1}'[\phi_3u_{n,r}]\circ\Phi_n\partial_z)([\phi_3u_{n-1,r}]\circ\Phi_{n-1})\big)^e\notag\\
&+\delta_{1j}\Big(\big([\phi_3\widetilde{u}_n]\circ\Phi_n\cdot\widetilde{\nabla}-\zeta_{n+1}'[\phi_3u_{n,r}]\circ\Phi_n\partial_z\big)\big([(1-\phi_3)u_{n,r}]\circ\Phi_n-[(1-\phi_3)u_{n-1,r}]\circ\Phi_{n-1}\big)\Big)^e\notag\\
&+\delta_{1j}\Big(\big([\phi_3\widetilde{u}_n]\circ\Phi_n-[\phi_3\widetilde{u}_{n-1}]\circ\Phi_{n-1}\big)\cdot\widetilde{\nabla}\big([(1-\phi_3)u_{n-1,r}]\circ\Phi_{n-1}\big)\Big)^e\notag\\
&+\delta_{1j}\Big(\big(-\zeta_{n+1}'[\phi_3u_{n,r}]\circ\Phi_n\partial_z+\zeta_n'[\phi_3u_{n-1,r}]\circ\Phi_{n-1}\partial_z\big)\big([(1-\phi_3)u_{n-1,r}]\circ\Phi_{n-1}\big)\Big)^e\notag\\
     &-\delta_{1j}r^{-1}[\phi_3(1-\phi_3)]\circ\Phi_n(w_n^2\circ\Phi_n)^e+\delta_{1j}r^{-1}[\phi_3(1-\phi_3)]\circ\Phi_{n-1}(w_{n-1}^2\circ\Phi_{n-1})^e\notag\\
     &-(\zeta_{n+1}')^2\partial_z(\bar{\omega}_{n+1}^{(j)}-\bar{\omega}_n^{(j)})+(\zeta_n'-\zeta_{n+1}')(\zeta_n'+\zeta_{n+1}')\partial_z\bar{\omega}_{n+1}^{(j)}\notag\\
     &+(2\zeta_{n+1}'\partial_r+\zeta_{n+1}''+r^{-1}\zeta_{n+1}')(\bar{\omega}_{n+1}^{(j)}-\bar{\omega}_n^{(j)})^e\notag\\
     &+(2\zeta_{n+1}'\partial_r+\zeta_{n+1}''+r^{-1}\zeta_{n+1}'-2\zeta_n'\partial_r-\zeta_n''-r^{-1}\zeta_n')(\bar{\omega}_n^{(j)})^e\notag\\
     &+(\mathcal{R}_{1,n+1}\circ\Phi_{n+1}-\mathcal{R}_{1,n}\circ\Phi_n+\zeta_{n+1}'\mathcal{R}_{3,n+1}\circ\Phi_{n+1}-\zeta_n'\mathcal{R}_{3,n}\circ\Phi_n)^e.\notag
 \end{align}
 Here $\mathcal{R}_{i,n}$ denotes the remainder $\mathcal{R}_i$ in \eqref{eq.barw.linear}-\eqref{eq.linear.baru_ru_z}  with $(w,\widetilde u,q)$ and $W$ replaced by $(w_n,\widetilde u_n,q_n)$ and $W_n$, where $W_n$ is the solution in Lemmas \ref{lemma.nonzero divergence} with $\zeta_n$. Similarly,
 \begin{align}
     S_2^{(j)} &=-\delta_{1j}\big(-\zeta_{n+1}'[\phi_3u_{n,r}]\circ\Phi_n\partial_z([\phi_3u_{n,z}]\circ\Phi_n-[\phi_3u_{n-1,z}]\circ\Phi_{n-1})\big)^o\notag\\
     &-\delta_{1j}\big((\zeta_n'[\phi_3u_{n-1,r}]\circ\Phi_{n-1}\partial_z-\zeta_{n+1}'[\phi_3u_{n,r}]\circ\Phi_n\partial_z)([\phi_3u_{n-1,z}]\circ\Phi_{n-1})\big)^o\notag\\
&-\delta_{1j}\Big(\big([\phi_3\widetilde{u}_n]\circ\Phi_n\cdot\widetilde{\nabla}-\zeta_{n+1}'[\phi_3u_{n,r}]\circ\Phi_n\partial_z\big)\big([(1-\phi_3)u_{n,z}]\circ\Phi_n-[(1-\phi_3)u_{n-1,z}]\circ\Phi_{n-1}\big)\Big)^o\notag\\
&-\delta_{1j}\Big(\big([\phi_3\widetilde{u}_n]\circ\Phi_n-[\phi_3\widetilde{u}_{n-1}]\circ\Phi_{n-1}\big)\cdot\widetilde{\nabla}\big([(1-\phi_3)u_{n-1,z}]\circ\Phi_{n-1}\big)\Big)^o\notag\\
&-\delta_{1j}\Big(\big(-\zeta_{n+1}'[\phi_3u_{n,r}]\circ\Phi_n\partial_z+\zeta_n'[\phi_3u_{n-1,r}]\circ\Phi_{n-1}\partial_z\big)\big([(1-\phi_3)u_{n-1,z}]\circ\Phi_{n-1}\big)\Big)^o\notag\\
&-(\mathcal{R}_{3,n+1}\circ\Phi_{n+1}-\mathcal{R}_{3,n}\circ\Phi_n)^o,\notag
 \end{align}
 \begin{align}
S_3^{(j)}&=\delta_{1j}\big(-\zeta_{n+1}'[\phi_3u_{n,r}]\circ\Phi_n\partial_z([\phi_3w_n]\circ\Phi_n-[\phi_3w_{n-1}]\circ\Phi_{n-1})\big)^e\notag\\
     &+\delta_{1j}\big((\zeta_n'[\phi_3u_{n-1,r}]\circ\Phi_{n-1}\partial_z-\zeta_{n+1}'[\phi_3u_{n,r}]\circ\Phi_n\partial_z)([\phi_3w_{n-1}]\circ\Phi_{n-1})\big)^e\notag\\
&+\delta_{1j}\Big(\big([\phi_3\widetilde{u}_n]\circ\Phi_n\cdot\widetilde{\nabla}-\zeta_{n+1}'[\phi_3u_{n,r}]\circ\Phi_n\partial_z\big)\big([(1-\phi_3)w_n]\circ\Phi_n-[(1-\phi_3)w_{n-1}]\circ\Phi_{n-1}\big)\Big)^e\notag\\
&+\delta_{1j}\Big(\big([\phi_3\widetilde{u}_n]\circ\Phi_n-[\phi_3\widetilde{u}_{n-1}]\circ\Phi_{n-1}\big)\cdot\widetilde{\nabla}\big([(1-\phi_3)w_{n-1}]\circ\Phi_{n-1}\big)\Big)^e\notag\\
&+\delta_{1j}\Big(\big(-\zeta_{n+1}'[\phi_3u_{n,r}]\circ\Phi_n\partial_z+\zeta_n'[\phi_3u_{n-1,r}]\circ\Phi_{n-1}\partial_z\big)\big([(1-\phi_3)w_{n-1}]\circ\Phi_{n-1}\big)\Big)^e\notag\\
&+\delta_{1j}\Big(\big(r^{-1}[\phi_3u_{n,r}]\circ\Phi_n\big)\big([(1-\phi_3)w_n]\circ\Phi_n-[(1-\phi_3)w_{n-1}]\circ\Phi_{n-1}\big)\Big)^e\notag\\
&+\delta_{1j}\Big(\big(r^{-1}[\phi_3u_{n,r}]\circ\Phi_n-r^{-1}[\phi_3u_{n-1,r}]\circ\Phi_{n-1}\big)\big([(1-\phi_3)w_{n-1}]\circ\Phi_{n-1}\big)\Big)^e\notag\\
&+\Big(\big(-(\zeta_{n+1}')^2\partial_z^2+2\zeta_{n+1}'\partial_r\partial_z+\zeta_{n+1}''\partial_z+r^{-1}\zeta_{n+1}'\partial_z\big)\big(\bar{w}_{n+1,+}^{(j)}-\bar{w}_{n,+}^{(j)}\big)\Big)^e\notag\\
   &+\big((\zeta_n'-\zeta_{n+1}')(\zeta_n'+\zeta_{n+1}')\partial_z^2\bar{w}_{n,+}^{(j)}+2(\zeta_{n+1}'-\zeta_n')\partial_r\partial_z\bar{w}_{n,+}^{(j)}+(\zeta_{n+1}''-\zeta_n'')\partial_z\bar{w}_{n,+}^{(j)}\big)^e\notag\\
   &+\big(r^{-1}(\zeta_{n+1}'-\zeta_n')\partial_z\bar{w}_{n,+}^{(j)}+\mathcal{R}_{2,n+1}\circ\Phi_{n+1}-\mathcal{R}_{2,n}\circ\Phi_n\big)^e,\notag
 \end{align}
 \begin{align}
S_4^{(j)}&=-(\zeta_{n+1}')^2\partial_z(\bar{\psi}_{n+1}^{(j)}-\bar{\psi}_n^{(j)})-(\zeta_{n+1}'-\zeta_n')(\zeta_{n+1}'+\zeta_n')\partial_z\bar{\psi}_n^{(j)}\notag\\
&+(2\zeta_{n+1}'\partial_r+\zeta_{n+1}''+r^{-1}\zeta_{n+1}')(\bar{\psi}_{n+1}^{(j)}-\bar{\psi}_n^{(j)})^e+2(\zeta_{n+1}'-\zeta_n')\partial_r(\bar{\psi}_n^{(j)})^e\notag\\
&+(\zeta_{n+1}''-\zeta_n'')(\bar{\psi}_n^{(j)})^e+r^{-1}(\zeta_{n+1}'-\zeta_n')(\bar{\psi}_n^{(j)})^e,\notag
\end{align}
  and 
  \begin{align}
S_{4,2}^{(j)}(r)&=|\zeta_n'(r)|^2h_n(r)-|\zeta_{n+1}'(r)|^2h_{n+1}(r)\notag\\
&-4\zeta_{n+1}'(r)\partial_r\partial_z\bar{\psi}_{n+1}^{(j)}(r,0^-)-2\zeta_{n+1}''(r)\partial_z\bar{\psi}_{n+1}^{(j)}(r,0^-)-2r^{-1}\zeta_{n+1}'(r)\partial_z\bar{\psi}_{n+1}^{(j)}(r,0^-)\notag\\
&+4\zeta_n'(r)\partial_r\partial_z\bar{\psi}_n^{(j)}(r,0^-)+2\zeta_n''(r)\partial_z\bar{\psi}_n^{(j)}(r,0^-)+2r^{-1}\zeta_n'(r)\partial_z\bar{\psi}_n^{(j)}(r,0^-). \notag
  \end{align}
  Here,
  \begin{equation*}
 h_n(r)=-\big(1+|\zeta_n'(r)|^2\big)^{-1}\big(4\zeta_n'(r)\partial_r\partial_z\bar{\psi}_n^{(j)}(r,0^-)+2\zeta_n''(r)\partial_z\bar{\psi}_n^{(j)}(r,0^-)+2r^{-1}\zeta_n'(r)\partial_z\bar{\psi}_n^{(j)}(r,0^-)\big).
 \end{equation*}
For such $f_r$, $f_{\theta}$, $f_z$, and $S_i$, we can check that same arguments in Lemmas \ref{simple} and \ref{right} still hold. The argument for $\bar{w}_{n+1,-}^{(j)} - \bar{w}_{n,-}^{(j)}$ and $\bar{u}_{n+1,-}^{(j)}-\bar{u}_{n,-}^{(j)}$ is similar, and is therefore omitted. In summary, we obtain for $\bar{v}_{n}=(\bar{w}_n,\bar{u}_n)$,
 \begin{align}
     &\|(\bar{v}_{n+1}\circ \Phi_{n+1}-\bar{v}_n\circ\Phi_n, \bar{q}_{n+1}\circ\Phi_{n+1}-\bar{q}_n\circ\Phi_n)\|_{\mathcal{X}(\mathbb{R}_{1,-}^2)}\notag\\
     &+\sup_{s>2}s^2\|\bar{q}_{n+1}|_{z=\zeta_{n+1}(r)}-\bar{q}_n|_{z=\zeta_n(r)}\|_{W^{1-1/p_0,p_0}((s,s+1))}\notag\\
&+\sup_{s>2}s^2\|\widetilde{\nabla}\bar{v}_{n+1}|_{z=\zeta_{n+1}(r)}-\widetilde{\nabla}\bar{v}_n|_{z=\zeta_n(r)}\|_{W^{1-1/p_0,p_0}((s,s+1))}\notag\\
     &\lesssim_{p_0,\zeta_n,\zeta_{n+1},\zeta_{n-1}}  \sum_{\substack{1\leq|\alpha|\leq2\\0\leq\beta\leq2}}\|[D^{\alpha}\phi_3D^{\beta}v_{n+1}]\circ\Phi_{n+1} -[D^{\alpha}\phi_3D^{\beta}v_n]\circ\Phi_n \|_{L^2(\mathbb{R}_{1,-}^2)}\notag\\
     &+\sum_{\substack{1\leq|\alpha|\leq2\\0\leq\beta\leq1}}\|[D^{\alpha}\phi_3D^{\beta}q_{n+1}]\circ\Phi_{n+1} -[D^{\alpha}\phi_3D^{\beta}q_n]\circ\Phi_n \|_{L^2(\mathbb{R}_{1,-}^2)}\notag\\
&+\sum_{1\leq|\alpha|\leq2}\|[v_{n+1}D^{\alpha}\phi_3]\circ\Phi_{n+1} -[v_nD^{\alpha}\phi_3]\circ\Phi_n\|_{L^{p_0}(\mathbb{R}_{1,-}^2)}\notag\\
&+\big(|\bar{a}|+\sum_{i=-1}^0\|v_{n+i}\circ\Phi_{n+i}\|_{\mathcal{X}_1(\mathbb{R}_{1,-}^2\cap\textrm{supp}(\phi_3\circ\Phi_{n+i}))}\big)\sum_{k=-1}^0\|\zeta_{n+k+1}-\zeta_{n+k}\|_{\mathcal{Z}_{\delta_0}^{p_0}}\notag\\
       &+(|\bar{a}|+\varepsilon(R_0))\|v_n\circ\Phi_n-v_{n-1}\circ\Phi_{n-1}\|_{\mathcal{X}_1(\mathbb{R}_{1,-}^2\cap\textrm{supp}(\phi_3\circ\Phi_n+\phi_3\circ\Phi_{n-1}))}.\nonumber 
 \end{align}
Here $v_n=(w_n,\widetilde u_n)$ and $\epsilon (R_0)$ is the number which is small enough when $R_0$ is taken large enough. Hence, from Proposition \ref{prop.Omega_2.diff} with $R=R_0+\|\zeta_0\|_{L^\infty(\mathbb{R}_1)} + 3$ combined with the nonlinear estimate
\begin{align}\label{proof.main.est.1}
\begin{split}
& \| \widetilde f_{n+1} - \widetilde f_{n} \|_{V^{0,p_0}_{\delta_0} (\Omega_0\cap B_{R+1})}  \\
 & \lesssim \big (\sum_{i=-1}^0 \| (w_{n+i}, \widetilde u_{n+i}, q_{n+i}, \zeta_{n+i}-\zeta_0) \|_{\widetilde X} + |\bar{a}| \big ) \| (w_n-w_{n-1},\widetilde u_n-\widetilde u_{n-1}, q_n-q_{n-1}, \zeta_n-\zeta_{n-1})\|_{\widetilde{X}},
 \end{split}
 \end{align}
we have arrived at the difference estimate in the far field region of the form
\begin{align}\label{proof.main.est.2}
\begin{split}
& \|(\bar{v}_{n+1}\circ \Phi_{n+1}-\bar{v}_n\circ\Phi_n, \bar{q}_{n+1}\circ\Phi_{n+1}-\bar{q}_n\circ\Phi_n)\|_{\mathcal{X}(\mathbb{R}_{1,-}^2)} \\
& \quad +  \sup_{s>2}s^2\| (\widetilde{\nabla}\bar{u}_{n+1} )(r,\zeta_{n+1} (r)) - (\widetilde{\nabla}\bar{u}_n )(r,\zeta_n(r))\|_{W^{1-1/p_0,p_0}((s,s+1))}  \\
& \quad + \sup_{s>2}s^2\| \bar{q}_{n+1}(r,\zeta_{n+1} (r)) - \bar{q}_n(r,\zeta_n(r))\|_{W^{1-1/p_0,p_0}((s,s+1))}\\
& \leq \Big ( C_{R_0} \sum_{i=-1}^0 \| (w_{n+i}, \widetilde u_{n+i}, q_{n+i}, \zeta_{n+i}-\zeta_0) \|_{\widetilde X} +  C_{R_0} |\bar{a}|  + C \epsilon (R_0)\Big ) \\
& \quad \times \| (w_n-w_{n-1},\widetilde u_n-\widetilde u_{n-1}, q_n-q_{n-1}, \zeta_n-\zeta_{n-1})\|_{\widetilde{X}},
\end{split}
\end{align} 
where the constant $C_{R_0}$ depends on $R_0$, while the constant $C$ is independent of $R_0$.

 \subsection{Proof of Theorem \ref{mainthm1.1}}\label{subsec.mainthm}
 
 It is easy to see
 \begin{align}\label{proof.main.est.3''}
 \begin{split}
 \| \widetilde f_{n+1}\circ \Phi_{n+1} - \widetilde f_n \circ \Phi_n \|_{L^2_{3/2} (\mathbb{R}^2_{1,-})}  & \leq C_{R_0} \Big ( \sum_{i=-1}^0 \| (w_{n+i}, \widetilde u_{n+i}, q_{n+i}, \zeta_{n+i}-\zeta_0) \|_{\widetilde X} + |\bar{a}| \Big ) \\
& \quad \times \| (w_n-w_{n-1},\widetilde u_n-\widetilde u_{n-1}, q_n-q_{n-1}, \zeta_n-\zeta_{n-1})\|_{\widetilde{X}}.
\end{split}
 \end{align}
We also observe from Theorems \ref{est.ODE.zetaf} and \ref{est.ODE.zeta} that, for $f^{(n)} = \widetilde \nu_{n-1}^\bot \cdot D(u_{n-1,r},u_{n-1,z}) \widetilde \nu_{n-1}-q_{n-1}-\frac{1}{2}\bar{a}^2r^{-2}$,  
\begin{align}\label{proof.main.est.3'}
\begin{split}
\| \zeta_{n+1} -\zeta_{n} \|_{\mathcal{Z}_{\delta_0}^{p_0}} & \lesssim_{p_0,\delta_0,g,\gamma,\sigma} \| (r-1)^{\delta_0} (f^{(n+1)}-f^{(n)}) \|_{L^\infty ((1,3))} + \| (r-1)^{\delta_0} (f^{(n+1)}-f^{(n)}) \|_{W^{1-1/p_0,p_0}((1,3))} \\
& \qquad + \| r^2 (f^{(n+1)}-f^{(n)}) \|_{L^\infty (\mathbb{R}_2)}  + \sup_{s>2} s^2 \| f^{(n+1)}-f^{(n)} \|_{W^{1-1/p_0,p_0}((s,s+1))}\\
& \lesssim_{p_0,\delta_0,g,\gamma,\sigma} \| (0,\widetilde u_n-\widetilde u_{n-1}, q_n-q_{n-1},0)\|_{\widetilde X} + \|(0, \widetilde u_n, q_n,\zeta_n-\zeta_0)\|_{\widetilde X} \| \zeta_{n}-\zeta_{n-1}\|_{\mathcal{Z}_{\delta_0}^{p_0}}. 
\end{split}
\end{align} 
 Then, collecting Propositions \ref{prop.w.diff}, \ref{prop.u_ru_z.diff}, \ref{prop.pressure.diff}, \ref{prop.Omega_2.diff} with the estimates \eqref{est.U_n.diff}, \eqref{proof.main.est.1}, \eqref{proof.main.est.2}, \eqref{proof.main.est.3''}, and \eqref{proof.main.est.3'}, we have arrived at for each $n=0,1,\cdots,$
\begin{align}\label{proof.main.est.3}
\begin{split}
&\| (w_{n+1}-w_{n},\widetilde u_{n+1}-\widetilde u_{n}, q_{n+1}-q_{n}, 0)\|_{\widetilde{X}},\\
& \leq  \Big ( C_{R_0} \sum_{i=-1}^0 \| (w_{n+i}, \widetilde u_{n+i}, q_{n+i}, \zeta_{n+i}-\zeta_0) \|_{\widetilde X} + C_{R_0} |\bar{a}| + C\epsilon (R_0)\Big ) \\
& \quad \times \| (w_n-w_{n-1},\widetilde u_n-\widetilde u_{n-1}, q_n-q_{n-1}, \zeta_n-\zeta_{n-1})\|_{\widetilde{X}}.
\end{split}
\end{align} 
Here we have set $w_{-1}=\widetilde u_{-1}=q_{-1}=0$ and $\zeta_{-1}=\zeta_0$. The constant $C_{R_0}$ depends on $R_0$, while the constant $C$ is independent of $R_0$.
We also have 
\begin{align}\label{proof.main.est.4}
\begin{split}
\| (w_{0}, 0,0,0) \|_{\mathcal{X}} & \leq C_{R_0}|\bar{a}|,\\
\| (0,\widetilde u_0,q_0,0) \|_{\mathcal{X}} & \leq C_{R_0} |\bar{a}| \big ( \| (w_{0}, 0,0,0) \|_{\mathcal{X}}  + |\bar{a}|\big ) \leq C_{R_0} |\bar{a}|^2,\\
\| \zeta_1-\zeta_0\|_{\mathcal{Z}_{\delta_0}^{p_0}} & \leq C_{R_0} |\bar{a}|^2.
\end{split}
\end{align}
Then we set 
\begin{align}
A_n = \| (w_{n}, \widetilde u_{n}, q_{n}, \zeta_{n}-\zeta_0) \|_{\widetilde X},\quad B_n =  \| (w_{n+1}-w_{n},\widetilde u_{n+1}-\widetilde u_{n}, q_{n+1}-q_{n}, 0)\|_{\widetilde{X}},\quad J_n = \| \zeta_{n+1} -\zeta_{n} \|_{\mathcal{Z}_{\delta_0}^{p_0}}.
\end{align}
Note that $\| (w_n-w_{n-1},\widetilde u_n-\widetilde u_{n-1}, q_n-q_{n-1}, \zeta_n-\zeta_{n-1})\|_{\widetilde{X}}=B_n+J_n$. Suppose that $A_k\leq \kappa_1\ll1$ for $k=0,1,\cdots,n$. 
Since $J_k\leq C(B_{k-1} + \kappa_1 J_{k-1})$ by \eqref{proof.main.est.3'} and $B_k\leq C \kappa_1 (B_{k-1}+J_{k-1})$ by \eqref{proof.main.est.3} when $R_0\gg 1$ and $|\bar{a}|\ll 1$,  we have 
\begin{align*}
B_{k}\leq \frac{1}{10} (B_{k-2} + J_{k-2}),\quad J_k\leq \frac{1}{10} (B_{k-2}+J_{k-2}).
\end{align*}
Hence, by setting $L_k=B_{2k} + J_{2k}$ and $M_k = B_{2k+1}+J_{2k+1}$, we obtain as long as $2k+1\leq n$,
\begin{align*}
L_k\leq 5^{-k} L_0,\quad M_k\leq 5^{-k} M_0.
\end{align*}
This implies that $A_{n+1}\leq C|\bar{a}|$ with $C$ independent of $n$, and thus, $A_{n+1}\leq \kappa_1$ holds if $|\bar{a}|$ is small enough like $|\bar{a}|\ll \kappa_1$.
Hence, by induction we conclude that the sequence $\{(w_n,\widetilde u_n,q_n, \zeta_n-\zeta_0)\}_{n=1}^\infty$ converges in the norm $\|\cdot\|_{ \widetilde{X}}$ for sufficiently small $|\bar{a}|$ depending on $R_0$ (and $R_0$ implicitly depends on given parameters $\frac{|\gamma|}{\sigma}$, $g>0$, $\widetilde \beta_1>1$, and $\beta_2>0$ in Theorem \ref{mainthm1.1}). The limit provides $(w,\widetilde u,q,\zeta)$ satisfying the statement in Theorem \ref{mainthm1.1} by recalling \eqref{proof.main.est.4}. The proof is complete.

\

\noindent \textbf{Acknowledgements:} YM acknowledges the support of JSPS KAKENHI Grant Number 23K25779, 26K00611. ZZ acknowledges the support of Japan Society for the Promotion of Science (JSPS) Research Fellow (DC1).

\

\noindent \textbf{On AI use:} AI is used only to find literature related to this work.  All of writing sentences, giving proofs and ideas, and computations of this paper are done without using AI. 

\

\noindent \textbf{Data availability:} No datasets were generated or analyzed during the current study.

\

\noindent \textbf{Conflict of interest:} The author declares that he has no conflicts of interest.

\appendix

\section{Equations in the cylindrical coordinates}

Considering the cylindrical coordinates, we have $x=r\cos\theta,y=r\sin\theta$, $u=u_xe_x+u_ye_y+u_ze_z=u_re_r+u_\theta e_\theta+u_ze_z$. Moreover, assuming that $u$ is independent of $\theta$, we obtain that
  \begin{align}
      &2\partial_xu_x=2\partial_ru_r\cos^2\theta+2r^{-1}u_r\sin^2\theta -2(\partial_ru_\theta-r^{-1}u_{\theta} )\sin\theta\cos\theta,\label{2partialrurcos2}\\  &\partial_xu_y+\partial_yu_x=2(\partial_ru_r-r^{-1}u_r)\sin\theta\cos\theta+(\partial_ru_\theta-r^{-1}u_{\theta} )(\cos^2\theta-\sin^2\theta),\label{2partialrur-r-1u_r}\\
&2\partial_yu_y=2\partial_ru_r\sin^2\theta+2r^{-1}u_r\cos^2\theta+2(\partial_ru_\theta-r^{-1}u_{\theta} )\sin\theta\cos\theta.\label{2partialrursin2theta}
  \end{align}
Let $\Xi(x,y)=\zeta(r)$, then \begin{equation}
    H(\zeta(r))=H(\Xi(x,y))=\frac{\zeta''}{(1+|\zeta'|^2)^{\frac{3}{2}}}+\frac{\zeta'}{r\sqrt{1+|\zeta'|^2}}.\label{mean2}
\end{equation} Recalling the boundary condition $S(u,p)\nu=\sigma H(\Xi)\nu-g\Xi\nu$ on $\Sigma$, we have 
\begin{equation}
    \begin{pmatrix}
   2\partial_xu_x& \partial_yu_x+\partial_xu_y & \partial_zu_x+\partial_xu_z\\
   \partial_yu_x+\partial_xu_y& 2\partial_yu_y&\partial_zu_y+\partial_yu_z\\
   \partial_zu_x+\partial_xu_z&\partial_zu_y+\partial_yu_z &2\partial_zu_z
\end{pmatrix}
\begin{pmatrix}
    \zeta'\cos\theta\\
    \zeta'\sin\theta\\
    -1
\end{pmatrix}=\kappa 
\begin{pmatrix}
    \zeta'\cos\theta\\
    \zeta'\sin\theta\\
    -1
\end{pmatrix},
\end{equation} where $\kappa(r)=p(r,\zeta(r))-g\zeta(r)+\sigma H(\zeta)$. Recalling \eqref{2partialrurcos2}, \eqref{2partialrur-r-1u_r} and \eqref{2partialrursin2theta}, we obtain that
\begin{align}
    &2\zeta'\partial_ru_r-\zeta'(\partial_ru_\theta-r^{-1}u_{\theta} )\tan\theta-\partial_zu_r-\partial_ru_z+\partial_zu_\theta\tan\theta=\zeta'\kappa \rm\quad on\quad \Sigma,\label{2zeta'partialrur-}\\
    &2\zeta'\partial_ru_r+\zeta'(\partial_ru_\theta-r^{-1}u_{\theta} )\cot\theta-\partial_zu_r-\partial_ru_z-\partial_zu_\theta\cot\theta=\zeta'\kappa\rm\quad on\quad \Sigma,\label{2zeta'partialrur+}\\
    &\zeta'(\partial_ru_z+\partial_zu_r)-2\partial_zu_z=-\kappa\rm\quad on\quad \Sigma.\label{zeta'partialruz}
\end{align}
Combining \eqref{2zeta'partialrur-} and \eqref{2zeta'partialrur+}, we get 
\begin{equation}
     \zeta'(\partial_ru_\theta-r^{-1}u_{\theta} )-\partial_zu_\theta=0 \rm\quad on\quad \Sigma,\label{BC1}
\end{equation}
and
\begin{equation}
    2\zeta'\partial_ru_r-\partial_ru_z-\partial_zu_r=\zeta'\kappa\rm\quad on\quad \Sigma,\label{2zeta'paritialrur}
\end{equation}
Let $S_{r,z}(u_r,u_z,p)=\mu D_{r,z}(u_r,u_z)-pI_{2\times2}$, where \begin{equation}
    D_{r,z}(u_r,u_z)=\begin{pmatrix}
    2\partial_ru_r& \partial_zu_r+\partial_ru_z\\
    \partial_zu_r+\partial_ru_z&2\partial_zu_z
\end{pmatrix}.
\end{equation}
Relating \eqref{zeta'partialruz}, \eqref{2zeta'paritialrur} to $\kappa(r)=p(r,\zeta(r))-g\zeta(r)+\sigma H(\zeta)$, we get the following boundary condition
\begin{equation}
    S_{r,z}(u_r,u_z,p)\widetilde{\nu}=\sigma H(\zeta)\widetilde{\nu}-g\zeta\widetilde{\nu} \rm \quad on \quad \Sigma.\label{BC2}
\end{equation}

\section{Proof of Lemm \ref{lem.embedding}}

\noindent Proof of (1): By the density argument it suffices to show the inequality \eqref{est.lem.embedding} for any $\phi\in C_c^\infty (\overline{\Omega})$. We have from the integration by parts,
\begin{align*}
\frac{1}{2\delta-1} \int_{\Omega}\phi^2 \, r^{2\delta-2} drdz&=-\int_{\Sigma_s} \phi^2 \, dz-\int_{\Sigma}\frac{\zeta'\phi^2}{\sqrt{1+|\zeta'|^2}}\, r^{2\delta-1} dS-\int_{\Omega}\phi\partial_r\phi \, r^{2\delta-1} drdz\\
    &\leq -\int_{\Sigma_s} \phi^2 \, dz +  |\zeta'\|_{L^\infty (\mathbb{R}_1)}  \int_1^\infty \phi^2 (r,\zeta(r))\, r^{2\delta-1} dr -\int_{\Omega} \phi\partial_r\phi \, r^{2\delta-1} drdz\\
    &\leq -\int_{\Sigma_s} \phi^2 \, dz + 2\|\zeta'\|_{L^\infty (\mathbb{R}_1)} \int_{1}^{\infty}\int_{-\infty}^{\zeta(r)} |\phi\partial_z\phi|\, r^{2\delta-1} dr dz+\int_{\Omega}|\phi\partial_r\phi|\, r^{2\delta-1} drdz\\
    &\leq-\int_{\Sigma_s} \phi^2 \, dz + 2(1+\|\zeta'\|_{L^{\infty}(\mathbb{R}_1)}) \Big(\int_{\Omega}\phi^2 \, r^{2\delta-2} drdz\Big)^{\frac{1}{2}}\Big(\int_{\Omega} |\widetilde \nabla \phi|^2 \, r^{2\delta}drdz\Big)^{\frac{1}{2}},
\end{align*}
which implies that 
\begin{equation}
\| \phi \|_{L^2_{\delta-1} (\Omega)} + \|\phi|_{r=1} \|_{L^2(-\infty,\zeta(1))} \lesssim (1+\|\zeta'|_{L^\infty(\mathbb{R}_1)}) \| \phi \|_{\dot{H}^1_{3/2} (\Omega)},\label{intrphi2}
\end{equation}
and the derivation of \eqref{intrphi2} also implies
\begin{align*}
\| r^{\delta-\frac12} \phi (r,\zeta(r))\|_{L^2(\mathbb{R}_1)}\lesssim (1+\|\zeta\|_{L^\infty (\mathbb{R}_1)}) \|\phi \|_{\dot{H}^1_{\delta}(\Omega)}.
\end{align*}

\noindent Proof of (2): It sufices to use the fact that $\varphi\in H^1_{\delta}(\Omega)$ is equivalent with $\frac{\varphi}{r^m}\in H^1_{\delta+m}(\Omega)$ for any $m\geq 0$, and hence, the result follows from (1) for $\frac{\varphi}{r^m}$ with large enough $m$. The proof is complete.

\section{Korn's inequality}

Let us recall that $\widetilde u=(u_r,u_z)^\top$, $\widetilde \nabla=(\partial_r,\partial_z)^\top$, $\widetilde \nu = (\frac{-\zeta'}{\sqrt{1+|\zeta'|^2}},\frac{1}{\sqrt{1+|\zeta'|^2}})^\top$, and $$D(\widetilde u) = \begin{pmatrix} 2\partial_r u_r & \partial_r u_z + \partial_z u_r\\ \partial_r u_z+\partial_zu_r & 2\partial_zu_z\end{pmatrix}.$$ 
We denote by $Z$ the Hilbert space defined as
\begin{align}
Z=\{\widetilde u\in \dot{H}^1_{1/2}(\Omega)~|~u_r\in L^2_{-\frac12}(\Omega),~\widetilde\nu\cdot \widetilde u=0~{\rm on} ~\Sigma,~u_r=0~{\rm on}~\Sigma_s \}.
\end{align}
Let us recall that $\mathbb{R}_c=\{r\in \mathbb{R}~|~r>c\}$.

\begin{thm}\label{thm.Korn} Assume that $\zeta\in W^{1,\infty}(\mathbb{R}_1)$, $r\zeta''\in L^2(\mathbb{R}_2)$ and $(r-1)^{\delta}\zeta''\in L^{\infty}((1,2))$, with $0<\delta<1$. Then there exists $C>0$ such that 
\begin{align}
\| \widetilde \nabla \widetilde u\|_{L^2(\Omega)} \leq C(\delta,\zeta) \big ( \| D(\widetilde u)\|_{L^2_{1/2}(\Omega)} + \| u_r \|_{L^2_{-1/2}(\Omega)}\big ),\quad \widetilde u\in Z.
\end{align}
Here $C(\delta,\zeta)$ only depends on the following quantities:
\[\delta,\quad \|\zeta'\|_{L^{\infty}(\mathbb{R}_1)},\quad \|(r-1)^{\delta}\zeta''\|_{L^{\infty}((1,2))}, \quad \textrm{and} \quad\|r\zeta''\|_{L^2(\mathbb{R}_2)}.\]
\end{thm}

\begin{proof} Set $v_z(r,z) = u_z (r,z) - \zeta'(r) u_r(r,z)$.
\begin{align}
|\widetilde \nabla \widetilde u|^2 = \widetilde \nabla \widetilde u : \widetilde \nabla \widetilde u & = \widetilde \nabla \widetilde u : D(\widetilde u) - \widetilde \nabla \widetilde u : (\widetilde \nabla \widetilde u)^\top\nonumber \\
& = \frac12 D(\widetilde u) : D(\widetilde u) - \widetilde \nabla \widetilde u : (\widetilde \nabla \widetilde u)^\top\nonumber \\
& = \frac12 |D(\widetilde u)|^2  - \big (|\partial_r u_r|^2 + 2 \partial_r u_z\partial_z  u_r + |\partial_z  u_z|^2 \big )\nonumber \\
& = \frac12 |D(\widetilde u)|^2  - \big (|\partial_r  u_r|^2 + 2 \partial_r (\zeta' u_r) \partial_z u_r + |\partial_z  u_z|^2 \big ) + 2 \partial_r v_z \partial_z u_r.\label{proof.Korn.1}
\end{align}
Let $v_r (r,z) = u_r(r,z+\zeta(r))$, $-\infty<z<0$, and let $E_+v_r$ be the even extension of $v_r$ to $z>0$.  Let $v^\epsilon_r=j_\epsilon *_z (E_+v_r)$ be the Friedrichs mollification of $E_+v_r$ about the $z$ variable (i.e., $j_\epsilon *_z$ denotes the convolution about the $z$ variable with the mollifier $j_\epsilon$). Set $\mathbb{R}^2_1=\{(r,z)~|~r>1,~z\in \mathbb{R}\}$.
Then we have $\widetilde \nabla \partial_z^l v^\epsilon_r\in L^2_{1/2} (\mathbb{R}^2_1)^2$ for any $l=0,1,\cdots$, $v_r^\epsilon \in L^2_{-1/2}(\mathbb{R}^2_1)$, and $(\partial_z^l v^\epsilon_r)|_{r=1}=0$ for $l=0,1,\cdots$. In addition, we have $\|\widetilde \nabla (v_r^\epsilon
- E_+v_r)\|_{L^2_{1/2}(\mathbb{R}^2_1)}\rightarrow 0$ as $\epsilon\rightarrow 0$. Since $\partial_zu_r(r,z) = \partial_z v_r(r,z-\zeta(r))=\partial_z v_r^\epsilon (r,z-\zeta(r)) + \partial_z \Big (v_r (z-\zeta(r))- v_r^\epsilon (r,z-\zeta(r))\Big )$, we have 
\begin{align*}
\int_{\Omega} \partial_r v_z \partial_zu_r \, rdrdz = \lim_{\epsilon\rightarrow 0} \int_1^\infty \int_{-\infty}^{\zeta(r)} \partial_r v_z (r,z)  \partial_z v_r^\epsilon (r,z-\zeta(r))\, rdrdz.
\end{align*}
Let $\chi_R(t)$, $R>0$, be a smooth cut-off function such that $\chi_R (t)=1$ for $-R\leq t\leq R$, $\chi_R (t)=0$ for $|t|\geq 2R$, $0\leq \chi_R\leq 1$, and $\|\chi_R'\|_{L^\infty}\leq CR^{-1}$ for some universal constant $C>0$. Then 
\begin{align*}
& \int_1^\infty \int_{-\infty}^{\zeta(r)} \partial_r v_z (r,z)  \partial_z v_r^\epsilon (r,z-\zeta(r))\, rdrdz \\
& = \lim_{R\rightarrow \infty} \int_1^\infty \int_{-\infty}^{\zeta(r)} \chi_R (r) \chi_R (z) \partial_r v_z (r,z)  \partial_z v_r^\epsilon (r,z-\zeta(r))\, rdrdz\\
& = \lim_{R\rightarrow \infty} \int_1^\infty \int_{-\infty}^{\zeta(r)} \chi_R (r)  \partial_r v_z (r,z)  \partial_z (\chi_R (z) v_r^\epsilon (r,z-\zeta(r))\, rdrdz\\
& \quad - \lim_{R\rightarrow \infty} \int_1^\infty \int_{-\infty}^{\zeta(r)} \chi_R (r)  \partial_r v_z (r,z)  \chi_R' (z) v_r^\epsilon (r,z-\zeta(r))\, rdrdz.
\end{align*}

Since $|\chi_R (r)\chi_R' (z)|\leq C\chi_R (r) R^{-1}\leq Cr^{-1}$ with a universal constant $C>0$, the Lebesgue convergence theorem and $v_r^\epsilon \in L^2_{-1/2} (\mathbb{R}^2_1)$ implies that 
\begin{align*}
\lim_{R\rightarrow \infty} \int_1^\infty \int_{-\infty}^{\zeta(r)} \chi_R (r)  \partial_r v_z (r,z)  \chi_R' (z) v_r^\epsilon  (r,z-\zeta(r))\, rdrdz=0.
\end{align*}
Next we observe from $v_z(r,\zeta(r))=0$ and $\partial_z^l v_r^\epsilon |_{r=1}=0$ for $l=0,1$ that 
\begin{align*}
& \int_1^\infty \int_{-\infty}^{\zeta(r)} \chi_R (r)  \partial_r v_z (r,z)  \partial_z (\chi_R (z) v_r^\epsilon (r,z-\zeta(r))\, rdrdz \\
& = - \int_1^\infty \int_{-\infty}^{\zeta(r)}  v_z (r,z) \partial_r \Big (\chi_R (r) \partial_z (\chi_R (z) v_r^\epsilon (r,z-\zeta(r))  r\Big )\, drdz\\
& =\int_1^\infty \int_{-\infty}^{\zeta(r)}  \partial_z v_z (r,z) \partial_r \Big (\chi_R (r)  \chi_R (z) v_r^\epsilon (r,z-\zeta(r)  r\Big )\, drdz\\
& \rightarrow \int_1^\infty \int_{-\infty}^{\zeta(r)}  \partial_z v_z (r,z) \partial_r \big (v_r^\epsilon (r,z-\zeta(r))  r \big )\, drdz, \quad R\rightarrow \infty,
\end{align*}
and 
\begin{align*}
& \int_1^\infty \int_{-\infty}^{\zeta(r)}  \partial_z v_z (r,z) \partial_r \big (v_r^\epsilon (r,z-\zeta(r))  r \big )\, drdz \\
& = \int_1^\infty \int_{-\infty}^{\zeta(r)}  \partial_z v_z (r,z)  \Big (v_r^\epsilon (r,z-\zeta(r)) -\zeta' v_r^\epsilon (r,z-\zeta(r))  \Big )\, r drdz\\
& \quad +  \int_1^\infty \int_{-\infty}^{\zeta(r)}  \partial_z v_z (r,z)  \frac{v_r^\epsilon (r,z-\zeta(r))}{r} \, rdrdz\\
& \rightarrow \int_1^\infty \int_{-\infty}^{\zeta(r)}  \partial_z v_z (r,z)  \Big ( \partial_r v_r  -\zeta' \partial_z v_r  \Big )(r,z-\zeta(r)) \, r drdz \\
& \quad +  \int_1^\infty \int_{-\infty}^{\zeta(r)}  \partial_z v_z (r,z)  \frac{v_r (r,z-\zeta(r))}{r} \, rdrdz \qquad (\epsilon\rightarrow 0)\\
& = \int_1^\infty \int_{-\infty}^{\zeta(r)}  \partial_z v_z (r,z)  \partial_r u_r \, r drdz +  \int_1^\infty \int_{-\infty}^{\zeta(r)}  \partial_z v_z (r,z)  \frac{u_r}{r} \, rdrdz.
\end{align*}
Thus \eqref{proof.Korn.1} implies 
\begin{align}\label{proof.Korn.2}
\begin{split}
& \| \widetilde \nabla \widetilde u\|_{L^2_{1/2}(\Omega)}^2 + \| \partial_r u_r \|_{L^2_{1/2}(\Omega)}^2 + \| \partial_z u_z \|_{L^2_{1/2}(\Omega)}^2\\
& \leq  \frac12 \| D(\widetilde u)\|_{L^2_{1/2}(\Omega)}^2 + 2\| \partial_r (\zeta' u_r)\|_{L^2_{1/2}(\Omega)}\| \partial_z u_r \|_{L^2_{1/2}(\Omega)} + \|\partial_z v_z\|_{L^2_{1/2}(\Omega)} \big ( \| \partial_r u_r\|_{L^2_{1/2}(\Omega)} + \| \frac{u_r}{r} \|_{L^2_{1/2}(\Omega)}\big ).
\end{split}
\end{align}
Hence, for $\epsilon>0$ sufficiently small, it suffices to show 
\begin{align}\label{proof.Korn.3}
\begin{split}
&\| \partial_r (\zeta' u_r)\|_{L^2_{1/2}(\Omega)} \\
& \leq \|\zeta'\|_{L^\infty (\mathbb{R}_1)} \| \partial_r u_r \|_{L^2_{1/2}(\Omega)} \\
& \quad +C \big (1+\|\zeta'\|_{L^\infty (\mathbb{R}_1)} \big )^\frac12 \| r \zeta''\|_{L^2(\mathbb{R}_2)}\| \frac{u_r}{r}\|_{L^2_{1/2}(\Omega)}^\frac12 \big (\| \widetilde \nabla u_r\|_{L^2_{1/2}(\Omega)} + \| \frac{u_r}{r} \|_{L^2_{1/2}(\Omega)} \big )^\frac12\\
& \quad +C_{\delta} \big (1+\|\zeta'\|_{L^\infty (\mathbb{R}_1)} \big )^{\frac{1}{2}} \| (r-1)^{\delta} \zeta''\|_{L^{\infty}((1,2))} (\|D(\widetilde u)\|_{L^2_{1/2}(\Omega)}+\| \frac{u_r}{r} \|_{L^2_{1/2}(\Omega)}+\epsilon\|\widetilde{\nabla}\widetilde u\|_{L^2_{1/2}(\Omega)}),
\end{split}
\end{align}
which gives from \eqref{proof.Korn.2},
\begin{align*}
\| \widetilde \nabla \widetilde u\|_{L^2_{1/2}(\Omega)}\leq C(\delta,\zeta)\big ( \| D(\widetilde u)\|_{L^2_{1/2}(\Omega)} + \| \frac{u_r}{r}\|_{L^2_{1/2}(\Omega)}\big ).
\end{align*}
Let $\chi_{\varepsilon}$ be the cut-off function on $\mathbb{R}_1$ such that 
\[ \chi_{\varepsilon}(r)=1 \quad \textrm{on}\quad [1,1+\varepsilon],\quad\textrm{and}\quad\chi_{\varepsilon}(r)=0 \quad \textrm{on}\quad [1+2\varepsilon,\infty). \]
Since
\begin{align*}
\| \zeta'' \chi_{\varepsilon}u_r\|_{L^2_{1/2}(\Omega)} \leq \|(r-1)^{\delta}\zeta''\|_{L^{\infty}((1,1+2\varepsilon))}\Big(\int_{\Omega}(r-1)^{-2\delta}|\chi_{\varepsilon}u_r|^2rdrdz\Big)^{\frac{1}{2}},
\end{align*}
and
\begin{align*}
&\Big(\int_{\Omega}(r-1)^{-2\delta}|\chi_{\varepsilon}u_r|^2rdrdz\Big)^{\frac{1}{2}}\\
&\leq C_{\delta}\Big(\int_{\Omega}(r-1)^{1-2\delta}|\chi_{\varepsilon}u_r\partial_r(\chi_{\varepsilon}u_r)|rdrdz\Big)^{\frac{1}{2}}+C_{\delta}\Big(\int_1^{\infty}(r-1)^{1-2\delta}|\zeta'(r)||\chi_{\varepsilon}u_r(r,\zeta(r))|^2rdr\Big)^{\frac{1}{2}}\\
&\leq C_{\delta}\Big(\int_{\Omega}(r-1)^{-2\delta}|\chi_{\varepsilon}u_r|^2rdrdz\Big)^{\frac{1}{4}}\Big(\int_{\Omega}(r-1)^{2-2\delta}|\partial_r(\chi_{\varepsilon}u_r)|^2rdrdz\Big)^{\frac{1}{4}}\\
&\quad +\varepsilon^{1-\delta-\frac{1}{2p}}C_{\delta}\|\zeta'\|_{L^{\infty}(\mathbb{R}_1)}^{\frac{1}{2}}\|\chi_{\varepsilon}u(r,\zeta(r))\|_{L^{2p}(\mathbb{R}_1)}\\
&\leq C_{\delta}\Big(\int_{\Omega}(r-1)^{-2\delta}|\chi_{\varepsilon}u_r|^2rdrdz\Big)^{\frac{1}{4}}\Big(\int_{\Omega}(r-1)^{2-2\delta}|\partial_r(\chi_{\varepsilon}u_r)|^2rdrdz\Big)^{\frac{1}{4}}\\
&\quad +\varepsilon^{1-\delta-\frac{1}{2p}}C_{\delta}\|\zeta'\|_{L^{\infty}(\mathbb{R}_1)}^{\frac{1}{2}}\|\chi_{\varepsilon}u\|_{H_{1/2}^1(\Omega)},
\end{align*}
with $p>\frac{1}{2-2\delta}$ sufficiently large and $\varepsilon>0$ sufficiently small, we obtain
\begin{align}
\| \zeta'' \chi_{\varepsilon}u_r\|_{L^2_{1/2}(\Omega)}&\leq C_{\delta} (1+\|\zeta'\|_{L^\infty (\mathbb{R}_1)})^{\frac{1}{2}} \| (r-1)^{\delta} \zeta''\|_{L^{\infty}((1,2))} \big(\|D(\widetilde u)\|_{L^2_{1/2}(\Omega)}+(1+\varepsilon^{-1})\|\frac{\widetilde{u}}{r}\|_{L_{1/2}^2(\Omega)}\big)\notag\\
&\quad +C_{\delta} (1+\|\zeta'\|_{L^\infty (\mathbb{R}_1)})^{\frac{1}{2}} \| (r-1)^{\delta} \zeta''\|_{L^{\infty}((1,2))}\varepsilon^{1-\delta-\frac{1}{2p}}\|\widetilde{\nabla}\widetilde u\|_{L^2_{1/2}(\Omega)}.\label{zeta''ur.1}
\end{align}
Moreover, we have
\begin{align*}
&\int_{-\infty}^{\zeta (r)} |u_r(r,z)|^2 r dz \\
&= \int_1^r \partial_s \int_{-\infty}^{\zeta (s)} |u_r(s,z)|^2 s dz ds\\
& =  \int_1^r \Big ( \zeta'(s) |u_r (s,\zeta(s))|^2 + \int_{-\infty}^{\zeta(s)} \big ( u_r (s,z) \partial_s u_r (s,z)  + \frac{|u_r(s,z)|^2}{s} \big ) \,d z \Big )  \, s ds \\
& =   \int_1^r \Big ( \zeta'(s) 2\int_{-\infty}^{\zeta(s)} u_r (s,z) \partial_z u_r (s,z) \, dz + \int_{-\infty}^{\zeta(s)} \big ( u_r (s,z) \partial_s u_r (s,z)  + \frac{|u_r(s,z)|^2}{s} \big ) \,d z \Big )  \, s ds \\
& \leq Cr (1+\|\zeta'\|_{L^\infty (\mathbb{R}_1)}) \| \frac{u_r}{r}\|_{L^2_{1/2}(\Omega)}\big ( \| \widetilde \nabla u_r \|_{L^2_{1/2}(\Omega)} + \| \frac{u_r}{r}\|_{L^2_{1/2}(\Omega)}\big ),
\end{align*}
and
\begin{align}
& \int_{1+\varepsilon}^\infty |\zeta''(r)|^2 \int_{-\infty}^{\zeta(r)} |u_r (r,z)|^2 r dz dr \notag\\
& \leq C\| r \zeta''\|_{L^2(\mathbb{R}_{1+\varepsilon})}^2 (1+ \|\zeta'\|_{L^\infty(\mathbb{R}_1)}) \| \frac{u_r}{r}\|_{L^2_{1/2}(\Omega)}\big ( \| \widetilde \nabla u_r \|_{L^2_{1/2}(\Omega)} + \| \frac{u_r}{r}\|_{L^2_{1/2}(\Omega)}\big ).\label{zeta''ur.2}
\end{align}
Combining \eqref{zeta''ur.1}, \eqref{zeta''ur.2} and \eqref{proof.Korn.3} , we complete the proof.
\end{proof}

\section{Proof of Proposition \ref{prop.Omega_2}}

Fix $p\in [2,\infty)$. Here we focus only on the estimate of $(\widetilde u, q)$, for the local regularity of $w$ follows from the standard elliptic theory, or the similar but simpler argument than that for $(\widetilde u,q)$ below. Moreover, we focus only on the local regularity around the boundary $(r_0,\zeta(r_0))^\top\in \partial\Omega_2$ for $r_0>1$, for the interior regularity and the boundary regularity near the flat boundary $r=1$ (with away from the contact point) are easier to handle by applying the similar argument. 

Let us prove \eqref{est.prop.Omega_2.2} of Proposition \ref{prop.Omega_2}. Let $\delta\in (0,\frac14]$, which will be taken small enough. Let $\chi_\delta$ be a smooth cut-off such that $\chi_\delta (r,z)=1$ on the ball centered at $(r_0,\zeta(r_0))^\top$ with radius $\frac{\delta}{2}$ and $\chi_\delta (r,z)=0$ outside the ball centered at $(r_0,\zeta(r_0))^\top$ with radius $\delta$. The number $\delta$ is taken so small that ${\rm supp}\, \chi_\delta$ is away from the contact point $(1,\zeta(1))^\top$. 
Our aim is to show the regularity of $(\widetilde u \chi_\delta,  q \chi_\delta)^\top$. 
After the suitable rotation and translation, the point $(r_0,\zeta(r_0))^\top$ is shifted to the origin $(0,0)^\top$ and we may also assume that $\zeta'(0)=0$. Then, by introducing $\eta (r)=\zeta (r) \chi_{2\delta}(r,0)$ (after the shift and translation), which is supported in the interval $[-2\delta,2\delta]$, the boundary function for the system $(\widetilde u \chi_\delta, q\chi_\delta)$ is transformed to the nearly flat function $\eta$. Moreover, $\eta$ satisfies for any $0<\epsilon\ll 1$
\begin{align}\label{proof.prop.Omega_2.1}
\delta^{-2+\epsilon} \|\eta \|_{L^\infty(\mathbb{R})} + \delta^{-1+\epsilon} \|\eta'\|_{L^{\infty}(\mathbb{R})} \leq C_2,\quad  \delta^{1-\frac{2}{q_1}+\epsilon}\|\eta''\|_{W^{1-1/q_1,q_1}(\mathbb{R})} \leq C_p, \quad 1<q_1\leq p,
\end{align} 
where the constant $C_2$ depends only on $\|\zeta\|_{W^{1,\infty}(\mathbb{R}_1)} + \| \zeta''\|_{W^{\frac12,2}((1+d_2/4,R_2+2))}$ and $\epsilon$, while the constant $C_p$ depends only on $\|\zeta\|_{W^{1,\infty}(\mathbb{R}_1)} + \| \zeta''\|_{W^{1-1/p.p}((1+d_2/4,R_2+2))}$, $\epsilon$, and $p\in [2,\infty)$. In particular, $\eta$ is small in $W^{1,\infty}(\mathbb{R})$ by taking $\delta$ small enough. Then the problem is reduced to the regularity estimate in the bended half space $\mathbb{R}_{<\eta}^2:=\{(r,z)\in\mathbb{R}^2\mid z<\eta(r)\}$: 
   \begin{equation}\label{proof.prop.Omega_2.2}
     \left\{ 
  \begin{aligned}  
&~     - \widetilde{u}\chi_\delta + \widetilde \nabla \cdot D(\widetilde{u}\chi_\delta) -\widetilde{\nabla} (\chi_\delta q)= \widetilde{f} \chi_\delta + F_\delta [\widetilde u, q]  \quad \textrm{in}\quad\mathbb{R}_{<\eta}^2,\\
&~        \widetilde{\nabla}\cdot (\widetilde{u}\chi_\delta)=G_\delta [\widetilde u] \quad \textrm{in}\quad\mathbb{R}_{<\eta}^2, \\
&~        (\chi_\delta \widetilde{u})\cdot\nu=0\quad \textrm{on}\quad\partial\mathbb{R}_{<\eta}^2,\\
&~  \nu^{\perp}\cdot D(\widetilde{u}\chi_\delta)\nu= H_\delta [\widetilde u] \quad \textrm{on}\quad\partial\mathbb{R}_{<\eta}^2,
            \end{aligned} 
  \right.
    \end{equation}
   Here 
   \[\nu=\frac{(-\eta'(r),1)^\top}{\sqrt{1+|\eta'(r)|^2}},\quad \quad \nu^{\perp}=\frac{(-1,-\eta'(r))^\top}{\sqrt{1+|\eta'(r)|^2}},\]
   \[
    D (\widetilde v) = D(v_r,v_z)=\begin{pmatrix}
    2\partial_rv_r& \partial_zv_r+\partial_rv_z\\
    \partial_zv_r+\partial_rv_z&2\partial_zv_z
\end{pmatrix},
\]
and $F_\delta [\widetilde u, q]$, $g_\delta[\widetilde u]$, and $H_\delta [\widetilde u]$ are lower order terms and compactly supported in $[-2\delta,2\delta]\times [-2\delta,2\delta]$, and it follows that
\begin{align}\label{proof.prop.Omega_2.3}
\begin{split}
\| \bar{F} \|_{L^2 (\mathbb{R}^2_{<\eta})} & \leq C \big ( \|\widetilde u\|_Y + \| q\|_{L^2(B_{R_0} \cap \Omega)} \big )\leq C\|\widetilde u\|_Y + C\| \widetilde f\|_{L^2(\Omega)},\\
 \| G_\delta [\widetilde u] \|_{W^{1,2}(\mathbb{R}^2_{<\eta})} & \leq C \| \widetilde u\|_Y,\qquad \int_{\mathbb{R}^2_{<\eta}} G_\delta [\widetilde u] \, drdz =0,\\
 \| H_\delta[\widetilde u] \|_{W^{\frac12,1} (\partial\mathbb{R}^2_{<\eta})} & \leq C_\zeta \|\widetilde u \|_Y.
 \end{split}
\end{align}
Here $R_0=r_0+\|\zeta\|_{L^\infty(\mathbb{R})}+R_2+2$, and the constant $C_\zeta$ in \eqref{proof.prop.Omega_2.3} is taken uniformly in $\zeta$ such that $\|r\zeta\|_{W^{1,\infty}(\mathbb{R}_1)} +\| r\zeta''\|_{L^2(\mathbb{R}_1)}\leq M<\infty$. We regard $F_\delta [\widetilde u, q]$, $G_\delta[\widetilde u]$, and $H_\delta [\widetilde u]$ as given terms. Set the bijective map $\mathcal{T}$ as
\begin{equation*}
    \begin{aligned}
    \mathcal{T}&:\mathbb{R}_{-}^2\ni (\bar{r},\bar{z}) \mapsto (r,z)=(\bar{r},\bar{z}+ j_{\delta} (\bar{z}) \eta (\bar{r}))\in  \mathbb{R}_{<\eta}^2, 
\end{aligned} 
\end{equation*}
Here $j_{\delta} (\bar{z})$, $\delta>0$, is a smooth cut-off function such that $j_{\delta} (\bar{z})=1$ for $|\bar{z}|\leq \delta$ and $j_{\delta} (\bar{z})=0$ for $|\bar{z}|\geq 2\delta$, and $\|\partial_{\bar{z}}^k j_{\delta}\|_{L^\infty}\leq C \delta^{-k}$ for $k=0,1,2$. We observe that $\| \partial_{\bar{z}} j_\delta \,  \eta \|_{L^\infty}\leq C \delta \leq 1/4$ holds by taking $\delta$ small enough, which ensures the bijectivity of $\mathcal{T}$. Let us define $\bar{v}(\bar{r},\bar{z})$ and $\bar{q}(\bar{r},\bar{z})$ by the relation $(\widetilde u \chi_\delta ) (r,z)=\bar{v}(\bar{r},\bar{z})$ and $(q \chi_\delta) (r,z)=\bar{q}(\bar{r},\bar{z})$, respectively. 
Then we see
  \begin{equation}\label{eq.bar_v}
     \left\{ 
  \begin{aligned}  
&~  -\bar{v} +  \widetilde \nabla \cdot D(\bar{v})-\widetilde{\nabla} \bar{q}=\bar{F} + \mathcal{R}_1[\bar{v},\bar{q}] + \mathcal{R}_2[\bar{v}]  \quad \textrm{in}\quad\mathbb{R}^2_{-},\\
&~        \widetilde{\nabla}\cdot \bar{v}=\bar{G} + \mathcal{R}_3[\bar{v}] \quad \textrm{in}\quad\mathbb{R}^2_{-}, \\
&~        \bar{v}_z=\mathcal{R}_4[\bar{v}_r] \quad \textrm{on}\quad\partial\mathbb{R}_{-}^2,\\
&~  \partial_z \bar{v}_r+\partial_r\bar{v}_z=\bar{H} + \mathcal{R}_5[\bar{v}]\quad \textrm{on}\quad\partial\mathbb{R}_{-}^2.
            \end{aligned} 
  \right.
    \end{equation}
Here  $\bar{F}(\bar{r},\bar{z})=\widetilde f \chi_\delta (r,z)+ F_\delta [\widetilde u, q] (r,z)$, $\bar{G}(\bar{r},\bar{z})=G_\delta [\widetilde u] (r,z)$, and $\bar{H}(\bar{r},\bar{z})=H_\delta[\widetilde u] (r,z)$,  while $\mathcal{R}_j$, $j=1,2,3,4,5$, are the remainder terms due to the change of variables, which are  compactly supported (more precisely, supported in $[-2\delta,2\delta]\times [-2\delta,0]$ in $\mathbb{R}^2_-$). In particular, $\mathcal{R}_1[\bar{v},\bar{q}]$ collects the highest order terms $\widetilde \nabla_{\bar{r},\bar{z}}^2 \bar{v}$ and $\widetilde \nabla_{\bar{r},\bar{z}} \bar{q}$, $\mathcal{R}_2[\bar{v}]$ consists of the terms which are estimated pointwisely from above by the product of $\nabla_{\bar{r},\bar{z}} \bar{v}$ and the first derivatives of $j_\delta'\eta$ or $j_\delta \eta'$ (such as $j_\delta \eta'' \partial_{\bar{z}} \bar{v}$), $\mathcal{R}_3[\bar{v}]$ consists of the terms which are estimated pointwisely from above by the product of $\partial_{\bar{z}} \bar{v}$ and the first derivatives of $j_\delta\eta$ (such as $j_\delta \eta' \partial_{\bar{z}} \bar{v}$), $\mathcal{R}_4[\bar{v}_r]=\eta' \bar{v}_r$, and $\mathcal{R}_5[\bar{v}]$ consists of the terms each of which is written as the product of $j\eta'$ and the first derivative of $\bar{v}$. The terms $\bar{F}$, $\bar{G}$, and $\bar{H}$, are regarded as given terms, and our aim is to construct the solution $(\bar{v},\bar{q})$ to \eqref{eq.bar_v} with desired regularity estimates by the iteration argument. 
To simplify the notation we write $\widetilde \nabla$ for $\widetilde \nabla_{\bar{r},\bar{z}}$.
We observe that $\mathcal{R}_j$'s satisfy the estimates (for given $(\bar{v},\bar{q})$)
\begin{align}
\| \mathcal{R}_1[\bar{v},\bar{q}]\|_{L^{q_1} (\mathbb{R}^2_-)} & \leq C\|\eta\|_{W^{1,\infty}(\mathbb{R})} (\| \widetilde\nabla^2 \bar{v}\|_{L^{q_1} ([-2\delta,2\delta]\times [-2\delta,0])} + \| \widetilde \nabla \bar{q}\|_{L^{q_1} ([-2\delta,2\delta]\times [-2\delta,0])})\nonumber \\
& \leq  C\delta^{1-\epsilon} (\| \widetilde\nabla^2 \bar{v}\|_{L^{q_1} ([-2\delta,2\delta]\times [-2\delta,0])} + \| \widetilde \nabla \bar{q}\|_{L^{q_1} ([-2\delta,2\delta]\times [-2\delta,0])}), \quad 1\leq q_1\leq p, \label{proof.prop.Omega_2.4}\\
\| \mathcal{R}_2[\bar{v}]\|_{L^{q_1}(\mathbb{R}^2_-)}& \leq   C\big ( \| \widetilde \nabla (j_\delta'\eta) \|_{L^{\frac{2pq_1}{2p-q_1}}} + \| \widetilde \nabla (j_\delta \eta')\|_{L^\frac{2pq_1}{2p-q_1}} \big ) \|\widetilde \nabla \bar{v} \|_{L^{2p}(\mathbb{R}^2_-)} \nonumber \\
& \leq C (\delta^{\frac{2p-q_1}{pq_1}-\epsilon} + \delta^\frac{2p-q_1}{2pq_1}\|\eta''\|_{L^\frac{2pq_1}{2p-q_1}(\mathbb{R})}) \|\widetilde \nabla \bar{v} \|_{L^{2p}(\mathbb{R}^2_-)},\quad 1\leq q_1\leq p, \label{proof.prop.Omega_2.5}\\
\| \mathcal{R}_3[\bar{v}] \|_{L^{q_1} (\mathbb{R}^2_-)} & \leq C\|\widetilde \nabla (j_\delta \eta)\|_{L^\infty}  \| \partial_{\bar{z}} \bar{v} \|_{L^{q_1} ([-2\delta,2\delta]\times [-2\delta,0])}\nonumber\\
& \leq C\delta^{1-\epsilon} \| \partial_{\bar{z}} \bar{v} \|_{L^{q_1} ([-2\delta,2\delta]\times [-2\delta,0])} ,\quad 1\leq q_1<\infty,\label{proof.prop.Omega_2.6}\\
\|\widetilde \nabla \mathcal{R}_3[\bar{v}]\|_{L^p(\mathbb{R}^2_-)} & \leq C\|\widetilde \nabla (j_\delta \eta)\|_{L^\infty}  \| \widetilde \nabla^2 \bar{v} \|_{L^p(\mathbb{R}^2_-)} \nonumber\\
& \quad  +  C \big ( \| \widetilde \nabla (j_\delta'\eta) \|_{L^{\frac{2pq_1}{2p-q_1}}}+ \| \widetilde \nabla (j_\delta \eta')\|_{L^\frac{2pq_1}{2p-q_1}}  \big )\|\partial_{\bar{z}} \bar{v}\|_{L^{2p} ([-2\delta,2\delta]\times [-2\delta,0])}\nonumber \\
& \leq C\delta^{1-\epsilon} \|\widetilde \nabla^2 \bar{v}\|_{L^p(\mathbb{R}^2_-)} + C(\delta^{\frac{1}{p}-\epsilon} + \delta^\frac{1}{2p}\|\eta''\|_{L^{2p}(\mathbb{R})})  \| \widetilde \nabla \bar{v} \|_{L^{2p}(\mathbb{R}^2_-)},\label{proof.prop.Omega_2.7}
\end{align}
and 
\begin{align}
\| \mathcal{R}_4 [\bar{v}_r]\|_{\dot{W}^{1-1/q_1,q_1}(\mathbb{R})} &\leq C \| \widetilde\nabla (j_\delta \eta')\|_{L^{q_1}} \| \bar{v}_r\|_{L^\infty ([-2\delta,2\delta]\times [-2\delta,0])}  + C\| j_\delta \eta'\|_{L^\infty} \| \widetilde \nabla \bar{v}\|_{L^{q_1} ([-2\delta,2\delta]\times [-2\delta,0])} \nonumber \\
&\leq C (\delta^{\frac{2}{q_1}-\epsilon} +\delta^\frac{1}{q_1} \| \eta''\|_{L^{q_1}(\mathbb{R})}) \|\bar{v}\|_{W^{1,q}(\mathbb{R}^2_-)} + C\delta^{1-\epsilon}  \| \widetilde \nabla \bar{v}\|_{L^{2p} (\mathbb{R}^2_-)},\nonumber \\
& \qquad \quad 1<q_1\leq 2p,~2< q<\infty,\label{proof.prop.Omega_2.8}
\end{align}
\begin{align}
& \| \partial_r \mathcal{R}_4[\bar{v}_r]\|_{\dot{W}^{1-1/q_1,q_1} (\mathbb{R})} \nonumber \\
& \leq \| \eta'' \bar{v}_r\|_{\dot{W}^{1-1/q_1,q_1} (\mathbb{R})} + \|\eta' \partial_r \bar{v}_r\|_{\dot{W}^{1-1/q_1,q_1}(\mathbb{R})} \nonumber \\
& \leq C \|\eta''\|_{\dot{W}^{1-1/q_1,q_1}(\mathbb{R})} \| \bar{v}_r\|_{L^\infty ([-3\delta,3\delta]\times [-3\delta,0])} + C(\delta^{\frac{2p-q_1}{pq_1}-\epsilon} + \delta^\frac{2p-q_1}{2pq_1} \|\eta''\|_{L^\frac{2pq_1}{2p-q_1}}) \| \widetilde \nabla \bar{v}\|_{L^{2p}(\mathbb{R}^2_-)} \nonumber \\
& \quad +C\| j_\delta \eta'\|_{L^\infty} \| \widetilde \nabla^2 \bar{v}\|_{L^{q_1}([-2\delta,2\delta]\times [-2\delta,0])} \nonumber \\
& \leq  C \|\eta''\|_{\dot{W}^{1-1/q_1,q_1}(\mathbb{R})}   \|\bar{v}\|_{W^{1,q}(\mathbb{R}^2_-)}  + C (\delta^{\frac{2p-q_1}{pq_1}-\epsilon} +\delta^\frac{2p-q_1}{2pq_1} \|\eta''\|_{L^\frac{2pq_1}{2p-q_1}(\mathbb{R})}) \| \widetilde \nabla \bar{v} \|_{L^{2p}(\mathbb{R}^2_-)} \nonumber \\
& \quad +  C\delta^{1-\epsilon}  \|\widetilde \nabla^2 \bar{v} \|_{L^p(\mathbb{R}^2_-)},  \quad 1<q_1\leq p,~2<q<\infty,\label{proof.prop.Omega_2.9}
\end{align}
\begin{align}
\|\mathcal{R}_5[\bar{v}]\|_{\dot{W}^{1-1/q_1,q_1} (\mathbb{R})} & \leq C \| \widetilde \nabla (j_\delta \eta')\|_{L^\frac{2pq_1}{2p-q_1}} \| \widetilde \nabla \bar{v} \|_{L^{2p} (\mathbb{R}^2_-)} + C \|j_\delta \eta'\|_{L^\infty}  \| \widetilde \nabla^2 \bar{v} \|_{L^{q_1} ([-2\delta,2\delta]\times[-2\delta,0])}\nonumber \\
& \leq  C (\delta^{\frac{2p-q_1}{pq_1}-\epsilon} +\delta^\frac{2p-q_1}{2pq_1}\|\eta''\|_{L^\frac{2pq_1}{2p-q_1}(\mathbb{R})}) \| \widetilde \nabla \bar{v}\|_{L^{2p}(\mathbb{R}^2_-)} + C\delta^{1-\epsilon} \|\widetilde \nabla^2 \bar{v}\|_{L^p(\mathbb{R}^2_-)},\quad 1<q_1\leq p.\label{proof.prop.Omega_2.10}
\end{align}
We note that the constants $C$ in \eqref{proof.prop.Omega_2.4}-\eqref{proof.prop.Omega_2.10} depend only on $p$, $q$, $q_1$, $\|\zeta\|_{W^{1,\infty}(\mathbb{R})}+ \| \zeta''\|_{W^{\frac12,2}((1+d_2/4,R_2+2))}$, and $\epsilon$. We set for simplicity of notation
\begin{align}
\begin{split}
F&=(F_r,F_z)^\top = F[\bar{F}, \bar{v},\bar{q}] :=\bar{F} + \mathcal{R}_1[\bar{v},\bar{q}] + \mathcal{R}_2[\bar{v}],\\
G&=G[\bar{G}, \bar{v}] :=\bar{G} + \mathcal{R}_3[\bar{v}],
\end{split}
\end{align}
and we extend $F_r$ and $G$ by even and $F_z$ by odd from the lower half space to the whole space $\mathbb{R}^2$. Then the extended functions $F$ and $G$ are supported in $[-2\delta,2\delta]\times [-2\delta,2\delta]$ and $F\in L^p(\mathbb{R}^2)$, $\widetilde \nabla G\in L^p(\mathbb{R}^2)$.
With this in mind let us consider the Stokes system in $\mathbb{R}^2$:
\begin{equation}\label{eq.U.whole}
  \left\{ 
  \begin{aligned}  
   & ~  - U + \widetilde \nabla \cdot D(U)-\widetilde{\nabla} Q= F \quad \textrm{in}\quad\mathbb{R}^2,\\
   & ~    \widetilde{\nabla}\cdot U=G \quad \textrm{in}\quad\mathbb{R}^2.
              \end{aligned} 
  \right.
\end{equation}
Since $\widetilde \nabla \cdot D(U) = \widetilde \Delta U + \widetilde \nabla \widetilde \nabla \cdot U$, as in \cite{farwig1994generalized}, the solution $(U,Q)$ is constructed in the form 
\begin{align}\label{proof.prop.Omega_2.11}
\begin{split}
U & =   - (I-\widetilde \Delta)^{-1} \mathbb{P} F- \widetilde \nabla (-\widetilde \Delta)^{-1} G=: U^{(1)} + U^{(2)},\\
\widetilde \nabla Q & =- \{ (I-\mathbb{P}) F  + 2 \widetilde \nabla G\} + \widetilde \nabla (-\widetilde \Delta)^{-1} G=: \widetilde \nabla Q^{(1)} + \widetilde \nabla Q^{(2)}.
\end{split}
\end{align}
Here $\mathbb{P}$ denotes the Helmholtz projection in $\mathbb{R}^2$, which is bounded from $L^s(\mathbb{R})^2$ to $L^s_\sigma (\mathbb{R}^2)$ for any $1<s<\infty$ and satisfies $ (I-\widetilde \Delta)^{-1} \mathbb{P}= \mathbb{P}(I-\widetilde \Delta)^{-1}$. 
Let $2<q<\infty$. We have from \eqref{proof.prop.Omega_2.4} and \eqref{proof.prop.Omega_2.5}, 
\begin{align}
\| U^{(1)}\|_{L^2(\mathbb{R}^2) \cap L^{q}(\mathbb{R}^2)} & \leq C \| F\|_{L^1(\mathbb{R}^2)}\nonumber \\
\begin{split}
& \leq C\| \bar{F}\|_{L^1(\mathbb{R}^2_-)} +C\delta (\|\widetilde \nabla^2 \bar{v}\|_{L^p(\mathbb{R}^2_-)} + \|\widetilde \nabla \bar{q}\|_{L^p([-2\delta,2\delta]\times [-2\delta,0])}) \\
& \quad + C (\delta^{\frac{2p-1}{p}-\epsilon} + \delta^\frac{2p-1}{2p}\|\eta''\|_{L^\frac{2p}{2p-1}(\mathbb{R})}) \|\widetilde \nabla \bar{v} \|_{L^{2p}(\mathbb{R}^2_-)}, \label{proof.prop.Omega_2.12}
\end{split}\\
\| \widetilde \nabla U^{(1)}\|_{L^2(\mathbb{R}^2) \cap L^q(\mathbb{R}^2)} & \leq C\| F\|_{L^2(\mathbb{R}^2)} \nonumber \\
\begin{split}
&\leq C\|\bar{F}\|_{L^2(\mathbb{R}^2_-)} + C\delta^{1-\epsilon} ( \| \widetilde \nabla^2 \bar{v} \|_{L^p(\mathbb{R}^2_-)} + \| \widetilde \nabla \bar{q} \|_{L^{p} ([-2\delta,2\delta]\times [-2\delta,0])}) \\
& \quad + C (\delta^{\frac{p-1}{p}-\epsilon} + \delta^\frac{p-1}{2p}\|\eta''\|_{L^\frac{2p}{p-1}(\mathbb{R})}) \|\widetilde \nabla \bar{v} \|_{L^{2p}(\mathbb{R}^2_-)}, \label{proof.prop.Omega_2.13}
\end{split}\\
\| \widetilde{\nabla}^2U^{(1)}\|_{L^p(\mathbb{R}^2)} & \leq C\| F\|_{L^p(\mathbb{R}^2)} \nonumber \\
\begin{split}
& \leq C \| \bar{F}\|_{L^p(\mathbb{R}^2_-)} + C\delta^{1-\epsilon} (  \| \widetilde \nabla^2 \bar{v} \|_{L^p(\mathbb{R}^2_-)} + \| \widetilde \nabla \bar{q} \|_{L^{p} ([-2\delta,2\delta]\times [-2\delta,0])}) \\
& \quad + C (\delta^{\frac{1}{p}-\epsilon} + \delta^\frac{1}{2p}\|\eta''\|_{L^{2p}(\mathbb{R})}) \|\widetilde \nabla \bar{v} \|_{L^{2p}(\mathbb{R}^2_-)},\label{proof.prop.Omega_2.14}
\end{split}
\end{align}
and from \eqref{proof.prop.Omega_2.6} with the Hardy-Littlewood-Sobolev inequality and the Calder{\'o}n-Zygmund inequality, since $2<q<\infty$,
\begin{align}
\| U^{(2)}\|_{L^q(\mathbb{R}^2)} & \leq C \| G\|_{L^{\frac{2q}{q+2}}(\mathbb{R}^2)} \nonumber \\
& \leq C \| \bar{G}\|_{L^\frac{2q}{q+2} (\mathbb{R}^2_-)} + C\delta \| \widetilde \nabla \bar{v} \|_{L^q(\mathbb{R}^2_-)}, \label{proof.prop.Omega_2.15}\\
\| \widetilde \nabla U^{(2)} \|_{L^2(\mathbb{R}^2)\cap L^q (\mathbb{R}^2)} & \leq C\|G\|_{L^2(\mathbb{R}^2)\cap L^q(\mathbb{R}^2)}\nonumber \\
& \leq C\|\bar{G}\|_{L^2(\mathbb{R}^2_-)\cap L^q(\mathbb{R}^2_-)} + C\delta^{1-\epsilon} \|\widetilde \nabla \bar{v}\|_{L^q(\mathbb{R}^2_-)},\label{proof.prop.Omega_2.16}\\
\| \widetilde \nabla^2 U^{(2)} \|_{L^p(\mathbb{R}^2)} & \leq C \|\widetilde{\nabla} G\|_{L^p(\mathbb{R}^2)}  \nonumber \\
& \leq C \|\widetilde{\nabla}\bar{G}\|_{L^p(\mathbb{R}^2_-)} + C\delta^{1-\epsilon}  \|\widetilde \nabla^2 \bar{v}\|_{L^p(\mathbb{R}^2_-)} + C(\delta^{\frac{1}{p}-\epsilon} + \delta^\frac{1}{2p}\|\eta''\|_{L^{2p}(\mathbb{R})})  \| \widetilde \nabla \bar{v} \|_{L^{2p}(\mathbb{R}^2_-)}.\label{proof.prop.Omega_2.17}
\end{align}
As for the pressure term, we have  
\begin{align}
& \| \widetilde{\nabla}Q^{(1)}\|_{L^p(\mathbb{R}^2)} \nonumber \\
& \leq C\| F\|_{L^p(\mathbb{R}^2)} + C\| \widetilde \nabla G \|_{L^p(\mathbb{R}^2)} \nonumber \\
\begin{split}
& \leq C \| \bar{F}\|_{L^p(\mathbb{R}^2_-)} + C\| \widetilde{\nabla} \bar{G}\|_{L^p(\mathbb{R}^2_-)} +C\delta^{1-\epsilon} (\|\widetilde \nabla^2 \bar{v}\|_{L^p(\mathbb{R}^2_-)} + \| \widetilde \nabla \bar{q}\|_{L^p([-2\delta,2\delta]\times [-2\delta,0])} ) \\
& \quad + C (\delta^{\frac{1}{p}-\epsilon} + \delta^\frac{1}{2p}\|\eta''\|_{L^{2p}(\mathbb{R})}) \|\widetilde \nabla \bar{v} \|_{L^{2p}(\mathbb{R}^2_-)},\label{proof.prop.Omega_2.18}
\end{split}
\end{align}
and 
\begin{align}
\| \widetilde \nabla Q^{(2)}\|_{L^p(\mathbb{R}^2)} & \leq C \| G\|_{L^p(\mathbb{R}^2)}  \leq C\| \bar{G}\|_{L^p(\mathbb{R}^2_-)} + C \delta \| \widetilde \nabla \bar{v} \|_{L^{2p}(\mathbb{R}^2_-)}. \label{proof.prop.Omega_2.19}
\end{align}
Moreover, $U=(U_r,U_z)^\top$ and $Q$ has the symmetry such that $U_r$ and $Q$ are even, $U_z$ is odd. Next, after removing the forcing term and divergence term through the solution in the whole space possessing the symmetry, we are left with the following nonhomogeneous boundary value problem in the half-space: by setting 
\begin{align*}
J=J[\bar{v}_r]:=\mathcal{R}_4[\bar{v}_r],\quad H=H[\bar{H},\bar{v}]:= \bar{H}+\mathcal{R}_5[\bar{v}],
\end{align*} 
\begin{equation} \label{eq.V.half}
      \left\{ 
  \begin{aligned}  
&~      -V+  \widetilde \Delta V - \widetilde \nabla \Pi =0\quad \textrm{in}\quad \mathbb{R}^2_-,\\
&~        \widetilde{\nabla}\cdot V=0 \quad \textrm{in}\quad\mathbb{R}_{-}^2, \\
&~        V_z=J\quad \textrm{on}\quad\partial\mathbb{R}_{-}^2,\\
&~  \partial_z V_r+\partial_r V_z=H\quad \textrm{on}\quad\partial\mathbb{R}_{-}^2.
            \end{aligned} 
  \right.
\end{equation}
We observe that $H$ and $J$ are compactly supported in $[-2\delta,2\delta]$ and satisfies 
\begin{align}\label{proof.prop.Omega_2.19'}
\begin{split}
\| J\|_{L^{q_1}(\mathbb{R})} & \leq C \|\eta'\|_{L^{q_1}} \| \bar{v}|_{z=0}\|_{L^\infty([-2\delta,2\delta])} \\
& \leq C\delta^{1+\frac{1}{q_1}-\epsilon} \|\bar{v}\|_{W^{1,q}(\mathbb{R}^2_-)},\quad 1\leq q_1 \leq \infty,~2<q<\infty,\\
\| \partial_r J\|_{L^{q_1}(\mathbb{R})} & \leq C \|\eta'\|_{L^\infty} \| \partial_r \bar{v}|_{z=0} \|_{L^{q_1}([-2\delta,2\delta])} + C\| \eta''\|_{L^{q_1}} \| \bar{v}|_{z=0}\|_{L^\infty([-2\delta,2\delta])}\\
& \leq C \delta^{1-\epsilon} \| \widetilde\nabla^2 \bar{v}\|_{L^p(\mathbb{R}^2_-)} + C\| \eta''\|_{L^{q_1}(\mathbb{R})} \|\bar{v}\|_{W^{1,q}(\mathbb{R}^2_-)},\quad 1\leq q_1< \infty,~2<q<\infty,\\
\|J\|_{\dot{W}^{1-1/{q_1},q_1}(\mathbb{R})} & \leq C (\delta^{\frac{2}{q_1}-\epsilon} +\delta^\frac{1}{q_1} \| \eta''\|_{L^{q_1}(\mathbb{R})}) \|\bar{v}\|_{W^{1,q}(\mathbb{R}^2_-)}+ C\delta^{1-\epsilon}  \| \widetilde \nabla \bar{v}\|_{L^{2p} (\mathbb{R}^2_-)},\\
& \qquad \quad 1<q_1\leq 2p,~2< q<\infty \\
\| \partial_r J \|_{\dot{W}^{1-1/{q_1},q_1}(\mathbb{R})} & \leq C \|\eta''\|_{\dot{W}^{1-1/q_1,q_1}(\mathbb{R})}   \|\bar{v}\|_{W^{1,q}(\mathbb{R}^2_-)}  + C (\delta^{\frac{2p-q_1}{pq_1}-\epsilon} +\delta^\frac{2p-q_1}{2pq_1} \|\eta''\|_{L^\frac{2pq_1}{2p-q_1}(\mathbb{R})}) \| \widetilde \nabla \bar{v} \|_{L^{2p}(\mathbb{R}^2_-)}  \\
& \quad +  C\delta^{1-\epsilon}  \|\widetilde \nabla^2 \bar{v} \|_{L^p(\mathbb{R}^2_-)},\quad  1<q_1\leq p,~2<q<\infty,
\end{split}
\end{align}
and 
\begin{align}\label{proof.prop.Omega_2.19''}
\begin{split}
\| H\|_{L^{q_1}(\mathbb{R})} & \leq \|\bar{H}\|_{L^{q_1}(\mathbb{R})} + C \|\eta'\|_{L^\infty} \| \widetilde \nabla \bar{v}|_{z=0}\|_{L^{q_1}([-2\delta,2\delta])} \\
& \leq \|\bar{H}\|_{L^{q_1}(\mathbb{R})} + C \delta^{1-\epsilon} \|\widetilde \nabla^2 \bar{v}\|_{L^p(\mathbb{R}^2_-)} + C\delta^{1-\epsilon} \| \bar{v}\|_{W^{1,q}(\mathbb{R}^2_-)},\quad 1\leq q_1<\infty,~2<q<\infty,\\  
\|H\|_{\dot{W}^{1-1/q_1,q_1}(\mathbb{R})} & \leq  C\|\bar{H}\|_{\dot{W}^{1-1/q_1,q_1}(\mathbb{R})} + C\delta^{1-\epsilon} \| \widetilde \nabla^2\bar{v}\|_{L^p(\mathbb{R}^2_-)}  \\
& \quad + C(\delta^{\frac{2p-q_1}{pq_1}-\epsilon} +\delta^\frac{2p-q_1}{2pq_1}\|\eta''\|_{L^\frac{2pq_1}{2p-q_1}(\mathbb{R})}) \|\widetilde \nabla \bar{v}\|_{L^{2p}(\mathbb{R}^2_-)},\quad  1<q_1\leq p.
\end{split}
\end{align}
Here the constants $C$ in \eqref{proof.prop.Omega_2.19'} and \eqref{proof.prop.Omega_2.19''} depends only on $\|\eta\|_{W^{1,\infty}(\mathbb{R})}$, $q_1$, $q$, and $p$.
To simplify the notation we write $(r,z)$ for $(\bar{r},\bar{z})$. Since $\widetilde{\nabla}\cdot V=0$ in $\mathbb{R}_{-}^2$, we have $\widetilde{\Delta} \Pi=0$ in $\mathbb{R}_{-}^2$, which implies that 
\begin{equation}
(-I+\widetilde \Delta) \widetilde \Delta V=0\quad \textrm{in} \quad \mathbb{R}_{-}^2.\label{notag}
\end{equation}
Differentiating the fourth line of \eqref{eq.V.half} with respect to $r$ and using the divergence free condition, we obtain
\[
    (\partial_r^2-\partial_z^2)V_z=\partial_r H \quad \textrm{on} \quad \partial\mathbb{R}_{-}^2.
\]
We denote the Fourier transform with respect to $r$ by
\[ \widehat{f}(\xi)=\mathcal{F}(f)(\xi)=\frac{1}{(2\pi)^\frac12}\int_{-\infty}^{\infty}f(r)e^{-i\xi r}dr.
 \]
Then we have
\begin{equation}
   \left\{ 
  \begin{aligned}  
&~        (-1-\xi^2+\partial_z^2) (-\xi^2+\partial_z^2) \widehat{V_z}(\xi,z)=0,\quad (\xi,z)\in\mathbb{R}\times\mathbb{R}_{-},\\
&~        \widehat{V_z}(\xi,0)=\widehat{J},\quad \xi\in\mathbb{R},\\
&~         (\xi^2+\partial_z^2)\widehat{V_z}(\xi,0)=-i\xi \widehat{H}, \quad \xi\in\mathbb{R}. \notag
              \end{aligned} 
  \right.
\end{equation}
After the straightforward computation, we obtain
\begin{align}\label{proof.prop.Omega_2.20}
    \widehat{V_z}(\xi,z)=- \big ( e^{\sqrt{1+\xi^2}z} -e^{|\xi| z}\big ) \big ( i\xi \widehat{H} +2 \xi^2\widehat{J}\big ) + e^{z|\xi|}\widehat{J} =: \widehat{V_{z,1}} + \widehat{V_{z,2}}.
\end{align}
To estimate $V_{z,1}$ we first observe that
\begin{align*}
\sup_{\xi\in\mathbb{R}, z\in\mathbb{R}_{-}} | (1+|z|) i\xi \big (e^{\sqrt{1+\xi^2}z} -e^{|\xi| z} \big ) | + \sup_{\xi\in\mathbb{R},z\in\mathbb{R}_{-}}|\xi\partial_{\xi}\big ((1+|z|) i\xi (e^{\sqrt{1+\xi^2}z} -e^{|\xi| z}) \big )|\leq C,
\end{align*}
and
\begin{align*}
\sup_{\xi\in\mathbb{R}, z\in\mathbb{R}_{-}} | (1+|z|) \xi^2 \big ( e^{\sqrt{1+\xi^2}z} -e^{|\xi| z} \big )| + \sup_{\xi\in\mathbb{R},z\in\mathbb{R}_{-}}|\xi\partial_{\xi} \big ( (1+|z|) \xi^2 ( e^{\sqrt{1+\xi^2}z} -e^{|\xi| z})\big )|\leq C.
\end{align*}
Thus, by the Mikhlin-H{\"o}rmander multiplier theorem, we have from \eqref{proof.prop.Omega_2.19'} and \eqref{proof.prop.Omega_2.19''},
\begin{align}\label{proof.prop.Omega_2.21}
& \sup_{z\in \mathbb{R}_-} \| (1+|z|) V_{z,1}(\cdot,z)\|_{L^{q_1} (\mathbb{R})} + 
\sup_{z\in \mathbb{R}_-} \| (1+|z|) \widetilde \nabla V_{z,1}(\cdot,z)\|_{L^{q_1} (\mathbb{R})} \nonumber \\
& \leq C\| H\|_{L^{q_1} (\mathbb{R})} + C\| J\|_{W^{1,q_1}(\mathbb{R})} \nonumber \\
& \leq C \| \bar{H} \|_{L^{q_1}(\mathbb{R})}  + C\delta^{1-\epsilon} \|\widetilde \nabla^2 \bar{v}\|_{L^p(\mathbb{R}^2_-)} + C(\delta^{1-\epsilon} + \|\eta''\|_{L^{q_1}(\mathbb{R})}) \|\bar{v} \|_{W^{1,q}(\mathbb{R}^2_-)},\quad  1<q_1<\infty, ~2<q<\infty.
\end{align}
In particular, we have for $2<q<\infty$,
\begin{align}\label{proof.prop.Omega_2.22}
\begin{split}
\| V_{z,1}\|_{W^{1,2}(\mathbb{R}^2_-)\cap W^{1,q}(\mathbb{R}^2_-)}&  \leq C \| \bar{H} \|_{L^{2}(\mathbb{R})\cap L^q(\mathbb{R})} + C\delta^{1-\epsilon} \|\widetilde \nabla^2 \bar{v}\|_{L^p(\mathbb{R}^2_-)} + C(\delta^{1-\epsilon} + \|\eta''\|_{L^{q}(\mathbb{R})})\|\bar{v} \|_{W^{1,q}(\mathbb{R}^2_-)},\\
\| \widetilde \nabla V_{z,1}\|_{L^{2p} (\mathbb{R}^2_-)} &\leq C \| \bar{H} \|_{L^{2p}(\mathbb{R})} + C\delta^{1-\epsilon} \|\widetilde \nabla^2 \bar{v}\|_{L^p(\mathbb{R}^2_-)} + C(\delta^{1-\epsilon} + \|\eta''\|_{L^{2p}(\mathbb{R})})\|\bar{v} \|_{W^{1,q}(\mathbb{R}^2_-)}.
\end{split}
\end{align}
As for the estimate of the second derivatives, we observe that 
\begin{align*}
\widetilde \Delta \mathcal{F}^{-1}[\big ( e^{\sqrt{1+\xi^2}z} -e^{|\xi| z}\big ) \big ( i\xi \widehat{H} +2 \xi^2\widehat{J}\big )] & = \mathcal{F}^{-1} [e^{\sqrt{1+\xi^2}z}  \big ( i\xi \widehat{H} +2\xi^2\widehat{J}\big )]\quad \textrm{in}\quad \mathbb{R}^2_-,\\
\mathcal{F}^{-1}[\big ( e^{\sqrt{1+\xi^2}z} -e^{|\xi| z}\big ) \big ( i\xi \widehat{H} +2 \xi^2\widehat{J}\big )]|_{z=0} &=0,
\end{align*}
and hence, we have from the elliptic estimate for the Poisson equation in the half space,
\begin{align}
\| \widetilde \nabla^2 V_{z,1} \|_{L^p(\mathbb{R}^2_-)} & \leq C \|  \mathcal{F}^{-1} [e^{\sqrt{1+\xi^2}z}  \big ( i\xi \widehat{H} +2\xi^2\widehat{J}\big )]\ \|_{L^p (\mathbb{R}^2_-)} \nonumber \\
& \leq C (\| H\|_{\dot{W}^{1-1/p,p}(\mathbb{R})} + \| \partial_r J \|_{\dot{W}^{1-1/p,p}(\mathbb{R})}) \nonumber \\
& \leq C \|\bar{H}\|_{\dot{W}^{1-1/p,p} (\mathbb{R})} +C \|\eta''\|_{\dot{W}^{1-1/p,p}(\mathbb{R})}   \|\bar{v}\|_{W^{1,q}(\mathbb{R}^2_-)}  \nonumber \\
& \quad + C (\delta^{\frac{1}{p}-\epsilon} +\delta^\frac{1}{2p} \|\eta''\|_{L^{2p}(\mathbb{R})}) \| \widetilde \nabla \bar{v} \|_{L^{2p}(\mathbb{R}^2_-)}  +  C\delta^{1-\epsilon}  \|\widetilde \nabla^2 \bar{v} \|_{L^p(\mathbb{R}^2_-)}. \label{proof.prop.Omega_2.23}
\end{align}
Next we see that $\mathcal{F}^{-1}(e^{z|\xi|}\widehat{J})$ is the harmonic extension of $J$ to $\mathbb{R}_{-}^2$, given by
\[\mathcal{F}^{-1}(e^{z|\xi|}\widehat{J})(r,z)=-\frac{1}{\pi}\int_{\mathbb{R}}\frac{z}{(r-s)^2+z^2}J(s)\, ds.\]
Thus we have from \eqref{proof.prop.Omega_2.19'},
\begin{align}
\|V_{z,2} \|_{L^{q}(\mathbb{R}^2_-)} & \leq C  \|  J \|_{L^\frac{q}{2} (\mathbb{R})} \leq C\delta^{1+\frac2q-\epsilon} \| \bar{v}\|_{W^{1,q}(\mathbb{R}^2_-)},\quad 2<q<\infty,\label{proof.prop.Omega_2.24}\\
\| \widetilde \nabla V_{z,2} \|_{L^2(\mathbb{R}^2_-) \cap L^{q_1}(\mathbb{R}^2_-)} & \leq C\| J\|_{\dot{W}^{\frac12,2}(\mathbb{R})\cap \dot{W}^{1-1/q_1,q_1}(\mathbb{R})} \nonumber \\
& \leq C (\delta^{\frac{2}{q_1}-\epsilon} +\delta^\frac{1}{q_1} \| \eta''\|_{L^{q_1}(\mathbb{R})}) \| \bar{v}\|_{W^{1,q}(\mathbb{R}^2_-)} + C \delta^{1-\epsilon} \| \widetilde \nabla \bar{v}\|_{L^{q_1}(\mathbb{R}^2_-)},\quad 2<q, q_1<\infty,\label{proof.prop.Omega_2.25} \\
\sup_{z<0} \| \widetilde \nabla V_{z,2} (\cdot,z) \|_{L^2(\mathbb{R}^2_-)} & \leq C\| \partial_r J\|_{L^2(\mathbb{R})} \nonumber \\
& \leq C\delta^{1-\epsilon} \|\widetilde \nabla^2 \bar{v} \|_{L^p(\mathbb{R}^2_-)} + C  \| \eta''\|_{L^{2}(\mathbb{R})} \| \bar{v}\|_{W^{1,q}(\mathbb{R}^2_-)}, \quad 2<q, q_1<\infty,\label{proof.prop.Omega_2.25'} \\
\| \widetilde \nabla^2 V_{z,2} \|_{L^{q_1} (\mathbb{R}^2_-)} & \leq C\| \partial_r J \|_{\dot{W}^{1-1/q_1,q_1}(\mathbb{R})} \nonumber \\
& \leq C \|\eta''\|_{\dot{W}^{1-1/q_1,q_1}(\mathbb{R})}   \|\bar{v}\|_{W^{1,q}(\mathbb{R}^2_-)}  + C (\delta^{\frac{2p-q_1}{pq_1}-\epsilon} +\delta^\frac{2p-q_1}{2pq_1} \|\eta''\|_{L^\frac{2pq_1}{2p-q_1}(\mathbb{R})}) \| \widetilde \nabla \bar{v} \|_{L^{2p}(\mathbb{R}^2_-)} \nonumber \\
& \quad +  C\delta^{1-\epsilon}  \|\widetilde \nabla^2 \bar{v} \|_{L^p(\mathbb{R}^2_-)}, \quad 1<q_1\leq p,~2<q<\infty.\label{proof.prop.Omega_2.26}
\end{align}
Next we consider the estimates of the pressure $\Pi$ and the tangential component $V_r$.
Recalling $\partial_z\Pi=(-I+\widetilde{\Delta})V_z$ in $\mathbb{R}_{-}^2$, we obtain that
\begin{align}\label{proof.prop.Omega_2.27}
\partial_z\widehat{\Pi}=-e^{|\xi|z}  \big ( i\xi \widehat{H} + 2\xi^2\widehat{J}\big ) -e^{|\xi|z}\widehat{J} =: \partial_z\widehat{\Pi}_1+\partial_z\widehat{\Pi}_2,
\end{align}
and thus we may take 
\begin{align}\label{proof.prop.Omega_2.28}
i\xi \widehat{\Pi}=-\frac{i\xi}{|\xi|} e^{|\xi|z}  \big ( i\xi \widehat{H} + 2\xi^2 \widehat{J}\big ) -\frac{i\xi}{|\xi|} e^{|\xi|z} \widehat{J}=: i\xi \widehat{\Pi}_1 +i\xi \widehat{\Pi}_2.
\end{align}
Therefore, we obtain that $\Pi\in W_{loc}^{1,p}(\overline{\mathbb{R}_{-}^2})$, and $\Pi=\Pi_1+\Pi_2$, where 
\begin{align}
\|\widetilde{\nabla}\Pi_1\|_{L^{q_1} (\mathbb{R}_{-}^2)} &\leq C\big ( \|H\|_{\dot{W}^{1-1/q_1,q_1}(\mathbb{R})} + \|\partial_r J\|_{\dot{W}^{1-1/q_1,q_1}(\mathbb{R})}\big ) \nonumber \\
\begin{split}
& \leq C \|\bar{H}\|_{\dot{W}^{1-1/q_1,q_1}(\mathbb{R})} + C \|\eta''\|_{\dot{W}^{1-1/q_1,q_1}(\mathbb{R})}   \|\bar{v}\|_{W^{1,q}(\mathbb{R}^2_-)}   \\
& \quad + C (\delta^{\frac{2p-q_1}{pq_1}-\epsilon} +\delta^\frac{2p-q_1}{2pq_1} \|\eta''\|_{L^\frac{2pq_1}{2p-q_1}(\mathbb{R})}) \| \widetilde \nabla \bar{v} \|_{L^{2p}(\mathbb{R}^2_-)}  +  C\delta^{1-\epsilon}  \|\widetilde \nabla^2 \bar{v} \|_{L^p(\mathbb{R}^2_-)}, \\
& \qquad \quad 1<q_1\leq p,~2<q<\infty,\label{proof.prop.Omega_2.29}
\end{split}\\
\|\widetilde{\nabla}\Pi_2\|_{L^{q}(\mathbb{R}_{-}^2)} &\leq C\|J\|_{L^\frac{q}{2}(\mathbb{R})} \nonumber \\
& \leq C\delta^{1+\frac{2}{q}-\epsilon}  \| \bar{v}\|_{W^{1,q}(\mathbb{R}^2_-)},\quad 2<q<\infty,\label{proof.prop.Omega_2.30}\\
\| \widetilde \nabla^2 \Pi_2\|_{L^2(\mathbb{R}^2_-)\cap L^p (\mathbb{R}^2_-)} & \leq C \| J\|_{\dot{W}^{\frac12,2}(\mathbb{R})\cap \dot{W}^{1-1/p.p} (\mathbb{R})}\nonumber \\
& \leq C(\delta^{\frac{2}{p}-\epsilon} +\delta^\frac{1}{p} \| \eta''\|_{L^{p}(\mathbb{R})})\|\bar{v}\|_{W^{1,q}(\mathbb{R}^2_-)} + C\delta^{1-\epsilon}  \| \widetilde \nabla \bar{v}\|_{L^{2p} (\mathbb{R}^2_-)},\quad 2< q<\infty.\label{proof.prop.Omega_2.31}
\end{align}
Since $(-I+\widetilde{\Delta})V_r=\partial_r\Pi$ in $\mathbb{R}_{-}^2$ and $\partial_zV_r=H-\partial_rV_z$ on $\partial\mathbb{R}_{-}^2$, we obtain from the decomposition $\partial_r\Pi=\partial_r\Pi_1 + \partial_r \Pi_2$ that the unique solution $V_r\in L^{2p}(\mathbb{R}^2_-)\cap \dot{W}^{1,p} (\mathbb{R}^2_-)\cap \dot{W}^{2,p}(\mathbb{R}_{-}^2)$ to this Neumann problem is decmposed as $V_r=V_{r,1}+ V_{r,2}+V_{r,3}$, where 
\begin{align*}
(-I+\widetilde \Delta) V_{r,1} & = \partial_r \Pi_1\quad \textrm{in}~\mathbb{R}^2_-, \quad \partial_z V_{r,1}|_{z=0}=0,\\
(-I+\widetilde \Delta) V_{r,2} & = \partial_r \Pi_2\quad \textrm{in}~\mathbb{R}^2_-, \quad \partial_z V_{r,2}|_{z=0}=0,\\
(-I+\widetilde \Delta) V_{r,3} & =0\quad \textrm{in}~\mathbb{R}^2_-, \quad \partial_z V_{r,3}|_{z=0}=H-\partial_r V_z,
\end{align*}
and we have for $2<q_2\leq 2p$ and $2<q<\infty$, by using \eqref{proof.prop.Omega_2.29},
\begin{align}
& \| V_{r,1}\|_{W^{1,2}(\mathbb{R}^2_-)\cap W^{1,q_2}(\mathbb{R}^2_-)} \nonumber\\
& \leq C\| \partial_r \Pi_1\|_{L^\frac{2q_2}{q_2+2}(\mathbb{R}^2_-)} \nonumber \\
&\leq C \|\bar{H}\|_{\dot{W}^{1-\frac{q_2+2}{2q_2},\frac{2q_2}{q_2+2}}(\mathbb{R})} + C \delta^{1-\epsilon} \| \widetilde \nabla^2 \bar{v} \|_{L^p(\mathbb{R}^2_-)} + C \|\eta''\|_{\dot{W}^{1-\frac{q_2+2}{2q_2},\frac{2q_2}{q_2+2}}(\mathbb{R})}  \| \bar{v} \|_{W^{1,q}(\mathbb{R}^2_-)} \nonumber \\
& \quad + C (\delta^{\frac{pq_2+2p-q_2}{pq_2}-\epsilon} +  \delta^{\frac{pq_2+2p-q_2}{2pq_2}} \|\eta''\|_{L^\frac{2pq_2}{pq_2+2p-q_2}(\mathbb{R})})\| \widetilde \nabla \bar{v} \|_{L^{2p}(\mathbb{R}^2_-)} \nonumber \\
& \leq C \|\bar{H}\|_{W^{\frac12,2}(\mathbb{R})} + C \delta^{1-\epsilon} \| \widetilde \nabla^2 \bar{v} \|_{L^p(\mathbb{R}^2_-)} + C \|\eta''\|_{\dot{W}^{1-\frac{q_2+2}{2q_2},\frac{2q_2}{q_2+2}}(\mathbb{R})}  \| \bar{v} \|_{W^{1,q}(\mathbb{R}^2_-)} \nonumber \\
& \quad + C (\delta^{\frac{pq_2+2p-q_2}{pq_2}-\epsilon} +  \delta^{\frac{pq_2+2p-q_2}{2pq_2}} \|\eta''\|_{L^\frac{2pq_2}{pq_2+2p-q_2}(\mathbb{R})})\| \widetilde \nabla \bar{v} \|_{L^{2p}(\mathbb{R}^2_-)},\label{proof.prop.Omega_2.32}
\end{align}
and 
\begin{align}
\|\widetilde{\nabla}^2V_{r,1}\|_{L^p(\mathbb{R}_{-}^2)} &\leq C \|\partial_r\Pi_1\|_{L^p(\mathbb{R}^2_-)} \nonumber \\
\begin{split}
& \leq C \|\bar{H}\|_{\dot{W}^{1-1/p,p}(\mathbb{R})} + C \|\eta''\|_{\dot{W}^{1-1/p,p}(\mathbb{R})}   \|\bar{v}\|_{W^{1,q}(\mathbb{R}^2_-)}  \\
& \quad + C (\delta^{\frac{2}{p}-\epsilon} +\delta^\frac{1}{2p} \|\eta''\|_{L^{2p}(\mathbb{R})}) \| \widetilde \nabla \bar{v} \|_{L^{2p}(\mathbb{R}^2_-)} +  C\delta^{1-\epsilon}  \|\widetilde \nabla^2 \bar{v} \|_{L^p(\mathbb{R}^2_-)}.\label{proof.prop.Omega_2.33}
\end{split}
\end{align}
For $V_{r,2}$, we have from \eqref{proof.prop.Omega_2.30},
\begin{align}
\| V_{r,2}\|_{W^{1,q} (\mathbb{R}^2_-)} \leq C \| \partial_r\Pi_2\|_{L^q(\mathbb{R}^2_-)} \leq C\delta^{1+\frac2q-\epsilon} \| \bar{v}\|_{W^{1,q}(\mathbb{R}^2_-)},\quad 2<q<\infty,\label{proof.prop.Omega_2.34}
\end{align}
and also 
\begin{align}
\| \widetilde \nabla V_{r,2}\|_{L^{2p}(\mathbb{R}^2_-)} & \leq C\| \partial_r \Pi_2\|_{L^q(\mathbb{R}^2_-)} \leq C\delta^{1+\frac2q-\epsilon} \| \bar{v}\|_{W^{1,q}(\mathbb{R}^2_-)},\quad 2<q\leq 2p,\label{proof.prop.Omega_2.35'}\\
\| \widetilde \nabla V_{r,2}\|_{L^2 (\mathbb{R}^2_-)} & \leq C \| \widetilde \nabla \partial_r \Pi_2\|_{L^2 (\mathbb{R}^2_-)} \nonumber \\
& \leq C(\delta^{1-\epsilon} +\delta^\frac{1}{2} \| \eta''\|_{L^{2}(\mathbb{R})}) \|v\|_{W^{1,q}(\mathbb{R}^2_-)} + C\delta^{1-\epsilon}  \| \widetilde \nabla \bar{v}\|_{L^{2p} (\mathbb{R}^2_-)}, \quad 2<q<\infty.\label{proof.prop.Omega_2.35''}\\
\| \widetilde \nabla^2 V_{r,2}\|_{L^p (\mathbb{R}^2_-)} & \leq C \| \widetilde \nabla \partial_r \Pi_2\|_{L^p (\mathbb{R}^2_-)} \nonumber \\
& \leq C(\delta^{\frac{2}{p}-\epsilon} +\delta^\frac{1}{p} \| \eta''\|_{L^{p}(\mathbb{R})})\|v\|_{W^{1,q}(\mathbb{R}^2_-)} + C\delta^{1-\epsilon}  \| \widetilde \nabla \bar{v}\|_{L^{2p} (\mathbb{R}^2_-)}, \quad 2<q<\infty.\label{proof.prop.Omega_2.35}
\end{align}
Finally, $V_{r,3}$ is estimated from \eqref{proof.prop.Omega_2.19''}, \eqref{proof.prop.Omega_2.21}, and \eqref{proof.prop.Omega_2.25'} as 
\begin{align}
& \| V_{r,3} \|_{W^{1,2}(\mathbb{R}^2_-)\cap W^{1,q}(\mathbb{R}^2_-)} \nonumber \\
& \leq C (\| H\|_{L^2(\mathbb{R})} + \| \partial_r V_z|_{z=0}\|_{L^2(\mathbb{R})}) \nonumber \\
& \leq C\|\bar{H}\|_{L^2(\mathbb{R})}  + C\delta^{1-\epsilon} \|\widetilde \nabla^2 \bar{v}\|_{L^p(\mathbb{R}^2_-)} + C(\delta^{1-\epsilon} + \|\eta''\|_{L^2(\mathbb{R})}) \| \bar{v}\|_{W^{1,q}(\mathbb{R}^2_-)}, \quad  2<q<\infty,\label{proof.prop.Omega_2.36}
\end{align}
and from \eqref{proof.prop.Omega_2.19''} and \eqref{proof.prop.Omega_2.23},
\begin{align}
\| \widetilde \nabla^2 V_{r,3}\|_{L^p (\mathbb{R}^2_-)} & \leq C (\| H\|_{\dot{W}^{1-1/p,p}(\mathbb{R})} + \| \partial_r V_z\|_{\dot{W}^{1-1/p,p}(\mathbb{R})})\nonumber \\
\begin{split}
& \leq C \|\bar{H}\|_{\dot{W}^{1-1/p,p}(\mathbb{R})} + C \|\eta''\|_{\dot{W}^{1-1/p,p}(\mathbb{R})}   \|\bar{v}\|_{W^{1,q}(\mathbb{R}^2_-)}  \\
& \quad + C (\delta^{\frac{2}{p}-\epsilon} +\delta^\frac{1}{2p} \|\eta''\|_{L^{2p}(\mathbb{R})}) \| \widetilde \nabla \bar{v} \|_{L^{2p}(\mathbb{R}^2_-)} +  C\delta^{1-\epsilon}  \|\widetilde \nabla^2 \bar{v} \|_{L^p(\mathbb{R}^2_-)}, \quad  2<q<\infty. \label{proof.prop.Omega_2.37}
\end{split}
\end{align}
Fix the numbers $q$ and $\epsilon$ such that $2<q<p+1$ (e.g., we may take $q=\frac52$) and $0<\epsilon<\frac{1}{2p}$, and we set 
\begin{align}
\begin{split}
\| (\bar{v},\bar{q})\|_{X_\delta^{p,q}} & = \delta^{-1+\frac1p} \big (\| \bar{v}\|_{W^{1,q}(\mathbb{R}^2_-)} + \| \widetilde \nabla \bar{v}\|_{L^2(\mathbb{R}^2_-)} + \| \widetilde \nabla \bar{v} \|_{L^{2p}(\mathbb{R}^2_-)} \big ) \\
& \quad + \| \widetilde \nabla^2 \bar{v}\|_{L^p(\mathbb{R}^2_-)} + \| \widetilde \nabla \bar{q}\|_{L^p ([-2\delta,2\delta]\times [-2\delta,0])}.\label{proof.prop.Omega_2.38}
\end{split}
\end{align}
Then, for given $(\bar{v},\bar{q})\in W^{2,p}_{loc}(\overline{\mathbb{R}^2_-})^2 \times W^{1,p}_{loc}(\overline{\mathbb{R}^2_-})$ such that $\| (\bar{v},\bar{q})\|_{X_\delta^{p,q}}<\infty$, the couple $(U+V, Q+\Pi)\in W^{2,p}_{loc}(\overline{\mathbb{R}^2_-})^2 \times W^{1,p}_{loc}(\overline{\mathbb{R}^2_-})$ constructed above is the solution to 
  \begin{equation}\label{eq.bar_V}
     \left\{ 
  \begin{aligned}  
&~  -\bar{V} +  \widetilde \nabla \cdot D(\bar{V})-\widetilde{\nabla} \bar{Q}=\bar{F} + \mathcal{R}_1[\bar{v},\bar{q}] + \mathcal{R}_2[\bar{v}]  \quad \textrm{in}\quad\mathbb{R}^2_{-},\\
&~        \widetilde{\nabla}\cdot \bar{V}=\bar{G} + \mathcal{R}_3[\bar{v}] \quad \textrm{in}\quad\mathbb{R}^2_{-}, \\
&~        \bar{V}_z=\mathcal{R}_4[\bar{v}_r] \quad \textrm{on}\quad\partial\mathbb{R}_{-}^2,\\
&~  \partial_z \bar{V}_r+\partial_r\bar{V}_z=\bar{H} + \mathcal{R}_5[\bar{v}]\quad \textrm{on}\quad\partial\mathbb{R}_{-}^2,
            \end{aligned} 
  \right.
    \end{equation}
and satisfies 
\begin{align}
\begin{split}
& \| (U+V,Q+\Pi)\|_{X_\delta^{p,q}} \\
& \leq C \Big (\delta^{\frac{1}{p}-\epsilon} + \|\eta''\|_{L^2(\mathbb{R})} + \|\eta''\|_{L^{2p}(\mathbb{R})} + \| \eta''\|_{\dot{W}^{1-1/p,p}(\mathbb{R})} \delta^{1-\frac1p} + \|\eta''\|_{\dot{W}^{1-\frac{p+1}{2p},\frac{2p}{p+1}} (\mathbb{R})} + \|\eta''\|_{\dot{W}^{1-\frac{q+2}{2q},\frac{2q}{q+2}}(\mathbb{R})} \Big ) \\
& \quad \times \| (\bar{v},\bar{q})\|_{X_\delta^{p,q}} + C\delta^{-1+\frac1p}\| (\bar{F}, \bar{G}, \bar{H})\|_{p,q}.\label{proof.prop.Omega_2.39}
\end{split}
\end{align}
Here 
\begin{align*}
\| (\bar{F}, \bar{G}, \bar{H})\|_{p,q} & = \|\bar{F}\|_{L^1(\mathbb{R}^2_-)\cap L^p(\mathbb{R}^2_-)} + \| \bar{G}\|_{L^\frac{2q}{q+2}(\mathbb{R}^2_-)\cap L^q(\mathbb{R}^2_-)} + \|\widetilde \nabla \bar{G}\|_{L^p(\mathbb{R}^2_-)} \\
& \quad + \|\bar{H}\|_{L^2(\mathbb{R})\cap L^q(\mathbb{R})\cap L^{2p}(\mathbb{R})} + \|\bar{H}\|_{\dot{W}^{1-1/p,p}(\mathbb{R})\cap W^{\frac12,2}(\mathbb{R})}. 
\end{align*}
We note that 
\begin{align*}
\| (\bar{F}, \bar{G}, \bar{H})\|_{2,q} & \leq C\|\widetilde f\|_{L^2(\Omega_{d/2,R_2+1})} + C\|\widetilde u\|_Y+ C\|q\|_{L^2(B_{R_0}\cap \Omega)}\\
& \leq C \|\widetilde f\|_{L^2(\Omega)} + C\|\widetilde u\|_Y<\infty
\end{align*}
holds with the constant $C$ which is uniform in $\zeta$ such that $\|r\zeta\|_{W^{1,\infty}(\mathbb{R}_1)} + \|r\zeta''\|_{L^2(\mathbb{R}_1)}\leq M<\infty$, while for $2<p<\infty$,
\begin{align*}
\|(\bar{F}, \bar{G}, \bar{H})\|_{p,q} & \leq C\| \widetilde u\|_{W^{2,2}(\Omega_{2d_2/3,R_2+1/2})} + C\| q\|_{W^{1,2}(\Omega_{2d_2/3,R_2+1/2})} \\
& \quad +C\|\widetilde f\|_{L^p(\Omega_{d/2,R_2+1})} + C\|\widetilde u\|_Y + C\|q\|_{L^2(B_{R_0}\cap\Omega)}\\
&  \leq C\| \widetilde u\|_{W^{2,2}(\Omega_{2d_2/3,R_2+1/2})} + C\| q\|_{W^{1,2}(\Omega_{2d_2/3,R_2+1/2})} \\
& \quad +C\|\widetilde f\|_{L^p(\Omega_{d/2,R_2+1})} + C\|\widetilde u\|_Y + C\|f\|_{L^2(\Omega)}
\end{align*}
holds with the constant $C$ which is uniform in $\zeta$ such that $\|r\zeta\|_{W^{1,\infty}(\mathbb{R}_1)} + \|r\zeta''\|_{L^2(\mathbb{R}_1)\cap L^p(\mathbb{R}_1)}\leq M<\infty$.
The constant 
$$C\Big (\delta^{\frac{1}{p}-\epsilon} + \|\eta''\|_{L^2(\mathbb{R})} + \|\eta''\|_{L^{2p}(\mathbb{R})} + \| \eta''\|_{\dot{W}^{1-1/p,p}(\mathbb{R})} \delta^{1-\frac1p} + \|\eta''\|_{\dot{W}^{1-\frac{p+1}{2p},\frac{2p}{p+1}} (\mathbb{R})} + \|\eta''\|_{\dot{W}^{1-\frac{q+2}{2q},\frac{2q}{q+2}}(\mathbb{R})}\Big )$$ 
in \eqref{proof.prop.Omega_2.39} is less than $\frac12$ by taking $\delta\in (0,\frac14]$ small enough, in virtue of \eqref{proof.prop.Omega_2.1}. Hence, the standard iteration argument implies that there exists a fixed point $(\bar{v}_\infty,\bar{q}_\infty)\in W^{2,p}_{loc}(\overline{\mathbb{R}^2_-})^2 \times W^{1,p}_{loc}(\overline{\mathbb{R}^2_-})$ of the mapping $(\bar{v},\bar{q})\mapsto (U+V, Q+\Pi)$ such that $\| (\bar{v}_\infty,\bar{q}_\infty)\|_{X_\delta^{p,q}}\leq C\delta^{-1+\frac1p}\| (\bar{F}, \bar{G}, \bar{H})\|_{p,q}$ as long as $\| (\bar{F}, \bar{G}, \bar{H})\|_{p,q}$ is finite. This is valid at least for the case $p=2$, for we already have the bound $\| (\bar{F}, \bar{G}, \bar{H})\|_{2,q}<\infty$ as stated as above. What is nontrivial here even for the case $p=2$, however, is to verify the relation $(\bar{v}_\infty \circ \mathcal{T}^{-1})(r,z)=(\widetilde u \chi_\delta) (r,z)$. To show this relation, we observe that the couple
$$(u_\infty (r,z), q_\infty (r,z)):= ((\bar{v}_\infty\circ \mathcal{T}^{-1})(r,z), (\bar{q}_\infty \circ \mathcal{T}^{-1})(r,z))$$
satisfies the same system as \eqref{proof.prop.Omega_2.2}, i.e., 
  \begin{equation}\label{proof.prop.Omega_2.40}
     \left\{ 
  \begin{aligned}  
&~     - u_\infty + \widetilde \nabla \cdot D(u_\infty) -\widetilde{\nabla} q_\infty = \chi_\delta \widetilde{f} + F_\delta [\widetilde u, q]  \quad \textrm{in}\quad\mathbb{R}_{<\eta}^2,\\
&~        \widetilde{\nabla}\cdot u_\infty =G_\delta [\widetilde u] \quad \textrm{in}\quad\mathbb{R}_{<\eta}^2, \\
&~        u_\infty \cdot\nu=0\quad \textrm{on}\quad\partial\mathbb{R}_{<\eta}^2,\\
&~  \nu^{\perp}\cdot D(u_\infty)\nu= H_\delta [\widetilde u] \quad \textrm{on}\quad\partial\mathbb{R}_{<\eta}^2.
            \end{aligned} 
  \right.
  \end{equation}
In particular, we have 
\begin{align}\label{proof.prop.Omega_2.41}
\int_{B_R\cap \mathbb{R}^2_{<\eta}} \widetilde \nabla \cdot u_\infty\, drdz = \int_{B_R \cap \mathbb{R}^2_{<\eta}} G_\delta [\widetilde u]\, dr dz =0.
\end{align}
Here $B_R$ with $R\geq 1$ is the ball with radius $R$ centered at the origin. 
Hence, by the divergence theorem we have 
\begin{align}\label{proof.prop.Omega_2.42}
\int_{\partial B_{R,-}} u_\infty \cdot \frac{(r,z)^\top}{\sqrt{r^2+z^2}} \, d\sigma =0,
\end{align}
where $\partial B_{R,-}$ is the lower half part of the boundary of $B_R$.
By the definition of $\mathcal{T}$ we have $u_\infty (r,z) = \bar{v}_\infty (r,z)$ on $\partial B_{R,-}$ for all large $R\geq 1$ (since $\delta$ is small enough). By the construction of $\bar{v}_\infty$ we have 
\begin{align}\label{proof.prop.Omega_2.43}
\bar{v}_\infty = U^{(1)} + (V_{r,1}+V_{r,3}, V_{z,1})^\top + U^{(2)} + (V_{r,2}, V_{z,2})^\top,
\end{align}
and the former part $U^{(1)} + (V_{r,1}+V_{r,3}, V_{z,1})^\top$ belongs to $H^1(\mathbb{R}^2_-)^2$ in virtue of \eqref{proof.prop.Omega_2.12}, \eqref{proof.prop.Omega_2.13}, \eqref{proof.prop.Omega_2.22}, \eqref{proof.prop.Omega_2.25}, \eqref{proof.prop.Omega_2.32}, \eqref{proof.prop.Omega_2.35''}, and \eqref{proof.prop.Omega_2.36}. The latter part $U^{(2)} + (V_{r,2}, V_{z,2})^\top$ belongs to $L^q(\mathbb{R}^2_-)^2\cap \dot{W}^{1,2}(\mathbb{R}^2_-)^2$ with $2<q<\infty$, however, it is apparently not clear whether or not it belongs to $L^2(\mathbb{R}^2_-)^2$, and this decay property has to be verified. To this end we study the asymptotic expansion of $U^{(2)} + (V_{r,2}, V_{z,2})^\top$ at infinity.
Let us we recall that 
\begin{align}\label{proof.prop.Omega_2.44}
U^{(2)} (r,z) = -\widetilde \nabla (-\widetilde \Delta)^{-1} G & = \frac{1}{2\pi} \int_{\mathbb{R}^2} \frac{(r-r',z-z')^\top}{(r-r')^2 + (z-z')^2} \, G(r',z')\, dr' dz' \nonumber \\
\begin{split}
& = \frac{1}{2\pi} \frac{(r,z)^\top}{r^2+z^2} \int_{\mathbb{R}^2} G(r',z')\, dr' dz'\\
& \quad  + \frac{1}{2\pi} \int_{\mathbb{R}^2} \big ( \frac{(r-r',z-z')^\top}{(r-r')^2 + (z-z')^2} -\frac{(r,z)^\top}{r^2+z^2}  \big ) \, G(r',z')\, dr' dz',\quad \sqrt{r^2+z^2}\gg 1.
\end{split}
\end{align}
Since $G$ is compactly supported, the latter term has an $L^s$ decay at infinity for any $s>1$.
Next we see 
\begin{align}\label{proof.prop.Omega_2.45}
V_{z,2} (r,z) & = -\frac{1}{\pi} \int_{\mathbb{R}} \frac{z}{(r-r')^2 + z^2} J(r')\, dr' \nonumber \\
\begin{split}
& = -\frac{1}{\pi} \frac{z}{r^2+z^2} \int_{\mathbb{R}} J(r') \, dr'  \\
&\quad  -\frac{1}{\pi} \int_{\mathbb{R}} \big ( \frac{z}{(r-r')^2 + z^2}-\frac{z}{r^2+z^2}\big ) J(r')\, dr',\qquad \sqrt{r^2+z^2}\gg 1.
\end{split}
\end{align}
Since $J$ is compactly supported, the latter term has an $L^s$ decay at infinity for any $s>1$.
Next we observe that   
\begin{align*}
\partial_r \Pi_2 = -\mathcal{F}^{-1} [\frac{i\xi}{|\xi|} e^{|\xi|z} \widehat{J}]  & = \mathcal{F}^{-1}[\int_0^\infty i\xi e^{|\xi| (z+t)} \widehat{J} \, dt] \\
& = - \frac{1}{\pi} \int_0^\infty \partial_r \int_{\mathbb{R}} \frac{z+t}{(r-r')^2 +(z+t)^2}J(r')\, dr' dt  \\
& =\frac{2}{\pi} \int_0^\infty  \int_{\mathbb{R}} \frac{(r-r')(z+t)}{((r-r')^2 +(z+t)^2)^2 }J(r')\, dr' dt  \\
& =- \frac{1}{\pi} \int_{\mathbb{R}}\int_0^\infty   \partial_t \Big ( \frac{(r-r')}{((r-r')^2 +(z+t)^2)}\Big ) \, dt J(r')\, dr' \\
& = - \frac{1}{\pi} \int_{\mathbb{R}} \frac{r-r'}{((r-r')^2 +(z)^2)} J(r')\, dr',
\end{align*}
and thus, 
\begin{align}\label{proof.prop.Omega_2.46}
\partial_r \Pi_2 (r,z)  & =- \frac{1}{\pi} \frac{r}{r^2+z^2}\int_{\mathbb{R}} J(r')\, dr'  - \frac{1}{\pi} \int_{\mathbb{R}} \big (\frac{r-r'}{((r-r')^2 +(z)^2)}-\frac{r}{r^2+z^2}\big ) J(r')\, dr',\quad \sqrt{r^2+z^2}\gg 1,
\end{align}
and the latter part has an $L^s$ decay at infinity for any $s>1$.
Hence, by writing the Laplace operator with the Neumann boundary condition as $\widetilde \Delta_N$ and the even extension of $\partial_r\Pi_2$ to $\mathbb{R}^2$ as $E_{even}[\partial_r\Pi_2]$, we have 
\begin{align}\label{proof.prop.Omega_2.47}
V_{r,2} (r,z) & = (-I+\widetilde \Delta_N)^{-1} \partial_r \Pi_2 (r,z) \nonumber \\
& = \int_0^\infty \int_{\mathbb{R}^2} \frac{e^{-t}}{4\pi t} e^{-\frac{(r')^2+(z')^2}{4t}} E_{even}[\partial_r\Pi_2] (r-r',z-z')\, dr'dz' dt \nonumber \\
\begin{split}
& = E_{even}[\partial_r \Pi_2] (r,z) \\
& ~+  \int_0^\infty \int_{\mathbb{R}^2}  \frac{e^{-t}}{4\pi t} e^{-\frac{(r')^2+(z')^2}{4t}} \big (E_{even}[\partial_r\Pi_2] (r-r',z-z') - E_{even}[\partial_r\Pi_2] (r,z) \big )\, dr'dz' dt.
\end{split}
\end{align}
The latter term  has an $L^s$ decay at infinity for any $s>1$. Hence we have 
\begin{align}\label{proof.prop.Omega_2.48}
V_{r,2} (r,z) = - \frac{1}{\pi} \frac{r}{r^2+z^2}\int_{\mathbb{R}} J(r')\, dr' + ``L^s~\textrm{decay~at~infinity~for~any~}s>1'',\quad \sqrt{r^2+z^2}\gg 1.
\end{align}
Combining the asymptotic expansion \eqref{proof.prop.Omega_2.44}, \eqref{proof.prop.Omega_2.45}, \eqref{proof.prop.Omega_2.48} with \eqref{proof.prop.Omega_2.42}, we conclude that 
\begin{align}\label{proof.prop.Omega_2.49}
0=\lim_{R\rightarrow \infty} \int_{\partial B_{R,-}} u_\infty \cdot \frac{(r,z)^\top}{\sqrt{r^2+z^2}} \, d\sigma = C_0 \big (\frac12 \int_{\mathbb{R}^2} G\, dr'dz' - \int_{\mathbb{R}} J \, dr'\big )
\end{align}
for some nonzero constant $C_0$, and hence, $\frac12 \int_{\mathbb{R}^2} G\, dr'dz' - \int_{\mathbb{R}} J \, dr'=0$. Then we find
\begin{align}\label{proof.prop.Omega_2.50}
U^{(2)} + (V_{r,2},V_{z,2})^\top & = \frac{1}{\pi} \frac{(r,z)^\top}{r^2+z^2} \big ( \frac12 \int_{\mathbb{R}^2} G\, dr'dz' - \int_{\mathbb{R}} J \, dr'\big ) \nonumber \\
& \quad + ``L^s~\textrm{decay~at~infinity~for~any~}s>1'',\quad \sqrt{r^2+z^2}\gg 1 \nonumber \\
& = ``L^s~\textrm{decay~at~infinity~for~any~}s>1'',\quad \sqrt{r^2+z^2}\gg 1.
\end{align}
In particular, $U^{(2)} + (V_{r,2},V_{z,2})^\top$ belongs to $L^2(\mathbb{R}^2_-)^2$, and thus, $u_\infty\in L^2(\mathbb{R}^2_{<\eta})^2$. Then $u_\infty$ satisfies the weak formulation 
\begin{align}\label{proof.prop.Omega_2.51}
\int_{\mathbb{R}^2_{<\eta}} u_\infty \cdot \varphi \, drdz +\frac12 \int_{\mathbb{R}^2_{<\eta}} D(u_\infty) : D(\varphi) \, dr dz - \int_{\partial\mathbb{R}^2_{<\eta}} H_\delta[\widetilde u] \varphi \cdot \nu^\bot\, d\sigma = -\int_{\mathbb{R}^2_{<\eta}} \big (\chi_\delta \widetilde f + F_\delta [\widetilde u, q]\big ) \cdot \varphi\, drdz
\end{align}
for any $\varphi \in H^1_\sigma (\mathbb{R}^2_{<\eta})=\{\varphi\in H^1(\mathbb{R}^2_{<\eta})^2~|~\widetilde \nabla \cdot \varphi=0~\textrm{in}~\mathbb{R}^2_{<\eta},~\varphi \cdot \nu =0~\textrm{on}~\partial\mathbb{R}^2_{<\eta}\}$. As shown in Proposition \ref{prop.local.linear}, $\widetilde u\chi_\delta$ satisfies the same weak formualtion, for $\widetilde u\chi_\delta$ is supported in $[-2\delta,2\delta]\times [-2\delta,0]$ (after translation and rotation), and thus, the class of the test functions is extended to $H^1_\sigma (\mathbb{R}^2_{<\eta})$. Note also that the term of the integral on the solid boundary $\Sigma_s$ does not appear. Hence the difference $u_\infty - \widetilde u\chi_\delta$ satisfies the identity
\begin{align}\label{proof.prop.Omega_2.52}
\int_{\mathbb{R}^2_{<\eta}} (u_\infty -\widetilde u\chi_\delta) \cdot \varphi \, drdz +\frac12 \int_{\mathbb{R}^2_{<\eta}} D(u_\infty-\widetilde u\chi_\delta) : D(\varphi) \, dr dz =0
\end{align}
for any $\varphi \in H^1_\sigma (\mathbb{R}^2_{<\eta})$ and we also have $u_\infty-\widetilde u \chi_\delta\in H^1_\sigma (\mathbb{R}^2_{<\eta})$, for $\widetilde \nabla \cdot (u_\infty-\widetilde u \chi_\delta)=G_\delta[\widetilde u] - G_\delta[\widetilde u] =0$. Thus, by taking $\varphi$ as $u_\infty-\widetilde u\chi_\delta$, we conclude that $u_\infty=\widetilde u\chi_\delta$. In particular, the local $W^{2,2}$ estimate of $\widetilde u$ follows away from the contact point. Then the bound of $\|(\bar{F},\bar{G},\bar{H})\|_p$ is obtained for any $2<p<\infty$, and therefore, $\|(\bar{v}_\infty,\bar{q})\|_{X_\delta^{p,q}}\leq C\delta^{-1+\frac1p} \|(\bar{F},\bar{G},\bar{H})\|_p$ is also justified, which yields the local $W^{2,p}$ estimate of $\widetilde u$ by the same uniqueness argument (i.e., the justification of $u_\infty=\widetilde u\chi_\delta$) as above. The proof of \eqref{est.prop.Omega_2.2} is complete.

Next let us prove \eqref{est.prop.Omega_2.2} of Proposition \ref{prop.Omega_2}.
The argument is similar to the one for \eqref{est.prop.Omega_2.2}, but the difference is the following two points: (i) we consider $(\widetilde u \tau_0 \chi_\delta, q\tau_0\chi_\delta)$ with $\eta=\zeta\tau_1\chi_{2\delta}$ rather than $(\widetilde u\chi_\delta,q\chi_\delta)$ with $\eta=\zeta\chi_{2\delta}$, where $\tau_1$ is a smooth cut-off such that $\tau_1(r) =1$ for $r\geq \frac32$ and $\tau_1(r)=0$ for $r\leq \frac54$, (ii) since we have already proved the local $W^{2,p}\times W^{1,p}$ regularity for $(\widetilde u,q)$ away from the contact point, we can focus only on the a priori estimate, and in particular, we do not need the uniqueness argument used in the proof of \eqref{est.prop.Omega_2.2}. The couple $(\bar{v},\bar{q})=(\widetilde u \tau_0\chi_\delta, q\tau_0\chi_\delta)$ satisfies the similar system as \eqref{eq.bar_v} (just $\chi_\delta$ is replaced by $\tau_0\chi_\delta$). The key difference in the argument is how to handle the norm $\|\partial_r \mathcal{R}_4[\bar{v}_r]\|_{\dot{W}^{1-1/q_1,q_1}(\mathbb{R})}$ in \eqref{proof.prop.Omega_2.9}, or more precisely, the norm $\|\eta'' \bar{v}_r\|_{\dot{W}^{1-1/q_1,q_1}(\mathbb{R})}$. Indeed, since we already have the relation $\bar{v}_r (r,0) = \widetilde u (r,\zeta(r)) \tau_0(r) \chi_\delta (r,\zeta(r))$ we have $\eta''\bar{v}_r=\eta''\tau_0 \widetilde u \chi_\delta$ on the boundary, and then we estimate in this case as 
\begin{align}
& \| \partial_r \mathcal{R}_4[\bar{v}_r]\|_{\dot{W}^{1-1/q_1,q_1} (\mathbb{R})} \nonumber \\
& \leq \| \eta'' \bar{v}_r\|_{\dot{W}^{1-1/q_1,q_1} (\mathbb{R})} + \|\eta' \partial_r \bar{v}_r\|_{\dot{W}^{1-1/q_1,q_1}(\mathbb{R})} \nonumber \\
& \leq C \|\eta''\tau_0\|_{\dot{W}^{1-1/q_1,q_1}(\mathbb{R})} \| (\widetilde u \chi_\delta)\circ \mathcal{T} \|_{L^\infty ([-3\delta,3\delta]\times [-3\delta,0])} \nonumber \\
& \quad + C(\delta^{\frac{2p-q_1}{pq_1}-\epsilon} + \delta^\frac{2p-q_1}{2pq_1} \|\eta''\tau_0\|_{L^\frac{2pq_1}{2p-q_1}}) \| \widetilde \nabla ((\widetilde u \chi_\delta)\circ \mathcal{T}) \|_{L^{2p}(\mathbb{R}^2_-)} \nonumber \\
& \quad +C(\delta^{\frac{2p-q_1}{pq_1}-\epsilon} + \delta^\frac{2p-q_1}{2pq_1} \|\eta''\|_{L^\frac{2pq_1}{2p-q_1}}) \|\widetilde \nabla \bar{v}\|_{L^{2p}(\mathbb{R}^2_-)} + C\| j_\delta \eta'\|_{L^\infty} \| \widetilde \nabla^2 \bar{v}\|_{L^{q_1}([-2\delta,2\delta]\times [-2\delta,0])} \nonumber \\
& \leq  C (\|\eta''\tau_0\|_{\dot{W}^{1-1/q_1,q_1}(\mathbb{R})}  +  \delta^{\frac{2p-q_1}{pq_1}-\epsilon} + \delta^\frac{2p-q_1}{2pq_1} \|\eta''\tau_0\|_{L^\frac{2pq_1}{2p-q_1}(\mathbb{R})}) \|\widetilde u\|_{W^{2,2}(\Omega_{\frac12, R_2+1})}  \nonumber \\
& \quad + C (\delta^{\frac{2p-q_1}{pq_1}-\epsilon} +\delta^\frac{2p-q_1}{2pq_1} \|\eta''\|_{L^\frac{2pq_1}{2p-q_1}(\mathbb{R})}) \| \widetilde \nabla \bar{v} \|_{L^{2p}(\mathbb{R}^2_-)} +  C\delta^{1-\epsilon}  \|\widetilde \nabla^2 \bar{v} \|_{L^p(\mathbb{R}^2_-)},\quad 1<q_1\leq p,~2<q<\infty,\label{proof.prop.Omega_2.53}
\end{align}
Then we have, instead of \eqref{proof.prop.Omega_2.39},
\begin{align}
& \| (\bar{v},\bar{q})\|_{X^{p,q}_\delta} = \| (U+V,Q+\Pi)\|_{X_\delta^{p,q}} \nonumber \\
& \leq C \Big (\delta^{\frac{1}{p}-\epsilon} + \|\eta''\|_{L^2(\mathbb{R})} + \|\eta''\|_{L^{2p}(\mathbb{R})} + \|\eta''\|_{\dot{W}^{1-\frac{p+1}{2p},\frac{2p}{p+1}} (\mathbb{R})} + \|\eta''\|_{\dot{W}^{1-\frac{q+2}{2q},\frac{2q}{q+2}}(\mathbb{R})} \Big )  \| (\bar{v},\bar{q})\|_{X_\delta^{p,q}} \nonumber \\
& \quad + C\delta^{-1+\frac1p} \Big ( \| (\bar{F}, \bar{G}, \bar{H})\|_{p,q} + (\|\eta''\tau_0\|_{\dot{W}^{1-1/p,p}(\mathbb{R})}  +  \delta^\frac{1}{p} + \delta^\frac{1}{2p} \|\eta''\tau_0\|_{L^{2p}(\mathbb{R})}) \|\widetilde u\|_{W^{2,2}(\Omega_{\frac12, R_2+1})}\Big ).\label{proof.prop.Omega_2.54}
\end{align}
The constant 
\begin{align}
C \Big (\delta^{\frac{1}{p}-\epsilon} + \|\eta''\|_{L^2(\mathbb{R})} + \|\eta''\|_{L^{2p}(\mathbb{R})} + \|\eta''\|_{\dot{W}^{1-\frac{p+1}{2p},\frac{2p}{p+1}} (\mathbb{R})} + \|\eta''\|_{\dot{W}^{1-\frac{q+2}{2q},\frac{2q}{q+2}}(\mathbb{R})} \Big ) 
\end{align}
is taken small enough by taking $\delta$ small but depending only on $p$, $q$, $\|r\zeta\|_{W^{1,\infty}(\mathbb{R})} + \|\zeta''\|_{W^{\frac12,2}((\frac54,R_2+1))}$, and $\epsilon$, and we also observe that
\begin{align*}
\| (\bar{F}, \bar{G}, \bar{H})\|_{p,q}  + (\|\eta''\tau_0\|_{\dot{W}^{1-1/p,p}(\mathbb{R})}  +  \delta^{\frac{1}{p}-\epsilon} + \delta^\frac{1}{2p} \|\eta''\tau_0\|_{L^{2p}(\mathbb{R})}) \|\widetilde u\|_{W^{2,2}(\Omega_{\frac12, R_2+1})}
\end{align*}
is estimated from above by $C_{\zeta,p,R_2} (\|\widetilde f\tau_0\|_{L^p(\Omega)} + \| \widetilde f\|_{L^2(\Omega)} +\|\widetilde u\|_Y)$ with the constant $C_{\zeta,p,R_2}$ which is taken uniformly in $\zeta$ such that $\|\zeta\|_{W^{1,\infty} (\mathbb{R}_1)} + \|(r-1)^\delta \zeta''\|_{L^\infty ((1,2))\cap W^{1-1/p,p}((1,2))} + \| \tau_0 r^2 \zeta''\|_{W^{1-1/p,p}_{uloc} (\mathbb{R}_1)} \leq M$ holds, for $\eta (r)= \zeta (r)\tau_1(r)\chi_{2\delta} (r,0)$. The proof of \eqref{est.prop.Omega_2.2} is complete.

\section{Proof of Proposition \ref{nearcontactangle}}\label{AppendixE}

Let $\eta$ be the line defined as \eqref{def.eta}, and set
\[
K=\{(r,z)\in\mathbb{R}^2\mid r>1,\ z<\eta(r)\},
\]
\[
    \partial K_1=\{(r,z)|r>1,z=\eta(r)\},
\]
\[
    \partial K_2=\{(r,z)|r=1,z<\zeta(1)=\eta(1)\},
\]
and 
\[\partial K=\partial K_1\cup \partial K_2.\]
Since $(w\chi_{d_1},\widetilde u\chi_{d_1},q\chi_{d_1})$ vanishes outside $\textrm{supp}\chi_{d_1}$, as far as the system for $(w\chi_{d_1},\widetilde u\chi_{d_1},q\chi_{d_1})$ is concered, we may assume that $\zeta(r)=\eta(r)$ for $r>1+2d_1$ and the domain $\Omega$ in this proof is 
\[\Omega=\{(r,z)\in\mathbb{R}^2\mid r>1,\, z<\zeta(r)\}\]
with the modified $\zeta$ as above. In addition, we assume that $\zeta\in C^1([1,1+2d_1])$ and $(r-1)^\delta \zeta''\in L^\infty (\mathbb{R}_1)$ for some $0<\delta<1$. We then extend
\begin{equation}
\overline{(\eta-\zeta)}(r)=
\begin{cases}
   \eta(r+1)-\zeta(r+1),\quad r>0, \\
   -\eta(-r+1)+\zeta(-r+1),\quad r<0.
\end{cases}
\end{equation}
Thus, $\overline{(\eta-\zeta)}(r)$ is an odd function on $\mathbb{R}$, and
\begin{equation}
 \||r|^{\delta-2}\overline{(\eta-\zeta)}\|_{L^{\infty}(\mathbb{R})}+\||r|^{\delta-1}\overline{(\eta-\zeta)}'\|_{L^{\infty}(\mathbb{R})}+\||r|^{\delta}\overline{(\eta-\zeta)}''\|_{L^{\infty}(\mathbb{R})}\lesssim \sup_{1<r<1+2d_1}|(r-1)^{\delta}\zeta''(r)|. \label{est.bareta-barzeta}  
\end{equation} 
Let
\[
\textrm{Ex}f(r,z)=-\frac{1}{\pi}\int_{\mathbb{R}}\frac{z}{(r-s)^2+z^2}f(s)ds\]
denote the harmonic extension of $f$ from $\mathbb{R}$ to the lower half-space $\mathbb{R}_{-}^2$. We have
\begin{align}
   |\textrm{Ex}f(r,z)|&\lesssim \Big|\int_{\mathbb{R}}\frac{z}{z^2+(r-s)^2}f(s)ds\Big| \notag\\
   &\lesssim \Big|\int_{|s|>2|r|}\frac{z}{z^2+(r-s)^2}f(s)ds\Big|\notag\\
     &+ \Big|\int_{|s|<2|r|}\frac{z}{z^2+(r-s)^2}f(s)ds\Big|\notag.
\end{align}
Here, by assuming $f$ is odd, we obtain
\begin{align}
 &\Big|\int_{|s|>2|r|}\frac{z}{z^2+(r-s)^2}f(s)ds\Big|\notag\\
   &\lesssim \Big|\int_{|s|>2|r|}\big(\frac{z}{z^2+(r-s)^2}-\frac{z}{z^2+s^2}\big)f(s)ds\Big|\notag\\
     &\lesssim \int_{|s|>2|r|}\Big|\frac{rzs}{(z^2+s^2)^2}f(s)\Big|ds\notag\\
       &\lesssim \int_{|s|>2|r|}\frac{|rz||s|^{3-\delta}}{(z^2+s^2)^2}ds\||s|^{\delta-2}f(s)\|_{L^{\infty}(\mathbb{R})}\notag\\
         &\lesssim \int_{|s|>2|r|}\frac{|r||z|^{1-\delta}|z^{-1}s|^{3-\delta}}{(1+|z^{-1}s|^2)^2}d(z^{-1}s)\||s|^{\delta-2}f(s)\|_{L^{\infty}(\mathbb{R})}\notag\\
   &\lesssim_{\delta} (|r|+|z|)^{2-\delta}\||s|^{\delta-2}f(s)\|_{L^{\infty}(\mathbb{R})},\notag
\end{align}
and
\begin{align}
     &\Big|\int_{|s|<2|r|}\frac{z}{z^2+(r-s)^2}f(s)ds\Big|\notag\\
     &\lesssim \int_{|s|<2|r|}\frac{|s|^{2-\delta}}{1+z^{-2}(r-s)^2}d(z^{-1}s)\||s|^{\delta-2}f(s)\|_{L^{\infty}(\mathbb{R})}\notag\\
     &\lesssim \int_{|s|<2|r|}\frac{|r|^{2-\delta}}{1+z^{-2}(r-s)^2}d(z^{-1}s)\||s|^{\delta-2}f(s)\|_{L^{\infty}(\mathbb{R})}\notag\\
   &\lesssim (|r|+|z|)^{2-\delta}\||s|^{\delta-2}f(s)\|_{L^{\infty}(\mathbb{R})}.\notag
\end{align}
Hence, we obtain 
\begin{equation}
   \|(|r|+|z|)^{\delta-2}\textrm{Ex}f(r,z)\|_{L^{\infty}(\mathbb{R}_{-}^2)}\lesssim_{\delta} (|r|+|z|)^{2-\delta}\||s|^{\delta-2}f(s)\|_{L^{\infty}(\mathbb{R})}. \label{est.Exf}
\end{equation}
Similarly, we have
\begin{align}
   |\partial_r\textrm{Ex}f(r,z)|&\lesssim \int_{\mathbb{R}}\frac{|z|}{z^2+(r-s)^2}|f'(s)|ds \notag\\
   &\lesssim \int_{|s|>2|r|}\frac{|z|}{z^2+s^2}|f'(s)|ds\notag\\
     &+ \int_{|s|<2|r|}\frac{|z|}{z^2+(r-s)^2}|f'(s)|ds\notag\\
   &\lesssim \int_{|s|>2|r|}\frac{|z|^{1-\delta}|z^{-1}s|^{1-\delta}}{z^{-2}s^2+1}d(z^{-1}s)\||s|^{\delta-1}f'(s)\|_{L^{\infty}(\mathbb{R})}\notag\\
     &+ \int_{|s|<2|r|}\frac{|r|^{1-\delta}}{z^{-2}(r-s)^2+1}d(z^{-1}s)\||s|^{\delta-1}f'(s)\|_{L^{\infty}(\mathbb{R})}\notag\\
   &\lesssim_{\delta} (|r|+|z|)^{1-\delta}\||s|^{\delta-1}f'(s)\|_{L^{\infty}(\mathbb{R})}.\label{est.partialrExf}
\end{align}
For $\partial_z\textrm{Ex}f$, by using \[ \partial_z\big(\frac{z}{z^2+r^2}\big)=\frac{r^2-z^2}{(z^2+r^2)^2}=-\partial_r\big(\frac{r}{z^2+r^2}\big),\]
we obtain
\begin{align}
   |\partial_z\textrm{Ex}f(r,z)|&\lesssim \Big|\int_{|s|>2|r|}\frac{r-s}{(r-s)^2+z^2}f'(s)ds\Big| \notag\\
   &+\Big|\int_{|s|<2|r|}\frac{r-s}{(r-s)^2+z^2}f'(s)ds\Big|\notag.
\end{align}
For the first term on the right-hand side, since $f'$ is even, we obtain
\begin{align}
  &\Big|\int_{|s|>2|r|}\frac{r-s}{(r-s)^2+z^2}f'(s)ds\Big|\notag\\
  &\Big|\int_{|s|>2|r|}\big(\frac{s-r}{(s-r)^2+z^2}-\frac{s}{s^2+z^2}\big)f'(s)ds\Big|\notag\\
  &\lesssim  \int_{|s|>2|r|}\Big|r\frac{s^2-z^2}{(s^2+z^2)^2}f'(s)\Big|ds\notag\\
  &\lesssim \int_{|s|>2|r|}\Big|rs^{-2}f'(s)\Big|ds\notag\\
  &\lesssim \int_{|s|>2|r|}|r||s|^{-1-\delta}ds\||s|^{\delta-1}f'(s)\|_{L^{\infty}(\mathbb{R})}\notag\\
  &\lesssim_{\delta} |r|^{1-\delta}\||s|^{\delta-1}f'(s)\|_{L^{\infty}(\mathbb{R})}.\notag\\
\end{align}
For the second term on the right-hand side, we have
\begin{align}
&\Big|\int_{|s|<2|r|}\frac{r-s}{(r-s)^2+z^2}f'(s)ds\Big|\notag\\
  &\lesssim \Big|\int_{|s-r|<|r|}\frac{r-s}{(r-s)^2+z^2}f'(s)ds\Big|+\int_{|r|<|s-r|<3|r|}\frac{|r-s|}{(r-s)^2+z^2}|f'(s)|ds\notag\\
    &\lesssim \Big|\int_{|s-r|<|r|}\frac{r-s}{(r-s)^2+z^2}\big(f'(s)-f'(r)\big)ds\Big|+\int_{|r|<|s-r|<3|r|}\frac{|r-s|}{(r-s)^2+z^2}|f'(s)|ds\notag\\
     &\lesssim \int_{|s-r|<|r|}\frac{|f'(s)-f'(r)|}{|s-r|}ds+\int_{|r|<|s-r|<3|r|}|r-s|^{-1}|f'(s)|ds\notag\\
     &\lesssim \int_{|s-r|<|r|} |s|^{-\delta}ds\||s|^{\delta}f''(s)\|_{L^{\infty}(\mathbb{R})}+|r|^{1-\delta}\||s|^{\delta-1}f'(s)\|_{L^{\infty}(\mathbb{R})}\notag\\
       &\lesssim_{\delta} |r|^{1-\delta}\big(\||s|^{\delta}f''(s)\|_{L^{\infty}(\mathbb{R})}+\||s|^{\delta-1}f'(s)\|_{L^{\infty}(\mathbb{R})}\big)\notag.
\end{align}
In conclude, we obtain 
 \begin{equation}
   \|(|r|+|z|)^{\delta-1}\widetilde{\nabla}\textrm{Ex}f\|_{L^{\infty}(\mathbb{R}_{-}^2)}\lesssim_{\delta}  \||s|^{\delta-2}f(s)\|_{L^{\infty}(\mathbb{R})}+\||s|^{\delta-1}f'(s)\|_{L^{\infty}(\mathbb{R})}+\||s|^{\delta}f''(s)\|_{L^{\infty}(\mathbb{R})}. \label{est.nablaExf}
  \end{equation}
  For $\widetilde{\nabla}^2\textrm{Ex}f$, we have
  \begin{align}
 &\int_{|s|<2|r|} \frac{|z|(|z|+|r|)^{\delta}}{(|z|+|r-s|)^2}|f''(s)|ds\notag\\
  &\lesssim 
       \int_{|s|<2|r|} \frac{|z|}{(|z|+|r-s|)^{2-\delta}}|f''(s)|ds+ \int_{|s|<2|r|} \frac{|z||s|^{\delta}}{(|z|+|r-s|)^2}|f''(s)|ds\notag\\
    &\lesssim  \int_{|s|<2|r|} \frac{|s|^{-\delta}}{|r-s|^{1-\delta}}ds\||s^{\delta}|f''(s)\|_{L^{\infty}(\mathbb{R})}+ \int_{|s|<2|r|} \frac{|z|}{(|z|+|r-s|)^2}ds\||s^{\delta}|f''(s)\|_{L^{\infty}(\mathbb{R})}\notag\\
     &\lesssim_{\delta}  \||s^{\delta}|f''(s)\|_{L^{\infty}(\mathbb{R})}\notag,
  \end{align}
   \begin{align}
 &\int_{|s|>2|r|} \frac{(|z|+|r|)^{\delta}}{(|z|+|r-s|)^3}|f(s)|ds\notag\\
  &\lesssim 
       \int_{|s|>2|r|} \frac{|z|^{\delta}}{(|z|+|s|)^3}|f(s)|ds+ \int_{|s|>2|r|} \frac{|r|^{\delta}}{(|z|+|s|)^3}|f(s)|ds\notag\\
    &\lesssim  \int_{\mathbb{R}} \frac{|z^{-1}s|^{2-\delta}}{1+|z^{-1}s|^3}d(z^{-1}s)\||s|^{\delta-2}f(s)\|_{L^{\infty}(\mathbb{R})}+ \int_{2|r|<|s|<\max\{2|r|,2d_1\}} \frac{|r|^{\delta}|s|^{2-\delta}}{(|z|+|s|)^3}ds\||s|^{\delta-2}f(s)\|_{L^{\infty}(\mathbb{R})}\notag\\
     &\lesssim  \||s|^{\delta-2}f(s)\|_{L^{\infty}(\mathbb{R})}+ \int_{2|r|<|s|<\max\{2|r|,2d_1\}} |r|^{\delta}|s|^{-1-\delta}ds\||s|^{\delta-2}f(s)\|_{L^{\infty}(\mathbb{R})}\notag\\
     &\lesssim_{\delta}  \||s|^{\delta}f''(s)\|_{L^{\infty}(\mathbb{R})}+\||s|^{\delta-2}f(s)\|_{L^{\infty}(\mathbb{R})}\notag,
  \end{align}
  and
  \begin{align}
  &\frac{(|z|+|r|)^{\delta}}{|z|+|r-s|}|f'(s)|\Big|_{|s|=2|r|}+ \frac{(|z|+|r|)^{\delta}}{(|z|+|r-s|)^2}|f(s)|\Big|_{|s|=2|r|}\notag\\
    &\lesssim \frac{(|z|+|r|)^{\delta}}{|z|+|r|}|f'(|2r|)|+ \frac{(|z|+|r|)^{\delta}}{(|z|+|r|)^2}|f(|2r|)|\notag\\
    &\lesssim \||s|^{\delta-1}f'(s)\|_{L^{\infty}(\mathbb{R})}+\||s|^{\delta-2}f(s)\|_{L^{\infty}(\mathbb{R})}.\notag
  \end{align}
  Therefore, we obtain 
  \begin{equation}
     \|(|r|+|z|)^{\delta}\widetilde{\nabla}^2\textrm{Ex}f(r,z)\|_{L^{\infty}(\mathbb{R}_{-}^2)}\lesssim_{\delta}\||s|^{\delta}f''(s)\|_{L^{\infty}(\mathbb{R})}+\||s|^{\delta-1}f'(s)\|_{L^{\infty}(\mathbb{R})}+\||s|^{\delta-2}f(s)\|_{L^{\infty}(\mathbb{R})}.\label{est.nabla2Exf}
  \end{equation}
By taking $f(r)=\overline{(\eta-\zeta)}(r)$ and combining \eqref{est.bareta-barzeta}, \eqref{est.Exf}, \eqref{est.nablaExf}, and \eqref{est.nabla2Exf}, we obtain 
 \begin{align}
   \|\rho_0^{\delta+k-2}\widetilde{\nabla}^{k}\textrm{Ex}\overline{(\eta-\zeta)}(r,z)\|_{L^{\infty}(\mathbb{R}_{-}^2)}\lesssim_{\delta} \|(s-1)^{\delta}\zeta''(s)\|_{L^{\infty}((1,1+2d_1))},\label{est.Exbareta-barzeta}
  \end{align}
  where \[\rho_0^2=r^2+z^2,\quad \textrm{for}\quad (r,z)\in\mathbb{R}_{-}^2.\]
  
Now we choose a smooth cut-off function $\psi_{d_1}(r,z)\in C^{\infty}(\mathbb{R}^2)$ such that 
\[\psi(r,z)=1 \quad\textrm{for}\quad |(r-1)^2+(z-\zeta(1))^2|^{\frac{1}{2}}<3|\zeta'(1)|d_1,\] 
and 
\[\psi(r,z)=0\quad\textrm{for}\quad |(r-1)^2+(z-\zeta(1))^2|^{\frac{1}{2}}>4|\zeta'(1)|d_1.\]
Let 
\[\widetilde{E}(\bar{r},\bar{z})=\psi(\bar{r},\bar{z})\textrm{Ex}\overline{(\eta-\zeta)}(\bar{r}-1,\bar{z}-\eta(\bar{r})),\quad (\bar{r},\bar{z})\in K,\]
we then define the map
\begin{equation*}
    \begin{aligned}
    \mathcal{T}&:K\to \Omega, \\
    &(\bar{r},\bar{z})\mapsto (r,z)=\big(\bar{r},\bar{z}-\widetilde{E}(\bar{r},\bar{z})\big).
\end{aligned} 
\end{equation*}
We can verify that 
\[\mathcal{T}:\big(\bar{r},\eta(\bar{r})\big)\mapsto \big(r,\zeta(r)\big).\]
Moreover, by \eqref{est.Exbareta-barzeta} and taking $d_1$ sufficiently small, we obtain that
\begin{align}
|\partial_{\bar{z}}\widetilde{E}(\bar{r},\bar{z})|&=|\partial_{\bar{z}}\psi(\bar{r},\bar{z})\textrm{Ex}\overline{(\eta-\zeta)}(\bar{r}-1,\bar{z}-\eta(\bar{r}))+\psi(\bar{r},\bar{z})\partial_{\bar{z}}\textrm{Ex}\overline{(\eta-\zeta)}(\bar{r}-1,\bar{z}-\eta(\bar{r}))|\notag\\
&\lesssim_{\delta}d_1^{1-\delta}< 1/2,\notag
\end{align}
which implies that $\mathcal{T}:K \to \Omega$ is bijective. The transpose of the Jacobian matrix $J$ associated with $\mathcal{T}$ is 
\[ J^\top=\begin{pmatrix}
   1 & -\partial_{\bar{r}}\widetilde{E}\\
   0 & 1-\partial_{\bar{z}}\widetilde{E}
\end{pmatrix}.\]
Under this transformation, we obtain that 
\[\partial_{\bar{r}}=\partial_r-\partial_{\bar{r}}\widetilde{E}\partial_z,\]
\[\partial_{\bar{z}}=(1-\partial_{\bar{z}}\widetilde{E})\partial_z,\]
\begin{align}
 \partial_{\bar{r}}^2&=(\partial_r-\partial_{\bar{r}}\widetilde{E}\partial_z)^2\notag\\
 &=\partial_r^2+(\partial_{\bar{r}}\widetilde{E})^2\partial_z^2-2\partial_{\bar{r}}\widetilde{E}\partial_r\partial_z-\big((\partial_r-\partial_{\bar{r}}\widetilde{E}\partial_z)\partial_{\bar{r}}\widetilde{E}\big)\partial_z\notag\\
  &=\partial_r^2+(\partial_{\bar{r}}\widetilde{E})^2\partial_z^2-2\partial_{\bar{r}}\widetilde{E}\partial_r\partial_z-\partial_{\bar{r}}^2\widetilde{E}\partial_z\notag,
\end{align}
and 
\begin{align}
\partial_{\bar{z}}^2&=(1-\partial_{\bar{z}}\widetilde{E})\partial_z\big((1-\partial_{\bar{z}}\widetilde{E})\partial_z\big)\notag\\
&=(1-\partial_{\bar{z}}\widetilde{E})^2\partial_z^2+(1-\partial_{\bar{z}}\widetilde{E})\big(\partial_z(1-\partial_{\bar{z}}\widetilde{E})\big)\partial_z\notag\\
&=(1-\partial_{\bar{z}}\widetilde{E})^2\partial_z^2-\partial_{\bar{z}}^2\widetilde{E}\partial_z\notag.
\end{align}
After a straightforward computation, we obtain
\begin{equation} \partial_r=\partial_{\bar{r}}+\partial_{\bar{r}}\widetilde{E}\partial_z=\partial_{\bar{r}}+\frac{\partial_{\bar{r}}\widetilde{E}}{1-\partial_{\bar{z}}\widetilde{E}}\partial_{\bar{z}}=\partial_{\bar{r}}+\mathcal{B}_1,\label{mathcalB1}\end{equation}
\begin{equation} \partial_z=\frac{1}{1-\partial_{\bar{z}}\widetilde{E}}\partial_{\bar{z}}=\partial_{\bar{z}}+\mathcal{B}_2,\label{mathcalB2}\end{equation}
\begin{align}\partial_r^2&=\partial_{\bar{r}}^2+2\partial_{\bar{r}}\widetilde{E}\big(\partial_{\bar{r}}+\frac{\partial_{\bar{r}}\widetilde{E}}{1-\partial_{\bar{z}}\widetilde{E}}\partial_{\bar{z}}\big)\frac{\partial_{\bar{z}}}{1-\partial_{\bar{z}}\widetilde{E}}-\frac{(\partial_{\bar{r}}\widetilde{E})^2}{1+(\partial_{\bar{z}}\widetilde{E})^2}\big(\partial_{\bar{z}}^2+\frac{\partial_{\bar{z}}^2\widetilde{E}}{1-\partial_{\bar{z}}\widetilde{E}}\partial_{\bar{z}}\big)+\frac{\partial_{\bar{r}}^2\widetilde{E}}{1-\partial_{\bar{z}}\widetilde{E}}\partial_{\bar{z}}\notag\\
&=\partial_{\bar{r}}^2+\mathcal{B}_3,\label{mathcalB3}
\end{align}
and
\begin{equation}
    \partial_z^2=\frac{(1-\partial_{\bar{z}}\widetilde{E})\partial_{\bar{z}}^2+\partial_{\bar{z}}^2\widetilde{E}\partial_{\bar{z}}}{(1-\partial_{\bar{z}}\widetilde{E})^3}=\partial_{\bar{z}}^2+\mathcal{B}_4.\label{mathcalB4}\end{equation}
To simplify the notation, we denote the variables $\bar{r}$, $\bar{z}$ by $r$ and $z$. Under the mapping $\mathcal{T}$, \eqref{eq.w2.linear}-\eqref{eq.linear.u_ru_z2} becomes the following equations in $K$:
\begin{equation}
    \begin{cases}
         (\widetilde{\Delta}+r^{-1}\partial_r-r^{-2})(\chi_{d_1} u_r)+
\mathcal{B}_3(\chi_{d_1} u_r)+\mathcal{B}_4(\chi_{d_1} u_r)\\
         +r^{-1}\mathcal{B}_1(\chi_{d_1} u_r)
         -\partial_r(\chi_{d_1} q)-\mathcal{B}_1(\chi_{d_1} q)=\chi_{d_1}f_r+\bar{F}_1\quad \textrm{in} \quad K,\\[6pt]
     (\widetilde{\Delta}+r^{-1}\partial_r-r^{-2})(\chi_{d_1} w)+
      \mathcal{B}_3(\chi_{d_1} w)+
      \mathcal{B}_4(\chi_{d_1} w)\\
         +r^{-1}\mathcal{B}_1(\chi_{d_1} w)=\chi_{d_1}f_\theta+\bar{F}_2\quad \textrm{in} \quad K,\\[6pt]
         
         (\widetilde{\Delta}+r^{-1}\partial_r)(\chi_{d_1} u_z)
+\mathcal{B}_3(\chi_{d_1} u_z)+
      \mathcal{B}_4(\chi_{d_1} u_z)\\
         +r^{-1}\mathcal{B}_1(\chi_{d_1} u_z)
         -\partial_z(\chi_{d_1} q)-\mathcal{B}_2(\chi_{d_1} q)=\chi_{d_1}f_z+\bar{F}_3 \quad \textrm{in} \quad K,\\[6pt]
         
            (\partial_r+\mathcal{B}_1+r^{-1})(\chi_{d_1} u_r)+(\partial_z+\mathcal{B}_2)(\chi_{d_1} u_z)\\
            =u_r(\partial_r+\mathcal{B}_1)\chi_{d_1}+u_z(\partial_z+\mathcal{B}_2)\chi_{d_1} \quad \textrm{in} \quad K,\\[6pt]
            
                  \zeta'(\partial_r+\mathcal{B}_1-r^{-1})(\chi_{d_1}w)-(\partial_z+\mathcal{B}_2)(\chi_{d_1}w)=2\bar{a} r^{-2}\zeta'\chi_{d_1}+\bar{F}_4\quad \textrm{on} \quad \partial K_1,\\[6pt]
                  
    (\partial_r+\mathcal{B}_1)(\chi_{d_1} w)=\widetilde{\beta}_1 \chi_{d_1}w+w(\partial_r+\mathcal{B}_1)\chi_{d_1}  \quad \textrm{on} \quad \partial K_2,\\[6pt]
      \chi_{d_1}\widetilde{u}\cdot\widetilde{\nu}=(1+(\eta')^2)^{-\frac{1}{2}}(\zeta'-\eta')\chi_{d_1}u_r\quad \textrm{on} \quad \partial K_1, \\[6pt]
        \chi_{d_1}\widetilde{u}\cdot\widetilde{\nu}=0\quad \textrm{on} \quad \partial K_2, \\[6pt]
         \widetilde{\nu}^{\perp}S_{r,z}(\chi_{d_1} u,\chi_{d_1} q)\widetilde{\nu}+(1+(\eta')^2)^{-1}\bar{F}_6=(1+(\eta')^2)^{-1}(1+(\zeta')^2)\bar{F}_5\quad \textrm{on} \quad \partial K_1,\\[6pt]
             (\partial_r+\mathcal{B}_1)(\chi_{d_1} u_z)=\beta_2\chi_{d_1} u_z+u_z(\partial_r+\mathcal{B}_1)\chi_{d_1}\quad \textrm{on} \quad \partial K_2. \label{phi1.}
     \end{cases}
\end{equation}
Here $\widetilde{\nu}$ is the unit outward normal vector on $\partial K$, and $\widetilde{\nu}^{\perp}$ is the unit tangent vector oriented counterclockwise on $\partial K$. Under the transformation $\mathcal{T}$, $F_i$ is transformed into $\bar{F}_i$, for $1\leq i\leq5$. $\bar{F}_6$ a linear combination of the entries of $(\zeta'-\eta')\zeta'J^{-\top}\widetilde{\nabla}(\chi_{d_1}\widetilde{u})$, $(\zeta'-\eta')\eta'J^{-\top}\widetilde{\nabla}(\chi_{d_1}\widetilde{u})$, and $\widetilde{\nu}^{\perp}(J^{-\top}-I)\widetilde{\nabla}(\chi_{d_1} u)\widetilde{\nu}$. 

To estimate \eqref{phi1.}, we introduce the following two model systems,
\begin{equation}
    \begin{cases}
      \widetilde{\Delta}W=F\quad \textrm{in} \quad K,\\
                \partial_{\widetilde{\nu}}W=H\quad \textrm{on} \quad \partial K,\label{model1}
     \end{cases}
\end{equation}
and 
\begin{equation}
    \begin{cases}
         \widetilde{\Delta}U
         -\widetilde{\nabla} P=F\quad \textrm{in} \quad K,\\
         \partial_rU_r+\partial_zU_z=G\quad \textrm{in} \quad K,\\
     U\cdot\widetilde{\nu}=H_1\quad \textrm{on} \quad \partial K, \\
     \widetilde{\nu}^{\perp}S_{r,z}(U,P)\widetilde{\nu}=H_2\quad \textrm{on} \quad \partial K.\label{model2}\\
     \end{cases}
\end{equation}

To solve above two model systems, we use the pencil operators defined in \cite[(1.2.5) and (1.2.6)]{maz_i_a2010elliptic}. Let $L(\partial_r,\partial_z)$ and $B(\partial_r,\partial_z)$ be matrices of differential
operators
\[L_{i,j}(\partial_r,\partial_z)=\sum_{|\alpha|=s_i+t_j}a_{\alpha}^{i,j}D^{\alpha},\] 
\[B_{k,j}(\partial_r,\partial_z)=\sum_{|\alpha|=\mu_k+t_j}b_{\alpha}^{k,j}D^{\alpha},\]
respectively, with constant coefficients $i$, $j=1,...,\ell$ and $k=1,...,m$. Also assume that $L_{i,j}(\partial_r,\partial_z)=0$ if $s_i+t_j<0$, and $B_{k,j}(\partial_r,\partial_z)=0$ if $\mu_k+t_j<0$.
Here $s_i$, $t_j$, $\mu_k$ are integer numbers such that 
\[\max_{1\leq i\leq \ell}s_i\leq0,\quad t_j\geq0, \quad \sum_{1\leq i\leq\ell}(s_i+t_i)=2m.\]
Especially, for \eqref{model1}, $\ell=m=1$, $s_1=0$, $t_1=2$ and $\mu_1=-1$. For \eqref{model2}, $\ell=3$, $m=2$, $s_1=s_2=0$, $s_3=-1$, $t_1=t_2=2$, $t_3=1$, $\mu_1=-2$, and $\mu_2=-1$. 

To define the pencil operator, we first perform several transformations. Let $r=1+\rho\cos\varphi$, $z=\zeta(1)+\rho\sin\varphi$, $\varphi_0=\arctan(\zeta'(1))$, 
and set
\[\Omega^{\rho,\varphi}=\{(\rho,\varphi)|\rho>0,-\pi/2<\varphi<\varphi_0\}.\] 
For second-order scalar PDEs \begin{equation}
    \begin{cases}
        L(\partial_r,\partial_z)W=F \quad \textrm{in}\quad K,\\
      B(\partial_r,\partial_z)W
       =H\quad \textrm{on}\quad \partial K,\label{second-order scalar PDEs}
    \end{cases}
\end{equation}
we transform it to
\begin{equation}
    \begin{cases}
        \mathcal{L}(\partial_{\rho},\partial_{\varphi})\overline{W}=\overline{F} \quad \textrm{in}\quad \Omega^{\rho,\varphi},\\
      \mathcal{B}(\partial_{\rho},\partial_{\varphi})\overline{W}=\overline{H}\quad \textrm{on}\quad \partial\Omega^{\rho,\varphi}\backslash \{(\rho,\varphi)\mid \rho=0\},\notag
    \end{cases}
\end{equation} 
where $\overline{W}(\rho,\varphi)=W(r,z)$, $\overline{F}(\rho,\varphi)=F(r,z)$ and $\overline{H}(\rho,\varphi)=H(r,z)$. Now, if there exist $\mathscr{L}(\rho\partial_{\rho},\partial_{\varphi})$ and $\mathscr{B}(\rho\partial_{\rho},\partial_{\varphi})$ such that
\[\mathscr{L}(\rho\partial_{\rho},\partial_{\varphi})=\rho^{2}\mathcal{L}(\partial_{\rho},\partial_{\varphi}),\quad \mathscr{B}(\rho\partial_{\rho},\partial_{\varphi})=\rho^{\mu_1+2}\mathcal{B}(\partial_{\rho},\partial_{\varphi}),\]
then the pencil operator $\mathscr{A}(\lambda)$ associated with \eqref{second-order scalar PDEs} is defined by the operator to the following parameter-dependent boundary value problem:
\begin{equation}
    \begin{cases}
\mathscr{L}(\lambda+2,\partial_{\varphi})\mathcal{W}(\varphi)=\mathscr{F},~\textrm{on}~ 
-\pi/2<\varphi<\varphi_0,\\
\mathscr{B}(\lambda+2,\partial_{\varphi})\mathcal{W}(\varphi)=\mathscr{H},~\textrm{on}~ 
\varphi=\varphi_0~\textrm{and}~\varphi=-\pi/2.\notag
 \end{cases}
\end{equation} 
Analogously, for vector PDEs 
\begin{equation}
    \begin{cases}
        L(\partial_r,\partial_z)\begin{pmatrix}
            U_r\\
            U_z\\
            P
        \end{pmatrix}=\begin{pmatrix}
            F_r\\
            F_z\\
            G
        \end{pmatrix} \quad \textrm{in}\quad K,\\
      B(\partial_r,\partial_z)\begin{pmatrix}
            U_r\\
            U_z\\
            P
        \end{pmatrix}=\begin{pmatrix}
            H_1\\
            ...\\
            H_m
        \end{pmatrix}\quad \textrm{on}\quad \partial K,\label{vector PDEs}
    \end{cases}
\end{equation}
we transform it to
\begin{equation}
    \begin{cases}
        \mathcal{L}(\partial_{\rho},\partial_{\varphi})\begin{pmatrix}
            \overline{U}_{\rho}\\
            \overline{U}_{\varphi}\\
            \overline{P}
        \end{pmatrix}=\begin{pmatrix}
            \overline{F}_{\rho}\\
            \overline{F}_{\varphi}\\
           \overline{G}
        \end{pmatrix} \quad \textrm{in}\quad \Omega^{\rho,\varphi},\\
      \mathcal{B}(\partial_{\rho},\partial_{\varphi})\begin{pmatrix}
            \overline{U}_{\rho}\\
            \overline{U}_{\varphi}\\
            \overline{P}
        \end{pmatrix}=\begin{pmatrix}
            \overline{H}_1\\
            ...\\
            \overline{H}_m
        \end{pmatrix}\quad \textrm{on}\quad \partial\Omega^{\rho,\varphi}\backslash \{(\rho,\varphi)\mid \rho=0\},
    \end{cases}\notag
\end{equation}
where \[\overline{U}(\rho,\varphi)=\overline{U}_{\rho}(\rho,\varphi)e_{\rho}+\overline{U}_{\varphi}(\rho,\varphi)e_{\varphi}=U_r(r,z)e_r+U_z(r,z)e_z,\] 
\[\overline{F}(\rho,\varphi)=\overline{F}_{\rho}(\rho,\varphi)e_{\rho}+\overline{F}_{\varphi}(\rho,\varphi)e_{\varphi}=F_r(r,z)e_r+F_z(r,z)e_z,\] 
$\overline{P}(\rho,\varphi)=P(r,z)$, $\overline{G}(\rho,\varphi)=G(r,z)$ and $\overline{H}_i(\rho,\varphi)=H_i(r,z)$. 
If there exist $\mathscr{L}_{i,j}(\rho\partial_{\rho},\partial_{\varphi})$ and $\mathscr{B}_{k,j}(\rho\partial_{\rho},\partial_{\varphi})$ such that
\[\mathscr{L}_{i,j}(\rho\partial_{\rho},\partial_{\varphi})=\rho^{s_i+t_j}\mathcal{L}_{i,j}(\partial_{\rho},\partial_{\varphi}),\quad \mathscr{B}_{k,j}(\rho\partial_{\rho},\partial_{\varphi})=\rho^{\mu_k+t_j}\mathcal{B}_{k,j}(\partial_{\rho},\partial_{\varphi}),\]
then the pencil operator $\mathscr{A}(\lambda)$ associated with \eqref{vector PDEs} is defined by the operator to the following parameter-dependent boundary value problem:
\begin{equation}
    \begin{cases}
\sum_{1\leq j\leq 3}\mathscr{L}_{i,j}(\lambda+t_j,\partial_{\varphi})\mathcal{U}_j(\varphi)=\mathscr{F}_i,~\textrm{on}~ 
-\pi/2<\varphi<\varphi_0,~\textrm{for any}~ 1\leq i\leq 3,\\
\sum_{1\leq j\leq 3}\mathscr{B}_{k,j}(\lambda+t_j,\partial_{\varphi})\mathcal{U}_j(\varphi)=\mathscr{H}_k,~\textrm{on}~ 
\varphi=\varphi_0~\textrm{and}~\varphi=-\pi/2,~\textrm{for any}~ 1\leq k\leq m.
   \end{cases}\notag
\end{equation}

We now return to obtain the pencil operators associated with the model systems \eqref{model1} and \eqref{model2}. Under the transformation, the model equations \eqref{model1} can be rewritten as
\begin{equation}
    \begin{cases}
    \rho^{-2}\big((\rho\partial_{\rho})^2+\partial_{\varphi}^2 \big)\overline{W}(\rho,\varphi)= \overline{F}(\rho,\varphi)\quad \textrm{in} \quad \Omega^{\rho,\varphi},\\
                \rho^{-1}\partial_{\varphi}\overline{W}(\rho,\varphi_0)= \overline{H}(\rho,\varphi_0)\quad \textrm{on} \quad \rho>0,\\
  \rho^{-1}\partial_{\varphi}\overline{W}(\rho,-\pi/2)= \overline{H}(\rho,-\pi/2)\quad \textrm{on} \quad \rho>0.\label{model1.}
     \end{cases}
\end{equation}
Then by the definition above, the pencil operator $\mathscr{A}_1(\lambda)$ associated with \eqref{model1} is the operator of the following parameter-dependent boundary value problem:
\begin{equation}
    \begin{cases}
     \big((\lambda+2)^2+\partial_{\varphi}^2 \big)\mathcal{W}(\varphi)=\mathcal{F}(\varphi)\quad \textrm{in} \quad-\pi/2<\varphi<\varphi_0,\\
                \partial_{\varphi}\mathcal{W}(\varphi_0)= \mathcal{H}(\varphi_0),\\
  \partial_{\varphi}\mathcal{W}(-\pi/2)=\mathcal{H}(-\pi/2). \label{pencil1}
     \end{cases}
\end{equation} 
We can check that the spectrum of the pencil operator $\mathscr{A}_1$ consists of the eigenvalues
\begin{equation}
\lambda_j=-2+j\pi (\varphi_0+\pi/2)^{-1},\textrm{ for any } j\in\mathbb{Z}.\notag
\end{equation}
For model equations \eqref{model2}, after a straightforward computation, we can verify that
\begin{equation}
    \partial_rU_z+\partial_zU_r=\big(\sin(2\varphi)(\partial_{\rho}-\rho^{-1})+\cos(2\varphi)\rho^{-1}\partial_{\varphi}\big)\overline{U}_{\rho}-\big(\sin(2\varphi)\rho^{-1}\partial_{\varphi}+\cos(2\varphi)(\rho^{-1}-\partial_{\rho})\big)\overline{U}_{\varphi},\label{partialrUz+partialzUr}
\end{equation}
and
\begin{equation}
    \partial_rU_r-\partial_zU_z=\big(\cos(2\varphi)(\partial_{\rho}-\rho^{-1})-\sin(2\varphi)\rho^{-1}\partial_{\varphi}\big)\overline{U}_{\rho}+\big(\sin(2\varphi)(\rho^{-1}-\partial_{\rho})+\cos(2\varphi)\rho^{-1}\partial_{\varphi}\big)\overline{U}_{\varphi}. \label{partialrUr-partialzUz}
\end{equation}
Combining \eqref{partialrUz+partialzUr}, \eqref{partialrUr-partialzUz} and $\varphi_0=\arctan(\zeta'(1))$, we obtain that
\begin{align}
    \widetilde{\nu}^{\perp}S_{r,z}(U,P)\widetilde{\nu}\big|_{\partial K_1}&=\frac{(-1,-\tan(\varphi_0))}{\sqrt{1+\tan^2(\varphi_0)}}S_{r,z}(U,P)\frac{(-\tan(\varphi_0),1)^\top}{{\sqrt{1+\tan^2(\varphi_0)}}}\notag\\
    &=2\cos^2(\varphi_0)\tan(\varphi_0)(\partial_rU_r-\partial_zU_z)+\cos^2(\varphi_0)(\tan^2(\varphi_0)-1)(\partial_rU_z+\partial_zU_r)\notag\\
    &=\sin(2\varphi_0)(\partial_rU_r-\partial_zU_z)-\cos(2\varphi_0)(\partial_rU_z+\partial_zU_r)\notag\\
    &=-\rho^{-1}\partial_{\varphi}\overline{U}_{\rho}+(\rho^{-1}-\partial_{\rho})\overline{U}_{\varphi}.\notag
\end{align}
The remaining terms in \eqref{model2} can be computed similarly; see also \cite[page 395]{maz_i_a2010elliptic}. Thus, the model systems \eqref{model2} can be rewritten as 
\begin{equation}
    \begin{cases}
  \mathcal{L}\begin{pmatrix}
            \overline{U}_{\rho}(\rho,\varphi)\\
           \overline{U}_{\varphi}(\rho,\varphi)\\
            \overline{P}(\rho,\varphi)
        \end{pmatrix}=\begin{pmatrix}
            \overline{F}_{\rho}(\rho,\varphi)\\
           \overline{F}_{\varphi}(\rho,\varphi)\\
            \overline{G}(\rho,\varphi)
            \end{pmatrix}\quad \textrm{in} \quad \Omega^{\rho,\varphi},\\
          \mathcal{B}\begin{pmatrix}
            \overline{U}_{\rho}(\rho,\varphi)\\
           \overline{U}_{\varphi}(\rho,\varphi)\\
            \overline{P}(\rho,\varphi)
        \end{pmatrix}=\begin{pmatrix}
            \overline{H}_1(\rho,\varphi)\\
           \overline{H}_2(\rho,\varphi)
            \end{pmatrix}\quad \textrm{on}\quad \partial\Omega^{\rho,\varphi}\backslash \{(\rho,\varphi)\mid \rho=0\},
         \end{cases}
\end{equation}
with
\begin{equation}
\mathcal{L}= \begin{pmatrix}
    \rho^{-2}\big((\rho\partial_{\rho})^2+\partial_{\varphi}^2-1\big)& -2\rho^{-2}\partial_{\varphi}&-\partial_{\rho} \\
    2\rho^{-2}\partial_{\varphi} &\rho^{-2}\big((\rho\partial_{\rho})^2+\partial_{\varphi}^2-1\big)&-\rho^{-1}\partial_{\varphi}\\
    \rho^{-1}(\rho\partial_{\rho}+1)&\rho^{-1}\partial_{\varphi}&0
      \end{pmatrix},\notag
\end{equation}
and 
\begin{equation}
\mathcal{B}= \begin{pmatrix}
    0& 1&0 \\
    -\rho^{-1}\partial_{\varphi} &\rho^{-1}-\partial_{\rho}&0
      \end{pmatrix}.\notag
\end{equation}
Thus, the pencil operator $\mathscr{A}_2(\lambda)$ associated with \eqref{model2} is defined by the following parameter-dependent boundary value problem:
\begin{equation}
    \begin{cases}
        \mathscr{L} \begin{pmatrix}
            \mathcal{U}_{\rho}(\varphi)\\
            \mathcal{U}_{\varphi}(\varphi)\\
            \mathcal{P}(\varphi)
        \end{pmatrix}=\begin{pmatrix}
            \mathcal{F}_{\rho}(\varphi)\\
            \mathcal{F}_{\varphi}(\varphi)\\
            \mathcal{G}(\varphi)
        \end{pmatrix}\quad \textrm{in} \quad  -\pi/2<\varphi<\varphi_0,\\
        \mathscr{B}\begin{pmatrix}
            \mathcal{U}_{\rho}(\varphi)\\
           \mathcal{U}_{\varphi}(\varphi)\\
            \mathcal{P}(\varphi)
        \end{pmatrix}=\begin{pmatrix}
            \mathcal{H}_1(\varphi)\\
          \mathcal{H}_2(\varphi)
            \end{pmatrix}\quad \textrm{on}\quad \varphi=\varphi_0\quad \textrm{and}\quad\varphi=-\pi/2,
         \end{cases}\notag
\end{equation}
with
\begin{equation}
\mathscr{L}= \begin{pmatrix}
    (\lambda+2)^2+\partial_{\varphi}^2-1& -2\partial_{\varphi}&-\lambda-1 \\
    2\partial_{\varphi} &(\lambda+2)^2+\partial_{\varphi}^2-1&-\partial_{\varphi}\\
    \lambda+3&\partial_{\varphi}&0
      \end{pmatrix},
\end{equation}
and 
\begin{equation}
\mathscr{B}= \begin{pmatrix}
    0& 1&0 \\
    -\partial_{\varphi} &-1-\lambda&0
      \end{pmatrix}.\notag
\end{equation}
We can check that (also see \cite[page 397, (8)]{maz_i_a2010elliptic} or \cite[page 1474]{guo2023stability}) the spectrum of the pencil operator $\mathscr{A}_2$ consists of the eigenvalues $\lambda_j$ satisfying that
\begin{equation}
\lambda_j+2=\pm1+j\pi (\varphi_0+\pi/2)^{-1},\textrm{ for any } j\in\mathbb{Z}.   \notag 
\end{equation}
It should be emphasized that the $\lambda$ in \cite[(9,3,5) and page 397, (8)]{maz_i_a2010elliptic} differs from that in \cite[(1.2.5) and (1.2.6)]{maz_i_a2010elliptic} by a shift of 2; namely,
\[\lambda_{\textrm{in}\,(9.3.5)}=\lambda_{\textrm{in}\,(1.2.5)}+2\]
Throughout this paper, we follow the definition in \cite[(1.2.5) and (1.2.6)]{maz_i_a2010elliptic}. Consequently, the eigenvalues $\lambda_j$ in our work are shifted by 2 compared with those in \cite[page 397, (8)]{maz_i_a2010elliptic} and \cite[page 1474]{guo2023stability}.\vspace{5pt}

Let $1\leq p<\infty$, $\rho^2=(r-1)^2+(z-\zeta(1))^2$, and open domain $\mathcal{D}\subset \mathbb{R}^2$. We define
\begin{equation}
    V_{\delta,\zeta(1)}^{k,p}(\mathcal{D})=\overline{C_c^{\infty}(\overline{\mathcal{D}}\backslash\{(1,\zeta(1))\})}^{\|\cdot\|_{V_{\delta}^{k,p}(\mathcal{D})}},
\end{equation}
with the norm
\begin{equation}
    \|u\|_{V_{\delta,\zeta(1)}^{k,p}(\mathcal{D})}=\sum_{|\alpha|\leq k}\Big(\int_{\mathcal{D}}\rho^{(\delta+\alpha-k)p}|D^\alpha u|^p drdz\Big)^{\frac{1}{p}},\quad \alpha\in\mathbb{N}^2.
\end{equation}
Here $D^{\alpha}u=\partial_r^{\alpha_1}\partial_z^{\alpha_2}$ for $\alpha=(\alpha_1,\alpha_2)$. The same definition holds for $V_{\delta,\zeta(1)}^{k,\infty}(\mathcal{D})$, with norm replaced by 
\begin{equation}
    \|u\|_{V_{\delta,\zeta(1)}^{k,\infty}(\mathcal{D})}=\sum_{|\alpha|\leq k}\|\rho^{(\delta+\alpha-k)}D^\alpha u\|_{L^{\infty}(\mathcal{D})},\quad \alpha\in\mathbb{N}^2.
\end{equation}
The space of the traces of functions from $V_{\delta,\zeta(1)}^{k,p}(\mathcal{D})$ on $\partial \mathcal{D}$ is denoted by $V_{\delta,\zeta(1)}^{k-1/p,p}(\partial \mathcal{D})$. The norm in this space is defined as
\begin{equation}
    \|u\|_{V_{\delta,\zeta(1)}^{k-1/p,p}(\partial \mathcal{D})}=\inf \{ \|v\|_{V_{\delta}^{k,p}(\mathcal{D})} \mid v=u \textrm{ on } \partial \mathcal{D}\backslash \{(1,\zeta(1))\} \textrm{ and } v\in V_{\delta,\zeta(1)}^{k,p}(\mathcal{D}) \}.
\end{equation}
To simplify the notation, we denote $V_{\delta,\zeta(1)}^{k,p}$ by $V_{\delta}^{k,p}$, unless stated otherwise. Referring to \cite[Theorem 1.2.5 and 1.2.6]{maz_i_a2010elliptic} or \cite[Theorem 6.1.1 and 8.2.1]{kozlov1997elliptic}, the following propositions holds.
\begin{prop}\label{scalarmodel.prop}
    Let $\mathscr{A}_1(\lambda)$ denote the pencil operator associated with the model equations \eqref{model1}, and $1<p<\infty$. Assume that $F\in V_{\delta}^{0,p}(K)$ and $H\in V_{\delta}^{1-1/p,p}(\partial K)$ in \eqref{model1}, for some $\delta\in\mathbb{R}$. Suppose that the line $\textrm{Re}(\lambda)=-\delta-2/p$ does not contain eigenvalues of $\mathscr{A}_1(\lambda)$. Then there exists a unique solution $W\in V_{\delta}^{2,p}(K)$ of \eqref{model1}, such that
\begin{equation}
    \|W\|_{V_{\delta}^{2,p}(K)}\lesssim_{\delta} \|F\|_{V_{\delta}^{0,p}(K)}+\|H\|_{V_{\delta}^{1-1/p,p}(\partial K)}.
\end{equation}
\end{prop}
\begin{prop}\label{vectormodel.prop} Let $\mathscr{A}_2(\lambda)$ denote the pencil operator associated with the model equations \eqref{model2}, and $1<p<\infty$. Assume that $F\in V_{\delta}^{0,p}(K)$, $G\in V_{\delta}^{1,p}(K)$, $H_1\in V_{\delta}^{2-1/p,p}(\partial K)$, and $H_2\in V_{\delta}^{1-1/p,p}(\partial K)$ in \eqref{model2}, for some $\delta\in\mathbb{R}$. Suppose that the line $\textrm{Re}(\lambda)=-\delta-2/p$ does not contain eigenvalues of $\mathscr{A}_2(\lambda)$. Then there exists a unique solution $(U,P)\in V_{\delta}^{2,p}(K)\times V_{\delta}^{1,p}(K)$ of \eqref{model2}, such that
\begin{equation}
     \|V\|_{V_{\delta}^{2,p}(K)}+\|P\|_{V_{\delta}^{1,p}(K)}\lesssim_{\delta} \|F\|_{V_{\delta}^{0,p}(K)}+\|G\|_{V_{\delta}^{1,p}(K)}+\|H_1\|_{V_{\delta}^{2-1/p,p}(\partial K)}+\|H_2\|_{V_{\delta}^{1-1/p,p}(\partial K)}.
\end{equation}
\end{prop}
Moreover, we have the following embedding proposition.
\begin{prop}\label{embedding.prop} (i) For any $k\in \mathbb{Z}_{+}$ and $\delta\in\mathbb{R}$, we have $V_{\delta}^{k,2}(K) \hookrightarrow V_{\delta-2/p}^{k-1,p}(K)$ with $2\leq p<\infty$. Especially, for $k\geq 2$, we have $V_{\delta}^{k,2}(K) \hookrightarrow V_{\delta-1}^{k-2,\infty}(K)$.\\
(ii) For any $k\in \mathbb{Z}_{+}$ and $\delta\in\mathbb{R}$, we have $V_{\delta}^{k,p}(K) \hookrightarrow V_{\delta-1+2/p}^{k-1,\infty}(K)$ with $2< p<\infty$.
\end{prop}
\begin{proof}
Let $r=1+\rho\cos\varphi$, $z=\zeta(1)+\rho\sin\varphi$, and $\rho=e^t$. For any $u(r,z)\in V_{\delta}^{k,2}(K)$, we have $e^{(\delta-k+1)t}v(t,\varphi)\in W^{k,2}(\Omega^{t,\varphi})$, where $v(t,\varphi)=u(r,z)$ and
\[\Omega^{t,\varphi}=\{(t,\varphi)\mid t\in\mathbb{R},\, -\pi/2<\varphi<\arctan(\zeta(1)')\}.\]
By classical embedding theory, we obtain that 
\[e^{(\delta-k+1)t}v(t,\varphi)\in W^{k-1,p}(\Omega^{t,\varphi}),\]
for any $2\leq p<\infty$. When $k\geq 2$, by using classical embedding theory again, we obtain that
\[e^{(\delta-k+1)t}v(t,\varphi)\in W^{k-2,\infty}(\Omega^{t,\varphi}),\]
which implies that $u\in V_{\delta-1}^{k-2,\infty}(K)$.
For general $k\in\mathbb{Z}_{+}$, let $\alpha=(\alpha_1,\alpha_2)\in\mathbb{N}^2$ and $|\alpha|\leq k-1$, we obtain that
\begin{align}
   \Big(\int_{K} \rho^{p(\delta-k+1+|\alpha|)-2}|D^{\alpha} u(r,z)|^p drdz\Big)^{\frac{1}{p}}&\lesssim \Big(\sum_{|\gamma|=|\alpha|}\int_{\Omega^{t,\varphi}} e^{p(\delta-k+1)t}|\partial_t^{\gamma_1}\partial_{\varphi}^{\gamma_2}v(t,\varphi)|^p dtd\varphi\Big)^{\frac{1}{p}}\notag\\
   &\lesssim \|e^{(\delta-k+1)t}v\|_{W^{k-1,p}(\Omega^{t,\varphi})},
\end{align}
where $\gamma=(\gamma_1,\gamma_2)\in\mathbb{N}^2$. This implies that $u\in V_{\delta-2/p}^{k-1,p}(K)$. The proof for (ii) is analogous, and is therefore omitted here.   
\end{proof}

We now derive the estimates in \eqref{phi1.} by using Proposition 3.1 and 3.2. Since the lower-order terms on the left-hand side in \eqref{phi1.} belong to $L^2(\textrm{supp}\chi_{d_1}\cap K)$, we move them to the right-hand side and regard them as given data. Noticing $\partial_r(\chi_{d_1} u_z)=\widetilde{\nu}^{\perp}S_{r,z}(\chi_{d_1}\widetilde{u},\chi_{d_1} q)\widetilde{\nu}$ on $\partial K_1$, we obtain 
\begin{equation}
    \begin{cases}
         \widetilde{\Delta}U_r+
\mathcal{B}_3U_r+\mathcal{B}_4U_r
         -(\partial_r+\mathcal{B}_1)P\\
         =-(r^{-1}\partial_r+r^{-1}\mathcal{B}_1-r^{-2})(\chi_{d_1} u_r)+\chi_{d_1}f_r+\bar{F}_1\quad \textrm{in} \quad K,\\[6pt]
         
     \widetilde{\Delta}W+
\mathcal{B}_3W+\mathcal{B}_4W\\
         =-(r^{-1}\partial_r+r^{-1}\mathcal{B}_1-r^{-2})(\chi_{d_1}w)+\chi_{d_1}f_\theta+\bar{F}_2\quad \textrm{in} \quad K,\\[6pt]
         
         \widetilde{\Delta}U_z+
\mathcal{B}_3U_z+\mathcal{B}_4U_z
         -(\partial_z+\mathcal{B}_2)P\\
         =-(r^{-1}\partial_r+r^{-1}\mathcal{B}_1-r^{-2})(\chi_{d_1} u_z)+\chi_{d_1}f_z+\bar{F}_3 \quad \textrm{in} \quad K,\\[6pt]
         
            (\partial_r+\mathcal{B}_1)U_r+(\partial_z+\mathcal{B}_2)U_z
            \\=-r^{-1}\chi_{d_1}u_r+u_r(\partial_r+\mathcal{B}_1)\chi_{d_1}+u_z(\partial_z+\mathcal{B}_2)\chi_{d_1} \quad \textrm{in} \quad K,\\[6pt]
            
                  \zeta'(\partial_r+\mathcal{B}_1)W-(\partial_z+\mathcal{B}_2)W=r^{-1}\zeta'\chi_{d_1}w+2\bar{a} r^{-2}\zeta'\chi_{d_1}+\bar{F}_4\quad \textrm{on} \quad \partial K_1,\\[6pt]
                  
    (\partial_r+\mathcal{B}_1)W=\widetilde{\beta}_1 \chi_{d_1}w+w(\partial_r+\mathcal{B}_1)\chi_{d_1}  \quad \textrm{on} \quad \partial K_2,\\[6pt]
      U\cdot\widetilde{\nu}=(1+(\eta')^2)^{-\frac{1}{2}}(\zeta'-\eta')U_r\quad \textrm{on} \quad \partial K_1, \\[6pt]
       U\cdot\widetilde{\nu}=0\quad \textrm{on} \quad \partial K_2, \\[6pt]
         \widetilde{\nu}^{\perp}S_{r,z}(U,P)\widetilde{\nu}+(1+(\eta')^2)^{-1}\bar{F}_6(U)=(1+(\eta')^2)^{-1}(1+(\zeta')^2)\bar{F}_5\quad \textrm{on} \quad \partial K_1,\\[6pt]
              \widetilde{\nu}^{\perp}S_{r,z}(U,P)\widetilde{\nu}+\mathcal{B}_1U_z=\beta_2\chi_{d_1} u_z+u_z(\partial_r+\mathcal{B}_1)\chi_{d_1}\quad \textrm{on} \quad \partial K_2. \label{phi1..}
     \end{cases}
\end{equation}
Here $\bar{F}_6(U)$ is the same linear polynomial as $\bar{F}_6$, with $\chi_{d_1} u$ replaced by $U$. 

We compute the perturbation terms to construct the solution $(U,W,P)$ by iteration process. Let $V=U_re_r+We_{\theta}+U_ze_z$. To close the iteration later, we assume that $2<p<\infty$ and $1-\frac{2}{p}<\delta<1$. We recall that
\begin{align}\partial_r\widetilde{E}(r,z)
&=\partial_r\psi(r,z)\textrm{Ex}\overline{(\eta-\zeta)}\big|_{(r-1,z-\eta(r))}+\psi(r,z)\partial_r\textrm{Ex}\overline{(\eta-\zeta)}\big|_{(r-1,z-\eta(r))}\notag\\
&-\psi(r,z)\eta'(r)\partial_z\textrm{Ex}\overline{(\eta-\zeta)}\big|_{(r-1,z-\eta(r))},\notag\end{align}

\[\partial_z\widetilde{E}(r,z)=\partial_z\psi(r,z)\textrm{Ex}\overline{(\eta-\zeta)}\big|_{(r-1,z-\eta(r))}+\psi(r,z)\partial_z\textrm{Ex}\overline{(\eta-\zeta)}\big|_{(r-1,z-\eta(r))},\]

\begin{align}
\partial_z\partial_r\widetilde{E}(r,z)
&=\partial_z\partial_r\psi(r,z)\textrm{Ex}\overline{(\eta-\zeta)}\big|_{(r-1,z-\eta(r))}+\partial_r\psi(r,z)\partial_z\textrm{Ex}\overline{(\eta-\zeta)}\big|_{(r-1,z-\eta(r))}\notag\\
&+\partial_z\psi(r,z)\partial_r\textrm{Ex}\overline{(\eta-\zeta)}\big|_{(r-1,z-\eta(r))}+\psi(r,z)\partial_z\partial_r\textrm{Ex}\overline{(\eta-\zeta)}\big|_{(r-1,z-\eta(r))}\notag\\
&-\partial_z\psi(r,z)\eta'(r)\partial_z\textrm{Ex}\overline{(\eta-\zeta)}\big|_{(r-1,z-\eta(r))}-\psi(r,z)\eta'(r)\partial_z^2\textrm{Ex}\overline{(\eta-\zeta)}\big|_{(r-1,z-\eta(r))},\notag\end{align}
\begin{align}\partial_r^2\widetilde{E}(r,z)
&=\partial_r^2\psi(r,z)\textrm{Ex}\overline{(\eta-\zeta)}\big|_{(r-1,z-\eta(r))}+2\partial_r\psi(r,z)\partial_r\textrm{Ex}\overline{(\eta-\zeta)}\big|_{(r-1,z-\eta(r))}\notag\\
&-2\partial_r\psi(r,z)\eta'(r)\partial_z\textrm{Ex}\overline{(\eta-\zeta)}\big|_{(r-1,z-\eta(r))}+\psi(r,z)\partial_r^2\textrm{Ex}\overline{(\eta-\zeta)}\big|_{(r-1,z-\eta(r))}\notag\\
&-2\psi(r,z)\eta'(r)\partial_z\partial_r\textrm{Ex}\overline{(\eta-\zeta)}\big|_{(r-1,z-\eta(r))}+\psi(r,z)|\eta'(r)|^2\partial_z^2\textrm{Ex}\overline{(\eta-\zeta)}\big|_{(r-1,z-\eta(r))}\notag,\end{align}
and
\begin{align}\partial_z^2\widetilde{E}(r,z)
&=\partial_z^2\psi(r,z)\textrm{Ex}\overline{(\eta-\zeta)}\big|_{(r-1,z-\eta(r))}+2\partial_z\psi(r,z)\partial_z\textrm{Ex}\overline{(\eta-\zeta)}\big|_{(r-1,z-\eta(r))}\notag\\
&+\psi(r,z)\partial_z^2\textrm{Ex}\overline{(\eta-\zeta)}\big|_{(r-1,z-\eta(r))}.\notag\end{align}
By using \eqref{est.Exbareta-barzeta} and the inequality
\begin{equation}
|r-1|^2+|z-\eta(r)|^2\lesssim_{\zeta'(1)} |r-1|^2+|z-\zeta(1)|^2\lesssim_{\zeta'(1)} |r-1|^2+|z-\eta(r)|^2,\label{rho<rho<rho}\end{equation} we obtain that 
\begin{equation}
   \|\rho^{\delta-2}\widetilde{E}\|_{L^{\infty}(K)}+\|\rho^{\delta-1}\widetilde{\nabla}\widetilde{E}\|_{L^{\infty}(K)}+\|\rho^{\delta}\widetilde{\nabla}^2\widetilde{E}\|_{L^{\infty}(K)}\lesssim_{\delta}  \||s-1|^{\delta}\zeta''(s)\|_{L^{\infty}((1,1+2d_1))}, \label{est.E.prop}
  \end{equation}
with 
\[\rho^2=|r-1|^2+|z-\zeta(1)|^2.\]
To show \eqref{rho<rho<rho}, we consider
\[
\lambda_1\leq \frac{c^2+(x-ck)^2}{c^2+x^2}
=
\frac{
\begin{pmatrix}
c & x
\end{pmatrix}
A
\begin{pmatrix}
c\\
x
\end{pmatrix}
}{c^2+x^2
}\leq \lambda_2,
\]
where
\[
A=
\begin{pmatrix}
1+k^2 & -k\\
-k & 1
\end{pmatrix},
\]
and $\lambda_1<\lambda_2$ are two eigenvalues of $A$. The characteristic polynomial of \(A\) is
\[
\det(A-\lambda I)
=
(1+k^2-\lambda)(1-\lambda)-k^2=\lambda^2-(k^2+2)\lambda+1.
\]
Consequently,
\[
\lambda_1
=
\frac{k^2+2-|k|\sqrt{k^2+4}}{2}>0,\quad
\lambda_2=
\frac{k^2+2+ |k|\sqrt{k^2+4}}{2}>0.
\]
Therefore, by taking $c=r-1$, $x=z-\zeta(1)$, and $k=\zeta'(1)$, we obtain the inequality \eqref{rho<rho<rho}.
Then by combining \eqref{est.E.prop} and \eqref{mathcalB1} - \eqref{mathcalB4}, we can summarize that all the perturbation terms in domain $K$ can be handled as
\begin{align}
&\|\widetilde{\nabla}^2\widetilde{E}\otimes\widetilde{\nabla}V\|_{V_{\delta}^{0,p}(K)}+\|\widetilde{\nabla}\widetilde{E}\otimes\widetilde{\nabla}^2V\|_{V_{\delta}^{0,p}(K)}
\notag\\
&\lesssim \Big(\int_{K\cap\textrm{supp}\psi}\rho^{p\delta}|\widetilde{\nabla}^2\widetilde{E}
|^p|\widetilde{\nabla}V|^pdrdz\Big)^{\frac{1}{p}}+\Big(\int_{K\cap\textrm{supp}\psi}\rho^{p\delta}|\widetilde{\nabla}\widetilde{E}
|^p|\widetilde{\nabla}^2V|^pdrdz\Big)^{\frac{1}{p}}\notag\\
&\lesssim d_1^{1-\delta}(\|\rho^{\delta}\widetilde{\nabla}^2\widetilde{E}\|_{L^{\infty}(K)}+\|\rho^{\delta-1}\widetilde{\nabla}\widetilde{E}\|_{L^{\infty}(K)})\|V\|_{V_{\delta}^{2,p}(K)}\notag\\
&\lesssim_{\delta} d_1^{1-\delta}\|(r-1)^{\delta}\zeta''\|_{L^{\infty}((1,1+2d_1))}\|V\|_{V_{\delta}^{2,p}(K)}, \label{est.p.Perturbation in K}
\end{align}
and 
\begin{align}
&\|\widetilde{\nabla}^2\widetilde{E}\otimes\widetilde{\nabla}V\|_{V_{\delta}^{0,2}(K)}+\|\widetilde{\nabla}\widetilde{E}\otimes\widetilde{\nabla}^2V\|_{V_{\delta}^{0,2}(K)}
\notag\\
&\lesssim \Big(\int_{K\cap\textrm{supp}\psi}\rho^{2\delta}|\widetilde{\nabla}^2\widetilde{E}
|^2|\widetilde{\nabla}V|^2drdz\Big)^{\frac{1}{2}}+\Big(\int_{K\cap\textrm{supp}\psi}\rho^{2\delta}|\widetilde{\nabla}\widetilde{E}
|^2|\widetilde{\nabla}^2V|^2drdz\Big)^{\frac{1}{2}}\notag\\
&\lesssim_{\delta} d_1^{1-\delta}\|(r-1)^{\delta}\zeta''\|_{L^{\infty}((1,1+2d_1))}\|V\|_{V_{\delta}^{2,2}(K)}. \label{est.2.Perturbation in K}
\end{align}

To estimate the perturbation terms in the boundary condition, we need to consider the extension again. We assume that $(r-1)^{\delta}(\zeta'-\eta')\in W^{2-1/p,p}((1,1+2d_1))$, and extend $\zeta'-\eta'$ as 
\begin{equation}
\overline{(\zeta'-\eta')}(r)=
\begin{cases}
   \zeta'(r+1)-\eta'(r+1),\quad r>0, \\
   -\zeta'(-r+1)+\eta'(-r+1),\quad r<0.
\end{cases}
\end{equation}
We denote
\[
    E(r,z)=\textrm{Ex}f_1(r-1,z-\eta(r)), \quad (r,z)\in K
\]
where 
\[
\varphi_0=\arctan(\zeta'(1)),\quad \varphi'=\frac{\pi}{2\varphi_0+\pi}(\varphi+\frac{\pi}{2}),
\]
and
\[ f_1(r)=|\cos(\varphi_0)|^{-\delta}|r|^{\delta}\overline{(\zeta'-\eta')}(r),\quad r\in\mathbb{R}. \]
It can be verified that $\rho^{-\delta}\sin(\varphi')\psi(r,z)E(r,z)$ is an extension of $\zeta'-\eta'$ compact in $K$, and is 0 on $\partial K_2$. By the classical elliptic theory, we have
\begin{equation}
    \|\textrm{Ex}f\|_{W^{2,p}(\mathbb{R}_{-}^2)}\lesssim_p\|f\|_{W^{2-1/p,p}(\mathbb{R})}.\notag
\end{equation}
Thus, we obtain 
\begin{equation}
\|\widetilde{\nabla}E\|_{L^{\infty}(K)}\lesssim_p\|E\|_{W^{2,p}(K)}\lesssim_p \|(r-1)^{\delta}(\zeta'-\eta')\|_{W^{2-1/p,p}((1,1+2d_1))}.    \label{EW2p}
\end{equation}
Moreover, 
\begin{align}
    |\textrm{Ex}f_1(r,z)|&\lesssim \int_{\mathbb{R}} \frac{|z|}{z^2+(r-s)^2} |f_1(s)| ds \notag\\
    &\lesssim \int_{|s|>2|r|} \frac{|z|^{\delta}|z^{-1}s|^{\delta}}{1+z^{-2}(r-s)^2} d(z^{-1}s)\|\zeta'-\eta'\|_{L^{\infty}((1,1+2d_1))} \notag\\
    &+\int_{|s|<2|r|} \frac{|r|^{\delta}}{1+z^{-2}(r-s)^2} d(z^{-1}s)\|\zeta'-\eta'\|_{L^{\infty}((1,1+2d_1))} \notag\\
     &\lesssim_{\delta} (|r|+|z|)^{\delta} d_1^{1-\delta}\|(r-1)\zeta''\|_{L^{\infty}((1,1+2d_1))} \notag.
\end{align}
Combining this with \eqref{rho<rho<rho}, we obtain
\begin{equation}
\|\rho^{-\delta} E\|_{L^{\infty}(K)}\lesssim_{\delta}d_1^{1-\delta}\|(r-1)\zeta''\|_{L^{\infty}((1,1+2d_1))}.  \label{ELinfinity}
\end{equation}
By Proposition \ref{embedding.prop}, we have
\begin{equation}
    \|\rho^{\delta-2+\frac{2}{p}} V\|_{L^{\infty}(K)}\lesssim_{p,\delta}  \| V\|_{V_{\delta}^{2,p}(K)},\label{est.V.p.embeding}
\end{equation}
and
\begin{equation}
    \|\rho^{\delta-1} V\|_{L^{\infty}(K)}\lesssim_{\delta}  \| V\|_{V_{\delta}^{2,2}(K)}.\label{est.V.2.embeding}
\end{equation}
By \eqref{EW2p}, \eqref{ELinfinity}, \eqref{est.V.p.embeding} and \eqref{est.V.2.embeding}, for the perturbation terms in the Dirichlet boundary condition, we obtain 
\begin{align}
    &\|(\zeta'-\eta')V\|_{V_{\delta}^{2-1/p,p}(\partial K)}\notag\\
    &\lesssim \| \rho^{-\delta}\sin(\varphi')\psi EV\|_{V_{\delta}^{2,p}(K)}\notag\\
    &\lesssim\|\rho^{-\delta}\widetilde{\nabla} E\otimes\widetilde{\nabla}V\|_{V_{\delta}^{0,p}(K\cap\textrm{supp}\psi)}+\|\rho^{-\delta}E\widetilde{\nabla}^2V\|_{V_{\delta}^{0,p}(K\cap\textrm{supp}\psi)}\notag\\
    &+\|\rho^{-\delta}V\otimes\widetilde{\nabla}^2E\|_{V_{\delta}^{0,p}(K\cap\textrm{supp}\psi)}+\|\rho^{-\delta}E\widetilde{\nabla}V\|_{V_{\delta-1}^{0,p}(K\cap\textrm{supp}\psi)}\notag\\
    &+\|\rho^{-\delta}V\otimes\widetilde{\nabla}E\|_{V_{\delta-1}^{0,p}(K\cap\textrm{supp}\psi)}+\|\rho^{-\delta}EV\|_{V_{\delta-2}^{0,p}(K\cap\textrm{supp}\psi)}\notag\\
    &\lesssim_{p,\delta} d_1^{1-\delta}\big(\|(r-1)^{\delta}\zeta''\|_{L^{\infty}((1,1+2d_1))}+\|\rho^{\delta}(\zeta'-\eta')\|_{W^{2-1/p,p}((1,1+2d_1))}\big)\|V\|_{V_{\delta}^{2,p}(K)},\label{est.p.dirichlet}
\end{align}
and
\begin{align}
    &\|(\zeta'-\eta')V\|_{V_{\delta}^{3/2,2}(\partial K)}\notag\\
    &\lesssim_{p,\delta} d_1^{1-\delta}\big(\|(r-1)^{\delta}\zeta''\|_{L^{\infty}((1,1+2d_1))}+\|\rho^{\delta}(\zeta'-\eta')\|_{W^{2-1/p,p}((1,1+2d_1))}\big)\|V\|_{V_{\delta}^{2,2}(K)}.\label{est.2.dirichlet}
\end{align}
Analogously, for the Neumann boundary condition, we have 
\begin{align}
    &\|\mathcal{B}_1 V\|_{V_{\delta}^{1-1/p,p}(\partial K)}+\|\mathcal{B}_2 V\|_{V_{\delta}^{1-1/p,p}(\partial K)}+\|\bar{F}_6(U)\|_{V_{\delta}^{1-1/p,p}(\partial K)}\notag\\
    &\lesssim \|\mathcal{B}_1 V\|_{V_{\delta}^{1,p}(K)}+\|\mathcal{B}_2 V\|_{V_{\delta}^{1,p}(K)}+\|(\zeta'-\eta')\widetilde{\nabla}U\|_{V_{\delta}^{1-1/p,p}(\partial K)}\notag\\
    &\lesssim_{p,\delta} d_1^{1-\delta}\big(\|(r-1)^{\delta}\zeta''\|_{L^{\infty}((1,1+2d_1))}+\|\rho^{\delta}(\zeta'-\eta')\|_{W^{2-1/p,p}((1,1+2d_1))}\big)\|V\|_{V_{\delta}^{2,p}(K)},\label{est.p.Neu}
\end{align}
and
\begin{align}
    &\|\mathcal{B}_1 V\|_{V_{\delta}^{1/2,2}(\partial K)}+\|\mathcal{B}_2 V\|_{V_{\delta}^{1/2,2}(\partial K)}+\|\bar{F}_6(U)\|_{V_{\delta}^{1/2,2}(\partial K)}\notag\\
    &\lesssim_{p,\delta} d_1^{1-\delta}\big(\|(r-1)^{\delta}\zeta''\|_{L^{\infty}((1,1+2d_1))}+\|\rho^{\delta}(\zeta'-\eta')\|_{W^{2-1/p,p}((1,1+2d_1))}\big)\|V\|_{V_{\delta}^{2,2}(K)}.\label{est.2.Neu}
\end{align}
Since the perturbation terms are compact, the norms on the left-hand sides of perturbation terms can be replaced by $V_{\delta'}^{2,2}(K)$ for any $\delta'>1$, with the right-hand sides unchanged. We therefore omit the computation for $V_{\delta'}^{2,2}(K)$.

For the given terms in \eqref{phi1..}, we have
\begin{equation}
\|v\chi_{d_1} \|_{V_{\delta}^{1,2}\cap V_{\delta'}^{1,2} (K)}+\|v\chi_{d_1} \|_{V_{\delta}^{1/2,2}\cap V_{\delta'}^{1/2,2}(\partial K)}\lesssim_{\delta,\delta'} \|v\|_{H^1(K\cap\textrm{supp}\chi_{d_1})},  \label{v12embedding}  
\end{equation}
\begin{equation}
    \|u\chi_{d_1}\|_{V_{\delta}^{1,p}(K)}+\|u\chi_{d_1}\|_{V_{\delta}^{1-1/p,p}(\partial K)}\lesssim_{p,\delta} \|u\chi_{d_1}\|_{V_{\delta}^{2,2}(K)}+\|u\|_{H^1(K\cap\textrm{supp}\chi_{d_1})},\label{u1pembedding}
\end{equation}
\begin{equation}
    \|w\chi_{d_1}\|_{V_{\delta}^{1,p}(K)}+\|w\chi_{d_1}\|_{V_{\delta}^{1-1/p,p}(\partial K)}\lesssim_{p,\delta} \|w\chi_{d_1}-w(1,\zeta(1))\|_{V_{\delta}^{2,2}(K)}+\|w\|_{H^1(K\cap\textrm{supp}\chi_{d_1})},\label{w1pembedding}
\end{equation}
\begin{align}
    &\|\zeta'\chi_{d_1}\|_{V_{\delta}^{1-1/p,p}(\partial K_1)}+\|\zeta'\chi_{d_1}\|_{V_{\delta}^{1/2,2}\cap V_{\delta'}^{1/2,2}(\partial K_1)}\notag\\
    &\lesssim\|(\zeta'-\eta')\chi_{d_1}+\eta'\chi_{d_1}\|_{V_{\delta}^{1-1/p,p}(\partial K_1)}\notag\\
    &=\|(\zeta'-\eta')\chi_{d_1}+\zeta'(1)\chi_{d_1}\|_{V_{\delta}^{1-1/p,p}(\partial K_1)}\notag\\
    &=\|\rho^{-\delta}\sin(\varphi')\psi(r,z)E(r,z)\chi_{d_1}+ \zeta'(1)\chi_{d_1}\|_{V_{\delta}^{1-1/p,p}(\partial K_1)}\notag\\
    &\lesssim \|\rho^{-\delta}\sin(\varphi')\psi(r,z)E(r,z)\chi_{d_1}\|_{V_{\delta}^{1,p}(K)}+\|\zeta'(1)\chi_{d_1}\|_{V_{\delta}^{1,p}(K)}\notag\\
    &\lesssim \|\rho^{-\delta}\widetilde{\nabla}E\chi_{d_1}\|_{V_{\delta}^{0,p}(K)}+\|\rho^{-\delta}E\chi_{d_1}\|_{V_{\delta-1}^{0,p}(K)}+\Big(\int_{K\cap\textrm{supp}\chi_{d_1}}\rho^{p\delta-p}|\zeta'(1)|^p drdz\Big)^{\frac{1}{p}}\notag\\
    &\lesssim_{\delta,p} d_1^{\frac{2}{p}}\big(\|(r-1)^{\delta}\zeta''\|_{L^{\infty}((1,1+2d_1))}+\|\rho^{\delta}(\zeta'-\eta')\|_{W^{2-1/p,p}((1,1+2d_1))}\big)+d_1^{\delta-1+\frac{2}{p}}|\zeta'(1)|,
\end{align}
and
\begin{align}
    &\|\zeta'w\chi_{d_1}\|_{V_{\delta}^{1/2,2}\cap V_{\delta'}^{1/2,2} (\partial K_1)}\notag\\
    &\lesssim\|(\zeta'-\eta')w\chi_{d_1}+\zeta'(1)w\chi_{d_1}\|_{V_{\delta}^{1/2,2}(\partial K_1)}\notag\\
    &\lesssim \|\rho^{-\delta}\sin(\varphi')\psi(r,z)E(r,z)w\chi_{d_1}\|_{V_{\delta}^{1,2}(K)}+\|\zeta'(1)w\chi_{d_1}\|_{V_{\delta}^{1,2}(K)}\notag\\
    &\lesssim \|\rho^{-\delta}E\widetilde{\nabla}w\chi_{d_1}\|_{V_{\delta}^{0,2}(K)}+\|\rho^{-\delta}w\widetilde{\nabla}E\chi_{d_1}\|_{V_{\delta}^{0,2}(K)}+\|\rho^{-\delta}Ew\chi_{d_1}\|_{V_{\delta-1}^{0,2}(K)}\notag\\
    &+\Big(\int_{K\cap\textrm{supp}\chi_{d_1}}\rho^{2\delta-2}|\zeta'(1)w|^2 drdz\Big)^{\frac{1}{2}}\notag\\
    &\lesssim_{\delta,p,\varepsilon} d_1^{1-\varepsilon}\big(\|(r-1)^{\delta}\zeta''\|_{L^{\infty}((1,1+2d_1))}+\|\rho^{\delta}(\zeta'-\eta')\|_{W^{2-1/p,p}((1,1+2d_1))}\big)\|w\chi_{d_1}\|_{H^1(K)}\notag\\
    &+d_1^{1-\varepsilon}|\zeta'(1)|\|w\chi_{d_1}\|_{H^1(K)},
\end{align}
with arbitrary $\varepsilon \in (0,1)$.
By (i) in Proposition \ref{embedding.prop}, we have
\[\|w\chi_{d_1}-w(1,\zeta(1))\|_{V_{\delta-2/p}^{1,p}(K)}+\|w\chi_{d_1}-w(1,\zeta(1))\|_{V_{\delta-1}^{0,\infty}(K)}\lesssim \|w\chi_{d_1}-w(1,\zeta(1))\|_{V_{\delta}^{2,2}(K)}.\]
Consequently, we obtain
\begin{align}
    &\|\zeta'w\chi_{d_1}\|_{V_{\delta}^{1-1/p,p}(\partial K_1)}\notag\\
    &\lesssim\|(\zeta'-\eta')w\chi_{d_1}+\zeta'(1)w\chi_{d_1}\|_{V_{\delta}^{1-1/p,p}(\partial K_1)}\notag\\
    &\lesssim \|\rho^{-\delta}\sin(\varphi')\psi(r,z)E(r,z)w\chi_{d_1}\|_{V_{\delta}^{1,p}(K)}+\|\zeta'(1)w\chi_{d_1}\|_{V_{\delta}^{1,p}(K)}\notag\\
    &\lesssim \|\rho^{-\delta}E\widetilde{\nabla}w\chi_{d_1}\|_{V_{\delta}^{0,p}(K)}+\|\rho^{-\delta}w\widetilde{\nabla}E\chi_{d_1}\|_{V_{\delta}^{0,p}(K)}+\|\rho^{-\delta}Ew\chi_{d_1}\|_{V_{\delta-1}^{0,p}(K)}\notag\\
    &+\Big(\int_{K\cap\textrm{supp}\chi_{d_1}}\rho^{p\delta-p}|\zeta'(1)w|^p drdz\Big)^{\frac{1}{p}}\notag\\
    &\lesssim_{\delta,p} d_1^{\frac{2}{p}}\big(\|(r-1)^{\delta}\zeta''\|_{L^{\infty}((1,1+2d_1))}+\|\rho^{\delta}(\zeta'-\eta')\|_{W^{2-1/p,p}((1,1+2d_1))}\big)\|w\chi_{d_1}-w(1,\zeta(1))\|_{V_{\delta}^{2,2}(K)}\notag\\
    &+d_1^{\delta-1+\frac{2}{p}}|\zeta'(1)|\|w\chi_{d_1}-w(1,\zeta(1))\|_{V_{\delta}^{2,2}(K)}.\label{zeta'wembedding}
\end{align}

Therefore, by taking $d_1$ sufficiently small, we first argue the iteration in 
\[V_{\delta}^{2,2}\cap V_{\delta'}^{2,2}(K).\]
Then by uniqueness argument, we can obtain the higher regularity for weak solution $\chi_{d_1}v$,
which allows us to argue the iteration in \[V_{\delta}^{2,p}\cap V_{\delta'}^{2,2}(K).\]
To argue the iteration in 
$V_{\delta}^{2,2}\cap V_{\delta'}^{2,2}(K)$, by \cite[Theorem 1.2.6]{maz_i_a2010elliptic}, we need to check the eigenvalues of pencil operators between $-1-\delta$ and $-1-\delta'$. We recall that $-\pi/2<\varphi_0<\pi/2$, and $1-\frac{2}{p}<\delta<1$. We can choose $\delta$ and $\delta'$ properly, such that 
\[\max\{-1, 1-\frac{\pi}{\varphi_0+\pi/2}\}<1-\delta'<1-\delta<\min\{1, -1+\frac{\pi}{\varphi_0+\pi/2}\}.\]
Therefore, 
\begin{equation} -2\pm1+\frac{j\pi}{\varphi_0+\pi/2}\notin [-1-\delta',-1-\delta],\textrm{ for any }j\in\mathbb{Z}\notag.\end{equation}
We then obtain solution $(U,P)$ to \eqref{phi1..}, such that
\begin{align}
     &\|U\|_{V_{\delta}^{2,2}\cap V_{\delta'}^{2,2}(K)}+\|P\|_{V_{\delta}^{1,2}\cap V_{\delta'}^{1,2}(K)}\notag\\
     &\lesssim_{p,\delta,\delta',\zeta} \|(f_r,f_z)^\top\|_{V_{\delta}^{0,2}(K\cap\textrm{supp}\chi_{d_1})}+\|v\|_{H^1(K\cap\textrm{supp}\chi_{d_1})}. \label{VPlocalestimate}
\end{align}
For $W$, recalling the eigenvalues for the associated pencil operator are
\[-2+\frac{j\pi}{\varphi_0+\pi/2},\textrm{ for any }j\in\mathbb{Z},\]
we notice that $-2$ is an eigenvalue. Thus, 
\[-2\in [-1-\delta',-1-\delta].\]
By \cite[Theorem 1.2.6]{maz_i_a2010elliptic}, we obtain a solution $W$ for \eqref{phi1..}, such that
\begin{align}
     &\|W-c\|_{V_{\delta}^{2,2}(K)}+\|W\|_{V_{\delta'}^{2,2}(K)}\notag\\
     &\lesssim_{p,\delta,\delta',\zeta} \|f_{\theta}\|_{V_{\delta}^{0,2}(K\cap\textrm{supp}\chi_{d_1})}+|\bar{a}|\big(\|(r-1)^{\delta}\zeta''\|_{L^{\infty}((1,1+2d_1))}+\|\rho^{\delta}(\zeta'-\eta')\|_{W^{2-1/p,p}((1,1+2d_1))}\big)\notag\\
     &+|\bar{a}\zeta'(1)|+\|v\|_{H^1(K\cap\textrm{supp}\chi_{d_1})}, \label{Wlocalestimate}
\end{align}
where $c$ is a constant independent of $\delta$ and $\delta'$. Back to $\Omega$, we obtain that 
\begin{equation}
    \begin{cases}
\widetilde{\Delta} (U-v\chi_{d_1})-\widetilde{\nabla}(P-q\chi_{d_1})=0\quad \textrm{in}\quad \Omega,\\
\widetilde{\Delta} (W-w\chi_{d_1})=0\quad \textrm{in}\quad \Omega,\\
\widetilde{\nabla}\cdot (U-\widetilde{u}\chi_{d_1})=0 \quad\textrm{in}\quad \Omega,\\
\partial_{\widetilde{\nu}}(W-w\chi_{d_1})=0\quad  \textrm{on} \quad \partial\Omega,\\
(U-\widetilde{u}\chi_{d_1})\cdot\widetilde{\nu}=0 \quad \textrm{on}\quad \partial\Omega,\\
\widetilde{\nu}^{\perp} S_{r,z}(U-\widetilde{u}\chi_{d_1},P-q\chi_{d_1})\widetilde{\nu}=0\quad \textrm{on}\quad \partial\Omega.       
    \end{cases}
\end{equation}
Therefore, by multiplying $(V-v\chi_{d_1},P-q\chi_{d_1})$ on both sides and integrating by parts, we obtain that $\widetilde{\nabla}(U-\chi_{d_1}v)=0$, $\widetilde{\nabla}(P-q\chi_{d_1})=0$, and $\widetilde{\nabla}(W-w\chi_{d_1})=0$. Since 
\[U,\, W\in V_{\delta'}^{2,2}(K),\quad \textrm{and} \quad P\in V_{\delta'}^{1,2}(K),\]
we can verify that $U=\widetilde{u}\chi_{d_1}$, $W-w\chi_{d_1}=constant$ and $P=q\chi_{d_1}$. Using the estimates above for the perturbation terms and the given terms, we can apply the iteration argument again to obtain the solution in $V_{\delta}^{2,p}\cap V_{\delta'}^{2,2}(K)$. Thus, we obtain Proposition \ref{nearcontactangle}.
We note that $c=w(1,\zeta(1))=w\chi_{d_1}-W$ since $W(1,\zeta(1))=0$ due to $W\in V_\delta^{2,p}(K)$ and $w\chi_{d_1}-W$ is a constant function, and thus, 
\begin{align*}
|c|=\frac{1}{|\Omega\cap B_1|} |\int_{\Omega \cap B_1} (w\chi_{d_1}-W) dr dz \lesssim  \|W\|_{V_{\delta'}^{2,2}(K)}+\|w\|_{H_{1/2}^1(\Omega)}.
\end{align*}
The proof is complete.

\section{Proof of Lemma \ref{lemma.nonzero divergence}}

Let us recall that $\zeta$ is assumed to satisfy \eqref{zero.zeta} for Lemma \ref{lemma.nonzero divergence}. By performing the coordinate transformation
\[\bar{r}=r,\quad  \bar{z}=z-\zeta(r),\]
the equations \eqref{nonzero divergence term} becomes the following equations \eqref{nonzero divergence term 2} in $\mathbb{R}_{1,-}^2=\{(\bar{r},\bar{z}) ~|~ \bar{r}>1,\, \bar{z}<0\}$. To simplify the notation, we denote the variables $\bar{r}$, $\bar{z}$ by $r$ and $z$, respectively, in what follows.
\begin{equation}
    \begin{cases}
      \widetilde{\Delta}W+((\zeta')^2\partial_z^2-2\zeta'\partial_r\partial_z-\zeta''\partial_z)W
      =ru_r(\partial_r-\zeta'\partial_z)\phi_3+ru_z\partial_z\phi_3 \quad \textrm{in} \quad\mathbb{R}_{1,-}^2, \\
     \partial_rW=0  \quad \textrm{for}\quad  r=1,\, z<0.\label{nonzero divergence term 2}
    \end{cases}
\end{equation}
We define
 \begin{align}
     f^o(r,z)&=\begin{cases}
         -f(r,-z),\quad z>0,\\
         f(r,z),\quad z\leq0,
     \end{cases}\notag\\
     f^e(r,z)&=\begin{cases}
          f(r,-z),\quad z>0,\\
         f(r,z),\quad z\leq0,
     \end{cases}\notag
 \end{align}
 for any $f\in H_{loc}^1(\overline{\mathbb{R}_{1,-}^2})$. In the sense of distributions, one can verify that
 \begin{equation*}
     (\partial_zf)^o=\partial_z(f^e),\quad
      (\partial_zf)^e=\partial_z(f^o)+2f(0^-)\delta_{z=0},
 \end{equation*}
 where $\delta_{z=0}$ is the Dirac delta function at $z=0$. Under such extension, the equations \eqref{nonzero divergence term 2} becomes 
 \begin{equation}
    \begin{cases}
      \widetilde{\Delta}W=\big((-(\zeta')^2\partial_z^2+2\zeta'\partial_r\partial_z+\zeta''\partial_z)W\big)^e
      +\big(ru_r(\partial_r-\zeta'\partial_z)\phi_3+ru_z\partial_z\phi_3\big)^e \quad \textrm{in} \quad\mathbb{R}_1^2,\\
     \partial_rW=0  \quad \textrm{for}\quad  r=1,\label{nonzero divergence term 3}
    \end{cases}
\end{equation}
 where $\mathbb{R}_1^2=\{(r,z)\in\mathbb{R}^2\mid r>1\}$. 

\begin{rem}\label{rem.W.even}{\rm It should be emphasized that the construction of $W$ in this manner ensures that $W$ is an even function about $z$ in the flattened domain $\mathbb{R}^2_1$.}
\end{rem}

We solve \eqref{nonzero divergence term 3} by an iteration argument. In $\mathbb{R}_0^2=\{(r,z)\in\mathbb{R}^2\mid r>0\}$, let 
\begin{align}
F(r,z)&=\big((-(\zeta')^2\partial_z^2+2\zeta'\partial_r\partial_z+\zeta''\partial_z)W\big)^e(r+1,z)\notag\\
&=\big((-(\zeta')^2\partial_z^2+\zeta'\partial_r\partial_z)W+\partial_r(\zeta'\partial_zW)\big)^e(r+1,z)\notag\\
&=\partial_zF_1(r,z)+\partial_rF_2(r,z)+F_3(r)\delta_{z=0},\notag\end{align}
 \[\partial_zF_1(r,z)=\partial_z\big((-(\zeta')^2\partial_z+\zeta'\partial_r)W\big)^o(r+1,z),\]
 \[\partial_rF_2(r,z)=\partial_r(\zeta'\partial_zW)^e(r+1,z),\quad F_3(r)=-2\zeta'\partial_rW(r+1,0^-),\]
 \[F_4(r,z)=\partial_zF_1(r,z)+F_3(r)\delta_{z=0}=\big((-(\zeta')^2\partial_z^2+\zeta'\partial_r\partial_z)W\big)^e(r+1,z),\]
 and
 \[F_{cpt}(r,z)=\big(ru_r(\partial_r-\zeta'\partial_z)\phi_3+ru_z\partial_z\phi_3\big)^e(r+1,z).\]
By applying the convolution kernel for the two-dimensional Laplace equation, we have
\begin{align}
&\Big|\widetilde{\nabla}\int_0^{\infty}\int_{\mathbb{R}}F(s,t)\log\sqrt{|r-s|^2+|z-t|^2}dtds\Big|\notag\\
&\lesssim\Big|\int_0^{\infty}\int_{\mathbb{R}}F(s,t)\widetilde{\nabla}\log\sqrt{|r-s|^2+|z-t|^2}dtds\Big|\notag\\
&\lesssim\Big|\int_0^{\infty}\int_{\substack{|t|>2|z|\\|t|<\frac{|z|}{2}}}F(s,t)\widetilde{\nabla}\log\sqrt{|r-s|^2+|z-t|^2}dtds\Big|\notag\\
&+\Big|\int_0^{\infty}\int_{\frac{|z|}{2}<|t|<2|z|}F(s,t)\widetilde{\nabla}\log\sqrt{|r-s|^2+|z-t|^2}dtds\Big|\notag,
 \end{align}
 \begin{align}
  &\Big|\int_0^{\infty}\int_{\frac{|z|}{2}<|t|<2|z|}F_4(s,t)\widetilde{\nabla}\log\sqrt{|r-s|^2+|z-t|^2}dtds\Big|\notag\\
   &\lesssim\int_0^{\infty}\int_{\frac{|z|}{2}<|t|<2|z|} \frac{(|z-t|+|r-s|)|F_4(s,t)|}{|z-t|^2+|r-s|^2}dtds\notag\\
     &\lesssim \int_{\frac{|z|}{2}<|t|<2|z|}\int_0^{\infty} \frac{|F_4(s,t)|}{1+|z-t|^{-2}|r-s|^2}d\frac{s}{|z-t|}dt\notag\\
     &+\int_0^{\infty}\int_{\frac{|z|}{2}<|t|<2|z|} \frac{|F_4(s,t)|}{1+|z-t|^{2}|r-s|^{-2}}d\frac{t}{|r-s|}ds\notag\\
     &\lesssim |z|^{-1}\|(1+|t|)^{2}(1+s)^{\frac{3}{2}}F_4(s,t)\|_{L^{\infty}(\mathbb{R}_0^2)},\notag
 \end{align}
 \begin{align}
   &\Big|\int_0^{\infty}\int_{\frac{|z|}{2}<|t|<2|z|}\partial_s F_2(s,t)\partial_r\Big(\log\sqrt{|r-s|^2+|z-t|^2}\Big)dtds\Big|\notag\\
     &\lesssim \int_0^{\infty}\int_{\frac{|z|}{2}<|t|<2|z|} \frac{|\partial_sF_2(s,t)|}{1+|z-t|^2|r-s|^{-2}}d\frac{t}{|r-s|}ds\notag\\
     &\lesssim |z|^{-1}\|(1+|t|)(1+s)^{\frac{3}{2}}\partial_sF_2(s,t)\|_{L^{\infty}(\mathbb{R}_0^2)},\notag
 \end{align}
  \begin{align}
   &\Big|\int_0^{\infty}\int_{\frac{|z|}{2}<|t|<2|z|}\partial_s F_2(s,t)\partial_z\Big(\log\sqrt{|r-s|^2+|z-t|^2}\Big)dtds\Big|\notag\\
     &\lesssim \Big|\int_0^{\infty}\int_{\frac{|z|}{2}<|t|<2|z|} F_2(s,t)\partial_z\partial_r\Big(\log\sqrt{|r-s|^2+|z-t|^2}\Big)dtds\Big|\quad\Big( F_2(0,t)=0\textrm{ since }\zeta(1)=0 \Big)\notag\\
      &\lesssim \int_0^{\infty}\frac{|r-s||F_2(s,|z|)|}{|r-s|^2+|z|^2}ds
     +\int_0^{\infty}\int_{\frac{|z|}{2}<|t|<2|z|} \frac{|r-s||\partial_tF_2(s,t)|}{|r-s|^2+|z-t|^2}dtds\notag\\
     &\lesssim |z|^{-1}\big(\|(1+|t|)(1+s)^{\frac{3}{2}}F_2(s,t)\|_{L^{\infty}(\mathbb{R}_0^2)}+\|(1+|t|)(1+s)^{\frac{3}{2}}\partial_tF_2(s,t)\|_{L^{\infty}(\mathbb{R}_0^2)}\big),\notag
 \end{align}
 \begin{align}
 &\Big|\int_0^{\infty}\int_{\substack{|t|>2|z|\\|t|<\frac{|z|}{2}}}F(s,t)\widetilde{\nabla}\log\sqrt{|r-s|^2+|z-t|^2}dtds\Big|\notag\\
 &\lesssim\int_0^{\infty}\int_{\substack{|t|>2|z|\\|t|<\frac{|z|}{2}}} \frac{|F_1(s,t)|+|F_2(s,t)|}{|z-t|^2+|r-s|^2}dtds+\int_0^{\infty} \frac{|F_1(s,z)|}{|z|+|r-s|}ds+\int_0^{\infty}\frac{|F_3(s)|}{|z|+|r-s|}ds\notag\\
     &\lesssim |z|^{-1}\big(\|(1+|t|)(1+s)^{\frac{3}{2}}F_1(s,t)\|_{L^{\infty}(\mathbb{R}_0^2)}+\|(1+|t|)(1+s)^{\frac{3}{2}}F_2(s,t)\|_{L^{\infty}(\mathbb{R}_0^2)}\big)\notag\\
     &+|z|^{-1}\|(1+s)^{\frac{3}{2}}F_3(s)\|_{L^{\infty}(\mathbb{R}_0)},\notag
 \end{align}
 where $\mathbb{R}_0=(0,\infty)$. The computations for $F_{cpt}$ is easier, and is omitted here. In summary, we obtain
 \begin{align}
     &\||z|\widetilde{\nabla}W(r+1,z)\|_{L^{\infty}(\mathbb{R}_0^2)}\notag\\
     &\lesssim \|(1+|t|)(1+s)^{\frac{3}{2}}F_1(s,t)\|_{L^{\infty}(\mathbb{R}_0^2)}+\|(1+|t|)(1+s)^{\frac{3}{2}}F_2(s,t)\|_{L^{\infty}(\mathbb{R}_0^2)}+\|(1+s)^{\frac{3}{2}}F_3(s)\|_{L^{\infty}(\mathbb{R}_0)}\notag\\
     &+\|(1+|t|)^{2}(1+s)^{\frac{3}{2}}F_4(s,t)\|_{L^{\infty}(\mathbb{R}_0^2)}+\|(1+|t|)(1+s)^{\frac{3}{2}}\partial_sF_2(s,t)\|_{L^{\infty}(\mathbb{R}_0^2)}\notag\\
     &+\|(1+|t|)(1+s)^{\frac{3}{2}}\partial_tF_2(s,t)\|_{L^{\infty}(\mathbb{R}_0^2)}+\|F_{cpt}(s,t)\|_{L^{\infty}(\mathbb{R}_0^2)}.\label{znablaWdecay}
 \end{align}
Similarly, we have 
\begin{align}
     &\|(1+|r|)\widetilde{\nabla}W(r+1,z)\|_{L^{\infty}(\mathbb{R}_0^2)}\notag\\
     &\lesssim \|(1+|t|)(1+s)^{\frac{3}{2}}F_1(s,t)\|_{L^{\infty}(\mathbb{R}_0^2)}+\|(1+|t|)(1+s)^{\frac{3}{2}}F_2(s,t)\|_{L^{\infty}(\mathbb{R}_0^2)}+\|(1+s)^{\frac{3}{2}}F_3(s)\|_{L^{\infty}(\mathbb{R}_0)}\notag\\
     &+\|(1+|t|)^{2}(1+s)^{\frac{3}{2}}F_4(s,t)\|_{L^{\infty}(\mathbb{R}_0^2)}+\|(1+|t|)(1+s)^{\frac{3}{2}}\partial_sF_2(s,t)\|_{L^{\infty}(\mathbb{R}_0^2)}\notag\\
     &+\|(1+|t|)(1+s)^{\frac{3}{2}}\partial_tF_2(s,t)\|_{L^{\infty}(\mathbb{R}_0^2)}+\|F_{cpt}(s,t)\|_{L^{\infty}(\mathbb{R}_0^2)}.\label{rnablaWdecay}
 \end{align}
 We have $1+|r|$ rather than $|r|$ on the left-hand side, since $F_i=0$ for $r<R$. For $\widetilde{\nabla}\partial_z W$, the estimates in the cases $|t|>2|z|$, $|t|<\frac{|z|}{2}$, $|s|>2|r|$, and $|s|<\frac{|r|}{2}$ can be obtained in the same way as above and are therefore omitted. For $\frac{r}{2}<s<2r$, we have
\begin{align}
     &\int_{\frac{r}{2}<s<2r}\int_{\mathbb{R}}\frac{|F(s,t)|}{|r-s|+|z-t|}dtds\notag\\
     &\lesssim_p \int_{\frac{r}{2}<s<2r}\frac{\|F(s,t)I_{\frac{r}{2}<s<2r}\|_{L_t^p(\mathbb{R})}}{|r-s|^{1-\frac{1}{p'}}}ds\notag\\
      &\lesssim_p (1+r)^{-\alpha}\int_{\frac{r}{2}<s<2r}\frac{\|(1+s)^{\alpha}F(s,t)I_{\frac{r}{2}<s<2r}\|_{L_t^p(\mathbb{R})}}{|r-s|^{1-\frac{1}{p'}}}ds\notag\\
        &\lesssim_p (1+r)^{-2}\|(1+s)^{\alpha}F(s,t)I_{\frac{r}{2}<s<2r}\|_{L^p(\mathbb{R}_0^2)},\notag
 \end{align}
 where 
 \[ \alpha=1+\frac{2}{p'}=3-\frac{2}{p},\quad p>2,\]
 and
 \[
I_{\frac{r}{2}<s<2r}
=
\begin{cases}
1, & \displaystyle \frac{r}{2}<s<2r,\\
0, & \displaystyle s<\frac{r}{2}
\text{ or } s>2r.
\end{cases}
\]
The analysis becomes more complicated when estimating the decay in $z$. For the terms generated by $F_4=F-\partial_rF_2$, we have
 \begin{align}
     &\int_0^{\infty}\int_{\frac{|z|}{2}<|t|<2|z|}\frac{|\partial_tF_4(s,t)|}{|r-s|+|z-t|}dtds\notag\\
     &\lesssim_p \int_0^{\infty}\frac{\|\partial_tF_4(s,t)I_{\frac{|z|}{2}<|t|<2|z|}\|_{L_t^p(\mathbb{R})}}{|r-s|^{1-\frac{1}{p'}}}ds\notag\\
      &\lesssim_p z^{-2}\int_0^{\infty}\frac{\|(1+s)^{\beta}t^2\partial_tF_4(s,t)I_{\frac{|z|}{2}<|t|<2|z|}\|_{L_t^p(\mathbb{R})}}{(1+s)^{\beta}|r-s|^{1-\frac{1}{p'}}}ds\notag\\
        &\lesssim_p z^{-2}\|t^2(1+s)^{\beta}\partial_tF_4(s,t)I_{\frac{|z|}{2}<|t|<2|z|}\|_{L^p(\mathbb{R}_0^2)},\notag
 \end{align}
 where 
 \[1>\beta>\frac{2}{p'}-1=1-\frac{2}{p},\quad p>2,\]
 and
 \[
I_{\frac{|z|}{2}<|t|<2|z|}
=
\begin{cases}
1, & \displaystyle \frac{|z|}{2}<|t|<2|z|,\\
0, & \displaystyle |t|<\frac{|z|}{2}
\text{ or } |t|>2|z|.
\end{cases}
\]
For the terms generated by $\partial_rF_2$, we consider the following cases. For $\partial_r\partial_zW$, we have
 \begin{align}
 & \Big| \int_0^{\infty}\int_{\frac{|z|}{2}<|t|<2|z|}\partial_sF_2(s,t)\partial_r\partial_z\Big(\log\sqrt{|z-t|^2+|r-s|^2}\Big)dtds\Big|\notag\\
     &\lesssim\int_0^{\infty}\int_{\frac{|z|}{2}<|t|<2|z|}\frac{|r-s||\partial_s\partial_tF_2(s,t)|}{|r-s|^2+|z-t|^2}dtds+\int_0^{\infty}\frac{|r-s||\partial_sF_2(s,z)|}{|r-s|^2+|z|^2}ds\notag\\
     &\lesssim \int_0^{\infty}\int_{\frac{|z|}{2}<|t|<2|z|}\frac{|r-s||F_5(s,t)+F_6(s,t)|}{|r-s|^2+|z-t|^2}dtds\notag\\
     &+z^{-2}\|(1+s)^{\frac{3}{2}}(1+|z|)\partial_sF_2(s,z)\|_{L^{\infty}(\mathbb{R}_0^2)}\notag,
 \end{align}
 where 
 \[ F_5(r,z)= (\zeta''\partial_z^2W)^o(r+1,z), \quad F_6(r,z)=(\zeta'\partial_z^2\partial_rW)^o(r+1,z).\]
 The argument for $F_6$ is the same as that for $\partial_zF_4$ above, and is therefore omitted. For $F_5$, we have
 \begin{align}
  &\int_0^{\infty}\int_{\frac{|z|}{2}<|t|<2|z|}\frac{|r-s||F_5(s,t)|}{|r-s|^2+|z-t|^2}dtds\notag\\
  &\lesssim\int_0^{\infty}\int_{\frac{|z|}{2}<|t|<2|z|}\frac{|F_5(s,t)|}{1+|r-s|^{-2}|z-t|^2}d\frac{t}{|r-s|}ds\notag\\
  &\lesssim z^{-2}\|(1+|t|)^2(1+s)^{\frac{3}{2}}F_5(s,t)\|_{L^{\infty}(\mathbb{R}_0^2)}.\notag
 \end{align}
 For $\partial_z^2W$, we have 
 \begin{align}
 & \Big| \int_0^{\infty}\int_{\frac{|z|}{2}<|t|<2|z|}\partial_sF_2(s,t)\partial_z^2\Big(\log\sqrt{|z-t|^2+|r-s|^2}\Big)dtds\Big|\notag\\
     &\lesssim\int_0^{\infty}\int_{\frac{|z|}{2}<|t|<2|z|}\frac{|\partial_t^2F_2(s,t)|}{|r-s|+|z-t|}dtds+\int_0^{\infty}\frac{|\partial_sF_2(s,z)|+|\partial_zF_2(s,z)|}{|r-s|+|z|}ds\notag\\
     &\lesssim \int_0^{\infty}\int_{\frac{|z|}{2}<|t|<2|z|}\frac{|(\zeta'\partial_z^3W)^e(s+1,t)|+|2\zeta'\partial_z^2W(s+1,0^-)\delta_{t=0}|}{|r-s|+|z-t|}dtds\notag\\
     &+z^{-2}\|(1+s)^{\frac{3}{2}}(1+|z|)\partial_sF_2(s,z)\|_{L^{\infty}(\mathbb{R}_0^2)}+z^{-2}\|(1+s)^{\frac{3}{2}}(1+|z|)\partial_zF_2(s,z)\|_{L^{\infty}(\mathbb{R}_0^2)}\notag.
 \end{align}
 Since $2\zeta'\partial_z^2W(s,0^-)\delta_{t=0}=0$ when $\frac{|z|}{2}<|t|<2|z|$ and $|z|>0$, it remains to consider
 \[F_7(r,z)=(\zeta'\partial_z^3W)^e(r+1,z).\]
 The computation is the same as that for $\partial_zF_4$, and is therefore omitted. In summary, we obtain 
 \begin{align}
     &\|(1+|z|+r)^2\partial_z\widetilde{\nabla}W(r+1,z)\|_{L^{\infty}(\mathbb{R}_0^2)}\notag\\
     &\lesssim_p \|(1+|t|)(1+s)^{\frac{3}{2}}F_1(s,t)\|_{L^{\infty}(\mathbb{R}_0^2)}+\|(1+|t|)(1+s)^{\frac{3}{2}}F_2(s,t)\|_{L^{\infty}(\mathbb{R}_0^2)}\notag\\
     &+\|(1+s)^{\frac{3}{2}}F_3(s)\|_{L^{\infty}(\mathbb{R}_0)}+\|(1+|t|)^{2}(1+s)^{\frac{3}{2}}F_4(s,t)\|_{L^{\infty}(\mathbb{R}_0^2)}\notag\\
     &+\|(1+|t|)(1+s)^{\frac{3}{2}}\partial_sF_2(s,t)\|_{L^{\infty}(\mathbb{R}_0^2)}+\|(1+|t|)(1+s)^{\frac{3}{2}}\partial_tF_2(s,t)\|_{L^{\infty}(\mathbb{R}_0^2)}\notag\\
&+\sup_{|z|>1}\|t^2(1+s)^{\beta}\partial_tF_4(s,t)I_{\frac{|z|}{2}<|t|<2|z|}\|_{L^p(\mathbb{R}_0^2)}+\|(1+|t|)^2(1+s)^{\frac{3}{2}}F_5(s,t)\|_{L^{\infty}(\mathbb{R}_0^2)}\notag\\
     &+\sup_{|z|>1}\|t^2(1+s)^{\beta}F_6(s,t)I_{\frac{|z|}{2}<|t|<2|z|}\|_{L^p(\mathbb{R}_0^2)}+\sup_{|z|>1}\|t^2(1+s)^{\beta}F_7(s,t)I_{\frac{|z|}{2}<|t|<2|z|}\|_{L^p(\mathbb{R}_0^2)}\notag\\
     &+\sup_{r>0}\|(1+s)^{\alpha}F(s,t)I_{\frac{r}{2}<s<2r}\|_{L^p(\mathbb{R}_0^2)}+\|F_{cpt}(s,t)\|_{L^p(\mathbb{R}_0^2)} + \|\partial_t F_{cpt}(s,t)\|_{L^p(\mathbb{R}_0^2)},\label{nablapartialzWdecay}
 \end{align}
 with $2<p<\infty$. To estimate $\widetilde{\nabla}\partial_z^2W$, we take the cut-off functions $\chi_{\frac{r}{2}<s<2r}$ and $\chi_{\frac{|z|}{2}<|t|<2|z|}$ satisfying
\[\chi_{\frac{r}{2}<s<2r}=1\textrm{ for }\frac{r}{2}<s<2r,\quad\textrm{and}\quad \chi_{\frac{r}{2}<s<2r}=0\textrm{ for } s>3r\textrm{ or }s<\frac{r}{3},\]
and
\[\chi_{\frac{|z|}{2}<|t|<2|z|}=1\textrm{ for }\frac{|z|}{2}<|t|<2|z|,\quad\textrm{and}\quad \chi_{\frac{|z|}{2}<|t|<2|z|}=0\textrm{ for } |t|>3|z|\textrm{ or }|t|<\frac{|z|}{3}.\]
Then by applying the local $W^{2,p}$ estimate to the regions where $t$ is close to $z$ or $s$ is close to $r$, and the pointwise decay estimates elsewhere, we obtain
\begin{align}
&\sup_{r>0}\|(1+s)^2 I_{\frac{r}{2}<s<2r}\widetilde{\nabla}\partial_z^2W(s+1,t)\|_{L^p(\mathbb{R}_0^2)}+\sup_{z\in\mathbb{R}}\|(1+|t|)^2 I_{\frac{|z|}{2}<t<2|z|}\widetilde{\nabla}\partial_z^2W(s+1,t)\|_{L^p(\mathbb{R}_0^2)}\notag\\
  &\lesssim_p \|(1+|t|)(1+s)^{\frac{3}{2}}F_1(s,t)\|_{L^{\infty}(\mathbb{R}_0^2)}+\|(1+|t|)(1+s)^{\frac{3}{2}}F_2(s,t)\|_{L^{\infty}(\mathbb{R}_0^2)}\notag\\
     &+\|(1+s)^{\frac{3}{2}}F_3(s)\|_{L^{\infty}(\mathbb{R}_0)}+\|(1+|t|)^{2}(1+s)^{\frac{3}{2}}F_4(s,t)\|_{L^{\infty}(\mathbb{R}_0^2)}\notag\\
     &+\|(1+|t|)(1+s)^{\frac{3}{2}}\partial_sF_2(s,t)\|_{L^{\infty}(\mathbb{R}_0^2)}+\|(1+|t|)(1+s)^{\frac{3}{2}}\partial_tF_2(s,t)\|_{L^{\infty}(\mathbb{R}_0^2)}\notag\\
    &+\sup_{r>0}\|(1+s)^2 I_{\frac{r}{2}<s<2r}\partial_zF(s,t)\|_{L^p(\mathbb{R}_0^2)}+\sup_{|z|>1}\|(1+|t|)^2 I_{\frac{|z|}{2}<t<2|z|}\partial_zF_4(s,t)\|_{L^p(\mathbb{R}_0^2)}\notag\\
    &+\sup_{|z|>1}\|(1+|t|)^2 I_{\frac{|z|}{2}<t<2|z|}\partial_z^2F_2(s,t)\|_{L^p(\mathbb{R}_0^2)}+\|F_{cpt}(s,t)\|_{L^{p}(\mathbb{R}_0^2)} + \|\partial_t F_{cpt}(s,t)\|_{L^{p}(\mathbb{R}_0^2)}.\label{weightednablapartialz2W}
\end{align}
It should be emphasized that $\zeta''\partial_zW$ does not decay sufficiently fast in $z$-direction, so we interchanged the $\partial_z^2$-derivative in $\widetilde{\nabla}\partial_z^2W$ with the $\partial_r$-derivative in $\partial_rF_2$. This is the reason why $\partial_z^2F_2$ appears on the right-hand side. Although we only get the estimates for $\widetilde{\nabla}\partial_z^2W$ in \eqref{weightednablapartialz2W}, it is sufficient to close the iteration. Combining \eqref{znablaWdecay}, \eqref{rnablaWdecay}, \eqref{nablapartialzWdecay}, and \eqref{weightednablapartialz2W} with the iteration argument, we obtain a solution $W$ to \eqref{nonzero divergence term}, such that
\begin{align}\label{est.pa_zW}
\begin{split}
& \|(r+|z|)\widetilde{\nabla}W\|_{L^{\infty}(\mathbb{R}^2_0)}+\|(r+|z|)^2\widetilde{\nabla}\partial_zW\|_{L^{\infty}(\mathbb{R}^2_0)} \\
& \quad + \sup_{r>0}\|(1+s)^2 I_{\frac{r}{2}<s<2r}\widetilde{\nabla}\partial_z^2W(s+1,t)\|_{L^p(\mathbb{R}_0^2)}+\sup_{z\in\mathbb{R}}\|(1+|t|)^2 I_{\frac{|z|}{2}<t<2|z|}\widetilde{\nabla}\partial_z^2W(s+1,t)\|_{L^p(\mathbb{R}_0^2)}\\
& \lesssim C_{p,\zeta,R} \big ( \|r\widetilde{u}\cdot\widetilde{\nabla}\phi_3\|_{L^{p}(\Omega)} + \|\partial_z (r\widetilde{u}\cdot\widetilde{\nabla}\phi_3)\|_{L^{p}(\Omega)}\big ).
\end{split}
\end{align}
Let us go back to the original variable in $\Omega$. Then the estimate for $\partial_r^2W$ in $\Omega$ follows directly from $\partial_r^2W=\widetilde{\Delta}W-\partial_z^2W$. Similarly, the estimates for $\widetilde{\nabla}^3W$ in $\Omega$ follow directly from $\widetilde{\nabla}\partial_r^2W=\widetilde{\nabla}\widetilde{\Delta}W-\widetilde{\nabla}\partial_z^2W$. Since we have obtained the estimate for $\widetilde{\nabla}\partial_z^2W$, the proof of Lemma \ref{lemma.nonzero divergence} is complete.

\

Set $U_n=(U_{n,r},U_{n,z})=(\frac1r\partial_rW_n,r^{-1}\partial_z W_n)$ in $\Omega_n$, where $W_n$ is the solution to \eqref{nonzero divergence term} with $\widetilde{u}=\widetilde{u}_n$ and $\zeta=\zeta_n$.
In virtue of the presence of $\partial_z$,  the simialr argumment as in the derivation of \eqref{est.pa_zW} yields the following estimate for the difference $\bar{W}_{n+1}-\bar{W}_n:=W_{n+1} \circ \Phi_{n+1} - W_{n}\circ\Phi_n$ as follows, whose proof is omitted here:
\begin{align}\label{est.diff.W_n.1}
\begin{split}
&  \|(r+|z|)\widetilde{\nabla} (\bar{W}_{n+1}-\bar{W}_n)\|_{L^{\infty}(\mathbb{R}^2_{1})}+\|(r+|z|)^2\widetilde{\nabla} (\partial_z\bar{W}_{n+1}-\partial_z \bar{W}_n)\|_{L^{\infty}(\mathbb{R}
^2_{1})} \\
& \quad + \sup_{r>0}\|(1+s)^2 I_{\frac{r}{2}<s<2r}\widetilde{\nabla} (\partial_z^2\bar{W}_{n+1} - \partial_z^2 \bar{W}_n)(s+1,t)\|_{L^p(\mathbb{R}_0^2)} \\
& \quad +\sup_{z\in\mathbb{R}}\|(1+|t|)^2 I_{\frac{|z|}{2}<t<2|z|}\widetilde{\nabla} (\partial_z^2\bar{W}_{n+1}-\partial_z^2 \bar{W}_n ) (s+1,t)\|_{L^p(\mathbb{R}_0^2)}\\
& \leq C_{R_0} \big ( \| \widetilde u_{n+1}\circ\widetilde \Phi_{n+1} - \widetilde u_n \circ\widetilde \Phi_n \|_{V_{\delta_0}^{2,p} (\Omega_0\cap B_{R_0'}\cap {\rm supp}\phi_3)} + \| \widetilde u_n \circ\widetilde \Phi_n \|_{V_{\delta_0}^{2,p} (\Omega_0\cap B_{R_0'}\cap {\rm supp}\phi_3)}\|\zeta_{n+1}-\zeta_n\|_{\mathcal{Z}_{\delta_0}^{p}}\big ).
\end{split}
\end{align}
Then the estimates for $\partial_r^2 (\bar{W}_{n+1}-\bar{W}_n)$ and $\partial_r^2\partial_z (\bar{W}_{n+1}-\bar{W}_n)$ follow from the equation for $\bar{W}_{n+1}-\bar{W}_n$ and \eqref{est.diff.W_n.1}.
On the other hand, the estimate for the difference $(\partial_r W_{n+1}) \circ \Phi_{n+1} - (\partial_rW_{n}) \circ\Phi_n$ need a careful treatment, for the estimate of $\partial_r (F\circ\Phi)$ and the estimate of  $(\partial_r F)\circ\Phi$ requires a different regularity about the transformation $\Phi$. 
Let us recall the identity in the original domain $\Omega_n$:
\begin{align*}
\widetilde \Delta \partial_r W_{n} =\partial_r (r\widetilde u \cdot \widetilde \nabla \phi_3)\quad \textrm{in}~\Omega_n.
\end{align*}
Hence, flattening the domain with the above identity, we see that the estimate of 
\begin{align*}
&\sup_{r>0}\|(1+s)^2 I_{\frac{r}{2}<s<2r}\partial_r^2 \big ( (\partial_rW_{n+1})\circ\Phi_{n+1} - (\partial_r W_n)\circ \Phi_n \big ) (s+1,t)\|_{L^p(\mathbb{R}_0^2)} \\
& \quad +\sup_{z\in\mathbb{R}}\|(1+|t|)^2 I_{\frac{|z|}{2}<t<2|z|} \partial_r^2 \big ( (\partial_rW_{n+1})\circ\Phi_{n+1} - (\partial_r W_n)\circ \Phi_n \big )  (s+1,t)\|_{L^p(\mathbb{R}_0^2)}
\end{align*}
follows from \eqref{est.diff.W_n.1}. Collecting these, we finally obtain 
\begin{align}\label{est.diff.W_n.2}
\begin{split}
&  \|(r+|z|)\widetilde{\nabla} (\bar{W}_{n+1}-\bar{W}_n)\|_{L^{\infty}(\mathbb{R}^2_{1})}+\|(r+|z|)^2\widetilde{\nabla}^2 (\bar{W}_{n+1}- \bar{W}_n)\|_{L^{\infty}(\mathbb{R}^2_{1})} \\
& \quad + \sup_{r>0}\|(1+s)^2 I_{\frac{r}{2}<s<2r}\widetilde{\nabla}^2 (\partial_z\bar{W}_{n+1} - \partial_z \bar{W}_n)(s+1,t)\|_{L^p(\mathbb{R}_0^2)} \\
& \quad +\sup_{z\in\mathbb{R}}\|(1+|t|)^2 I_{\frac{|z|}{2}<t<2|z|}\widetilde{\nabla}^2 (\partial_z\bar{W}_{n+1}-\partial_z \bar{W}_n ) (s+1,t)\|_{L^p(\mathbb{R}_0^2)}\\
&\quad + \sup_{r>0}\|(1+s)^2 I_{\frac{r}{2}<s<2r}\partial_r^2 \big ( (\partial_rW_{n+1})\circ\Phi_{n+1} - (\partial_r W_n)\circ \Phi_n \big ) (s+1,t)\|_{L^p(\mathbb{R}_0^2)} \\
& \quad +\sup_{z\in\mathbb{R}}\|(1+|t|)^2 I_{\frac{|z|}{2}<t<2|z|} \partial_r^2 \big ( (\partial_rW_{n+1})\circ\Phi_{n+1} - (\partial_r W_n)\circ \Phi_n \big )  (s+1,t)\|_{L^p(\mathbb{R}_0^2)}\\
& \leq C_{R_0} \big ( \| \widetilde u_{n+1}\circ\widetilde \Phi_{n+1} - \widetilde u_n \circ\widetilde \Phi_n \|_{V_{\delta_0}^{2,p} (\Omega_0\cap B_{R_0'}\cap {\rm supp}\phi_3)} + \| \widetilde u_n \circ\widetilde \Phi_n \|_{V_{\delta_0}^{2,p} (\Omega_0\cap B_{R_0'}\cap {\rm supp}\phi_3)}\|\zeta_{n+1}-\zeta_n\|_{\mathcal{Z}_{\delta_0}^{p}}\big ).
\end{split}
\end{align}
The right-hand side of \eqref{est.diff.W_n.2} is bounded from above by the right-hand side of \eqref{est.prop.Omega_2.diff.2} with $R=R_0'$, and thus, we have arrived at
\begin{align}\label{est.diff.W_n.3}
\begin{split}
&  \|(r+|z|)\widetilde{\nabla} (\bar{W}_{n+1}-\bar{W}_n)\|_{L^{\infty}(\mathbb{R}^2_{1})}+\|(r+|z|)^2\widetilde{\nabla}^2 (\bar{W}_{n+1}- \bar{W}_n)\|_{L^{\infty}(\mathbb{R}
^2_{1})} \\
& \quad + \sup_{r>0}\|(1+s)^2 I_{\frac{r}{2}<s<2r}\widetilde{\nabla}^2 (\partial_z\bar{W}_{n+1} - \partial_z \bar{W}_n)(s+1,t)\|_{L^p(\mathbb{R}_0^2)} \\
& \quad +\sup_{z\in\mathbb{R}}\|(1+|t|)^2 I_{\frac{|z|}{2}<t<2|z|}\widetilde{\nabla}^2 (\partial_z\bar{W}_{n+1}-\partial_z \bar{W}_n ) (s+1,t)\|_{L^p(\mathbb{R}_0^2)}\\
&\quad + \sup_{r>0}\|(1+s)^2 I_{\frac{r}{2}<s<2r}\partial_r^2 \big ( (\partial_rW_{n+1})\circ\Phi_{n+1} - (\partial_r W_n)\circ \Phi_n \big ) (s+1,t)\|_{L^p(\mathbb{R}_0^2)} \\
& \quad +\sup_{z\in\mathbb{R}}\|(1+|t|)^2 I_{\frac{|z|}{2}<t<2|z|} \partial_r^2 \big ( (\partial_rW_{n+1})\circ\Phi_{n+1} - (\partial_r W_n)\circ \Phi_n \big )  (s+1,t)\|_{L^p(\mathbb{R}_0^2)}\\
& \leq \Big ( C_{R_0} \sum_{i=-1}^0 \| (w_{n+i}, \widetilde u_{n+i}, q_{n+i}, \zeta_{n+i}-\zeta_0) \|_{\widetilde X} +  C_{R_0} |\bar{a}|  + C \epsilon (R_0)\Big ) \\
& \quad \times \| (w_n-w_{n-1},\widetilde u_n-\widetilde u_{n-1}, q_n-q_{n-1}, \zeta_n-\zeta_{n-1})\|_{\widetilde{X}}.
\end{split}
\end{align}
Here the constant $C_{R_0}$ depends on $R_0$, while the constant $C$ is independent of $R_0$, and the number $\epsilon (R_0)$ becomes small enough when $R_0$ is large enough. The norm $\|\cdot \|_{\widetilde X}$ is defined by \eqref{def.X.n} and \eqref{def.X.n.diff}.

\section{Model equations for the right half-space problem}\label{sec.right.model}

For the right half - lower half iteration used in the proof of Proposition \ref{prop.decay.linear}, the core step is the analysis in the right half-space $\mathbb{R}_{1}^2=\{(r,z)|r> 1,z\in\mathbb{R}\}$. In this appendix we establish the key estimate for the solution to the following model problem:
\begin{equation}
    \begin{cases}
      (\widetilde{\Delta} +r^{-1}\partial_r-r^{-2})\omega=\partial_zf_r-\partial_rf_z+\partial_zS_1+\partial_rS_2\quad \textrm{in} \quad\mathbb{R}_{1}^2,\\
       (\widetilde{\Delta} +r^{-1}\partial_r -r^{-2})w=u_{r,0}\partial_r w_0+u_{z,0}\partial_z w_0+r^{-1}u_{r,0}w_0+S_3\quad \textrm{in} \quad\mathbb{R}_{1}^2,\\
       (\widetilde{\Delta} +r^{-1}\partial_r-r^{-2})\psi=\omega+\partial_zS_4\quad \textrm{in} \quad\mathbb{R}_{1}^2,\\
        u_r=\partial_z\psi\quad\textrm{in} \quad\mathbb{R}_{1}^2,\\
        u_z=-(\partial_r\psi+r^{-1}\psi)\quad\textrm{in} \quad\mathbb{R}_{1}^2,\\
         \omega=-\partial_z\varepsilon_r+\partial_r\varepsilon_z+\beta_2(r^{-1}\psi+\partial_r\psi-\varepsilon_z) \quad \textrm{on}\quad   r=1,\\
         \partial_rw=\widetilde{\beta}_1 w-\partial_r\varepsilon_w+\widetilde{\beta}_1\varepsilon_w \quad \textrm{on}\quad   r=1,\\
     \partial_z\psi=-\varepsilon_r\quad \textrm{on}\quad   r=1.\label{PDE.omegapsiS}
    \end{cases}
\end{equation}
Here $\varepsilon_w$, $\varepsilon_r$, $\varepsilon_z$, $u_{r,0}$, $w_0$ and $u_{z,0}$ are the given terms. Moreover, 
\begin{align}
\begin{split}
f_r & =u_{r,0}\partial_ru_{r,0}+u_{z,0}\partial_zu_{r,0}-r^{-1}w_0^2-2\bar{a} r^{-2}w_0,\\
f_{\theta} & =u_{r,0}\partial_rw_0+u_{z,0}\partial_zw_0+r^{-1}u_{r,0}w_0,\\
f_z & =u_{r,0}\partial_ru_{z,0}+u_{z,0}\partial_zu_{z,0}.
\end{split}
\end{align}
Let $\|\cdot\|_X$, $\|\cdot\|_Z$ be the norms defined as follows:
    \begin{align}
     \|v\|_{X} &=\|r^{\frac{1}{2}} v\|_{L_r^{\infty}L_z^2(\mathbb{R}_1^2)}+\|r v\|_{L_r^{\infty}L_z^{\infty}(\mathbb{R}_1^2)}+\|r^{\frac{3}{2}}\widetilde{\nabla} v\|_{L_r^{\infty}L_z^2(\mathbb{R}_1^2)}+\|r^2\widetilde{\nabla} v\|_{L_r^{\infty}L_z^{\infty}(\mathbb{R}_1^2)},\notag
     \end{align}
     \begin{align}
     \|(\varepsilon_w,\varepsilon_r,\varepsilon_z)\|_{Z}&=\|(1-\log|\xi|)^{-1}\widehat{\varepsilon_r}(1,\xi)\|_{L_{\xi}^{\infty}((-1,1))}+\|\xi^2\widehat{\varepsilon_r}(1,\xi)\|_{L_{\xi}^2(\mathbb{R})} \notag\\
     &+\|(1-\log|\xi|)^{-1}\widehat{\varepsilon_w}(1,\xi)\|_{L_{\xi}^{\infty}((-1,1))}+\|\xi\widehat{\varepsilon_w}(1,\xi)\|_{ L_{\xi}^2(\mathbb{R})}
     \notag\\
     &+\|(1-\log|\xi|)^{-1}\partial_r\widehat{\varepsilon_w}(1,\xi)\|_{L_{\xi}^{\infty}((-1,1))}+\|\xi\partial_r\widehat{\varepsilon_w}(1,\xi)\|_{L_{\xi}^2(\mathbb{R})} \notag\\
     &+\|(1-\log|\xi|)^{-1}\widehat{\varepsilon_z}(1,\xi)\|_{L_{\xi}^{\infty}((-1,1))}+\|\xi\widehat{\varepsilon_z}(1,\xi)\|_{L_{\xi}^2(\mathbb{R})} \notag\\
     &+\|(1-\log|\xi|)^{-1}\partial_r\widehat{\varepsilon_z}(1,\xi)\|_{L_{\xi}^{\infty}((-1,1))}+\|\xi\partial_r\widehat{\varepsilon_z}(1,\xi)\|_{L_{\xi}^2(\mathbb{R})}.\notag
    \end{align}
Then we have the following Lemma.
\begin{lem}\label{simple}
  Let $2<p<\infty$, \begin{align}
I(g,v_0)&:=\|r^2g\|_{L_r^{\infty}L_z^2(\mathbb{R}_1^2)}+\|r^2\widetilde{\nabla}g\|_{L^2(\mathbb{R}_1^2)}+\sup_{s>1}s^{\frac{5}{2}}\|\widetilde{\Delta} v_0\|_{L^2((s,s+1)\times\mathbb{R})},\notag
      \end{align}
      and
      \begin{align}
J_p(S_1,S_2,S_3,S_4)
&:=\|r^\frac{5}{2} S_1\|_{L_r^{\infty}L_z^2(\mathbb{R}_1^2)}+\|r^3\partial_zS_1\|_{L^2(\mathbb{R}_1^2)}+\|r^{\frac{5}{2}} S_2\|_{L_r^{\infty}L_z^2(\mathbb{R}_1^2)}\notag\\
&+\|r^{\frac{5}{2}}\widehat{S_2}\|_{L_r^{\infty}L_{\xi}^{\infty}(\mathbb{R}_1^2)}+\|r^3\partial_rS_2\|_{L^2(\mathbb{R}_1^2)}+\|r^{\frac{5}{2}} S_3\|_{L_r^{\infty}L_z^2(\mathbb{R}_1^2)}\notag\\
&+\|r^{\frac{1}{2}} S_4\|_{L_r^{\infty}L_z^2(\mathbb{R}_1^2)}+\|r^{\frac{3}{2}} \partial_z S_4\|_{L_r^{\infty}L_z^2(\mathbb{R}_1^2)}+\|r^2\partial_zS_4\|_{L_r^{\infty}L_z^{\infty}(\mathbb{R}_1^2)}\notag\\
&+\|r^{\frac{5}{2}}S_{4,1}\|_{L_r^pL_z^2(\mathbb{R}_1^2)}+\|r^2S_{4,2}\|_{L^{\infty}(\mathbb{R}_1)}+\sup_{s>1}s^2\|S_{4,2}\|_{W^{1-1/p,p}((s,s+1))},\notag
  \end{align}
  where
  \[\partial_z^2S_4(r,z)= S_{4,1}(r,z)+S_{4,2}(r)\delta_{z=0},\]
  and 
  \[S_{4,2}(r)=0 \quad\textrm{for}\quad 1\leq r \leq2,\]
with $\delta_{z=0}$ being the Dirac delta function. Assume that $I(g,v_0)+J_p(S_1,S_2,S_3,S_4)+\|(\varepsilon_r,\varepsilon_w,\varepsilon_z)\|_Z<\infty$, $v_0=u_{r,0}{\bf e}_r+w_0{\bf e}_{\theta}+u_{z,0}{\bf e}_z$ satisfies $\|v_0\|_X<\infty$, and that $\partial_ru_{r,0}+r^{-1}u_{r,0}+\partial_zu_{z,0}=g$ in $\mathbb{R}_1^2$.  Then there exists a solution $(\omega,\psi,u_r,w,u_z)$ of \eqref{PDE.omegapsiS} such that 
\begin{align}
\|v\|_{X}
     &\lesssim_p \|v_0\|_{X}\big(\|v_0\|_{X}+I(g,v_0)\big)+|\bar{a}| \|r^{\frac{1}{2}}w_0\|_{L_r^{\infty}L_z^2(\mathbb{R}_1^2)}+|\bar{a}| \|r^{\frac{3}{2}}\widetilde{\nabla}w_0\|_{L_r^{\infty}L_z^2(\mathbb{R}_1^2)}\notag\\
     &+J_p(S_1,S_2,S_3,S_4)+\|(\varepsilon_w,\varepsilon_r,\varepsilon_z)\|_{Z},\notag
\end{align} 
where $v=u_r{\bf e}_r+w{\bf e}_{\theta}+u_z{\bf e}_z$.
\end{lem}
\begin{proof}
We apply the Fourier transform with respect to $z$ and get 
\begin{equation}
(\partial_r^2-\xi^2+r^{-1}\partial_r-r^{-2})\widehat{\omega}(r,\xi)=\widehat{F}(r,\xi).
\end{equation}
Here $F=\partial_zf_r-\partial_rf_z+\partial_zS_1+\partial_rS_2$, 
   \begin{equation}
       \widehat{\omega}(r,\xi)=\mathcal{F}(\omega)(r,\xi)=\int_{-\infty}^{\infty}\omega(r,z)e^{-i\xi z}dz.
   \end{equation}
Let $l=r|\xi|$, we have 
\begin{equation}
    (\partial_l^2+l^{-1}\partial_l-(l^{-2}+1))\xi^2\widehat{\omega}(|\xi|^{-1}l,\xi)=\widehat{F}(|\xi|^{-1}l,\xi),
\end{equation}
which is the modified Bessel equation with respect to $l$. According to \cite[Section 5.9, Section 5.16]{silverman1972special}, we have
    \begin{align}
        \xi^2\widehat{\omega}(|\xi|^{-1}l,\xi)&=-K_1(l)\Big(\int_{|\xi|}^l sI_1(s)\widehat{F}(|\xi|^{-1}s,\xi)ds+\xi^2C_1(\xi)\Big) 
-I_1(l)\int_l^{\infty}sK_1(s)\widehat{F}(|\xi|^{-1}s,\xi)ds,\notag\\
    \xi^2\widehat{\omega}(r,\xi)&=-K_1(r|\xi|)\Big(\int_1^r s\xi^2 I_1(s|\xi|)\widehat{F}(s,\xi)ds+\xi^2C_1(\xi)\Big)-I_1(r|\xi|)\int_r^{\infty}s\xi^2 K_1(s|\xi|)\widehat{F}(s,\xi)ds,\notag\\
    \widehat{\omega}(r,\xi)&=-K_1(r|\xi|)\Big(\int_1^r s I_1(s|\xi|)\widehat{F}(s,\xi)ds+C_1(\xi)\Big)-I_1(r|\xi|)\int_r^{\infty}s K_1(s|\xi|)\widehat{F}(s,\xi)ds,\label{omega}
    \end{align}
    with \begin{align}
        C_1(\xi)&=-\frac{1}{K_1(|\xi|)}\Big(\widehat{\omega}(1,\xi)+\int_{1}^{\infty}s I_1(|\xi|)K_1(s|\xi|)\widehat{F}(s,\xi)ds\Big),\\
        \widehat{\omega}(1,\xi)&=\partial_r\widehat{\varepsilon_z}(1,\xi)-i\xi\widehat{\varepsilon_r}(1,\xi)-\beta_2\widehat{\varepsilon_z}(1,\xi)+\beta_2\widehat{\psi}(1,\xi)+\beta_2 \partial_r\widehat{\psi}(1,\xi).\label{C1}
    \end{align}
     
    Here, $I_1, K_1$ are the modified Bessel functions. According to \cite[Chapter 5.7 and 5.16]{silverman1972special}, for any $n\in\{1,2,3,...\}$, we have 
    \begin{align}
     I_0(s)&=\begin{cases}
            1+O(s^2),\quad\textrm{for}\quad 0<s<1,\\
            (2\pi s)^{-\frac{1}{2}}e^{s}+O((2\pi s)^{-\frac{3}{2}}e^{s}),\quad\textrm{for} \quad s\geq1,\label{I0}
        \end{cases}\\
        I_n(s)&=\begin{cases}
            (2^{n}n!)^{-1}s^n+O(s^{2+n}),\quad\textrm{for}\quad 0<s<1,\\
            (2\pi s)^{-\frac{1}{2}}e^{s}+O((2\pi s)^{-\frac{3}{2}}e^{s}),\quad\textrm{for} \quad s\geq1,\label{In}
        \end{cases}\\
         K_0(s)&=\begin{cases}
           -\log s+O(1),\quad\textrm{for}\quad 0<s<1,\\
            (2\pi^{-1} s)^{-\frac{1}{2}}e^{-s}+O((2\pi^{-1} s)^{-\frac{3}{2}}e^{-s}),\quad\textrm{for} \quad s\geq1, \label{K0}
            \end{cases}\\
        K_n(s)&=\begin{cases}
           2^{n-1}(n-1)!s^{-n}+O(s^{2-n}),\quad\textrm{for}\quad 0<s<1,\\
             (2\pi^{-1} s)^{-\frac{1}{2}}e^{-s}+O((2\pi^{-1} s)^{-\frac{3}{2}}e^{-s}),\quad\textrm{for} \quad s\geq1, \label{Kn}
            \end{cases}
    \end{align}
   Moreover, for any $n\in \mathbb{N}$, \begin{equation}
       I_n=I_{-n}, \quad K_n=K_{-n},\quad I_n'=\frac{1}{2}(I_{n+1}+I_{n-1}),\quad K_n'=-\frac{1}{2}(K_{n+1}+K_{n-1}).\label{InI-nKnK-n}
    \end{equation}
    Analogous to \eqref{omega}, we have 
    \begin{align}
         \widehat{\psi}(r,\xi)&=-K_1(r|\xi|)\Big(\int_1^r s I_1(s|\xi|)\mathcal{F}(\omega+\partial_z S_4)(s,\xi)ds+C_2(\xi)\Big)\notag\\
         &-I_1(r|\xi|)\int_r^{\infty}s K_1(s|\xi|)\mathcal{F}(\omega+\partial_z S_4)(s,\xi)ds,\label{psi}
    \end{align}
    with 
    \begin{align}
         C_2(\xi)&=-\frac{1}{K_1(|\xi|)}\Big(\int_{1}^{\infty}s I_1(|\xi|)K_1(s|\xi|)\mathcal{F}(\omega+\partial_z S_4)(s,\xi)ds-(i\xi)^{-1}\widehat{\varepsilon_r}(1,\xi)\Big).\label{C2}\\
    \end{align}
    Let
    \begin{align}
        D_1(r,\xi)=K_1(r|\xi|)\int_1^r s I_1(s|\xi|)\widehat{F}(s,\xi)ds,\\
        D_2(r,\xi)=I_1(r|\xi|)\int_r^{\infty}s K_1(s|\xi|)\widehat{F}(s,\xi)ds,
    \end{align}
   then $\widehat{\omega}(r,\xi)=-D_1(r,\xi)-D_2(r,\xi)-K_1(r|\xi|)C_1(\xi)$. We start with the estimates of $D_1(r,\xi)$. Since $F=\partial_zf_r-\partial_rf_z+\partial_zS_1+\partial_rS_2$, we have
   $$D_1(r,\xi)=K_1(r|\xi|)\int_1^r s I_1(s|\xi|)\mathcal{F}(\partial_zf_r-\partial_rf_z+\partial_zS_1+\partial_rS_2)(s,\xi)ds.$$ According to \eqref{I0}-\eqref{Kn}, 
   \begin{align}
            &\Big|K_1(r|\xi|)\int_1^r s I_1(s|\xi|)\widehat{\partial_zf_r}(s,\xi)ds\Big|\notag\\
            &\lesssim I_{|\xi|<r^{-1}}\int_{1}^{r}s^2r^{-1}|\xi\widehat{f_r}(s,\xi)|ds+I_{r^{-1}<|\xi|<1}\int_{1}^{|\xi|^{-1}}s^2r^{-\frac{1}{2}}|\xi|^{\frac{3}{2}}e^{-r|\xi|}|\widehat{f_r}(s,\xi)|ds\notag\\
           & +I_{r^{-1}<|\xi|<1}\int_{|\xi|^{-1}}^{r}s^{\frac{1}{2}}r^{-\frac{1}{2}}e^{(s-r)|\xi|}|\widehat{f_r}(s,\xi)|ds+I_{|\xi|>1}\int_{1}^{r}s^{\frac{1}{2}}r^{-\frac{1}{2}}e^{(s-r)|\xi|}|\widehat{f_r}(s,\xi)|ds.
           \label{D11}
        \end{align}
        For the $L_{\xi}^1$ estimate, we have 
        \begin{align}
        &\int_{\xi\in\mathbb{R}}\Big|K_1(r|\xi|)\int_1^r s I_1(s|\xi|)\widehat{\partial_zf_r}(s,\xi)ds\Big|d\xi\notag\\
                &\lesssim \int_1^r \int_{|\xi|<r^{-1}}s^2r^{-1}|\xi\widehat{f_r}(s,\xi)|d\xi ds\notag\\
                &+\int_1^r\int_{r^{-1}<|\xi|<s^{-1}}s^2r^{-\frac{1}{2}}|\xi|^{\frac{3}{2}}e^{-r|\xi|}|\widehat{f_r}(s,\xi)|d\xi ds\notag\\
                &+\int_1^r\int_{|\xi|>s^{-1}} s^{\frac{1}{2}}r^{-\frac{1}{2}}e^{(s-r)|\xi|}|\widehat{f_r}(s,\xi)|d\xi ds\notag\\
                &\lesssim \int_1^r s^2r^{-1}\Big(\int_{|\xi|<r^{-1}}\xi^2d\xi\Big)^{\frac{1}{2}}\|\widehat{f_r}(s,\xi)\|_{L_{\xi}^2(\mathbb{R})}ds\notag\\
                &+\int_1^rs^2r^{-\frac{1}{2}}\Big(\int_{r^{-1}<|\xi|<s^{-1}}|\xi|^{3}e^{-2r|\xi|}d\xi\Big)^{\frac{1}{2}}\|\widehat{f_r}(s,\xi)\|_{L_{\xi}^2(\mathbb{R})}ds\notag\\
                &+\int_1^r s^{\frac{1}{2}}r^{-\frac{1}{2}}\Big(\int_{|\xi|>s^{-1}}e^{2(s-r)|\xi|}d\xi\Big)^{\frac{1}{2}}\|\widehat{f_r}(s,\xi)\|_{L_{\xi}^2(\mathbb{R})}ds\notag\\
                &\lesssim \int_1^r s^2r^{-1}\Big(\int_{|\xi|<r^{-1}}\xi^2d\xi\Big)^{\frac{1}{2}}s^{-\frac{5}{2}}s^{\frac{5}{2}}\|\widehat{f_r}(s,\xi)\|_{L_{\xi}^2(\mathbb{R})}ds\notag\\
                &+\int_1^r s^2r^{-\frac{1}{2}}\Big(\int_{r^{-1}<|\xi|<s^{-1}}|\xi|^{3}e^{-2r|\xi|}d\xi\Big)^{\frac{1}{2}}s^{-\frac{5}{2}}s^{\frac{5}{2}}\|\widehat{f_r}(s,\xi)\|_{L_{\xi}^2(\mathbb{R})}ds\notag\\
                &+\int_1^rs^{\frac{1}{2}}r^{-\frac{1}{2}}\Big(\int_{|\xi|>s^{-1}}e^{2(s-r)|\xi|}d\xi\Big)^{\frac{1}{2}}s^{-\frac{5}{2}}s^{\frac{5}{2}}\|\widehat{f_r}(s,\xi)\|_{L_{\xi}^2(\mathbb{R})}ds\notag\\
            &\lesssim r^{-2}\sup_{1<s<r}s^{\frac{5}{2}}\|f_r(s,z)\|_{L_{z}^2(\mathbb{R})}+\int_1^r s^{-2}r^{-\frac{1}{2}}(r-s)^{-\frac{1}{2}}e^{1-s^{-1}r}ds \sup_{1<s<r}s^{\frac{5}{2}}\|f_r(s,z)\|_{L_{z}^2(\mathbb{R})}\notag\\
                &\lesssim  r^{-2}\sup_{1<s<r}s^{\frac{5}{2}}\|f_r(s,z)\|_{L_{z}^2(\mathbb{R})}+r^{-2}\int_{1}^{r}t^{\frac{1}{2}}(t-1)^{-\frac{1}{2}}e^{1-t}dt\sup_{1<s<r}s^{\frac{5}{2}}\|f_r(s,z)\|_{L_{z}^2(\mathbb{R})}\label{ts-1}\\
                &\lesssim r^{-2}\sup_{1<s<r}s^{\frac{5}{2}}\|f_r(s,z)\|_{L_{z}^2(\mathbb{R})}.\label{D12}
        \end{align}
          Here $t=s^{-1}r$ in \eqref{ts-1}. Recalling $f_r=(u_{r,0}\partial_r+u_{z,0}\partial_z)u_{r,0}-r^{-1}w_0^2-2\bar{a}r^{-2}w_0$, we obtain that
    \begin{align}
    &\int_{\xi\in\mathbb{R}}\Big|K_1(r|\xi|)\int_1^r s I_1(s|\xi|)\widehat{\partial_zf_r}(s,\xi)ds\Big|d\xi\notag\\
                &\lesssim r^{-2}\sup_{1<s<r}s^{\frac{5}{2}}\|\widetilde{u}_0(s,z)\|_{L_z^{\infty}(\mathbb{R})}\|\widetilde{\nabla}\widetilde{u}_0(s,z)\|_{L_z^2(\mathbb{R})}+ r^{-2}\sup_{1<s<r}s^{\frac{3}{2}}\|w_0(s,z)\|_{L_z^{\infty}(\mathbb{R})}\|w_0(s,z)\|_{L_z^2(\mathbb{R})}\notag\\
                &+\bar{a}r^{-2}\sup_{1<s<r}s^{\frac{1}{2}}\|w_0(s,z)\|_{L_z^2(\mathbb{R})}.\label{D13}
    \end{align}
    Similarly, for the $L_{\xi}^2$ estimate, we have
    \begin{align}
        &\Big(\int_{\xi\in\mathbb{R}}\Big|K_1(r|\xi|)\int_1^r s I_1(s|\xi|)\widehat{\partial_zf_r}(s,\xi)ds\Big|^2 d\xi\Big)^\frac{1}{2}\notag\\
                &\lesssim \int_1^r s^2r^{-1}\Big(\int_{|\xi|<r^{-1}}|\xi\widehat{f_r}(s,\xi)|^2d\xi\Big)^{\frac{1}{2}} ds+\int_1^r s^2r^{-\frac{1}{2}}\Big(\int_{r^{-1}<|\xi|<s^{-1}}|\xi|^{3}e^{-2r|\xi|}|\widehat{f_r}(s,\xi)|^2 d\xi\Big)^{\frac{1}{2}} ds\notag\\
                &+\int_1^r s^{\frac{1}{2}}r^{-\frac{1}{2}}\Big(\int_{|\xi|>s^{-1}} e^{2(s-r)|\xi|}|\widehat{f_r}(s,\xi)|^2 d\xi\Big)^{\frac{1}{2}} ds\notag\\
                &\lesssim  \int_1^r s^2r^{-2}\Big(\int_{|\xi|<r^{-1}}|\widehat{f_r}(s,\xi)|^2d\xi\Big)^{\frac{1}{2}} ds+\int_1^r s^2r^{-2}\Big(\int_{r^{-1}<|\xi|<s^{-1}}|r\xi|^{3}e^{-2r|\xi|}|\widehat{f_r}(s,\xi)|^2 d\xi\Big)^{\frac{1}{2}} ds\notag\\
                &+\int_1^r s^{\frac{1}{2}}r^{-\frac{1}{2}}e^{1-s^{-1}r}\Big(\int_{|\xi|>s^{-1}} |\widehat{f_r}(s,\xi)|^2 d\xi\Big)^{\frac{1}{2}} ds\notag\\
                 &\lesssim r^{-\frac{3}{2}}\sup_{1<s<r}s^{\frac{5}{2}}\|f_r(s,z)\|_{L_{z}^2(\mathbb{R})}+r^{-\frac{3}{2}}\int_1^r e^{1-t}dt \sup_{1<s<r}s^{\frac{5}{2}}\|f_r(s,z)\|_{L_{z}^2(\mathbb{R})} \label{e1-t}\\
                  &\lesssim r^{-\frac{3}{2}}\sup_{1<s<r}s^{\frac{5}{2}}\|\widetilde{u}_0(s,\cdot)\|_{L_z^{\infty}(\mathbb{R})}\|\widetilde{\nabla}\widetilde{u}_0(s,z)\|_{L_z^2(\mathbb{R})}+ r^{-\frac{3}{2}}\sup_{1<s<r}s^{\frac{3}{2}}\|w_0(s,\cdot)\|_{L_z^{\infty}(\mathbb{R})}\|w_0(s,z)\|_{L_z^2(\mathbb{R})}\notag\\
                &+\bar{a}r^{-\frac{3}{2}}\sup_{1<s<r}s^{\frac{1}{2}}\|w_0(s,z)\|_{L_z^2(\mathbb{R})}. \label{D14}
        \end{align}
       Here $t=s^{-1}r$ in \eqref{e1-t}. Analogously, for $\partial_zS_1$, we have
       \begin{equation}
           \int_{\xi\in\mathbb{R}}\Big|K_1(r|\xi|)\int_1^r s I_1(s|\xi|)\widehat{\partial_zS_1}(s,\xi)ds\Big|d\xi\lesssim r^{-2}\sup_{1<s<r}s^{\frac{5}{2}}\|S_1(s,z)\|_{L_z^2(\mathbb{R})},
       \end{equation}
       and
       \begin{equation}
            \Big(\int_{\xi\in\mathbb{R}}\Big|K_1(r|\xi|)\int_1^r s I_1(s|\xi|)\widehat{\partial_zS_1}(s,\xi)ds\Big|^2d\xi\Big)^{\frac{1}{2}}\lesssim r^{-\frac{3}{2}}\sup_{1<s<r}s^{\frac{5}{2}}\|S_1(s,z)\|_{L_z^2(\mathbb{R})}.
       \end{equation}
        As for $\partial_r f_z$, by using the divergence condition, we have \begin{align}
\partial_rf_z&=\partial_r((u_{r,0}\partial_r+u_{z,0}\partial_z)u_{z,0})\notag\\
&=\partial_r(\partial_r(u_{r,0}u_{z,0})-u_{z,0}\partial_ru_{r,0}+u_{z,0}\partial_zu_{z,0})\notag\\
&=\partial_r(\partial_r(u_{r,0}u_{z,0})-gu_{z,0}+r^{-1}u_{r,0}u_{z,0}+2u_{z,0}\partial_zu_{z,0}).\label{dvf}
        \end{align} 
   For simplicity, we write $v$ in place of $v_0$ in the following computations unless stated otherwise. Therefore, by \eqref{dvf}, we obtain that
        \begin{align}
            &K_1(r|\xi|)\int_{1}^{r} sI_1(s|\xi|)\widehat{\partial_sf_z}(s,\xi)ds\notag\\
            &=rK_1(r|\xi|)I_1(r|\xi|)\mathcal{F}(\partial_r(u_ru_z)-gu_z+r^{-1}u_ru_z+2u_z\partial_zu_z)(r,\xi)\notag\\
            &-K_1(r|\xi|)I_1(|\xi|)\mathcal{F}(\partial_r(u_ru_z)-gu_z+u_ru_z+2u_z\partial_zu_z)(1,\xi)\notag\\
            &-\int_{1}^{r}K_1(r|\xi|)(I_1(s|\xi|)+s|\xi|I_1'(s|\xi|))\mathcal{F}(\partial_s(u_ru_z)-gu_z+s^{-1}u_ru_z+2u_z\partial_zu_z)(s,\xi)ds \notag\\
            &=M_1-\int_{1}^{r}K_1(r|\xi|)(I_1(s|\xi|)+s|\xi|I_1'(s|\xi|))\mathcal{F}(\partial_s(u_ru_z)-gu_z+s^{-1}u_ru_z+2u_z\partial_zu_z)(s,\xi)ds.\label{M1-int}
            \end{align}
    Using integration by parts once again, we obtain that
            \begin{align}
            &-\int_{1}^{r}K_1(r|\xi|)(I_1(s|\xi|)+s|\xi|I_1'(s|\xi|))\mathcal{F}(\partial_s(u_ru_z)-gu_z+s^{-1}u_ru_z+2u_z\partial_zu_z)(s,\xi)ds\notag\\
            &=-K_1(r|\xi|)(I_1(r|\xi|)+r|\xi|I_1'(r|\xi|))\widehat{u_ru_z}(r,\xi)+K_1(r|\xi|)(I_1(|\xi|)+|\xi|I_1'(|\xi|))\widehat{u_ru_z}(1,\xi)\notag\\
            &+\int_{1}^{r}K_1(r|\xi|)(|\xi|I_1'(s|\xi|)+s\xi^2I_1''(s|\xi|)-s^{-1}I_1(s|\xi|))\widehat{u_ru_z}(s,\xi)ds\label{twiceintegrationbyparts}\\
            &+\int_{1}^{r}K_1(r|\xi|)(I_1(s|\xi|)+s|\xi|I_1'(s|\xi|))\mathcal{F}((g-2\partial_zu_z)u_z)(s,\xi)ds\notag\\
            &=M_2+M_3+M_4.\label{M2M3M4}
        \end{align}
       One can roughly check that if $\|\widehat{f_z}(s,\xi)\|_{L_{\xi}^{\infty}(\mathbb{R})}$ decays as $s^{-2}$, then \eqref{M1-int} decays as $r^{-1}\log r$ for $|\xi|<r^{-1}$, which is subcritical. However, \eqref{twiceintegrationbyparts} decays fast enough since the lower-order terms of $\xi$ cancel each other for low frequencies. Therefore, \eqref{dvf} is necessary here to ensure the critical decay. For precise computations, we start with $M_1$.
        \begin{align}
|M_1(r,\xi)|&\leq|rK_1(r|\xi|)I_1(r|\xi|)\mathcal{F}(\partial_r(u_ru_z)-gu_z+r^{-1}u_ru_z+\partial_z(u_z^2))(r,\xi)|\notag\\
             &+|K_1(r|\xi|)I_1(|\xi|)\mathcal{F}(\partial_r(u_ru_z)-gu_z+u_ru_z+\partial_z(u_z^2))(1,\xi)|\notag\\
            &\lesssim r|\mathcal{F}(\partial_r(u_ru_z)-gu_z+r^{-1}u_ru_z+\partial_z(u_z^2))(r,\xi)|I_{|\xi|<r^{-1}}\notag\\
            &+|\xi|^{-1}|\mathcal{F}(\partial_r(u_ru_z)-gu_z+r^{-1}u_ru_z+\partial_z(u_z^2))(r,\xi)|I_{|\xi|>r^{-1}}\notag\\
            &+r^{-1}|\mathcal{F}(\partial_r(u_ru_z)-gu_z+u_ru_z+\partial_z(u_z^2))(1,\xi)|I_{|\xi|<r^{-1}}\notag\\
            &+r^{-\frac{1}{2}}|\xi|^{\frac{1}{2}}e^{-r|\xi|}|\mathcal{F}(\partial_r(u_ru_z)-gu_z+u_ru_z+\partial_z(u_z^2))(1,\xi)|I_{r^{-1}<|\xi|<1}\notag\\
            &+r^{-\frac{1}{2}}|\xi|^{-1}e^{(1-r)|\xi|}|\mathcal{F}(\partial_r(u_ru_z)-gu_z+u_ru_z+\partial_z(u_z^2))(1,\xi)|I_{|\xi|>1}\notag\\
            &\lesssim (r^{-1}I_{|\xi|<r^{-1}}+r^{-2}|\xi|^{-1}I_{|\xi|>r^{-1}}+r^{-\frac{1}{2}}|\xi|^{\frac{1}{2}}e^{-r|\xi|}I_{r^{-1}<|\xi|<1}+r^{-\frac{1}{2}}|\xi|^{-1}e^{(1-r)|\xi|}I_{|\xi|>1})\notag\\
            &\sup_{1<s<r}(s\|\widetilde{u}(s,z)\|_{L_z^2(\mathbb{R})}^2+s^2\|g(s,z)\|_{L_z^2(\mathbb{R})}\|\widetilde{u}(s,z)\|_{L_z^2(\mathbb{R})}+s^2\|\widetilde{u}(s,z)\|_{L_z^2(\mathbb{R})}\|\widetilde{\nabla} \widetilde{u}(s,z)\|_{L_z^2(\mathbb{R})})\notag\\
            &\lesssim r^{-1}\sup_{1<s<r}(s\|\widetilde{u}(s,z)\|_{L_z^2(\mathbb{R})}+s^2\|g(s,z)\|_{L_z^2(\mathbb{R})}+s^2\|\widetilde{\nabla} \widetilde{u}(s,z)\|_{L_z^2(\mathbb{R})})\|\widetilde{u}(s,z)\|_{L_z^2(\mathbb{R})}.\label{M1Linfty}
        \end{align}
         \begin{align}
        &\int_{\mathbb{R}}|M_1(r,\xi)d\xi|\notag\\
        &\lesssim \int_{\mathbb{R}}r|\mathcal{F}(\partial_r(u_ru_z)-gu_z+r^{-1}u_ru_z+\partial_z(u_z^2))(r,\xi)|I_{|\xi|<r^{-1}}d\xi\notag\\
            &+\int_{\mathbb{R}}|\xi|^{-1}|\mathcal{F}(\partial_r(u_ru_z)-gu_z+r^{-1}u_ru_z+\partial_z(u_z^2))(r,\xi)|I_{|\xi|>r^{-1}}d\xi \notag\\
            &+\int_{\mathbb{R}}r^{-1}|\mathcal{F}(\partial_r(u_ru_z)-gu_z+u_ru_z+\partial_z(u_z^2))(1,\xi)|I_{|\xi|<r^{-1}}d\xi\notag\\
            &+\int_{\mathbb{R}}r^{-\frac{1}{2}}|\xi|^{\frac{1}{2}}e^{-r|\xi|}|\mathcal{F}(\partial_r(u_ru_z)-gu_z+u_ru_z+\partial_z(u_z^2))(1,\xi)|I_{r^{-1}<|\xi|<1}d\xi\notag\\
            &+\int_{\mathbb{R}}r^{-\frac{1}{2}}|\xi|^{-1}e^{(1-r)|\xi|}|\mathcal{F}(\partial_r(u_ru_z)-gu_z+u_ru_z+\partial_z(u_z^2))(1,\xi)|I_{|\xi|>1}d\xi\notag\\
            &\lesssim \|\mathcal{F}(\partial_r(u_ru_z)-gu_z+r^{-1}u_ru_z+\partial_z(u_z^2))(r,\xi)\|_{L_{\xi}^{\infty}(\mathbb{R})}\notag\\
            &+\Big(\int_{|\xi|>r^{-1}}\xi^{-2}d\xi\Big)^{\frac{1}{2}}\Big(\int_{\mathbb{R}}|\mathcal{F}(\partial_r(u_ru_z)-gu_z+r^{-1}u_ru_z+\partial_z(u_z^2))(r,\xi)|^2d\xi\Big)^{\frac{1}{2}} \notag\\
            &+r^{-2}\|\mathcal{F}(\partial_r(u_ru_z)-gu_z+u_ru_z+\partial_z(u_z^2))(1,\xi)\|_{L_{\xi}^{\infty}(\mathbb{R})}\notag\\
            &+\int_{1<|r\xi|<r}|r\xi|^{\frac{1}{2}}r^{-2}e^{-r|\xi|}d(r\xi)\|\mathcal{F}(\partial_r(u_ru_z)-gu_z+u_ru_z+\partial_z(u_z^2))(1,\xi)\|_{L_{\xi}^{\infty}(\mathbb{R})}\notag\\
            &+\Big(\int_{|\xi|>1}r^{-1}\xi^{-2}e^{2(1-r)|\xi|}d\xi\Big)^{\frac{1}{2}}\Big(\int_{\mathbb{R}}|\mathcal{F}(\partial_r(u_ru_z)-gu_z+u_ru_z+\partial_z(u_z^2))(1,\xi)|^2d\xi\Big)^{\frac{1}{2}}\notag\\
            &\lesssim r^{-2}\sup_{1<s<r}s^{\frac{1}{2}}\|\widetilde{u}(s,z)\|_{L_z^2(\mathbb{R})}(s^{\frac{1}{2}}\|\widetilde{u}(s,z)\|_{L_z^2(\mathbb{R})}+s^{\frac{3}{2}}\|g(s,z)\|_{L_z^2(\mathbb{R})}+s^{\frac{3}{2}}\|\widetilde{\nabla}\widetilde{u}(s,z)\|_{L_z^2(\mathbb{R})})\notag\\
            &+r^{-2}\sup_{1<s<r}s\|\widetilde{u}(s,z)\|_{L_z^{\infty}(\mathbb{R})}(s^{\frac{1}{2}}\|\widetilde{u}(s,z)\|_{L_z^2(\mathbb{R})}+s^{\frac{3}{2}}\|g(s,z)\|_{L_z^2(\mathbb{R})}+s^{\frac{3}{2}}\|\widetilde{\nabla}\widetilde{u}(s,z)\|_{L_z^2(\mathbb{R})}).
        \end{align}
        Similarly, we have
        \begin{align}
            |M_2(r,\xi)|&=|K_1(r|\xi|)(I_1(r|\xi|)+r|\xi|I_1'(r|\xi|))\widehat{u_ru_z}(r,\xi)+K_1(r|\xi|)(I_1(|\xi|)+|\xi|I_1'(|\xi|))\widehat{u_ru_z}(1,\xi) |\notag\\
            &\lesssim r^{-1}\sup_{1<s<r}s\|u_r(s,z)\|_{L_z^2(\mathbb{R})}\|u_z(s,z)\|_{L_z^2(\mathbb{R})}.\label{M2Linfty}
        \end{align}
         \begin{align}
        \int_{\mathbb{R}}|M_2(r,\xi)|d\xi&\lesssim \int_{|\xi|<r^{-1}} |\widehat{u_ru_z}(r,\xi)| d\xi+\int_{|\xi|>r^{-1}} (|r\xi|^{-1}+1)|\widehat{u_ru_z}(r,\xi)| d\xi \notag\\
        &+\int_{|\xi|<r^{-1}} r^{-1}|\widehat{u_ru_z}(1,\xi)| d\xi+\int_{r^{-1}<|\xi|<1}r^{-\frac{1}{2}}|\xi|^{\frac{1}{2}}e^{-r|\xi|}|\widehat{u_ru_z}(1,\xi)| d\xi\notag\\
        &+\int_{|\xi|>1}(1+|\xi|^{-1})r^{-\frac{1}{2}}e^{(1-r)|\xi|}|\widehat{u_ru_z}(1,\xi)| d\xi   \notag\\
        &\lesssim r^{-1} \|\widehat{u_ru_z}(r,\cdot)\|_{L_{\xi}^{\infty}(\mathbb{R})}+ \int_{|\xi|>r^{-1}} |\widehat{u_ru_z}(r,\xi)| d\xi+r^{-2}\|\widehat{u_ru_z}(1,\cdot)\|_{L_{\xi}^{\infty}(\mathbb{R})}\notag\\
        &+\int_{|\xi|>1}r^{-\frac{1}{2}}e^{(1-r)}|\widehat{u_ru_z}(1,\xi)| d\xi               \notag\\
        &\lesssim r^{-2}\sup_{1<s<r}s\|\widetilde{u}(s,z)\|_{L_z^2(\mathbb{R})}^2+\int_{|\xi|>r^{-1}} |\xi|^{-1}|\xi\widehat{u_ru_z}(r,\xi)| d\xi\notag\\
        &+\int_{|\xi|>1}r^{-\frac{1}{2}}e^{(1-r)}|\xi|^{-1}|\xi\widehat{u_ru_z}(1,\xi)| d\xi   \notag\\
         &\lesssim r^{-2}\sup_{1<s<r}(s\|\widetilde{u}(s,z)\|_{L_z^2(\mathbb{R})}^2+s^{\frac{5}{2}}\|\widetilde{u}(s,z)\|_{L_z^\infty}\|\partial_z\widetilde{u}(s,z)\|_{L_z^2(\mathbb{R})}).
        \end{align}
        As for $M_3$, noticing that $|\xi|I_1'(s|\xi|)-s^{-1}I_1(s|\xi|)=O(s^2|\xi|^3)$ for $s|\xi|<1$, we have
         \begin{align}
            |M_3(r,\xi)|&\lesssim I_{|\xi|<r^{-1}}\int_1^r (s|\xi|)^2r^{-1}|\widehat{u_ru_z}(s,\xi)|ds+I_{r^{-1}<|\xi|<1}\int_{1}^{|\xi|^{-1}}s^2|\xi|^{\frac{5}{2}}r^{-\frac{1}{2}}e^{-r|\xi|}|\widehat{u_ru_z}(s,\xi)|ds\notag\\
           & +I_{r^{-1}<|\xi|<1}\int_{|\xi|^{-1}}^r ((sr)^{-\frac{1}{2}}+s^{\frac{1}{2}}r^{-\frac{1}{2}}|\xi|+s^{-\frac{3}{2}}r^{-\frac{1}{2}}|\xi|^{-1})e^{(s-r)|\xi|}|\widehat{u_ru_z}(s,\xi)|ds\notag\\
           &+I_{|\xi|>1}\int_1^r ((sr)^{-\frac{1}{2}}+s^{\frac{1}{2}}r^{-\frac{1}{2}}|\xi|+s^{-\frac{3}{2}}r^{-\frac{1}{2}}|\xi|^{-1})e^{(s-r)|\xi|}|\widehat{u_ru_z}(s,\xi)|ds \notag\\
           &\lesssim r^{-1} \sup_{1<s<r}s\|\widehat{u_ru_z}(s,\xi)\|_{L_{\xi}^{\infty}(\mathbb{R})}\notag\\
           &\lesssim r^{-1} \sup_{1<s<r}s\|\widetilde{u}(s,z)\|_{L_z^2(\mathbb{R})}^2.\label{M3Linfty}
        \end{align}
             \begin{align}
            &\int_{\mathbb{R}}|M_3(r,\xi)|d\xi\notag\\
            &\lesssim\int_{|\xi|<r^{-1}}r^{-1} \sup_{1<s<r}s\|\widetilde{u}(s,z)\|_{L_z^2(\mathbb{R})}^2d\xi+\int_{r^{-1}<|\xi|<1}\int_{1}^{|\xi|^{-1}}s^2|\xi|^{\frac{5}{2}}r^{-\frac{1}{2}}e^{-r|\xi|}|\widehat{u_ru_z}(s,\xi)|dsd\xi\notag\\
           & +\int_{r^{-1}<|\xi|<1}\int_{|\xi|^{-1}}^r ((sr)^{-\frac{1}{2}}+s^{\frac{1}{2}}r^{-\frac{1}{2}}|\xi|+s^{-\frac{3}{2}}r^{-\frac{1}{2}}|\xi|^{-1})e^{(s-r)|\xi|}|\widehat{u_ru_z}(s,\xi)|dsd\xi\notag\\
           &+\int_{|\xi|>1}\int_1^r ((sr)^{-\frac{1}{2}}+s^{\frac{1}{2}}r^{-\frac{1}{2}}|\xi|+s^{-\frac{3}{2}}r^{-\frac{1}{2}}|\xi|^{-1})e^{(s-r)|\xi|}|\widehat{u_ru_z}(s,\xi)|dsd\xi \notag\\
           &\lesssim r^{-2} \sup_{1<s<r}s\|\widetilde{u}(s,z)\|_{L_z^2(\mathbb{R})}^2+\int_{r^{-1}<|\xi|<1} r^{-\frac{1}{2}}|\xi|^{\frac{1}{2}}e^{-r|\xi|}\sup_{1<s<r}s\|\widehat{u_ru_z}(s,\xi)\|_{L_{\xi}^{\infty}(\mathbb{R})} d\xi \notag\\
           &+\int_1^r\int_{s^{-1}<|\xi|<1} (sr)^{-\frac{1}{2}}e^{(s-r)|\xi|}|\widehat{u_ru_z}(s,\xi)|+s^{\frac{1}{2}}r^{-\frac{1}{2}}e^{(s-r)|\xi|}|\xi\widehat{u_ru_z}(s,\xi)|d\xi ds\notag\\
           &+\int_1^r \int_{|\xi|>1} s^{\frac{1}{2}}r^{-\frac{1}{2}}e^{(s-r)|\xi|}|\xi\widehat{u_ru_z}(s,\xi)|d\xi ds\notag\\
           &\lesssim r^{-2} \sup_{1<s<r}s\|\widetilde{u}(s,z)\|_{L_z^2(\mathbb{R})}^2+r^{-2}\int_{1<r|\xi|<r} |r\xi|^{\frac{1}{2}}e^{-r|\xi|}\sup_{1<s<r}s\|\widetilde{u}(s,z)\|_{L_z^2(\mathbb{R})}^2d(r\xi)\notag\\
           &+\int_1^r \Big(\int_{s^{-1}<|\xi|<1}(sr)^{-1}e^{2(s-r)|\xi|}d\xi \Big)^{\frac{1}{2}}\|u_ru_z(s,z)\|_{L_z^2(\mathbb{R})}  ds\notag\\
           &+\int_1^r \Big(\int_{|\xi|>s^{-1}} sr^{-1}e^{2(s-r)|\xi|}d\xi\Big)^{\frac{1}{2}}\|\partial_z(u_ru_z)(s,z)\|_{L_z^2(\mathbb{R})} ds\notag\\
             &\lesssim r^{-2} \sup_{1<s<r}s\|\widetilde{u}(s,z)\|_{L_z^2(\mathbb{R})}^2\notag\\
             &+r^{-2}\int_1^r t^{\frac{1}{2}}(t-1)^{-\frac{1}{2}}e^{1-t} dt\sup_{1<s<r}s\|\widetilde{u}(s,\cdot)\|_{L_z^{\infty}(\mathbb{R})}(s^{\frac{1}{2}}\|\widetilde{u}(s,z)\|_{L_z^2(\mathbb{R})}+s^{\frac{3}{2}}\|\partial_z\widetilde{u}(s,z)\|_{L_z^2(\mathbb{R})})\label{ts-12}\\
        &\lesssim r^{-2}\sup_{1<s<r}(s^{\frac{1}{2}}\|\widetilde{u}(s,z)\|_{L_z^2(\mathbb{R})}+s\|\widetilde{u}(s,\cdot)\|_{L_z^{\infty}(\mathbb{R})})(s^{\frac{1}{2}}\|\widetilde{u}(s,z)\|_{L_z^2(\mathbb{R})}+s^{\frac{3}{2}}\|\partial_z\widetilde{u}(s,z)\|_{L_z^2(\mathbb{R})}).\notag
        \end{align}
        Here $t=s^{-1}r$ in \eqref{ts-12}. In the above computations, for low frequencies, the positive powers of $\xi$  guarantee the critical decay in $r$-direction. For high frequencies, $\xi$ is absorbed by the external force to achieve integrability. This observation continues to be the crucial point in the following analysis. The computation of $M_4$ is similar.
        \begin{align}
            |M_4(r,\xi)|
            &\lesssim \Big|\int_{1}^{r}K_1(r|\xi|)(I_1(s|\xi|)+s|\xi|I_1'(s|\xi|))\mathcal{F}((g-2\partial_zu_z)u_z)(s,\xi)ds\Big|\notag\\
            &\lesssim I_{|\xi|<r^{-1}}\int_1^r sr^{-1}|\mathcal{F}((g-2\partial_zu_z)u_z)(s,\xi)|ds\notag\\
            &+I_{r^{-1}<|\xi|<1}\int_1^{|\xi|^{-1}} sr^{-\frac{1}{2}}|\xi|^{\frac{1}{2}}e^{-r|\xi|}|\mathcal{F}((g-2\partial_zu_z)u_z)(s,\xi)|ds\notag\\
            &+I_{r^{-1}<|\xi|<1}\int_{|\xi|^{-1}}^r s^{-\frac{1}{2}}r^{-\frac{1}{2}}|\xi|^{-1}(1+s|\xi|)e^{(s-r)|\xi|}|\mathcal{F}((g-2\partial_zu_z)u_z)(s,\xi)|ds\notag\\
            &+I_{|\xi|>1}\int_1^r s^{-\frac{1}{2}}r^{-\frac{1}{2}}|\xi|^{-1}(1+s|\xi|)e^{(s-r)|\xi|}|\mathcal{F}((g-2\partial_zu_z)u_z)(s,\xi)|ds.\notag
            \end{align}
            Since 
            \begin{align}
             &I_{|\xi|<r^{-1}}\int_1^r sr^{-1}|\mathcal{F}((g-2\partial_zu_z)u_z)(s,\xi)|ds\notag\\
             &\lesssim I_{|\xi|<r^{-1}}\int_1^r s^{-\frac{3}{2}}r^{-1}\sup_{1<s<r}s^{\frac{5}{2}}\|\widehat{gu_z}(s,\xi)\|_{L_{\xi}^{\infty}(\mathbb{R})}ds+I_{|\xi|<r^{-1}}\int_1^r r^{-1}|\xi|\sup_{1<s<r}s\|\widehat{u_z^2}(s,\xi)\|_{L_{\xi}^{\infty}(\mathbb{R})}ds\notag\\
            &\lesssim r^{-1}\sup_{1<s<r}(s^2\|g(s,z)\|_{L_z^2(\mathbb{R})}+s^{\frac{1}{2}}\|u_z(s,z)\|_{L_z^2(\mathbb{R})})s^{\frac{1}{2}}\|u_z(s,z)\|_{L_z^2(\mathbb{R})},
        \end{align}
        \begin{align}
            &I_{r^{-1}<|\xi|<1}\int_1^{|\xi|^{-1}} sr^{-\frac{1}{2}}|\xi|^{\frac{1}{2}}e^{-r|\xi|}|\mathcal{F}((g-2\partial_zu_z)u_z)(s,\xi)|ds\notag\\
             &\lesssim I_{r^{-1}<|\xi|<1}\int_1^{|\xi|^{-1}} s^{-\frac{3}{2}}r^{-1}\sup_{1<s<r}s^{\frac{5}{2}}\|\widehat{gu_z}(s,\xi)\|_{L_{\xi}^{\infty}(\mathbb{R})}ds\notag\\
             &+I_{r^{-1}<|\xi|<1}\int_1^{|\xi|^{-1}} r^{-2}\sup_{1<s<r}s\|\widehat{u_z^2}(s,\xi)\|_{L_{\xi}^{\infty}(\mathbb{R})}ds\notag\\
            &\lesssim r^{-1}\sup_{1<s<r}(s^2\|g(s,z)\|_{L_z^2(\mathbb{R})}+s^{\frac{1}{2}}\|u_z(s,z)\|_{L_z^2(\mathbb{R})})s^{\frac{1}{2}}\|u_z(s,z)\|_{L_z^2(\mathbb{R})},\notag
        \end{align}
        and 
        \begin{align}
                    &I_{r^{-1}<|\xi|<1}\int_{|\xi|^{-1}}^r s^{-\frac{1}{2}}r^{-\frac{1}{2}}|\xi|^{-1}(1+s|\xi|)e^{(s-r)|\xi|}|\mathcal{F}((g-2\partial_zu_z)u_z)(s,\xi)|ds\notag\\
            &+I_{|\xi|>1}\int_1^r s^{-\frac{1}{2}}r^{-\frac{1}{2}}|\xi|^{-1}(1+s|\xi|)e^{(s-r)|\xi|}|\mathcal{F}((g-2\partial_zu_z)u_z)(s,\xi)|ds\notag\\
             &\lesssim I_{|\xi|>r^{-1}}\int_1^{r|\xi|} (s|\xi|)^{-{\frac{3}{2}}}r^{-\frac{1}{2}}|\xi|^{\frac{1}{2}}e^{(s-r)|\xi|}d(s|\xi|)\sup_{1<s<r}s^2\|\mathcal{F}((g-2\partial_zu_z)u_z)(s,\xi)\|_{L_{\xi}^{\infty}(\mathbb{R})}\notag\\
            &\lesssim r^{-1}\sup_{1<s<r}(s^{\frac{3}{2}}\|g(s,z)\|_{L_z^2(\mathbb{R})}+s^{\frac{3}{2}}\|\partial_zu(s,z)\|_{L_z^2(\mathbb{R})})s^{\frac{1}{2}}\|u_z(s,z)\|_{L_z^2(\mathbb{R})},\notag
        \end{align}
        we have
        \begin{align}
            |M_4(r,\xi)|\lesssim r^{-1}\sup_{1<s<r}(s^2\|g(s,z)\|_{L_z^2(\mathbb{R})}+s^{\frac{1}{2}}\|u(s,z)\|_{L_z^2(\mathbb{R})}+s^{\frac{3}{2}}\|\partial_zu(s,z)\|_{L_z^2(\mathbb{R})})s^{\frac{1}{2}}\|u_z(s,z)\|_{L_z^2(\mathbb{R})}.\label{|M4|}
            \end{align}
        Moreover, \begin{align}
            \int_{\mathbb{R}}|M_4(r,\xi)|d\xi&\lesssim \int_{|\xi|<r^{-1}}
           \int_1^r sr^{-1}|\mathcal{F}((g-2\partial_zu_z)u_z)(s,\xi)|dsd\xi\notag\\
            &+\int_{r^{-1}<|\xi|<1}\int_1^{|\xi|^{-1}} sr^{-\frac{1}{2}}|\xi|^{\frac{1}{2}}e^{-r|\xi|}|\mathcal{F}((g-2\partial_zu_z)u_z)(s,\xi)|dsd\xi\notag\\
            &+\int_{r^{-1}<|\xi|<1}\int_{|\xi|^{-1}}^r s^{-\frac{1}{2}}r^{-\frac{1}{2}}|\xi|^{-1}(1+s|\xi|)e^{(s-r)|\xi|}|\mathcal{F}((g-2\partial_zu_z)u_z)(s,\xi)|dsd\xi\notag\\
            &+\int_{|\xi|>1}\int_1^r s^{-\frac{1}{2}}r^{-\frac{1}{2}}|\xi|^{-1}(1+s|\xi|)e^{(s-r)|\xi|}|\mathcal{F}((g-2\partial_zu_z)u_z)(s,\xi)|dsd\xi.\notag
            \end{align}
        Since \begin{align}
            &\int_{r^{-1}<|\xi|<1}\int_1^{|\xi|^{-1}} sr^{-\frac{1}{2}}|\xi|^{\frac{1}{2}}e^{-r|\xi|}|\mathcal{F}((g-2\partial_zu_z)u_z)(s,\xi)|dsd\xi\notag\\
            &\lesssim \int_{r^{-1}<|\xi|<1}\int_1^{|\xi|^{-1}} s^{-\frac{3}{2}}r^{-1}|r\xi|^{\frac{1}{2}}e^{-r|\xi|}\sup_{1<s<r}s^{\frac{5}{2}}\|\widehat{gu_z}(s,\xi)\|_{L_{\xi}^{\infty}(\mathbb{R})}dsd\xi\notag\\
            &+\int_{r^{-1}<|\xi|<1}\int_1^{|\xi|^{-1}} r^{-2}|r\xi|^{\frac{3}{2}}e^{-r|\xi|}\sup_{1<s<r}s\|\widehat{u_z^2}(s,\xi)\|_{L_{\xi}^{\infty}(\mathbb{R})}dsd\xi\notag\\
            &\lesssim r^{-2} \sup_{1<s<r}(s^2\|g(s,z)\|_{L_z^2(\mathbb{R})}+s^{\frac{1}{2}}\|u_z(s,z)\|_{L_z^2(\mathbb{R})})s^{\frac{1}{2}}\|u_z(s,z)\|_{L_z^2(\mathbb{R})},\notag
        \end{align}     
        and
        \begin{align}
            &\int_{r^{-1}<|\xi|<1}\int_{|\xi|^{-1}}^r s^{-\frac{1}{2}}r^{-\frac{1}{2}}|\xi|^{-1}(1+s|\xi|)e^{(s-r)|\xi|}|\mathcal{F}((g-2\partial_zu_z)u_z)(s,\xi)|dsd\xi\notag\\
            &\lesssim \int_1^r\int_{|\xi|>s^{-1}} s^{\frac{1}{2}}r^{-\frac{1}{2}}e^{(s-r)|\xi|}|\mathcal{F}((g-2\partial_zu_z)u_z)(s,\xi)|d\xi ds\notag\\
            &\lesssim \int_1^r s^{\frac{1}{2}}r^{-\frac{1}{2}}\Big(\int_{|\xi|>s^{-1}} e^{2(s-r)|\xi|}d\xi\Big)^{\frac{1}{2}}\|\mathcal{F}((g-2\partial_zu_z)u_z)(s,\xi)\|_{L_{\xi}^2(\mathbb{R})}ds\notag\\
            &\lesssim \int_1^r s^{-2}r^{-\frac{1}{2}}(r-s)^{-\frac{1}{2}}e^{1-s^{-1}r}ds\sup_{1<s<r}s^{\frac{5}{2}}(\|g(s,z)\|_{L_z^2(\mathbb{R})}+\|\partial_zu_z(s,z)\|_{L_z^2(\mathbb{R})})\|u_z(s,z)\|_{L_z^{\infty}(\mathbb{R})}\notag\\
              &\lesssim \int_1^r r^{-2}t^{\frac{1}{2}}(t-1)^{-\frac{1}{2}}e^{1-t}dt\sup_{1<s<r}s^{\frac{5}{2}}(\|g(s,z)\|_{L_z^2(\mathbb{R})}+\|\partial_zu_z(s,z)\|_{L_z^2(\mathbb{R})})\|u_z(s,z)\|_{L_z^{\infty}(\mathbb{R})}\notag\\
              &\lesssim r^{-2}\sup_{1<s<r}s^{\frac{5}{2}}(\|g(s,z)\|_{L_z^2(\mathbb{R})}+\|\partial_zu_z(s,z)\|_{L_z^2(\mathbb{R})})\|u_z(s,z)\|_{L_z^{\infty}(\mathbb{R})}\notag,
        \end{align}    
        we obtain that
        \begin{align}
             \int_{\mathbb{R}}|M_4(r,\xi)|d\xi&\lesssim  r^{-2}\sup_{1<s<r}(s^2\|g(s,z)\|_{L_z^2(\mathbb{R})}+s^{\frac{1}{2}}\|u_z(s,z)\|_{L_z^2(\mathbb{R})})s^{\frac{1}{2}}\|u_z(s,z)\|_{L_z^2(\mathbb{R})}\notag\\
             &+r^{-2}\sup_{1<s<r}(s^{\frac{3}{2}}\|g(s,z)\|_{L_z^2(\mathbb{R})}+s^{\frac{3}{2}}\|\partial_zu_z(s,z)\|_{L_z^2(\mathbb{R})})s\|u_z(s,z)\|_{L_z^{\infty}(\mathbb{R})}.\label{intM4}
        \end{align}
        The computations for $\partial_rS_2$ are analogous to those for $M_4$. Analogous to \eqref{|M4|} and \eqref{intM4}, we have
        \begin{align}
            \Big|\int_1^r sK_1(r|\xi|)I_1(s|\xi|)\widehat{\partial_sS_2}(s,\xi)ds\Big|
            &\lesssim |rK_1(r|\xi|)I_1(r|\xi|)\widehat{S_2}(r,\xi)|+|K_1(r|\xi|)I_1(|\xi|)\widehat{S_2}(1,\xi)|\notag\\
            &+\Big|\int_1^r K_1(r|\xi|)(I_1(s|\xi|)+s|\xi|I_1'(s|\xi|))\widehat{S_2}(s,\xi)ds\Big|\notag\\
            &\lesssim r^{-1}\sup_{1<s<r}s^{\frac{5}{2}}\|\widehat{S_2}(s,\xi)\|_{L_{\xi}^{\infty}(\mathbb{R})}\label{est.D1partialrS2.Linfty},
        \end{align}
        and
         \begin{align}
            \int_{\mathbb{R}}\Big|\int_1^r sK_1(r|\xi|)I_1(s|\xi|)\widehat{\partial_sS_2}(s,\xi)ds\Big|d\xi
            &\lesssim r^{-2}\sup_{1<s<r} s^{\frac{5}{2}}(\|S_2(s,z)\|_{L_z^2(\mathbb{R})}+\|\widehat{S_2}(s,\xi)\|_{L_{\xi}^{\infty}(\mathbb{R})}).\label{est.D1partialrS2.L1}
        \end{align}
        In summary, the above computations and interpolation theory yield that 
         \begin{align}
&\|r^2D_1(r,\xi)\|_{L_r^{\infty}L_{\xi}^1(\mathbb{R}_1^2)}+\|r^{\frac{3}{2}}D_1(r,\xi)\|_{L_r^{\infty}L_{\xi}^2(\mathbb{R}_1^2)}\notag\\
         &\lesssim (\|r^{\frac{1}{2}}v_0\|_{L_r^{\infty}L_z^2(\mathbb{R}_1^2)}+\|rv_0\|_{L_r^{\infty}L_z^{\infty}(\mathbb{R}_1^2)})(\|r^{\frac{1}{2}}v_0\|_{L_r^{\infty}L_z^2(\mathbb{R}_1^2)}+\|r^{\frac{3}{2}}\widetilde{\nabla}v_0\|_{L_r^{\infty}L_z^2(\mathbb{R}_1^2)}+\|r^2g\|_{L_r^{\infty}L_z^2(\mathbb{R}_1^2)})\notag\\
          &+ \|r^{\frac{5}{2}}S_1\|_{ L_r^{\infty}L_z^2(\mathbb{R}_1^2)}+\|r^{\frac{5}{2}}S_2\|_{L_r^{\infty}L_z^2(\mathbb{R}_1^2)}+\|r^{\frac{5}{2}}\widehat{S_2}\|_{L_r^{\infty}L_{\xi}^{\infty}(\mathbb{R}_1^2)}+|\bar{a}| \|r^{\frac{1}{2}}w_0\|_{L_r^{\infty}L_z^2(\mathbb{R}_1^2)}.\label{r^2D1rD1}
        \end{align}
        Here $|\bar{a}| \|r^{\frac{1}{2}}w_0\|_{L_r^{\infty}L_z^2(\mathbb{R}_1^2)}$ is derived from \eqref{D13} and \eqref{D14}. The computations for $D_2$ are analogous, so they are omitted here. Recalling $\widehat{\omega}(r,\xi)=-D_1(r,\xi)-D_2(r,\xi)-K_1(r|\xi|)C_1(\xi)$, we need to compute
        \begin{equation}
             K_1(r|\xi|)C_1(\xi)=-\frac{K_1(r|\xi|)}{K_1(|\xi|)}\Big(\widehat{\omega}(1,\xi)+\int_{1}^{\infty}s I_1(|\xi|)K_1(s|\xi|)\widehat{F}(s,\xi)ds\Big).     \label{omega+D1+D2}  \end{equation}
        By using the integration by parts, we get
     \begin{align}
         &\frac{K_1(r|\xi|)}{K_1(|\xi|)}\int_{1}^{\infty}s I_1(|\xi|)K_1(s|\xi|)\widehat{F}(s,\xi)ds\notag\\
         &=\frac{K_1(r|\xi|)}{K_1(|\xi|)}\int_{1}^{\infty}s I_1(|\xi|)K_1(s|\xi|)\mathcal{F}(\partial_zf_r+\partial_zS_1)(s,\xi)ds\notag\\
         &-\frac{K_1(r|\xi|)}{K_1(|\xi|)}\int_{1}^{\infty}s I_1(|\xi|)K_1(s|\xi|)\mathcal{F}(\partial_sf_z-\partial_sS_2)(s,\xi)ds\notag\\
         &=\frac{K_1(r|\xi|)}{K_1(|\xi|)}\int_{1}^{\infty}sI_1(|\xi|)K_1(s|\xi|)i\xi\mathcal{F}(f_r+S_1)(s,\xi)ds+K_1(r|\xi|)I_1(|\xi|)\mathcal{F}(f_z-S_2)(1,\xi)\notag\\
         &+\frac{K_1(r|\xi|)}{K_1(|\xi|)}\int_{1}^{\infty} I_1(|\xi|)(K_1(s|\xi|)+s|\xi|K'_1(s|\xi|))\mathcal{F}(f_z-S_2)(s,\xi)ds.\label{K1C1}
     \end{align}
     Analogous to what we did before, we have
     \begin{align}
     &\Big|\frac{K_1(r|\xi|)}{K_1(|\xi|)}\int_{1}^{\infty}s I_1(|\xi|)K_1(s|\xi|)i\xi\mathcal{F}(f_r+S_1)(s,\xi)ds\Big|\notag\\
         &\lesssim I_{|\xi|<r^{-1}}\int_1^{|\xi|^{-1}}r^{-1}|\xi||\mathcal{F}(f_r+S_1)(s,\xi)|ds\notag\\&
         +I_{|\xi|<r^{-1}}\int_{|\xi|^{-1}}^{\infty}s^{\frac{1}{2}}r^{-1}|\xi|^{\frac{3}{2}}e^{-s|\xi|}|\mathcal{F}(f_r+S_1)(s,\xi)|ds\notag\\
         &+I_{r^{-1}<|\xi|<1}\int_1^{|\xi|^{-1}}r^{-\frac{1}{2}}|\xi|^{\frac{3}{2}}e^{-r|\xi|}|\mathcal{F}(f_r+S_1)(s,\xi)|ds\notag\\&
         +I_{r^{-1}<|\xi|<1}\int_{|\xi|^{-1}}^{\infty}s^{\frac{1}{2}}r^{-\frac{1}{2}}\xi^2e^{-r|\xi|-s|\xi|}|\mathcal{F}(f_r+S_1)(s,\xi)|ds\notag\\
         &+I_{|\xi|>1}\int_1^{\infty}s^{\frac{1}{2}}r^{-\frac{1}{2}}e^{(2-r-s)|\xi|}|\mathcal{F}(f_r+S_1)(s,\xi)|ds.\notag
     \end{align}
  Thus, by H\"{o}lder inequality, we have
      \begin{align}
     &\int_{\mathbb{R}}\Big|\frac{K_1(r|\xi|)}{K_1(|\xi|)}\int_{1}^{\infty}s I_1(|\xi|)K_1(s|\xi|)i\xi\mathcal{F}(f_r+S_1)(s,\xi)ds\Big|d\xi\notag\\
         &\lesssim r^{-\frac{5}{2}}\sup_{s>1}s^{\frac{5}{2}}\|\mathcal{F}(f_r+S_1)(s,\xi)\|_{L_{\xi}^2(\mathbb{R})}
         \notag\\
         &+\int_{|\xi|>1}\int_1^{\infty}s^{\frac{1}{2}}r^{-\frac{1}{2}}\Big(\int_{|\xi|>1}e^{2(2-r-s)|\xi|}d\xi \Big)^{\frac{1}{2}}\|\mathcal{F}(f_r+S_1)(s,\xi)\|_{L_{\xi}^2(\mathbb{R})}ds\notag\\
         &\lesssim r^{-\frac{5}{2}}\sup_{s>1}s^{\frac{5}{2}}\|(f_r+S_1)(s,z)\|_{L_{z}^2(\mathbb{R})}
         \notag\\
         &+\int_1^{\infty}s^{-2}r^{-\frac{1}{2}}(r+s-2)^{-\frac{1}{2}}e^{2-r-s}ds\sup_{s>1}s^{\frac{5}{2}}\|(f_r+S_1)(s,z)\|_{L_{z}^2(\mathbb{R})}\notag\\
         &\lesssim r^{-\frac{5}{2}}\sup_{s>1}s^{\frac{5}{2}}(\|f_r(s,z)\|_{L_{z}^2(\mathbb{R})}+\|S_1(s,z)\|_{L_{z}^2(\mathbb{R})}),\label{est.K1C1.1}
     \end{align}
    and
       \begin{align}
   \Big(\int_{\mathbb{R}}\Big|\frac{K_1(r|\xi|)}{K_1(|\xi|)}\int_{1}^{\infty}s I_1(|\xi|)K_1(s|\xi|)i\xi\widehat{f_r}(s,\xi)ds\Big|^2d\xi\Big)^{\frac{1}{2}}\lesssim r^{-2}\sup_{s>1}s^{\frac{5}{2}}(\|f_r(s,z)\|_{L_{z}^2(\mathbb{R})}+\|S_1(s,z)\|_{L_{z}^2(\mathbb{R})}).\label{est.K1C1.2}
     \end{align}
    For the second term on the right-hand side of \eqref{K1C1}, we have
     \begin{align}
     &|K_1(r|\xi|) I_1(|\xi|)\mathcal{F}(f_z-S_2)(1,\xi)|\notag\\
         &\lesssim I_{|\xi|<r^{-1}}r^{-1}|\mathcal{F}(f_z-S_2)(1,\xi)|+I_{r^{-1}<|\xi|<1}r^{-\frac{1}{2}}|\xi|^{\frac{1}{2}}e^{-r|\xi|}|\mathcal{F}(f_z-S_2)(1,\xi)|\notag\\
         &+I_{|\xi|>1}r^{-\frac{1}{2}}|\xi|^{-1}e^{(1-r)|\xi|}|\mathcal{F}(f_z-S_2)(1,\xi)|\notag\\
         &\lesssim r^{-1}(\|\widehat{f_z}(1,\xi)\|_{L_{\xi}^{\infty}(\mathbb{R})}+\|\widehat{S_2}(1,\xi)\|_{L_{\xi}^{\infty}(\mathbb{R})}),\label{est.K1C1.3}
     \end{align}
     and
     \begin{align}
     \int_{\mathbb{R}}|K_1(r|\xi|) I_1(|\xi|)\mathcal{F}(f_z-S_2)(1,\xi)|d\xi
      \lesssim r^{-2}(\|\widehat{f_z}(1,\xi)\|_{L_{\xi}^2\cap L_{\xi}^{\infty}(\mathbb{R})}+\|\widehat{S_2}(1,\xi)\|_{L_{\xi}^2\cap L_{\xi}^{\infty}(\mathbb{R})}).\label{est.K1C1.4}
     \end{align}
     By \cite[Chapter 5.7, (5.7.11)]{silverman1972special}, we have 
     \begin{equation}
         K_1(x)+xK_1'(x)=(xK_1(x))'=O(x-xlogx), \textrm{ for } 0<x<1.\label{xK1x'}
     \end{equation}
     \eqref{xK1x'} implies that $K_1(s|\xi|)+s|\xi|K'_1(s|\xi|)=(xK_1(x))'|_{x=s|\xi|}=O(s|\xi|-s|\xi|\log(s|\xi|))$ when $s|\xi|<1$. Thus, for the last term on the right-hand side of \eqref{K1C1}, we have
    \begin{align}
      &\Big|\frac{K_1(r|\xi|)}{K_1(|\xi|)}\int_{1}^{\infty} I_1(|\xi|)(K_1(s|\xi|)+s|\xi|K'_1(s|\xi|))\mathcal{F}(f_z-S_2)(s,\xi)ds\Big|\notag\\
         &\lesssim I_{|\xi|<r^{-1}}\int_1^{|\xi|^{-1}}sr^{-1}\xi^2(1-\log(s|\xi|))|\mathcal{F}(f_z-S_2)(s,\xi)|ds\notag\\
         &+I_{|\xi|<r^{-1}}\int_{|\xi|^{-1}}^{\infty}s^{\frac{1}{2}}r^{-1}|\xi|^{\frac{3}{2}}e^{-s|\xi|}|\mathcal{F}(f_z-S_2)(s,\xi)|ds\notag\\
         &+I_{r^{-1}<|\xi|<1}\int_1^{|\xi|^{-1}}sr^{-\frac{1}{2}}|\xi|^{\frac{5}{2}}(1-\log(s|\xi|))e^{-r|\xi|}|\mathcal{F}(f_z-S_2)(s,\xi)|ds\notag\\
         &+I_{r^{-1}<|\xi|<1}\int_{|\xi|^{-1}}^{\infty}s^{\frac{1}{2}}r^{-\frac{1}{2}}\xi^2e^{-r|\xi|-s|\xi|}|\mathcal{F}(f_z-S_2)(s,\xi)|ds\notag\\
         &+I_{|\xi|>1}\int_1^{\infty}s^{\frac{1}{2}}r^{-\frac{1}{2}}e^{(2-r-s)|\xi|}|\mathcal{F}(f_z-S_2)(s,\xi)|ds\notag\\
         &\lesssim r^{-2}\sup_{s>1}s^2\|\mathcal{F}(f_z-S_2)(s,\xi)\|_{L_{\xi}^{\infty}(\mathbb{R})}.\label{est.K1C1.5}
     \end{align}
    By integrating \eqref{est.K1C1.5} with respect to $\xi$, we derive that
     \begin{align}
      &\int_{\mathbb{R}}\Big|\frac{K_1(r|\xi|)}{K_1(|\xi|)}\int_{1}^{\infty} I_1(|\xi|)(K_1(s|\xi|)+s|\xi|K'_1(s|\xi|))\mathcal{F}(f_z-S_2)(s,\xi)ds\Big|d\xi\notag\\
      &\lesssim r^{-3}\sup_{s>1}(s^2\|\mathcal{F}(f_z-S_2)(s,\xi)\|_{L_{\xi}^{\infty}(\mathbb{R})}+s^\frac{5}{2}\|\mathcal{F}(f_z-S_2)(s,\xi)\|_{L_{\xi}^2(\mathbb{R})}).\label{est.K1C1.6}
     \end{align}
     By \eqref{est.K1C1.3} and \eqref{est.K1C1.4}, we obtain that
     \begin{align}
     &\Big(\int_{\mathbb{R}}|K_1(r|\xi|) I_1(|\xi|)\mathcal{F}(f_z-S_2)(1,\xi)|^2d\xi\Big)^{\frac{1}{2}}\notag\\
      &\lesssim r^{-\frac{3}{2}}\sup_{s>1}(s^2\|\mathcal{F}(f_z-S_2)(s,\xi)\|_{L_{\xi}^{\infty}(\mathbb{R})}+s^\frac{5}{2}\|\mathcal{F}(f_z-S_2)(s,\xi)\|_{L_{\xi}^2(\mathbb{R})}).\label{est.K1C1.7}
     \end{align}
     By \eqref{est.K1C1.5} and \eqref{est.K1C1.6}, we obtain that
     \begin{align}
         &\Big(\int_{\mathbb{R}}\Big|\frac{K_1(r|\xi|)}{K_1(|\xi|)}\int_{1}^{\infty} I_1(|\xi|)(K_1(s|\xi|)+s|\xi|K'_1(s|\xi|))\mathcal{F}(f_z-S_2)(s,\xi)ds\Big|^2 d\xi\Big)^{\frac{1}{2}}\notag\\
         &\lesssim r^{-\frac{5}{2}}\sup_{s>1}(s^2\|\mathcal{F}(f_z-S_2)(s,\xi)\|_{L_{\xi}^{\infty}(\mathbb{R})}+s^\frac{5}{2}\|\mathcal{F}(f_z-S_2)(s,\xi)\|_{L_{\xi}^2(\mathbb{R})}).\label{est.K1C1.8}
     \end{align}
    In summary of \eqref{K1C1}-\eqref{est.K1C1.8}, we have 
     \begin{align}
         &\Big\|r^{\frac{3}{2}}\frac{K_1(r|\xi|)}{K_1(|\xi|)}\int_{1}^{\infty}s I_1(|\xi|)K_1(s|\xi|)\widehat{F}(s,\xi)ds\Big\|_{L_r^{\infty}L_{\xi}^2(\mathbb{R}_1^2)}\notag\\
         &+ \Big\|r^2\frac{K_1(r|\xi|)}{K_1(|\xi|)}\int_{1}^{\infty}s I_1(|\xi|)K_1(s|\xi|)\widehat{F}(s,\xi)ds\Big\|_{L_r^{\infty}L_{\xi}^1(\mathbb{R}_1^2)}\notag\\
         &\lesssim (\|r^{\frac{1}{2}}v_0\|_{L_r^{\infty}L_z^2(\mathbb{R}_1^2)}+\|rv_0\|_{L_r^{\infty}L_z^{\infty}(\mathbb{R}_1^2)})(\|r^{\frac{1}{2}}v_0\|_{L_r^{\infty}L_z^2(\mathbb{R}_1^2)}+\|r^{\frac{3}{2}}\widetilde{\nabla}v_0\|_{L_r^{\infty}L_z^2(\mathbb{R}_1^2)})\notag\\
         &+|\bar{a}| \|r^{\frac{1}{2}}w_0\|_{L_r^{\infty}L_z^2(\mathbb{R}_1^2)}+\|r^\frac{5}{2}S_1\|_{L_r^{\infty}L_z^2(\mathbb{R}_1^2)}+\|r^\frac{5}{2}S_2\|_{ L_r^{\infty}L_z^2(\mathbb{R}_1^2)}+\|r^\frac{5}{2}\widehat{S_2}\|_{ L_r^{\infty}L_{\xi}^{\infty}(\mathbb{R}_1^2)}.\label{rk1c1r^2k1c1}
     \end{align}
     To get the estimates of $\widehat{\omega}(r,\xi)$, the only remaining computation is for $\frac{K_1(r|\xi|)}{K_1(|\xi|)}\widehat{\omega}(1,\xi)$. By differentiating \eqref{psi} and taking $r=1$, we obtain
    \begin{align}
        \partial_r\widehat{\psi}(1,\xi)&=-\int_1^{\infty}s|\xi|I_1'(|\xi|)K_1(s|\xi|)\mathcal{F}(\omega+\partial_z S_4)(s,\xi)ds\notag\\
        &+\frac{|\xi|K_1'(|\xi|)}{K_1(\xi)}\int_1^{\infty}sI_1(|\xi|)K_1(s|\xi|)\mathcal{F}(\omega+\partial_z S_4)(s,\xi)ds-\frac{|\xi|K_1'(|\xi|)}{i\xi K_1(|\xi|)}\widehat{\varepsilon_r}(1,\xi). \label{partialrpsi1xi.}
        \end{align}
    According to \cite[Chapter 5, (5.9.5)]{silverman1972special}, for any $ n\in \mathbb{N}$, we have 
       \begin{equation}
           I_n(x)K'_n(x)-I'_n(x)K_n(x)=-x^{-1}.\label{inkn'-in'kn}
       \end{equation}
    Combining \eqref{inkn'-in'kn} and \eqref{partialrpsi1xi.}, we obtain
        \begin{align}
         \partial_r\widehat{\psi}(1,\xi)   
        &=\int_1^{\infty}s|\xi|\frac{K_1'(|\xi|)I_1(|\xi|)-I_1'(|\xi|)K_1(|\xi|)}{K_1(|\xi|)}K_1(s|\xi|)\mathcal{F}(\omega+\partial_z S_4)(s,\xi)ds-(i\xi)^{-1}\widehat{\varepsilon_r}(1,\xi)\notag\\
        &=-\int_1^{\infty}s\frac{K_1(s|\xi|)}{K_1(|\xi|)}\mathcal{F}(\omega+\partial_z S_4)(s,\xi)ds-\frac{|\xi|K_1'(|\xi|)}{i\xi K_1(|\xi|)}\widehat{\varepsilon_r}(1,\xi).\label{partialrpsi1xi..}
    \end{align}
    Combining \eqref{partialrpsi1xi..} and \eqref{C1}, we obtain 
        \begin{align}
            \widehat{\omega}(1,\xi)&=\partial_r\widehat{\varepsilon_z}(1,\xi)-i\xi\widehat{\varepsilon_r}(1,\xi)-\beta_2\widehat{\varepsilon_z}(1,\xi)-\beta_2(i\xi)^{-1}\widehat{\varepsilon_r}(1,\xi)\notag\\
            &-\beta_2\int_{1}^{\infty}s\frac{K_1(s|\xi|)}{K_1(|\xi|)}\mathcal{F}(\omega+\partial_z S_4)(s,\xi)ds-\beta_2\frac{|\xi|K_1'(|\xi|)}{i\xi K_1(|\xi|)}\widehat{\varepsilon_r}(1,\xi)\notag\\
            &=\partial_r\widehat{\varepsilon_z}(1,\xi)-i\xi\widehat{\varepsilon_r}(1,\xi)-\beta_2\widehat{\varepsilon_z}(1,\xi)-\beta_2(i\xi)^{-1}\widehat{\varepsilon_r}(1,\xi)\notag\\
            &-\beta_2\int_{1}^{\infty}s\frac{K_1(s|\xi|)}{K_1(|\xi|)}E(s,\xi)ds-\beta_2\int_{1}^{\infty}s\frac{K_1^2(s|\xi|)}{K_1^2(|\xi|)}\widehat{\omega}(1,\xi)ds-\beta_2\frac{|\xi|K_1'(|\xi|)}{i\xi K_1(|\xi|)}\widehat{\varepsilon_r}(1,\xi),\label{omega1xi}
        \end{align}
      where $E(s,\xi)=\mathcal{F}(\omega+\partial_z S_4)(s,\xi)-\frac{K_1(s|\xi|)}{K_1(|\xi|)}\widehat{\omega}(1,\xi)$.
     Rearranging \eqref{omega1xi}, we obtain
      \begin{align}
          \Big(1+\beta_2\int_1^{\infty}s\frac{K_1^2(s|\xi|)}{K_1^2(|\xi|)}ds\Big)\widehat{\omega}(1,\xi)
          &=-\beta_2\int_{1}^{\infty}s\frac{K_1(s|\xi|)}{K_1(|\xi|)}E(s,\xi)ds-\beta_2\frac{K_1(|\xi|)+|\xi|K_1'(|\xi|)}{i\xi K_1(|\xi|)}\widehat{\varepsilon_r}(1,\xi)\notag\\
            &+\partial_r\widehat{\varepsilon_z}(1,\xi)-i\xi\widehat{\varepsilon_r}(1,\xi)-\beta_2\widehat{\varepsilon_z}(1,\xi). \label{1+beta2omega}
      \end{align}
      By \eqref{Kn}, we have
      \begin{equation}
          \Big |1+\beta_2\int_1^{\infty}s\frac{K_1^2(s|\xi|)}{K_1^2(|\xi|)}ds\Big|\gtrsim I_{|\xi|<1}(1-\log|\xi|)+I_{|\xi|>1}. \label{1+beta2}
      \end{equation}
      By using \eqref{xK1x'}, we obtain
      \begin{align}
          &\int_{\mathbb{R}} \Big |1+\beta_2\int_1^{\infty}s\frac{K_1^2(s|\xi|)}{K_1^2(|\xi|)}ds\Big|^{-1}\Big|\frac{K_1(r|\xi|)(K_1(|\xi|)+|\xi|K_1'(|\xi|))}{i\xi K_1^2(|\xi|)}\widehat{\varepsilon_r}(1,\xi) \Big|d\xi\notag\\
          &\lesssim
          \int_{|\xi|<r^{-1}} r^{-1}|\xi||\widehat{\varepsilon_r}(1,\xi)|d\xi+\int_{r^{-1}<|\xi|<1} r^{-\frac{1}{2}}|\xi|^{\frac{3}{2}}e^{-r|\xi|}|\widehat{\varepsilon_r}(1,\xi)|d\xi\notag\\
          &+\int_{|\xi|>1} r^{-\frac{1}{2}}|\xi|^{-1}(1+|\xi|)e^{(1-r)|\xi|}|\widehat{\varepsilon_r}(1,\xi)|d\xi\notag\\
          &\lesssim r^{-2}\|\widehat{\varepsilon_r}(1,\xi)\|_{L_{\xi}^1(\mathbb{R})}.\label{varepsilonr}
      \end{align}
      Similarly, we have 
      \begin{align}
          &\int_{\mathbb{R}}\Big |1+\beta_2\int_1^{\infty}s\frac{K_1^2(s|\xi|)}{K_1^2(|\xi|)}ds\Big|^{-1}\Big|\frac{K_1(r|\xi|)}{K_1(|\xi|)}\Big|(|\xi\widehat{\varepsilon_r}(1,\xi) |+|\partial_r\widehat{\varepsilon_z}(1,\xi) |+|\widehat{\varepsilon_z}(1,\xi)|)d\xi\notag\\
          &\lesssim r^{-2}(\|\xi\widehat{\varepsilon_r}(1,\xi)\|_{L_{\xi}^1\cap L_{\xi}^2(\mathbb{R})}+\|\partial_r\widehat{\varepsilon_z}(1,\xi)\|_{L_{\xi}^1(\mathbb{R})}+\|(1-\log|\xi|)^{-1}\partial_r\widehat{\varepsilon_z}(1,\xi)\|_{L_{\xi}^{\infty}((-1,1))})\notag\\
          &r^{-2}(\|\widehat{\varepsilon_z}(1,\xi)\|_{L_{\xi}^1(\mathbb{R})}+\|(1-\log|\xi|)^{-1}\widehat{\varepsilon_z}(1,\xi)\|_{L_{\xi}^{\infty}((-1,1))}).\label{xivarepsilon}
      \end{align}
      Combining  \eqref{1+beta2omega}, \eqref{1+beta2}, \eqref{varepsilonr} and \eqref{xivarepsilon}, we obtain
      \begin{align}
          &\int_{\mathbb{R}}\Big|\frac{K_1(r|\xi|)}{K_1(|\xi|)}\widehat{\omega}(1,\xi)\Big|d\xi\notag\\
          &\lesssim \int_{|\xi|<r^{-1}}r^{-1}(1-\log(|\xi|))^{-1}\Big(\int_1^{|\xi|^{-1}}|E(s,\xi)|ds+\int_{|\xi|^{-1}}^{\infty}|s\xi|^{\frac{1}{2}}e^{-s|\xi|}|E(s,\xi)|ds\Big)d\xi\notag\\
          &+\int_{r^{-1}<|\xi|<1}r^{-\frac{1}{2}}|\xi|^{\frac{1}{2}}e^{-r|\xi|}(1-\log(|\xi|))^{-1}\Big(\int_1^{|\xi|^{-1}}|E(s,\xi)|ds+\int_{|\xi|^{-1}}^{\infty}|s\xi|^{\frac{1}{2}}e^{-s|\xi|}|E(s,\xi)|ds\Big)d\xi\notag\\
          &+\int_{|\xi|>1}\int_1^{\infty} s^{\frac{1}{2}}r^{-\frac{1}{2}}e^{(2-r-s)|\xi|}|E(s,\xi)|dsd\xi+r^{-2}(\|\widehat{\varepsilon_r}(1,\xi)\|_{L_{\xi}^1(\mathbb{R})}+\|\xi\widehat{\varepsilon_r}(1,\xi)\|_{L_{\xi}^1\cap L_{\xi}^2(\mathbb{R})})\notag\\
          &+r^{-2}(\|\partial_r\widehat{\varepsilon_z}(1,\xi)\|_{L_{\xi}^1(\mathbb{R})}+\|(1-\log|\xi|)^{-1}\partial_r\widehat{\varepsilon_z}(1,\xi)\|_{L_{\xi}^{\infty}((-1,1))}+\|\widehat{\varepsilon_z}(1,\xi)\|_{L_{\xi}^1(\mathbb{R})})\notag\\
          &+r^{-2}\|(1-\log|\xi|)^{-1}\widehat{\varepsilon_z}(1,\xi)\|_{L_{\xi}^{\infty}((-1,1))}.\label{omega1xiL1}
      \end{align}
      Let $E(s,\xi)=E_r(s,\xi)+E_z(s,\xi)+\mathcal{F}(\partial_z S_4)(s,\xi)$, where
      \begin{align}
          E_r(s,\xi)&=-\int_1^s t K_1(s|\xi|)I_1(t|\xi|)\mathcal{F}\big(\partial_z(f_r+S_1)\big)(t,\xi)dt-\int_s^{\infty} tI_1(s|\xi|)K_1(t|\xi|)\mathcal{F}\big(\partial_z(f_r+S_1)\big)(t,\xi)dt\notag\\
          &+\frac{K_1(s|\xi|)}{K_1(|\xi|)}\int_1^{\infty} tI_1(|\xi|)K_1(t|\xi|)\mathcal{F}\big(\partial_z(f_r+S_1)\big)(t,\xi)dt,
      \end{align}
      and
      \begin{align}
          E_z(s,\xi)&=\int_1^s t K_1(s|\xi|)I_1(t|\xi|)\mathcal{F}\big(\partial_t(f_z-S_2)\big)(t,\xi)dt+\int_s^{\infty} tI_1(s|\xi|)K_1(t|\xi|)\mathcal{F}\big(\partial_t(f_z-S_2)\big)(t,\xi)dt\notag\\
          &-\frac{K_1(s|\xi|)}{K_1(|\xi|)}\int_1^{\infty} tI_1(|\xi|)K_1(t|\xi|)\mathcal{F}\big(\partial_t(f_z-S_2)\big)(t,\xi)dt.
      \end{align}
      Moreover, by \eqref{M1Linfty}, \eqref{M2Linfty}, \eqref{M3Linfty}, \eqref{|M4|}, \eqref{est.D1partialrS2.Linfty}, \eqref{est.K1C1.3} and \eqref{est.K1C1.5}, we have
      \begin{align}&\|rE_z(r,\xi)\|_{L_r^{\infty}L_{\xi}^{\infty}(\mathbb{R}_1^2)}\notag\\
      &\lesssim (\|r^{\frac{1}{2}}v_{0}\|_{L_r^{\infty}L_z^2(\mathbb{R}_1^2)}+\|rv_{0}\|_{L_r^{\infty}L_z^{\infty}(\mathbb{R}_1^2)})(\|r^{\frac{1}{2}}v_0\|_{L_r^{\infty}L_z^2(\mathbb{R}_1^2)}+\|r^{\frac{3}{2}}\widetilde{\nabla}v_0\|_{L_r^{\infty}L_z^2(\mathbb{R}_1^2)}+\|r^2g\|_{L_r^{\infty}L_z^2(\mathbb{R}_1^2)})\notag\\
      &+\|r^{\frac{5}{2}}S_2\|_{L_r^{\infty}L_z^2(\mathbb{R}_1^2)}+\|r^{\frac{5}{2}}\widehat{S_2}\|_{L_r^{\infty}L_{\xi}^{\infty}(\mathbb{R}_1^2)}.\notag\end{align}
      Thus, for the first term on the right-hand side of \eqref{omega1xiL1}, we have 
       \begin{align}
         &\int_{|\xi|<r^{-1}}r^{-1}(1-\log(|\xi|))^{-1}\int_1^{|\xi|^{-1}}|E(s,\xi)|dsd\xi\notag\\
         &\leq \int_{|\xi|<r^{-1}}r^{-1}(1-\log(|\xi|))^{-1}\int_1^{|\xi|^{-1}} |E_r(s,\xi)+E_z(s,\xi)+\mathcal{F}(\partial_z S_4)(s,\xi)|dsd\xi\notag \\
         &\lesssim \int_{|\xi|<r^{-1}}r^{-1}(1-\log(|\xi|))^{-1}\int_1^{|\xi|^{-1}} |E_r(s,\xi)+\mathcal{F}(\partial_z S_4)(s,\xi)|dsd\xi\notag\\
         &+\int_{|\xi|<r^{-1}}r^{-1}(1-\log(|\xi|))^{-1}\int_1^{|\xi|^{-1}}  s^{-1}dsd\xi \sup_{s>1}s\|E_z(s,\xi)\|_{L_{\xi}^{\infty}(\mathbb{R})}\notag\\
         &\lesssim  \int_{|\xi|<r^{-1}}r^{-1}(1-\log(|\xi|))^{-1}\int_1^{|\xi|^{-1}}\int_1^s t|\xi|K_1(s|\xi|)I_1(t|\xi|)|\mathcal{F}(f_r+S_1)(t,\xi)|dtdsd\xi\notag\\
         &+\int_{|\xi|<r^{-1}}r^{-1}(1-\log(|\xi|))^{-1}\int_1^{|\xi|^{-1}}\int_s^{\infty} t|\xi|K_1(t|\xi|)I_1(s|\xi|)|\mathcal{F}(f_r+S_1)(t,\xi)|dtdsd\xi\notag\\
         &+\int_{|\xi|<r^{-1}}r^{-1}(1-\log(|\xi|))^{-1}\int_1^{|\xi|^{-1}}\frac{K_1(s|\xi|)}{K_1(|\xi|)}\int_1^{\infty} t|\xi|I_1(|\xi|)K_1(t|\xi|)|\mathcal{F}(f_r+S_1)(t,\xi)|dtdsd\xi\notag\\
         &+\int_{|\xi|<r^{-1}}r^{-1}(1-\log(|\xi|))^{-1}\int_1^{|\xi|^{-1}} |\xi\widehat{S_4}(s,\xi)|dsd\xi+r^{-2}\|rE_z(r,\xi)\|_{L_r^{\infty}L_{\xi}^{\infty}(\mathbb{R}_1^2)}.\label{omega1xiL1.}
         \end{align}
         For the fourth line from the bottom of \eqref{omega1xiL1.}, we have 
         \begin{align}
             &\int_{|\xi|<r^{-1}}r^{-1}(1-\log(|\xi|))^{-1}\int_1^{|\xi|^{-1}}\int_1^s t|\xi|K_1(s|\xi|)I_1(t|\xi|)|\mathcal{F}(f_r+S_1)(t,\xi)|dtdsd\xi\notag\\ 
             &\lesssim \int_{|\xi|<r^{-1}}r^{-1}(1-\log|\xi|)^{-1}\int_1^{|\xi|^{-1}}t^2|\xi||\mathcal{F}(f_r+S_1)(t,\xi)|\int_t^{|\xi|^{-1}}s^{-1}ds dtd\xi\notag\\
             &\lesssim r^{-1}\int_1^r\int_{|\xi|<r^{-1}}t^2|\xi||\mathcal{F}(f_r+S_1)(t,\xi)|d\xi dt+r^{-1}\int_r^{\infty}\int_{|\xi|<t^{-1}}t^2|\xi||\mathcal{F}(f_r+S_1)(t,\xi)|d\xi dt\notag\\
             &\lesssim r^{-1} \int_1^r\Big(\int_{|\xi|<r^{-1}}\xi^2d\xi\Big)^{\frac{1}{2}}t^{-\frac{1}{2}}dt\sup_{t>1}t^{\frac{5}{2}}(\|f_r(t,z)\|_{L_{z}^2(\mathbb{R})}+\|S_1(t,z)\|_{L_{z}^2(\mathbb{R})})\notag\\
             &+r^{-1}\int_r^{\infty}\Big(\int_{|\xi|<t^{-1}}\xi^2d\xi\Big)^{\frac{1}{2}}t^{-\frac{1}{2}}dt\sup_{t>1}t^{\frac{5}{2}}(\|f_r(t,z)\|_{L_{z}^2(\mathbb{R})}+\|S_1(t,z)\|_{L_{z}^2(\mathbb{R})})\notag\\
             &\lesssim r^{-2}\sup_{t>1}t^{\frac{5}{2}}(\|f_r(t,z)\|_{L_{z}^2(\mathbb{R})}+\|S_1(t,z)\|_{L_{z}^2(\mathbb{R})}).\label{the fourth line from the bottom}
         \end{align}
         For the third line from the bottom of \eqref{omega1xiL1.}, we have
         \begin{align}
         &\int_{|\xi|<r^{-1}}r^{-1}(1-\log(|\xi|))^{-1}\int_1^{|\xi|^{-1}}\int_s^{|\xi|^{-1}} t|\xi|K_1(t|\xi|)I_1(s|\xi|)|\mathcal{F}(f_r+S_1)(t,\xi)|dtdsd\xi\notag\\
             &\lesssim\int_{|\xi|<r^{-1}}r^{-1}(1-\log|\xi|)^{-1}\int_1^{|\xi|^{-1}}\int_s^{|\xi|^{-1}}s|\xi||\mathcal{F}(f_r+S_1)(t,\xi)|dt dsd\xi\notag\\
             &\lesssim \int_{|\xi|<r^{-1}}r^{-1}(1-\log|\xi|)^{-1}\int_1^{|\xi|^{-1}}|\xi||\mathcal{F}(f_r+S_1)(t,\xi)|\int_1^t sds dt d\xi\notag\\
                &\lesssim \int_{|\xi|<r^{-1}}r^{-1}(1-\log|\xi|)^{-1}\int_1^{|\xi|^{-1}}t^2|\xi||\mathcal{F}(f_r+S_1)(t,\xi)|dt d\xi\notag\\
                &\lesssim r^{-1} \int_1^r\Big(\int_{|\xi|<r^{-1}}\xi^2d\xi\Big)^{\frac{1}{2}}t^{-\frac{1}{2}}dt\sup_{t>1}t^{\frac{5}{2}}(\|f_r(t,z)\|_{L_{z}^2(\mathbb{R})}+\|S_1(t,z)\|_{L_{z}^2(\mathbb{R})})\notag\\
             &+r^{-1}\int_r^{\infty}\Big(\int_{|\xi|<t^{-1}}\xi^2d\xi\Big)^{\frac{1}{2}}t^{-\frac{1}{2}}dt\sup_{t>1}t^{\frac{5}{2}}(\|f_r(t,z)\|_{L_{z}^2(\mathbb{R})}+\|S_1(t,z)\|_{L_{z}^2(\mathbb{R})})\notag\\
                &\lesssim r^{-2}\sup_{t>1}t^{\frac{5}{2}}(\|f_r(t,z)\|_{L_{z}^2(\mathbb{R})}+\|S_1(t,z)\|_{L_{z}^2(\mathbb{R})}),\label{the third line from the bottom1}
         \end{align}
         and
            \begin{align}
           & \int_{|\xi|<r^{-1}}r^{-1}(1-\log(|\xi|))^{-1}\int_1^{|\xi|^{-1}}\int_{|\xi|^{-1}}^{\infty} t|\xi|K_1(t|\xi|)I_1(s|\xi|)|\mathcal{F}(f_r+S_1)(t,\xi)|dtdsd\xi\notag\\
             &\lesssim\int_{|\xi|<r^{-1}}r^{-1}(1-\log|\xi|)^{-1}\int_1^{|\xi|^{-1}}\int_{|\xi|^{-1}}^{\infty} t^{\frac{1}{2}}s|\xi|^{\frac{3}{2}}e^{-t|\xi|}|\mathcal{F}(f_r+S_1)(t,\xi)|dt dsd\xi \notag\\
             &\lesssim\int_{|\xi|<r^{-1}}r^{-1}(1-\log|\xi|)^{-1}\int_{|\xi|^{-1}}^{\infty} t^{\frac{1}{2}}|\xi|^{-\frac{1}{2}}e^{-t|\xi|}|\mathcal{F}(f_r+S_1)(t,\xi)|dt d\xi \notag\\
             &\lesssim r^{-1}\Big(\int_{|\xi|<r^{-1}}(1-\log|\xi|)^{-2}|\xi|^{-1}d\xi\Big)^{\frac{1}{2}}\int_r^{\infty} t^{-2}dt \sup_{t>1}t^{\frac{5}{2}}(\|f_r(t,z)\|_{L_{z}^2(\mathbb{R})}+\|S_1(t,z)\|_{L_{z}^2(\mathbb{R})})
               \notag\\
                &\lesssim r^{-2}\sup_{t>1}t^{\frac{5}{2}}(\|f_r(t,z)\|_{L_{z}^2(\mathbb{R})}+\|S_1(t,z)\|_{L_{z}^2(\mathbb{R})}).\label{the third line from the bottom2}
         \end{align}
         Similarly, for the second line from the bottom of \eqref{omega1xiL1.}, we have
         \begin{align}
         &\int_{|\xi|<r^{-1}}r^{-1}(1-\log(|\xi|))^{-1}\int_1^{|\xi|^{-1}}\frac{K_1(s|\xi|)}{K_1(|\xi|)}\int_1^{\infty} t|\xi|I_1(|\xi|)K_1(t|\xi|)|\mathcal{F}(f_r+S_1)(t,\xi)|dtdsd\xi\notag\\
         &\lesssim\int_{|\xi|<r^{-1}}r^{-1}(1-\log|\xi|)^{-1}\int_1^{|\xi|^{-1}}\int_1^{|\xi|^{-1}}s^{-1}|\xi||\mathcal{F}(f_r+S_1)(t,\xi)|dt dsd\xi\notag\\     
         &+\int_{|\xi|<r^{-1}}r^{-1}(1-\log|\xi|)^{-1}\int_1^{|\xi|^{-1}}\int_{|\xi|^{-1}}^{\infty}t^{\frac{1}{2}}s^{-1}|\xi|^{\frac{3}{2}}e^{-t|\xi|}|\mathcal{F}(f_r+S_1)(t,\xi)|dtds d\xi\notag\\
         &\lesssim \int_{|\xi|<r^{-1}}r^{-1}\int_1^{|\xi|^{-1}}|\xi||\mathcal{F}(f_r+S_1)(t,\xi)|dt d\xi+\int_{|\xi|<r^{-1}}r^{-1}\int_{|\xi|^{-1}}^{\infty}t^{\frac{1}{2}}|\xi|^{\frac{3}{2}}e^{-t|\xi|}|\mathcal{F}(f_r+S_1)(t,\xi)|dt d\xi\notag\\
         &\lesssim r^{-2}\sup_{t>1}t^{\frac{5}{2}}(\|f_r(t,z)\|_{L_{z}^2(\mathbb{R})}+\|S_1(t,z)\|_{L_{z}^2(\mathbb{R})}).\label{the second line from the bottom}
         \end{align}
         For the last line of \eqref{omega1xiL1.}, we have
         \begin{align}
             &\int_{|\xi|<r^{-1}}r^{-1}(1-\log(|\xi|))^{-1}\int_1^{|\xi|^{-1}} |\xi\widehat{S_4}(s,\xi)|dsd\xi\notag\\
             &\lesssim  \int_1^r\int_{|\xi|<r^{-1}}r^{-1}(1-\log(|\xi|))^{-1}|\xi\widehat{S_4}(s,\xi)|d\xi ds+\int_r^{\infty}\int_{|\xi|<s^{-1}}r^{-1}(1-\log(|\xi|))^{-1}|\xi\widehat{S_4}(s,\xi)|d\xi ds\notag\\
             &\lesssim r^{-2}\sup_{s>1}s^{\frac{1}{2}}\|S_4(s,z)\|_{L_z^2(\mathbb{R})}.\label{the last line}
         \end{align}
        Therefore, by \eqref{the fourth line from the bottom} - \eqref{the last line}, we obtain
         \begin{align}
          & r^2\int_{|\xi|<r^{-1}}r^{-1}(1-\log(|\xi|))^{-1}\int_1^{|\xi|^{-1}}|E(s,\xi)|dsd\xi\notag\\
        &\lesssim (\|r^{\frac{1}{2}}v_{0}\|_{L_r^{\infty}L_z^2(\mathbb{R}_1^2)}+\|rv_{0}\|_{L_r^{\infty}L_z^{\infty}(\mathbb{R}_1^2)})(\|r^{\frac{1}{2}}v_0\|_{L_r^{\infty}L_z^2(\mathbb{R}_1^2)}+\|r^{\frac{3}{2}}\widetilde{\nabla}v_0\|_{L_r^{\infty}L_z^2(\mathbb{R}_1^2)}+\|r^2g\|_{L_r^{\infty}L_z^2(\mathbb{R}_1^2)})\notag\\
        &+|\bar{a}| \|r^{\frac{1}{2}}w_0\|_{L_r^{\infty}L_z^2(\mathbb{R}_1^2)}+\|r^{\frac{5}{2}}S_1\|_{L_r^{\infty}L_z^2(\mathbb{R}_1^2)}+\|r^{\frac{5}{2}}S_2\|_{L_r^{\infty}L_z^2(\mathbb{R}_1^2)}+\|r^{\frac{5}{2}}\widehat{S_2}\|_{L_r^{\infty}L_{\xi}^{\infty}(\mathbb{R}_1^2)}+\|r^{\frac{1}{2}}S_4\|_{L_r^{\infty}L_z^2(\mathbb{R}_1^2)}.\label{omega1xiL1..}
         \end{align}
         As for the second term on the right-hand side of \eqref{omega1xiL1}, we have 
         \begin{align}
        &r^2\int_{|\xi|<r^{-1}}r^{-1}(1-\log(|\xi|))^{-1}\int_{|\xi|^{-1}}^{\infty}|s\xi|^{\frac{1}{2}}e^{-s|\xi|}|E(s,\xi)|dsd\xi\notag\\   
       &\lesssim r\int_{r}^{\infty}\Big(\int_{|\xi|<r^{-1}}s|\xi|e^{-2s|\xi|}d\xi\Big)^{\frac{1}{2}}\Big(\int_{|\xi|<r^{-1}}|E(s,\xi)|^2d\xi\Big)^{\frac{1}{2}}ds\notag\\
       &\lesssim r^{\frac{1}{2}}\int_{r}^{\infty}s^{-\frac{3}{2}}ds\sup_{s>1}s^{\frac{3}{2}}\|E(s,\xi)\|_{L_{\xi}^2(\mathbb{R})}\notag\\  
       &\lesssim (\|r^{\frac{1}{2}}v_{0}\|_{L_r^{\infty}L_z^2(\mathbb{R}_1^2)}+\|rv_{0}\|_{L_r^{\infty}L_z^{\infty}(\mathbb{R}_1^2)})(\|r^{\frac{1}{2}}v_0\|_{L_r^{\infty}L_z^2(\mathbb{R}_1^2)}+\|r^{\frac{3}{2}}\widetilde{\nabla}v_0\|_{L_r^{\infty}L_z^2(\mathbb{R}_1^2)}+\|r^2g\|_{L_r^{\infty}L_z^2(\mathbb{R}_1^2)})\notag\\
        &+|\bar{a}| \|r^{\frac{1}{2}}w_0\|_{L_r^{\infty}L_z^2(\mathbb{R}_1^2)}+\|r^{\frac{5}{2}}S_1\|_{L_r^{\infty}L_z^2(\mathbb{R}_1^2)}+\|r^{\frac{5}{2}}S_2\|_{L_r^{\infty}L_z^2(\mathbb{R}_1^2)}+\|r^{\frac{5}{2}}\widehat{S_2}\|_{L_r^{\infty}L_{\xi}^{\infty}(\mathbb{R}_1^2)}+\|r^{\frac{3}{2}}\partial_z S_4\|_{L_r^{\infty}L_z^2(\mathbb{R}_1^2)}. \label{omega1xiL1...}
         \end{align}
  The computation for the third term on the right-hand side of \eqref{omega1xiL1} is analogous to that in \eqref{omega1xiL1.}, and is therefore omitted. For the fourth term on the right-hand side of \eqref{omega1xiL1}, we have 
    \begin{align}
        &r^2\int_{r^{-1}<|\xi|<1}r^{-\frac{1}{2}}|\xi|^{\frac{1}{2}}e^{-r|\xi|}(1-\log(|\xi|))^{-1}\int_{|\xi|^{-1}}^{\infty}|s\xi|^{\frac{1}{2}}e^{-s|\xi|}|E(s,\xi)|dsd\xi\notag\\   
       &\lesssim r^2 \int_1^{\infty} s^{\frac{1}{2}}r^{-\frac{1}{2}}\Big(\int_{\max\{s^{-1},r^{-1}\}<|\xi|<1}\xi^2e^{-2(r+s)|\xi|} d\xi\Big)^{\frac{1}{2}}\|E(s,\xi)\|_{L_{\xi}^2(\mathbb{R})}ds   \notag\\  
       &\lesssim r^2 \int_1^{\infty} s^{-1}r^{-\frac{1}{2}}\Big(\int_{\max\{s^{-1},r^{-1}\}<|\xi|<1}\xi^2e^{-2(r+s)|\xi|} d\xi\Big)^{\frac{1}{2}}ds\sup_{s>1}s^{\frac{3}{2}}\|E(s,\xi)\|_{L_{\xi}^2(\mathbb{R})}   \notag\\  
        &\lesssim r^2 \int_1^r s^{-1}r^{-\frac{1}{2}}\Big(\int_{s^{-1}<|\xi|<1}\xi^2e^{-2(r+s)|\xi|} d\xi\Big)^{\frac{1}{2}}ds\sup_{s>1}s^{\frac{3}{2}}\|E(s,\xi)\|_{L_{\xi}^2(\mathbb{R})}   \notag\\ 
        &+r^2\int_r^{\infty} s^{-1}r^{-\frac{1}{2}}\Big(\int_{r^{-1}<|\xi|<1}\xi^2e^{-2(r+s)|\xi|} d\xi\Big)^{\frac{1}{2}}ds\sup_{s>1}s^{\frac{3}{2}}\|E(s,\xi)\|_{L_{\xi}^2(\mathbb{R})}   \notag\\ 
            &\lesssim r^2 \int_1^r s^{-\frac{5}{2}}r^{-\frac{1}{2}}\Big(\int_{1<s|\xi|<s}s^2\xi^2e^{-2(t+1)s|\xi|} d(s\xi)\Big)^{\frac{1}{2}}ds\sup_{s>1}s^{\frac{3}{2}}\|E(s,\xi)\|_{L_{\xi}^2(\mathbb{R})}   \notag\\ 
        &+r^2\int_r^{\infty} s^{-1}r^{-2}\Big(\int_{1<r|\xi|<r}r^2\xi^2e^{-2(1+t^{-1})r|\xi|} d(r\xi)\Big)^{\frac{1}{2}}ds\sup_{s>1}s^{\frac{3}{2}}\|E(s,\xi)\|_{L_{\xi}^2(\mathbb{R})}   \notag\\ 
          &\lesssim  \int_1^r t^{\frac{1}{2}}e^{-t}dt\sup_{s>1}s^{\frac{3}{2}}\|E(s,\xi)\|_{L_{\xi}^2(\mathbb{R})}+\int_0^1 t^{-1}e^{-t^{-1}}dt\sup_{s>1}s^{\frac{3}{2}}\|E(s,\xi)\|_{L_{\xi}^2(\mathbb{R})}   \notag\\ 
       &\lesssim (\|r^{\frac{1}{2}}v_0\|_{L_r^{\infty}L_z^2(\mathbb{R}_1^2)}+\|rv_0\|_{L_r^{\infty}L_z^{\infty}(\mathbb{R}_1^2)})(\|r^{\frac{1}{2}}v_0\|_{L_r^{\infty}L_z^2(\mathbb{R}_1^2)}+\|r^{\frac{3}{2}}\widetilde{\nabla}v_0\|_{L_r^{\infty}L_z^2(\mathbb{R}_1^2)}+\|r^2g\|_{L_r^{\infty}L_z^2(\mathbb{R}_1^2)})\notag\\
         &+|\bar{a}| \|r^{\frac{1}{2}}w_0\|_{L_r^{\infty}L_z^2(\mathbb{R}_1^2)}+\|r^{\frac{5}{2}}S_1\|_{L_r^{\infty}L_z^2(\mathbb{R}_1^2)}+\|r^{\frac{5}{2}}S_2\|_{L_r^{\infty}L_z^2(\mathbb{R}_1^2)}+\|r^{\frac{5}{2}}\widehat{S_2}\|_{L_r^{\infty}L_{\xi}^{\infty}(\mathbb{R}_1^2)}+\|r^{\frac{3}{2}}\partial_z S_4\|_{L_r^{\infty}L_z^2(\mathbb{R}_1^2)}, \label{omega1xiL1....}
         \end{align}
         where $t=s^{-1}r$.
         The fifth term on the right-hand side of \eqref{omega1xiL1} is straightforward to estimate and is thus omitted. In summary of \eqref{omega1xiL1}, \eqref{omega1xiL1..}, \eqref{omega1xiL1...} and \eqref{omega1xiL1....}, we have 
     \begin{align}
        &\Big\|r^2\frac{K_1(r|\xi|)}{K_1(|\xi|)}\widehat{\omega}(1,\xi)\Big\|_{L_r^{\infty}L_{\xi}^1(\mathbb{R}_1^2)}\notag\\
        &\lesssim(\|r^{\frac{1}{2}}v_0\|_{L_r^{\infty}L_z^2(\mathbb{R}_1^2)}+\|rv_0\|_{L_r^{\infty}L_z^{\infty}(\mathbb{R}_1^2)})(\|r^{\frac{1}{2}}v_0\|_{L_r^{\infty}L_z^2(\mathbb{R}_1^2)}+\|r^{\frac{3}{2}}\widetilde{\nabla}v_0\|_{L_r^{\infty}L_z^2(\mathbb{R}_1^2)}+\|r^2g\|_{L_r^{\infty}L_z^2(\mathbb{R}_1^2)})\notag\\
         &+ |\bar{a}| \|r^{\frac{1}{2}}w_0\|_{L_r^{\infty}L_z^2(\mathbb{R}_1^2)}+\|r^{\frac{5}{2}}S_1\|_{L_r^{\infty}L_z^2(\mathbb{R}_1^2)}+\|r^{\frac{5}{2}}S_2\|_{L_r^{\infty}L_z^2(\mathbb{R}_1^2)}+\|r^{\frac{5}{2}}\widehat{S_2}\|_{L_r^{\infty}L_{\xi}^{\infty}(\mathbb{R}_1^2)}+\|r^{\frac{1}{2}}S_4\|_{L_r^{\infty}L_z^2(\mathbb{R}_1^2)}\notag\\
         &+\|r^{\frac{3}{2}}\partial_z S_4\|_{L_r^{\infty}L_z^2(\mathbb{R}_1^2)}+\|\widehat{\varepsilon_r}(1,\xi)\|_{L_{\xi}^1\cap L_{\xi}^2(\mathbb{R})}+\|\xi\widehat{\varepsilon_r}(1,\xi)\|_{L_{\xi}^2(\mathbb{R})}+\|\partial_r\widehat{\varepsilon_z}(1,\xi)\|_{L_{\xi}^1(\mathbb{R})}\notag\\
         &+\|(1-\log|\xi|)^{-1}\partial_r\widehat{\varepsilon_z}(1,\xi)\|_{L_{\xi}^{\infty}((-1,1))}+\|\widehat{\varepsilon_z}(1,\xi)\|_{L_{\xi}^1(\mathbb{R})}+\|(1-\log|\xi|)^{-1}\widehat{\varepsilon_z}(1,\xi)\|_{L_{\xi}^{\infty}((-1,1))}.\label{omega1xiomega1xiL1}
    \end{align}
   As for the $L_{\xi}^2$ estimate of  $\frac{K_1(r|\xi|)}{K_1(|\xi|)}\widehat{\omega}(1,\xi)$, we have 
    \begin{align}
          &\Big(\int_{\mathbb{R}}\Big|\frac{K_1(r|\xi|)(K_1(|\xi|)+|\xi|K_1'(|\xi|))}{i\xi K_1^2(|\xi|)}\widehat{\varepsilon_r}(1,\xi) \Big|^2d\xi\Big)^{\frac{1}{2}}\notag\\
          &\lesssim
          \Big(\int_{|\xi|<r^{-1}} r^{-2}|\xi|^2(1-\log|\xi|)^2|\widehat{\varepsilon_r}(1,\xi)|^2d\xi\Big)^{\frac{1}{2}}\notag\\
          &+\Big(\int_{r^{-1}<|\xi|<1} r^{-1}|\xi|^{3}(1-\log|\xi|)^2e^{-2r|\xi|}|\widehat{\varepsilon_r}(1,\xi)|^2d\xi\Big)^{\frac{1}{2}}\notag\\
          &+\Big(\int_{|\xi|>1} r^{-1}|\xi|^{-2}(1+|\xi|)^2e^{2(1-r)|\xi|}|\widehat{\varepsilon_r}(1,\xi)|^2d\xi\Big)^{\frac{1}{2}}\notag\\
          &\lesssim r^{-\frac{3}{2}}\|\widehat{\varepsilon_r}(1,\xi)\|_{L_{\xi}^2(\mathbb{R})},\label{L2varepsilonr}
      \end{align}
      \begin{align}
          &\Big(\int_{\mathbb{R}}\Big |1+\beta_2\int_1^{\infty}s\frac{K_1^2(s|\xi|)}{K_1^2(|\xi|)}ds\Big|^{-2}\Big|\frac{K_1(r|\xi|)}{ K_1(|\xi|)}\Big|^2\big(|i\xi\widehat{\varepsilon_r}(1,\xi) |^2+|\partial_r\widehat{\varepsilon_z}(1,\xi) |^2+|\widehat{\varepsilon_z}(1,\xi) |^2\big)d\xi\Big)^{\frac{1}{2}}\notag\\
          &\lesssim r^{-\frac{3}{2}}(\|\widehat{\varepsilon_r}(1,\xi)\|_{L_{\xi}^2(\mathbb{R})}+\|\xi\widehat{\varepsilon_r}(1,\xi)\|_{L_{\xi}^2(\mathbb{R})}+\|\partial_r\widehat{\varepsilon_z}(1,\xi)\|_{L_{\xi}^2(\mathbb{R})}+\|(1-\log|\xi|)^{-1}\partial_r\widehat{\varepsilon_z}(1,\xi)\|_{L_{\xi}^{\infty}((-1,1))})\notag\\
          &+r^{-\frac{3}{2}}(\|\widehat{\varepsilon_z}(1,\xi)\|_{L_{\xi}^2(\mathbb{R})}+\|(1-\log|\xi|)^{-1}\widehat{\varepsilon_z}(1,\xi)\|_{L_{\xi}^{\infty}((-1,1))}),\label{L2xivarepsilon}
      \end{align}
      and
    \begin{align}
          &\Big(\int_{\mathbb{R}}\Big|\frac{K_1(r|\xi|)}{K_1(|\xi|)}\widehat{\omega}(1,\xi)\Big|^2d\xi\Big)^{\frac{1}{2}}\notag\\
          &\lesssim \Big(\int_{|\xi|<r^{-1}}r^{-2}(1-\log(|\xi|))^{-2}\Big(\int_1^{|\xi|^{-1}}|E(s,\xi)|ds+\int_{|\xi|^{-1}}^{\infty}|s\xi|^{\frac{1}{2}}e^{-s|\xi|}|E(s,\xi)|ds\Big)^2d\xi\Big)^{\frac{1}{2}}\notag\\
          &+\Big(\int_{r^{-1}<|\xi|<1}r^{-1}|\xi|e^{-2r|\xi|}(1-\log(|\xi|))^{-2}\Big(\int_1^{|\xi|^{-1}}|E(s,\xi)|ds+\int_{|\xi|^{-1}}^{\infty}|s\xi|^{\frac{1}{2}}e^{-s|\xi|}|E(s,\xi)|ds\Big)^2d\xi\Big)^{\frac{1}{2}}\notag\\
          &+\Big(\int_{|\xi|>1}\Big|\int_1^{\infty} s^{\frac{1}{2}}r^{-\frac{1}{2}}e^{(2-r-s)|\xi|}|E(s,\xi)|ds\Big|^2d\xi\Big)^{\frac{1}{2}}+r^{-\frac{3}{2}}(\|\widehat{\varepsilon_r}(1,\xi)\|_{L_{\xi}^2(\mathbb{R})}+\|\xi\widehat{\varepsilon_r}(1,\xi)\|_{L_{\xi}^2(\mathbb{R})})\notag\\
          &+r^{-\frac{3}{2}}(\|\partial_r\widehat{\varepsilon_z}(1,\xi)\|_{L_{\xi}^2(\mathbb{R})}+\|(1-\log|\xi|)^{-1}\partial_r\widehat{\varepsilon_z}(1,\xi)\|_{L_{\xi}^{\infty}((-1,1))}+\|\widehat{\varepsilon_z}(1,\xi)\|_{L_{\xi}^2(\mathbb{R})})\notag\\
          &+r^{-\frac{3}{2}}\|(1-\log|\xi|)^{-1}\widehat{\varepsilon_z}(1,\xi)\|_{L_{\xi}^{\infty}((-1,1))}.\label{omega1xiL2}
      \end{align}
   By arguing as in \eqref{omega1xiL1} - \eqref{omega1xiL1....}, we have
    \begin{align}
        &\Big\|r^{\frac{3}{2}}\frac{K_1(r|\xi|)}{K_1(|\xi|)}\widehat{\omega}(1,\xi)\Big\|_{L_r^{\infty}L_{\xi}^2(\mathbb{R}_1^2)}\notag\\
        &\lesssim (\|r^{\frac{1}{2}}v_0\|_{L_r^{\infty}L_z^2(\mathbb{R}_1^2)}+\|rv_0\|_{L_r^{\infty}L_z^{\infty}(\mathbb{R}_1^2)})(\|r^{\frac{1}{2}}v_0\|_{L_r^{\infty}L_z^2(\mathbb{R}_1^2)}+\|r^{\frac{3}{2}}\widetilde{\nabla}v_0\|_{L_r^{\infty}L_z^2(\mathbb{R}_1^2)}+\|r^2g\|_{L_r^{\infty}L_z^2(\mathbb{R}_1^2)})\notag\\
         &+|\bar{a}| \|r^{\frac{1}{2}}w_0\|_{L_r^{\infty}L_z^2(\mathbb{R}_1^2)}+\|r^{\frac{5}{2}}S_1\|_{L_r^{\infty}L_z^2(\mathbb{R}_1^2)}+\|r^{\frac{5}{2}}S_2\|_{L_r^{\infty}L_z^2(\mathbb{R}_1^2)}+\|r^{\frac{5}{2}}\widehat{S_2}\|_{L_r^{\infty}L_{\xi}^{\infty}(\mathbb{R}_1^2)}+\|r^{\frac{1}{2}}S_4\|_{L_r^{\infty}L_z^2(\mathbb{R}_1^2)}\notag\\
         &+\|r^{\frac{3}{2}}\partial_z S_4\|_{L_r^{\infty}L_z^2(\mathbb{R}_1^2)}+\|\widehat{\varepsilon_r}(1,\xi)\|_{L_{\xi}^2(\mathbb{R})}+\|\xi\widehat{\varepsilon_r}(1,\xi)\|_{L_{\xi}^2(\mathbb{R})}+\|\partial_r\widehat{\varepsilon_z}(1,\xi)\|_{L_{\xi}^2(\mathbb{R})}\notag\\
         &+\|(1-\log|\xi|)^{-1}\partial_r\widehat{\varepsilon_z}(1,\xi)\|_{L_{\xi}^{\infty}((-1,1))}+\|\widehat{\varepsilon_z}(1,\xi)\|_{L_{\xi}^2(\mathbb{R})}+\|(1-\log|\xi|)^{-1}\widehat{\varepsilon_z}(1,\xi)\|_{L_{\xi}^{\infty}((-1,1))}.\label{omega1xiomega1xiL2}
    \end{align}
   Summarizing \eqref{r^2D1rD1}, \eqref{rk1c1r^2k1c1}, \eqref{omega1xiomega1xiL1} and \eqref{omega1xiomega1xiL2}, we get the following estimates of $\omega$.
        \begin{align}
         &\|r^{\frac{3}{2}}\omega\|_{L_r^{\infty}L_z^2(\mathbb{R}_1^2)}+\|r^2 \widehat{\omega}\|_{L_r^{\infty}L_{\xi}^1(\mathbb{R}_1^2)} \notag\\
         &\lesssim (\|r^{\frac{1}{2}}v_0\|_{L_r^{\infty}L_z^2(\mathbb{R}_1^2)}+\|rv_0\|_{L_r^{\infty}L_z^{\infty}(\mathbb{R}_1^2)})(\|r^{\frac{1}{2}}v_0\|_{L_r^{\infty}L_z^2(\mathbb{R}_1^2)}+\|r^{\frac{3}{2}}\widetilde{\nabla}v_0\|_{L_r^{\infty}L_z^2(\mathbb{R}_1^2)}+\|r^2g\|_{L_r^{\infty}L_z^2(\mathbb{R}_1^2)})\notag\\
         &+|\bar{a}| \|r^{\frac{1}{2}}w_0\|_{L_r^{\infty}L_z^2(\mathbb{R}_1^2)}+\|r^{\frac{5}{2}}S_1\|_{L_r^{\infty}L_z^2(\mathbb{R}_1^2)}+\|r^{\frac{5}{2}}S_2\|_{L_r^{\infty}L_z^2(\mathbb{R}_1^2)}+\|r^{\frac{5}{2}}\widehat{S_2}\|_{L_r^{\infty}L_{\xi}^{\infty}(\mathbb{R}_1^2)}+\|r^{\frac{1}{2}}S_4\|_{L_r^{\infty}L_z^2(\mathbb{R}_1^2)}\notag\\
         &+\|r^{\frac{3}{2}}\partial_z S_4\|_{L_r^{\infty}L_z^2(\mathbb{R}_1^2)}+\|\widehat{\varepsilon_r}(1,\xi)\|_{L_{\xi}^2(\mathbb{R})}+\|\xi\widehat{\varepsilon_r}(1,\xi)\|_{L_{\xi}^2(\mathbb{R})}+\|\partial_r\widehat{\varepsilon_z}(1,\xi)\|_{L_{\xi}^2(\mathbb{R})}\notag\\
         &+\|(1-\log|\xi|)^{-1}\partial_r\widehat{\varepsilon_z}(1,\xi)\|_{L_{\xi}^{\infty}((-1,1))}+\|\widehat{\varepsilon_z}(1,\xi)\|_{L_{\xi}^2(\mathbb{R})}+\|(1-\log|\xi|)^{-1}\widehat{\varepsilon_z}(1,\xi)\|_{L_{\xi}^{\infty}((-1,1))}.\label{estimateofomega}
        \end{align}     
    For $\widetilde{\nabla}\omega$, noticing that
       \begin{align}
           \partial_r\widehat{\omega}(r,\xi)&=-|\xi|K'_1(r|\xi|)\Big(\int_1^r s I_1(s|\xi|)\widehat{F}(s,\xi)ds+C_1(\xi)\Big)-|\xi|I'_1(r|\xi|)\int_r^{\infty}s K_1(s|\xi|)\widehat{F}(s,\xi)ds,\label{partialromega}\\
           \widehat{\partial_z\omega}(r,\xi)&=-|\xi|K_1(r|\xi|)\Big(\int_1^r s I_1(s|\xi|)\widehat{F}(s,\xi)ds+C_1(\xi)\Big)-|\xi|I_1(r|\xi|)\int_r^{\infty}s K_1(s|\xi|)\widehat{F}(s,\xi)ds,\label{partialzomega}
       \end{align}
       one can easily check that for $\partial_r\widehat{\omega}(r,\xi)I_{|\xi|<r^{-1}}$ and $\widehat{\partial_z\omega}(r,\xi)I_{|\xi|<r^{-1}}$, the decay rates are one order faster than $\widehat{\omega}(r,\xi)I_{|\xi|<r^{-1}}$. Also, when $r^{-1}<|\xi|<1$ and $s|\xi|<1$, the decay rates of the terms in \eqref{partialromega} and \eqref{partialzomega} are one order faster than $\widehat{\omega}(r,\xi)I_{r^{-1}<|\xi|<1}$ since $|\xi|e^{-r|\xi|}<r^{-1}|r\xi|e^{-r|\xi|}\lesssim r^{-1}$. The analysis becomes more complicated when $r|\xi|>1$ and $s|\xi|>1$. In such a situation, we need to consider the regularity of the given force $F$. By the divergence condition, we have
       \begin{align}
           F&=\partial_zf_r-\partial_rf_z+\partial_zS_1+\partial_rS_2\notag\\
           &=P_1(\widetilde{\nabla}v_0\otimes\widetilde{\nabla}v_0,r^{-1}v_0\otimes \widetilde{\nabla}v_0,r^{-2}v_0\otimes v_0,\bar{a}r^{-2}\partial_zw_0)+P_2(\widetilde{\nabla}g\otimes v_0)-u_{r,0}\widetilde{\Delta}u_{z,0}+u_{z,0}\widetilde{\Delta}u_{r,0}\notag\\
           &+\partial_zS_1+\partial_rS_2.\label{FP1}
      \end{align}
       Here $P_1$ is a linear homogeneous polynomial with respect to $\widetilde{\nabla}v\otimes\widetilde{\nabla}v$, $r^{-1}v\otimes \widetilde{\nabla}v$, $r^{-2}v\otimes v$, and $\bar{a}r^{-2}\partial_zw_0$. $P_2$ is a linear homogeneous polynomial with respect to $\widetilde{\nabla}g\otimes v_0$. The key observation is that the Laplacian is the only second-order derivative term in \eqref{FP1}. As we assumed before, we have
       \[\sup_{s>1}s^{\frac{5}{2}}\|\widetilde{\Delta}v_0(r,z)\|_{L_r^2(s,s+1;L_z^2(\mathbb{R}))}<\infty.\]
       Thus, for the first term on the right-hand side of \eqref{partialromega} when $r^{-1}<|\xi|<1$ and $|\xi|^{-1}<s<r$, we have 
       \begin{align}
           &\Big(\int_{r^{-1}<|\xi|<1}\Big|\int_{|\xi|^{-1}}^r s|\xi|K'_1(r|\xi|) I_1(s|\xi|)\widehat{P_1}(s,\xi)ds\Big|^2d\xi\Big)^{\frac{1}{2}}\notag\\
            &\lesssim  \int_1^r s^{\frac{1}{2}}r^{-\frac{1}{2}}\Big(\int_{s^{-1}<|\xi|<1}e^{2(s-r)|\xi|}|\widehat{P_1}(s,\xi)|^2d\xi\Big)^{\frac{1}{2}}ds \notag\\
              &\lesssim  \int_1^r s^{-3}r^{-\frac{1}{2}}e^{(1-s^{-1}r)}ds \sup_{s>1}s^{\frac{7}{2}}\|P_1(s,z)\|_{L_z^2(\mathbb{R})} \notag\\
              &\lesssim  r^{-\frac{5}{2}}\int_1^r te^{(1-t)}dt \sup_{s>1}s^{\frac{7}{2}}\|P_1(s,z)\|_{L_z^2(\mathbb{R})} \notag\\
                 &\lesssim  r^{-\frac{5}{2}}\sup_{s>1}s^{\frac{7}{2}}\|P_1(s,z)\|_{L_z^2(\mathbb{R})},\label{est.P1}
       \end{align}
       \begin{align}
           &\Big(\int_{r^{-1}<|\xi|<1}\Big|\int_{|\xi|^{-1}}^r s|\xi|K'_1(r|\xi|) I_1(s|\xi|)\mathcal{F}(P_2+\partial_zS_1+\partial_rS_2)(s,\xi)ds\Big|^2d\xi\Big)^{\frac{1}{2}}\notag\\
            &\lesssim  \int_1^r s^{\frac{1}{2}}r^{-\frac{1}{2}}\Big(\int_{s^{-1}<|\xi|<1}e^{2(s-r)|\xi|}|\mathcal{F}(P_2+\partial_zS_1+\partial_rS_2)(s,\xi)|^2d\xi\Big)^{\frac{1}{2}}ds \notag\\
              &\lesssim  \int_1^r s^{\frac{1}{2}}r^{-\frac{1}{2}}e^{(1-s^{-1}r)} \|\mathcal{F}(P_2+\partial_zS_1+\partial_rS_2)(s,\xi)\|_{L_{\xi}^2(\mathbb{R})} ds\notag\\
              &\lesssim  \int_1^r s^{\frac{1}{2}}r^{-\frac{1}{2}}e^{(1-s^{-1}r)} s^{-3}s^3\|\mathcal{F}(P_2+\partial_zS_1+\partial_rS_2)(s,\xi)\|_{L_{\xi}^2(\mathbb{R})} ds\notag\\
              &\lesssim  \Big(\int_1^r s^{-5}r^{-1}e^{2(1-s^{-1}r)} ds\Big)^{\frac{1}{2}}\|s^3(P_2+\partial_zS_1+\partial_rS_2)(s,z)\|_{L^2(\mathbb{R}_1^2)}\notag\\
               &\lesssim  \Big(\int_1^r t^3r^{-5}e^{2(1-t)} dt\Big)^{\frac{1}{2}}\|s^3(P_2+\partial_zS_1+\partial_rS_2)(s,z)\|_{L^2(\mathbb{R}_1^2)}\notag\\
                 &\lesssim  r^{-\frac{5}{2}}(\|s^3P_2(s,z)\|_{L^2(\mathbb{R}_1^2)}+\|s^3\partial_zS_1(s,z)\|_{L^2(\mathbb{R}_1^2)}+\|s^3\partial_rS_2(s,z)\|_{L^2(\mathbb{R}_1^2)}),\label{est.P2+vh2+paritialzS1+partialrS2}
       \end{align}
       and
       \begin{align}
           &\int_{r^{-1}<|\xi|<1}\Big|\int_{|\xi|^{-1}}^r s|\xi|K'_1(r|\xi|) I_1(s|\xi|)\mathcal{F}(v_0\widetilde{\Delta}v_0)(s,\xi)ds\Big|^2d\xi\notag\\
            &\lesssim  \int_1^r s^{\frac{1}{2}}r^{-\frac{1}{2}}\int_{s^{-1}<|\xi|<1}e^{(s-r)|\xi|}|\mathcal{F}(v_0\widetilde{\Delta}v_0)(s,\xi)|^2d\xi ds \notag\\
              &\lesssim  \int_1^r s^{\frac{1}{2}}r^{-\frac{1}{2}}e^{(1-s^{-1}r)} \|v_0(s,z)\|_{L_z^{\infty}(\mathbb{R})}\|\widetilde{\Delta}v_0(s,z)\|_{L_z^2(\mathbb{R})} ds\notag\\
               &\lesssim  \int_1^r s^{-\frac{1}{2}}r^{-\frac{1}{2}}e^{(1-s^{-1}r)} \|\widetilde{\Delta}v_0(s,z)\|_{L^2(\mathbb{R})} ds \sup_{s>1}s\|v_0(s,z)\|_{L_z^{\infty}(\mathbb{R})}\notag\\
                    &\lesssim \sum_{n=1}^{[r]} \Big(\int_n^{n+1} s^{-1}r^{-1}e^{2-2s^{-1}r}ds \Big)^{\frac{1}{2}}n^{-\frac{5}{2}}\sup_{n>1}n^{\frac{5}{2}}\|\widetilde{\Delta}v_0(s,z)\|_{L^2((n,n+1)\times\mathbb{R})}  \sup_{s>1}s\|v_0(s,z)\|_{L_z^{\infty}(\mathbb{R})}\notag\\
                     &\lesssim r^{\frac{1}{2}}\Big(\int_1^{r+1} s^{-6}r^{-1}e^{2-2s^{-1}r}ds \Big)^{\frac{1}{2}}\sup_{n>1}n^{\frac{5}{2}}\|\widetilde{\Delta}v_0(s,z)\|_{L^2((n,n+1)\times\mathbb{R})}  \sup_{s>1}s\|v_0(s,z)\|_{L_z^{\infty}(\mathbb{R})}\notag\\
                     &\lesssim r^{\frac{1}{2}}\Big(\int_0^r r^{-6}t^4e^{2(1-t)} dt \Big)^{\frac{1}{2}}\sup_{n>1}n^{\frac{5}{2}}\|\widetilde{\Delta}v_0(s,z)\|_{L^2((n,n+1)\times\mathbb{R})}  \sup_{s>1}s\|v_0(s,z)\|_{L_z^{\infty}(\mathbb{R})}\notag\\
              &\lesssim  r^{-\frac{5}{2}}\sup_{s>1}s^{\frac{5}{2}}\|\widetilde{\Delta}v_0(t,z)\|_{L^2((s,s+1)\times\mathbb{R})}  \sup_{s>1}s\|v_0(s,z)\|_{L_z^{\infty}(\mathbb{R})}. \label{est.vh3}
       \end{align}
       When $|\xi|>1$, we have
       \begin{align}
           &\Big(\int_{|\xi|>1}\Big|\int_{|\xi|^{-1}}^r s|\xi|K'_1(r|\xi|) I_1(s|\xi|)\widehat{F}(s,\xi)ds\Big|^2d\xi\Big)^{\frac{1}{2}}\notag\\
              &\lesssim  \int_1^r s^{\frac{1}{2}}r^{-\frac{1}{2}}e^{(s-r)} \|\widehat{F}(s,\xi)\|_{L_{\xi}^2(\mathbb{R})} ds\notag\\
              &\lesssim  \int_1^r s^{\frac{1}{2}}r^{-\frac{1}{2}}e^{(s-r)}s^{-\frac{5}{2}} s^{\frac{5}{2}}\|\widehat{F}(s,\xi)\|_{L_{\xi}^2(\mathbb{R})} ds\notag\\
              &\lesssim  \Big(\int_1^r s^{-4}r^{-1}e^{2(s-r)} ds\Big)^{\frac{1}{2}}\|s^{\frac{5}{2}}F(s,z)\|_{L^2(\mathbb{R}_1^2)}\notag\\
                 &\lesssim  r^{-\frac{5}{2}}\|s^{\frac{5}{2}}F(s,z)\|_{L^2(\mathbb{R}_1^2)}.\label{est.L2nablaomegaxi>1}
       \end{align}
       Therefore, we obtain 
       \begin{align}
           &\Big\|r^{\frac{5}{2}} \xi K'_1(r|\xi|)\int_1^r s I_1(s|\xi|)\widehat{F}(s,\xi)ds\Big\|_{L_r^{\infty}L_{\xi}^2(\mathbb{R}_1^2)}+ \Big\|r^{\frac{5}{2}} \xi K_1(r|\xi|)\int_1^r s I_1(s|\xi|)\widehat{F}(s,\xi)ds\Big\|_{L_r^{\infty}L_{\xi}^2(\mathbb{R}_1^2)}\notag\\
           &\lesssim \|v_0\|_{X}\big(\|r^{\frac{1}{2}}v_0\|_{L_r^{\infty}L_z^2(\mathbb{R}_1^2)}+\|r^{\frac{3}{2}}\widetilde{\nabla}v_0\|_{L_r^{\infty}L_z^2(\mathbb{R}_1^2)}+I(g,v_0)\big)\notag\\
         &+|\bar{a}| \|r^{\frac{1}{2}}w_0\|_{L_r^{\infty}L_z^2(\mathbb{R}_1^2)}+|\bar{a}| \|r^{\frac{3}{2}}\widetilde{\nabla} w_0\|_{L_r^{\infty}L_z^2(\mathbb{R}_1^2)}+\|r^{\frac{5}{2}}S_1\|_{L_r^{\infty}L_z^2(\mathbb{R}_1^2)}+\|r^3\partial_zS_1\|_{L^2(\mathbb{R}_1^2)}\notag\\
         &+\|r^{\frac{5}{2}}S_2\|_{L_r^{\infty}L_z^2(\mathbb{R}_1^2)}+\|r^{\frac{5}{2}}\widehat{S_2}\|_{L_r^{\infty}L_{\xi}^{\infty}(\mathbb{R}_1^2)}+\|r^3\partial_rS_2\|_{L^2(\mathbb{R}_1^2)}.\label{L2est.nablaomega.1}
       \end{align}
    The $L_{\xi}^2$ estimates of 
    \[|\xi|I'_1(r|\xi|)\int_r^{\infty}s K_1(s|\xi|)\widehat{F}(s,\xi)ds\]
    and
    \[|\xi|I_1(r|\xi|)\int_r^{\infty}s K_1(s|\xi|)\widehat{F}(s,\xi)ds\]
    follow the similar arguments above, and are therefore omitted here. It remains to estimate the $L_{\xi}^2$ norm of 
    \[|\xi|K'_1(r|\xi|)C_1(\xi)=-\frac{|\xi|K_1'(r|\xi|)}{K_1(|\xi|)}\Big(\widehat{\omega}(1,\xi)+\int_1^{\infty}sI_1(|\xi|)K_1(s|\xi|)\widehat{F}(s,\xi)ds\Big).\]
    As argued above, it suffices to consider the case $r|\xi|>1$ and $s|\xi|>1$. The $L_{\xi}^2$ estimate for 
    \[\frac{|\xi|K_1'(r|\xi|)}{K_1(|\xi|)}\int_1^{\infty}sI_1(|\xi|)K_1(s|\xi|)\widehat{F}(s,\xi)ds\] follows the similar computations as in \eqref{K1C1} - \eqref{est.K1C1.8} and \eqref{est.P1} - \eqref{est.L2nablaomegaxi>1}. After a straightforward computation, we obtain 
    \begin{align}
        &\Big\|r^{\frac{5}{2}}\frac{|\xi|K_1'(r|\xi|)}{K_1(|\xi|)}\int_1^{\infty}sI_1(|\xi|)K_1(s|\xi|)\widehat{F}(s,\xi)ds\Big\|_{L_r^{\infty}L_{\xi}^2(\mathbb{R}_1^2)}\notag\\
        &\lesssim \|v_0\|_{X}\big(\|r^{\frac{1}{2}}v_0\|_{L_r^{\infty}L_z^2(\mathbb{R}_1^2)}+\|r^{\frac{3}{2}}\widetilde{\nabla}v_0\|_{L_r^{\infty}L_z^2(\mathbb{R}_1^2)}+I(g,v_0)\big)\notag\\
         &+|\bar{a}| \|r^{\frac{1}{2}}w_0\|_{L_r^{\infty}L_z^2(\mathbb{R}_1^2)}+|\bar{a}| \|r^{\frac{3}{2}}\widetilde{\nabla} w_0\|_{L_r^{\infty}L_z^2(\mathbb{R}_1^2)}+\|r^{\frac{5}{2}}S_1\|_{L_r^{\infty}L_z^2(\mathbb{R}_1^2)}+\|r^3\partial_zS_1\|_{L^2(\mathbb{R}_1^2)}\notag\\
         &+\|r^{\frac{5}{2}}S_2\|_{L_r^{\infty}L_z^2(\mathbb{R}_1^2)}+\|r^{\frac{5}{2}}\widehat{S_2}\|_{L_r^{\infty}L_{\xi}^{\infty}(\mathbb{R}_1^2)}+\|r^3\partial_rS_2\|_{L^2(\mathbb{R}_1^2)}.\label{L2est.nablaomega.2}
    \end{align}
    Combining \eqref{L2est.nablaomega.1} and \eqref{L2est.nablaomega.2}, we obtain 
    \begin{align}
        &\|r^{\frac{5}{2}}\xi E_r(r,\xi)\|_{L_r^{\infty}L_{\xi}^2(\mathbb{R}_1^2)}+\|r^{\frac{5}{2}}\xi E_z(r,\xi)\|_{L_r^{\infty}L_{\xi}^2(\mathbb{R}_1^2)}\notag\\
        &\lesssim \|v_0\|_{X}\big(\|r^{\frac{1}{2}}v_0\|_{L_r^{\infty}L_z^2(\mathbb{R}_1^2)}+\|r^{\frac{3}{2}}\widetilde{\nabla}v_0\|_{L_r^{\infty}L_z^2(\mathbb{R}_1^2)}+I(g,v_0)\big)\notag\\
         &+|\bar{a}| \|r^{\frac{1}{2}}w_0\|_{L_r^{\infty}L_z^2(\mathbb{R}_1^2)}+|\bar{a}| \|r^{\frac{3}{2}}\widetilde{\nabla} w_0\|_{L_r^{\infty}L_z^2(\mathbb{R}_1^2)}+\|r^{\frac{5}{2}}S_1\|_{L_r^{\infty}L_z^2(\mathbb{R}_1^2)}+\|r^3\partial_zS_1\|_{L^2(\mathbb{R}_1^2)}\notag\\
         &+\|r^{\frac{5}{2}}S_2\|_{L_r^{\infty}L_z^2(\mathbb{R}_1^2)}+\|r^{\frac{5}{2}}\widehat{S_2}\|_{L_r^{\infty}L_{\xi}^{\infty}(\mathbb{R}_1^2)}+\|r^3\partial_rS_2\|_{L^2(\mathbb{R}_1^2)}.\label{L2est.nablaomega.3}
    \end{align}
    The estimate for 
    \[\frac{|\xi|K_1'(r|\xi|)}{K_1(|\xi|)}\widehat{\omega}(1,\xi)\] follows the similar computations as in \eqref{L2varepsilonr}, \eqref{L2xivarepsilon} and \eqref{omega1xiL2}. We can verify that when $r|\xi|>1$ and $s|\xi|>1$, the computations in \eqref{L2varepsilonr}, \eqref{L2xivarepsilon} and \eqref{omega1xiL2} are replaced by 
    \begin{align}
          &\Big(\int_{|\xi>r^{-1}}\Big |1+\beta_2\int_1^{\infty}s\frac{K_1^2(s|\xi|)}{K_1^2(|\xi|)}ds\Big|^{-2}\Big|\frac{\xi K_1'(r|\xi|)(K_1(|\xi|)+|\xi|K_1'(|\xi|))}{i\xi K_1^2(|\xi|)}\widehat{\varepsilon_r}(1,\xi) \Big|^2d\xi\Big)^{\frac{1}{2}}\notag\\
          &\lesssim
        \Big(\int_{r^{-1}<|\xi|<1} r^{-1}|\xi|^{5}e^{-2r|\xi|}|\widehat{\varepsilon_r}(1,\xi)|^2 d\xi\Big)^{\frac{1}{2}}+ \Big(\int_{|\xi|>1} r^{-1}(1+|\xi|)^2e^{2(1-r)|\xi|}|\widehat{\varepsilon_r}(1,\xi)|^2d\xi\Big)^{\frac{1}{2}}\notag\\
          &\lesssim r^{-\frac{5}{2}}(\|\widehat{\varepsilon_r}(1,\xi)\|_{L_{\xi}^2(\mathbb{R})}+\|\xi\widehat{\varepsilon_r}(1,\xi)\|_{L_{\xi}^2(\mathbb{R})}), \label{replace L2varepsilonr}
      \end{align}
      \begin{align}
          &\Big(\int_{|\xi|>r^{-1}}\Big |1+\beta_2\int_1^{\infty}s\frac{K_1^2(s|\xi|)}{K_1^2(|\xi|)}ds\Big|^{-2}\Big|\frac{\xi K_1'(r|\xi|)}{ K_1(|\xi|)}\Big|^2(|\xi\widehat{\varepsilon_r}(1,\xi) |^2+|\partial_r\widehat{\varepsilon_z}(1,\xi) |^2+|\widehat{\varepsilon_z}(1,\xi)|^2) d\xi\Big)^{\frac{1}{2}}\notag\\
          &\lesssim r^{-\frac{5}{2}}(\|\widehat{\varepsilon_r}(1,\xi)\|_{L_{\xi}^2(\mathbb{R})}+\|\xi^2\widehat{\varepsilon_r}(1,\xi)\|_{L_{\xi}^2(\mathbb{R})}+\|(1-\log|\xi|)^{-1}\partial_r\widehat{\varepsilon_z}(1,\xi)\|_{ L_{\xi}^{\infty}((-1,1))}+\|\xi\partial_r\widehat{\varepsilon_z}(1,\xi)\|_{L_{\xi}^2(\mathbb{R})})\notag\\
          &+r^{-\frac{5}{2}}(\|(1-\log|\xi|)^{-1}\widehat{\varepsilon_z}(1,\xi)\|_{L_{\xi}^{\infty}((-1,1))}+\|\xi\widehat{\varepsilon_z}(1,\xi)\|_{L_{\xi}^2(\mathbb{R})}),\label{replace L2xivarepsilon}
      \end{align}
      and
      \begin{align}
          &\Big(\int_{|\xi|>r^{-1}}\Big|\frac{\xi K_1'(r|\xi|)}{K_1(|\xi|)}\widehat{\omega}(1,\xi)\Big|^2d\xi\Big)^{\frac{1}{2}}\notag\\
          &\lesssim \Big(\int_{r^{-1}<|\xi|<1}r^{-1}|\xi|^{3}e^{-2r|\xi|}(1-\log(|\xi|))^{-2}\Big(\int_1^{|\xi|^{-1}}|E(s,\xi)|ds+\int_{|\xi|^{-1}}^{\infty}|s\xi|^{\frac{1}{2}}e^{-s|\xi|}|E(s,\xi)|ds\Big)^2 d\xi\Big)^{\frac{1}{2}}\notag\\
          &+\Big(\int_{|\xi|>1}\Big|\int_1^{\infty} s^{\frac{1}{2}}r^{-\frac{1}{2}}e^{(2-r-s)|\xi|}|\xi E(s,\xi)|ds\Big|^2d\xi\Big)^{\frac{1}{2}}+r^{-\frac{5}{2}}(\|\widehat{\varepsilon_r}(1,\xi)\|_{L_{\xi}^2(\mathbb{R})}+\|\xi^2\widehat{\varepsilon_r}(1,\xi)\|_{L_{\xi}^2(\mathbb{R})})\notag\\
          &+r^{-\frac{5}{2}}(\|(1-\log|\xi|)^{-1}\partial_r\widehat{\varepsilon_z}(1,\xi)\|_{ L_{\xi}^{\infty}((-1,1))}+\|\xi\partial_r\widehat{\varepsilon_z}(1,\xi)\|_{L_{\xi}^2(\mathbb{R})}+\|(1-\log|\xi|)^{-1}\widehat{\varepsilon_z}(1,\xi)\|_{L_{\xi}^{\infty}((-1,1))})\notag\\
          &+r^{-\frac{5}{2}}\|\xi\widehat{\varepsilon_z}(1,\xi)\|_{L_{\xi}^2(\mathbb{R})}.\label{replace omega1xiL2}
      \end{align}
 The only difference between the second line of \eqref{replace omega1xiL2} and the third line of \eqref{omega1xiL2} is the power of $|\xi|$. Since $|\xi|^3 e^{-2r|\xi|}\lesssim r^{-2}|\xi| e^{-r|\xi|}$, the computation is straightforward and the details are therefore omitted. For the third line
\[\Big(\int_{|\xi|>1}\Big|\int_1^{\infty} s^{\frac{1}{2}}r^{-\frac{1}{2}}e^{(2-r-s)|\xi|}|\xi E(s,\xi)|\,ds\Big|^2d\xi\Big)^{\frac{1}{2}},\]
recalling $E(s,\xi)=E_r(s,\xi)+E_z(s,\xi)+\mathcal{F}(\partial_z S_4)(s,\xi)$ and $i\xi\mathcal{F}(\partial_z S_4)(s,\xi)=\widehat{S_{4,1}}(s,\xi)+S_{4,2}(s)$ with $S_{4,2}(s)=0$ for $1\leq s\leq 2$, we have
\begin{align}
    &\Big(\int_{|\xi|>1}\Big|\int_1^{\infty} s^{\frac{1}{2}}r^{-\frac{1}{2}}e^{(2-r-s)|\xi|}|\xi E(s,\xi)|\,ds\Big|^2d\xi\Big)^{\frac{1}{2}}\notag\\
    &\leq \int_1^{\infty} s^{\frac{1}{2}}r^{-\frac{1}{2}}e^{2-r-s}\Big(\|\xi(E_r+E_z)(s,\xi)\|_{L_{\xi}^2(\mathbb{R})}+\|\widehat{S_{4,1}}(s,\xi)\|_{L_{\xi}^2(\mathbb{R})}\Big)ds\notag\\
    &+\int_2^{\infty} s^{\frac{1}{2}}r^{-\frac{1}{2}}\Big(\int_{|\xi|>1}e^{2(2-r-s)|\xi|}\,d\xi\Big)^{\frac{1}{2}}|S_{4,2}(s)|\,ds\notag\\
    &\lesssim r^{-\frac{5}{2}}\big(\|r^{\frac{5}{2}}\xi(E_r+E_z)\|_{L_r^{\infty}L_{\xi}^2(\mathbb{R}_1^2)}+\|r^{\frac{5}{2}}S_{4,1}\|_{L_r^pL_z^2(\mathbb{R}_1^2)}+\|r^2S_{4,2}\|_{L^{\infty}(\mathbb{R}_1)}\big),
\end{align}
where $2<p<\infty$. Combining this with \eqref{L2est.nablaomega.3} and \eqref{replace omega1xiL2}, we obtain 
     \begin{align}
          &\Big\|r^{\frac{5}{2}}\frac{\xi K_1'(r|\xi|)}{K_1(|\xi|)}\widehat{\omega}(1,\xi)\Big\|_{L_r^{\infty}(1,\infty;L_{\xi}^2(\mathbb{R}))}\notag\\
      &\lesssim_p \|v_0\|_{X}\big(\|r^{\frac{1}{2}}v_0\|_{L_r^{\infty}L_z^2(\mathbb{R}_1^2)}+\|r^{\frac{3}{2}}\widetilde{\nabla}v_0\|_{L_r^{\infty}L_z^2(\mathbb{R}_1^2)}+I(g,v_0)\big)\notag\\
         &+|\bar{a}| \|r^{\frac{1}{2}}w_0\|_{L_r^{\infty}L_z^2(\mathbb{R}_1^2)}+|\bar{a}| \|r^{\frac{3}{2}}\widetilde{\nabla}w_0\|_{L_r^{\infty}L_z^2(\mathbb{R}_1^2)}+\|r^{\frac{5}{2}}S_1\|_{L_r^{\infty}L_z^2(\mathbb{R}_1^2)}+\|r^3\partial_z S_1\|_{L^2(\mathbb{R}_1^2)}\notag\\
         &+\|r^{\frac{5}{2}}S_2\|_{L_r^{\infty}L_z^2(\mathbb{R}_1^2)}+\|r^{\frac{5}{2}}\widehat{S_2}\|_{L_r^{\infty}L_{\xi}^{\infty}(\mathbb{R}_1^2)}+\|r^3\partial_r S_2\|_{L^2(\mathbb{R}_1^2)}\notag\\
         &+\|r^{\frac{1}{2}}S_4\|_{L_r^{\infty}L_z^2(\mathbb{R}_1^2)}+\|r^{\frac{3}{2}}\partial_z S_4\|_{L_r^{\infty}L_z^2(\mathbb{R}_1^2)}+\|r^{\frac{5}{2}}S_{4,1}\|_{L_r^pL_z^2(\mathbb{R}_1^2)}+\|r^2S_{4,2}\|_{L^{\infty}(\mathbb{R}_1)}\notag\\
         &+\|\widehat{\varepsilon_r}(1,\xi)\|_{L_{\xi}^2(\mathbb{R})}+\|\xi^2\widehat{\varepsilon_r}(1,\xi)\|_{L_{\xi}^2(\mathbb{R})}+\|(1-\log|\xi|)^{-1}\partial_r\widehat{\varepsilon_z}(1,\xi)\|_{ L_{\xi}^{\infty}((-1,1))}\notag\\
         &+\|\xi\partial_r\widehat{\varepsilon_z}(1,\xi)\|_{L_{\xi}^2(\mathbb{R})}+\|(1-\log|\xi|)^{-1}\widehat{\varepsilon_z}(1,\xi)\|_{L_{\xi}^{\infty}((-1,1))}+\|\xi\widehat{\varepsilon_z}(1,\xi)\|_{L_{\xi}^2(\mathbb{R})}.\label{L2est.nablaomega.4}
          \end{align}
    Combining \eqref{L2est.nablaomega.1}, \eqref{L2est.nablaomega.2} and \eqref{L2est.nablaomega.4}, we obtain 
    \begin{align}
          \|r^{\frac{5}{2}}\widetilde{\nabla}\omega\|_{L_r^{\infty}L_z^2(\mathbb{R}_1^2)}
         &\lesssim_p \|v_0\|_{X}\big(\|v_0\|_{X}+I(g,v_0)\big)+|\bar{a}| \|r^{\frac{1}{2}}w_0\|_{L_r^{\infty}L_z^2(\mathbb{R}_1^2)}+|\bar{a}| \|r^{\frac{3}{2}}\widetilde{\nabla} w_0\|_{L_r^{\infty}L_z^2(\mathbb{R}_1^2)}\notag\\
         &+J_p(S_1,S_2,S_3,S_4)+\|(\varepsilon_r,\varepsilon_w,\varepsilon_z)\|_{Z}.\label{est.r5/2nablaomega}
        \end{align}
       Moreover, replacing $L_{\xi}^2$ by $L_{\xi}^{p'}$ with $1<p'<2$ in \eqref{est.P1} - \eqref{L2est.nablaomega.3}, we can show that 
 \begin{align}
      \|r^{3-\frac{1}{p}}\widetilde{\nabla}\omega\|_{L_r^{\infty}(3/2,\infty;L_z^p(\mathbb{R}))} &\lesssim_p \|v_0\|_{X}\big(\|v_0\|_{X}+I(g,v_0)\big)+|\bar{a}| \|r^{\frac{1}{2}}w_0\|_{L_r^{\infty}L_z^2(\mathbb{R}_1^2)}+|\bar{a}| \|r^{\frac{3}{2}}\widetilde{\nabla} w_0\|_{L_r^{\infty}L_z^2(\mathbb{R}_1^2)}\notag\\
      &+J_p(S_1,S_2,S_3,S_4)+\|(\varepsilon_r,\varepsilon_w,\varepsilon_z)\|_{Z}.\label{est.nablaomega.LinftyLp}
 \end{align}
 The computation is omitted here.
 
         To guarantee the feasibility of the iteration, we need the estimates of $v$ and $\widetilde{\nabla}v$. By \eqref{PDE.omegapsiS}, $u_r=\partial_z\psi$ and $u_z=-\partial_r\psi-r^{-1}\psi$. Recalling \eqref{psi} and \eqref{C2}, we have
    \begin{align}
\widehat{\partial_z\psi}(r,\xi)
  &=-K_1(r|\xi|)\int_1^r is\xi I_1(s|\xi|)\mathcal{F}(\omega+\partial_zS_4)(s,\xi)ds\notag\\
  &-I_1(r|\xi|)\int_r^{\infty} is\xi K_1(s|\xi|)\mathcal{F}(\omega+\partial_zS_4)(s,\xi)ds\notag\\
  &+\frac{K_1(r|\xi|)}{K_1(|\xi|)}\int_1^{\infty}is\xi I_1(|\xi|)K_1(s|\xi|)\mathcal{F}(\omega+\partial_zS_4)(s,\xi)ds-\frac{K_1(r|\xi|)}{K_1(|\xi|)}\widehat{\varepsilon_r}(1,\xi).\label{partialzpsi}
    \end{align}
Computing the $L_{\xi}^1$ norm for the first term on the right-hand side of \eqref{partialzpsi}, we obtain
\begin{align}
    &\int_{\mathbb{R}}\Big|K_1(r|\xi|)\int_1^r is\xi I_1(s|\xi|)\mathcal{F}(\omega+\partial_zS_4)(s,\xi)ds\Big|d\xi \notag\\&\lesssim \int_1^r \int_{|\xi|<r^{-1}}s^2r^{-1}|\xi||\mathcal{F}(\omega+\partial_zS_4)(s,\xi)|d\xi ds\notag\\
    &+\int_1^r \int_{r^{-1}<|\xi|<s^{-1}} s^2r^{-\frac{1}{2}}|\xi|^{\frac{3}{2}}e^{-r|\xi|}|\mathcal{F}(\omega+\partial_zS_4)(s,\xi)|d\xi ds\notag\\
     &+\int_1^r \int_{|\xi|>s^{-1}} s^{\frac{1}{2}}r^{-\frac{1}{2}}e^{(s-r)|\xi|}|\mathcal{F}(\omega+\partial_zS_4)(s,\xi)|d\xi ds.\notag
    \end{align}
Here, 
\begin{align}
    &\int_1^r \int_{|\xi|<r^{-1}}s^2r^{-1}|\xi||\mathcal{F}(\omega+\partial_zS_4)(s,\xi)|d\xi ds\notag\\
    &+\int_1^r \int_{r^{-1}<|\xi|<s^{-1}} s^2r^{-\frac{1}{2}}|\xi|^{\frac{3}{2}}e^{-r|\xi|}|\mathcal{F}(\omega+\partial_zS_4)(s,\xi)|d\xi ds\notag\\
    &\lesssim \int_1^r s^{\frac{1}{2}}r^{-1}\Big(\int_{|\xi|<r^{-1}}|\xi|^2d\xi\Big)^{\frac{1}{2}}\sup_{s>1}s^{\frac{3}{2}}\|\mathcal{F}(\omega+\partial_zS_4)(s,\xi)\|_{L_{\xi}^2(\mathbb{R})} ds\notag\\
    &+\int_1^r s^{\frac{1}{2}}r^{-\frac{1}{2}}\Big(\int_{|\xi|<r^{-1}}|\xi|^3e^{-2r|\xi|}d\xi\Big)^{\frac{1}{2}}\sup_{s>1}s^{\frac{3}{2}}\|\mathcal{F}(\omega+\partial_zS_4)(s,\xi)\|_{L_{\xi}^2(\mathbb{R})} ds\notag\\
    &\lesssim r^{-1}\sup_{s>1}s^{\frac{3}{2}}\|(\omega+\partial_zS_4)(s,z)\|_{L_z^2(\mathbb{R})},\notag
\end{align}
and
    \begin{align}
    &\int_1^r \int_{|\xi|>s^{-1}} s^{\frac{1}{2}}r^{-\frac{1}{2}}e^{(s-r)|\xi|}|\mathcal{F}(\omega+\partial_zS_4)(s,\xi)|d\xi ds \notag\\
    &\lesssim \int_1^r s^{-1}r^{-\frac{1}{2}}(r-s)^{-\frac{1}{2}}e^{(1-s^{-1}r)}ds\sup_{s>1} s^{\frac{3}{2}}\|\mathcal{F}(\omega+\partial_zS_4)(s,\xi)\|_{L_{\xi}^2(\mathbb{R})}\notag\\
     &\lesssim \int_1^r r^{-1}t^{-\frac{1}{2}}(t-1)^{-\frac{1}{2}}e^{(1-t)}dt\sup_{s>1} s^{\frac{3}{2}}\|\mathcal{F}(\omega+\partial_zS_4)(s,\xi)\|_{L_{\xi}^2(\mathbb{R})}\notag\\
    &\lesssim r^{-1}\sup_{s>1} s^{\frac{3}{2}}\|(\omega+\partial_zS_4)(s,z)\|_{L_z^2(\mathbb{R})}.\notag
\end{align}
Thus, we have
\begin{align}
    \int_{\mathbb{R}}\Big|K_1(r|\xi|)\int_1^r is\xi I_1(s|\xi|)\mathcal{F}(\omega+\partial_zS_4)(s,\xi)ds\Big|d\xi\lesssim r^{-1}\sup_{s>1} s^{\frac{3}{2}}\|(\omega+\partial_zS_4)(s,z)\|_{L_z^2(\mathbb{R})}.\label{firsttermofpartialzpsi}
    \end{align}
Similarly, for the $L_{\xi}^1$ norm to the second term on the right-hand side of \eqref{partialzpsi}, we have 
\begin{align}
    &\int_{\mathbb{R}}\Big|I_1(r|\xi|)\int_r^{\infty} is\xi K_1(s|\xi|)\mathcal{F}(\omega+\partial_zS_4)(s,\xi)ds\Big|d\xi \notag\\&\lesssim \int_r^{\infty} \int_{|\xi|<s^{-1}}r|\xi||\mathcal{F}(\omega+\partial_zS_4)(s,\xi)|d\xi ds\notag\\
    &+\int_r^{\infty} \int_{s^{-1}<|\xi|<r^{-1}} s^{\frac{1}{2}}r|\xi|^{\frac{3}{2}}e^{-s|\xi|}|\mathcal{F}(\omega+\partial_zS_4)(s,\xi)|d\xi ds\notag\\
    &+\int_r^{\infty} \int_{|\xi|>r^{-1}} s^{\frac{1}{2}}r^{-\frac{1}{2}}e^{(r-s)|\xi|}|\mathcal{F}(\omega+\partial_zS_4)(s,\xi)|d\xi ds\notag\\
    &\lesssim r^{-1}\sup_{s>1} s^{\frac{3}{2}}\|(\omega+\partial_zS_4)(s,z)\|_{L_z^2(\mathbb{R})}.\label{secondtermofpartialzpsi}
\end{align}
For the $L_{\xi}^1$ norm to the third term on the right-hand side of \eqref{partialzpsi}, we have
\begin{align}
    &\int_{\mathbb{R}}\Big|\frac{K_1(r|\xi|)}{K_1(|\xi|)}\int_1^{\infty}is\xi I_1(|\xi|)K_1(s|\xi|)\mathcal{F}(\omega+\partial_zS_4)(s,\xi)ds\Big|d\xi \notag\\
    &\lesssim \int_1^{\infty} \int_{|\xi|<r^{-1}}sr^{-1}\xi^2|K_1(s|\xi|)\mathcal{F}(\omega+\partial_zS_4)(s,\xi)|d\xi ds\notag\\
    &+\int_1^{\infty} \int_{r^{-1}<|\xi|<1} sr^{-\frac{1}{2}}|\xi|^{\frac{5}{2}}e^{-r|\xi|}|K_1(s|\xi|)\mathcal{F}(\omega+\partial_zS_4)(s,\xi)|d\xi ds\notag\\
    &+\int_1^{\infty} \int_{|\xi|>1} s^{\frac{1}{2}}r^{-\frac{1}{2}}e^{(2-r-s)|\xi|}|\mathcal{F}(\omega+\partial_zS_4)(s,\xi)|d\xi ds.\label{thirdtermofpartialzpsi.}
    \end{align}
For the first term on the right-hand side of \eqref{thirdtermofpartialzpsi.}, we have
\begin{align}
     &\int_1^{\infty} \int_{|\xi|<r^{-1}}sr^{-1}\xi^2|K_1(s|\xi|)\mathcal{F}(\omega+\partial_zS_4)(s,\xi)|d\xi ds\notag\\
     &\lesssim \int_1^r \int_{|\xi|<r^{-1}}r^{-1}|\xi||\mathcal{F}(\omega+\partial_zS_4)(s,\xi)|d\xi ds\notag\\
     &+\int_r^{\infty} \int_{|\xi|<s^{-1}}r^{-1}|\xi||\mathcal{F}(\omega+\partial_zS_4)(s,\xi)|d\xi ds\notag\\
     &+\int_r^{\infty} \int_{s^{-1}<|\xi|<r^{-1}}s^{\frac{1}{2}}r^{-1}|\xi|^{\frac{3}{2}}e^{-s|\xi|}|\mathcal{F}(\omega+\partial_zS_4)(s,\xi)|d\xi ds\notag\\
    &\lesssim r^{-\frac{5}{2}}\sup_{s>1} s^{\frac{3}{2}}\|(\omega+\partial_zS_4)(s,z)\|_{L_z^2(\mathbb{R})}.\label{firstthirdtermofpartialzpsi}
\end{align}
For the second term on the right-hand side of \eqref{thirdtermofpartialzpsi.}, we have
\begin{align}
     &\int_1^{\infty} \int_{r^{-1}<|\xi|<1} sr^{-\frac{1}{2}}|\xi|^{\frac{5}{2}}e^{-r|\xi|}|K_1(s|\xi|)\mathcal{F}(\omega+\partial_zS_4)(s,\xi)|d\xi ds\notag\\
     &\lesssim\int_1^r \int_{r^{-1}<|\xi|<s^{-1}} r^{-\frac{1}{2}}|\xi|^{\frac{3}{2}}e^{-r|\xi|}|\mathcal{F}(\omega+\partial_zS_4)(s,\xi)|d\xi ds\notag\\
     &+\int_1^r \int_{s^{-1}<|\xi|<1} s^{\frac{1}{2}}r^{-\frac{1}{2}}\xi^2e^{-(r+s)|\xi|}|\mathcal{F}(\omega+\partial_zS_4)(s,\xi)|d\xi ds\notag\\
    &+\int_r^{\infty} \int_{r^{-1}<|\xi|<1} s^{\frac{1}{2}}r^{-\frac{1}{2}}\xi^2e^{-(r+s)|\xi|}|\mathcal{F}(\omega+\partial_zS_4)(s,\xi)|d\xi ds\notag\\
    &\lesssim  r^{-\frac{5}{2}}\sup_{s>1} s^{\frac{3}{2}}\|(\omega+\partial_zS_4)(s,z)\|_{L_z^2(\mathbb{R})}.\label{secondthirdtermofpartialzpsi}
\end{align}
For the third term on the right-hand side of \eqref{thirdtermofpartialzpsi.}, we have 
\begin{align}
    \int_1^{\infty} \int_{|\xi|>1} s^{\frac{1}{2}}r^{-\frac{1}{2}}e^{(2-r-s)|\xi|}|\mathcal{F}(\omega+\partial_zS_4)(s,\xi)|d\xi ds\lesssim e^{-r}\sup_{s>1} s^{\frac{3}{2}}\|(\omega+\partial_zS_4)(s,z)\|_{L_z^2(\mathbb{R})}.\label{thirdthirdtermofpartialzpsi}
\end{align}
 Combining \eqref{firstthirdtermofpartialzpsi}, \eqref{secondthirdtermofpartialzpsi}, and \eqref{thirdthirdtermofpartialzpsi} with \eqref{thirdtermofpartialzpsi.}, we obtain 
 \begin{align}
     &\int_{\mathbb{R}}\Big|\frac{K_1(r|\xi|)}{K_1(|\xi|)}\int_1^{\infty}is\xi I_1(|\xi|)K_1(s|\xi|)\mathcal{F}(\omega+\partial_zS_4)(s,\xi)ds\Big|d\xi\notag\\
     &\lesssim r^{-\frac{5}{2}}\sup_{s>1} s^{\frac{3}{2}}(\|(\omega+\partial_zS_4)(s,z)\|_{L_z^2(\mathbb{R})}). \label{thirdtermofpartialzpsi..}
 \end{align}
 Finally, for the $L_{\xi}^1$ norm to the fourth term on the right-hand side of \eqref{partialzpsi}, we have 
 \begin{align}
     \int_{\mathbb{R}}\Big|\frac{K_1(r|\xi|)}{K_1(|\xi|)} \widehat{\varepsilon_r}(1,\xi)  \Big|d\xi &\lesssim  \int_{|\xi|<r^{-1}}r^{-1}|\widehat{\varepsilon_r}(1,\xi)|d\xi\notag\\
     &+\int_{r^{-1}<|\xi|<1}r^{-\frac{1}{2}}|\xi|^{\frac{1}{2}}e^{-r|\xi|}|\widehat{\varepsilon_r}(1,\xi)|d\xi\notag\\
     &+\int_{|\xi|>1}r^{-\frac{1}{2}}e^{(1-r)|\xi|}|\widehat{\varepsilon_r}(1,\xi)|d\xi\notag\\
     &\lesssim r^{-1}\|\widehat{\varepsilon_r}(1,\xi)\|_{L_{\xi}^1\cap L_{\xi}^2(\mathbb{R})}.\label{fourthtermofpartialzpsi}
 \end{align}
 Therefore, by combining \eqref{firsttermofpartialzpsi}, \eqref{secondtermofpartialzpsi}, \eqref{thirdtermofpartialzpsi..}, and \eqref{fourthtermofpartialzpsi} with \eqref{partialzpsi},  we obtain 
 \begin{align}
     \|r\widehat{u_r}\|_{L_r^{\infty}L_{\xi}^1(\mathbb{R}_1^2)}&= \|r\widehat{\partial_z\psi}\|_{L_r^{\infty}L_{\xi}^1(\mathbb{R}_1^2)}\notag\\
     &\lesssim \|r^{\frac{3}{2}}\omega\|_{L_r^{\infty}L_z^2(\mathbb{R}_1^2)}+\|r^{\frac{3}{2}}\partial_zS_4\|_{L_r^{\infty}L_z^2(\mathbb{R}_1^2)}+\|\widehat{\varepsilon_r}(1,\xi)\|_{L_{\xi}^1\cap L_{\xi}^2(\mathbb{R})}.\label{estimateurL1}
 \end{align}
Analogously, we can compute the $L_{\xi}^2$ norm for $\widehat{u_r}$. For the $L_{\xi}^2$ norm to the first term on the right-hand side of \eqref{partialzpsi}, we obtain
\begin{align}
    &\Big(\int_{\mathbb{R}}\Big|K_1(r|\xi|)\int_1^r is\xi I_1(s|\xi|)\mathcal{F}(\omega+\partial_zS_4)(s,\xi)ds\Big|^2d\xi\Big)^{\frac{1}{2}} \notag\\
    &\lesssim \int_1^r s^2r^{-1}\Big(\int_{|\xi|<r^{-1}}\xi^2|\mathcal{F}(\omega+\partial_zS_4)(s,\xi)|^2d\xi\Big)^{\frac{1}{2}} ds\notag\\
    &+\int_1^r s^2r^{-\frac{1}{2}}\Big(\int_{r^{-1}<|\xi|<s^{-1}} |\xi|^3 e^{-2r|\xi|}|\mathcal{F}(\omega+\partial_zS_4)(s,\xi)|^2d\xi\Big)^{\frac{1}{2}} ds\notag\\
     &+\int_1^r s^{\frac{1}{2}}r^{-\frac{1}{2}}\Big(\int_{|\xi|>s^{-1}} e^{2(s-r)|\xi|}|\mathcal{F}(\omega+\partial_zS_4)(s,\xi)|^2d\xi\Big)^{\frac{1}{2}} ds\notag\\
    &\lesssim \int_1^r s^{\frac{1}{2}}r^{-2}ds\sup_{s>1} s^{\frac{3}{2}}\|\mathcal{F}(\omega+\partial_zS_4)(s,\xi)\|_{L_{\xi}^2(\mathbb{R})}\notag\\
  &+\int_1^r s^{-1}r^{-\frac{1}{2}}e^{(1-s^{-1}r)}ds\sup_{s>1} s^{\frac{3}{2}}\|\mathcal{F}(\omega+\partial_zS_4)(s,\xi)\|_{L_{\xi}^2(\mathbb{R})}\notag\\
    &\lesssim r^{-\frac{1}{2}}\sup_{s>1} s^{\frac{3}{2}}\|(\omega+\partial_zS_4)(s,z)\|_{L_z^2(\mathbb{R})}.\label{firsttermofpartialzpsiL2}
\end{align}  
For the $L_{\xi}^2$ norm to the second term on the right-hand side of \eqref{partialzpsi}, we have
\begin{align}
    &\Big(\int_{\mathbb{R}}\Big|I_1(r|\xi|)\int_r^{\infty} is\xi K_1(s|\xi|)\mathcal{F}(\omega+\partial_zS_4)(s,\xi)ds\Big|^2d\xi\Big)^{\frac{1}{2}} \notag\\
    &\lesssim \int_r^{\infty} r\Big(\int_{|\xi|<s^{-1}}\xi^2|\mathcal{F}(\omega+\partial_zS_4)(s,\xi)|^2d\xi \Big)^{\frac{1}{2}}ds\notag\\
    &+\int_r^{\infty} s^{\frac{1}{2}}r\Big(\int_{s^{-1}<|\xi|<r^{-1}} |\xi|^3 e^{-2s|\xi|}|\mathcal{F}(\omega+\partial_zS_4)(s,\xi)|^2d\xi\Big)^{\frac{1}{2}} ds\notag\\
    &+\int_r^{\infty} s^{\frac{1}{2}}r^{-\frac{1}{2}}\Big(\int_{|\xi|>r^{-1}} e^{2(r-s)|\xi|}|\mathcal{F}(\omega+\partial_zS_4)(s,\xi)|^2d\xi\Big)^{\frac{1}{2}} ds\notag\\
     &\lesssim \int_r^{\infty} s^{-\frac{3}{2}} ds\sup_{s>1}s^{\frac{3}{2}}\|\mathcal{F}(\omega+\partial_zS_4)(s,\xi)\|_{L_{\xi}^2(\mathbb{R})}\notag\\
     &+\int_r^{\infty} s^{-\frac{5}{2}}r ds\sup_{s>1}s^{\frac{3}{2}}\|\mathcal{F}(\omega+\partial_zS_4)(s,\xi)\|_{L_{\xi}^2(\mathbb{R})}\notag\\
    &+\int_r^{\infty} s^{-1}r^{-\frac{1}{2}}e^{(1-sr^{-1})}ds\sup_{s>1}s^{\frac{3}{2}}\|\mathcal{F}(\omega+\partial_zS_4)(s,\xi)\|_{L_{\xi}^2(\mathbb{R})}\notag\\
    &\lesssim r^{-\frac{1}{2}}\sup_{s>1} s^{\frac{3}{2}}\|(\omega+\partial_zS_4)(s,z)\|_{L_z^2(\mathbb{R})}\notag\\
     &+\int_0^1 t^{-1}r^{-\frac{1}{2}}e^{(1-t^{-1})}dt\sup_{s>1}s^{\frac{3}{2}}\|\mathcal{F}(\omega+\partial_zS_4)(s,\xi)\|_{L_{\xi}^2(\mathbb{R})}\notag\\
     &\lesssim r^{-\frac{1}{2}}\sup_{s>1} s^{\frac{3}{2}}\|(\omega+\partial_zS_4)(s,z)\|_{L_z^2(\mathbb{R})}.\label{secondtermofpartialzpsiL2}
\end{align}
Here $t=s^{-1}r$. For the $L_{\xi}^2$ norm to the third term on the right-hand side of \eqref{partialzpsi}, we have
\begin{align}
    &\Big(\int_{\mathbb{R}}\Big|\frac{K_1(r|\xi|)}{K_1(|\xi|)}\int_1^{\infty}is\xi I_1(|\xi|)K_1(s|\xi|)\mathcal{F}(\omega+\partial_zS_4)(s,\xi)ds\Big|^2d\xi\Big)^{\frac{1}{2}} \notag\\
    &\lesssim \int_1^{\infty} sr^{-1}\Big(\int_{|\xi|<r^{-1}}\xi^4|K_1(s|\xi|)\mathcal{F}(\omega+\partial_zS_4)(s,\xi)|^2d\xi\Big)^{\frac{1}{2}} ds\notag\\
    &+\int_1^{\infty} sr^{-\frac{1}{2}}\Big(\int_{r^{-1}<|\xi|<1} |\xi|^5e^{-2r|\xi|}|K_1(s|\xi|)\mathcal{F}(\omega+\partial_zS_4)(s,\xi)|^2d\xi\Big)^{\frac{1}{2}} ds\notag\\
    &+\int_1^{\infty} s^{\frac{1}{2}}r^{-\frac{1}{2}}\Big(\int_{|\xi|>1} e^{2(2-r-s)|\xi|}|\mathcal{F}(\omega+\partial_zS_4)(s,\xi)|^2d\xi \Big)^{\frac{1}{2}}ds.\label{thirdtermofpartialzpsiL2.}
    \end{align}
For the first term on the right-hand side of \eqref{thirdtermofpartialzpsiL2.}, we have
\begin{align}
     &\int_1^{\infty} sr^{-1}\Big(\int_{|\xi|<r^{-1}}\xi^4|K_1(s|\xi|)\mathcal{F}(\omega+\partial_zS_4)(s,\xi)|^2d\xi\Big)^{\frac{1}{2}} ds\notag\\
     &\lesssim \int_1^r r^{-1}\Big(\int_{|\xi|<r^{-1}}\xi^2|\mathcal{F}(\omega+\partial_zS_4)(s,\xi)|^2d\xi\Big)^{\frac{1}{2}} ds\notag\\
     &+\int_r^{\infty} r^{-1}\Big(\int_{|\xi|<s^{-1}}\xi^2|\mathcal{F}(\omega+\partial_zS_4)(s,\xi)|^2d\xi\Big)^{\frac{1}{2}} ds\notag\\
     &+\int_r^{\infty} s^{\frac{1}{2}}r^{-1}\Big(\int_{s^{-1}<|\xi|<r^{-1}}|\xi|^{3}e^{-2s|\xi|}|\mathcal{F}(\omega+\partial_zS_4)(s,\xi)|^2d\xi \Big)^{\frac{1}{2}} ds\notag\\
    &\lesssim r^{-2}\sup_{s>1} s^{\frac{3}{2}}\|(\omega+\partial_zS_4)(s,z\|_{L_z^2(\mathbb{R})}.\label{firstthirdtermofpartialzpsiL2}
\end{align}
For the second term on the right-hand side of \eqref{thirdtermofpartialzpsiL2.}, we have
\begin{align}
     &\int_1^{\infty} sr^{-\frac{1}{2}}\Big(\int_{r^{-1}<|\xi|<1} |\xi|^5e^{-2r|\xi|}|K_1(s|\xi|)\mathcal{F}(\omega+\partial_zS_4)(s,\xi)|^2d\xi\Big)^{\frac{1}{2}} ds \notag\\
     &\lesssim\int_1^r r^{-\frac{1}{2}}\Big(\int_{r^{-1}<|\xi|<s^{-1}} |\xi|^3 e^{-2r|\xi|}|\mathcal{F}(\omega+\partial_zS_4)(s,\xi)|^2d\xi \Big)^{\frac{1}{2}}ds\notag\\
     &+\int_1^r  s^{\frac{1}{2}}r^{-\frac{1}{2}}\Big(\int_{s^{-1}<|\xi|<1}\xi^4 e^{-2(r+s)|\xi|}|\mathcal{F}(\omega+\partial_zS_4)(s,\xi)|^2d\xi\Big)^{\frac{1}{2}} ds\notag\\
    &+\int_r^{\infty} s^{\frac{1}{2}}r^{-\frac{1}{2}}\Big(\int_{r^{-1}<|\xi|<1} \xi^4e^{-2(r+s)|\xi|}|\mathcal{F}(\omega+\partial_zS_4)(s,\xi)|^2d\xi\Big)^{\frac{1}{2}} ds\notag\\
    &\lesssim  r^{-2}\sup_{s>1} s^{\frac{3}{2}}\|(\omega+\partial_zS_4)(s,z)\|_{L_z^2(\mathbb{R})}.\label{secondthirdtermofpartialzpsiL2}
\end{align}
For the third term on the right-hand side of \eqref{thirdtermofpartialzpsiL2.}, we have 
\begin{align}
    \int_1^{\infty} s^{\frac{1}{2}}r^{-\frac{1}{2}}\Big(\int_{|\xi|>1} e^{2(2-r-s)|\xi|}|\mathcal{F}(\omega+\partial_zS_4)(s,\xi)|^2d\xi\Big)^{\frac{1}{2}} ds\lesssim e^{-r}\sup_{s>1} s^{\frac{3}{2}}\|(\omega+\partial_zS_4)(s,z)\|_{L_z^2(\mathbb{R})}.\label{thirdthirdtermofpartialzpsiL2}
\end{align}
Combining \eqref{firstthirdtermofpartialzpsiL2}, \eqref{secondthirdtermofpartialzpsiL2}, and \eqref{thirdthirdtermofpartialzpsiL2} with \eqref{thirdtermofpartialzpsiL2.}, we obtain 
\begin{equation}
    \Big(\int_{\mathbb{R}}\Big|\frac{K_1(r|\xi|)}{K_1(|\xi|)}\int_1^{\infty}is\xi I_1(|\xi|)K_1(s|\xi|)\mathcal{F}(\omega+\partial_zS_4)(s,\xi)ds\Big|^2d\xi\Big)^{\frac{1}{2}} \lesssim  r^{-2}\sup_{s>1} s^{\frac{3}{2}}\|(\omega+\partial_zS_4)(s,z)\|_{L_z^2(\mathbb{R})}.\label{thirdtermofpartialzpsiL2..}
    \end{equation}
    Computing the $L_{\xi}^2$ norm for the fourth term on the right-hand side of \eqref{partialzpsi}, we obtain 
 \begin{align}
     \Big(\int_{\mathbb{R}}\Big|\frac{K_1(r|\xi|)}{K_1(|\xi|)} \widehat{\varepsilon_r}(1,\xi)  \Big|^2d\xi\Big)^{\frac{1}{2}} &\lesssim  \Big(\int_{|\xi|<r^{-1}}r^{-2}|\widehat{\varepsilon_r}(1,\xi)|^2d\xi\Big)^{\frac{1}{2}}\notag\\
     &+\Big(\int_{r^{-1}<|\xi|<1}r^{-1}|\xi|e^{-2r|\xi|}|\widehat{\varepsilon_r}(1,\xi)|^2d\xi\Big)^{\frac{1}{2}}\notag\\
     &+\Big(\int_{|\xi|>1}r^{-1}e^{2(1-r)|\xi|}|\widehat{\varepsilon_r}(1,\xi)|^2d\xi\Big)^{\frac{1}{2}}\notag\\
     &\lesssim r^{-1}\|\widehat{\varepsilon_r}(1,\xi)\|_{L_{\xi}^2(\mathbb{R})}.\label{fourthtermofpartialzpsiL2}
 \end{align}
 Combining \eqref{firsttermofpartialzpsiL2}, \eqref{secondtermofpartialzpsiL2}, \eqref{thirdtermofpartialzpsiL2..}, and \eqref{fourthtermofpartialzpsiL2} with \eqref{partialzpsi}, we obtain 
 \begin{equation}
     \|r^{\frac{1}{2}}u_r\|_{L_r^{\infty}L_z^2(\mathbb{R}_1^2)}=\|r^{\frac{1}{2}}\partial_z\psi\|_{L_r^{\infty}L_z^2(\mathbb{R}_1^2)}\lesssim \|r^\frac{3}{2}\omega\|_{L_r^{\infty}L_z^2(\mathbb{R}_1^2)}+\|r^\frac{3}{2}\partial_zS_4\|_{L_r^{\infty}L_z^2(\mathbb{R}_1^2)}+\|\widehat{\varepsilon_r}(1,\xi)\|_{L_{\xi}^2(\mathbb{R})}.\label{estimateurL2}
 \end{equation}
 Analogous calculations can be carried out for $u_z=-\partial_r\psi-r^{-1}\psi$. By differentiating to \eqref{psi}, we obtain  
 \begin{align}
     (\partial_r+r^{-1})\widehat{\psi}(r,\xi)&=-(|\xi|K_1'(r|\xi|)+r^{-1}K_1(r|\xi|))\int_1^r sI_1(s|\xi|)\mathcal{F}(\omega+\partial_zS_4)(s,\xi)ds\notag\\
     &-(|\xi|I_1'(r|\xi|)+r^{-1}I_1(r|\xi|))\int_r^{\infty} sK_1(s|\xi|)\mathcal{F}(\omega+\partial_zS_4)(s,\xi)ds\notag\\
     &+\Big(\frac{K_1(r|\xi|)}{rK_1(|\xi|)}+\frac{|\xi|K_1'(r|\xi|)}{K_1(|\xi|)}\Big)\int_1^{\infty}sI_1(|\xi|)K_1(s|\xi|)\mathcal{F}(\omega+\partial_zS_4)(s,\xi)ds\notag\\
     &-\Big(\frac{K_1(r|\xi|)}{rK_1(|\xi|)}+\frac{|\xi|K_1'(r|\xi|)}{K_1(|\xi|)}\Big)(i\xi)^{-1}\widehat{\varepsilon_r}(1,\xi). \label{partialrr-1psi}
 \end{align}
The computations for the first three terms on the right-hand side of \eqref{partialrr-1psi} are similar to those for \eqref{partialzpsi}, and are therefore omitted here. The only difference occurs in the fourth term on the right-hand side. Computing the $L_{\xi}^1$ norm of the fourth term, we obtain
\begin{align}
    &\int_{\mathbb{R}}\Big|\Big(\frac{K_1(r|\xi|)}{r|\xi|K_1(|\xi|)}+\frac{K_1'(r|\xi|)}{ K_1(|\xi|)}\Big)\widehat{\varepsilon_r}(1,\xi)\Big|d\xi\notag\\
    &\lesssim\int_{|\xi|<r^{-1}}\Big|\frac{K_1(r|\xi|)+r|\xi|K_1'(r|\xi|)}{r|\xi| K_1(|\xi|)}\widehat{\varepsilon_r}(1,\xi)\Big|d\xi\notag\\
    &+\int_{r^{-1}<|\xi|<1}\Big|\frac{K_1(r|\xi|)+r|\xi|K_1'(r|\xi|)}{r|\xi| K_1(|\xi|)}\widehat{\varepsilon_r}(1,\xi)\Big|d\xi\notag\\
    &+\int_{|\xi|>1}\Big|\frac{K_1(r|\xi|)+r|\xi|K_1'(r|\xi|)}{r|\xi| K_1(|\xi|)}\widehat{\varepsilon_r}(1,\xi)\Big|d\xi.\label{fourthtermofpartialrr-1psi}
\end{align}
To compute the first term on the right-hand side of \eqref{fourthtermofpartialrr-1psi}, we use \eqref{xK1x'} to obtain 
\begin{align}
    &\int_{|\xi|<r^{-1}}\Big|\frac{K_1(r|\xi|)+r|\xi|K_1'(r|\xi|)}{r|\xi| K_1(|\xi|)}\widehat{\varepsilon_r}(1,\xi)\Big|d\xi \notag\\
    &\lesssim \int_{|\xi|<r^{-1}}|\xi|(1-\log(r|\xi|))|\widehat{\varepsilon_r}(1,\xi)|d\xi 
    \notag\\
    &\lesssim r^{-1}\|\widehat{\varepsilon_r}(1,\xi)\|_{L_{\xi}^2(\mathbb{R})}.\notag
\end{align}
For the rest terms on the right-hand side of \eqref{fourthtermofpartialrr-1psi}, we have
\begin{align}
      &\int_{r^{-1}<|\xi|<1}\Big|\frac{K_1(r|\xi|)+r|\xi|K_1'(r|\xi|)}{r|\xi| K_1(|\xi|)}\widehat{\varepsilon_r}(1,\xi)\Big|d\xi+\int_{|\xi|>1}\Big|\frac{K_1(r|\xi|)+r|\xi|K_1'(r|\xi|)}{r|\xi| K_1(|\xi|)}\widehat{\varepsilon_r}(1,\xi)\Big|d\xi\notag\\
      &\lesssim \int_{r^{-1}<|\xi|<1} (r^{-\frac{3}{2}}|\xi|^{-\frac{1}{2}}+r^{-\frac{1}{2}}|\xi|^{\frac{1}{2}})e^{-r|\xi|}|\widehat{\varepsilon_r}(1,\xi)|d\xi+ \int_{|\xi|>1} (r^{-\frac{3}{2}}|\xi|^{-1}+r^{-\frac{1}{2}})e^{(1-r)|\xi|}|\widehat{\varepsilon_r}(1,\xi)|d\xi\notag\\
      &\lesssim r^{-1}\|\widehat{\varepsilon_r}(1,\xi)\|_{L_{\xi}^1(\mathbb{R})}.\notag
\end{align}
Analogously, computing the $L_{\xi}^2$ norm of the fourth term on the right-hand side of \eqref{partialrr-1psi}, we obtain
\begin{align}
    &\Big(\int_{\mathbb{R}}\Big|\Big(\frac{K_1(r|\xi|)}{r|\xi|K_1(|\xi|)}+\frac{K_1'(r|\xi|)}{ K_1(|\xi|)}\Big)\widehat{\varepsilon_r}(1,\xi)\Big|^2d\xi\Big)^{\frac{1}{2}}\notag\\
    &\lesssim \Big(\int_{|\xi|<r^{-1}}\Big|\frac{K_1(r|\xi|)+r|\xi|K_1'(r|\xi|)}{r|\xi| K_1(|\xi|)}\widehat{\varepsilon_r}(1,\xi)\Big|^2d\xi\Big)^{\frac{1}{2}}\notag\\
    &+\Big(\int_{r^{-1}<|\xi|<1}\Big|\frac{K_1(r|\xi|)+r|\xi|K_1'(r|\xi|)}{r|\xi| K_1(|\xi|)}\widehat{\varepsilon_r}(1,\xi)\Big|^2d\xi\Big)^{\frac{1}{2}}\notag\\
    &+\Big(\int_{|\xi|>1}\Big|\frac{K_1(r|\xi|)+r|\xi|K_1'(r|\xi|)}{r|\xi| K_1(|\xi|)}\widehat{\varepsilon_r}(1,\xi)\Big|^2d\xi\Big)^{\frac{1}{2}}\notag\\
    &\lesssim r^{-\frac{1}{2}}\|\widehat{\varepsilon_r}(1,\xi)\|_{L_{\xi}^2(\mathbb{R})}.\label{fourthtermofpartialrr-1psiL2}
\end{align}
Therefore, combining \eqref{partialrr-1psi} - \eqref{fourthtermofpartialrr-1psiL2}, we obtain 
\begin{equation}
    \|r\widehat{u_z}\|_{L_r^{\infty}L_{\xi}^1(\mathbb{R}_1^2)}\lesssim \|r^{\frac{3}{2}}\omega\|_{L_r^{\infty}L_z^2(\mathbb{R}_1^2)}+\|r^{\frac{3}{2}}\partial_zS_4\|_{L_r^{\infty}L_z^2(\mathbb{R}_1^2)}+\|\widehat{\varepsilon_r}(1,\xi)\|_{L_{\xi}^1\cap L_{\xi}^2(\mathbb{R})},\label{L1xiest.uz}
\end{equation}
and
\begin{equation}
    \|r^{\frac{1}{2}}u_z\|_{L_r^{\infty}L_z^2(\mathbb{R}_1^2)}\lesssim \|r^{\frac{3}{2}}\omega\|_{L_r^{\infty}L_z^2(\mathbb{R}_1^2)}+\|r^{\frac{3}{2}}\partial_zS_4\|_{L_r^{\infty}L_z^2(\mathbb{R}_1^2)}+\|\widehat{\varepsilon_r}(1,\xi)\|_{L_{\xi}^2(\mathbb{R})}.\label{L2est.uz}
\end{equation}

   We now compute the estimates for $\widetilde{\nabla} u_r$ and $\widetilde{\nabla}u_z$. For $\partial_r \widehat{u_z}$, we have
\begin{align}
     &\partial_r(\partial_r+r^{-1})\widehat{\psi}(r,\xi)\notag\\
     &=\mathcal{F}(\omega+\partial_zS_4)(r,\xi)\notag\\
     &-\big(\xi^2K_1''(r|\xi|)+r^{-1}|\xi|K_1'(r|\xi|)-r^{-2}K_1(r|\xi|)\big)\int_1^r sI_1(s|\xi|) \mathcal{F}(\omega+\partial_zS_4)(s,\xi)ds\notag\\
     &-\big(\xi^2I_1''(r|\xi|)+r^{-1}|\xi|I_1'(r|\xi|)-r^{2}I_1(r|\xi|)\big)\int_r^{\infty} sK_1(s|\xi|)\mathcal{F}(\omega+\partial_zS_4)(s,\xi)ds\notag\\
     &+\Big(\frac{|\xi|K_1'(r|\xi|)}{rK_1(|\xi|)}-\frac{K_1(r|\xi|)}{r^2K_1(|\xi|)}+\frac{\xi^2K_1''(r|\xi|)}{K_1(|\xi|)}\Big)\int_1^{\infty}sI_1(|\xi|)K_1(s|\xi|)\mathcal{F}(\omega+\partial_zS_4)(s,\xi)ds\notag\\
     &-\partial_r\Big(\frac{K_1(r|\xi|)+r|\xi|K_1'(r|\xi|)}{rK_1(|\xi|)}\Big)(i\xi)^{-1}\widehat{\varepsilon_r}(1,\xi). \label{partialrpartialrr-1psi}
 \end{align}
Comparing \eqref{partialrpartialrr-1psi} with \eqref{partialrr-1psi}, we observe that the decay rates of the second, third and fourth terms on the right-hand side of \eqref{partialrpartialrr-1psi} are faster by a factor of $r^{-1}$ than those for $\widehat{u_z}$ when $r|\xi|<1$ or $s|\xi|<1$. The computations in the region $r|\xi|>1$ and $s|\xi|>1$ are delicate, to handle them we need to use the estimate of $\widetilde{\nabla}\omega$ in \eqref{est.r5/2nablaomega}. We recall that 
\[\partial_z^2S_4(r,z)= S_{4,1}(r,z)+S_{4,2}(r)\delta_{z=0},\]
with 
\[\|r^{\frac{5}{2}}S_{4,1}\|_{L_r^pL_z^2(\mathbb{R}_1^2)}+\|r^2S_{4,2}\|_{L^{\infty}(\mathbb{R}_1)}<\infty.\]
For the second term on the right-hand side of \eqref{partialrpartialrr-1psi} associated with $S_{4,2}$ when $r|\xi|>1$ and $s|\xi|>1$, we consider the inverse Fourier transform and obtain 
\begin{align}
&\Big|\int_{|\xi|>r^{-1}}e^{iz\xi}\big(\xi^2K_1''(r|\xi|)+r^{-1}|\xi|K_1'(r|\xi|)-r^{-2}K_1(r|\xi|)\big)\int_{\max\{1,|\xi|^{-1}\}}^r sI_1(s|\xi|) \xi^{-1}S_{4,2}(s)ds d\xi \Big|\notag\\
&=\Big|(2\pi)^{-1}\int_{|\xi|>r^{-1}}\int_{\max\{1,|\xi|^{-1}\}}^r e^{iz\xi}s^{\frac{1}{2}}r^{-\frac{1}{2}}|\xi|e^{(s-r)|\xi|}\big(1+O(s^{-1}|\xi|^{-1})\big) \xi^{-1}S_{4,2}(s)ds d\xi\Big|\notag\\
&=\Big|(2\pi)^{-1}\int_{\xi>r^{-1}}\int_{\max\{1,\xi^{-1}\}}^rs^{\frac{1}{2}}r^{-\frac{1}{2}}\big(e^{(s-r+iz)\xi}-e^{(s-r-iz)\xi}\big)\big(1+O(s^{-1}\xi^{-1})\big)  S_{4,2}(s)ds d\xi\Big|\notag\\
&\lesssim \Big|\int_1^r\int_{\xi>s^{-1}}s^{\frac{1}{2}}r^{-\frac{1}{2}}\big(e^{(s-r+iz)\xi}-e^{(s-r-iz)\xi}\big) S_{4,2}(s)d\xi ds\Big|\notag\\
&+\int_{\xi>r^{-1}}\int_{\max\{1,\xi^{-1}\}}^rs^{-\frac{1}{2}}r^{-\frac{1}{2}}\xi^{-1} e^{(s-r)\xi}|S_{4,2}(s)|ds d\xi.\label{inverseFourierest.secondofpartialuz}
\end{align}
For 
\[\Big|\int_1^r\int_{\xi>s^{-1}}s^{\frac{1}{2}}r^{-\frac{1}{2}}\big(e^{(s-r+iz)\xi}-e^{(s-r-iz)\xi}\big) S_{4,2}(s)d\xi ds\Big|,\]
We have
\begin{align}
&\Big|\int_1^r\int_{\xi>s^{-1}}s^{\frac{1}{2}}r^{-\frac{1}{2}}\big(e^{(s-r+iz)\xi}-e^{(s-r-iz)\xi}\big) S_{4,2}(s)d\xi ds\Big|\notag\\
&= \Big|\int_1^r s^{\frac{1}{2}}r^{-\frac{1}{2}}\big((s-r+iz)^{-1}e^{(s-r+iz)s^{-1}}-(s-r-iz)^{-1}e^{(s-r-iz)s^{-1}}\big)S_{4,2}(s) ds\Big|\notag\\
&\lesssim \int_1^{\max\{1,\frac{r}{2}\}} s^{-\frac{3}{2}}r^{-\frac{3}{2}}e^{1-s^{-1}r} ds\sup_{s>1}|s^2S_{4,2}(s)|\notag\\
&+\Big|\int_{ \max\{1,\frac{r}{2}\} }^r s^{-\frac{3}{2}}r^{-\frac{1}{2}}\big((s-r+iz)^{-1}e^{izs^{-1}}-(s-r-iz)^{-1}e^{-izs^{-1}}\big) e^{1-s^{-1}r}s^2S_{4,2}(s)ds\Big|\notag\\
&\lesssim \int_{\min\{2,r\}}^{r} r^{-2}t^{-\frac{1}{2}}e^{1-t} dt \sup_{s>1}|s^2S_{4,2}(s)|\notag\\
&+r^{-2}\int_{ \max\{1,\frac{r}{2}\} }^r\Big|\frac{(s-r)(e^{izs^{-1}}-e^{-izs^{-1}})-iz(e^{izs^{-1}}+e^{-izs^{-1}})}{(s-r)^2+z^2}\Big|ds\sup_{s>1}|s^2S_{4,2}(s)|\notag\\
&\lesssim \int_{\min\{2,r\}}^{r} r^{-2}t^{-\frac{1}{2}}e^{1-t} dt\sup_{s>1}|s^2S_{4,2}(s)|\notag\\
&+r^{-2}\int_{ \max\{1,\frac{r}{2}\} }^r\frac{(s-r)s^{-1}z}{(s-r)^2+z^2}ds\sup_{s>1}|s^2S_{4,2}(s)|+r^{-2}\int_{ \max\{1,\frac{r}{2}\} }^r\frac{z}{(s-r)^2+z^2}ds\sup_{s>1}|s^2S_{4,2}(s)|\notag\\
&\lesssim  \int_{\min\{2,r\}}^{r} r^{-2}t^{-\frac{1}{2}}e^{1-t} dt\sup_{s>1}|s^2S_{4,2}(s)|\notag\\
&+r^{-2}\int_{ \max\{1,\frac{r}{2}\} }^rs^{-1}ds\sup_{s>1}|s^2S_{4,2}(s)|+r^{-2}\int_0^{|\frac{r}{2z}|}\frac{1}{(s-r)^2z^{-2}+1}d\big((s-r)z^{-1}\big)\sup_{s>1}|s^2S_{4,2}(s)|\notag\\
&\lesssim r^{-2}\sup_{s>1}s^2|S_{4,2}(s)|.\notag
\end{align}
For \[\int_{\xi>r^{-1}}\int_{\max\{1,\xi^{-1}\}}^rs^{-\frac{1}{2}}r^{-\frac{1}{2}}\xi^{-1} e^{(s-r)\xi}|S_{4,2}(s)|ds d\xi,\]
we have 
\begin{align}
    &\int_{\xi>r^{-1}}\int_{\max\{1,\xi^{-1}\}}^rs^{-\frac{1}{2}}r^{-\frac{1}{2}}\xi^{-1} e^{(s-r)\xi}|S_{4,2}(s)|ds d\xi\notag\\
    &\lesssim \int_1^{\max\{1,\frac{r}{2}\} }\int_{\xi>s^{-1}}s^{-\frac{5}{2}}r^{-\frac{1}{2}}\xi^{-1}e^{(s-r)\xi} d\xi ds\sup_{s>1}s^2|S_{4,2}(s)|\notag\\
    &+\int_{\xi>r^{-1}}\int_{\frac{r}{2}}^re^{(s-r)\xi}r^{-3}\xi^{-1}ds d\xi \sup_{s>1}s^2|S_{4,2}(s)|\notag\\
    &\lesssim \int_1^{\max\{1,\frac{r}{2}\} } s^{-\frac{3}{2}}r^{-\frac{1}{2}}(r-s)^{-1}e^{1-s^{-1}r}  ds\sup_{s>1}s^2|S_{4,2}(s)|+r^{-2}\sup_{s>1}s^2|S_{4,2}(s)|\notag\\
     &\lesssim \int_{\min\{2,r\}}^r t^{-\frac{1}{2}}r^{-2}e^{1-t}  dt\sup_{s>1}s^2|S_{4,2}(s)|+r^{-2}\sup_{s>1}s^2|S_{4,2}(s)|\notag\\
      &\lesssim r^{-2}\sup_{s>1}s^2|S_{4,2}(s)|.\notag
\end{align}
Therefore, \eqref{inverseFourierest.secondofpartialuz} becomes 
\begin{align}
&\Big|\int_{|\xi|>r^{-1}}e^{iz\xi}\big(\xi^2K_1''(r|\xi|)+r^{-1}|\xi|K_1'(r|\xi|)-r^{-2}K_1(r|\xi|)\big)\int_{\max\{1,|\xi|^{-1}\}}^r sI_1(s|\xi|) \xi^{-1}S_{4,2}(s)ds d\xi \Big|\notag\\
    &\lesssim r^{-2}\sup_{s>1}s^2|S_{4,2}(s)|.\label{Linftyz.est.secondofpartialuz}
\end{align}
For the second term on the right-hand side of \eqref{partialrpartialrr-1psi} associated with $\omega$ and $S_{4,1}$ when $r|\xi|>1$ and $s|\xi|>1$, by taking $2<p<\infty$, we obtain 
\begin{align}
    &\int_{|\xi|>r^{-1}}\Big|\big(\xi^2K_1''(r|\xi|)+r^{-1}|\xi|K_1'(r|\xi|)-r^{-2}K_1(r|\xi|)\big)\int_{ \max\{1,|\xi|^{-1}\} }^r sI_1(s|\xi|) \big(\widehat{\omega}+(i\xi)^{-1}\widehat{S_{4,1}}\big)(s,\xi)ds\Big|d\xi \notag\\
    &\lesssim \int_1^r  \int_{|\xi|>s^{-1}}s^{\frac{1}{2}}r^{-\frac{1}{2}}|\xi|e^{(s-r)|\xi|}\big(|\widehat{\omega}|+|\xi|^{-1}|\widehat{S_{4,1}}|\big)(s,\xi) d\xi  ds\notag\\
    &\lesssim \int_1^r  s^{\frac{1}{2}}r^{-\frac{1}{2}}\Big(\int_{|\xi|>s^{-1}}e^{2(s-r)|\xi|}  d\xi\Big)^{\frac{1}{2}} (\|\partial_z\omega\|_{L_z^2(\mathbb{R})}+\|S_{4,1}(s,z)\|_{L_z^2(\mathbb{R})}) ds\notag\\
     &\lesssim_p \int_1^r  s^{-2}r^{-\frac{1}{2}}(r-s)^{-\frac{1}{2}}e^{1-s^{-1}r}ds\sup_{s>1}s^{\frac{5}{2}}\|\partial_z\omega(s,z)\|_{L_z^2(\mathbb{R})}  \notag\\
     &+\Big(\int_1^r  s^{-2p'}r^{-\frac{p'}{2}}(r-s)^{-\frac{p'}{2}}e^{p'(1-s^{-1}r)}ds\Big)^{\frac{1}{p'}}\|s^{\frac{5}{2}}S_{4,1}(s,z)\|_{L_r^pL_z^2(\mathbb{R}_1^2)} \notag\\
          &\lesssim_p  \int_1^r  r^{-2}t^{\frac{1}{2}}(t-1)^{-\frac{1}{2}}e^{1-t} dt  \sup_{s>1}s^{\frac{5}{2}}\|\partial_z\omega(s,z)\|_{L_z^2(\mathbb{R})}\notag\\
          &+\Big(\int_1^r  r^{1-3p'}t^{\frac{5}{2}p'-2}(t-1)^{-\frac{p'}{2}}e^{p'(1-t)}dt\Big)^{\frac{1}{p'}}\|s^{\frac{5}{2}}S_{4,1}(s,z)\|_{L_r^pL_z^2(\mathbb{R}_1^2)} \notag\\
          &\lesssim_p   r^{-2}(\|s^{\frac{5}{2}}\partial_z\omega(s,z)\|_{L_r^{\infty}L_z^2(\mathbb{R}_1^2)}+\|s^{\frac{5}{2}}S_{4,1}(s,z)\|_{L_r^pL_z^2(\mathbb{R}_1^2)}).\label{L1xiest.secondofpartialuz}
\end{align}
Analogous to \eqref{inverseFourierest.secondofpartialuz}, for the inverse Fourier transform of the third term on the right-hand side of \eqref{partialrpartialrr-1psi} associated with $S_{4,2}$ when $r|\xi|>1$ and $s|\xi|>1$, we have
\begin{align}
&\Big|\int_{|\xi|>r^{-1}}e^{iz\xi}\big(\xi^2I_1''(r|\xi|)+r^{-1}|\xi|I_1'(r|\xi|)-r^{-2}I_1(r|\xi|)\big)\int_r^{\infty} sK_1(s|\xi|) \xi^{-1}S_{4,2}(s)ds d\xi \Big|\notag\\
&=\Big|\frac{1}{2}\int_{|\xi|>r^{-1}}\int_r^{\infty} e^{iz\xi}s^{\frac{1}{2}}r^{-\frac{1}{2}}|\xi|e^{(r-s)|\xi|}\big(1+O(s^{-1}|\xi|^{-1})\big) \xi^{-1}S_{4,2}(s)ds d\xi\Big|\notag\\
&=\Big|\frac{1}{2}\int_{\xi>r^{-1}}\int_r^{\infty}s^{\frac{1}{2}}r^{-\frac{1}{2}}\big(e^{(r-s+iz)\xi}-e^{(r-s-iz)\xi}\big)\big(1+O(s^{-1}\xi^{-1})\big)  S_{4,2}(s)ds d\xi\Big|\notag\\
&\lesssim \Big|\int_r^{\infty}\int_{\xi>r^{-1}}s^{\frac{1}{2}}r^{-\frac{1}{2}}\big(e^{(r-s+iz)\xi}-e^{(r-s-iz)\xi}\big) S_{4,2}(s)d\xi ds\Big|\notag\\
&+\int_{\xi>r^{-1}}\int_r^{\infty}s^{-\frac{1}{2}}r^{-\frac{1}{2}}\xi^{-1} e^{(r-s)\xi}|S_{4,2}(s)|ds d\xi.\notag
\end{align}
The computations for 
\[\Big|\int_r^{\infty}\int_{\xi>r^{-1}}s^{\frac{1}{2}}r^{-\frac{1}{2}}\big(e^{(r-s+iz)\xi}-e^{(r-s-iz)\xi}\big) S_{4,2}(s)d\xi ds\Big|\]
and 
\[\int_{\xi>r^{-1}}\int_r^{\infty}s^{-\frac{1}{2}}r^{-\frac{1}{2}}\xi^{-1} e^{(r-s)\xi}|S_{4,2}(s)|ds d\xi\]
are analogous to above, and are therefore omitted here. 
Thus, \begin{align}
    &\Big|\int_{|\xi|>r^{-1}}e^{iz\xi}\big(\xi^2I_1''(r|\xi|)+r^{-1}|\xi|I_1'(r|\xi|)-r^{-2}I_1(r|\xi|)\big)\int_r^{\infty} sK_1(s|\xi|) \xi^{-1}S_{4,2}(s)ds d\xi \Big|\notag\\
    &\lesssim r^{-2}\sup_{s>1}s^2|S_{4,2}(s)|.\label{Linftyzest.thirdofpartialuz}
\end{align}
Analogous to \eqref{L1xiest.secondofpartialuz}, for the $L_{\xi}^1$ estimate of the third term on the right-hand side of \eqref{partialrpartialrr-1psi} associated with $\omega$ and $S_{4,1}$ when $r|\xi|>1$ and $s|\xi|>1$, we have
\begin{align}
    &\int_{|\xi|>r^{-1}}\Big|(\xi^2I_1''(r|\xi|)+r^{-1}|\xi|I_1'(r|\xi|)-r^{-2}I_1(r|\xi|))\int_r^{\infty} sK_1(s|\xi|)\big(\widehat{\omega}+(i\xi)^{-1}\widehat{S_{4,1}}\big)(s,\xi)ds\Big|d\xi \notag\\
    &\lesssim \int_r^{\infty}  \int_{|\xi|>r^{-1}}s^{\frac{1}{2}}r^{-\frac{1}{2}}|\xi|e^{(r-s)|\xi|}\big(|\widehat{\omega}|+|\xi|^{-1}|\widehat{S_{4,1}}|\big)(s,\xi) d\xi  ds\notag\\
    &\lesssim_p \int_r^{\infty}  s^{-2}r^{-\frac{1}{2}}(r-s)^{-\frac{1}{2}}e^{1-sr^{-1}}ds\sup_{s>1}s^{\frac{5}{2}}\|\partial_z\omega(s,z)\|_{L_z^2(\mathbb{R})}  \notag\\
     &+\Big(\int_r^{\infty}  s^{-2p'}r^{-\frac{p'}{2}}(r-s)^{-\frac{p'}{2}}e^{p'(1-sr^{-1})}ds\Big)^{\frac{1}{p'}}\|s^{\frac{5}{2}}S_{4,1}(s,z)\|_{L_r^pL_z^2(\mathbb{R}_1^2)} \notag\\
     &\lesssim_p \int_1^{\infty} r^{-2}t^{-2}(1-t)^{\frac{1}{2}}e^{1-t}dt \sup_{s>1}s^{\frac{5}{2}}\|\partial_z\omega(s,z)\|_{L_z^2(\mathbb{R})}  \notag\\
      &+\Big(\int_1^{\infty} r^{1-3p'} t^{-2p'}(1-t)^{-\frac{p'}{2}}e^{p'(1-t)}dt\Big)^{\frac{1}{p'}}\|s^{\frac{5}{2}}S_{4,1}(s,z)\|_{L_r^pL_z^2(\mathbb{R}_1^2)} \notag\\
          &\lesssim_p r^{-2}( \|s^{\frac{5}{2}}\partial_z\omega(s,z)\|_{L_r^{\infty}L_z^2(\mathbb{R}_1^2)}+\|s^{\frac{5}{2}}S_{4,1}(s,z)\|_{L_r^pL_z^2(\mathbb{R}_1^2)}).\label{L1xiest.thirdofpartialuz}
\end{align}
For the $L_{\xi}^1$ estimate of the fourth term on the right-hand side of \eqref{partialrpartialrr-1psi}, by comparing  
\[\int_{|\xi|<1}\Big|\Big(\frac{|\xi|K_1'(r|\xi|)}{rK_1(|\xi|)}-\frac{K_1(r|\xi|)}{r^2K_1(|\xi|)}+\frac{\xi^2K_1''(r|\xi|)}{K_1(|\xi|)}\Big)\int_1^{\infty}sI_1(|\xi|)K_1(s|\xi|)\mathcal{F}(\omega+\partial_zS_4)(s,\xi)ds\Big| d\xi\]
with \eqref{thirdtermofpartialzpsi.}, we can verify that when $|\xi|<1$, the decay rate of the $L_{\xi}^1$ estimate for the fourth term on the right-hand side of \eqref{partialrpartialrr-1psi} is faster than \eqref{thirdtermofpartialzpsi.} by a factor of $r^{-1}$. When $|\xi|>1$, for the part associated with $S_{4,2}$, we consider the inverse Fourier transform and obtain
\begin{align}
    &\Big|\int_{|\xi|>1}e^{iz\xi}\Big(\frac{|\xi|K_1'(r|\xi|)}{rK_1(|\xi|)}-\frac{K_1(r|\xi|)}{r^2K_1(|\xi|)}+\frac{\xi^2K_1''(r|\xi|)}{K_1(|\xi|)}\Big)\int_1^{\infty}sI_1(|\xi|)K_1(s|\xi|)\xi^{-1}S_{4,2}(s)ds d\xi\Big| \notag\\
    &=
     \Big|\frac{1}{2}\int_{|\xi|>1}\int_1^{\infty} e^{iz\xi}s^{\frac{1}{2}}r^{-\frac{1}{2}}|\xi|e^{(2-r-s)|\xi|}\big(1+O(|\xi|^{-1})\big)\xi^{-1}S_{4,2}(s)dsd\xi\Big|\notag\\
     &=\Big|\frac{1}{2}\int_{\xi>1}\int_1^{\infty} s^{\frac{1}{2}}r^{-\frac{1}{2}}\big(e^{(2-r-s+iz)\xi}-e^{(2-r-s-iz)\xi}\big)\big(1+O(|\xi|^{-1})\big)S_{4,2}(s)dsd\xi\Big|\notag\\
     &\lesssim \Big|\int_1^{\infty}\int_{\xi>1} s^{\frac{1}{2}}r^{-\frac{1}{2}}\big(e^{(2-r-s+iz)\xi}-e^{(2-r-s-iz)\xi}\big)S_{4,2}(s)d\xi ds\Big|\notag\\
     &+\int_{\xi>1}\int_1^{\infty} s^{\frac{1}{2}}r^{-\frac{1}{2}}\xi^{-1}e^{(2-r-s)\xi}|S_{4,2}(s)|dsd\xi.\notag
     \end{align}
    Analogous to above,  
     \begin{align}
        & \Big|\int_1^{\infty}\int_{\xi>1} s^{\frac{1}{2}}r^{-\frac{1}{2}}\big(e^{(2-r-s+iz)\xi}-e^{(2-r-s-iz)\xi}\big)S_{4,2}(s)d\xi ds\Big|\notag\\
     &= \Big|\int_1^{\infty} s^{\frac{1}{2}}r^{-\frac{1}{2}}\frac{(2-r-s)(e^{iz}-e^{-iz})-iz(e^{iz}+e^{-iz})}{(2-s-r)^2+z^2}e^{2-r-s}S_{4,2}(s) ds\Big|\notag\\
     &\lesssim \int_1^{\infty} s^{\frac{1}{2}}r^{-\frac{1}{2}}e^{2-r-s}|S_{4,2}(s)| ds+\int_1^{\infty} s^{\frac{1}{2}}r^{-\frac{1}{2}}\frac{z}{(2-s-r)^2+z^2}e^{2-r-s}|S_{4,2}(s)| ds\notag\\
     &\lesssim e^{-r}\sup_{s>1}|S_{4,2}(s)| +e^{-r}\int_{|(r-1)z^{-1}|}^{|rz^{-1}|} \frac{1}{(r+s-2)^2z^{-2}+1} d\big((r+s-2)z^{-1}\big)\sup_{s>1}|S_{4,2}(s)|\notag\\
     &\lesssim e^{-r}\sup_{s>1}|S_{4,2}(s)|,\notag
\end{align}
and 
\begin{align}
    \int_{\xi>1}\int_1^{\infty} s^{\frac{1}{2}}r^{-\frac{1}{2}}\xi^{-1}e^{(2-r-s)\xi}|S_{4,1}(s)|dsd\xi\lesssim e^{-r} \sup_{s>1}s^2|S_{4,2}(s)|.\notag
\end{align}
Thus,  \begin{align}
    &\Big|\int_{|\xi|>1}e^{iz\xi}\Big(\frac{|\xi|K_1'(r|\xi|)}{rK_1(|\xi|)}-\frac{K_1(r|\xi|)}{r^2K_1(|\xi|)}+\frac{\xi^2K_1''(r|\xi|)}{K_1(|\xi|)}\Big)\int_1^{\infty}sI_1(|\xi|)K_1(s|\xi|)\xi^{-1}S_{4,2}(s)ds d\xi\Big| \notag\\
   &\lesssim e^{-r} \sup_{s>1}s^2|S_{4,2}(s)|.
    \label{Linftyzest.fourthofpartialuz}
     \end{align}
When $|\xi|>1$, for the part associated with $\omega$ and $S_{4,1}$, we have
\begin{align}
    &\int_{|\xi|>1}\Big|\Big(\frac{|\xi|K_1'(r|\xi|)}{rK_1(|\xi|)}-\frac{K_1(r|\xi|)}{r^2K_1(|\xi|)}+\frac{\xi^2K_1''(r|\xi|)}{K_1(|\xi|)}\Big)\int_1^{\infty}sI_1(|\xi|)K_1(s|\xi|)\big(\widehat{\omega}+(i\xi)^{-1}\widehat{S_{4,1}}\big)(s,\xi)ds\Big| d\xi \notag\\
    &\lesssim 
     \int_1^{\infty}\int_{|\xi|>1} s^{\frac{1}{2}}r^{-\frac{1}{2}}|\xi|e^{(2-r-s)|\xi|}\big(|\widehat{\omega}|+|\xi^{-1}\widehat{S_{4,1}}|\big)(s,\xi)| d\xi ds\notag\\
     &\lesssim_p \int_1^{\infty} s^{-2}r^{-\frac{1}{2}} (r+s-2)^{-\frac{1}{2}}e^{2-r-s} ds \sup_{s>1}s^{\frac{5}{2}}\|\partial_z\omega(s,z)\|_{L_z^2(\mathbb{R})}\notag\\
      &+ \Big(\int_1^{\infty} s^{-2p'}r^{-\frac{p'}{2}} (r+s-2)^{-\frac{p'}{2}}e^{p'(2-r-s)} ds\Big)^{\frac{1}{p'}} \|s^{\frac{5}{2}}S_{4,1}(s,z)\|_{L_r^pL_z^2(\mathbb{R}_1^2)}\notag\\
     &\lesssim_p e^{-r}(\|s^{\frac{5}{2}}\partial_z\omega(s,z)\|_{L_r^{\infty}L_z^2(\mathbb{R}_1^2)}+\|s^{\frac{5}{2}}S_{4,1}(s,z)\|_{L_r^pL_z^2(\mathbb{R}_1^2)}).\label{L1xiest.fourthofpartialuz}
\end{align}
The computation for the $L_{\xi}^1$ estimate of the fifth term on the right-hand side of \eqref{partialrpartialrr-1psi} at low frequencies is different. By \cite[Chapter 5.7, (5.7.11)]{silverman1972special}, we have 
\begin{equation}
    \Big(\frac{(xK_1(x))'}{x}\Big)'=O(x^{-1}),\textrm{ for }0<x<1. \label{xK1'x-1}
\end{equation}
Thus, for $|\xi|<r^{-1}$, we have
\begin{align}
    \Big|\partial_r\Big(\frac{K_1(r|\xi|)+r|\xi|K_1'(r|\xi|)}{rK_1(|\xi|)}\Big)(i\xi)^{-1}\widehat{\varepsilon_r}(1,\xi)\Big|\lesssim \Big|\xi^2\Big(\frac{(xK_1(x))'}{x}\Big)'\Big|_{x=r|\xi|}\widehat{\varepsilon_r}(1,\xi)\Big|\lesssim r^{-1}|\xi\widehat{\varepsilon_r}(1,\xi)|,\notag
\end{align}
which indicates that
\begin{align}
    &\int_{|\xi|<r^{-1}}\Big|\partial_r\Big(\frac{K_1(r|\xi|)+r|\xi|K_1'(r|\xi|)}{rK_1(|\xi|)}\Big)(i\xi)^{-1}\widehat{\varepsilon_r}(1,\xi)\Big|d\xi\notag\\
    &\lesssim   \int_{|\xi|<r^{-1}} r^{-1}|\xi\widehat{\varepsilon_r}(1,\xi)|d\xi\notag\\
    &\lesssim r^{-\frac{5}{2}}\|\widehat{\varepsilon_r}(1,\xi)\|_{L_{\xi}^2(\mathbb{R})}.\notag
    \end{align}
For $r^{-1}<|\xi|<1$, we have
    \begin{align}
    &\int_{r^{-1}<|\xi|<1}\Big|\partial_r\Big(\frac{K_1(r|\xi|)+r|\xi|K_1'(r|\xi|)}{rK_1(|\xi|)}\Big)(i\xi)^{-1}\widehat{\varepsilon_r}(1,\xi)\Big|d\xi\notag\\
  &\lesssim\int_{r^{-1}<|\xi|<1}\Big|\Big(\frac{|\xi|K_1'(r|\xi|)}{rK_1(|\xi|)}-\frac{K_1(r|\xi|)}{r^2K_1(|\xi|)}+\frac{\xi^2K_1''(r|\xi|)}{K_1(|\xi|)}\Big)(i\xi)^{-1}\widehat{\varepsilon_r}(1,\xi)\Big|d\xi\notag\\
    &  \lesssim \int_{r^{-1}<|\xi|<1}r^{-\frac{1}{2}}|\xi|^{\frac{3}{2}}e^{-r|\xi|}|\widehat{\varepsilon_r}(1,\xi)|d\xi\notag\\
&\lesssim r^{-\frac{5}{2}}\|\widehat{\varepsilon_r}(1,\xi)\|_{L_{\xi}^2(\mathbb{R})}.\notag 
\end{align}
For $|\xi|>1$, we have
\begin{align}
    &\int_{|\xi|>1}\Big|\partial_r\Big(\frac{K_1(r|\xi|)+r|\xi|K_1'(r|\xi|)}{rK_1(|\xi|)}\Big)(i\xi)^{-1}\widehat{\varepsilon_r}(1,\xi)\Big| d\xi \notag\\
    &\lesssim \int_{|\xi|>1}\Big|\Big(\frac{|\xi|K_1'(r|\xi|)}{rK_1(|\xi|)}-\frac{K_1(r|\xi|)}{r^2K_1(|\xi|)}+\frac{\xi^2K_1''(r|\xi|)}{K_1(|\xi|)}\Big)(i\xi)^{-1}\widehat{\varepsilon_r}(1,\xi)\Big|d\xi \notag\\
     &\lesssim 
     \int_{|\xi|>1} r^{-\frac{1}{2}}e^{(1-r)|\xi|}|\xi\widehat{\varepsilon_r}(1,\xi)| d\xi \notag\\
     &\lesssim r^{-\frac{1}{2}}e^{1-r}\|\xi\widehat{\varepsilon_r}(1,\xi)\|_{L_{\xi}^1(\mathbb{R})}.\notag
\end{align}
Therefore, we have 
\begin{align}
\int_{\mathbb{R}}\Big|\partial_r\Big(\frac{K_1(r|\xi|)+r|\xi|K_1'(r|\xi|)}{rK_1(|\xi|)}\Big)(i\xi)^{-1}\widehat{\varepsilon_r}(1,\xi)\Big| d\xi \lesssim r^{-\frac{5}{2}}(\|\widehat{\varepsilon_r}(1,\xi)\|_{L_{\xi}^2(\mathbb{R})}+\|\xi\widehat{\varepsilon_r}(1,\xi)\|_{L_{\xi}^1(\mathbb{R})}).\label{L1xiest.fifthofpartialuz}
\end{align}
Combining \eqref{Linftyz.est.secondofpartialuz}, \eqref{L1xiest.secondofpartialuz}, \eqref{Linftyzest.thirdofpartialuz}, \eqref{L1xiest.thirdofpartialuz}, \eqref{Linftyzest.fourthofpartialuz}, \eqref{L1xiest.fourthofpartialuz} and \eqref{L1xiest.fifthofpartialuz}, we obtain
\begin{align}
      \|r^2\partial_ru_z\|_{L_r^{\infty}L_z^{\infty}(\mathbb{R}_1^2)}
      &\lesssim_p \|r^2\omega\|_{L_r^{\infty}L_z^{\infty}(\mathbb{R}_1^2)}+\|r^{\frac{5}{2}}\partial_z\omega\|_{L_r^{\infty}L_z^2(\mathbb{R}_1^2)}+\|r^2\partial_zS_4\|_{L_r^{\infty}L_z^{\infty}(\mathbb{R}_1^2)}+\|r^{\frac{5}{2}}S_{4,1}\|_{L_r^pL_z^2(\mathbb{R}_1^2)}\notag\\
      &+\|r^2S_{4,2}\|_{L_r^{\infty}(\mathbb{R}_1)}+\|\widehat{\varepsilon_r}(1,\xi)\|_{L_{\xi}^2(\mathbb{R})}+\|\xi^2\widehat{\varepsilon_r}(1,\xi)\|_{L_{\xi}^2(\mathbb{R})},\label{L1xiest.nablauz}
\end{align}
with $2<p<\infty$. The computations for the $L_{\xi}^2$ estimate are similar, and are therefore omitted here. Indeed, we have 
\begin{align}
      \|r^{\frac{3}{2}}\partial_ru_z\|_{L_r^{\infty}L_z^2(\mathbb{R}_1^2)}
      &\lesssim_p \|r^{\frac{3}{2}}\omega\|_{L_r^{\infty}L_z^2(\mathbb{R}_1^2)}+\|r^{\frac{5}{2}}\partial_z\omega\|_{L_r^{\infty}L_z^2(\mathbb{R}_1^2)}+\|r^{\frac{3}{2}}\partial_zS_4\|_{L_r^{\infty}L_z^2(\mathbb{R}_1^2)}+\|r^{\frac{5}{2}}S_{4,1}\|_{L_r^pL_z^2(\mathbb{R}_1^2)}\notag\\
      &+\|r^2S_{4,2}\|_{L_r^{\infty}(\mathbb{R}_1)}+\|\widehat{\varepsilon_r}(1,\xi)\|_{L_{\xi}^2(\mathbb{R})}+\|\xi^2\widehat{\varepsilon_r}(1,\xi)\|_{L_{\xi}^2(\mathbb{R})},\label{L2est.nablauz}
\end{align}
with $2<p<\infty$.
For $\partial_zu_z$, we have 
     \begin{align}
     &\widehat{\partial_z u_z}(r,\xi)\notag\\
     &=i\xi(\partial_r+r^{-1})\widehat{\psi}(r,\xi)\notag\\
     &=-i\xi(|\xi|K_1'(r|\xi|)+r^{-1}K_1(r|\xi|))\int_1^r sI_1(s|\xi|)\mathcal{F}(\omega+\partial_zS_4)(s,\xi)ds\notag\\
     &-i\xi(|\xi|I_1'(r|\xi|)+r^{-1}I_1(r|\xi|))\int_r^{\infty} sK_1(s|\xi|)\mathcal{F}(\omega+\partial_zS_4)(s,\xi)ds\notag\\
     &+i\xi\Big(\frac{K_1(r|\xi|)}{rK_1(|\xi|)}+\frac{|\xi|K_1'(r|\xi|)}{K_1(|\xi|)}\Big)\int_1^{\infty}sI_1(|\xi|)K_1(s|\xi|)\mathcal{F}(\omega+\partial_zS_4)(s,\xi)ds\notag\\
     &-\Big(\frac{K_1(r|\xi|)}{rK_1(|\xi|)}+\frac{|\xi|K_1'(r|\xi|)}{K_1(|\xi|)}\Big)\widehat{\varepsilon_r}(1,\xi). \label{partialzpartialrr-1psi}
 \end{align}
 We can verify that most of the computations are the same as those for $\partial_ru_z$. The only difference appears for $S_{4,2}$ when $r|\xi|>1$. We only need to consider $s$ near $r$. Noting that $K_1$, $I_1>0$ while $I_1'>0$ and $K_1'<0$, we obtain
 \begin{align}
     &i\xi(|\xi|K_1'(r|\xi|)+r^{-1}K_1(r|\xi|))\int_{r-1/2 }^r sI_1(s|\xi|)(i\xi)^{-1}S_{4,2}(s)ds\notag\\
     &+i\xi(|\xi|I_1'(r|\xi|)+r^{-1}I_1(r|\xi|))\int_r^{r+1/2} sK_1(s|\xi|)(i\xi)^{-1}S_{4,2}(s)ds\notag\\
     &=-\int_{r-1/2}^r s^{\frac{1}{2}}r^{-\frac{1}{2}}e^{(s-r)|\xi|}(1+O(s^{-1}|\xi|^{-1}))S_{4,2}(s)ds\notag\\
     &+\int_r^{r+1/2} s^{\frac{1}{2}}r^{-\frac{1}{2}}e^{(r-s)|\xi|}(1+O(s^{-1}|\xi|^{-1}))S_{4,2}(s)ds.\notag
 \end{align}
Thus,
  \begin{align}
&\Big|\int_{|\xi|>r^{-1}}e^{iz\xi}i\xi(|\xi|K_1'(r|\xi|)+r^{-1}K_1(r|\xi|))\int_{r-1/2 }^r sI_1(s|\xi|)(i\xi)^{-1}S_{4,2}(s)dsd\xi\notag\\
&+\int_{|\xi|>r^{-1}}e^{iz\xi}i\xi(|\xi|I_1'(r|\xi|)+r^{-1}I_1(r|\xi|))\int_r^{r+1/2} sK_1(s|\xi|)(i\xi)^{-1}S_{4,2}(s)dsd\xi\Big|\notag\\
     &\lesssim \Big|\int_{|\xi|>r^{-1}}e^{iz\xi}\Big(-\int_{r-1/2}^r s^{\frac{1}{2}}r^{-\frac{1}{2}}e^{(s-r)|\xi|}S_{4,2}(s)ds+\int_r^{r+1/2} s^{\frac{1}{2}}r^{-\frac{1}{2}}e^{(r-s)|\xi|}S_{4,2}(s)ds\Big)d\xi\Big|\notag\\
     &+r^{-2}\sup_{s>1}s^2|S_{4,2}(s)|\notag\\
    &\lesssim \int_{|\xi|>r^{-1}}\int_0^{1/2}\Big| (r-s)^{\frac{1}{2}}r^{-\frac{1}{2}}e^{-s|\xi|}S_{4,2}(r-s)-(s+r)^{\frac{1}{2}}r^{-\frac{1}{2}}e^{-s|\xi|}S_{4,2}(s+r)\Big|ds d\xi\notag\\
    &+r^{-2}\sup_{s>1}s^2|S_{4,2}(s)|\notag\\
    &\lesssim \int_{|\xi|>r^{-1}}\int_0^{1/2} (r-s)^{\frac{1}{2}}r^{-\frac{1}{2}}e^{-s|\xi|}|S_{4,2}(r-s)-S_{4,2}(s+r)|dsd\xi\notag\\
    &+\int_{|\xi|>r^{-1}}\int_0^{1/2} \big|(r-s)^{\frac{1}{2}}r^{-\frac{1}{2}}e^{-s|\xi|}-(s+r)^{\frac{1}{2}}r^{-\frac{1}{2}}e^{-s|\xi|}\big||S_{4,2}(s+r)|ds d\xi\notag\\
    &+r^{-2}\sup_{s>1}s^2|S_{4,2}(s)|\notag\\
     &\lesssim \int_0^{1/2} (r-s)^{\frac{1}{2}}r^{-\frac{1}{2}}\Big|\frac{S_{4,2}(r-s)-S_{4,2}(s+r)}{2s}\Big|+\Big|\frac{(r-s)^{\frac{1}{2}}r^{-\frac{1}{2}}-(s+r)^{\frac{1}{2}}r^{-\frac{1}{2}}}{2s}\Big||S_{4,2}(s+r)|ds \notag\\
    &+r^{-2}\sup_{s>1}s^2|S_{4,2}(s)|.\notag\\
    &\lesssim_p  r^{-2}\sup_{s>1}(s^2|S_{4,2}(s)|+s^2\|S_{4,2}\|_{\dot{C}^{0,1-2/p}(s,s+1)}),
 \end{align}
 with $2<p<\infty$. 
 For \[ i\xi\Big(\frac{K_1(r|\xi|)}{rK_1(|\xi|)}+\frac{|\xi|K_1'(r|\xi|)}{K_1(|\xi|)}\Big)\int_1^{\infty}sI_1(|\xi|)K_1(s|\xi|)\mathcal{F}(\omega+\partial_zS_4)(s,\xi)ds,\]
 there is no singularity since $S_{4,2}=0$ on $[1,2]$. Indeed, at high frequencies, we have
 \begin{align}
     &\int_{|\xi|>1}\Big|\Big(\frac{K_1(r|\xi|)}{rK_1(|\xi|)}+\frac{|\xi|K_1'(r|\xi|)}{K_1(|\xi|)}\Big)\int_1^{\infty}sI_1(|\xi|)K_1(s|\xi|)S_{4,2}(s)ds\Big|d\xi\notag\\
     &=\int_{|\xi|>1}\int_1^{\infty}e^{(2-r-s)|\xi|}\big(1+O(s^{-1}|\xi|^{-1})\big)|S_{4,2}(s)|dsd\xi\notag\\
     &=\int_{|\xi|>1}\int_2^{\infty}e^{(2-r-s)|\xi|}\big(1+O(s^{-1}|\xi|^{-1})\big)|S_{4,2}(s)|dsd\xi\notag\\
     &\lesssim e^{-r}\sup_{s>1}s^2|S_{4,2}(s)|.
 \end{align}
 The computation for $L^2$ norm is simpler since the singularity at $s=r$ is integrable (only $(s-r)^{-1/2}$); we therefore omit the details here. In summary, we obtain 
\begin{align}
      &\|r^{\frac{3}{2}}\partial_zu_z\|_{L_r^{\infty}L_z^2(\mathbb{R}_1^2)}+\|r^2\partial_zu_z\|_{L_r^{\infty}L_z^{\infty}(\mathbb{R}_1^2)}\notag\\
      &\lesssim_p \|r^{\frac{3}{2}}\omega\|_{L_r^{\infty}L_z^2(\mathbb{R}_1^2)}+\|r^2\omega\|_{L_r^{\infty}L_z^{\infty}(\mathbb{R}_1^2)}+\|r^{\frac{5}{2}}\partial_z\omega\|_{L_r^{\infty}L_z^2(\mathbb{R}_1^2)}+\|r^2\partial_zS_4\|_{L_r^{\infty}L_z^{\infty}(\mathbb{R}_1^2)}\notag\\
      &+\|r^{\frac{3}{2}}\partial_zS_4\|_{L_r^{\infty}L_z^2(\mathbb{R}_1^2)}
      +\|r^{\frac{5}{2}}S_{4,1}\|_{L_r^pL_z^2(\mathbb{R}_1^2)}+\|r^2S_{4,2}\|_{L_r^{\infty}(\mathbb{R}_1)}+\sup_{s>1}s^2\|S_{4,2}\|_{\dot{C}^{0,1-2/p}(s,s+1)}\notag\\
      &+\|\widehat{\varepsilon_r}(1,\xi)\|_{L_{\xi}^2(\mathbb{R})}+\|\xi^2\widehat{\varepsilon_r}(1,\xi)\|_{L_{\xi}^2(\mathbb{R})},\label{est.nablauz}
\end{align}
with $2<p<\infty$. The computations for $\partial_zu_r$ are the same as those for $\partial_r u_z$, and the computations for $\partial_ru_r$ are the same as those for $\partial_zu_z$; we therefore omit these. Combining \eqref{estimateofomega}, \eqref{est.r5/2nablaomega}, \eqref{L1xiest.uz}, \eqref{L2est.uz}, \eqref{L1xiest.nablauz}, \eqref{L2est.nablauz} and \eqref{est.nablauz}, we obtain
 \begin{align}
      &\|r^{\frac{1}{2}}\widetilde{u}\|_{L_r^{\infty}L_z^2(\mathbb{R}_1^2)}+\|r\widetilde{u}\|_{L_r^{\infty}L_z^{\infty}(\mathbb{R}_1^2)}+\|r^{\frac{3}{2}}\widetilde{\nabla}\widetilde{u}\|_{L_r^{\infty}L_z^2(\mathbb{R}_1^2)}+\|r^2\widetilde{\nabla}\widetilde{u}\|_{L_r^{\infty}L_z^{\infty}(\mathbb{R}_1^2)}\notag\\
     &\lesssim_p \|v_0\|_{X}\big(\|v_0\|_{X}+I(g,v_0)\big)+|\bar{a}| \|r^{\frac{1}{2}}w_0\|_{L_r^{\infty}L_z^2(\mathbb{R}_1^2)}+|\bar{a}| \|r^{\frac{3}{2}}\widetilde{\nabla} w_0\|_{L_r^{\infty}L_z^2(\mathbb{R}_1^2)}\notag\\
         &+J_p(S_1,S_2,S_3,S_4)+\|(\varepsilon_r,\varepsilon_w,\varepsilon_z)\|_{Z},\label{estimatenablawildetildeu}
\end{align}
We also need to estimate $\widetilde{\nabla}^2\partial_z\psi$, as it will appear in the proof of Lemma \ref{right}. We consider
\[(\widetilde{\Delta}+r^{-1}\partial_r-r^{-2})m(r,z)=S_{4,2}(r)\delta_{z=0},\]
with $m(1,z)=0$ on the boundary. For $m$ and $\widetilde{\nabla}m$, by the same argument as we used above for $\partial_z\psi$ and $\widetilde{\nabla}\partial_z\psi$, we have
 \begin{align}
      &\|r^{\frac{1}{2}}m\|_{L_r^{\infty}L_z^2(\mathbb{R}_1^2)}+\|rm\|_{L_r^{\infty}L_z^{\infty}(\mathbb{R}_1^2)}+\|r^{\frac{3}{2}}\widetilde{\nabla}m\|_{L_r^{\infty}L_z^2(\mathbb{R}_1^2)}+\|r^2\widetilde{\nabla}m\|_{L_r^{\infty}L_z^{\infty}(\mathbb{R}_1^2)}\notag\\
     &\lesssim_p \sup_{s>1}(s^2|S_{4,2}(s)|+s^2\|S_{4,2}\|_{\dot{C}^{0,1-2/p}(s,s+1)}).\notag
\end{align}
We can verify that $m$ is even in $z$-direction. Hence, we formally obtain 
\[\partial_zm(r,0^-)=-\frac{1}{2}S_{4,2}(r).\] 
We then consider the following equations:
\begin{equation}
    \begin{cases}
        \widetilde{\Delta}M(r,z)=(-r^{-1}\partial_r+r^{-2})m(r,z) \quad \textrm{in}\quad \mathbb{R}_{1,-}^2=\{(r,z)\in\mathbb{R}^2\mid r>1,z<0\},\\
        M(1,z)=0 \quad \textrm{for} \quad z<0,\\
        \partial_zM(r,0)=-\frac{1}{2}S_{4,2}(r) \quad \textrm{for} \quad r>1.\notag
    \end{cases}
\end{equation}
By using the Newton potential and the Poisson Kernel, after a straightforward computation, we obtain that 
\[
\sup_{s>1}s^2\|\widetilde{\nabla}^2M\|_{L^p((s,s+1)\times\mathbb{R}_{-})}\lesssim_p \sup_{s>1}(s^2|S_{4,2}(s)|+s^2\|S_{4,2}\|_{W^{1-1/p,p}((s,s+1))}).
\]
and
\[
\|\widetilde{\nabla}M\|_{L^2(\mathbb{R}_{1,-}^2)}\lesssim_p \sup_{s>1}(s^2|S_{4,2}(s)|+s^2\|S_{4,2}\|_{W^{1-1/p,p}((s,s+1))}).
\]
By extending $M$ evenly in the $z$-direction and invoking the uniqueness in $\dot{H}^1(\mathbb{R}_1^2)$, we conclude $M=m$. Therefore, we have
\begin{align}
&\sup_{s>1}(s^2\|\partial_z^2m-S_{4,2}\delta_{z=0}\|_{L^p((s,s+1)\times\mathbb{R})}+s^2\|\partial_r\partial_zm\|_{L^p((s,s+1)\times\mathbb{R})}+s^2\|\partial_r^2m\|_{L^p((s,s+1)\times\mathbb{R})})\notag\\
&+\|r (\partial_z^2m-S_{4,2}\delta_{z=0})\|_{L_r^pL_z^2(\mathbb{R}_1^2)}+\|r\partial_r\partial_zm\|_{L_r^pL_z^2(\mathbb{R}_1^2)}+\|r\partial_r^2m\|_{L_r^pL_z^2(\mathbb{R}_1^2)} \notag\\
&\lesssim_p \|v_0\|_{X}\big(\|v_0\|_{X}+I(g,v_0)\big)+|\bar{a}| \|r^{\frac{1}{2}}w_0\|_{L_r^{\infty}L_z^2(\mathbb{R}_1^2)}+|\bar{a}| \|r^{\frac{3}{2}}\widetilde{\nabla} w_0\|_{L_r^{\infty}L_z^2(\mathbb{R}_1^2)}\notag\\
         &+J_p(S_1,S_2,S_3,S_4)+\|(\varepsilon_r,\varepsilon_w,\varepsilon_z)\|_{Z},\label{est.nabla3psi}
\end{align}
with arbitrary $2<p<\infty.$

    At last, for $w$, according to \eqref{PDE.omegapsiS}, we have
   \begin{align}
       \widehat{w}(r,\xi)&=-K_1(r|\xi|)\Big(\int_1^r s I_1(s|\xi|)\mathcal{F}(u_{r,0}\partial_rw_0+u_{z,0}\partial_zw_0+s^{-1}u_{r,0}w_0+S_3)(s,\xi)ds+C_3(\xi)\Big)\notag\\
       &-I_1(r|\xi|)\int_r^{\infty}s K_1(s|\xi|)\mathcal{F}(u_{r,0}\partial_rw_0+u_{z,0}\partial_zw_0+s^{-1}u_{r,0}w_0+S_3)(s,\xi)ds,
   \end{align}
   with 
   \begin{align}
       &\big(\widetilde{\beta}_1K_1(|\xi|)-|\xi|K_1'(|\xi|)\big)C_3(\xi)\notag\\
       &=\int_1^{\infty}s\big(\widetilde{\beta}_1 I_1(|\xi|)-|\xi|I_1'(|\xi|)\big)K_1(s|\xi|)\mathcal{F}(u_{r,0}\partial_rw_0+u_{z,0}\partial_zw_0+s^{-1}u_{r,0}w_0+S_3)(s,\xi)ds\notag\\
       &+\partial_r\widehat{\varepsilon_w}(1,\xi)-\widetilde{\beta}_1\widehat{\varepsilon_w}(1,\xi). \label{C3}
    \end{align}
    Here $K_1(|\xi|)>0$ and $K_1'(|\xi|)<0$ for any $\xi\in\mathbb{R}$.
Recalling the divergence condition, we have $u_{r,0}\partial_rw_0+u_{z,0}\partial_zw_0+r^{-1}u_{r,0}w_0=\partial_r(u_{r,0}w_0)+\partial_z(u_{z,0}w_0)+2r^{-1}u_{r,0}w_0-gw_0$. Thus, by integration by parts, we obtain 
  \begin{align}
       \widehat{w}(r,\xi)&=K_1(r|\xi|)I_1(|\xi|)\widehat{u_{r,0}w_0}(1,\xi)-rK_1(r|\xi|)I_1(r|\xi|)\widehat{u_{r,0}w_0}(r,\xi)\notag\\
       &+\int_1^r K_1(r|\xi|)\big(s|\xi|I'_1(s|\xi|)- I_1(s|\xi|)\big)\widehat{u_{r,0}w_0}(s,\xi)ds\notag\\
       &-\int_1^rsK_1(r|\xi|)I_1(s|\xi|)\mathcal{F}\big(\partial_z(u_{z,0}w_0)-gw_0+S_3\big)(s,\xi)ds-K_1(r|\xi|)C_3(\xi)\notag\\
       &-I_1(r|\xi|)\int_r^{\infty}s K_1(s|\xi|)\mathcal{F}\big(\partial_s(u_{r,0}w_0)+\partial_z(u_{z,0}w_0)+2s^{-1}u_{r,0}w_0-gw_0+S_3\big)(s,\xi)ds.  \label{w}
   \end{align}
   According to \eqref{In}, $s|\xi|I'_1(s|\xi|)- I_1(s|\xi|)=O(s^3|\xi|^3)$ for $|\xi|<s^{-1}$, it's not difficult to show that 
   \begin{align}
        &\Big\|r\int_1^r K_1(r|\xi|)(s|\xi|I'_1(s|\xi|)- I_1(s|\xi|))\widehat{u_{r,0}w_0}(s,\xi)ds\Big\|_{L_r^{\infty}L_{\xi}^1(\mathbb{R}_1^2)}\notag\\
        &+\Big\|r^{\frac{1}{2}}\int_1^r K_1(r|\xi|)(s|\xi|I'_1(s|\xi|)- I_1(s|\xi|))\widehat{u_{r,0}w_0}(s,\xi)ds\Big\|_{L_r^{\infty}L_{\xi}^2(\mathbb{R}_1^2)}\notag\\
        &\lesssim (\|r^{\frac{1}{2}}v_0\|_{L_r^{\infty}L_z^2(\mathbb{R}_1^2)}+\|rv_0\|_{L_r^{\infty}L_z^{\infty}(\mathbb{R}_1^2)})^2.
   \end{align}
   The computations for other terms are the same as those for $\omega$, and are therefore omitted. We thus obtain that
   \begin{align}
       &\|r^{\frac{1}{2}}w\|_{L_r^{\infty}L_z^2(\mathbb{R}_1^2)}+\|r w\|_{L_r^{\infty}L_z^{\infty}(\mathbb{R}_1^2)}+\|r^{\frac{3}{2}}\widetilde{\nabla}w\|_{L_r^{\infty}L_z^2(\mathbb{R}_1^2)}+\|r^2\widetilde{\nabla}w\|_{L_r^{\infty}L_z^{\infty}(\mathbb{R}_1^2)}\notag\\
        &\lesssim \|v_0\|_{X}\big(\|v_0\|_{X}+I(g,v_0)\big)+|\bar{a}| \|r^{\frac{1}{2}}w_0\|_{L_r^{\infty}L_z^2(\mathbb{R}_1^2)}+|\bar{a}| \|r^{\frac{3}{2}}\widetilde{\nabla} w_0\|_{L_r^{\infty}L_z^2(\mathbb{R}_1^2)}\notag\\
         &+J_p(S_1,S_2,S_3,S_4)+\|(\varepsilon_r,\varepsilon_w,\varepsilon_z)\|_{Z},\label{estimatesw}
   \end{align} 
   with $2<p<\infty$.
   Combining \eqref{estimateurL1}, \eqref{estimateurL2}, \eqref{L1xiest.uz}, \eqref{L2est.uz}, \eqref{estimatenablawildetildeu}, and \eqref{estimatesw}, we obtain
    \begin{align}
\|v\|_{X}
        &\lesssim_p  \|v_0\|_{X}\big(\|v_0\|_{X}+I(g,v_0)\big)+|\bar{a}| \|r^{\frac{1}{2}}w_0\|_{L_r^{\infty}L_z^2(\mathbb{R}_1^2)}+|\bar{a}| \|r^{\frac{3}{2}}\widetilde{\nabla} w_0\|_{L_r^{\infty}L_z^2(\mathbb{R}_1^2)}\notag\\
        &+J_p(S_1,S_2,S_3,S_4)+\|(\varepsilon_r,\varepsilon_w,\varepsilon_z)\|_{Z}.\label{estimateomgea,v}
    \end{align}
     This completes the proof.       
\end{proof}

\bibliographystyle{plain} 
\bibliography{referrence}

\end{document}